\pdfoutput=1
\documentclass[11pt]{amsart}
\usepackage[margin=1in]{geometry}
\usepackage{amsmath,amssymb,amsthm,booktabs,array,longtable}
\usepackage[hidelinks]{hyperref}
\usepackage{enumitem}
\usepackage{etoolbox}
\setlist{itemsep=.3\baselineskip,parsep=2pt,topsep=.55\baselineskip}
\makeatletter
\g@addto@macro\@adjustvertspacing{%
  \smallskipamount=.3\baselineskip \@plus.1\baselineskip \@minus.05\baselineskip
  \medskipamount=.6\baselineskip \@plus.2\baselineskip \@minus.1\baselineskip
  \bigskipamount=1\baselineskip \@plus.3\baselineskip \@minus.15\baselineskip
  \abovedisplayskip=.65\baselineskip \@plus.2\baselineskip \@minus.25\baselineskip
  \belowdisplayskip=\abovedisplayskip
  \abovedisplayshortskip=.15\baselineskip \@plus.2\baselineskip
  \belowdisplayshortskip=.45\baselineskip \@plus.2\baselineskip \@minus.1\baselineskip
}
\def\section{\@startsection{section}{1}%
  \z@{2\linespacing\@plus.7\linespacing}{\linespacing}%
  {\normalfont\scshape\centering}}
\def\subsection{\@startsection{subsection}{2}%
  \z@{1.5\linespacing\@plus.5\linespacing}{.6\linespacing}%
  {\normalfont\bfseries}}
\def\paragraph{\@startsection{paragraph}{4}%
  \z@{.5\linespacing\@plus.2\linespacing}{-\fontdimen2\font}%
  {\normalfont\itshape}}
\def\thm@space@setup{%
  \thm@preskip=.8\baselineskip \@plus.25\baselineskip \@minus.15\baselineskip
  \thm@postskip=\thm@preskip}
\patchcmd{\proof}{\topsep6\p@\@plus6\p@\relax}{\topsep.6\baselineskip\@plus.2\baselineskip\relax}{}{}
\pretocmd{\@makecaption}{\addvspace{.55\baselineskip}}{}{}
\makeatother
\AtBeginEnvironment{tabular}{\renewcommand{\arraystretch}{1.18}}
\makeatletter
\newcommand{\stmtgap}{\par\if@nobreak\else\addvspace{.8\baselineskip plus .25\baselineskip minus .15\baselineskip}\fi}
\newcommand{\proofgap}{\par\if@nobreak\else\addvspace{.5\baselineskip plus .15\baselineskip minus .1\baselineskip}\fi}
\newcommand{\qedgap}{\par\addvspace{.8\baselineskip plus .25\baselineskip minus .15\baselineskip}}
\makeatother
\newcolumntype{L}[1]{>{\raggedright\arraybackslash}p{#1}}
\newcommand{\C}{\mathbb{C}}

\newcommand{\F}{\mathbb{F}}
\newcommand{\HH}{\mathbb{H}}
\newcommand{\Q}{\mathbb{Q}}

\newcommand{\Res}{\operatorname{Res}}
\newcommand{\Z}{\mathbb{Z}}
\newcommand{\al}{\alpha}
\newcommand{\be}{\beta}
\newcommand{\e}{\varepsilon}
\newcommand{\ga}{\gamma}
\newcommand{\ka}{\kappa}
\newcommand{\la}{\lambda}
\newcommand{\m}{\mathfrak m}
\newcommand{\ov}{\overline}
\newcommand{\p}{\mathfrak p}
\newcommand{\sm}[4]{\left(\begin{smallmatrix}#1&#2\\#3&#4\end{smallmatrix}\right)}
\numberwithin{table}{section}
\newtheorem*{classification}{Main theorem}
\newtheorem*{fieldcorollary}{Corollary}
\newtheorem{theorem}{Theorem}[section]
\newtheorem{proposition}[theorem]{Proposition}
\newtheorem{lemma}[theorem]{Lemma}
\newtheorem{corollary}[theorem]{Corollary}
\theoremstyle{remark}
\newtheorem{remark}[theorem]{Remark}
\theoremstyle{plain}
\hypersetup{hypertexnames=false,pdftitle={A complete modularity classification for rank-two symmetrizable Nahm sums with unequal steps}}
\newcommand{\manuscriptdate}{12 December 2026}
\makeatletter
\renewcommand{\@settitle}{%
  \begin{center}\large\bfseries\@title\end{center}%
}
\let\manuscript@setauthors\@setauthors
\def\@setauthors{%
  \manuscript@setauthors
  \vskip6pt
  {\centering\normalfont\small\manuscriptdate\par}%
}
\makeatother

\begin{document}
\title[Rank-two symmetrizable Nahm sums]{A complete modularity classification for rank-two\\ symmetrizable Nahm sums with unequal steps}
\author{Cetin Hakimoglu-Brown}
\date{}

\begin{abstract}
Let $d_1<d_2$ be positive integers, $D=\operatorname{diag}(d_1,d_2)$ and $m=d_2/d_1$. For rank-two Nahm sums with rational data $(A,b,c)$ such that $AD$ is symmetric positive definite, we prove that modularity forces $[\mathbb{Q}(x,y):\mathbb{Q}]\le 3$, where $(x,y)$ is the distinguished Nahm point. We use Mizuno's radial asymptotic expansion to count embeddings at $7$ and his torsion theorem for the Bloch group to treat exceptional power relations.

Unit equations, height bounds and exact elimination then yield the finite list of all modular triples for each $m$. After normalization to steps $(1,m)$, the modular triples with $A_{12}\ne 0$ are precisely the $38$ candidates on $14$ matrices in Mizuno's numerical list.

Let $N(m)$ denote the total number of modular triples for fixed steps, including those with diagonal $A$. We find $N(2)=77$, $N(3)=57$ and $N(4)=53$. For every other rational $m>1$, including every nonintegral ratio, $N(m)=49$ and the only examples are the ordered products of Zagier's seven modular rank-one sums.
\end{abstract}

\maketitle
\tableofcontents

\section{Introduction}\label{sec:intro}

\subsection{Nahm sums with a symmetrizer}
Let $A$ be a rational $r\times r$ matrix, $b\in\Q^r$, $c\in\Q$ and $d\in\Z_{>0}^r$, and suppose that $AD$ is symmetric and positive definite, where $D=\operatorname{diag}(d)$. The \emph{Nahm sum} with these data is
\[
f_{A,b,c,d}(q)=\sum_{n\in\Z_{\ge0}^r}\frac{q^{\frac12n^{\mathsf T}ADn+b\cdot n+c}}{\prod_{i=1}^r(q^{d_i};q^{d_i})_{n_i}} .
\]
For $d=(1,\dots,1)$ these are the sums of Nahm's conjecture \cite{Na,Z}, which relates the modularity of $f_{A,b,c}$ to torsion in the Bloch group of the field generated by the solutions of the Nahm equations $1-z_i=\prod_jz_j^{A_{ij}}$. Vlasenko and Zwegers \cite{VZw} gave counterexamples to one direction of the conjecture, and Calegari, Garoufalidis and Zagier \cite{CGZ} proved the other: modularity implies that the associated element of the Bloch group is torsion. Mizuno \cite{Miz} studied the symmetrizable case, in which $A$ itself need not be symmetric: he showed that this direction persists, gave the radial asymptotic expansion in that generality, and proposed lists of rank-two data that should be modular; most of them were proved modular by Wang and Wang \cite{WW}.

Complete lists of modular Nahm sums have been known in few cases. Zagier \cite{Z} classified the modular sums of rank one, using that modularity forces the power corrections in the asymptotic expansion at $q\to1$ to vanish, and with the same method Vlasenko and Zwegers \cite{VZw} determined all modular sums on the one-parameter families $A=\sm a{\lambda-a}{\lambda-a}a$ with $\lambda\in\{\frac12,1,2\}$. The other lists in rank two come from numerical searches, by Zagier \cite{Z} for symmetric matrices and by Mizuno \cite{Miz} for symmetrizable ones, and their completeness was open. The classification of \cite{HB} for $d=(1,1)$ and the present classification both rest on a bound, uniform over all modular sums with a given symmetrizer, for the degree of the field generated by the distinguished solution of the Nahm equations. Here the bound is obtained by treating the vanishing of the corrections through order four, five or six as polynomial equations in the matrix, the shifts and the point, and by counting the embeddings of the field at the prime $7$. For certain local arguments we use the bound $24$ of \cite{HB24}. Once the degree is bounded, Mih\u{a}ilescu's theorem, unit equations and Smyth's bound for the Mahler measure reduce the matrices to a finite list and a few one-parameter families, on which the shifts are found by exact elimination.

For unequal steps, order the coordinates so that $d_1<d_2$, put
$m=d_2/d_1$ and substitute $Q=q^{d_1}$. In the normalized variable,
again denoted by $q$, divide both the vector shift and the scalar
by $d_1$. This normalization preserves modularity by
\cite[Lemma~1.1]{HB24}. For rational $m>1$ the matrix and the
normalized sum are
\begin{equation}\label{eq:sum}
A=\begin{pmatrix}\al&\be\\ m\be&\ga\end{pmatrix},\qquad
f(q)=\sum_{n_1,n_2\ge0}\frac{q^{\frac12n^{\mathsf T}ADn+b\cdot n+c}}{(q;q)_{n_1}(q^m;q^m)_{n_2}},\qquad D=\operatorname{diag}(1,m),\quad b=(B,mC),
\end{equation}
with $\al,\be,\ga,B,C,c\in\Q$; positivity of $AD=\sm\al{m\be}{m\be}{m\ga}$ means $\al>0$ and $\Delta=\al\ga-m\be^2>0$. The Nahm equations
\begin{equation}\tag{N}
1-x=x^\al y^\be,\qquad 1-y=x^{m\be}y^\ga
\end{equation}
have a unique solution $(x,y)\in(0,1)^2$, the \emph{distinguished point}, and we write $K=\Q(x,y)$ for its field.

\subsection{Results}
\begin{classification}
Let $m>1$ be rational and assume the rationality and positivity
conditions of \eqref{eq:sum}. If the sum is modular, then
$[K:\mathbb Q]\le3$. The complete list of modular data is
\[
\begin{array}{c|l|r}
m & \text{classification} & \text{number}\\\hline
2&\text{Table~\ref{n60:tab:77}}&77\\
3&\text{rank-one products and Table~\ref{tab:m3}}&57\\
4&\text{rank-one products and Table~\ref{tab:m4}}&53\\
\text{all other ratios}&\text{rank-one products only}&49 .
\end{array}
\]
In particular, if $m\notin\{2,3,4\}$ then modularity forces $\beta=0$,
and the factors are precisely those of Theorem~\ref{thm:main345}(a).
\end{classification}

For $m\notin\mathbb Z$, Theorem~\ref{thm:frac-final} states the classification in the original steps and shifts. It covers the nonintegral ratios in Mizuno's search \cite[Section~4]{Miz}. Appendix~\ref{sec:fractional} counts embeddings at $7$ in both orientations and bounds primitive exponents without assuming $m$ integral.

\newpage
\hypersetup{bookmarksdepth=2}
\subsection*{Fields of the distinguished point}
\hypersetup{bookmarksdepth=1}
The equal-step case is arithmetically exceptional. Degree four occurs only at
$m=1$, and degree three precisely at $m=1,2,3$. Unequal steps add just
one field, $\Q(\zeta_9)^+$ at $m=3$.

\begin{fieldcorollary}
Let $d_1\le d_2$ be positive integers and put $m=d_2/d_1$.
For modular data satisfying the rationality and positivity conditions
of \eqref{eq:sum}, now allowing $m=1$, exactly six fields $K=\Q(x,y)$
occur. The table gives all fields at each ratio, grouped by degree.
Here $\rho=(\sqrt5-1)/2$ and $\Q(\zeta_n)^+=\Q(\zeta_n+\zeta_n^{-1})$
for a primitive $n$th root of unity $\zeta_n$.
\begin{center}
\normalfont
\renewcommand{\arraystretch}{1.24}
\setlength{\tabcolsep}{3pt}
\smallskip
\begin{tabular*}{\linewidth}{@{\extracolsep{\fill}}cccccc@{}}
\toprule
Ratio $m$ & Degree $1$ & Degree $2$ & Degree $3$ & Degree $4$ & $\max[K:\Q]$\\
\midrule
$1$ & $\Q$ & $\Q(\sqrt2),\ \Q(\sqrt5)$ & $\Q(\zeta_7)^+$ & $\Q(\sqrt{\rho})$ & $4$\\
\midrule
$2$ & $\Q$ & $\Q(\sqrt5)$ & $\Q(\zeta_7)^+$ & --- & $3$\\
$3$ & $\Q$ & $\Q(\sqrt5)$ & $\Q(\zeta_9)^+$ & --- & $3$\\
$4$ & $\Q$ & $\Q(\sqrt2),\ \Q(\sqrt5)$ & --- & --- & $2$\\
Other $m>1$ & $\Q$ & $\Q(\sqrt5)$ & --- & --- & $2$\\
\bottomrule
\end{tabular*}
\end{center}
\end{fieldcorollary}
\begin{proof}
The rank-one exponents $1,2,\tfrac12$ give the coordinates
$\tfrac12,\rho,\rho^2$, respectively. Thus the products give exactly
$\Q$ and $\Q(\sqrt5)$ at every ratio. At $m=2$ the two additional
diagonal data have point $(\tfrac12,\tfrac12)$. The only further field in
Table~\ref{n60:tab:77} is $\Q(\zeta_7)^+$, from $M_2$ and $M_6$.
Tables~\ref{tab:m3} and~\ref{tab:m4} add $\Q(\zeta_9)^+$ at $m=3$
and $\Q(\sqrt2)$ at $m=4$. The main theorem rules out further fields for $m>1$.
The two cubic fields are distinct since
$\Q(\zeta_7)\cap\Q(\zeta_9)=\Q$ by $\varphi(63)=\varphi(7)\varphi(9)$.

For $m=1$ normalize the common step to one. By
\cite[Table~1 and Theorems~1.1, 32.1, 34.3 and~35.1]{HB}, the only
additional fields in degrees at most three are $\Q(\sqrt2)$ from
$Z_2,Z_3$ and $\Q(\zeta_7)^+$ from $Z_6$ through $Z_9$.
The quartic matrices are $Z_4=\sm4111$ and $Z_5=Z_4^{-1}$, up to exchange.
Put $u=\sqrt{\rho}$ and $v=1/(1+u)$. Then
\[
 u^4+u^2=1,\qquad 1-u=u^4v,\qquad 1-v=uv.
\]
The points $(u,v)$ and $(1-u,1-v)$ both generate $\Q(u)$. Its degree
is four since $\rho$ has norm $-1$ in $\Q(\sqrt5)$ and cannot be a square there.
\end{proof}

\paragraph{Why the quartic points force equal steps.}
If $u^av^b=1$ with $a,b\in\Z$, comparing absolute values under the
involution $u\mapsto-u$ over $\Q(\sqrt5)$ gives
$((1+u)/(1-u))^b=1$. Thus $b=a=0$. The complementary pair $(u^4v,uv)$
is also multiplicatively independent since $\det Z_4=3$.
At either point the rational exponents in \textup{(N)} are therefore unique.
The off-diagonal entries $\beta$ and $m\beta$ are equal and nonzero,
forcing $m=1$. The main theorem excludes all other quartic possibilities
for unequal steps.

\paragraph{The effect on the finite arithmetic.}
Both proofs count embeddings at $7$. For equal steps the bound
of four is sharp \cite[Corollary~1.2]{HB}. In the quartic nonunit case
alone, the sieve in \cite[Theorem~35.13]{HB} reduces $188{,}002$ exponent
triples to eight requiring exact factorization. The quartic unit argument
treats the signatures $(4,0)$ and $(2,1)$ separately \cite[Section~35]{HB}.
For unequal steps the bound of three removes this entire quartic analysis.
The classification then lowers the maximum to two for $m>1$ outside $\{2,3\}$.

\pagebreak[3]
\subsection*{The degree bound and the classification for integral ratios}
For integral $m$ the proof separates the arithmetic classification in small degree
from the local bounds that force this degree. Theorem~\ref{thm:bounded-new}
settles the first part uniformly. For the second, the following table
gives the final steps of the proof. The restrictions on intermediate
results below specify where each argument is used.
\[
\begin{array}{ll}
\text{range}&\text{degree bound or classification}\\\hline
m\equiv2,3,4,5\pmod7 & \text{Theorem~\ref{thm:deg}}\\
m\equiv1,6\pmod7 & \text{Theorem~\ref{thm:all-prime}}\\
7\mid m,\ \text{four units above seven}
 & \text{Theorem~\ref{thm:all-units}}\\
7\mid m,\ \text{a nonunit above seven}
 & \text{Section~\ref{sec:complete-proof}}
\end{array}
\]
Here the four letters are $x,1-x,y,1-y$. The proof is assembled
in Section~\ref{sec:complete-proof}.

\begin{theorem}[degree bound]\label{thm:deg}
Let $m\ge2$ be an integer with $m\equiv2,3,4,5\pmod 7$, let $\al,\be,\ga,B,C,c\in\Q$ with $\al>0$ and $\al\ga-m\be^2>0$, and suppose that the sum $f$ of \eqref{eq:sum} is modular. Then the distinguished point satisfies $[K:\Q]\le3$.
\end{theorem}

For $m=2$ this is Corollary~12.11, with Section~\ref{note:59}; for general $m$ it is proved in Section~\ref{sec:seven}. The proof uses the uniform bound $[K:\Q]\le24$ of \cite[Theorem~1.2]{HB24}; see Section~\ref{sec:inputs}. The four residues are the ones for which the four values $m,\frac1m,-m,-\frac1m$, between which the moves of Section~\ref{note:55} pass, are exactly the residues $2,3,4,5$ modulo $7$, so that the censuses of residue classes at $7$ computed for $m=2$ apply. 

\begin{theorem}[Uniform classification in bounded degree]\label{thm:bounded-new}
For every integer $m\ge2$, the modular data in \eqref{eq:sum}
with $[K:\Q]\le3$ are precisely the following.
\[
\begin{array}{c|l|r}
m&\text{data}&\text{number}\\\hline
2&\text{Table~\ref{n60:tab:77}}&77\\
3&\text{rank-one products and Table~\ref{tab:m3}}&57\\
4&\text{rank-one products and Table~\ref{tab:m4}}&53\\
\ge5&\text{rank-one products}&49
\end{array}
\]
The products are those of Theorem~\ref{thm:main345}(a).
For every $m\ge2$ this list contains all modular data with
$\beta=0$ and all those with $x,1-x$ multiplicatively dependent,
without a degree hypothesis.
\end{theorem}

\begin{corollary}[A complete classification in four residue classes]
\label{cor:four-products}
For every $m\ge5$ with $m\equiv2,3,4,5\pmod7$, the modular data
are exactly the $49$ rank-one products.
\end{corollary}

\begin{theorem}[Additional local degree bounds]\label{thm:local-new}
Suppose the sum in \eqref{eq:sum} is modular, $m\ge2$ is an integer,
$\alpha,\beta,\gamma$ are integral at seven and
$x,1-x,y,1-y$ are units at every place above seven. Put
\[
 X=\frac{x}{1-x},\quad Y=\frac y{1-y},\quad
 D_A=(\alpha+X)(\gamma+Y)-m\beta^2.
\]
\begin{enumerate}[label=(\alph*)]
\item If $7\mid m$ and either $B,C$ are integral at seven or $D_A$
is a unit at some place above seven, then $[K:\Q]\le2$.
\item If $m\equiv\pm1\pmod7$ and $D_A$ is a unit at every
place above seven, then $[K:\Q]\le2$.
\item Suppose $m\equiv\pm1\pmod7$. For $m\equiv-1$, first apply $J_1$ of Section~9,
so that the new $m$ reduces to $1$. If the resulting matrix triple
$(\bar\alpha,\bar\beta,\bar\gamma)$ lies outside
$\{(0,1,0),(1,-1,1)\}$, then $[K:\Q]\le3$.
\end{enumerate}
\noindent In part~(c) the conclusion also holds at the two indicated triples
if $B,C$ are integral at seven. No integrality condition on $c$ is imposed.
\end{theorem}

Appendices~\ref{app:newarith}--\ref{app:newdisc} prove the classification and local bounds.

\begin{theorem}[A criterion in the original parameters]
\label{thm:every-m}
Let $m\ge2$ be an integer, and let $B,C$ be integral at seven.
Suppose the matrix is outside the five loci of Proposition~10.1.
Assume at least one of the following conditions.
\begin{enumerate}[label=(\roman*)]
 \item $49\nmid m$.
 \item $\beta$ is integral at seven.
 \item $7\mid m$, $\alpha,\gamma$ are integral at seven and
 $v_7(m)\ne-3v_7(\beta)$.
\end{enumerate}
Then the sum is modular if and only if its datum occurs in the
list of Theorem~\ref{thm:bounded-new}. In particular for every
$m\ge5$ satisfying these hypotheses modularity forces a product
of two rank-one sums. The same assertion holds on the five loci
if the four letters are units at every place above seven.
\end{theorem}

The five loci are given by the following tests on the original
matrix, where $\Delta=\alpha\gamma-m\beta^2$.
\[
\begin{aligned}
 E_1&:\quad \ker(A-I)\text{ contains a vector with both coordinates negative},\\
 E_2&:\quad \alpha=1,\ \beta\le0,\qquad
 E_3:\quad \gamma=1,\ \beta\le0,\\
 E_4&:\quad \Delta=\alpha,\ \beta>0,\qquad
 E_5:\quad \Delta=\gamma,\ \beta>0.
\end{aligned}
\]

\begin{theorem}[Unit letters for symmetrizers prime to seven]\label{thm:prime}
Let $m\ge5$ be an integer prime to seven. If $B,C$ are integral
at seven, the modular data are exactly the $49$ products.
For arbitrary rational shifts, modularity implies that
$x,1-x,y,1-y$ are units at every place above seven.
No hypothesis on the matrix denominators or the degree is required.
\end{theorem}

\begin{theorem}[Power relations]\label{thm:power}
For any integer $m\ge2$ suppose that $A$ or $A^{-1}$ equals
\[
 \begin{pmatrix}1&-1/n\\-m/n&\tau\end{pmatrix},
 \qquad 1\le n\le m,\quad n\in\mathbb Z,\quad \tau>m/n^2.
\]
For arbitrary rational shifts, modularity implies $[K:\Q]\le2$.
In particular none of these matrices occurs for $m\ge5$.
\end{theorem}

\begin{theorem}[A test on matrix entries for every symmetrizer]
\label{thm:entry-test}
Let $m\ge2$ be an integer and let $\beta,B,C$ be integral at
seven. Suppose one of the following conditions holds.
\begin{enumerate}[label=(\alph*)]
\item $\beta\ne0$ and
$\max\{v_7(\gamma),v_7(\gamma-1)\}\le v_7(\beta)$.
In particular this holds when $\gamma,\gamma-1$ are units at seven.
\item $\alpha,\alpha-1$ are units at seven, $\gamma$ is integral
at seven and $v_7(\beta)>0$.
\end{enumerate}
Then modularity is equivalent to membership in the list of
Theorem~\ref{thm:bounded-new}. Neither the degree nor a condition
at the distinguished point enters the test.
\end{theorem}

\begin{corollary}[A uniform local criterion]\label{cor:unified}
For every integer $m\ge5$, if $\alpha,\beta,\gamma$ are integral at
seven and $x,1-x,y,1-y,D_A$ are units at every place above seven,
then modularity forces the datum to be one of the $49$ products.
The vector shifts and scalar are arbitrary rational numbers.
\end{corollary}
\begin{proof}
Combine Theorems~\ref{thm:deg} and~\ref{thm:local-new} with
Theorem~\ref{thm:bounded-new}.
\end{proof}

\begin{theorem}[Classification away from multiples of seven]\label{thm:all-prime}
Let $m\ge2$ be any integer prime to seven. The modular data of
\eqref{eq:sum} are precisely those in Theorem~\ref{thm:bounded-new},
with no further hypotheses. In particular for $m\ge5$ they are
exactly the $49$ products, with arbitrary rational data allowed
in the classification problem.
\end{theorem}

\begin{theorem}[Classification with unit letters]\label{thm:all-units}
Let $7\mid m$, $m>0$, and suppose $x,1-x,y,1-y$ are units
at every place above seven. Then every modular datum is one of
the $49$ products. In particular the list is complete outside
the five loci $E_1,\ldots,E_5$ for arbitrary rational matrix
entries and shifts.
\end{theorem}

Theorem~\ref{thm:all-prime} is proved in Appendix~\ref{app:newpolar}
and Theorem~\ref{thm:all-units} in Appendix~\ref{app:newcritical}.
Appendix~\ref{app:newdisc} treats nonunit letters on the five loci.

\begin{theorem}[the case $m=2$]\label{thm:main}
Let $\al,\be,\ga,B,C,c\in\Q$ with $\al>0$ and $\al\ga-2\be^2>0$, and suppose that the sum $f$ of \eqref{eq:sum} with $m=2$ is modular. Then $[K:\Q]\le3$, and $(A,b,c)$ is one of the $77$ data of Table~\ref{n60:tab:77}: $26$ on the eight non-diagonal matrices with $d=(1,2)$ of Mizuno's table, and $51$ on nine diagonal matrices.
\end{theorem}

\begin{theorem}[the cases $m=3,4,5$]\label{thm:main345}
Let $m\in\{3,4,5\}$, let $\al,\be,\ga,B,C,c\in\Q$ with $\al>0$ and $\al\ga-m\be^2>0$, and suppose that the sum $f$ of \eqref{eq:sum} is modular. Then $[K:\Q]\le3$ and one of the following holds.
\begin{enumerate}[label=(\alph*)]
\item $\be=0$, and $f(q)=f_{\al,B,c_1}(q)\,f_{\ga,C,c_2}(q^m)$ with $c=c_1+mc_2$, where $f_{a,B,c}(q)=\sum_nq^{an^2/2+Bn+c}/(q;q)_n$ and $(a;B,c)$ is one of Zagier's seven modular rank-one data
\[
(2;0,-\tfrac1{60}),\ (2;1,\tfrac{11}{60}),\ (1;0,-\tfrac1{48}),\ (1;\pm\tfrac12,\tfrac1{24}),\ (\tfrac12;0,-\tfrac1{40}),\ (\tfrac12;\tfrac12,\tfrac1{40}).
\]
There are $49$ such data for each $m$.
\item $m=3$ and $(A,b,c)$ is one of the eight data of Table~\ref{tab:m3}, on the matrices $\sm4264$, $\sm1{-1/2}{-3/2}1$, $\sm2132$ and $\sm2{-1}{-3}2$.
\item $m=4$ and $(A,b,c)$ is one of the four data of Table~\ref{tab:m4}, on the matrices $\sm3142$ and $\sm1{-1/2}{-2}{3/2}$, with $K=\Q(\sqrt2)$.
\end{enumerate}
For $m=5$ only (a) occurs.
\end{theorem}

\begin{table}[h]\centering\small
\begin{tabular}{llll}
\toprule
$A$ & point $(x,y)$ & $K$ & shifts $(b_1,b_2;\,c)$\\
\midrule
$\sm4264$ & $(\frac34,\frac89)$ & $\Q$ & $(0,0;-\frac1{24})$\\
$\sm1{-1/2}{-3/2}1$ & $(\frac14,\frac19)$ & $\Q$ & $(0,0;-\frac18)$\\
$\sm2132$ & $(1-t,\ 0.81520\ldots)$ & $\Q(\zeta_9)^+$ & $(0,0;-\frac1{18})$, $(1,3;\frac5{18})$, $(2,3;\frac{11}{18})$\\
$\sm2{-1}{-3}2$ & $(t,\ 0.18479\ldots)$ & $\Q(\zeta_9)^+$ & $(0,0;-\frac19)$, $(1,0;\frac29)$, $(-1,3;\frac59)$\\
\bottomrule
\end{tabular}
\caption{The eight data with $m=3$ and $\be\ne0$. Here $b=(b_1,b_2)=(B,3C)$, $t=2\cos\frac{4\pi}9=0.34729\ldots$, and, in the last two rows, the second coordinates are the roots in $(0,1)$ of $z^3-6z^2+3z+1$ and of $z^3+3z^2-6z+1$ respectively. In those two rows, $x$, $1-x$, $y$, $1-y$ are units of $\Q(\zeta_9)^+=\Q(\cos\frac{2\pi}9)$.}\label{tab:m3}
\end{table}

\begin{table}[h]\centering\small
\begin{tabular}{llll}
\toprule
$A$ & point $(x,y)$ & $K$ & shifts $(b_1,b_2;\,c)$\\
\midrule
$\sm3142$ & $(\frac1{\sqrt2},\ 2\sqrt2-2)$ & $\Q(\sqrt2)$ & $(-\frac12,0;-\frac1{16})$, $(\frac32,4;\frac7{16})$\\
$\sm1{-1/2}{-2}{3/2}$ & $(1-\frac1{\sqrt2},\ 3-2\sqrt2)$ & $\Q(\sqrt2)$ & $(-\frac12,1;-\frac1{48})$, $(-\frac12,3;\frac{23}{48})$\\
\bottomrule
\end{tabular}
\caption{The four data with $m=4$ and $\be\ne0$; $b=(B,4C)$.}\label{tab:m4}
\end{table}

\begin{theorem}[modularity]\label{thm:converse}
\begin{enumerate}[label=(\alph*)]
\item Each of the $77$ data of Table~\ref{n60:tab:77} is modular. For the $51$ diagonal data and for twelve of the others this is proved in Sections~\ref{note:39} and~\ref{note:61} from the identities of Euler, of Rogers and Ramanujan, and of Rogers and Selberg; for the remaining fourteen it is a theorem of Mizuno \cite{Miz} and of Wang and Wang \cite{WW}.
\item For every $m$ the $49$ data of Theorem~\ref{thm:main345}(a) are modular. The four data of Table~\ref{tab:m4} and the two rational data of Table~\ref{tab:m3} are modular by the results of Mizuno \cite{Miz} and of Wang and Wang \cite{WW}. The remaining six data of Table~\ref{tab:m3} are modular by the identities of Xia \cite{XiaKR9} and Mizuno \cite{MizKR9}, with the normalizations proved in Theorem~\ref{thm:m3-cubic-modularity}.
\end{enumerate}
\end{theorem}

Thus a Nahm sum \eqref{eq:sum} with rational data is modular exactly when it is one of the $77$ data of Table~\ref{n60:tab:77} for $m=2$, one of the $57$ data of Theorem~\ref{thm:main345} for $m=3$, one of the $53$ data there for $m=4$, and one of the $49$ products for every $m\ge5$. Theorem~\ref{thm:main} is Theorem~16.1, part~(a) of Theorem~\ref{thm:converse} is Corollary~17.8, Theorem~\ref{thm:main345} is proved in Section~\ref{sec:shifts}, and part~(b) of Theorem~\ref{thm:converse} in Section~\ref{sec:modular}.

For $m=2$ the $77$ data comprise $49$ rank-one products, two further diagonal eta quotients and $26$ coupled data. For every $m>1$ the non-diagonal matrices occur in pairs $A$, $A^{-1}$ exchanged by the reflection $(A,x,y)\mapsto(A^{-1},1-x,1-y)$. There are eight such matrices at $m=2$, four at $m=3$ and two at $m=4$. The twelve data of Tables~\ref{tab:m3} and~\ref{tab:m4} are exactly the entries of Mizuno's table \cite[Table~1]{Miz} with $d=(1,3)$ and $d=(1,4)$, with the same shifts and scalars. Thus Mizuno's list is complete for these two symmetrizers. For $d=(1,2)$ see Section~\ref{n60:sec:conv}.

The following statement, proved in Section~\ref{sec:fourunit}, is uniform in $m$. Its proof combines Nagell's description of cubic fields with exceptional units \cite{Nag}, in the form used in the author's work on two-term Rogers dilogarithm identities over cubic fields \cite{HBS}, with an index argument that also appears there.

\begin{theorem}[four unit letters]\label{thm:4u}
Let $m\ge2$ be an integer, and let the distinguished point of a positive definite matrix \eqref{eq:sum} have $[K:\Q]=3$, be multiplicatively independent, and have $x$, $1-x$, $y$, $1-y$ all units. Then $K$ is cyclic of conductor $7$, $9$, $13$ or $19$, $m\in\{2,3,13,31\}$, and the matrix is one of ten explicit matrices (Table~\ref{tab:4u}); on these matrices, rational shifts with $\la_2=\la_3=\la_4=0$ exist only for $m=2$ and $m=3$.
\end{theorem}

Appendices~\ref{app:uniform} and~\ref{app:certificates} give the height bounds and exact norm tests for the canonical cubic points. Appendix~\ref{app:continuation} rules out rational vector shifts for all $72$ resulting nonunit cubic matrix--point pairs. Appendix~\ref{app:newarith} proves completeness of the list in degree at most three for all $m$ and treats dependent and diagonal data in arbitrary degree. Appendices~\ref{app:newunit}--\ref{app:newdisc} treat the remaining residue classes modulo seven.

Exchanging the coordinates preserves the symmetrizer when the steps are equal. For unequal steps this exchange replaces $m$ by $1/m$ after normalization. The moves of Section~\ref{note:55} lead to the four values $m,1/m,-m,-1/m$. For $m\equiv2,3,4,5\pmod7$ their residues form the same set $\{2,3,4,5\}$ as for $m=2$, and the coefficient equations through $\la_4$ suffice in these classes. The residue counts depend only on $m\bmod 7$. The lifts retain the exact value of $m$ or treat it as a $7$-adic unknown.

\subsection{Outline of the proof}
\emph{The conditions.} For a modular sum the radial asymptotic expansion of $f(e^{-\varepsilon})$ has no power corrections. Writing its formal logarithm as $\sum_j\la_j\varepsilon^j$, this gives $\la_1=c+\frac{1+m}{24}$ and $\la_j=0$ for $j\ge2$ (Section~\ref{note:59}, for every $d=(1,m)$). Here $\la_j=\Psi_j/D_A^{3j}$ is an explicit rational function of $X=x/(1-x)$, $Y=y/(1-y)$ and the data, with $D_A=(\al+X)(\ga+Y)-m\be^2$. The analytic input for these coefficient equations is Mizuno's expansion \cite[Theorem~2.1]{Miz} at $\alpha=0$. A modular sum therefore gives a \emph{real datum with a positive chart}: a parameter vector and a point satisfying (N) and $\la_1=r$, $\la_2=\la_3=\la_4=0$.

\emph{The degree bound for $m=2$.} Sections~\ref{note:49}--\ref{note:58} prove $[K:\Q]\le3$ for every real datum with a positive chart and $m=2$ (Corollary~12.11). The embeddings of $K$ into $\ov\Q_7$ are sorted by the behaviour of the four letters $x,1-x,y,1-y$ and of $D_A$:
\begin{itemize}
\item where they are all units, a fixed-lift lemma (Section~\ref{note:49}) shows that each place is unramified and determined by its residue point, and that the conditions are linear in the digits of the parameters; a census of residue classes then bounds the number of places (Section~\ref{note:50});
\item where $D_A$ vanishes modulo $7$, at zero coupling, or at poles of the shifts, local expansions bound the local length (Sections~\ref{note:51}--\ref{note:54}, with Appendix~\ref{note:10});
\item a group of moves transports the conditions between charts and reduces poles of the matrix entries to the previous cases (Section~\ref{note:55});
\item when a letter is not a unit, the datum lies on one of five explicit loci, and a canonical chart together with two global units finishes the count (Sections~\ref{note:56}--\ref{note:58}).
\end{itemize}
For $m=2$ and canonical charts with $v_7(h)\ne0$, Section~\ref{note:58} uses the uniform bound $[K:\Q]\le24$ of \cite[Theorem~1.2]{HB24}; see Section~\ref{sec:inputs}.

\emph{Degree at most three for $m=2$.} Sections~\ref{note:39}--\ref{note:41} classify the data with $[K:\Q]\le3$, following \cite{HB} with the weights $2:1$: rational points by Mih\u{a}ilescu's theorem, dependent points through the scalar table of \cite{HB}, independent quadratic points and cubic points with four unit letters by unit equations, and cubic points with a nonunit letter by a height bound using Smyth's theorem. In each case the rational shifts with $\la_2=\la_3=\la_4=0$ are then found exactly. Section~\ref{note:60} combines the two parts, and Section~\ref{note:61} proves the converse.

\emph{Other $m$} (Sections~\ref{sec:conv}--\ref{sec:modular}). The censuses at $7$ depend on the residue of $m$, while the local identities and lifts retain $m$ as an exact parameter. For $m\equiv2,3,4,5\pmod7$, the four slices are those of $m=2$. Lifting with $m$ as a seventh parameter proves the degree bound in these classes. For simple admissible roots under \textup{(H1)--(H4)}, Theorem~\ref{thm:mbound} also gives total ramification in degree three when $r$ has a pole. Rational points and the degree-at-most-three arithmetic are then treated with weights $m:1$. The four-unit criterion is Theorem~\ref{thm:4u}; the canonical nonunit forms and their height bounds are in Section~\ref{sec:nonunit}. Appendix~\ref{app:uniform} proves the square-branch and zero-shift extensions, and Appendix~\ref{app:certificates} supplies the numerical certificates.

\emph{The three other residue classes.}
When $m\equiv\pm1\pmod7$, a nonunit letter leads to a power
relation. Appendix~\ref{app:newzero} excludes it using the
Bloch--Wigner dilogarithm. With unit letters the local
calculation in Appendix~\ref{app:newunit} leaves two exceptional
matrix residues when a shift has a pole.
Appendix~\ref{app:newpolar} counts their embeddings by comparing
the determinant and the linear terms of the Gaussian expansion.
For $7\mid m$ with unit letters, normalize the matrix as in
Corollary~\ref{cor:weighted-normalization}. Then
the comparison of $v_7(m)$ and $-3v_7(\beta)$ in this chart
determines the local scaling in Appendix~\ref{app:newcritical}.
With a nonunit letter the reciprocal chart in
Appendix~\ref{app:newdisc} reduces the five loci to the signs
of a single valuation, as detailed in Section~\ref{sec:complete-proof}.

\subsection{External results}\label{sec:inputs}
\begin{itemize}
\item Mizuno's radial asymptotic expansion \cite[Theorem~2.1]{Miz}, in the case $\alpha=0$ (Section~\ref{note:59}). Only the nonvanishing of its constant is used. We also use the torsion theorem of \cite[Theorem~3.3]{Miz} in Section~\ref{sec:regulator}.
\item The degree bound $[K:\Q]\le24$ of \cite[Theorem~1.2]{HB24}, called (D24). It is proved there for the sums $\sum q^{\frac a2n^2+mbnk+\frac{md}2k^2+Bn+Ck}/\bigl((q;q)_n(q^m;q^m)_k\bigr)$ with $a,d>0$ and $ad-mb^2>0$, and every rational $m\ge1$ after normalization by \cite[Lemma~1.1]{HB24}. With $a=\al$, $b=\be$, $d=\ga$ and the shifts $B$, $mC$ this is the sum \eqref{eq:sum}, so (D24) holds for the field $K$ of any modular sum considered here. Since $K$ is not changed by the moves, it holds in every chart. It is used in Section~\ref{note:58} and its extension to general $m$ in Section~\ref{sec:seven}, through the ramification bound $e\le24$ at places above $7$. Section~\ref{sec:multiple-height} uses the bound in a height estimate. Appendices~\ref{app:newunit}--\ref{app:newdisc} use (D24) in local expansions, ramification estimates and height bounds.
\item Mih\u{a}ilescu's theorem \cite{Mih} (Sections~\ref{note:39} and~\ref{sec:deg1}) and Smyth's lower bound for the Mahler measure \cite{Sm} (Sections~\ref{note:39}, \ref{note:41} and~\ref{sec:nonunit}).
\item The lower bound of Mossinghoff, Rhin and Wu \cite[Theorem~1]{MRW} for Mahler measures in degree at most $24$ (Section~\ref{sec:e3-signed}).
\item Sections~\ref{note:39}--\ref{note:41} and~\ref{sec:deg2}--\ref{sec:nonunit} apply or adapt the scalar table of \cite[Proposition~27.1]{HB}, Lemmas~28.1, 30.1 and~33.2, Theorem~29.1, Proposition~29.3 and Section~33 of that paper to the weights $m:1$. The comparison of fields in Section~1.2 also uses the equal-step classification of \cite{HB} for the row $m=1$.
\item For the cubic points with four unit letters and general $m$ (Section~\ref{sec:fourunit}): Nagell's classification of the totally real cubic fields with an exceptional unit \cite{Nag}, in the form of \cite[Lemma~3.6]{HBS}; Okazaki's theorem on isomorphisms of simplest cubic fields \cite{Ok}, as completed by Hoshi \cite{Ho}; and Lu's one-orbit theorem for non-Galois cubic fields \cite[Theorem~1.1]{Lu}.
\item For the converse: Zagier's rank-one classification \cite{Z}, the Rogers--Ramanujan and Rogers--Selberg identities, Robins' theorem on generalised eta quotients \cite{Ro}, and the identities of Mizuno \cite{Miz} and of Wang and Wang \cite{WW} for fourteen of the non-diagonal data with $m=2$ and for the two rational data with $m=3$ and the four data with $m=4$ (with identities of Bressoud \cite{Br} and of Li and Wang \cite{LW} cited there). Section~\ref{note:61} checks numerically that these identities concern our data, with our normalisation and scalars, for $m=2$, and Section~\ref{sec:modular} compares our data with Mizuno's for $m=3,4$. For the six cubic data with $m=3$, we use Xia's Theorems~1.1 and~1.2 \cite{XiaKR9}, independently proved in Mizuno's Theorem~1.1 and Proposition~2.1 \cite{MizKR9}; Section~\ref{subsec:m3-cubic-modularity} checks the scalar normalizations exactly.
\end{itemize}

\subsection{Computations}\label{sec:comp}
The source includes the programs and their recorded output in \path{anc/}. From the source directory, \mbox{\texttt{python3 -B anc/check.py}} checks the file hashes and runs the twelve tests of Appendix~\ref{sec:fractional}, including the two local tests for Theorem~\ref{thm:dunit}. The guide \path{anc/README.md} gives separate commands for the earlier computations. The scripts \path{run_all.sh} and \path{run_all_m.sh} organize the original calculations for Sections~2--25. Appendix~\ref{app:certificates} gives certified exponent and coefficient bounds, two independent exact norm censuses, and complete rational-power tests for the canonical cubic searches. It also certifies the four-unit endpoint bounds and exceptional-unit census. The certification scripts and their recorded output are in \path{numerical_certification/}; the exact square-boundary census is in \path{square_census/}. The programs for Appendices~\ref{app:newarith}--\ref{app:newdisc} are in \path{extension/}, with the verification commands in \path{extension/README.md}.

\subsection{Conventions}
The proof for $m=2$ is developed below, with the regime table for the curve fibres in Appendix~\ref{note:10}. Statements are numbered within sections, and ``the symmetric case'' refers to \cite{HB}. The coefficients $\la_j$, the vertices $U_n$ and the moments $T_j$ are defined in Section~\ref{n59:sec:set}; the parameter vector $P=(\al,\be,\ga,m,B,C,r)$, data and admissible embeddings in Section~\ref{n49:s:1}. Sections~2 and~3 are written for every $m$, Sections~4--17 for $m=2$ and its charts, and Sections~18--25 for other $m$; the latter refer back to the statements of Sections~2--17 by number.

\section{The coefficient conditions from modularity}\label{note:59}

Nothing in this section is special to $m=2$. For every integer $m\ge1$ we derive the coefficient conditions (C) of Section~\ref{note:49} from modularity, as \cite[Lemma~3.1]{HB} does for $m=1$.
\begin{itemize}
\item \emph{Theorem~2.1.} If the sum with $d=(1,m)$ is modular, then at its distinguished point $\la_1=c+\frac{1+m}{24}$ and $\la_j=0$ for every $j\ge2$.
\item \emph{Corollary~2.4.} Its distinguished point is then a real datum (Section~\ref{note:55}) with a positive chart (Section~\ref{note:56}), with $r=c+\frac{1+m}{24}$.
\end{itemize}
The one input from outside is Mizuno's radial asymptotic expansion \cite[Theorem~2.1]{Miz}, which is cited, not reproved. What is proved here is that its formal series is the exponential of the series $\sum_j\la_j\varepsilon^j$ of Section~\ref{n59:sec:set} (Lemma~2.2), and that a modular function has no power corrections in its radial limit (Lemma~2.3).

\subsection{Setting}\label{n59:sec:set}\label{n59:s:1}
Let $m\ge1$ be an integer, $d=(1,m)$, $D=\operatorname{diag}(1,m)$,
\[
A=\sm\al\be{m\be}\ga,\qquad G=AD=\begin{pmatrix}\al&m\be\\ m\be&m\ga\end{pmatrix},\qquad b=(B,mC),
\]
with $\al,\be,\ga,B,C,c\in\Q$, and assume that $G$ is positive definite. Put $Q(n)=\frac12n^{\mathsf T}Gn+b\cdot n+c$ and, for $\tau$ in the upper half-plane $\HH$,
\[
F(\tau)=\sum_{n_1,n_2\ge0}\frac{e^{2\pi i\tau Q(n)}}{(e^{2\pi i\tau};e^{2\pi i\tau})_{n_1}\,(e^{2\pi im\tau};e^{2\pi im\tau})_{n_2}} .
\]
Since $G$ is positive definite and $|(q;q)_n|\ge(|q|;|q|)_\infty>0$, the series converges absolutely and locally uniformly, so $F$ is holomorphic on $\HH$, and $F(i\varepsilon/2\pi)=f(e^{-\varepsilon})>0$ for $\varepsilon>0$. The distinguished point is the unique $(x,y)\in(0,1)^2$ with $1-x=x^\al y^\be$, $1-y=x^{m\be}y^\ga$ \cite[Section~2]{Miz}. With $X=x/(1-x)$ and $Y=y/(1-y)$ put
\[
D_A=(\al+X)(\ga+Y)-m\be^2,\qquad H=G+\operatorname{diag}(X,mY).
\]
The vertices $U_n$, the moments $T_j$ and the coefficients $\la_j$ are defined as follows; they are computed by \path{engine.py}.
\[
\sum_{j\ge0}T_j\varepsilon^j=\mathbb E\exp\Big(\sum_{n\ge1}U_n(w)\,\varepsilon^{n/2}\Big),\qquad\sum_{j\ge1}\la_j\varepsilon^j=\log\sum_{j\ge0}T_j\varepsilon^j,
\]
where $\mathbb E$ is the expectation for the centred Gaussian vector $w$ with covariance $H^{-1}$, taken coefficient by coefficient, and
\[
U_n(w)=-\sum_{0\le j\le\frac{n+2}2}\frac{B_j}{j!}\,\frac{(-1)^k}{k!}\sum_{i=1}^2d_i^{\,j+k-1}P_{n-j}(X_i)\,w_i^k\;-\;\mathbf 1_{n=1}(Bw_1+mCw_2),\qquad k=n-2j+2,
\]
with $(X_1,X_2)=(X,Y)$, $P_0(u)=u$, $P_{n+1}(u)=u(1+u)P_n'(u)$, and $B_0=1$, $B_1=-\frac12,\dots$ the Bernoulli numbers.

\paragraph{Modularity.} As usual for Nahm's conjecture, $f$ is \emph{modular} if there are a subgroup $\Gamma\subset\mathrm{SL}_2(\Z)$ of finite index and a character $\chi\colon\Gamma\to\C^\times$ of finite order $L$ with $F(\gamma\tau)=\chi(\gamma)F(\tau)$ for $\gamma\in\Gamma$, and $F$ is meromorphic at the cusps. For $\sigma\in\mathrm{SL}_2(\Z)$ the subgroup $\sigma^{-1}\Gamma\sigma$ has finite index, so it contains $\sm1h01$ for some $h\ge1$; then $\tau\mapsto F(\sigma\tau)$ has period $N_\sigma=hL$ and is a Laurent series $\sum_na_{\sigma,n}e^{2\pi in\tau/N_\sigma}$ convergent on $\HH$. Meromorphy at the cusps means that each of these series has only finitely many $a_{\sigma,n}\ne0$ with $n<0$. The weight is $0$; the character admits sums that are modular up to roots of unity.

\paragraph{The cited theorem.} For a symmetric positive definite $N\times N$ matrix $M$ let \[\mathbf I_M[g]=\int e^{-\frac12x^{\mathsf T}Mx}g(x)\,dx\Big/\!\int e^{-\frac12x^{\mathsf T}Mx}dx\] for polynomials $g$, extended coefficient by coefficient to series in $\varepsilon^{1/2}$ with polynomial coefficients.

\medskip
\noindent\textbf{Theorem M} (\cite[Theorem~2.1]{Miz}, the case $\alpha=0$)\textbf{.} Let $A\in\Q^{N\times N}$, $b\in\Q^N$, $c\in\Q$ and $d\in\Z_{>0}^N$, with $AD$ symmetric and positive definite, $D=\operatorname{diag}(d)$. Let $z\in(0,1)^N$ solve $1-z_i=\prod_jz_j^{A_{ij}}$, and put $\widetilde A=A+\operatorname{diag}\big(z_i/(1-z_i)\big)$,
\[
\Lambda=-\sum_id_i^{-1}L(z_i),\qquad L(z)=\mathrm{Li}_2(z)+\tfrac12\log z\log(1-z)-\tfrac{\pi^2}6,
\]
\[
\psi_w(\nu,\varepsilon)=-\sum_{r\ge2}\big(B_r(-\nu)-\delta_{r,2}\nu^2\big)\,\mathrm{Li}_{2-r}(w)\,\frac{\varepsilon^{r-1}}{r!},
\]
with $B_r(u)$ the Bernoulli polynomials, $\sum_rB_r(u)t^r/r!=te^{ut}/(e^t-1)$. Then there is a constant $c_Q>0$ such that, as $\varepsilon\to0^+$,
\[
e^{-\Lambda/\varepsilon}f(e^{-\varepsilon})\sim c_Q\,\mathbf I_{\widetilde AD}\Big[\exp\Big(-x^{\mathsf T}b\,\varepsilon^{1/2}-\big(c+\tfrac{\operatorname{tr}D}{24}\big)\varepsilon+\sum_{i=1}^N\psi_{z_i}\big(x_i\varepsilon^{-1/2},\,d_i\varepsilon\big)\Big)\Big].
\]

\medskip
The average on the right is a formal series $\sum_{j\ge0}S_j\varepsilon^j$ with $S_0=1$ (Lemma~2.2(b) shows that the exponent is a series in $\varepsilon^{1/2}$ without constant term, and its odd powers average to $0$ by $x\mapsto-x$). The sign $\sim$ means that for every $J\ge0$
\[
e^{-\Lambda/\varepsilon}f(e^{-\varepsilon})=c_Q\Big(\sum_{j=0}^JS_j\varepsilon^j+O(\varepsilon^{J+1})\Big).
\]

\noindent\emph{Remarks on the citation.} (i) In \cite{Miz} the theorem is stated at every rational $\alpha$ whose denominator is prime to a strong denominator of $Q$ and to the $d_i$. At $\alpha=0$ the root of unity is $1$, the Gauss sum and the Dedekind-sum factor are $1$, the sum over residues has the single term $0$, and the statement is the display above. (ii) \cite[Remark~2.3]{Miz} attributes the case $\alpha=0$ to Kanade \cite{Kan}. (iii) Only the nonvanishing of the leading constant $c_Q$ is used below.

\subsection{The formal series}\label{n59:s:2}
\stmtgap
\noindent\textbf{Lemma 2.2.} Let $N=2$, $d=(1,m)$, and let $z=(x,y)$ be the distinguished point.
\begin{enumerate}[label=(\alph*)]
\item $\widetilde AD=H$, $\det H=mD_A$, and $D_A>0$.
\item For $i=1,2$, as formal series in $s$ with polynomial coefficients,
\[
\psi_{z_i}\big(w_i/s,\,d_is^2\big)=\sum_{n\ge1}u^{(i)}_n(w_i)\,s^n,
\]
where $u^{(i)}_n$ is the $i$-th part of the vertex of Section~\ref{n59:sec:set} without the shift:
\[
u^{(i)}_n(w)=-\sum_{0\le j\le\frac{n+2}2}\frac{B_j}{j!}\,\frac{(-1)^k}{k!}\,d_i^{\,j+k-1}P_{n-j}(X_i)\,w^k,\qquad k=n-2j+2.
\]
\item The average in Theorem~M equals $\exp\big((\la_1-c-\frac{1+m}{24})\varepsilon+\sum_{j\ge2}\la_j\varepsilon^j\big)$.
\end{enumerate}

\proofgap
\noindent\emph{Proof.} (a) $\widetilde A=A+\operatorname{diag}(X,Y)$, so $\widetilde AD=G+\operatorname{diag}(X,mY)=H$ and $\det H=m\big((\al+X)(\ga+Y)-m\be^2\big)=mD_A$. Since $G$ is positive definite and $X,mY>0$, $H$ is positive definite, so $D_A=\det H/m>0$.

(b) Write $B_r(u)=\sum_{j=0}^r\binom rjB_ju^{r-j}$. With $\nu=w/s$ and $\varepsilon=ds^2$ the term of $\psi$ indexed by $r$ is
\[
-\sum_{j=0}^r\frac{B_j}{j!}\,\frac{(-w)^{r-j}}{(r-j)!}\,d^{\,r-1}\,\mathrm{Li}_{2-r}(z)\,s^{r+j-2},
\]
with the term $j=0$ removed when $r=2$ (it is $\nu^2$, the subtracted term). Put $n=r+j-2$ and $k=r-j$. Then $k=n-2j+2$, $r-1=j+k-1$, $(-w)^{r-j}=(-1)^kw^k$, and $\mathrm{Li}_{2-r}(z)=\mathrm{Li}_{-(n-j)}(z)=P_{n-j}(Z)$ with $Z=z/(1-z)$, because $\mathrm{Li}_0(z)=z/(1-z)$ and $z\,\frac{d}{dz}=Z(1+Z)\frac d{dZ}$. The pairs $(r,j)$ with $r\ge2$, $0\le j\le r$ correspond bijectively to the pairs $(n,j)$ with $n\ge0$, $0\le j\le\frac{n+2}2$, $j\le n$; the only pair with $n=0$ is the removed pair $(2,0)$, and for $n\ge1$ the condition $j\le n$ follows from $j\le\frac{n+2}2$. For each $n$ there are finitely many terms, and comparing coefficients gives (b).

(c) Since $b=(B,mC)$ and $\operatorname{tr}D=1+m$, by (b) the exponent in Theorem~M is $\sum_{n\ge1}U_n(x)s^n-(c+\frac{1+m}{24})s^2$ with $s=\varepsilon^{1/2}$ and $U_n$ the vertices of Section~\ref{n59:sec:set}. By (a), $\mathbf I_{\widetilde AD}=\mathbf I_H$ is the expectation $\mathbb E$ for the covariance $H^{-1}$. The scalar factor comes out of the average, which is therefore $e^{-(c+\frac{1+m}{24})\varepsilon}\sum_jT_j\varepsilon^j=\exp\big(\sum_j\la_j\varepsilon^j-(c+\frac{1+m}{24})\varepsilon\big)$. \hfill$\square$
\qedgap
\subsection{Modular functions in the radial limit}\label{n59:s:3}
\stmtgap
\noindent\textbf{Lemma 2.3.} Let $F$ be holomorphic on $\HH$, not identically $0$, and modular in the sense of Section~\ref{n59:sec:set}. Then there are integers $N\ge1$ and $n_0$ and a number $a\ne0$ with
\[
F(i\varepsilon/2\pi)=a\,e^{-4\pi^2n_0/(N\varepsilon)}\big(1+O(e^{-4\pi^2/(N\varepsilon)})\big)\qquad(\varepsilon\to0^+).
\]

\proofgap
\noindent\emph{Proof.} Take $\sigma=S=\sm0{-1}10$. By Section~\ref{n59:sec:set}, $F(S\tau)=F(-1/\tau)=\sum_{n\ge n_0}a_ne^{2\pi in\tau/N}$ on $\HH$ with $N=N_S$, and $a_{n_0}\ne0$ because $F\not\equiv0$. Since $S^2=-1$ acts trivially, $F(\tau)=F(S(S\tau))$, and at $\tau=i\varepsilon/2\pi$ we have $S\tau=2\pi i/\varepsilon$, so $F(i\varepsilon/2\pi)=\sum_{n\ge n_0}a_nt^n$ with $t=e^{-4\pi^2/(N\varepsilon)}\in(0,1)$. The power series $\sum_{n\ge n_0}a_nt^{n-n_0}$ converges for $|t|<1$, so it is $a_{n_0}+O(t)$ as $t\to0$. Take $a=a_{n_0}$. \hfill$\square$
\qedgap
\subsection{The conditions}\label{n59:s:4}
\stmtgap
\noindent\textbf{Theorem 2.1.} Let $m\ge1$ be an integer and let the sum $f$ with $d=(1,m)$ and $G$ positive definite be modular. Then at the distinguished point $\la_1=c+\frac{1+m}{24}$ and $\la_j=0$ for every $j\ge2$.

\proofgap
\noindent\emph{Proof.} Write the average of Theorem~M as $\sum_{j\ge0}S_j\varepsilon^j$. By Lemma~2.2(c), $\sum_jS_j\varepsilon^j=\exp\mu(\varepsilon)$ with $\mu(\varepsilon)=(\la_1-c-\frac{1+m}{24})\varepsilon+\sum_{j\ge2}\la_j\varepsilon^j$. Since $F(i\varepsilon/2\pi)=f(e^{-\varepsilon})>0$, $F\not\equiv0$, and Lemma~2.3 and Theorem~M give, for every $J$,
\[
a\,e^{\delta/\varepsilon}\big(1+O(e^{-4\pi^2/(N\varepsilon)})\big)=c_Q\Big(1+\sum_{j=1}^JS_j\varepsilon^j+O(\varepsilon^{J+1})\Big),\qquad\delta=-\frac{4\pi^2n_0}N-\Lambda .
\]
As $\varepsilon\to0^+$ the right side tends to $c_Q\ne0$, while the left side tends to $0$ if $\delta<0$ and is unbounded if $\delta>0$. So $\delta=0$, then $a=c_Q$, and $\sum_{j=1}^JS_j\varepsilon^j=O(\varepsilon^{J+1})$ for every $J$. Dividing by $\varepsilon$ and letting $\varepsilon\to0$ gives $S_1=0$, and inductively $S_j=0$ for every $j\ge1$. So $\exp\mu=1$, that is $\mu=0$ as a formal series. \hfill$\square$
\qedgap
The proof also gives $\Lambda=-4\pi^2n_0/N$, so $\Lambda/\pi^2\in\Q$, which is where the proof of \cite[Theorem~3.3]{Miz} starts; it is not used here.

\stmtgap
\noindent\textbf{Corollary 2.4.} Let $f$ be as in Theorem~2.1, let $r=c+\frac{1+m}{24}$, $P=(\al,\be,\ga,m,B,C,r)$ and $(x,y)$ the distinguished point. Then $(P;x,y)$ is a real datum (Section~\ref{note:55}, Definition) with a positive chart, meaning that $m>0$, $\al>0$, $\ga>0$,
$\Delta=\al\ga-m\be^2>0$ and $x,y\in(0,1)$. Moreover $\Psi_j(X,Y)=0$ for every $j\ge2$.

\proofgap
\noindent\emph{Proof.} The point lies in $(0,1)^2$ and solves the Nahm equations with real powers, so it satisfies (R). By Lemma~2.2(a), $D_A>0$, so the point is an isolated solution of (N) and is algebraic (Section~\ref{note:55}, after the Definition). By Theorem~2.1, $E_1=D_A^3(\la_1-r)=0$ and $E_j=D_A^{3j}\la_j=0$ for $j=2,3,4$, which is (C), and $r\in\Q$ since $c\in\Q$. So $(P;x,y)$ is a real datum. Positive definiteness of $G$ gives $\al>0$ and $\det G=m\Delta>0$, so $\Delta>0$; then $\al\ga=\Delta+m\be^2>0$ gives $\ga>0$. \hfill$\square$
\qedgap
For $m=2$ this is the hypothesis ``a real datum with a positive chart and $m=2$'' of Sections~10--12. Corollary~2.4 also gives $\la_5=\la_6=0$, which Section~\ref{note:41} checked on its $77$ data.

\subsection{Checks}\label{n59:sec:checks}\label{n59:s:5}
\path{radial_conditions.py} (ten seconds) has four parts.
\begin{enumerate}[label=\arabic*.]
\item (exact) Lemma~2.2(b), with the Bernoulli polynomials taken from their generating function rather than from \path{engine.py}: $\mathrm{Li}_{-n}(z)=P_n(z/(1-z))$ for $n\le10$ to order $z^{30}$; for $r\le12$ the $r$-th term of $\psi$ has no negative or constant power of $s$; and for $d=1$ and $d=m$ ($m$ an indeterminate) the coefficient of $s^n$ equals the vertex of \path{engine.py} for $n\le10$, which covers $j\le5$.
\item (exact) Lemma~2.2(a) and that the covariance of \path{engine.py}, $(\ga+Y,-\be,(\al+X)/m)/D_A$, is $H^{-1}$.
\item (numerical, $50$ digits) Direct summation of $f(e^{-\varepsilon})$ at $\varepsilon=\frac1{40},\frac1{80},\frac1{160}$ for $d=(1,2)$, $A=\sm2122$, point $(\frac23,\frac34)$, and for $d=(1,3)$, $A=\sm4264$, point $(\frac34,\frac89)$ (both from Mizuno's table). With $R(\varepsilon)=\log f(e^{-\varepsilon})-\Lambda/\varepsilon-\log c_0$, $c_0=D_A^{-1/2}x^By^C((1-x)(1-y))^{-1/2}$, and $\mu_j$ the coefficients of $\mu(\varepsilon)$, with $\la_j$ exact from \path{engine.py} for $j\le6$:
\begin{itemize}
\item $b=0$, $c=-\frac1{24}$: $\mu_j=0$ exactly for $j\le6$, and $|R(\varepsilon)|<10^{-48}$ at all three $\varepsilon$, which is the working precision.
\item $B=\frac13$, $C=\frac15$, $c=0$ (not modular): at $\varepsilon=\frac1{160}$ the ratio $(R-\sum_{j\le J}\mu_j\varepsilon^j)/(\mu_{J+1}\varepsilon^{J+1})$ is $0.989$, $1.001$, $1.003$, $1.004$, $1.005$ for $J=0,\dots,4$ when $m=2$, and $1.034$, $1.003$, $1.006$, $1.008$, $1.010$ when $m=3$; the remainder after $J=6$ is $1.4\cdot10^{-19}$ and $8.1\cdot10^{-18}$, against $\varepsilon^7=3.7\cdot10^{-16}$.
\end{itemize}
\item (controls) For the second pair of data, with the sign of $c+\frac{\operatorname{tr}D}{24}$ reversed, or with the step $d_2=1$ in the second vertex (that is $\varepsilon$ in place of $m\varepsilon$), $(R-\mu_1\varepsilon)/\varepsilon^2$ at $\varepsilon=\frac1{160}$ is $-40.0$ and $6.8$ for $m=2$, $-53.3$ and $35.0$ for $m=3$, instead of $\mu_2=0.0076$ and $0.0139$. So the test detects both the scalar and the placement of $d_i$.
\end{enumerate}
Parts~3 and~4 are not part of the proof. They check our reading of Theorem~M, and the values of $\la_j$ from \path{engine.py}, against the function itself.

\subsection{What is cited}\label{n59:s:6}
Theorem~M, and the existence and uniqueness of the distinguished point \cite[Section~2]{Miz}. The rest is proved above or in Section~\ref{note:55}, and the notation is defined in Section~\ref{n59:sec:set}. For $m=1$ the same argument is \cite[Lemma~3.1]{HB}, with the Vlasenko--Zwegers expansion \cite{VZw} in place of Theorem~M.

\section{The fixed-lift lemma}\label{note:49}

This section proves the three fixed-lift statements for places above $7$ at which the four letters and the determinant $D_A$ are units, for every $7$-integral parameter vector and every value of $m$.

Places where $D_A$ or a letter is not a unit, the transport of the conditions by the moves, and the derivation of the conditions from modularity are treated in Sections~2 and~5--12.

\subsection{Setting}\label{n49:s:1}
We use the notation of Section~\ref{n59:sec:set}. The parameters are $P=(\al,\be,\ga,m,B,C,r)$, with $A=\sm\al\be{m\be}\ga$, $d=(1,m)$ and shifts $b=(B,mC)$. Put $X=x/(1-x)$, $Y=y/(1-y)$ and $D_A=(\al+X)(\ga+Y)-m\be^2$. The polynomials $\Psi_j=D_A^{3j}\la_j$ are those of \path{engine.py}, and
\[
E_1=\Psi_1-r\,D_A^3,\qquad E_j=\Psi_j\quad(j=2,3,4).
\]

\paragraph{Data.} A \emph{datum} is a vector $P\in\Q^7$ with $m\ne0$ together with a point $(x,y)\in\ov\Q^{\,2}$, $x,y,1-x,1-y\ne0$, such that
\begin{itemize}
\item[(N)] the cleared Nahm equations hold up to sign: $(1-x)^N=\pm x^{N\al}y^{N\be}$ and $(1-y)^N=\pm x^{Nm\be}y^{N\ga}$, where $N\ge1$ is the least integer with $N\al,N\be,Nm\be,N\ga\in\Z$;
\item[(C)] $D_A\ne0$ and $E_1=E_2=E_3=E_4=0$ at $(X,Y)$.
\end{itemize}
Its field is $K=\Q(x,y)$. A modular sum with its distinguished point gives a datum: (N) holds, with signs $+$, because that point is a positive real solution of the Nahm equations, and (C) follows from Corollary~2.4. The signs are allowed because the moves of Section~\ref{note:55} produce them; for instance $T_1$ replaces $1-x$ by $-X$. Neither fact is used below. Since (N) and (C) are polynomial identities over $\Q$, they hold at $(\sigma x,\sigma y)$ for every embedding $\sigma$ of $K$.

\paragraph{$7$-adic notation.} On $\ov\Q_7$ the valuation is normalised by $v(7)=1$; $\mathcal O$ is its valuation ring, $\m$ the maximal ideal, and the residue field is $\ov\F_7$. For $q=7^f$, $W_q=W(\F_q)$ is the ring of integers of the unramified extension of $\Q_7$ of degree $f$, and $W_q\langle\e_1,\dots,\e_k\rangle$ is the ring of restricted power series over $W_q$ (coefficients tending to $0$), with the Gauss norm. The logarithm $\log\colon\mathcal O^\times\to\ov\Q_7$ is the $7$-adic logarithm; it is a homomorphism, it kills roots of unity, and $\log(W_q^\times)\subset7W_q$. A vector is primitive if not all its entries lie in $7\Z_7$.

\paragraph{Admissible embeddings.} Let $P$ be $7$-integral. An embedding $\sigma\colon K\to\ov\Q_7$ is \emph{admissible} if $\sigma x$, $1-\sigma x$, $\sigma y$, $1-\sigma y$ and $D_A(\sigma X,\sigma Y)$ are units. Its \emph{residue point} is $\bar z_\sigma=(\sigma X\bmod\m,\ \sigma Y\bmod\m)\in\ov\F_7^{\,2}$; it satisfies $\bar X(1+\bar X)\bar Y(1+\bar Y)\bar D_A\ne0$. For a $7$-integral $P$ the integer $N$ in (N) is prime to $7$.

\subsection{Statements}\label{n49:s:2}
\stmtgap
\noindent\textbf{Lemma 3.1} (integrality)\textbf{.} The polynomials $\Psi_1,\dots,\Psi_4$ lie in $\Z_{(7)}[\al,\be,\ga,m,\allowbreak B,C,X,Y]$; the only primes in the denominators of their coefficients are $2$, $3$ and $5$. Hence $E_1,\dots,E_4\in\Z_{(7)}[\al,\be,\ga,m,\allowbreak B,C,r,X,Y]$.

\stmtgap
\noindent\textbf{Lemma 3.2} (one unramified place per residue point)\textbf{.} Let $(P;x,y)$ be a datum with $P$ $7$-integral, and $\sigma$ an admissible embedding with residue point $\bar z$. Put $\F=\F_7(\bar z)$ and $W=W(\F)$. Then $\sigma x,\sigma y\in W$; the place of $K$ under $\sigma$ is unramified with residue field $\F$; and $\sigma$ is the only admissible embedding with residue point $\bar z$. If every embedding of $K$ is admissible, the residue points form a Frobenius-stable set $S$, $\sigma\mapsto\bar z_\sigma$ is a bijection from the embeddings onto $S$, and $[K:\Q]=|S|$, the sum of the degrees $[\F_7(\bar z):\F_7]$ over the Frobenius orbits.

\stmtgap
\noindent\textbf{Lemma 3.3} (the logarithmic lift)\textbf{.} Let $q=7^f$, $P\in\Z_7^7$, and $\bar z=(\bar X,\bar Y)\in\F_q^2$ with $\bar X(1+\bar X)\bar Y(1+\bar Y)\bar D_A(\bar P;\bar z)\ne0$.
\begin{enumerate}[label=(\alph*)]
\item There is exactly one $(x,y)\in W_q^2$ with residues $\bar x=\bar X/(1+\bar X)$, $\bar y=\bar Y/(1+\bar Y)$ and
\[
\log(1-x)=\al\log x+\be\log y,\qquad \log(1-y)=m\be\log x+\ga\log y. \tag{LN}
\]
Write $z(P)=(X,Y)$ for it, in the coordinates $X=x/(1-x)$, $Y=y/(1-y)$.
\item Fix $P_0\in\Z_7^7$ with residue $\bar P$. There is $w\in W_q\langle\e_1,\dots,\e_7\rangle^2$ with $z(P_0+7\e)=z(P_0)+49\,w(\e)$ for all $\e\in\Z_7^7$. In particular, if $P'\equiv P\pmod{7^n}$ with $n\ge1$, then $z(P')\equiv z(P)\pmod{7^{n+1}}$; and $z(P)\bmod49$ depends only on $\bar P$.
\item If $(P;x,y)$ is a datum and $\sigma$ an admissible embedding with residue point $\bar z\in\F_q^2$, then $(\sigma X,\sigma Y)=z(P)$.
\end{enumerate}

\stmtgap
\noindent\textbf{Theorem 3.4} (fixed-lift lemma)\textbf{.} Let $\bar P\in\F_7^7$ and let $S$ be a finite set of points $\bar z\in\ov\F_7^{\,2}$ with $\bar X(1+\bar X)\bar Y(1+\bar Y)\bar D_A(\bar P;\bar z)\ne0$. For $P\in\Z_7^7$ with residue $\bar P$ put
\[
F_S(P)=\bigl(E_j(P;z(P))\bigr)_{\bar z\in S,\ 1\le j\le4}\ \in\ \prod_{\bar z\in S}W(\F_7(\bar z))^4,
\]
with $z(P)$ the lift of $\bar z$ from Lemma~3.3 and let $\bar J_S\colon\F_7^7\to\prod_{\bar z\in S}\F_7(\bar z)^4$ be the linear map with entries $(\partial\bar E_j/\partial P_k)(\bar P;\bar z)$: the derivatives of the reduced polynomials in the seven parameters, the point held fixed. If $P$ and $P'$ have residue $\bar P$ and $P'\equiv P\pmod{7^n}$ with $n\ge1$, then
\[
F_S(P')\equiv F_S(P)+J\,(P'-P)\pmod{7^{n+1}}
\]
for every lift $J$ of $\bar J_S$. In particular $F_S\bmod7$ is constant on the class, equal to $\bigl(\bar E_j(\bar P;\bar z)\bigr)$, and $F_S\bmod7^{n+1}$ depends only on $P\bmod7^{n+1}$.

\medskip
By Lemma~3.3(b) the first-digit system can be written down at the lift of $\bar z$ modulo $49$, which is the same for the whole class; this is the ``fixed first lift''. Theorem~3.4 says that the same matrix then serves at every depth.

\stmtgap
\noindent\textbf{Corollary 3.5} (the lifting)\textbf{.} Let $(P_*;x,y)$ be a datum with $P_*$ $7$-integral and residue $\bar P$, and let $S$ be a set of residue points of admissible embeddings of it. Then $F_S(P_*)=0$. Consequently:
\begin{enumerate}[label=(\alph*)]
\item For $n\ge0$ let $\mathcal T_n$ be the set of classes $c$ modulo $7^{n+1}$ with residue $\bar P$ on which $F_S\equiv0\pmod{7^{n+1}}$. The class of $P_*$ lies in every $\mathcal T_n$. The classes of $\mathcal T_{n+1}$ inside $c\in\mathcal T_n$ are those of $P_c+7^{n+1}d$, $d\in\F_7^7$, with
\[
\bar J_S\,d=-\bigl(F_S(P_c)/7^{n+1}\bmod 7\bigr),
\]
where $P_c$ represents $c$. The matrix does not depend on $n$ or $c$. If some $\mathcal T_n$ is empty, no datum has residue $\bar P$ and residue points containing $S$.
\item If $\bar J_S$ is injective, $P_*$ is the only zero of $F_S$ with residue $\bar P$. So at most one datum has residue $\bar P$ and residue points containing $S$, up to conjugating the point, and its digits are those of the single element of each $\mathcal T_n$.
\item If some of the seven parameters are held fixed (for example $m$), (a) and (b) hold for the others, with the corresponding columns of $\bar J_S$ deleted.
\item Suppose $\bar J_S$ is not injective, and choose $\Z_7$-bases of the rings $W(\F_7(\bar z))$. If the Jacobian matrix $\partial F_S/\partial P$ at $P_*$, a matrix over $\Z_7$, has a $7\times7$ minor of valuation $\delta$, then every zero $P\ne P_*$ of $F_S$ with residue $\bar P$ satisfies $v(P-P_*)\le\delta$.
\end{enumerate}

\stmtgap
\noindent\textbf{Corollary 3.6} (census and norms)\textbf{.} In Corollary~3.5, each $\bar z\in S$ is a common zero of $\bar E_1,\dots,\bar E_4$ at $\bar P$ off $X(1+X)Y(1+Y)D_A=0$. If all embeddings of $K$ are admissible, $S$ is the set of all their residue points, and the four letters are units of $\mathcal O_K$, then $\prod_{\bar z\in S}\bar u=\pm1$ for $u=X,\,1+X,\,Y,\,1+Y$, the product running over the geometric points.

\subsection{Proofs}\label{n49:s:3}
\proofgap
\noindent\emph{Proof of Lemma~3.1.} With all eight quantities indeterminate, \path{engine.compute_t} gives the polynomials $t_j=D_A^{3j}T_j$, $j\le4$, where $\sum_jT_j\e^j$ is the Gaussian expectation defined in Section~\ref{n59:sec:set} and $\sum_j\la_j\e^j=\log\sum_jT_j\e^j$. Their coefficients have only $2$, $3$, $5$ in the denominators ($272$, $8{,}841$, $99{,}456$ and $622{,}232$ terms; part~1 of \path{fixed_lift.py}). Since $\Psi_1=t_1$, $\Psi_2=t_2-\tfrac12t_1^2$, $\Psi_3=t_3-t_1t_2+\tfrac13t_1^3$ and $\Psi_4=t_4-t_1t_3-\tfrac12t_2^2+t_1^2t_2-\tfrac14t_1^4$, the same holds for $\Psi_1,\dots,\Psi_4$. \hfill$\square$
\qedgap
\proofgap
\noindent\emph{Proof of Lemma~3.2.} Put $a=N\al$, $b=N\be$, $c=Nm\be$, $e=N\ga$, let $\epsilon_1,\epsilon_2\in\{\pm1\}$ be the signs in (N), and
\[
G_1=\epsilon_1(1-x)^Nx^{-a}y^{-b}-1,\qquad G_2=\epsilon_2(1-y)^Nx^{-c}y^{-e}-1,
\]
Laurent polynomials with integer coefficients, regular where $x$ and $y$ are units. At a common zero,
\[
x\frac{\partial G_1}{\partial x}=-N(X+\al),\quad y\frac{\partial G_1}{\partial y}=-N\be,\quad x\frac{\partial G_2}{\partial x}=-Nm\be,\quad y\frac{\partial G_2}{\partial y}=-N(Y+\ga),
\]
so the Jacobian determinant is $N^2D_A/(xy)$. Let $E\subset\ov\Q_7$ be a finite extension of $\Q_7$ containing $W$, $\sigma x$ and $\sigma y$, with valuation ring $\mathcal O_E$.

\emph{Uniqueness.} Let $w,w'\in\mathcal O_E^2$ be common zeros of $G_1,G_2$ with the same residue, which has unit coordinates and $\bar D_A\ne0$. Suppose $\delta=w'-w\ne0$ and let $v(\delta)>0$ be the least valuation of its entries. Taylor expansion at $w$ gives $0=G(w')-G(w)=\mathrm{Jac}(w)\,\delta+\rho$, where every term of $\rho$ has a coefficient in $\mathcal O_E$ (the coordinates of $w$ are units) and at least two factors from $\delta$; so $v(\rho)\ge2v(\delta)$. But $\mathrm{Jac}(w)\in\mathrm{GL}_2(\mathcal O_E)$, because $N$ is prime to $7$ and $D_A(w)$ is a unit; hence $v(\mathrm{Jac}(w)\delta)=v(\delta)<2v(\delta)$, a contradiction.

\emph{Existence in $W$.} Let $\tilde w\in W^2$ be any lift of the residue of $(\sigma x,\sigma y)$. Then $G(\tilde w)\in W^2$ reduces to $G(\sigma x,\sigma y)\bmod\m=0$, so $G(\tilde w)\in7W^2$, and $\mathrm{Jac}(\tilde w)$ is invertible over $W$. Newton's method converges in $W^2$ to a common zero $w\equiv\tilde w\pmod7$.

By uniqueness $(\sigma x,\sigma y)=w\in W^2$. So the completion $\Q_7(\sigma x,\sigma y)$ lies in the unramified field $W[1/7]$; its residue field lies in $\F$ and contains $\bar z$, so it is $\F$. If $\sigma'$ is admissible with the same residue point, uniqueness in a field containing both images gives $(\sigma'x,\sigma'y)=(\sigma x,\sigma y)$, hence $\sigma'=\sigma$ because $K=\Q(x,y)$. If all embeddings are admissible, composing with an automorphism of $\ov\Q_7$ that induces the Frobenius on $\ov\F_7$ shows that $S$ is Frobenius-stable, and $\sigma\mapsto\bar z_\sigma$ is injective with image $S$. \hfill$\square$
\qedgap
\proofgap
\noindent\emph{Proof of Lemma~3.3.} Put
\[
\ell(t)=\sum_{k\ge1}(-1)^{k+1}\frac{7^{k-1}}{k}\,t^k .
\]
Since $k-1-v_7(k)\ge0$, with equality only for $k=1$, and tends to infinity, $\ell\in\Z_7\langle t\rangle$ and $\ell(t)\equiv t\pmod{7}$. For a unit $a\in W_q$ and $b\in W_q$, $\log(a+7b)=\log a+7\,\ell(b/a)$.

(a) Let $(\tilde x,\tilde y)\in W_q^2$ be any lift of $(\bar x,\bar y)$; the four letters are units. Every solution with these residues has the form $(\tilde x+7u_1,\tilde y+7u_2)$ with $u\in W_q^2$. Let $\Lambda(u)\in W_q^2$ be $\frac17$ times the differences of the two sides of (LN) at this point. By the identity for $\log(a+7b)$,
\[
\Lambda(u)=c+Mu+7\,R(u),\qquad M=-\begin{pmatrix}\frac1{1-\tilde x}+\frac\al{\tilde x}&\frac\be{\tilde y}\\[2pt]\frac{m\be}{\tilde x}&\frac1{1-\tilde y}+\frac\ga{\tilde y}\end{pmatrix},
\]
with $c\in W_q^2$ (because $\log(W_q^\times)\subset7W_q$) and $R\in W_q\langle u_1,u_2\rangle^2$. Since $\frac1{1-x}+\frac\al x=\frac{X+\al}x$, $\det M=D_A(\tilde X,\tilde Y)/(\tilde x\tilde y)$, a unit. The map $\Phi(u)=u-M^{-1}\Lambda(u)=-M^{-1}c-7M^{-1}R(u)$ sends $W_q^2$ to itself and satisfies $|\Phi(u)-\Phi(u')|\le|7|\,|u-u'|$, since $R$ has integral coefficients. Its unique fixed point is the unique zero of $\Lambda$.

(b) Let $z_0=(x_0,y_0)$ be the solution of (a) at $P_0=(\al_0,\dots)$, and take it as the base point, with $P=P_0+7\e$. Then $\al=\al_0+7\e_\al$, and so on, and $m\be=m_0\be_0+7(m_0\e_\be+\be_0\e_m)+49\e_m\e_\be$. With $\Lambda(u;\e)$ defined as in (a), the constant term at $u=0$ is
\[
\Lambda(0;\e)=-\bigl(\e_\al\log x_0+\e_\be\log y_0,\ (m_0\e_\be+\be_0\e_m+7\e_m\e_\be)\log x_0+\e_\ga\log y_0\bigr)\in 7\,W_q\langle\e\rangle^2,
\]
because (LN) holds at $(z_0;P_0)$ and $\log x_0,\log y_0\in7W_q$. The terms in $u$ are $M_0u$, with $M_0$ the matrix of (a) at $(z_0;P_0)$, plus $7$ times a restricted power series; the parts proportional to $\e$ carry a factor $7$. So $\Lambda(u;\e)=M_0u+7R(u;\e)$ with $R\in W_q\langle u,\e\rangle^2$. On the closed unit ball of the Banach space $W_q\langle\e\rangle^2$ the map $u\mapsto-7M_0^{-1}R(u;\e)$ is a contraction with factor $|7|$: composing restricted power series with integral restricted power series gives restricted power series, and $|R(u;\e)-R(u';\e)|\le|u-u'|$ in the Gauss norm. Its fixed point $u(\e)$ lies in $7W_q\langle\e\rangle^2$. Evaluation at $\e_0\in\Z_7^7$ is a continuous ring homomorphism, so $\Lambda(u(\e_0);\e_0)=0$, and by (a) the solution at $P_0+7\e_0$ is $z_0+7u(\e_0)$. Writing $u=7w'$ gives the statement in the coordinates $x,y$. It passes to $X,Y$: if $x=x_0+49s$ with $s\in W_q\langle\e\rangle$, then
\[
X-X_0=\frac{49s}{(1-x_0)(1-x_0-49s)},
\]
and $1/(1-x_0-49s)$ is a geometric series in $W_q\langle\e\rangle$. For the congruence take $P_0=P$ and $\e=(P'-P)/7\in7^{n-1}\Z_7^7$; a restricted power series $g$ with integral coefficients satisfies $|g(\e)-g(0)|\le|\e|$, so $z(P')-z(P)=49(w(\e)-w(0))\in7^{n+1}W_q^2$.

(c) By Lemma~3.2, $\sigma x,\sigma y\in W(\F_7(\bar z))\subset W_q$. Taking logarithms in (N), which removes the signs, and dividing by $N$ shows that $(\sigma x,\sigma y)$ satisfies (LN). By (a) it is the solution there. \hfill$\square$
\qedgap
\proofgap
\noindent\emph{Proof of Theorem~3.4.} Fix $\bar z\in S$, write $W=W(\F_7(\bar z))$, and let $P_0$ have residue $\bar P$, with $z_0=z(P_0)=(X_0,Y_0)$. By Lemma~3.3(b), $z(P_0+7\e)=z_0+49\,w(\e)$ with $w\in W\langle\e\rangle^2$. By Lemma~3.1, $E_j$ is a polynomial with $7$-integral coefficients in $(P,X,Y)$, so are its Taylor coefficients $\frac1{\kappa!}\partial^\kappa E_j$. Expanding at $(P_0;z_0)$ with increments $(7\e;\,49w(\e))$,
\[
E_j\bigl(P_0+7\e;\,z(P_0+7\e)\bigr)=E_j(P_0;z_0)+7\sum_{k=1}^7\frac{\partial E_j}{\partial P_k}(P_0;z_0)\,\e_k+49\,R_j(\e),\qquad R_j\in W\langle\e\rangle,\ R_j(0)=0, \tag{$*$}
\]
because every other term contains $49w$ or at least two factors $7\e$. Now take $P_0=P$ and $\e=(P'-P)/7\in7^{n-1}\Z_7^7$. Then $49R_j(\e)\in7^{n+1}W$, since $|R_j(\e)|\le|\e|$. And $(\partial E_j/\partial P_k)(P;z(P))$ reduces to $(\partial\bar E_j/\partial P_k)(\bar P;\bar z)$, because $P$ and $z(P)$ reduce to $\bar P$ and $\bar z$; as $P'-P\in7^n\Z_7^7$, the linear term is congruent to $J(P'-P)$ modulo $7^{n+1}$. The last two statements are the cases $n=1$ and $n+1$. \hfill$\square$
\qedgap
\proofgap
\noindent\emph{Proof of Corollary~3.5.} For $\bar z\in S$ let $\sigma$ be an admissible embedding with that residue point. By Lemma~3.3(c), $(\sigma X,\sigma Y)=z(P_*)$, and (C) at $\sigma$ gives $E_j(P_*;z(P_*))=0$. So $F_S(P_*)=0$.

(a) The class of $P_*$ modulo $7^{n+1}$ is in $\mathcal T_n$ because $F_S(P_*)=0$. For $c\in\mathcal T_n$ and $P'=P_c+7^{n+1}d$, Theorem~3.4 at depth $n+1$ gives $F_S(P')\equiv F_S(P_c)+7^{n+1}Jd\pmod{7^{n+2}}$, and $F_S(P_c)\equiv0\pmod{7^{n+1}}$; this is the displayed system. If $\mathcal T_n=\emptyset$ the class of $P_*$ cannot exist.

(b) Let $P\ne P_*$ be a zero with residue $\bar P$, $n=v(P-P_*)\ge1$ and $h=(P-P_*)/7^n$, a primitive vector. By Theorem~3.4, $0=F_S(P)-F_S(P_*)\equiv7^nJh\pmod{7^{n+1}}$, so $\bar J_S\bar h=0$ with $\bar h\ne0$, against injectivity. A second datum with residue $\bar P$ and residue points containing $S$ has, by the first statement, a parameter vector that is a zero of $F_S$, hence equal to $P_*$; and its point at an admissible embedding over $\bar z\in S$ is $z(P_*)$ by Lemma~3.3(c), which determines the point up to conjugation.

(c) The proofs of Theorem~3.4 and of (a), (b) apply verbatim to the restriction of $F_S$ to the parameters that vary.

(d) By $(*)$ with $P_0=P_*$, $F_S(P_*+7\e)=7J_*\e+49R(\e)$, with $J_*$ the parameter derivative of $E$ at $(P_*;z(P_*))$ and $R(0)=0$. The Jacobian of $F_S$ at $P_*$ is $A=J_*+7\nabla R(0)$, and $R(\e)-\nabla R(0)\e$ is a restricted power series with integral coefficients and no terms of degree below two, so its absolute value is at most $|\e|^2$ on $\Z_7^7$. Let $P\ne P_*$ be a zero, $n=v(P-P_*)$, $h$ as in (b), $\e=7^{n-1}h$. Then $0=F_S(P)=7^nAh+\rho$ with $v(\rho)\ge2+2(n-1)=2n$, so $Ah\equiv0\pmod{7^n}$. If $A_I$ is the $7\times7$ submatrix of valuation $\delta$, then $\det(A_I)\,h=\mathrm{adj}(A_I)A_Ih\equiv0\pmod{7^n}$; as $h$ is primitive, $n\le\delta$. \hfill$\square$
\qedgap
\proofgap
\noindent\emph{Proof of Corollary~3.6.} Reduce $E_j(P_*;\sigma X,\sigma Y)=0$ modulo $\m$, using Lemma~3.1. If $u\in\mathcal O_K^\times$, then $N_{K/\Q}(u)=\prod_\sigma\sigma u=\pm1$, and modulo $\m$ the product is $\prod_{\bar z\in S}\bar u$ by the bijection of Lemma~3.2. The letters $x,1-x,y,1-y$ are units exactly when $X,1+X,Y,1+Y$ are, since $x=X/(1+X)$ and $1-x=1/(1+X)$. \hfill$\square$
\qedgap
\subsection{Applications of the fixed-lift lemma}\label{n49:sec:uses}\label{n49:s:4}
\begin{center}
\small
\begin{tabular}{L{0.36\textwidth}L{0.56\textwidth}}\toprule
application&result\\\midrule
census at a determinant-unit point: one unramified place per residue point, degree $=$ sum of residue degrees&Lemma~3.2 and Corollary~3.6\\
first-digit refinement at the fixed lift (\path{refine49.py})&Lemma~3.3(b) and Theorem~3.4 with $n=1$\\
lifting at every depth, rank $7$ gives at most one datum (\path{hensel.py})&Corollary~3.5(a), (b)\\
lift with $m$ held fixed&Corollary~3.5(c)\\
lift of a point under the exchange&uniqueness in Lemma~3.3(a)\\
rank-six product fibres & Corollary~3.5(c) with the actual weight fixed in Theorem~\ref{thm:dunit}.\\
$7$-integrality of $\Psi_1,\dots,\Psi_4$ with all parameters indeterminate&Lemma~3.1\\\bottomrule
\end{tabular}
\end{center}
The code computes exactly the objects of the lemma. \path{refine49.nahm_lift} solves the linearisation of (LN) modulo $49$ at the Teichm\"uller lift, whose matrix and right side involve only the residues of $\al,\be,\ga,m$, as Lemma~3.3(b) predicts. \path{refine49.equations} takes the parameter derivatives as finite differences $(E(P+7e_k)-E(P))/7$, which agree with $\partial E/\partial P_k$ modulo $7$ because $E$ is a $7$-integral polynomial; it evaluates them at the residue point and the constant column at the lift modulo $49$. \path{hensel.lift_fibre} reuses this matrix at every depth and recomputes the constant column from the Nahm point modulo $7^{n+1}$, which \path{hensel.nahm_lift} obtains from the principal-unit form of (LN). The rank is taken over $\F_7$ after expanding each $\F_q$-valued equation in a basis, as Corollary~3.5 requires, since the unknown digits lie in $\F_7$.

\subsection{Checks}\label{n49:sec:checks}\label{n49:s:5}
\path{fixed_lift.py} (about two and a half minutes; \texttt{-{}-quick} skips part~1 and runs $12$ tests). It imports \path{engine.py}, \path{hensel.py} and \path{refine49.py}.
\begin{itemize}
\item \emph{Part 1} is the proof of Lemma~3.1. It also reports $\Psi_1,\Psi_2,\Psi_3$ directly ($272$, $6{,}611$, $73{,}703$ terms, denominators with $2,3$ and $2,3,5$).
\item \emph{Part 2.} The lift of Lemma~3.3(a) computed by a second method: Newton's method on (LN) itself, with the $7$-adic logarithm summed as a series with guard digits, in Galois-ring arithmetic written for this script. It agrees modulo $7^7$ with \path{hensel.nahm_lift}, which uses principal-unit powers and no logarithm, in $45$ tests over $\F_7$, $\F_{49}$ and $\F_{343}$. The tests use random classes with any unit $m$, random residue points with unit letters and unit $D_A$ (not census points: Lemma~3.3 and Theorem~3.4 do not need them), and random lifts of the parameters.
\item \emph{Part 3.} Lemma~3.3(b): for $n=1,\dots,4$ and a random $P'\equiv P\pmod{7^n}$, $z(P')\equiv z(P)\pmod{7^{n+1}}$, in all $180$ cases. In $172$ of them the difference is not $0$ modulo $7^{n+2}$, so the congruence is the sharp one.
\item \emph{Part 4.} Theorem~3.4 in the same $180$ cases, with $\bar J_S$ computed by exact differentiation, one parameter indeterminate at a time; and $\bar J_S$ against the finite-difference rows of \path{refine49.equations}, which agree in all $45$ tests. The linear term $J(P'-P)$ is nonzero modulo $7^{n+1}$ in $683$ of the $720$ equations. As a control, leaving out the $m$-column of $\bar J_S$ breaks the congruence in all $567$ cases where that column and the $m$-digit are nonzero.
\end{itemize}

The computations use \path{fixed_lift.py}.

\section{\texorpdfstring{Places above $7$ where the determinant is a unit}{Places above 7 where the determinant is a unit}}\label{note:50}

This section proves the determinant-unit degree bound for $d=(1,2)$, using the fixed-lift lemma of Section~\ref{note:49} with $m$ held exact.
\begin{itemize}
\item \emph{Theorem~4.1.} Let $m$ be one of $2,\ \tfrac12,\ -2,\ -\tfrac12$, the values that $m=2$ takes in the charts of the moves. Let a datum have $7$-integral matrix entries, shifts and scalar, let every embedding of its field be admissible (the four letters and $D_A$ are units at every place above $7$), and let its residue fibre be finite. Then $[K:\Q]\le2$, and $K=\Q(\sqrt5)$ if the degree is $2$. No hypothesis on global units is used. On coupled residues the fibre is always finite.
\item \emph{How.} By Section~\ref{note:49} the residue points of the embeddings are census points, one for each embedding. With $m$ exact the fixed-lift system of Theorem~3.4 has six unknowns. Every set of census points of total degree at least two either dies at the first or second digit, which excludes it, or carries a unique $7$-adic zero; in the second case the zero is rational and is verified exactly in its field (Lemma~4.2). Every surviving set of degree three or more is excluded because the verified points over it are not Galois conjugate.
\item \emph{What changes with $m$ exact.} Theorem~\ref{thm:dunit} varies all seven digits when testing the larger sets. For the product comparisons it fixes the weight and deletes that column. With $m$ exact in the present four charts no surviving set is rank-deficient.
\item \emph{The degree-two data.} The surviving quadratic sets are charts of eighteen orbits: Mizuno's $\sm{3/2}{1/2}11$ with its three shifts, $\sm3244$ with its two shifts, eight products of two rank-one sums, and six orbits with no positive definite chart. This agrees with the classification of degree at most two in Section~\ref{note:39}.
\end{itemize}
Places where $D_A$ or a letter is not a unit are treated in Sections~5--12, and the $28$ curve fibres of zero coupling in Section~\ref{note:52}. The lifting does not see data with field $\Q$; these have degree one.

\subsection{Setting}\label{n50:s:1}
Notation and the notion of a datum are those of Section~\ref{note:49}. In particular a datum satisfies the cleared Nahm equations up to sign, and the conditions $E_1=\Psi_1-rD_A^3=0$, $E_2=E_3=E_4=0$. For a datum with $d=(1,2)$ the moves of Section~\ref{note:55} give charts with $m\in\{2,\frac12,-2,-\frac12\}$: the inversion, the pivots and $J$ keep $m$, the exchange $S$ inverts it and $J_1,J_2$ change its sign. The residues are $2,4,5,3$ modulo $7$. All four are treated, each with its own census, so no move is used in the proofs below; the moves are used only to group the data in Section~\ref{n50:sec:data}.

\paragraph{The census.} For each residue of $m$, \path{census.py} lists for every class $(\bar\al,\bar\be,\bar\ga,\bar m;\bar B,\bar C)$ and scalar residue $\bar r$ the common zeros over $\ov\F_7$ of $\bar E_1,\dots,\bar E_4$ off $X(1+X)Y(1+Y)D_A=0$, as closed points, or reports a curve. The program reproduces the published counts of \cite{HB} at $m=1$. The method: strip from each polynomial the factors it shares with $X(1+X)Y(1+Y)D_A$; a common factor of all of them is a curve; otherwise, for each irreducible factor $\pi$ of the first one and a polynomial $Q$ prime to $\pi$, every common zero of $\pi$ and $Q$ has its $X$-coordinate among the roots of the resultant in $Y$, and its $Y$-coordinate among the roots of the gcd of the two specialisations; every candidate is then tested on all four polynomials. Each slice has $16{,}807$ classes and $117{,}649$ fibres:
\begin{center}
\begin{tabular}{lrr}\toprule
fibres&coupled ($\bar\be\ne0$)&zero coupling ($\bar\be=0$)\\\midrule
a curve&$0$&$28$\\
a single rational point&$1{,}408$&$264$\\
points of total degree at least $2$&$404$&$220$\\\bottomrule
\end{tabular}
\end{center}
These counts are the same in the four slices; the slices $\bar m=4,5$ were computed for this section.

\subsection{The theorem}\label{n50:s:2}
\stmtgap
\noindent\textbf{Theorem 4.1.} Let $m\in\{2,\frac12,-2,-\frac12\}$ and let $(P;x,y)$ be a datum with this $m$ and $\al,\be,\ga,B,C,r\in\Z_{(7)}$. Suppose every embedding of $K$ is admissible and the census fibre of $(\bar P,\bar r)$ is not a curve. Then $[K:\Q]\le2$, and if $[K:\Q]=2$ then $K=\Q(\sqrt5)$.

\stmtgap
\noindent\textbf{Lemma 4.2} (exact verification)\textbf{.} Let $S$ be a set of census points of a fibre, $Q\in\Z_{(7)}^7$ with the residue of the fibre, $\mu\in\Q[T]$ monic and $X(T),Y(T)\in\Q[T]$ such that
\begin{enumerate}[label=(\alph*)]
\item $\mu$, $X(T)$, $Y(T)$ have $7$-integral coefficients, $\deg\mu=|S|$, and $\mu$ is squarefree modulo $7$;
\item every point of $S$ is $(\bar X(\tau),\bar Y(\tau))$ for a root $\tau$ of $\bar\mu$;
\item in $\Q[T]/\mu$: $E_j(Q;X(T),Y(T))=0$ for $j\le4$, and the two cleared Nahm equations of $Q$ hold at $(X(T),Y(T))$ up to sign.
\end{enumerate}
Then $F_S(Q)=0$. If moreover $\bar J_S$ has full rank and a datum with parameters congruent to $Q$ modulo $7$ has residue points containing $S$, then its parameters are $Q$ and its points over $S$ are the points $(X(t),Y(t))$, $t$ running over the roots of $\mu$. In that case $\mu$ is irreducible, and if the residue points are exactly $S$, then $K\cong\Q[T]/\mu$.

\proofgap
\noindent\emph{Proof.} Let $\bar z\in S$ and $\tau$ as in (b). By (a), $\tau$ is a simple root of $\bar\mu$, so Hensel's lemma gives a root $t$ of $\mu$ in $W(\F_7(\tau))$ with residue $\tau$. The point $(X(t),Y(t))$ has residue $\bar z$, so its letters are units; by (c) it satisfies the cleared Nahm equations up to sign, hence (LN) of Section~\ref{note:49}, and $E_j(Q;X(t),Y(t))=0$. By Lemma~3.3(a), it is the logarithmic lift $z(Q)$ over $\bar z$. So $F_S(Q)=0$. If $\bar J_S$ has full rank, $Q$ is the only zero of $F_S$ with its residue (Corollary~3.5(b), (c)); a datum as stated has parameters that are a zero (Corollary~3.5), hence equal to $Q$, and by Lemma~3.3(c) its embedding over $\bar z$ sends $(X,Y)$ to $z(Q)=(X(t),Y(t))$. The roots of $\mu$ and the points of $S$ correspond bijectively ($\deg\mu=|S|$ and $\bar\mu$ is squarefree), so the points $(X(t),Y(t))$ are images of $(X,Y)$ under embeddings of $K$, and they are pairwise distinct since their residues are. If $\mu=\mu_1\mu_2$ with nonconstant $\mu_i\in\Q[T]$, the points from the roots of $\mu_1$ form a Galois-stable set disjoint from those of $\mu_2$, while all of them are conjugates of one point; a single Galois orbit is not the union of two disjoint nonempty Galois-stable sets. So $\mu$ is irreducible. If the residue points are exactly $S$, then $[K:\Q]=|S|=\deg\mu$ (Lemma~3.2) and $K\cong\Q(X(t),Y(t))\subseteq\Q(t)$, so equality holds by degrees. \hfill$\square$
\qedgap
\proofgap
\noindent\emph{Proof of Theorem~4.1.} Let $S$ be the set of residue points of the embeddings of $K$. By Lemma~3.2, $|S|=[K:\Q]$, and by Corollary~3.6, $S$ is a set of census points of the fibre of $(\bar P,\bar r)$, which by hypothesis is finite. Suppose $|S|\ge2$. Then $S$ is one of the sets of Table~\ref{n50:tab:lift}, for the slice of $m$. By Corollary~3.5, with $m$ held exact (part (c)), $P$ is a zero of $F_S$, so the class of $P$ lies in every $\mathcal T_n$. The sets of the table that die at depth $1$ or $2$ have an empty $\mathcal T_1$ or $\mathcal T_2$, so they are not $S$. Every other set has $\bar J_S$ of full rank $6$, and for each of them \path{mexact_identify.py} produces $Q$, $\mu$, $X(T)$, $Y(T)$ satisfying (a)--(c) of Lemma~4.2. By the lemma, $\mu$ is irreducible. The computation finds $\mu$ reducible for all surviving sets of degree $(1,1)$ and $(2,2)$, and irreducible of degree $2$ with discriminant $5$ times a square for all surviving sets of degree $(2)$. So $|S|=2$ and $K\cong\Q[T]/\mu=\Q(\sqrt5)$. \hfill$\square$
\qedgap
\subsection{The lifting with \texorpdfstring{$m$}{m} exact}\label{n50:s:3}
For each slice, \path{lift_mexact.py} takes every finite fibre with points of total degree at least $2$ and every set $S$ of its closed points with total degree at least $2$, with no norm condition. The unknowns are the $7$-adic $\al,\be,\ga,B,C,r$ in the class; $m$ is the exact number. The first-digit system is that of \path{refine49.equations} without the $m$-column, at the base point whose $m$-entry is $m\bmod49$; the deeper constant columns are \path{hensel.residual} at the current parameters, with $m$ replaced by $m\bmod7^{14}$. By Theorem~3.4, the matrix is the same at every depth, and $F_S\bmod7^{n+1}$ depends only on the parameters modulo $7^{n+1}$, so this computes the sets $\mathcal T_n$ of Corollary~3.5 exactly. The program asserts that its first constant column agrees with the one recomputed from the Nahm point at depth $1$.

\begin{table}[h]
\centering\small
\begin{tabular}{llrl}\toprule
residue&point degrees&sets&outcome (each of the four slices)\\\midrule
coupled&$(2)$&$150$&dies at depth $1$\\
coupled&$(2)$&$146$&rank $6$, survives to depth $12$; $\mu$ irreducible, $K=\Q(\sqrt5)$\\
coupled&$(1,1)$&$48$&dies at depth $1$\\
coupled&$(1,1)$&$14$&rank $6$, survives; $\mu$ reducible\\
coupled&$(3)$, $(4)$&$34$, $16$&dies at depth $1$\\
coupled&$(1,2)$, $(2,2)$, $(2,2,2)$&$36$, $6$, $2$&dies at depth $1$\\\midrule
zero coupling&$(2)$&$96$&dies at depth $2$\\
zero coupling&$(2)$&$144$&rank $6$, survives; $\mu$ irreducible, $K=\Q(\sqrt5)$, $\be=0$\\
zero coupling&$(2,2)$&$36$&rank $6$, survives; $\mu$ reducible, $\be=0$\\
zero coupling&$(1,1)$, $(6)$&$12$, $4$&dies at depth $1$\\\bottomrule
\end{tabular}
\caption{The $744$ point sets of degree at least two per slice, with $m$ exact.}\label{n50:tab:lift}
\end{table}
No set has a rank-deficient first-digit system, so Corollary~3.5(d) is not needed. The surviving parameters were reconstructed as rationals from depths $12$ and $10$; every survivor was reconstructed, and then verified exactly as in Lemma~4.2. As a control, changing $r$ or $B$ by $7^{12}$, which the lift to depth $12$ cannot see, makes the exact check fail in all $20$ cases tried.

\paragraph{Comparison with a variable weight.} Theorem~\ref{thm:dunit} tests the first digit with the weight as a seventh unknown. This suffices for the bound three. For the four fixed weights of this section the bound is two.

\subsection{The data of degree two}\label{n50:sec:data}\label{n50:s:4}
Under the moves $S,T_1,T_2,J_1,J_2$ the $1{,}160$ verified quadratic survivors of the four slices form $18$ orbits; each orbit meets each slice in the same number of sets ($14$, $16$, $36$ or $12$). Their positive definite charts with $m=2$ and a point in $(0,1)^2$ (computed from a real root of $\mu$) are:
\begin{center}\small
\renewcommand{\arraystretch}{1.25}
\begin{tabular}{llll}\toprule
orbits&$A$, $d=(1,2)$&shifts $b$ with $c$&point\\\midrule
$3$&$\sm{3/2}{1/2}11$&$(-\tfrac12,0)\!:\!-\tfrac1{40}$,\ $(0,1)\!:\!\tfrac1{40}$,\ $(-1,1)\!:\!\tfrac9{40}$&$(0.6180,0.6180)$\\
&$\sm1{-1/2}{-1}{3/2}$&$(-\tfrac12,\tfrac12)\!:\!\tfrac1{40}$,\ $(-\tfrac12,\tfrac32)\!:\!\tfrac9{40}$,\ $(-\tfrac32,\tfrac52)\!:\!\tfrac{41}{40}$&$(0.3820,0.3820)$\\
$1$&$\sm3244$&$(-\tfrac12,0)\!:\!-\tfrac1{60}$,\ $(\tfrac12,2)\!:\!\tfrac{11}{60}$&$(0.7236,0.8541)$\\
&$\sm1{-1/2}{-1}{3/4}$&$(-\tfrac12,\tfrac12)\!:\!\tfrac1{60}$,\ $(-\tfrac12,1)\!:\!\tfrac1{15}$&$(0.2764,0.1459)$\\
$8$&$\mathrm{diag}(\al,\ga)$, $\al,\ga\in\{\tfrac12,1,2\}$&products of two rank-one sums&\\
$6$&none&&\\\bottomrule
\end{tabular}
\end{center}
The first two lines are Mizuno's $\sm{3/2}{1/2}11$ and its inverse; the next two are $\sm3244$, whose letters are not global units, and its inverse. The eight decoupled orbits are the products $f_1(q)f_2(q^2)$ with $f_1,f_2$ rank-one sums of Zagier's list and at least one factor with the golden-ratio point.

\subsection{Checks and files}\label{n50:s:6}
The computations use \path{lift_mexact.py} (about three minutes per slice) and \path{mexact_identify.py} (under a minute for the four slices). The censuses for the four residues of $m$ are produced by \path{census.py} (about eleven minutes each).

\section{Places at a zero of the determinant}\label{note:51}

This section treats the places above $7$ at which the four letters are units and $D_A$ is not, for a $7$-integral matrix with $\be\not\equiv0$ and integral shifts. It proves, with $m$ present, the valuation statements of the census in the supplement to \cite{HB}, and incorporates the Nahm condition. With Section~\ref{note:50} it gives the whole integral coupled row.
\begin{itemize}
\item \emph{Inputs that change with $m$.} The divided forms exist with all matrix entries and shifts indeterminate and $m$ exact, with $7$-integral coefficients, and the conic identity and the conic divisibility modulo $7$ hold as polynomial identities (Lemmas~5.1 and~5.2). The facts (F1)--(F7) at the $264$ simple admissible points of each slice hold in all $12{,}936$ cases (Lemma~5.5).
\item \emph{Integral scalar} (Proposition~5.7). There is no such place over a simple root of the determinant cubic. Over the $16$ repeated roots of each slice such places contribute at most $3$ or $4$ (Proposition~5.10).
\item \emph{Pole of the scalar} (Propositions~5.8 and~5.9, Corollary~5.11). Every place is over a root of the cubic, ramified with $e=3$. On simple-root residues the Nahm equations fix the residue of the scalar in terms of the centre, and then at most one rational centre carries places: $[K:\Q]\le3$.
\item \emph{The case} (Theorem~5.12). For $m\in\{2,\frac12,-2,-\frac12\}$, a $7$-integral coupled matrix, integral shifts, letters that are units above $7$ and any scalar: $[K:\Q]\le2$ on residues whose admissible roots are simple and the scalar is integral, $[K:\Q]\le3$ on simple-root residues with a pole of the scalar, and, if the four letters are global units, $[K:\Q]\le3$ on the $16$ repeated-root residues.
\end{itemize}
The valuation arguments are those of that census, written out here with $m$. The finite inputs are recomputed by a new script from divided forms computed symbolically, not class by class, and give the same counts in all four slices. Zero coupling, letters that are not global units at the repeated roots, shift poles and poles of the entries are treated in Sections~6--12.

\subsection{Setting}\label{n51:s:1}
Notation is that of Sections~3 and~4. Throughout, $m\in\{2,\frac12,-2,-\frac12\}$ is exact, and a datum $(P;x,y)$ satisfies
\begin{itemize}
\item[(H1)] $\al,\be,\ga,B,C\in\Z_{(7)}$ and $\bar\be\ne0$; $r\in\Q$ is arbitrary;
\item[(H2)] the cleared Nahm equations up to sign, with $N$ prime to $7$;
\item[(H3)] $x,1-x,y,1-y$ are units at every place of $K$ above $7$;
\item[(H4)] $D_A\ne0$, $\Psi_1=rD_A^3$, $\Psi_2=\Psi_3=\Psi_4=0$.
\end{itemize}
Write $D=D_A$, $R=\Psi_1$, $h=\al+X$, and let $v$ be the valuation of a place above $7$ with $v(7)=1$. The \emph{determinant cubic} is
\[
q(h)=\ga(\ga-1)h^3-m\be^2(\be+2\ga-1)h^2+m\be^3(2\al-1+m\be)h-m\be^3\al(\al-1).
\]
On the conic $D=0$ one has $X=h-\al$ and $Y=m\be^2/h-\ga$. A root $\bar h$ of $\bar q$ is \emph{admissible} if $\bar h\ne0$ and $\bar X=\bar h-\bar\al$, $1+\bar X$, $\bar Y=\bar m\bar\be^2/\bar h-\bar\ga$, $1+\bar Y$ are nonzero. The \emph{strata} of a matrix residue $(\bar\al,\bar\be,\bar\ga)$ with $\bar\be\ne0$ are: $\bar q\equiv0$; some admissible root repeated; all admissible roots simple (possibly none).

\subsection{The divided forms and the conic}\label{n51:s:2}
\stmtgap
\noindent\textbf{Lemma 5.1} (divided forms)\textbf{.} Put $w=m\be^2$. There are polynomials $A,J_2,V,J_3$ in $\al,\be,\ga,B,C,X,Y$ with $7$-integral coefficients, of degree at most $2,4,4,6$ in $Y$, such that
\[
w^2\bigl(\Psi_2-\tfrac{36}5R^2\bigr)=DRA+D^2J_2,\qquad w^6\bigl(\Psi_3-\tfrac{2652}{25}R^3\bigr)-\tfrac{138}5w^4DR^2A=D^2RV+D^3J_3 .
\]
Where $\be$ is a unit, put $A_G=A/w^2$, $J_2'=J_2/w^2$, $V_G=V/w^6$, $J_3'=J_3/w^6$ and $U_G=\frac{138}5A_G$; then $\Psi_2=\frac{36}5R^2+DRA_G+D^2J_2'$ and $\Psi_3=\frac{2652}{25}R^3+DR^2U_G+D^2RV_G+D^3J_3'$, the forms of \cite{HB}. Under (H4), $\Psi_2=D^2E_2$ and $\Psi_3=D^3E_3$ with
\[
E_2=J_2'+rD^2A_G+\tfrac{36}5r^2D^4,\qquad E_3=J_3'+rD^2V_G+r^2D^4U_G+\tfrac{2652}{25}r^3D^6,
\]
so $E_1=R-rD^3$, $E_2$, $E_3$ and $\Psi_4$ vanish at the point. Below we write $J_2,J_3$ for $J_2',J_3'$.

\proofgap
\noindent\emph{Proof.} \path{divided_sym.py} follows the recipe of \cite{HB} with $\al,\be,\ga,B,C$ indeterminate: $T_2=(\Psi_2-\frac{36}5R^2)/D$ is an exact division; $A$ is the unique polynomial of the form $u_0+\sum_{i\le2}(u_iX^i+v_iY^i)$ whose restriction to the conic is $w^2T_2/R$ (the division by $R$ is exact on the conic, by the conic identity below); $J_2$ is then an exact division by $D^2$; and similarly for $V$ and $J_3$. The divisions by powers of $w$ that the recipe needs are cleared by the factors $w^2$ and $w^6$. The identities are checked by expanding both sides, and every coefficient is $7$-integral (\path{centres.py}, part~1). If $\be$ is a unit, $w$ is a unit, so the forms of \cite{HB} are $7$-integral where they are used. The last statement: substitute $R=rD^3$. \hfill$\square$
\qedgap
\stmtgap
\noindent\textbf{Lemma 5.2} (the conic)\textbf{.} As polynomial identities in $\al,\be,\ga,B,C,h$:
\begin{enumerate}[label=(\alph*)]
\item $h^3R(h-\al,\,m\be^2/h-\ga)=\frac{5m}{24}\,q(h)^2$;
\item modulo $7$, $h^jF(h-\al,\,m\be^2/h-\ga)$ is divisible by $q$ for $(F,j)=(A,2),(J_2,4),(V,4),(J_3,6)$.
\end{enumerate}
Consequently, if $H\in W(\F_q)$ is a root of $q$ for $7$-adic $\al,\be,\ga$ with $\bar\be\ne0$, and $Z_0=(H-\al,\,m\be^2/H-\ga)$, then $A_G(Z_0)$, $J_2(Z_0)$, $V_G(Z_0)$, $J_3(Z_0)$ lie in $7W(\F_q)$, and $J_2(Z_0)/7$, $J_3(Z_0)/7$ reduce to values of fixed polynomials in the residues $\bar H,\bar\al,\bar\be,\bar\ga,\bar B,\bar C$.

\proofgap
\noindent\emph{Proof.} (a) and (b) are exact computations (part~1). For the consequence write $h^jF(\dots)=qG+7K$ with $G,K$ polynomials with $7$-integral coefficients, $G$ an integer lift of the quotient modulo $7$. At $h=H$ this gives $H^jF(Z_0)=7K(H)$. \hfill$\square$
\qedgap
\subsection{Local length}\label{n51:s:3}
\stmtgap
\noindent\textbf{Lemma 5.3} (local form and local length)\textbf{.} Let $\bar z_1=(\bar X_1,\bar Y_1)\in\F_q^2$ with $\bar X_1(1+\bar X_1)\bar Y_1(1+\bar Y_1)\ne0$, let $(X_1,Y_1)$ be its Teichm\"uller lift, $s=X-X_1$, $t=Y-Y_1$, and for a unit $u$ of $\mathcal O_{\mathbb C_7}$ let $\langle u\rangle=u/\omega(\bar u)$ be its principal part.
\begin{enumerate}[label=(\alph*)]
\item Every solution of (H2) with residue $\bar z_1$ satisfies $\Phi_1=\Phi_2=0$, where
\[
\Phi_1=\langle1+X\rangle^{\al-1}\langle X\rangle^{-\al}\langle Y\rangle^{-\be}\langle1+Y\rangle^{\be}-1,\qquad
\Phi_2=\langle1+Y\rangle^{\ga-1}\langle Y\rangle^{-\ga}\langle X\rangle^{-m\be}\langle1+X\rangle^{m\be}-1,
\]
power series in $s,t$ with coefficients in $\Z_q=W(\F_q)$. Modulo $7$ their terms of total degree at most $6$ depend only on $\bar\al,\bar\be,\bar\ga,\bar m$ and $\bar z_1$.
\item Let $E_i\in\Z_q[[s,t]]$ be further power series vanishing at the solutions, and put
\[
L=\dim_{\F_q}\F_q[[s,t]]/(\bar\Phi_1,\bar\Phi_2,\bar E_i).
\]
If $L<\infty$, the system has at most $L$ solutions in the polydisc of $\bar z_1$ in $\mathcal O_{\mathbb C_7}^2$.
\item If $\partial\bar\Phi_1/\partial s(0)\ne0$, the local Nahm length $\ell=\dim\F_q[[s,t]]/(\bar\Phi_1,\bar\Phi_2)$ is the order in $t$ of $\bar\Phi_2(s(t),t)$, where $\bar\Phi_1(s(t),t)=0$.
\item (degree count) If the solutions over $\bar z_1$ number at most $L$, the places of $K$ over the closed point of $\bar z_1$ satisfy $\sum e_\p f_\p\le f(\bar z_1)L$; and $[K:\Q]=\sum_{\p\mid7}e_\p f_\p$.
\end{enumerate}

\proofgap
\noindent\emph{Proof.} (a) The roots of unity of order prime to $7$ and the principal units intersect trivially, and so do the principal units and the $N$-th roots of unity; so (H2) splits into its Teichm\"uller parts and its principal parts, and the $N$-th root of the latter is unique. The binomial series $(1+s/u)^\al=\sum_k\binom\al k(s/u)^k$ has coefficients in $\Z_q$ for $\al\in\Z_7$, and $\binom\al k\equiv\binom{\bar\al}k\pmod7$ for $k\le6$ (Lucas). (b) $M=\Z_q[[s,t]]/(\Phi_1,\Phi_2,E_i)$ is complete for the $(7,s,t)$-adic topology and $M/7M$ has dimension $L$; so some power of $(s,t)$ maps into $7M$, the $(7,s,t)$-adic and $7$-adic topologies on $M$ agree, and by the complete Nakayama lemma $M$ is generated over $\Z_q$ by lifts of a basis of $M/7M$. Hence $\dim_{\Q_q}M\otimes\Q_q\le L$. A solution $(s_0,t_0)$ in the polydisc gives a continuous $\Z_q$-algebra map $M\to\mathcal O_{\mathbb C_7}$, distinct solutions give distinct maps, and a $\Q_q$-algebra of dimension at most $L$ has at most $L$ algebra maps to a field. (c) $\F_q[[s,t]]/(\bar\Phi_1)\cong\F_q[[t]]$ by the implicit function theorem. (d) The embeddings of $K$ whose image of $(x,y)$ reduces to a conjugate of $\bar z_1$ are $\sum e_\p f_\p$ in number; the Galois group of $\ov\Q_7/\Q_7$ permutes the $f(\bar z_1)$ conjugates transitively, so each receives the same number, and $\sigma\mapsto(\sigma x,\sigma y)$ is injective because $K=\Q(x,y)$. \hfill$\square$
\qedgap
\subsection{Where the places lie}\label{n51:s:4}
\stmtgap
\noindent\textbf{Lemma 5.4} (location)\textbf{.} Assume (H1)--(H4) and let $\p\mid7$.
\begin{enumerate}[label=(\alph*)]
\item If $v_\p(D)=0$, then $r\in\Z_{(7)}$, and $\p$ is at a determinant-unit point (Section~\ref{note:49}).
\item If $v_\p(D)>0$, the residue of $(X,Y)$ is $(\bar h-\bar\al,\ \bar m\bar\be^2/\bar h-\bar\ga)$ for an admissible root $\bar h$ of $\bar q$. If $v_7(r)<0$, every place is of this kind.
\end{enumerate}

\proofgap
\noindent\emph{Proof.} By (H3), $X$ and $Y$ are integral at $\p$, so $R$ is. (a) $r=R/D^3$. (b) If $r$ is integral, $v(R)=v(rD^3)>0$. Otherwise $\frac{36}5R^2=-D(RA_G+DJ_2)$ by Lemma~5.1 and if $v(R)\le0$ the left side would have valuation $2v(R)$, smaller than $v(D)+v(R)$ and than $2v(D)$; so $v(R)>0$. Thus $\bar R=\bar D=0$; since $\bar\be\ne0$, $\bar h\ne0$ and $\bar Y=\bar m\bar\be^2/\bar h-\bar\ga$, and Lemma~5.2(a) gives $\bar q(\bar h)=0$. Admissibility is (H3). If $v(r)<0$, case (a) cannot occur. \hfill$\square$
\qedgap
\subsection{Simple roots}\label{n51:s:5}
Fix a simple admissible root $\bar h$ of degree $f$, $q=7^f$, its root $H\in\Z_q$ of $q$ (Hensel), and $Z_0=(X_0,Y_0)=(H-\al,\,m\be^2/H-\ga)$. Then $D(Z_0)=R(Z_0)=0$. Since $\partial D/\partial Y=h$ is a unit, $(t,D)$ with $t=X-X_0$ are coordinates near $Z_0$, and $R=S(t,D)$ with
\[
S(t,0)=\frac{5m}{24}\frac{q(H+t)^2}{(H+t)^3}=\sigma t^2+O(t^3),\qquad \sigma=\frac{5m}{24}\frac{q'(H)^2}{H^3}\in\Z_q^\times,\qquad \partial_DS(0,0)=\frac{R_Y(Z_0)}H .
\]
($\sigma$ is a unit because $m$ is a unit and the root is simple.) Along the curve $R=0$ through $Z_0$, parametrised by $t$ when $R_Y(Z_0)$ is a unit, a function $F$ has the expansion $F_0+F_1t+F_2t^2+F_3t^3+\cdots$, its \emph{jets}. Write $D=D_2t^2+\cdots$ on that curve; $H_2,H_3$ for the jets of $J_2$ of orders $2,3$; $T_3$ for that of $J_3$ of order $3$; $A_{G,1}$ for the linear jet of $A_G$; $V_{G,2}$ for the quadratic jet of $V_G$; and $A_2=J_2(Z_0)/7$, $A_3=J_3(Z_0)/7$ (Lemma~5.2).

\stmtgap
\noindent\textbf{Lemma 5.5} (facts at the simple points)\textbf{.} In each of the four slices there are $264$ simple admissible points ($92$, $130$, $42$ of degrees $1,2,3$, on $238$ residues; $40$ more residues have no admissible root), and for each of them and each shift residue ($12{,}936$ cases):
\textup{(F1)} $R_Y(Z_0)$ is a unit;
\textup{(F2)} $D_2\not\equiv0$, while the jets of $D$ of orders $0,1$ vanish;
\textup{(F3)} $J_2(Z_0)\equiv0$ and the linear jet of $J_2$ vanishes modulo $7$;
\textup{(F4)} $A_2$, $A_3$ are units;
\textup{(F5)} the jets of $J_3$ of orders $0,1,2$ vanish modulo $7$;
\textup{(F6)} $A_G(Z_0)\equiv V_G(Z_0)\equiv0$ and the linear jet of $V_G$ vanishes modulo $7$;
\textup{(F7)} the local Nahm length at $\bar Z_0$ is $\ell=3$.

\proofgap
\noindent\emph{Proof.} Each statement is about residues modulo $7$ of jets at $Z_0$, or about $A_2,A_3$. The jets are polynomials with $7$-integral coefficients in $H,\al,\be,\ga,m,B,C$, $1/H$, $1/w$ and $1/R_Y(Z_0)$; so their residues are the same expressions in the residues, and $\bar A_2,\bar A_3$ are residues by Lemma~5.2. The statements therefore depend only on the class and the point, and part~3 of \path{centres.py} checks them over $\F_q$ in all cases, from the forms of Lemma~5.1 reduced modulo $7$ and specialised. (F7) uses Lemma~5.3(c), with $\partial\bar\Phi_1/\partial s(0)=-\bar h/(\bar X(1+\bar X))\ne0$. \hfill$\square$
\qedgap
For a place $\p$ over the closed point of $\bar Z_0$ let $L=K_\p\supseteq\Q_q$. By (F7) and Lemma~5.3(b), $[L:\Q_q]\le3$, so $e=e(L/\Q_q)\le3$. Put $t=X(\p)-X_0$, $\tau=v(t)>0$, $\delta=v(D(\p))$, and $v(r)=-k$ with $k\in\Z$. Then $\tau\in\{\frac13,\frac12\}\cup[\frac23,\infty)$.

\stmtgap
\noindent\textbf{Lemma 5.6} (two balances)\textbf{.} If $\delta>0$, then (i) $u:=2\delta-k>0$; (ii) $2\tau=\delta$ and $D(\p)=D_2t^2(1+\e)$ with $v(\e)>0$.

\proofgap
\noindent\emph{Proof.} (i) In $E_2$, $v(rD^2)=u$ and $v(r^2D^4)=2u$, while $J_2(\p)$ and $A_G(\p)$ have positive valuation by (F3), (F6). If $u\le0$, the term $\frac{36}5r^2D^4$ has strictly the smallest valuation, and $E_2\ne0$. (ii) $S(t,D)=rD^3$ with $v(rD^3)=\delta+u>\delta$. In $S=\sigma t^2+\partial_DS\,D+(\text{terms in }t^3,tD,D^2,\dots)$ the least valuation must occur twice. If $2\tau<\delta$, $\sigma t^2$ is alone; if $2\tau>\delta$, $\partial_DS\,D$ is alone ((F1)). So $2\tau=\delta$ and $D\equiv-\sigma t^2/\partial_DS$, which is $D_2t^2$, the curve $R=0$ having $D=D_2t^2+\cdots$ by the same expansion. \hfill$\square$
\qedgap
Put $\zeta=rD_2^2t^3$, so that $rD^2=\zeta t(1+\e)^2$, $r^2D^4=\zeta^2t^2(1+\e)^4$ and $v(\zeta)=3\tau-k=u-\tau$. Moving from the curve $R=0$ to the point changes $Y$ by $rD^3/R_Y$ to first order, of valuation $3\delta-k=2\tau+u$. With (F3), (F6),
\[
J_2(\p)=7A_2+jt+H_2t^2+H_3t^3+\rho_2,\qquad A_G(\p)=a_0+A_{G,1}t+\rho_A,
\]
with $v(j),v(a_0)\ge1$, $v(\rho_A)>\tau$ and $v(\rho_2)\ge\min(4\tau,\,2\tau+u)>2\tau$. Dividing $E_2$ by $t^2$:
\[
\frac{E_2}{t^2}=\frac{7A_2}{t^2}+\frac jt+H_2+H_3t+\zeta(1+\e)^2\Bigl(\frac{a_0}t+A_{G,1}+\frac{\rho_A}t\Bigr)+\tfrac{36}5\zeta^2(1+\e)^4+\frac{\rho_2}{t^2}. \tag{$*$}
\]

\stmtgap
\noindent\textbf{Proposition 5.7} (integral scalar: no place at a simple root)\textbf{.} If $r$ is $7$-integral, a place with $v(D)>0$ over the simple point exists only if, for its shift residue, $\bar H_2=0$, $\bar H_3\ne0$, $\bar T_3\ne0$ and $\bar A_2\bar T_3=\bar A_3\bar H_3$. In each slice this happens in none of the $12{,}936$ cases ($\bar H_2\ne0$ in $12{,}220$, $\bar H_2=\bar H_3=0$ in $24$, $\bar A_2\bar T_3\ne\bar A_3\bar H_3$ in $692$).

\proofgap
\noindent\emph{Proof.} Here $k\le0$, so $v(\zeta)\ge3\tau>0$ and $v(\rho_2)\ge2\tau+\min(2\tau,u)$ with $u\ge2\delta$. If $\tau\ge\frac23$: $7A_2/t^2$ has valuation $1-2\tau<0$ by (F4), and every other term of $(*)$ has larger valuation ($v(j/t)\ge1-\tau$, the $\zeta$-terms and $\rho_2/t^2$ positive). If $\tau=\frac12$: $7A_2/t^2$ is a unit, all other terms except $H_2$ have positive valuation, so $\bar H_2\ne0$; then in
\[
E_3=J_3(\p)+rD^2V_G+r^2D^4U_G+\tfrac{2652}{25}r^3D^6
\]
the jets give $7A_3$ plus terms of valuation at least $\frac32$ (F5), the move off the curve costs at least $3\delta-k\ge3$, and $v(rD^2)\ge2$; so $v(E_3)=1$. If $\tau=\frac13$: a unit $H_2$ leaves $(*)\equiv\bar H_2\ne0$. Otherwise the terms of $(*)$ of valuation $\frac13$ are $7A_2/t^2$ and $H_3t$, and all others are larger ($j/t$, $\rho_2/t^2\ge\frac23$, the $\zeta$-terms $\ge1$); so $\bar H_3\ne0$ and $t^3\equiv-7A_2/H_3$ to leading order. In $E_3$ the terms of valuation $1$ are $7A_3$ and $T_3t^3$ (the jets of orders $1,2$ give at least $\frac43$ by (F5), the move off the curve and $rD^2V_G$ at least $\frac43$), so $\bar T_3\ne0$ and $t^3\equiv-7A_3/T_3$. Comparing the two gives $\bar A_2\bar T_3=\bar A_3\bar H_3$. If $\bar H_3=0$, $7A_2/t^2$ is alone. The counts are part~3 of \path{centres.py}. \hfill$\square$
\qedgap
\stmtgap
\noindent\textbf{Proposition 5.8} (pole of the scalar at a simple root)\textbf{.} Let $v(r)=-k<0$, put $r'=7^kr$, and let $\p$ lie over the simple point. Then $k=1$, $\tau=\frac13$, $e=3$, $f(L/\Q_q)=1$, $\zeta$ is a unit, and $\bar\zeta\in\F_q^\times$ satisfies
\begin{gather*}
Q(\bar\zeta):=\bar H_2+\bar A_{G,1}\bar\zeta+\tfrac{36}5\bar\zeta^2=0,\qquad
\bar r'=-\frac{\bar\zeta\,c(\bar\zeta)}{\bar A_3\bar D_2^{\,2}},\\
c(\bar\zeta):=\bar T_3+\Bigl(\frac{\bar J_{3,Y}\bar D_2}{\bar R_Y}+\bar V_{G,2}\Bigr)\bar\zeta+\tfrac{138}5\bar A_{G,1}\bar\zeta^2+\tfrac{2652}{25}\bar\zeta^3\ne0,
\end{gather*}
with $J_{3,Y}$, $R_Y$ at $Z_0$.

\proofgap
\noindent\emph{Proof.} By Lemma~5.4 every place has $\delta>0$, and Lemma~5.6 applies; recall $v(\zeta)=u-\tau$ with $u=4\tau-k>0$. \emph{$\tau\ge\frac23$.} The terms of $(*)$ have valuations: $1-2\tau<0$ for $7A_2/t^2$; at least $1-\tau$ for $j/t$; at least $0$ for $H_2$ and $H_3t$; at least $1+u-2\tau$ for $\zeta a_0/t$; at least $u-\tau$ for $\zeta A_{G,1}$ and more for $\zeta\rho_A/t$; exactly $2u-2\tau$ for $\frac{36}5\zeta^2$; and at least $\min(2\tau,u)>0$ for $\rho_2/t^2$. If $u<\frac12$, then $2u-2\tau$ is smaller than all the others ($u<\tau$ and $u<1$), so $\zeta^2$ is alone. If $u>\frac12$, then $1-2\tau$ is smaller than all the others ($u-\tau>1-2\tau$ because $u>\frac12>1-\tau$), so $7A_2/t^2$ is alone. Hence $u=\frac12$, that is $\tau=(2k+1)/8$, which has denominator $8$ and is not in $\frac1e\Z$ with $e\le3$. \emph{$\tau=\frac12$.} Then $e=2$, $u=2-k>0$ forces $k=1$, and $v(\zeta)=\frac12$. In $E_3$: $7A_3$; the other jets at least $\frac32$ (F5); the move off the curve $v(rD^3)=3\delta-k=2$; $v(rD^2V_G)\ge2$ because $v(rD^2)=1$ and $v(V_G(\p))\ge1$ by (F6) (its value at $Z_0$ and its linear jet lie in $7\Z_q$, and $v(t^2)=1$); $v(r^2D^4U_G)\ge2+\frac12$ because $v(A_G(\p))\ge\frac12$; $v(r^3D^6)=3$. So $v(E_3)=1$. \emph{$\tau=\frac13$.} Then $e=3$ and $f(L/\Q_q)=1$, $u=\frac43-k>0$ forces $k=1$, and $v(\zeta)=0$. In $(*)$ the terms of valuation $0$ are $H_2$, $\zeta A_{G,1}(1+\e)^2$ and $\frac{36}5\zeta^2(1+\e)^4$; all others are positive ($7A_2/t^2$ and $H_3t$ at $\frac13$, $\rho_2/t^2\ge\frac13$ since $v(\rho_2)\ge\min(\frac43,1)$). Reducing modulo the maximal ideal of $L$, whose residue field is $\F_q$, gives $Q(\bar\zeta)=0$. In $E_3$, with $rD^3=\zeta D_2t^3(1+\e)^3$ for the move off the curve,
\[
E_3=7A_3+t^3\Bigl(T_3+\bigl(\tfrac{J_{3,Y}D_2}{R_Y}+V_{G,2}\bigr)\zeta+\tfrac{138}5A_{G,1}\zeta^2+\tfrac{2652}{25}\zeta^3\Bigr)+\rho_3,\qquad v(\rho_3)>1,
\]
where the omitted terms are: the jets of $J_3$ of orders $1,2,\ge4$ ($\ge\frac43$), the square of the move off the curve ($\ge2$), $\zeta t(V_G(Z_0)+V_{G,1}t)$ and $\zeta^2t^2A_G(Z_0)$ ($\ge\frac43$), and higher jets. Since $v(t^3)=1$ and $7/t^3=r'D_2^2/\zeta$, reduction gives $\bar A_3\bar r'\bar D_2^2/\bar\zeta+c(\bar\zeta)=0$; as $\bar r'\ne0$, also $c(\bar\zeta)\ne0$. \hfill$\square$
\qedgap
\stmtgap
\noindent\textbf{Proposition 5.9} (the Nahm condition)\textbf{.} In Proposition~5.8, let $(X_T,Y_T)$ be the Teichm\"uller lift of $\bar Z_0$, $\langle1+X_T\rangle=1+7\ell_X$, $\langle1+Y_T\rangle=1+7\ell_Y$, $a_1=(\al-1)\ell_X+\be\ell_Y$, $a_2=(\ga-1)\ell_Y+m\be\ell_X$; let $s=\xi(\eta)$ solve $\bar\Phi_1(s,\eta)=0$ in the coordinates $s=X-X_T$, $\eta=Y-Y_T$ of Lemma~5.3, with $\xi_1=\xi'(0)$, and let $\bar c_3$ be the coefficient of $\eta^3$ in $\bar\Phi_2(\xi(\eta),\eta)$. Then $\bar\xi_1\ne0$, $\bar c_3\ne0$, and
\[
\bar\zeta=\bar r'\,\bar D_2^{\,2}\,\bar\theta,\qquad \bar\theta=-\bar\xi_1^{\,3}\,\frac{\bar a_2-\bar a_1\,\partial_s\bar\Phi_2(0)/\partial_s\bar\Phi_1(0)}{\bar c_3}.
\]
In particular $\bar\zeta$ is determined by $\bar r'$, the residues of $\al,\be,\ga,m$ and the centre; and a place exists only if $\bar\theta\ne0$, $Q(\bar\zeta)=0$ and $c(\bar\zeta)\,\bar\theta=-\bar A_3$.

\proofgap
\noindent\emph{Proof.} $\partial_\eta\bar\Phi_1(0)=-\bar\be/(\bar Y(1+\bar Y))\ne0$ and $\partial_s\bar\Phi_1(0)\ne0$, so $\bar\xi_1\ne0$; $\bar c_3\ne0$ is (F7). Let $\xi$ also denote the exact solution of $\Phi_1(\xi(\eta),\eta)=0$ over $\Z_q$, and $G(\eta)=\Phi_2(\xi(\eta),\eta)=\sum g_i\eta^i$. Modulo $7$, $G$ has order $3$, so $g_1,g_2\in7\Z_q$ and $g_3$ is a unit. Modulo $49$, $\Phi_1(0,0)=7a_1$ and $\Phi_2(0,0)=7a_2$ (Lemma~5.3(a): the principal parts of $X_T,Y_T$ are $1$, and $(1+7\ell)^c\equiv1+7c\ell$), so $\xi(0)\equiv-7a_1/\partial_s\Phi_1(0)$ and $g_0\equiv7\bigl(a_2-a_1\partial_s\Phi_2(0)/\partial_s\Phi_1(0)\bigr)\pmod{49}$. At the place, $v(\eta)=v(t)=\frac13$, because $X_T-X_0\in7\Z_q$ and $s\equiv\xi_1\eta$ to leading order. So in $G(\eta)=0$ the terms of valuation at most $1$ are $g_0$ and $g_3\eta^3$ ($v(g_1\eta)\ge\frac43$, $v(g_2\eta^2)\ge\frac53$, $v(g_i\eta^i)\ge\frac43$ for $i\ge4$), and $\eta^3/7\equiv-(g_0/7)/g_3$. Finally $t^3/7\equiv s^3/7\equiv\xi_1^3\eta^3/7$ and $\zeta=r'D_2^2\,t^3/7$. If $\bar\theta=0$, $g_3\eta^3$ would be alone. The last statement substitutes $\bar\zeta=\bar r'\bar D_2^2\bar\theta$ in the formula for $\bar r'$ of Proposition~5.8. \hfill$\square$
\qedgap
\stmtgap
\noindent\textbf{Corollary 5.11} (support)\textbf{.} Let $v_7(r)<0$ and let the matrix residue have only simple admissible roots (or none). For a configuration (residue, shift residue, $\bar r'\in\F_7^\times$) let its \emph{support} be the set of simple points at which Propositions~5.8 and~5.9 allow a place. In each slice the support is empty in $80{,}472$ of the $238\cdot49\cdot6+40\cdot49\cdot6=81{,}732$ configurations and a single rational point in the other $1{,}260$. Hence $[K:\Q]\le3$, every place is ramified with $e=3$, and if $K$ exists it has exactly one place above $7$.

\proofgap
\noindent\emph{Proof.} By Lemma~5.4(b) every place lies over the support. The support is computed in part~3. With a single rational point $z$ and $\ell=3$, Lemma~5.3(b), (d) give $\sum e_\p f_\p\le3$ over the places above $z$, so $[K:\Q]\le3$; by Proposition~5.8 each place has $e=3$, so there is one place and $[K:\Q]=3$. Without the Nahm condition the supports would be $(1)$ in $3{,}216$, $(2)$ in $974$, $(3)$ in $30$ and $(1,2)$ in $18$ configurations (also part~3). \hfill$\square$
\qedgap
\subsection{Repeated roots}\label{n51:s:6}
\stmtgap
\noindent\textbf{Proposition 5.10} (repeated roots)\textbf{.} In each slice the $16$ residues with a repeated admissible root have exactly one admissible root, rational and double; there the local Nahm length is $\ell=4$ and $\bar D$ has order $3$ along the first Nahm curve $\bar\Phi_1=0$. Let $o_F$ be the order of $\bar F$ along that curve.
\begin{enumerate}[label=(\alph*)]
\item If $r$ is integral, the places with $v(D)>0$ contribute at most $L=\min(\ell,o_R,o_{J_2},o_{J_3})$ to $[K:\Q]$; $L=3$ for $672$ and $L=4$ for $112$ of the $784$ pairs (residue, shift residue).
\item If $v_7(r)<0$, every place lies over the centre and $[K:\Q]\le4$.
\item If the four letters are global units, then in (a) $[K:\Q]\le3$ for all $5{,}488$ configurations (residue, shift residue, $\bar r$), counting also the determinant-unit places, and in (b) $[K:\Q]=3$.
\end{enumerate}

\proofgap
\noindent\emph{Proof.} By Lemma~5.4 the places with $v(D)>0$ lie over the unique admissible root $z_0$. Along the first Nahm curve, $\F_q[[s,t]]/(\bar\Phi_1,\bar\Phi_2)\cong\F_7[[t]]/(t^\ell)$ (Lemma~5.3(c)). For integral $r$, $rD^3$, $rD^2A_G$, $r^2D^4$, $rD^2V_G$, $r^2D^4U_G$, $r^3D^6$ have order at least $6\ge\ell$ along the curve, so $\bar E_1\equiv\bar R$, $\bar E_2\equiv\bar J_2$, $\bar E_3\equiv\bar J_3$ modulo $t^\ell$, and the local algebra of $(\Phi_1,\Phi_2,E_1,E_2,E_3)$ is $\F_7[[t]]/(t^L)$; Lemma~5.3(b), (d) give (a). In (b), Lemma~5.3 with $L=\ell$. For (c): the places at determinant-unit points are unramified, one for each point of a set $S$ of census points of the fibre (Lemma~3.2), the places at the centre contribute $\mu'\le L$, and for each letter $u$, $N_{K/\Q}(u)=\pm1$ reduces to $\prod_{z\in S}N_{\F_7(z)/\F_7}(\bar u(z))\cdot\bar u(z_0)^{\mu'}=\pm1$. Part~5 of \path{centres.py} finds the largest admissible $\sum_Sf(z)+\mu'$ in each configuration from the census of Section~\ref{note:50}: it is $3$ in all of them. In (b) all places are at $z_0$, and $\bar u(z_0)^n=\pm1$ for the four letters forces $n=3$ at all $16$ residues. \hfill$\square$
\qedgap
\subsection{The integral coupled case}\label{n51:s:7}
\stmtgap
\noindent\textbf{Theorem 5.12.} Let $m\in\{2,\frac12,-2,-\frac12\}$ and let $(P;x,y)$ satisfy (H1)--(H4).
\begin{enumerate}[label=(\alph*)]
\item If $r$ is integral and the admissible roots of the matrix residue are simple (or absent), every place above $7$ is at a determinant-unit point, and $[K:\Q]\le2$, with $K=\Q(\sqrt5)$ in degree $2$.
\item If $v_7(r)<0$ and the admissible roots are simple (or absent), $[K:\Q]=3$ and $7$ is totally ramified, or there is no datum.
\item If the matrix residue has a repeated admissible root and the four letters are global units, $[K:\Q]\le3$.
\end{enumerate}
\proofgap
\noindent\emph{Proof.} (a) Lemma~5.4 and Proposition~5.7 leave only determinant-unit places, and Theorem~4.1 applies (on coupled residues the fibres are finite). (b) Corollary~5.11. (c) Proposition~5.10. There is no zero-cubic residue in these slices (part~2), so these cases exhaust $\bar\be\ne0$. \hfill$\square$
\qedgap
In (b) the bound is attained: Mizuno's $\sm1{1/2}11$, $d=(1,2)$, with field $\Q(\cos\frac{2\pi}7)$ lies there (Table~\ref{n60:tab:77}).

\subsection{Checks}\label{n51:s:8}
\path{centres.py} (about $25$ seconds per value of $m$; imports \path{engine.py} and \path{divided_sym.py}; part~5 reads the census of Section~\ref{note:50}). For each of $m=2,\frac12,-2,-\frac12$: part~1 computes the divided forms ($256$, $79$, $3{,}127$, $1{,}068$, $28{,}955$ terms for $R,A,J_2,V,J_3$ at $m=2$), checks the identities of Lemma~5.1 by expansion, the $7$-integrality, the conic identity and the four divisibilities of Lemma~5.2; part~2 the strata ($40$, $238$, $16$, $0$ residues without admissible root, with simple roots, with a repeated root, with $\bar q\equiv0$); part~3 the facts and Propositions~5.7--5.9 and Corollary~5.11; parts~4 and~5 Proposition~5.10. All four slices give identical counts. The Nahm condition is computed from the principal-unit series and the Teichm\"uller first digits.

\section{Zero coupling}\label{note:52}

This section treats a $7$-integral matrix with $\be\equiv0\pmod7$ and integral shifts, $m\in\{2,\frac12,-2,-\frac12\}$ exact, letters that are units at every place above $7$, and any scalar.
\begin{itemize}
\item \emph{Theorem~6.2.} Then $r$ is $7$-integral, every place above $7$ is at a determinant-unit point, and $[K:\Q]\le2$.
\item \emph{The corner} (Proposition~6.1). At a place with unit letters the determinant $D$ is a unit. The argument is given below with $m$ exact, and its finite inputs are computed with the matrix entries and shifts indeterminate.
\item \emph{The fibres.} With $D$ a unit everywhere, the finite fibres are those of Section~\ref{note:50}, where the degree is at most $2$. The $28$ curve fibres per slice are the product classes of Appendix~\ref{note:10}. There the first-order systems of Appendix~\ref{note:10} bound the number of residue points by $2$, using only $\la_1,\dots,\la_4$; the fifth coefficient is not needed for $m=2$.
\end{itemize}

\subsection{Setting}\label{n52:s:1}
Notation is that of Sections~3--5. Put $h=\al+X$, $k=\ga+Y$, $D=hk-m\be^2$, $\ka_1=\al(\al-1)$, $\ka_2=\ga(\ga-1)$. The datum satisfies (H2)--(H4) of Section~\ref{note:51} and
\begin{itemize}
\item[(Z)] $\al,\be,\ga,B,C\in\Z_{(7)}$, $\be\equiv0\pmod7$, $m\in\{2,\frac12,-2,-\frac12\}$.
\end{itemize}
For $m$ in this set $\bar m\in\{2,4,5,3\}$, and $\bar m$ is not a cube in $\F_7$.

\subsection{The corner}\label{n52:s:2}
\noindent\textbf{Lemma 6.A} (the expansion at the corner; \path{corner_m2.py}, parts~1--2)\textbf{.} With $\al,\be,\ga,B,C$ indeterminate and $m$ exact, write $\Psi_j$ as a polynomial in $h,k,\be$ (substituting $X=h-\al$, $Y=k-\ga$). For $j=1,2,3$ it has no monomial of total degree below $3j$ in $(h,k,\be)$; its part $\Phi_j$ of degree $3j$ does not contain $B,C$; on $\be=0$
\[
\Phi_j=a_j\bigl(\ka_1^{2j}k^{3j}+m^j\ka_2^{2j}h^{3j}\bigr),\qquad a_1,a_2,a_3=\tfrac5{24},\ \tfrac5{16},\ \tfrac{1105}{1152};
\]
and exactly, to all orders, $\Psi_j(h=0,\be=0)=a_j\ka_1^{2j}k^{3j}$ and $\Psi_j(k=0,\be=0)=a_jm^j\ka_2^{2j}h^{3j}$. Modulo $7$, $a_2\equiv6$ and $a_3\equiv5$.

\medskip
\noindent\textbf{Lemma 6.B} (\path{corner_m2.py}, parts~3--4)\textbf{.}
\begin{enumerate}[label=(\alph*)]
\item For $a\in\Z_7$ with $a\not\equiv0,1$, $L(a)=(a-1)\log(1-a)-a\log a$ is divisible by $7$, $L(a)\bmod49$ depends only on $a\bmod7$, and $L(a)/7\equiv4,0,5,0,4\pmod7$ for $a\equiv2,3,4,5,6$.
\item For $\bar\al,\bar\ga\in\{3,5\}$ and $\mu_1,\mu_2\in\F_7$, the four polynomials $\bar\Phi_2(\tilde h,\tilde k,1)$, $\bar\Phi_3(\tilde h,\tilde k,1)$, $\tilde h^2+2\tilde k+\mu_1$, $\tilde k^2+2\bar m\tilde h+\mu_2$ have no common zero over $\ov\F_7$.
\end{enumerate}
\proofgap
\noindent\emph{Proof of (a).} $L'(a)=\log(1-a)-\log a\in7\Z_7$, so $L(a+7\e)\equiv L(a)\pmod{49}$; the values are computed with the $7$-adic logarithm. (b) The first parabola is linear in $\tilde k$, so the resultants in $\tilde k$ of the first parabola with the other three polynomials are polynomials in $\tilde h$ that vanish at the $\tilde h$ of every common zero; their gcd is $1$ in all $4\cdot49$ cases, for each of the four values of $m$. \hfill$\square$
\qedgap
Part~4 also verifies the following alternative calculation: for every residue pair $\bar\al,\bar\ga\notin\{0,1\}$ the common zeros of $\bar\Phi_2,\bar\Phi_3$ in the chart $\be=1$ have $\tilde h^3=\bar m\ka_1/\ka_2$. Lemma~6.B(b) makes that route unnecessary, and the proof below uses (b) directly.

\stmtgap
\noindent\textbf{Proposition 6.1.} Under (Z), $D$ is a unit at every place above $7$ at which $x,1-x,y,1-y$ are units, provided $\Psi_2=\Psi_3=0$ and the Nahm equations hold up to sign.

\proofgap
\noindent\emph{Proof.} Let $\p$ have unit letters and $v(D)>0$. Then $X,1+X,Y,1+Y$ are units and $v(hk)>0$ because $v(\be)\ge1$.

\emph{Step 1.} If $v(h)>0$ and $v(k)=0$, then $\ka_1$ is a unit ($X\equiv-\al$ and $1+X\equiv1-\al$ are units), and by Lemma~6.A, $\Psi_2\equiv\Psi_2(h=0,\be=0)=a_2\ka_1^4k^6\not\equiv0$ modulo $\p$. The case $v(h)=0<v(k)$ is the same with the second edge. So $v(h),v(k)>0$, and $\ka_1,\ka_2$ are units.

\emph{Step 2.} Let $\mu=\min(v(h),v(k))$ and suppose $\mu<s:=v(\be)$. A monomial of $\Psi_j$ of degree $d\ge3j$ in $(h,k,\be)$ has valuation at least $d\mu$, and more than $3j\mu$ if $d>3j$ or if it contains $\be$. By Lemma~6.A, $\Psi_j=a_j(\ka_1^{2j}k^{3j}+m^j\ka_2^{2j}h^{3j})+(\text{valuation}>3j\mu)$ for $j=2,3$. If $v(h)\ne v(k)$ one of the two terms is alone. If $v(h)=v(k)$, put $t=k/h$ and $\rho=\ka_2/\ka_1$: then $t^6\equiv-m^2\rho^4$ and $t^9\equiv-m^3\rho^6$, so $t^{18}\equiv-m^6\rho^{12}$ and $t^{18}\equiv m^6\rho^{12}$, which is impossible. Hence $\be\ne0$ and $s\le v(h),v(k)$.

\emph{Step 3.} By Section~\ref{note:49}, the point satisfies the logarithmic Nahm equations
\[
F_1=(\al-1)\log(1+X)-\al\log X-\be\log y=0,\qquad F_2=(\ga-1)\log(1+Y)-\ga\log Y-m\be\log x=0 .
\]
Expand at $X=-\al$, $Y=-\ga$ in $h$ and $k$. The derivative of $(\al-1)\log(1+X)-\al\log X$ is $-h/(X(1+X))$, so there is no linear term in $h$; the derivative of $\log y$ is $1/(Y(1+Y))$. Hence
\[
F_1=\Lambda_1+\frac{h^2}{2\al(1-\al)}+\frac{\be k}{\ga(1-\ga)}+\rho_1,\qquad \Lambda_1=L(\al)-\be\log\frac{\ga}{\ga-1},
\]
and symmetrically $F_2=\Lambda_2+\frac{k^2}{2\ga(1-\ga)}+\frac{m\be h}{\al(1-\al)}+\rho_2$ with $\Lambda_2=L(\ga)-m\be\log\frac{\al}{\al-1}$. The remainders $\rho_i$ are sums of terms $c\,h^n/n$ ($n\ge3$) and $c\,\be k^n$ ($n\ge2$), and the symmetric ones, with $7$-integral $c$; each has valuation larger than $2s$ (for $h^n/n$: $ns-v_7(n)>2s$ when $n\ge3$, $s\ge1$). So $v(\Lambda_i)\ge2s\ge2$. Since $v(\be\log(\cdot))\ge s+1\ge2$, also $v(L(\al)),v(L(\ga))\ge2$, and Lemma~6.B(a) gives $\bar\al,\bar\ga\in\{3,5\}$. Then $\al(1-\al)\equiv\ga(1-\ga)\equiv1$ and $\ka_1\equiv\ka_2\equiv-1$.

\emph{Step 4.} Put $\tilde h=h/\be$, $\tilde k=k/\be$, integral at $\p$, and $\mu_i=2\Lambda_i/\be^2\bmod7$; since $\Lambda_i\in\Z_7$ and $v(\Lambda_i)\ge2s$, $\mu_i\in\F_7$. Dividing $F_1,F_2$ by $\be^2/2$ and reducing modulo $\p$:
\[
\tilde h^2+2\tilde k+\mu_1=0,\qquad \tilde k^2+2\bar m\tilde h+\mu_2=0 .
\]
A monomial of degree $d$ in $(h,k,\be)$ has valuation at least $ds$, so $\Psi_j/\be^{3j}\equiv\Phi_j(\tilde h,\tilde k,1)$ modulo $\p$, and $\Phi_2=\Phi_3=0$ there. This contradicts Lemma~6.B(b). \hfill$\square$
\qedgap
\stmtgap
\noindent\textbf{Corollary 6.1a.} Under (Z) and (H2)--(H4), if some place above $7$ has unit letters then $r\in\Z_{(7)}$; if all places do, all are at determinant-unit points.

\proofgap
\noindent\emph{Proof.} $r=\Psi_1/D^3$ with $\Psi_1$ integral and $D$ a unit at that place. \hfill$\square$
\qedgap
\subsection{The curve fibres}\label{n52:sec:curve}\label{n52:s:3}
In each slice the census of Section~\ref{note:50} has $28$ curve fibres, all at zero coupling: the four classes
\[
(\bar\al,\bar\be,\bar\ga;\bar B,\bar C)=(a_0,0,g_0;B_0,C_0),\qquad a_0,g_0\in\{0,1\},
\]
with $B_0=0$ if $a_0=1$ and $B_0=\frac12$ if $a_0=0$, and $C_0$ likewise,
each with all seven $\bar r$. Let $p_0$ be the exact datum with these values, $\be=0$ and the given $m$: a product of two rank-one sums of Euler type. Appendix~\ref{note:10} expands $\la_1,\dots,\la_4$ at $p_0$ in the displacement $(a,b,c,e,\be)=(\al-a_0,B-B_0,\ga-g_0,C-C_0,\be)$, with $m$ an indeterminate that is not displaced, to second order and exactly (\path{curve_fibres.py}). In the class $(1,1)$, with $x=X/(1+X)$, $y=Y/(1+Y)$, $u=x(1-x)$, $s=1-2x$, $w=y(1-y)$, $t=1-2y$:
\begin{gather*}
\la_1=\tfrac{x+my}{24}+O(2),\qquad 48\la_2=u(2b-as)+m^2w(2e-ct)+m(1-x)(1-y)(xs+m^2yt)\,\be^2+\cdots,\\
-5760\la_3=7(us+m^3wt)+5(u^2a+m^3w^2c)+10m^2uw\,\be+\cdots,\\
11520\la_4=7\bigl(a\,us(1-12u)-2b\,u(1-6u)+m^4(c\,wt(1-12w)-2e\,w(1-6w))\bigr)\\
\hspace{14em}+10m^3uw\,st\,\be^2+\cdots;
\end{gather*}
the other classes are the same in the coordinate $1/x$ for a factor with $a_0=0$. The Taylor coefficients of every order are polynomials in $x,y,m$ with $7$-integral coefficients, because $\Psi_j$ is $7$-integral and $D=(1+X)(1+Y)+(\text{displacement})$ is a unit at unit letters.

\stmtgap
\noindent\textbf{Proposition 6.2a} (curve fibres; Appendix~\ref{note:10})\textbf{.} Let a datum satisfy (Z), (H2)--(H4), have unit letters at every place above $7$, and lie in one of the four product classes. Then its residue points (one for each embedding, by Lemma~3.2) lie in a set of at most two points, so $[K:\Q]\le2$.

\proofgap
\noindent\emph{Proof.} Let $d=\min(v_7(a),v_7(b),v_7(c),v_7(e))$ and $d_\be=v_7(\be)$ (possibly infinite). $\la_1$ has no first-order term, $\la_2$ none linear in $\be$, and every first-order term of $\la_4$ is divisible by $7$. The least valuations of $\la_2,\la_3,\la_4$ are therefore $\min(d,2d_\be)$, $1$ and $\min(d+1,2d_\be)$, all smaller than $3\min(d,d_\be)$, where the third-order terms begin, and smaller than the other second-order terms except where the table of Appendix~\ref{note:10} says ``second order''. Dividing by these powers of $7$ and reducing gives polynomials $E_2,E_3,E_4$ in the coordinates, depending on the regime of $(d,d_\be)$ and on the leading digits; Section~\ref{n10:s:3} lists the eight regimes, and the inequalities above show that they exhaust all $(d,d_\be)$. At every embedding the residue point satisfies $E_1\colon x+\bar my=24\bar r$ and $E_2=E_3=E_4=0$. For every class, regime, leading digits and $\bar r$, \path{curve_fibres.py} computes the gcd of the restrictions of $E_2,E_3,E_4$ to the line $E_1$, off $x,y\in\{0,1\}$; its degree is the length of the support. The largest length is $2$ ($436{,}884$ systems per slice; $38$ of length $2$, all at $d=1$). The residue points of distinct embeddings are distinct (Lemma~3.2), so there are at most two. \hfill$\square$
\qedgap

\subsection{The zero-coupling case}\label{n52:s:4}
\stmtgap
\noindent\textbf{Theorem 6.2.} Let $(P;x,y)$ satisfy (Z), (H2)--(H4), with unit letters at every place above $7$. Then $r\in\Z_{(7)}$, every place is at a determinant-unit point, and $[K:\Q]\le2$.

\proofgap
\noindent\emph{Proof.} Corollary~6.1a. If the census fibre of $(\bar P,\bar r)$ is finite, Theorem~4.1 gives $[K:\Q]\le2$; otherwise it is one of the $28$ curve fibres, and Proposition~6.2a applies. \hfill$\square$
\qedgap
\subsection{Checks and files}\label{n52:s:6}
\path{corner_m2.py} (a few seconds; parts~1--4 for each of the four values of $m$) is new. \path{curve_fibres.py} checks the calculation of Appendix~\ref{note:10} and was rerun for this section from an empty \path{out} directory (about eight minutes; it rebuilds the Taylor tables and checks them against exact evaluation at $480$ displaced data, and runs the census of supports for the residues $2,3,4,5$ of $m$; the expansion has $m$ indeterminate and not displaced, so it applies to $m$ exact).

\section{Shift poles on coupled residues}\label{note:53}

This section treats a $7$-integral matrix with $\be$ a unit at $7$, shifts with a pole at $7$, $m\in\{2,\frac12,-2,-\frac12\}$ exact, letters that are units above $7$. Every finite input is recomputed for the four residues of $m$, and the universal forms are computed independently.
\begin{itemize}
\item \emph{Theorem~7.1.} Every place above $7$ lies at an admissible root of the determinant cubic, with $v(D)>0$; at a simple root it lies at the \emph{soft point}, where the direction of the pole of the shifts meets the conic.
\item \emph{Corollary~7.2.} If the residue has no repeated admissible root, all places lie at one rational point of local length $3$ and $[K:\Q]\le3$; if it has one, $[K:\Q]\le4$. If $x$ and $1-x$ are units of $K$, then $[K:\Q]=3$. In particular a datum with four global units has $[K:\Q]=3$ in this row.
\item \emph{What is used.} The weighted identity of Lemma~7.3 (proved below by counting diagrams with $m$ exact), the universal forms $\mathcal C_j$ modulo $7$ (Lemma~7.4, recomputed here from Gaussian moments), three computations per residue class (Lemma~7.5), and valuation arguments, which are written out in full.
\end{itemize}

\subsection{Setting}\label{n53:s:1}
Notation is that of Sections~3--5. Put $h=\al+X$, $D=h(\ga+Y)-m\be^2$, and let $q$ be the determinant cubic of Section~\ref{note:51}. The case is:
\begin{itemize}
\item[(S)] $m\in\{2,\frac12,-2,-\frac12\}$; $\al,\be,\ga\in\Z_{(7)}$ with $\be$ a unit; $B,C\in\Q$ with $k=-\min(v_7(B),v_7(C))>0$; $(u,v)=7^k(B,C)$, integral and not both divisible by $7$; $S=\be u-hv$ and $\eta=D/7^k$.
\end{itemize}
The class $(\bar u:\bar v)\in\mathbb P^1(\F_7)$ is the \emph{direction} of the pole. If $u,v$ are units, the point $\bar h=\bar\be\bar u/\bar v$ of the conic $D=0$, where $S\equiv0$, is the \emph{soft point}. The datum satisfies (H2)--(H4) of Section~\ref{note:51} with this $m$, and $\p$ denotes a place above $7$ at which $x,1-x,y,1-y$ are units. Valuations have $v(7)=1$.

\subsection{The weighted forms}\label{n53:s:2}
The coefficients are defined by
\[
 \sum_{j\ge1}\la_j\varepsilon^j=\log\mathbf E\exp\Bigl(\sum_{n\ge1}U_n(w)\,\varepsilon^{n/2}\Bigr),
\]
where $w=(w_1,w_2)$ is Gaussian with covariance $H^{-1}$, $H=\sm{h}{m\be}{m\be}{m(\ga+Y)}$, $\det H=mD$, and $U_n$ is the vertex defined in Section~\ref{n59:sec:set}. It combines $w_1^\kappa$ and $w_2^\kappa$ with $\kappa\le n+2$, $\kappa\equiv n\pmod2$, with coefficients that are polynomials in $X$, respectively in $Y$ and $m$. The shifts occur only in $U_1$, in $-(Bw_1+mCw_2)$. The cubic part of $U_1$ is $\tfrac16X(1+X)w_1^3+\tfrac16m^2Y(1+Y)w_2^3$, and the quartic part of $U_2$ is $-\tfrac1{24}\bigl(P(X)w_1^4+m^3P(Y)w_2^4\bigr)$ with $P(t)=t(1+t)(1+2t)$. So $\la_j$ is a sum over connected diagrams whose vertices are monomials of the $U_n$, with $\sum n=2j$, and whose edges are entries of $H^{-1}$.

\paragraph{A soft and a stiff mode.} Write $w=\xi\,(1,0)+\sigma\,(-m\be,h)$. Then
\[
 w^{T}Hw=h\,\xi^2+mhD\,\sigma^2 ,
\]
so $\xi$ and $\sigma$ are independent with variances $1/h$ and $1/(mhD)$. A vertex becomes a sum of monomials $\xi^a\sigma^b\varepsilon^{n/2}$ with $a+b\le n+2$, and $D$ occurs in a denominator only through the $\sigma$-edges, of which a diagram has $\tfrac12\sum b_v$. Since $\sum n_v=2j$,
\begin{equation}\label{n53:count}
\begin{gathered}
 D^{3j}\cdot(\text{diagram})=D^{\,\sum_v d_v}\cdot(\text{vertex coefficients})\cdot(\text{powers of }m\text{ and }h),\\
 d_v=\tfrac12(3n_v-b_v)\ \ge\ n_v-1\ \ge0 .
\end{gathered}
\end{equation}
The coefficients are polynomials in $h^{\pm1}$ and $D$, because $X=h-\al$ and $Y=(D+m\be^2)/h-\ga$. The shift vertex is $-B\,\xi+m(\be B-hC)\,\sigma$: a $\xi$-leaf with $d=\tfrac32$, or a $\sigma$-leaf with $d=1$.

For $j\ge1$ let
\[
 \mathcal C_j(L,T,W)=\bigl[s^{2j}\bigr]\log\mathbf E\exp\bigl(s(LZ+TZ^3)+s^2WZ^4\bigr),
\]
$Z$ a standard Gaussian: forms of degree $2j$ when $L,T$ have degree $1$ and $W$ degree $2$, with $7$-integral coefficients for $j\le4$. For instance $\mathcal C_2=L^3T+18L^2T^2+6L^2W+135LT^3+96LTW+405T^4+450T^2W+48W^2$.

\stmtgap
\noindent\textbf{Lemma 7.3}\textbf{.} Let $U=DB$, $V=DC$, and
\begin{gather*}
 L=h(\be U-hV)=h\eta S,\qquad T=\frac q6,\qquad H=\frac{\be X(1+X)\,q'(h)\,h}{24}.
\end{gather*}
\begin{itemize}
\item[(a)] $\Psi_j$ has degree $j+1$ in $(B,C)$, and its part of degree $i$ is divisible by $D^i$. With $Q_{j,i}$ the quotient, a form of degree $i$ in the shifts,
\[
 \Psi_j=\sum_{i=0}^{j+1}\eta^{\,i}\,Q_{j,i}(u,v).
\]
\item[(b)] \emph{Edge identities.} $Q_{1,2}=(mS^2+Du^2)/(2h)$, and for all $j$, in the variables $U,V$,
\[
 h^{3j}\Psi_j\big|_{D=0}=m^j\,\mathcal C_j(L,T,0).
\]
For instance $Q_{2,3}|_{D=0}=m^2qS^3/(6h^3)$ and $Q_{3,4}|_{D=0}=m^3q^2S^4/(8h^5)$.
\item[(c)] \emph{Weighted identity.} Give $U,V,q$ weight $1$ and $D$ weight $2$. Then
\[
 h^{3j}\Psi_j=m^j\,\mathcal C_j(L,T,HD)+\mathcal E_j ,
\]
where all terms of $\mathcal E_j$ have weight at least $2j+1$. Precisely: the coefficient of $U^aV^bD^c$ in $\mathcal E_j$, a polynomial in $h$, is divisible by $q^{\,2j+1-a-b-2c}$ when this exponent is positive. For $j\le4$ and $\bar q\ne0$ the quotients are $7$-integral.
\item[(d)] \emph{Soft ideal.} For $j\ge2$, $Q_{j,i}(u,v)$ lies in the $i$th power of the ideal $(S,D)$ of the polynomials in $h^{\pm1},D,u,v$.
\end{itemize}

\proofgap
\noindent\emph{Proof.} (a) By \eqref{n53:count} every shift leaf brings a factor $D$. A diagram other than the pair of two leaves (which has $j=1$, $i=2$) stays connected when its $i$ shift leaves are removed. If $V'$ vertices remain, they have at least $2(V'-1)+i$ legs and at most $\sum(n_v+2)=2j-i+2V'$. So $i\le j+1$.

(b) In the variables $U,V$ the two leaves have coefficients $-U/D$ and $m(\be U-hV)/D$, so in \eqref{n53:count} they count with $d-1=\tfrac12$ and $0$. A term without $D$ therefore comes from a diagram all of whose vertices have $d=0$ after this change: $\sigma$-leaves and vertices $\sigma^3$. On $\sigma^3$ the cubic part of $U_1$ is
\begin{equation}\label{n53:cubic}
 \tfrac16m^2\bigl(q+(2m\be^2+(1-2\ga)h)\,hD+hD^2\bigr).
\end{equation}
So $D^{3j}\la_j$ at $D=0$ is $D^{3j}$ times the coefficient of $\varepsilon^j$ for one Gaussian variable $\sigma$ of variance $1/(mhD)$ and the exponent $\varepsilon^{1/2}\bigl(m(\be U-hV)\sigma/D+\tfrac16m^2q\,\sigma^3\bigr)$. With $\sigma=Z/(mhD)^{1/2}$ and the homogeneity of $\mathcal C_j$ this is $m^jh^{-3j}\mathcal C_j(L,T,0)$. The pair of two leaves gives $Q_{1,2}$: two $\sigma$-leaves give $mS^2/(2hD)$ and two $\xi$-leaves give $u^2/(2h)$, to be multiplied by $D$.

(c) Count weights in \eqref{n53:count}, with the leaves in the variables $U,V$. A vertex $(n,a,b)$ whose coefficient has weight $\omega$ adds $3n-b+\omega=n+e$ to the weight, with the excess $e=2n-b+\omega$; the total is $2j+\sum e_v$. For $n\ge2$, $2n-b\ge n-2\ge0$, with equality only for $\sigma^4$ in $U_2$. For $n=1$ the vertices are: $\sigma^3$, with $2n-b=-1$ and, by \eqref{n53:cubic}, a coefficient of weight at least $1$, so $e=0$ for the term with $q$; $\xi\sigma^2$, with coefficient $c=\tfrac12m^2\be^2X(1+X)$ and $e=0$; $\xi^2\sigma$ and $\xi^3$, with $e\ge1$; the $\sigma$-leaf, with $2n-b=1$ and coefficient of weight $-1$, so $e=0$ (its part without shifts has $e=1$); and the $\xi$-leaf, with $e\ge1$. So every term has weight at least $2j$, and the terms of weight $2j$ come from diagrams made of $\sigma$-leaves, $\sigma^3$ with coefficient $\tfrac16m^2q$, $\xi\sigma^2$, and $\sigma^4$ with its coefficient at $D=0$. In these every $\xi$-edge joins two vertices $\xi\sigma^2$, and summing over the stiff mode replaces such a pair by a vertex $(c^2/2h)\sigma^4$. What is left is one Gaussian variable with the exponent of (b) plus $\varepsilon\,g\,\sigma^4$,
\[
 g=-\tfrac1{24}\bigl(m^4\be^4P(X)+m^3h^4P(Y_0)\bigr)+\frac{m^4\be^4X^2(1+X)^2}{8h},\qquad Y_0=\frac{m\be^2}h-\ga ,
\]
and as in (b) its coefficient of $\varepsilon^j$ is $m^j(hD)^{-3j}\mathcal C_j(L,T,(gh/m^3)D)$. Finally $gh/m^3\equiv H$ modulo $q$: on $q=0$ one has $h^3Y_0(1+Y_0)=m\be^3X(1+X)$, and then $24g/m^3=\be X(1+X)q'(h)$ by direct computation. Replacing $gh/m^3$ by $H$ changes only terms of weight at least $2j+1$. The quotients are integral by Gauss's lemma, because the coefficients of $\Psi_j$ are (Lemma~3.1).

(d) A $\sigma$-leaf brings the factor $S$ and $d=1$. A $\xi$-leaf has $d=\tfrac32$ and is joined to a $\xi$-leg of another vertex $v$, which for $j\ge2$ is not a leaf; if $v$ has $a_v$ legs $\xi$, then $d_v=\tfrac12(3n_v-\kappa_v+a_v)\ge\tfrac12a_v$. So with $i_\sigma$ and $i_\xi$ leaves of the two kinds, $\sum d_v\ge i_\sigma+\tfrac32i_\xi+\tfrac12i_\xi=i+i_\xi$, and the diagram contributes to $Q_{j,i}$ a multiple of $S^{i_\sigma}D^{i_\xi}$. \hfill$\square$
\qedgap
\noindent The two identities behind (b) and (c), the quadratic form in $(\xi,\sigma)$ and the cubic vertex on $\sigma^3$ and $\xi\sigma^2$, and the congruence $gh/m^3\equiv H$ modulo $q$, are checked symbolically in $\al,\be,\ga,m$ by part~1 of \path{shift_poles.py}; the identity of (c) with its divisibilities is checked for every residue class of each slice (part~3a) and at random rational parameters (part~4).

\subsection{Finite inputs}\label{n53:s:3}
\stmtgap
\noindent\textbf{Lemma 7.4} (universal forms modulo $7$; \path{cforms_check.py})\textbf{.}
\begin{enumerate}[label=(\alph*)]
\item $\mathcal C_j(L,0,0)=0$ for $j\ge2$; $\partial_T\mathcal C_2(L,0,0)=L^3$, $\partial_T\mathcal C_3(L,0,0)=0$, $\partial_W\mathcal C_3(L,0,0)=L^4$; the coefficients of $T^4$ and $W^2$ in $\mathcal C_2$ are $405$ and $48$, units at $7$.
\item $c_2(z)=\mathcal C_2(z,1,0)\equiv z^3+4z^2+2z+6$ and $c_3(z)=\mathcal C_3(z,1,0)\equiv z\,c_2(z)+5\pmod7$.
\item $P_j(t,z)=\mathcal C_j(1,t,z)$: over $\ov\F_7$ the common zeros of $P_2,P_3$ are $(0,0)$, where the Jacobian is $1$, and five points with $z\ne0$, at which $P_4\ne0$.
\item $\gcd\bigl(\mathcal C_2(0,1,\zeta),\mathcal C_3(0,1,\zeta)\bigr)\equiv(\zeta-1)^2\pmod7$.
\item With $F_j=\mathcal C_j(p,1,1+Z)$: $F_2$ has no constant or linear part modulo $7$, and its quadratic part is $6Z^2+5Zp+3p^2$ modulo $7$. The constant of $F_3$ is $7$ times a unit, and $F_3$ has no linear or quadratic part modulo $7$. The constant of $F_4$ is divisible by $49$, its linear part is $7(2p+5Z)$ modulo $49$, and its quadratic and cubic parts vanish modulo $7$. If $Z=\lambda p$ with $\lambda\in\{1,4\}$ and $7/p^3$ is replaced by its value forced by $F_3=0$ to leading order, the residue of $F_4/p^4$ is $\lambda$, not $0$.
\end{enumerate}

\stmtgap
\noindent\textbf{Lemma 7.5} (per residue class; \path{shift_poles.py}, part~3)\textbf{.} For each residue $\bar m\in\{2,3,4,5\}$ and each of the $294$ coupled matrix residues:
\begin{enumerate}[label=(\alph*)]
\item \emph{(determinant-unit support)} for each of the $8$ directions and each $\rho\in\F_7$, the polynomials $E_0=Q_{1,2}(\bar u,\bar v)-\rho D$, $Q_{2,3}(\bar u,\bar v)$, $Q_{3,4}(\bar u,\bar v)$, $Q_{4,5}(\bar u,\bar v)$ have no common zero over $\ov\F_7$ off $X(1+X)Y(1+Y)D=0$ ($16{,}464$ fibres; the first three alone have a rational common point in $664$ of them, and $Q_{4,5}$ removes all);
\item \emph{(soft point)} at each soft point that is not a root of $\bar q$, the forms $\Sigma_2,\Sigma_3,\Sigma_4$ defined in the proof below have no common zero in $\mathbb P^2(\ov\F_7)$, and every $Q_{j,i}$, $j\ge2$, has no term of degree below $i$ in $(s,D)$ at the soft point;
\item \emph{(congruence for $k=1$)} $q$ divides $\sum_c6^{9-2c}H^{4-c}A_c$ modulo $7$, where $A_c$ is the quotient by $q^{9-2c}$ of the coefficient of $D^c$ in $\mathcal E_4$ (all $292$ residue classes with $\bar q\not\equiv0$ as a constant; for the other $2$ the condition is void).
\end{enumerate}
These are statements about reductions modulo $7$ of polynomials with $7$-integral coefficients, so they depend only on the residues, and the program checks them at integer representatives.

\subsection{The theorem}\label{n53:s:4}
\stmtgap
\noindent\textbf{Theorem 7.1.} Under (S) and (H2)--(H4), let $\p$ have unit letters and $\delta=v(D)$. Then (i) $\delta>0$; (ii) $\bar h$ is an admissible root of $\bar q$; (iii) if $\bar h$ is a simple root, it is the soft point, and $\delta\le2k$.

\proofgap
\noindent\emph{Proof.} The polynomials $Q_{j,i}$ of Lemma~7.3(a) have $7$-integral coefficients (Gauss's lemma, since $\Psi_j$ is $7$-integral and $D$ is primitive), and $h$ is a unit when $\delta>0$.

\emph{(i).} Let $\delta=0$, so $v(\eta)=-k$. Dividing $\Psi_1=rD^3$ by $\eta^2$ gives $Q_{1,2}+\eta^{-1}Q_{1,1}+\eta^{-2}Q_{1,0}=7^{2k}rD$, so $7^{2k}r$ is integral; let $\rho$ be its residue. Dividing $\Psi_j=0$ by $\eta^{j+1}$ gives $Q_{j,j+1}(u,v)\equiv0$ modulo $\p$ for $j=2,3,4$. So the residue of $(X,Y)$ is a common zero of the four polynomials of Lemma~7.5(a) for the direction of $(u,v)$; scaling $(u,v)$ by a unit only rescales $\rho$. Lemma~7.5(a) says there is none.

\emph{(ii).} Let $\delta>0$ and $\bar q(\bar h)\ne0$, so $T=q/6$ is a unit.

If $\delta\ge k$: $U=\eta u$, $V=\eta v$ and $L$ are integral. By Lemma~7.3(b) every term of $h^{3j}\Psi_j-m^j\mathcal C_j(L,T,0)$, as a polynomial in $U,V,D$, contains $D$; so modulo $\p$, $h^{3j}\Psi_j\equiv m^jT^{2j}c_j(L/T)$. By Lemma~7.4(b), $c_2$ and $c_3$ have no common zero.

If $\delta<k$ and $S$ is a unit: by Lemma~7.3(b), $Q_{2,3}\equiv m^2qS^3/(6h^3)\not\equiv0$ modulo $\p$, so $\eta^3Q_{2,3}$ has valuation $3(\delta-k)$, while $\eta^iQ_{2,i}$ has valuation at least $i(\delta-k)>3(\delta-k)$ for $i\le2$. So $\Psi_2\ne0$.

If $\delta<k$ and $S\equiv0$: then $u,v$ are units and $\bar h$ is the soft point $h_s$. Let $\hat h_s=\be u/v$ and $s=h-\hat h_s$, so $S=-vs$ and $(S,D)=(s,D)$. By Lemma~7.3(d), $Q_{j,i}=\Phi_{j,i}(s,D)+O\bigl((s,D)^{i+1}\bigr)$ for $j\ge2$, with $\Phi_{j,i}$ the form of degree $i$ at the soft point and integral coefficients. Put $\ell=\eta s$ and $\omega=\eta D$; then $v(\ell),v(\omega)>v(\eta)$, and
\[
 \Psi_j=\Sigma_j(\ell,\omega)+\eta^{-1}\cdot(\text{a power series in }\ell,\omega\text{ with integral coefficients}),\qquad \Sigma_j=\sum_i\Phi_{j,i},
\]
because $\eta^i(s,D)^{i+1}=\eta^{-1}(\ell,\omega)^{i+1}$. If $\ell,\omega$ are integral, their residues are a common zero of $\Sigma_2,\Sigma_3,\Sigma_4$, since $v(\eta^{-1})>0$. If not, let $\mu=\min(v(\ell),v(\omega))<0$; then $\Phi_{j,j+1}(\ell,\omega)$ has valuation at least $(j+1)\mu$, the forms of lower degree more, and the remainder at least $(k-\delta)+(j+2)\mu>(j+1)\mu$, because $\mu>v(\eta)=\delta-k$. So the point $(\ell:\omega)$ is a common zero of the top forms. Either way $\Sigma_2,\Sigma_3,\Sigma_4$ have a common zero in $\mathbb P^2(\ov\F_7)$, against Lemma~7.5(b).

\emph{(iii).} Let $\bar h=h_0$ be a simple admissible root and $\hat h_0$ the root of $q$ in the unramified extension that lifts it; $q'(\hat h_0)$ and $H$ are units. Suppose first that $S$ is a unit (the point is not the soft point).

\emph{$0<\delta\le k$.} Put $e=7^k/D=\eta^{-1}$, integral, and $G_2=e^3\Psi_2=\sum_ie^{3-i}Q_{2,i}$, $G_3=e^4\Psi_3=\sum_ie^{4-i}Q_{3,i}$. With $u,v,e$ fixed at their values at $\p$, these are power series in $h-\hat h_0$ and $D$ with integral coefficients. At $(\hat h_0,0)$ they vanish: by Lemma~7.3(b) each $Q_{j,i}$ at $D=0$ is a coefficient of $h^{-3j}m^j\mathcal C_j(L,T,0)$, and $\mathcal C_j(L,0,0)=0$ for $j\ge2$ (Lemma~7.4(a)). By Lemma~7.3(b), (c) and Lemma~7.4(a), at $(\hat h_0,0)$
\[
 \partial_hG_2=\frac{m^2q'S^3}{6h^3},\qquad\partial_hG_3=0,\qquad\partial_DG_3=\frac{m^3HS^4}{h^5};
\]
all other terms of the sums contribute derivatives divisible by $T$. The Jacobian determinant is a unit, so by Hensel's lemma $(\hat h_0,0)$ is the only zero of $(G_2,G_3)$ in its residue polydisc, also over ramified extensions. The place gives a zero there with $D\ne0$, a contradiction.

\emph{$k<\delta<2k$.} Here $v(L)=\delta-k<\delta/2$. Write the terms of $h^{3j}\Psi_j=m^j\mathcal C_j(L,T,HD)+\mathcal E_j$ with $v(U),v(V)=\delta-k$ and $v(D)=\delta$. If $v(q)<\delta-k$, the term $405\,T^4$ of $\mathcal C_2$ has strictly the least valuation: the other terms of $\mathcal C_2$ contain $L$, or $W=HD$ with $v(W)=\delta>2v(q)$, and a term of $\mathcal E_2$ of weight $w$ has valuation at least $w\min(\delta-k,\delta/2)+\max(0,5-w)v(q)>4v(q)$. Otherwise put $t=T/L$, integral, and $z=HD/L^2$, of valuation $2k-\delta>0$. A term of $\mathcal E_j$ has valuation at least $(2j+1)(\delta-k)$ (use $v(q)\ge\delta-k$ and $\delta>2(\delta-k)$), so modulo $\p$
\[
 \frac{h^{3j}\Psi_j}{m^jL^{2j}}\equiv P_j(t,z),\qquad z\equiv0 .
\]
Since $P_2(t,0)=t^4c_2(1/t)$ and $P_3(t,0)=t^6c_3(1/t)$, Lemma~7.4(b) gives $t\equiv0$. Now take $\rho=(h-\hat h_0)/\eta$ and $\nu=D/\eta^2$ as variables, with $\eta$ (of positive valuation $\delta-k$) as a parameter. Then $T/\eta=\tfrac16(q'(\hat h_0)\rho+O(\eta\rho^2))$, and $h^{3j}\Psi_j/(m^j\eta^{2j})=\mathcal C_j(hS,T/\eta,H\nu)+\eta\cdot(\text{integral})$ is a power series in $(\rho,\nu)$ with integral coefficients. It vanishes at $\rho=\nu=0$ (that is $h=\hat h_0$, $D=0$, where $\mathcal C_j(L,0,0)=0$), and its reduction is $P_j$ after the unit linear change $t=q'\rho/(6hS)$, $z=H\nu/(hS)^2$. The Jacobian of $(P_2,P_3)$ at $(0,0)$ is $1$ (Lemma~7.4(c)), so $(0,0)$ is the only zero in the residue disc of $(\rho,\nu)=(0,0)$, which contains the place; there $\nu=0$, that is $D=0$, a contradiction.

\emph{$\delta=2k$.} Now $z$ is a unit, since $v(L)=k$. The estimates of the previous case still hold with $\delta=2(\delta-k)$: $v(q)\ge\delta-k$ (otherwise $405T^4$ is alone), and every term of $\mathcal E_j$ has valuation at least $(2j+1)(\delta-k)$. So $h^{3j}\Psi_j/(m^jL^{2j})\equiv P_j(t,z)$ modulo $\p$. So $(t,z)$ is a common zero of $P_2,P_3$ with $z\ne0$, and $P_4\ne0$ there (Lemma~7.4(c)): $\Psi_4\ne0$.

\emph{$\delta>2k$.} Here $S$ need not be a unit. Since $v(U),v(V)\ge\delta-k>\delta/2$, the terms of $\mathcal C_2$ containing $L$ have valuation above $4\min(v(q),\delta/2)$; if $v(q)<\delta/2$, the term $405T^4$ is alone, and if $v(q)>\delta/2$ the term $48W^2$ is alone (Lemma~7.4(a)). So $v(q)=\delta/2$ and $\zeta=HD/T^2$ is a unit; by Lemma~7.4(d), $\zeta\equiv1$. Put $p=L/T$, $Z=\zeta-1$, and $F_j=\mathcal C_j(p,1,1+Z)$, so that $h^{3j}\Psi_j/(m^jT^{2j})=F_j+\mathcal E_j/(m^jT^{2j})$, where the last term has valuation at least $\delta/2>k$. The local length at the simple root is $3$ (Lemma~5.5(F7)), so the ramification index is at most $3$ and positive valuations are at least $\frac13$. By Lemma~7.4(e), $F_3$ is $7$ times a unit plus terms of degree at least $3$ in $(p,Z)$ modulo $7\cdot(p,Z)$; so $\min(v(p),v(Z))=\frac13$. The quadratic part of $F_2$ then gives $v(p)=v(Z)=\frac13$ and $Z/p\equiv1$ or $4$. Hence $v(L)=v(T)+\frac13=\frac\delta2+\frac13$, and since $v(L)=\delta-k+v(S)$ with $v(S)\in\frac13\Z_{\ge0}$ and $\delta/2>k$, we get $v(S)=0$, $\delta=2k+\frac23$ and $v(q)=k+\frac13$. In $F_4$ the terms of valuation $\frac43$ are $7(2p+5Z)$ and the quartic part, and by Lemma~7.4(e) their sum divided by $p^4$ has residue $\lambda\ne0$. The other terms of $F_4$ are larger, and the error $\mathcal E_4/(m^4T^8)$ has valuation at least $k+\frac13>\frac43$ for $k\ge2$. For $k=1$ the terms of the error of valuation $\frac43$ can only be those of $\mathcal E_4$ free of $U,V$ (each factor $U$ or $V$ has valuation $\delta-k>\delta/2$), namely $\sum_cA_cq^{9-2c}D^c$. With $D=\zeta T^2/H$ and $q=6T$ they give $T^9H^{-4}\sum_c6^{9-2c}H^{4-c}\zeta^cA_c$. Since $\zeta\equiv1$ and $q$ divides $\sum_c6^{9-2c}H^{4-c}A_c$ modulo $7$ (Lemma~7.5(c)), with $v(q)>0$, the sum has positive valuation, and the error has valuation above $\frac43$ in this case too. This is the argument of \cite{HB} with $m$. So $\Psi_4\ne0$.

So a simple root that is not the soft point carries no place, and the soft point carries none with $\delta>2k$. \hfill$\square$
\qedgap
\stmtgap
\noindent\textbf{Corollary 7.2.} Suppose moreover that the letters are units at every place above $7$.
\begin{enumerate}[label=(\alph*)]
\item If the matrix residue has no repeated admissible root, $\bar q$ has a rational simple admissible root $h_0$ with $\bar\be\bar u=h_0\bar v$; all places lie over the point $(X,Y)=(h_0-\bar\al,\ \bar m\bar\be^2/h_0-\bar\ga)$; and $[K:\Q]\le3$.
\item If it has a repeated admissible root, all places lie over it and $[K:\Q]\le4$.
\item In both cases, if $x$ and $1-x$ are units of $K$, then $[K:\Q]=3$.
\end{enumerate}
\proofgap
\noindent\emph{Proof.} By Theorem~7.1 every place lies over an admissible root, at a simple root only at the soft point, which is a single rational point. The local Nahm length is $3$ at a simple admissible root (Lemma~5.5) and $4$ at a repeated one (Proposition~5.10), and Lemma~5.3 bounds the sum of the local degrees over one rational point by the local length. For (c), let $n=[K:\Q]$ and $X_0\in\F_7$ the value of $X$ at the point; all embeddings reduce $X$ to $X_0$, so the norms of the units $X$ and $1+X$ give $X_0^n\equiv\pm1$ and $(1+X_0)^n\equiv\pm1$. For $n=1,2,4$ this forces $X_0,1+X_0\in\{\pm1\}$, because $-1$ is not a square modulo $7$, and that is impossible; for $n=3$ every unit of $\F_7$ has cube $\pm1$. \hfill$\square$
\qedgap
\emph{Counts} (the same for $\bar m=2,3,4,5$). The $278$ residues without a repeated root have $264$ admissible roots, $92$ of them rational, and each rational root is the soft point of exactly one direction. So $92$ of the $278\cdot8$ pairs (residue, direction) allow a place.

\subsection{Checks and files}\label{n53:s:5}
\path{cforms_check.py} (a few seconds) computes $\mathcal C_1,\dots,\mathcal C_4$ from the moments of a Gaussian with sympy and checks Lemma~7.4 with python-flint; it shares no code with \path{shift_poles.py}. \path{shift_poles.py} was rerun for $\bar m=2,3,4,5$ from an empty \path{out} directory (about six minutes): part~1 the symbolic identities of the proof of Lemma~7.3, part~3 Lemma~7.5 and the weighted identity in every class, part~4 the weighted identity at random rational parameters, and part~5 end-to-end tests of the interface and the soft point against exact values of $\Psi_j$. All checks hold.

\section{Zero coupling with a shift pole}\label{note:54}

This section treats a $7$-integral matrix with $\be\equiv0\pmod7$, shifts with a pole at $7$, and $m\in\{2,\frac12,-2,-\frac12\}$ exact.
\begin{itemize}
\item \emph{Theorem~8.1.} A place above $7$ with unit letters lies at the corner $(X,Y)\equiv(-\al,-\ga)$, and $\bar\al,\bar\ga$ are not both in $\{2,4,6\}$. There $v(\al+X)=\frac12$ if $\bar\al\in\{2,4,6\}$ and $v(\al+X)>\frac12$ if $\bar\al\in\{3,5\}$; the same for $\ga$ and $Y$.
\item \emph{Corollary~8.2.} Suppose the letters are units at every place above $7$. There is no datum unless one of $\bar\al,\bar\ga$ is in $\{3,5\}$ and the other is not $0$ or $1$; then $[K:\Q]\le4$. If one of them is in $\{2,4,6\}$, $[K:\Q]$ is $2$ or $4$, and there is no datum if $x$ and $1-x$ are units of $K$. If both are in $\{3,5\}$ and $x$, $1-x$ are units of $K$, then $[K:\Q]=3$.
\item \emph{New inputs.} The expansion at the corner is checked with all matrix entries and shifts indeterminate (Lemma~8.A), and the exchange of the two variables is verified as an identity of the $\Psi_j$ (Lemma~8.C(d)). The valuations at the corner are proved from the Nahm equations themselves rather than from their logarithm (Lemma~8.B).
\end{itemize}
In particular a datum of this kind with four global units has $[K:\Q]=3$, or does not exist.

\subsection{Setting}\label{n54:s:1}
Notation is that of Section~\ref{note:53}. The case is
\begin{itemize}
\item[(ZS)] $m\in\{2,\frac12,-2,-\frac12\}$, and $\al,\be,\ga\in\Z_{(7)}$ with $\be\equiv0\pmod7$. The shifts $B,C\in\Q$ have a pole: $k=-\min(v_7(B),v_7(C))$ is positive, and $(u,v)=7^k(B,C)$ are integral, not both divisible by $7$.
\end{itemize}
Put $h_1=\al+X$, $h_2=\ga+Y$, $D=h_1h_2-m\be^2$, $\eta=D/7^k$, $\ka_1=\al(\al-1)$, $\ka_2=\ga(\ga-1)$ and $s=v(\be)\ge1$. The datum satisfies (H2) and (H4) of Section~\ref{note:51}: the cleared Nahm equations up to sign, with $N$ prime to $7$; and $D\ne0$, $\Psi_1=rD^3$, $\Psi_2=\Psi_3=\Psi_4=0$. A place $\p\mid7$ has \emph{unit letters} if $x,1-x,y,1-y$, equivalently $X,1+X,Y,1+Y$, are units at $\p$; valuations have $v(7)=1$. Since $\be\equiv0$, such a place is of one of three kinds: $h_1,h_2$ are units (then so is $D$); exactly one of them is a unit (an \emph{edge}); neither is (the \emph{corner}). At the corner $\bar\al,\bar\ga\notin\{0,1\}$, so $\ka_1,\ka_2$ are units. For $m$ in the row, $\bar m\in\{2,4,5,3\}$.

\subsection{Inputs}\label{n54:s:2}
\noindent\textbf{Lemma 8.A} (the expansion at the corner with shifts; \path{corner_shift_m2.py})\textbf{.} With $\al,\be,\ga,B,C$ indeterminate and $m$ exact, write $\Psi_j$ as a polynomial in $h_1,h_2,\be,\al,\ga,B,C$. For $j=1,2,3$ it has degree at most $j+1$ in $(B,C)$, and its part of degree $i$ in $(B,C)$ has no monomial of degree below $3j+i$ in $(h_1,h_2,\be)$. With $S_1=h_2B-m\be C$ and $S_2=h_1C-\be B$, its parts of degree $3j+i$ for $(j,i)=(2,3)$ and $(3,4)$ are
\begin{align*}
 \Phi_{2,3}&=-\tfrac16D^3\bigl(\ka_1S_1^3+m^2\ka_2S_2^3\bigr),\\
 \Phi_{3,4}&=\tfrac18D^4\bigl(\ka_1^2S_1^4h_2-2m^2\ka_1\ka_2\,\be\,S_1^2S_2^2+m^3\ka_2^2S_2^4h_1\bigr).
\end{align*}
All coefficients are $7$-integral, because those of $\Psi_j$ are (Lemma~3.1). These statements are checked exactly for each of the four values of $m$.

\medskip
\noindent\textbf{Lemma 8.B} (the Nahm equations at the corner)\textbf{.} Assume (H2), and let $\p$ be a place at the corner with unit letters. Then $v(h_1)\ge\frac12$ and $v(h_2)\ge\frac12$; moreover $v(h_1)=\frac12$ if $\bar\al\in\{2,4,6\}$ and $v(h_1)\ge\frac34$ if $\bar\al\in\{3,5\}$, and the same holds for $\ga$ and $h_2$. The local Nahm length at the corner is $4$.

\proofgap
\noindent\emph{Proof.} For a principal unit $w$ and $c\in\Z_7$, $w^c$ is the binomial series; it is multiplicative in $w$, and $\log w^c=c\log w$. Write $\langle\cdot\rangle$ for the principal part. By Lemma~5.3(a), the point satisfies $g\,\varphi(h_1)=1$, where
\[
 \varphi(h)=\Bigl(1+\frac h{1-\al}\Bigr)^{\al-1}\Bigl(1-\frac h\al\Bigr)^{-\al},\qquad g=\langle1-\al\rangle^{\al-1}\langle-\al\rangle^{-\al}\langle y\rangle^{-\be};
\]
indeed $\langle1+X\rangle=\langle1-\al\rangle(1+h_1/(1-\al))$, $\langle X\rangle=\langle-\al\rangle(1-h_1/\al)$ and $\langle Y\rangle^{-\be}\langle1+Y\rangle^{\be}=\langle y\rangle^{-\be}$.

\emph{Step 1 (Newton polygon).} $\varphi\in\Z_7[[h]]$, and $\varphi=1+\varphi_2h^2+\varphi_3h^3+\cdots$ with no linear term and $\varphi_2=-1/(2\ka_1)$, because $(\log\varphi)'(0)=\frac{\al-1}{1-\al}+1=0$ and $(\log\varphi)''(0)=\frac1\al-\frac1{\al-1}=-\frac1{\ka_1}$. So $h_1$ is a root of $f=\varphi-g^{-1}$, a power series with integral coefficients, no linear term, a unit coefficient of $h^2$ and constant term $1-g^{-1}$. Its Newton polygon is the segment from $(0,v(g-1))$ to $(2,0)$ followed by a horizontal half-line, so every root of $f$ of positive valuation has valuation $\frac12v(g-1)$. Hence $v(h_1)=\frac12v(g-1)$.

\emph{Step 2 (the constant term).} Let $y_0=\ga/(\ga-1)$, the value of $y$ at $Y=-\ga$. Then $y\equiv y_0$ at $\p$, $\langle y\rangle=\langle y_0\rangle\,(y/y_0)$, and $g=g_0\,(y/y_0)^{-\be}$ with $g_0=\langle1-\al\rangle^{\al-1}\langle-\al\rangle^{-\al}\langle y_0\rangle^{-\be}\in1+7\Z_7$. Since the logarithm kills roots of unity and preserves valuations on $1+7\Z_7$,
\[
 v(g_0-1)=v(\log g_0)=v\bigl(L(\al)-\be\log y_0\bigr),\qquad L(a)=(a-1)\log(1-a)-a\log a .
\]
As $v(\be\log y_0)\ge2$, Lemma~6.B(a) gives $v(g_0-1)=1$ if $\bar\al\in\{2,4,6\}$ and $v(g_0-1)\ge2$ if $\bar\al\in\{3,5\}$. Next, $y/y_0-1=-h_2/(\ga(1+Y))$ has valuation $v(h_2)$, and $\be/7\in\Z_7$. Since $v((1+t)^7-1)\ge\min(1+v(t),7v(t))$, and $(1+t')^c-1$ has valuation at least $v(t')$ for $c\in\Z_7$,
\[
 v(g-g_0)=v\bigl((y/y_0)^{-\be}-1\bigr)\ge\min\bigl(1+v(h_2),\,7v(h_2)\bigr).
\]
\emph{Step 3 (the two variables together).} The second Nahm equation has the same form with $(\al,\be,X,y)$ replaced by $(\ga,m\be,Y,x)$, and $m\be$ is also divisible by $7$; so Steps~1 and~2 hold for $h_2$, with $v(h_1)$ in place of $v(h_2)$. Let $\mu=\min(v(h_1),v(h_2))>0$. Steps~1 and~2 give $2v(h_1)\ge\min(v(g_0-1),v(g-g_0))\ge\min(1,7\mu)$, and the same for $h_2$; so $2\mu\ge\min(1,7\mu)$. If $7\mu<1$ this says $2\mu\ge7\mu$, which is false; so $2\mu\ge1$. Then $v(g-g_0)\ge\frac32$, so $v(g-1)=1$ if $\bar\al\in\{2,4,6\}$ and $v(g-1)\ge\frac32$ if $\bar\al\in\{3,5\}$, and Step~1 gives the valuations of $h_1$.

\emph{Step 4 (length).} As power series in $(h_1,h_2)$ with integral coefficients, the first equation $g\varphi-1$ is congruent modulo $7$ to $a\,h_1^2+b\,h_2^7$ with $a$ a unit, because $g_0\equiv1$ and $(y/y_0)^{-\be}=((y/y_0)^7)^{-\be/7}\equiv1$ modulo $(7,h_2^7)$; likewise the second is congruent to $c\,h_2^2+d\,h_1^7$ with $c$ a unit. If $I\subset\F_7[[h_1,h_2]]$ is the ideal they generate, then $h_1^2\equiv-a^{-1}bh_2^7\equiv a^{-1}bc^{-1}d\,h_1^7h_2^5$ modulo $I$, so $h_1^2(1-a^{-1}bc^{-1}d\,h_1^5h_2^5)\in I$ and $h_1^2\in I$; likewise $h_2^2\in I$. So $I=(h_1^2,h_2^2)$, and the length is $4$. The centre $(-\al,-\ga)$ differs from the Teichm\"uller lift of the residue point by an element of $7\Z_7^2$, which does not change the reductions. \hfill$\square$
\qedgap
\noindent\textbf{Lemma 8.C} (finite inputs; \path{zero_poles.py}, parts~1 and~2, and \path{swap_m2.py})\textbf{.} Let $\bar m\in\{2,3,4,5\}$.
\begin{enumerate}[label=(\alph*)]
\item For each of the $49$ residues $(\bar\al,0,\bar\ga)$, each of the $8$ directions $(\bar u:\bar v)$ and each $\rho\in\F_7$, the polynomials $Q_{1,2}(\bar u,\bar v)-\rho D$, $Q_{2,3}(\bar u,\bar v)$, $Q_{3,4}(\bar u,\bar v)$, $Q_{4,5}(\bar u,\bar v)$ of Lemma~7.3(a), have no common zero over $\ov\F_7$ off $X(1+X)Y(1+Y)D=0$ ($2{,}744$ fibres; the first three have a rational common point in $92$ of them, none on $Q_{4,5}=0$).
\item Modulo $7$, $c_2(z)=\mathcal C_2(z,1,0)\equiv z^3+4z^2+2z+6$, $c_3(z)\equiv z^4+4z^3+2z^2+6z+5$ and $c_4(z)\equiv6z^5+z^4+4z^2+4z+6=6(z+6)(z+5)^2(z^2+4z+5)$; any two of them are coprime. The coefficients of $z^3$ in $c_2$ and of $z^4$ in $c_3$ are $1$ and $\frac92$.
\item For each class $(\bar\al,\bar\ga)$, exactly at $\be=0$ and with $h=h_1$, $S=-hv$: for $j=2,3,4$ every term of $Q_{j,i}$, written in $h^{\pm1},u,S,D$, has degree at least $i$ in $(S,D)$, and its terms of degree $i$ are the pure power of $S$, with the coefficient given by the edge identity (Lemma~7.3(b)), and, for $(j,i)=(2,3)$ only, the term $-X(1+X)u^3D^3/(6h^3)$.
\item With $\al,\be,\ga,B,C,X,Y$ indeterminate and $m\in\{2,\frac12,-2,-\frac12\}$, the exchange
\[
 (\al,\be,\ga,m;\,B,C;\,X,Y)\longmapsto(\ga,m\be,\al,1/m;\,C,B;\,Y,X)
\]
fixes $D$, and for $j\le4$
\[
 \Psi_j^{(1/m)}(\ga,m\be,\al;\,C,B;\,Y,X)=m^{-j}\,\Psi_j^{(m)}(\al,\be,\ga;\,B,C;\,X,Y).
\]
\end{enumerate}
The statements (a)--(c) concern reductions modulo $7$ of polynomials with $7$-integral coefficients and are checked at integer representatives of the classes; (d) is exact. In (d) the cleared Nahm equations are exchanged as well, and $N$ is unchanged. So the exchange maps a datum of the row to one of the row, with $r$ replaced by $r/m$, and it exchanges the two edges.

\subsection{The theorem}\label{n54:s:3}
\stmtgap
\noindent\textbf{Theorem 8.1.} Under (ZS), (H2) and (H4), let $\p$ have unit letters. Then
\begin{enumerate}[label=(\roman*)]
\item $D$ is not a unit at $\p$;
\item $\p$ is not on an edge, so it is at the corner;
\item $\bar\al$ and $\bar\ga$ are not both in $\{2,4,6\}$;
\item $v(h_1)=\frac12$ if $\bar\al\in\{2,4,6\}$ and $v(h_1)>\frac12$ if $\bar\al\in\{3,5\}$; the same for $\ga$ and $h_2$.
\end{enumerate}

\proofgap
\noindent\emph{Proof.} (iv) is Lemma~8.B. The polynomials $Q_{j,i}$, in $h^{\pm1},D,u,v$ with $h=h_1$, have $7$-integral coefficients (the proof of Theorem~7.1).

(i) This is the argument of Theorem~7.1(i). Let $D$ be a unit, so $h_1,h_2$ are units and $v(\eta)=-k$. Dividing $\Psi_1=rD^3$ by $\eta^2$ shows that $7^{2k}r$ is integral; let $\rho$ be its residue. Dividing $\Psi_j=0$ by $\eta^{j+1}$ gives $Q_{j,j+1}(u,v)\equiv0$ for $j=2,3,4$. So the residue of $(X,Y)$ is a common zero of the four polynomials of Lemma~8.C(a), for the direction of $(u,v)$; there is none.

(ii) By Lemma~8.C(d) it suffices to treat the edge where $h=h_1$ is a unit and $v(h_2)>0$. There $\ka_2$ is a unit, $\delta=v(D)>0$, and Lemma~7.3, which consists of identities valid for every $\be$, applies with $h=h_1$: $T=q/6\equiv\ka_2h^3/6$ is a unit, $S=\be u-hv\equiv-hv$, and $L=h\eta S$.

\emph{If $\delta\ge k$}, then $U=\eta u$, $V=\eta v$ and $L$ are integral, and by Lemma~7.3(b), $h^{3j}\Psi_j\equiv m^j\mathcal C_j(L,T,0)=m^jT^{2j}c_j(L/T)$ modulo $\p$. Since $c_2$ and $c_3$ are coprime, $\Psi_2$ and $\Psi_3$ do not both vanish.

\emph{If $\delta<k$ and $v$ is a unit}, then $S$ is a unit and $Q_{2,3}\equiv m^2qS^3/(6h^3)\not\equiv0$ modulo $\p$ (Lemma~7.3(b)), so $\eta^3Q_{2,3}$ has valuation $3(\delta-k)$, while $\eta^iQ_{2,i}$ has valuation at least $i(\delta-k)>3(\delta-k)$ for $i\le2$. So $\Psi_2\ne0$.

\emph{If $\delta<k$ and $v\equiv0$}, then $u$ is a unit and $S\equiv0$. Substitute $v=(\be u-S)/h$: $Q_{j,i}$ becomes a polynomial in $h^{\pm1},u,S,D$ with $7$-integral coefficients, all of whose monomials have degree at least $i$ in $(S,D)$ for $j\ge2$ (Lemma~7.3(d)). Let $\Gamma_{j,i}$ be its part of degree $i$ in $(S,D)$, and put $\ell=\eta S$, $\omega=\eta D$; then $v(\ell)>v(\eta)$, $v(\omega)>v(\eta)$, and
\[
 \Psi_j=\Sigma_j(\ell,\omega)+R_j,\qquad\Sigma_j=\sum_i\Gamma_{j,i}(\ell,\omega),
\]
where $R_j$ is a sum of terms $c\,\ell^a\omega^b\eta^{i-a-b}$ with $c$ integral and $a+b>i$. If $\ell,\omega$ are integral, $v(R_j)\ge k-\delta>0$, so $(\bar\ell,\bar\omega)$ is a common zero of $\bar\Sigma_2,\bar\Sigma_3,\bar\Sigma_4$. Otherwise let $\nu=\min(v(\ell),v(\omega))<0$. Then $\Gamma_{j,j+1}(\ell,\omega)$ has valuation at least $(j+1)\nu$, the $\Gamma_{j,i}$ with $i\le j$ have valuation at least $i\nu>(j+1)\nu$, and a term of $R_j$ with $a+b=d>i$ has valuation at least $d\nu+(d-i)(k-\delta)\ge(i+1)\nu+(k-\delta)\ge(j+2)\nu+(k-\delta)>(j+1)\nu$, because $\nu>\delta-k$. So the class of $(\ell:\omega)$ is a common zero of the reduced top forms $\bar\Gamma_{j,j+1}$, $j=2,3,4$. By Lemma~8.C(c), with $z=h\ell/T$, modulo $\p$
\[
 \Sigma_2\equiv\frac{m^2T^4}{h^6}c_2(z)-\frac{u^3X(1+X)}{6h^3}\,\omega^3,\qquad\Sigma_3\equiv\frac{m^3T^6}{h^9}c_3(z),\qquad\Sigma_4\equiv\frac{m^4T^8}{h^{12}}c_4(z):
\]
the coefficients of $\Gamma_{j,i}$ are polynomials in $\be$, so modulo $\p$ they are their values at $\be=0$, and the pure powers of $S$ add up to $m^jh^{-3j}\mathcal C_j(h\ell,T,0)$. An affine common zero would give a common root of $c_3$ and $c_4$. At infinity, the top form of $\Sigma_3$ is $\frac92m^3T^2\ell^4/h^5$, which forces $\bar\ell=0$, and there the top form of $\Sigma_2$ is $-u^3X(1+X)\omega^3/(6h^3)\ne0$. So there is no place on an edge.

(iii) Let $\bar\al,\bar\ga\in\{2,4,6\}$. By (iv), $v(h_1)=v(h_2)=\mu=\frac12<1\le\min(k,s)$, and $\ka_1^2\equiv\ka_2^2\equiv4$. By Lemma~8.A, the part of $\Psi_2$ of degree $i$ in the shifts has valuation at least $-ik+(6+i)\mu$, and $i\le3$. For $i=3$ this bound is $-3k+9\mu$; the terms beyond $\Phi_{2,3}$ have valuation at least $-3k+10\mu$, and the terms of $\Phi_{2,3}$ containing $\be$ at least $-3k+8\mu+s$. For $i\le2$ the bound is at least $-2k+8\mu>-3k+9\mu$, since $\mu<k$. The same holds for $\Psi_3$, with $i\le4$ and $\Phi_{3,4}$. So $\Psi_2$ and $\Psi_3$ are dominated by the parts of $\Phi_{2,3}$ and $\Phi_{3,4}$ free of $\be$,
\[
 -\tfrac16(h_1h_2)^3\bigl(\ka_1h_2^3B^3+m^2\ka_2h_1^3C^3\bigr),\qquad\tfrac18(h_1h_2)^4\bigl(\ka_1^2h_2^5B^4+m^3\ka_2^2h_1^5C^4\bigr).
\]
With $\pi$ a uniformiser of the completion, $e$ its ramification index and $\hat h_i=h_i/\pi^{e\mu}$, this gives modulo $\p$
\[
 \ka_1\hat h_2^3u^3+m^2\ka_2\hat h_1^3v^3\equiv0,\qquad\ka_1^2\hat h_2^5u^4+m^3\ka_2^2\hat h_1^5v^4\equiv0 .
\]
If $u$ or $v$ is not a unit, one term of the first congruence is alone. Otherwise put $t=\hat h_1/\hat h_2$ and $w=u/v\in\F_7^\times$. The two congruences give $t^3=-\ka_1w^3/(m^2\ka_2)$ and $t^5=-\ka_1^2w^4/(m^3\ka_2^2)$, hence $t^2=\ka_1w/(m\ka_2)$, $t=-w^2/m\in\F_7^\times$, $w^3=m\ka_1/\ka_2$, and
\[
 t^3=-\frac{\ka_1^2}{m\ka_2^2}=-\frac1m .
\]
The cubes in $\F_7^\times$ are $\pm1$, and $-1/\bar m\in\{3,5,4,2\}$. \hfill$\square$
\qedgap
\stmtgap
\noindent\textbf{Corollary 8.2.} In addition, suppose the letters are units at every place above $7$.
\begin{enumerate}[label=(\alph*)]
\item If $\bar\al$ or $\bar\ga$ is $0$ or $1$, or both are in $\{2,4,6\}$, there is no datum.
\item If one of $\bar\al,\bar\ga$ is in $\{2,4,6\}$ and the other in $\{3,5\}$, then $[K:\Q]\in\{2,4\}$, and there is no datum if $x$ and $1-x$ are units of $K$.
\item If $\bar\al,\bar\ga\in\{3,5\}$, then $[K:\Q]\le4$, and $[K:\Q]=3$ if $x$ and $1-x$ are units of $K$.
\end{enumerate}
\proofgap
\noindent\emph{Proof.} By (i) and (ii) every place above $7$ is at the corner, a single rational point, and $K$ has such a place. In (a) the corner has a nonunit letter or is excluded by (iii). The local Nahm length at the corner is $4$ (Lemma~8.B), so $[K:\Q]\le4$ by Lemma~5.3(b) and~(d). In (b), by (iv) one of $h_1,h_2$ has valuation $\frac12$ at every place above $7$, so every ramification index is even and $[K:\Q]=\sum e_\p f_\p$ is even. If $x,1-x$ are units of $K$, so are $X$ and $1+X$; every embedding reduces $X$ to $X_0=-\bar\al$, so their norms give $X_0^n\equiv\pm1$ and $(1+X_0)^n\equiv\pm1$ with $n=[K:\Q]$. For $n\in\{1,2,4\}$ this forces $X_0^2\equiv(1+X_0)^2\equiv1$, since $X_0^6\equiv(1+X_0)^6\equiv1$; so $X_0,1+X_0\in\{\pm1\}$, which is impossible. Hence $n=3$ in (c), and there is no datum in (b). \hfill$\square$
\qedgap
\subsection{Checks and files}\label{n54:s:5}
\path{corner_shift_m2.py} (a few seconds) checks Lemma~8.A for $m=2,\frac12,-2,-\frac12$. \path{swap_m2.py} (about a minute and a half) checks Lemma~8.C(d) for the same four values and $j\le4$. \path{zero_poles.py}, which reads no stored results, was rerun in a fresh directory (under a minute): part~1 gives Lemma~8.C(a), part~2 Lemma~8.C(b) and~(c); part~3 repeats the corner expansion at three rational parameter sets, the values of $L$ and an end-to-end test over $\Q(\sqrt7)$. The coefficients in Lemma~8.C(b) were also recomputed with \path{cforms_check.py}.

\section{The moves, and poles of the entries}\label{note:55}

This section proves the legal moves for the four values $m\in\{2,\frac12,-2,-\frac12\}$, normalizes poles of the matrix entries, and collects the cases with unit letters.
\begin{itemize}
\item \emph{The moves} (Lemmas~9.1 and~9.2). For the seven moves $S,I,T_1,T_2,J,J_1,J_2$ the transformation rules displayed below for $\la_1,\dots,\la_4$ and for $D$ are identities of rational functions in all the other quantities. The Nahm equations transform by an invertible linear map of their logarithmic form. These are exact computations, as in \cite[Proposition~11.1]{HB} for $m=1$.
\item \emph{Real data} (Definition and Proposition~9.3). A datum whose point is real and satisfies the Nahm equations in the logarithms of absolute values is carried by every move with a nonzero pivot to a datum of the same kind, with the same field and the same unit letters. A modular sum with its distinguished point is such a datum once (C) is known.
\item \emph{Poles of the entries} (Proposition~9.4, Corollary~9.5). One move with a nonzero pivot makes the matrix $7$-integral, so this is not a separate case.
\item \emph{The cases with unit letters} (Theorem~9.6). A real datum with $m\in\{2,\frac12,-2,-\frac12\}$ whose four letters are global units has $[K:\Q]\le3$.
\end{itemize}

\subsection{Setting}\label{n55:s:1}
Notation is that of Sections~3--8: $P=(\al,\be,\ga,m,B,C,r)$, $A=\sm\al\be{m\be}\ga$, $\Delta=\al\ga-m\be^2$, $X=x/(1-x)$, $Y=y/(1-y)$, $D=(\al+X)(\ga+Y)-m\be^2$ and $\la_j=\Psi_j/D^{3j}$, where $\Psi_j$ is the polynomial of \path{engine.py} for the given $m$. The letters are $x,1-x,y,1-y$, and
\[
 \ell=\bigl(\log|x|,\log|1-x|,\log|y|,\log|1-y|\bigr)^{\mathsf T},\qquad R(A)=\begin{pmatrix}-\al&1&-\be&0\\-m\be&0&-\ga&1\end{pmatrix}.
\]

\medskip
\noindent\textbf{Definition.} A \emph{real datum} is $P\in\Q^7$ with $m\ne0$, together with real algebraic numbers $x,y$ with $x,1-x,y,1-y\ne0$, such that
\begin{itemize}
\item[(R)] $R(A)\,\ell=0$, that is $\log|1-x|=\al\log|x|+\be\log|y|$ and $\log|1-y|=m\be\log|x|+\ga\log|y|$;
\item[(C)] $D\ne0$, $\Psi_1=rD^3$ and $\Psi_2=\Psi_3=\Psi_4=0$ at $(X,Y)$.
\end{itemize}
Multiplying (R) by the integer $N$ of Section~\ref{note:49} and exponentiating gives $|1-x|^N=|x|^{N\al}|y|^{N\be}$ with integer exponents, so $(1-x)^N=\pm x^{N\al}y^{N\be}$, and likewise for the second equation: a real datum is a datum in the sense of Section~\ref{note:49}, and Sections~3--8 apply to it. The distinguished point of a modular sum lies in $(0,1)^2$ and solves $1-x=x^\al y^\be$, $1-y=x^{m\be}y^\ga$ with real powers, so it satisfies (R). Where $D\ne0$ it is an isolated solution of the polynomial system (N), whose Jacobian is $N^2D/(xy)$ (Lemma~3.2), hence algebraic. With (C), which is the remaining input from modularity (Section~\ref{note:49}), it is a real datum.

\subsection{The moves}\label{n55:s:2}
The seven moves are listed below. The new $m$ is $m'=1/m$ for $S$, $m'=-m$ for $J_1,J_2$, and $m'=m$ otherwise; so the set $\{2,\frac12,-2,-\frac12\}$ is preserved.
\begin{center}
\small
\begin{tabular}{llll}\toprule
move&$(\al,\be,\ga)\mapsto$&$(B,C)\mapsto$&$(x,y)\mapsto$\\\midrule
$S$&$(\ga,\ m\be,\ \al)$&$(C,B)$&$(y,x)$\\
$I$&$(\ga/\Delta,\ -\be/\Delta,\ \al/\Delta)$&$\bigl((\ga B-m\be C)/\Delta,\ (\al C-\be B)/\Delta\bigr)$&$(1-x,1-y)$\\
$T_1$&$\bigl((\al-1)/\al,\ -\be/\al,\ \Delta/\al\bigr)$&$\bigl(\tfrac12-B/\al,\ C-\be B/\al\bigr)$&$\bigl(1/(1-x),y\bigr)$\\
$T_2$&$\bigl(\Delta/\ga,\ -\be/\ga,\ (\ga-1)/\ga\bigr)$&$\bigl(B-m\be C/\ga,\ \tfrac12-C/\ga\bigr)$&$\bigl(x,1/(1-y)\bigr)$\\
$J$&$(1-\al,\ -\be,\ 1-\ga)$&$(\tfrac12-B,\ \tfrac12-C)$&$(1/x,1/y)$\\
$J_1$&$(1-\al,\ \be,\ \ga)$&$(\tfrac12-B,\ C)$&$(1/x,y)$\\
$J_2$&$(\al,\ -\be,\ 1-\ga)$&$(B,\ \tfrac12-C)$&$(x,1/y)$\\\bottomrule
\end{tabular}

\medskip
\begin{tabular}{lllll}\toprule
move&pivot&$\rho_g=D'/D$&$\la'_j$, $j\ge2$&$r'=\la'_1$\\\midrule
$S$&--&$1$&$m^{-j}\la_j$&$r/m$\\
$I$&$\Delta$&$1/(\Delta XY)$&$(-1)^j\la_j$&$\frac12b^{\mathsf T}G^{-1}b+\frac{1+m}{24}-r$\\
$T_1$&$\al$&$-1/(\al X)$&$\la_j$&$r-B^2/(2\al)+\frac1{24}$\\
$T_2$&$\ga$&$-1/(\ga Y)$&$\la_j$&$r-mC^2/(2\ga)+\frac m{24}$\\
$J$&--&$1$&$(-1)^j\la_j$&$\frac{1+m}{12}-r$\\
$J_1$&--&$-1$&$(-1)^j\la_j$&$\frac1{12}-r$\\
$J_2$&--&$-1$&$\la_j$&$r-\frac m{12}$\\\bottomrule
\end{tabular}
\end{center}
Here $b^{\mathsf T}G^{-1}b=(\ga B^2-2m\be BC+m\al C^2)/\Delta$. The pivot is the quantity that must not vanish.

\stmtgap
\noindent\textbf{Lemma 9.1} (coefficient transport; \path{swap_m2.py}, \path{moves_m2.py})\textbf{.} Let $m\in\{2,\frac12,-2,-\frac12\}$ and let $g$ be one of the seven moves. With $\al,\be,\ga,B,C,X,Y$ indeterminate, and $P',X',Y'$ the images under $g$, the identities $D'=\rho_gD$ and, for $j=1,\dots,4$, $\la'_j=c_{g,j}\la_j+[j=1]\,\ka_g$ hold as identities of rational functions, where $\la'_j=\Psi^{(m')}_j(P';X',Y')/D'^{3j}$ and $c_{g,j}$, $\ka_g$ are read off the table ($\ka_g$ is the part of $r'$ not involving $r$).

\proofgap
\noindent\emph{Proof.} Clearing denominators turns each identity into an identity of polynomials: $\Psi_j^{(m')}(P';X',Y')$ is the composition of $\Psi_j^{(m')}$, homogenised by three auxiliary variables (for the pivot and for $X$, $Y$ where they are inverted), with polynomial numerators, and the right side is multiplied by the matching powers of the pivot, $X$ and $Y$. For each move and each of the four values of $m$ both sides are expanded with python-flint and compared coefficient by coefficient, for $j\le4$ ($256$, $5{,}626$, $52{,}525$, $286{,}482$ terms for $\Psi_1,\dots,\Psi_4$ at $m=2$). Two altered formulas, $I$ with $c_{I,j}$ of the wrong sign and $T_1$ with $\ka_{T_1}$ shifted by $\frac1{24}$, are rejected. The move $S$ is checked in the same way by \path{swap_m2.py} (Lemma~8.C(d)). \hfill$\square$
\qedgap
\stmtgap
\noindent\textbf{Lemma 9.2} (the Nahm equations; \path{nahm_moves_m2.py})\textbf{.} For each move $g$ the new letters are signed monomials in the old ones, $\ell'=M_g\ell$ with $M_g\in\mathrm{GL}_4(\Z)$, and
\[
 R(A')\,M_g=L_g\,R(A)
\]
with $L_g$ invertible: $L_S=\sm0110$, $L_I=-A^{-1}$, $L_{T_1}=\sm{-1/\al}0{-m\be/\al}1$, $L_{T_2}=\sm1{-\be/\ga}0{-1/\ga}$, and $L_J=L_{J_1}=L_{J_2}=I_2$. These are identities in $\al,\be,\ga,m$ (sympy, with $m$ indeterminate). The same script checks that the new point gives the stated $(X',Y')$ and that $D'=\rho_gD$. \hfill$\square$
\qedgap
\stmtgap
\noindent\textbf{Proposition 9.3} (moves on real data)\textbf{.} Let $(P;x,y)$ be a real datum with $m\in\{2,\frac12,-2,-\frac12\}$, and let $g$ be a move whose pivot is not $0$. Then $(P';x',y')=g(P;x,y)$ is a real datum with $r'$ as in the table and the same field $K=\Q(x,y)$. The four new letters are units at a place of $K$ if and only if the four old letters are, and they are global units if and only if the old ones are.

\proofgap
\noindent\emph{Proof.} $P'\in\Q^7$ because the pivot is not $0$, and $m'\ne0$. The new letters are $\pm$ monomials in the old ones with an exponent matrix in $\mathrm{GL}_4(\Z)$ (Lemma~9.2), so they are real, algebraic and nonzero, they generate $K$, and the old letters are $\pm$ monomials in the new ones; this gives the statements on fields and units. (R): taking logarithms of absolute values, $\ell'=M_g\ell$, so $R(A')\ell'=L_gR(A)\ell=0$. (C): $X,Y\ne0$ and the pivot is not $0$, so $\rho_g$ is finite and nonzero and $D'=\rho_gD\ne0$; by Lemma~9.1, $\la'_j=c_{g,j}\la_j=0$ for $j=2,3,4$ and $\la'_1=c_{g,1}r+\ka_g=r'$. \hfill$\square$
\qedgap
\subsection{Poles of the entries}\label{n55:s:3}
\stmtgap
\noindent\textbf{Proposition 9.4} (normalisation)\textbf{.} Let $\al,\be,\ga\in\Q$, $m$ a unit at $7$, and $s=\min(0,\allowbreak v_7(\al),\allowbreak v_7(\be),\allowbreak v_7(\ga))<0$.
\begin{enumerate}[label=(\alph*)]
\item If $v_7(\Delta)\le s$, then $\Delta\ne0$, $I(A)$ is $7$-integral, and its determinant $1/\Delta$ is divisible by $7$.
\item If $v_7(\Delta)>s$, then $v_7(\al)=s$ or $v_7(\ga)=s$. If $v_7(\al)=s$, then $\al\ne0$ and $T_1(A)$ is $7$-integral with residue $(1,\bar b,0)$, $\bar b$ the residue of $-\be/\al$; if $v_7(\ga)=s$, then $T_2(A)$ is $7$-integral with residue $(0,\bar b,1)$, $\bar b$ the residue of $-\be/\ga$.
\end{enumerate}
\proofgap
\noindent\emph{Proof.} (a) The entries $\ga/\Delta$, $-\be/\Delta$, $-m\be/\Delta$, $\al/\Delta$ of $I(A)$ have valuation at least $s-v_7(\Delta)\ge0$, and $\det I(A)=\Delta/\Delta^2$. (b) If neither $\al$ nor $\ga$ had valuation $s$, then $v_7(\be)=s$, $v_7(\al\ga)>2s=v_7(m\be^2)$ and $v_7(\Delta)=2s<s$. If $v_7(\al)=s$, the entries of $T_1(A)$ are $1-\al^{-1}\equiv1$, $-\be/\al$ and $-m\be/\al$ of valuation at least $0$, and $\Delta/\al$ of positive valuation. The case of $\ga$ is the same. \hfill$\square$
\qedgap
The shifts and the scalar are classified after the move: a pole of the shifts or of $r$ can appear, disappear or change.

\stmtgap
\noindent\textbf{Corollary 9.5} (the entry-pole case)\textbf{.} Let $(P;x,y)$ be a real datum with $m\in\{2,\frac12,-2,-\frac12\}$, an entry of $A$ with a pole at $7$, and unit letters at every place above $7$. The move $g$ of Proposition~9.4 gives a real datum with the same $m$, a $7$-integral matrix, the same field, and unit letters at every place above $7$; it has four global units if $(P;x,y)$ has. So Sections~4--8 apply to $g(P;x,y)$.

\proofgap
\noindent\emph{Proof.} Proposition~9.3, with the pivot of Proposition~9.4. The image satisfies (N) up to sign with $N$ prime to $7$, because its matrix is $7$-integral. \hfill$\square$
\qedgap
\subsection{The cases with unit letters}\label{n55:s:4}
\stmtgap
\noindent\textbf{Theorem 9.6.} Let $(P;x,y)$ be a real datum with $m\in\{2,\frac12,-2,-\frac12\}$ whose four letters are global units. Then $[K:\Q]\le3$.

\proofgap
\noindent\emph{Proof.} The letters are units at every place above $7$. By Corollary~9.5 we may assume that $A$ is $7$-integral; the four global units are preserved. The cases are then exhausted as follows, by the integrality of the shifts and the residue of $\be$.
\begin{itemize}
\item Integral shifts, $\bar\be\ne0$: Theorem~5.12 gives $[K:\Q]\le2$ if the admissible roots are simple and $r$ is integral, $[K:\Q]=3$ if they are simple and $v_7(r)<0$, and $[K:\Q]\le3$ on the repeated-root residues with four global units; these residues exhaust $\bar\be\ne0$.
\item Integral shifts, $\bar\be=0$: Theorem~6.2 gives $[K:\Q]\le2$.
\item A shift pole, $\bar\be\ne0$: Corollary~7.2(c) gives $[K:\Q]=3$, since $x$ and $1-x$ are units.
\item A shift pole, $\bar\be=0$: Corollary~8.2 gives $[K:\Q]=3$ or no datum.
\end{itemize}
Each of these sections assumes (N) up to sign with $N$ prime to $7$, (C), and unit letters at every place above $7$, which hold. \hfill$\square$
\qedgap
Without global units the same sections give $[K:\Q]\le4$ in the shift-pole cases and leave the repeated-root residues of Section~\ref{note:51} with a bound for the places at the centre only. Global units are available off the five loci, as proved in Section~\ref{note:56}.

\subsection{Checks and files}\label{n55:s:5}
\path{moves_m2.py} (about three and a half minutes) checks Lemma~9.1 for $I,T_1,T_2,J,J_1,J_2$ and the four values of $m$, with the two controls; \path{swap_m2.py} (Section~\ref{note:54}) checks $S$. \path{nahm_moves_m2.py} (a few seconds) checks Lemma~9.2.

\section{The five loci and two global units}\label{note:56}

This section proves the five-locus criterion and constructs the canonical chart for $m=2$. The datum is a real datum (Section~\ref{note:55}) whose original chart is positive in the sense of Corollary~2.4.
In particular the original $x,y$ are in $(0,1)$, in addition to
$m>0$, $\al>0$, $\ga>0$ and $\Delta>0$. For a modular sum with $d=(1,2)$ this is the chart with $m=2$.
\begin{itemize}
\item \emph{Five loci} (Proposition~10.1). Off five explicit loci the four letters are global units, so $[K:\Q]\le3$ by Theorem~9.6.
\item \emph{The diagonal case} (Proposition~10.2). If $\be=0$ on the loci, the point has a coordinate $\frac12$, and the first coefficient alone gives $[K:\Q]\le3$.
\item \emph{The canonical chart} (Propositions~10.3 to~5). For $\be\ne0$ a word in the moves sends each locus to the chart $\sm1{-h}{-m'h}\tau$ with $h>0$ and $m'\in\{2,\frac12\}$. There a letter can fail to be a unit only in two patterns, the second only if $\tau=1$; if $\tau\ne1$, then $X$ and $y$ are global units. If $h$ is a unit at $7$, a letter can fail to be a unit above $7$ only if $m'h=1$, or $\tau=h=1$.
\item \emph{Two global units suffice} (Theorem~10.7). The norm steps of Sections~5 and~7 and~8 go through with one global unit from each variable. So a canonical chart with $\tau\ne1$, $h$ a unit at $7$ and $m'h\ne1$ has $[K:\Q]\le3$ (Corollary~10.8).
\end{itemize}

\subsection{Setting}\label{n56:s:1}
Notation is that of Section~\ref{note:55}. A \emph{datum} satisfies (N) up to sign and (C) (Section~\ref{note:49}), and a real datum is one whose point is real and satisfies (R). Taking valuations in (N) at a finite place $v$ of $K$, with $u=v(x)$, $w=v(y)$,
\begin{equation}\label{n56:val}
 v(1-x)=\al u+\be w,\qquad v(1-y)=m\be u+\ga w,
\end{equation}
together with the rules $v(1-z)=0$ if $v(z)>0$, $v(1-z)=v(z)$ if $v(z)<0$, and $v(1-z)\ge0$ if $v(z)=0$.

\subsection{The five loci}\label{n56:s:2}
\stmtgap
\noindent\textbf{Proposition 10.1.} Let a datum have $m>0$, $\al>0$, $\ga>0$ and $\Delta\ne0$. If one of $x,1-x,y,1-y$ is not a unit at some finite place, then $A$ lies on one of
\begin{gather*}
 E_1\colon(\al-1)(\ga-1)=m\be^2\text{, and }\ker(A-I)\text{ contains a vector with both entries negative},\\
 E_2\colon\al=1,\ \be\le0,\qquad E_3\colon\ga=1,\ \be\le0,\qquad E_4\colon\Delta=\al,\ \be>0,\qquad E_5\colon\Delta=\ga,\ \be>0 .
\end{gather*}
\proofgap
\noindent\emph{Proof.} Go through the signs of $(u,w)$ in \eqref{n56:val}. $(+,+)$: then $0=\al u+\be w=m\be u+\ga w$, so $\Delta=0$. $(+,0)$: $0=\al u$, impossible. $(0,+)$: $0=\ga w$, impossible. $(-,-)$: $u=\al u+\be w$ and $w=m\be u+\ga w$, so $(u,w)$ is a negative vector in the kernel of $A-I$: $E_1$. $(-,0)$: $u=\al u$, so $\al=1$, and $m\be u=v(1-y)\ge0$ gives $\be\le0$: $E_2$. $(0,-)$: likewise $\ga=1$, $\be\le0$: $E_3$. $(+,-)$: $0=\al u+\be w$ gives $\be>0$ and $u=-\be w/\al$; then $w=m\be u+\ga w$ gives $\ga-1=m\be^2/\al$, that is $\Delta=\al$: $E_4$. $(-,+)$: symmetrically $\Delta=\ga$, $\be>0$: $E_5$. If $(u,w)=(0,0)$, \eqref{n56:val} gives $v(1-x)=v(1-y)=0$. \hfill$\square$
\qedgap
So for a real datum with a positive chart and $m=2$, off the five loci the letters are units at every finite place, and $[K:\Q]\le3$ by Theorem~9.6.

\stmtgap
\noindent\textbf{Proposition 10.2} (the diagonal case)\textbf{.} Let a real datum have a positive chart with $m=2$, $\be=0$, and $A$ on the loci. Then $[K:\Q]\le3$.

\proofgap
\noindent\emph{Proof.} With $\be=0$ the loci reduce to $\al=1$ or $\ga=1$ ($E_4$, $E_5$ need $\be>0$, and $E_1$ becomes $(\al-1)(\ga-1)=0$). If $\al=1$, (R) gives $|1-x|=|x|$, so $x=\frac12$ and $X=1$, and $K=\Q(y)=\Q(Y)$. At $\al=1$, $\be=0$, $X=1$ the polynomial $E_1=\Psi_1-rD^3$ is a polynomial in $Y$ of degree at most $3$, with coefficients polynomials in $\ga,B,C,r$; it vanishes identically only for $\ga=1$, $12C^2=1$ or $\ga=0$, $12(C-\frac12)^2=1$ (\path{loci_m2.py}, part~2), which have no rational solution. So $Y$ is a root of a nonzero polynomial over $\Q$ of degree at most $3$. If $\ga=1$, the move $S$ (Proposition~9.3) gives a real datum with $\al=1$, $\be=0$ and $m=\frac12$, and the same computation for $m=\frac12$ applies. \hfill$\square$
\qedgap
\subsection{The canonical chart}\label{n56:s:3}
\stmtgap
\noindent\textbf{Proposition 10.3} (\path{loci_m2.py}, part~1)\textbf{.} Let $A$ be positive with $m>0$, $\be\ne0$, on one of the loci. The words of Table~\ref{n56:tab:words}, in execution order, have nonzero pivots and give the canonical chart $A_c=\sm1{-h}{-m'h}\tau$ with $h>0$ and the stated $\tau$, $m'$; the last two columns are $\tau-m'h^2$ and $\tau-1$.
\begin{table}[h]
\centering
\renewcommand{\arraystretch}{1.25}
\begin{tabular}{llllll}\toprule
locus&word&$h$&$\tau$, $m'$&$\tau-m'h^2$&$\tau-1$\\\midrule
$E_2$&id&$-\be$&$\ga$, $m$&$\Delta$&$\ga-1$\\
$E_3$&$S$&$-m\be$&$\al$, $1/m$&$\Delta$&$\al-1$\\
$E_4$&$I,S$&$m\be/\al$&$\ga/\al$, $1/m$&$1/\al$&$(\ga-\al)/\al$\\
$E_5$&$I$&$\be/\ga$&$\al/\ga$, $m$&$1/\ga$&$(\al-\ga)/\ga$\\
$E_1$&$T_1,I,S$&$-m\be/(\al-1)$&$\Delta/(\al-1)$, $1/m$&$\al/(\al-1)$&$\ga/(\al-1)$\\\bottomrule
\end{tabular}
\caption{Words to the canonical chart.}\label{n56:tab:words}
\end{table}

\proofgap
\noindent\emph{Proof.} The identities are checked by sympy with $\al,\be,\ga,m$ indeterminate on each locus. The pivots are $\Delta=\al$ for $E_4$, $\Delta=\ga$ for $E_5$, and $\al$ and $(\al-1)/\al$ for $E_1$; they are nonzero because $\al,\ga>0$ and, on $E_1$ with $\be\ne0$, $\al\ne1$. For $h>0$: on $E_2$, $E_3$ we have $\be<0$; on $E_4$, $E_5$, $\be>0$; on $E_1$ the kernel vector $(u,w)$ of $A-I$ has $u,w<0$, so $\be/(\al-1)=-u/w<0$. \hfill$\square$
\qedgap
By Proposition~9.3, the image is a real datum with the same field and the same units, and $m'\in\{2,\frac12\}$ when $m=2$. In particular $\Delta_c=\tau-m'h^2\ne0$. In the canonical chart (R) reads $\log|X|=h\log|y|$ and $\log|1-y|=-m'h\log|x|+\tau\log|y|$, and \eqref{n56:val} becomes $v(1-x)=u-hw$, $v(1-y)=-m'hu+\tau w$.

\stmtgap
\noindent\textbf{Proposition 10.4} (valuations in the canonical chart)\textbf{.} Let a datum have $A=\sm1{-h}{-m'h}\tau$ with $h>0$, $m'>0$ and $\tau\ne m'h^2$. At a finite place, either the four letters are units, or
\begin{enumerate}[label=(\arabic*)]
\item $u<0=w$: then $X$ and $y$ are units, $v(1+X)=-u>0$ and $v(1-y)=m'h\,v(1+X)$; or
\item $u=0>w$, which requires $\tau=1$: then $x$ and $Y$ are units, $v(1+Y)=-w>0$ and $v(1-x)=h\,v(1+Y)$.
\end{enumerate}
If $\tau\ne1$, then $X$ and $y$ are global units.

\proofgap
\noindent\emph{Proof.} If $u>0$, then $0=u-hw$, so $w=u/h>0$ and $0=-m'hu+\tau w=(\tau-m'h^2)w$, impossible. If $u=0<w$, then $v(1-x)=-hw<0$, impossible. If $u<0$, then $u=v(1-x)=u-hw$ gives $w=0$, and $v(1-y)=-m'hu>0$. If $u=0>w$, then $w=v(1-y)=\tau w$ gives $\tau=1$, and $v(1-x)=-hw>0$. If $u=w=0$, both complements are units. The valuations of $X=x/(1-x)$, $1+X=1/(1-x)$ and $Y$, $1+Y$ follow. \hfill$\square$
\qedgap
\stmtgap
\noindent\textbf{Proposition 10.5} (places above $7$)\textbf{.} In Proposition~10.4 let $h$ and $m'$ be units at $7$. A place above $7$ of pattern~(1) exists only if $m'h=1$, and one of pattern~(2) only if $\tau=1$ and $h=1$.

\proofgap
\noindent\emph{Proof.} Write $h=M/N$ in lowest terms; $7\nmid MN$. The first equation of (R) gives $|X|^N=|y|^M$, so $X^N=\pm y^M$. At a place of pattern~(1) above $7$, $X\equiv-1$ and $y\equiv1$; put $z=1+X$, $t=1-y$, both of positive valuation. Then $\pm(1-z)^N=(1-t)^M$; the sign is $+$ (reduce modulo the place), and since $N,M$ are units, $v((1-z)^N-1)=v(z)$ and $v((1-t)^M-1)=v(t)$. So $v(1+X)=v(1-y)$, and Proposition~10.4(1) gives $m'h=1$. For pattern~(2), $\tau=1$, and the second equation of (R) gives $|Y|=|x|^{m'h}$; with $m'h=M'/N'$ in lowest terms, $Y^{N'}=\pm x^{M'}$ and $7\nmid M'N'$. At the place $Y\equiv-1$ and $x\equiv1$, so $v(1+Y)=v(1-x)$, and Proposition~10.4(2) gives $h=1$. \hfill$\square$
\qedgap
\subsection{Two global units}\label{n56:sec:rep}\label{n56:s:4}
\stmtgap
\noindent\textbf{Lemma 10.6.} Up to sign and inversion, every move sends the set $\{X,1+X,x\}$ of a chart to $\{X',1+X',x'\}$ or to $\{Y',1+Y',y'\}$, and likewise for $\{Y,1+Y,y\}$; the move $S$ exchanges the two sets, the others preserve them.

\proofgap
\noindent\emph{Proof.} From the table of Section~\ref{note:55}: under $I$, $X'=X^{-1}$, $1+X'=x^{-1}$, $x'=(1+X)^{-1}$; under $T_1$, $X'=-x^{-1}$, $1+X'=-X^{-1}$, $x'=1+X$; under $J$ and $J_1$, $X'=-(1+X)$, $1+X'=-X$, $x'=x^{-1}$; $T_2$, $J_2$ fix $X$, and act on $Y$ in the same way; $S$ exchanges $X$ and $Y$. \hfill$\square$
\qedgap
\stmtgap
\noindent\textbf{Theorem 10.7.} Let $(P;x,y)$ be a real datum with $m\in\{2,\frac12,-2,-\frac12\}$ and unit letters at every place above $7$, and suppose one of $X,1+X,x$ and one of $Y,1+Y,y$ are global units. Then $[K:\Q]\le3$.

\proofgap
\noindent\emph{Proof.} As for Theorem~9.6; by Lemma~10.6 the hypothesis passes to every chart, and it is invariant under sign and inversion. The steps of that proof that used four global units are replaced as follows, using \path{two_norms_m2.py} for each of the nine pairs (one letter from each variable) and each of the four values of $m$.
\begin{itemize}
\item Proposition~5.10 (repeated root, integral shifts). With an integral scalar, the places at determinant-unit points and at the centre give $n=\sum_Sf(z)+\mu'$ with $\mu'$ at most the cap of Section~\ref{note:51}, and the two norms give $\prod_{z\in S}N_{\F_7(z)/\F_7}(\bar u(z))\cdot\bar u(z_0)^{\mu'}=\pm1$. The largest admissible $n$ is $3$ in all $5{,}488$ configurations of each slice, for every pair. With a pole of the scalar all places lie at the centre, $n\le4$, and the two norms of the centre allow only $n=3$ at all $16$ residues of each slice.
\item Corollary~7.2(b) (repeated root, shift pole). All places lie at the centre and $n\le4$; the same computation allows only $n=3$.
\item Corollary~8.2 (zero coupling, shift pole). All places lie at the corner $(X,Y)=(-\bar\al,-\bar\ga)$, $n\le4$, and $n$ is even when one of $\bar\al,\bar\ga$ is in $\{2,4,6\}$. For every pair the two norms allow no $n$ in the twelve mixed cases and only $n=3$ in the four cases with $\bar\al,\bar\ga\in\{3,5\}$.
\end{itemize}
The reason in the last two items is the same as in Section~\ref{note:54}: at these centres the letters of one variable are all of order $3$ or $6$ in $\F_7^\times$. The other cases of Theorem~9.6 use no units. \hfill$\square$
\qedgap
\stmtgap
\noindent\textbf{Corollary 10.8.} Let a real datum with a positive chart and $m=2$ lie on the loci with $\be\ne0$, and let its canonical chart have $\tau\ne1$, $h$ a unit at $7$ and $m'h\ne1$. Then $[K:\Q]\le3$.

\proofgap
\noindent\emph{Proof.} The canonical chart is a real datum with $m'\in\{2,\frac12\}$ (Proposition~10.3). By Proposition~10.4, $X$ and $y$ are global units; by Proposition~10.5, the letters are units at every place above $7$. Theorem~10.7 applies. \hfill$\square$
\qedgap
\subsection{The remaining charts}\label{n56:s:5}
For a real datum with a positive chart and $m=2$, Proposition~10.1 with Theorem~9.6, Proposition~10.2 and Corollary~10.8 give $[K:\Q]\le3$ except when the datum lies on the loci with $\be\ne0$ and its canonical chart has
\begin{itemize}
\item $\tau=1$: then pattern~(2) can occur at primes other than $7$, and $X$, $y$ need not be global units (the exact family $T$ of \cite{HB}); or
\item $m'h=1$: then pattern~(1) can occur above $7$ (Proposition~10.5); or
\item $v_7(h)\ne0$.
\end{itemize}
They are treated in Sections~\ref{note:57} and~\ref{note:58}. In the first case, if both patterns occur at finite places, the monomials in the letters that are units at both patterns are generated by $X^{N}y^{-M}$ and $Y^{N'}x^{-M'}$ (with $h=M/N$, $m'h=M'/N'$), and these are $\pm1$ by (R); so the norm argument has no global unit to work with there.

\subsection{Checks and files}\label{n56:s:6}
\path{loci_m2.py} (under a minute) checks Proposition~10.3 symbolically and the diagonal computation of Proposition~10.2 with \path{engine.py}. \path{two_norms_m2.py} (about half a minute) recomputes the strata, caps and census data of Section~\ref{note:51} with \path{centres.py} and runs the two-norm tests of Theorem~10.7 for the four slices.

\section{\texorpdfstring{The exact families $m'h=1$ and $\tau=1$}{The exact families m'h=1 and tau=1}}\label{note:57}

This section treats the canonical charts of Section~\ref{note:56} in which a letter can fail to be a unit above $7$ although $h$ is a unit there: the family $m'h=1$ and the chart $\tau=1$.
\begin{itemize}
\item \emph{Theorem~11.1.} Let a real datum have a positive chart with $m=2$ and lie on the loci with $\be\ne0$, and let its canonical chart, taken for the first of $E_2,E_3,E_4,E_5,E_1$ that contains the matrix, have $h$ a unit at $7$ and $m'h=1$ or $\tau=1$. Then $[K:\Q]\le3$.
\item \emph{How.} The sign of the canonical point is known on each locus (Lemma~11.2). For $(m',h)=(\frac12,2)$ it gives $X=y^2$, which rules out a nonunit letter at every odd prime, and Section~\ref{note:56} applies. For $(m',h)=(2,\frac12)$ it gives $y=X^2$, so the datum lives on the rank-one equation $1-X=\pm X^{2\tau-1}$ and $1-X$ is a third global unit. At most two embeddings have a nonunit letter, and only if $3$ divides the denominator of $2\tau-1$; the norm of $1-X$, a local count at the unit places and the lift of Section~\ref{note:50} then give the bound. For $\tau=1$ with $m'h\ne1$ the residues have no repeated root, so no global unit is needed.
\end{itemize}
With Sections~3--10 the bound $[K:\Q]\le3$ now holds for every real datum with a positive chart and $m=2$, except for canonical charts with $v_7(h)\ne0$.

\subsection{Setting}\label{n57:s:1}
Notation is that of Sections~9 and~10. The datum is a real datum with a positive chart and $m=2$, on the loci with $\be\ne0$. It is routed to the canonical chart $A_c=\sm1{-h}{-m'h}\tau$ through the first locus in the order $E_2,E_3,E_4,E_5,E_1$ that contains $A$; then $h>0$, $m'=2$ on $E_2,E_5$ and $m'=\frac12$ on $E_3,E_4,E_1$, $\tau\ne m'h^2$, and $\tau\ne1$ on $E_1$ (Proposition~10.3). By Proposition~9.3, the chart is a real datum with the same field and the same units. Write $n=[K:\Q]$, $n_1$ for the number of embeddings $K\to\ov\Q_7$ at which some letter is not a unit, and $n_u=n-n_1$.

\subsection{The canonical point}\label{n57:s:2}
\stmtgap
\noindent\textbf{Lemma 11.2.} The canonical point $(x_c,y_c)$ is $(x,y)$, $(y,x)$, $(1-y,1-x)$, $(1-x,1-y)$, $(1-y,-x/(1-x))$ on $E_2,E_3,E_4,E_5,E_1$ (\path{families_m2.py}, part~1). So $x_c\in(0,1)$, $y_c\in(0,1)$ except on $E_1$, where $y_c<0$, and the first equation of (R) gives $X_c=|y_c|^h$. If $m'h=1$, then $y_c=X_c^2$ when $m'=2$, and $X_c=y_c^2$ when $m'=\frac12$. \hfill$\square$
\qedgap
Below the index $c$ is dropped.

\subsection{The family \texorpdfstring{$(m',h)=(\frac12,2)$}{(m',h)=(1/2,2)}}\label{n57:s:3}
\stmtgap
\noindent\textbf{Proposition 11.3.} If $(m',h)=(\frac12,2)$, then $\tau\ne1$, the four letters are units at every place above an odd prime, $X$ and $y$ are global units, and $[K:\Q]\le3$.

\proofgap
\noindent\emph{Proof.} On $E_1$, $\tau\ne1$. On $E_3$, $E_4$ we have $y\in(0,1)$ and $X=y^2$, so $x=y^2/(1+y^2)$; if $\tau=1$, the second equation of (R), $|1-y|=|y|^{\tau}/|x|$, gives $1-y=(1+y^2)/y$, that is $2y^2-y+1=0$, which has no real root. So $\tau\ne1$, and $X$, $y$ are global units (Proposition~10.4). A place of pattern~(1) has $X\equiv-1$ and $y\equiv1$, while $X=y^2\equiv1$; so it lies over $2$. Pattern~(2) needs $\tau=1$. Theorem~10.7, with the units $X$ and $y$, gives $[K:\Q]\le3$. \hfill$\square$
\qedgap
\subsection{The family \texorpdfstring{$(m',h)=(2,\frac12)$}{(m',h)=(2,1/2)}}\label{n57:s:4}
\stmtgap
\noindent\textbf{Lemma 11.4} (unit places beside a nonunit place)\textbf{.} Let $(P;x,y)$ be a real datum with $m\in\{2,\frac12,-2,-\frac12\}$ and $\al,\be,\ga,B,C,r\in\Z_{(7)}$, whose census fibre of $(\bar P,\bar r)$ is finite, and let $S$ be the set of residue points of its admissible embeddings (Section~\ref{note:49}). If $\sum_{z\in S}f(z)\ge2$, every embedding of $K$ is admissible.

\proofgap
\noindent\emph{Proof.} By Corollary~3.5, $P$ is a zero of $F_S$; this holds for any set of residue points of admissible embeddings. As in the proof of Theorem~4.1, $S$ is a set of Table~\ref{n50:tab:lift} there that survives, $P$ is the rational parameter vector $Q$ found for it, and Lemma~4.2 shows that $\mu$ is irreducible, that the points $(X(t),Y(t))$ at the roots of $\mu$ are images of $(X,Y)$ under distinct embeddings, and that $K\subseteq\Q(t)$ up to isomorphism. So $\sum_Sf(z)=\deg\mu\ge[K:\Q]$. The admissible embeddings are at least $\sum_Sf(z)$ in number, one for each geometric point of $S$ (Lemma~3.2). So all embeddings are admissible. \hfill$\square$
\qedgap
\stmtgap
\noindent\textbf{Proposition 11.5.} If $(m',h)=(2,\frac12)$, then $[K:\Q]\le3$.

\proofgap
\noindent\emph{Proof.} \emph{Step 1: the rank-one equation.} By Lemma~11.2, $y=X^2$, so $K=\Q(X)$, $1-y=(1-X)(1+X)$ and $x=X/(1+X)$. The second equation of (R), $|1-y|=|y|^{\tau}/|x|$, becomes $|1-X|=|X|^{2\tau-1}$. With $2\tau-1=p/q$ in lowest terms, $q>0$,
\[
 (1-X)^q=\varepsilon X^p,\qquad\varepsilon=\pm1 .
\]
If $\tau=1$, then $1-X=\pm X$, so $X=\frac12$ and $K=\Q$. Let $\tau\ne1$. Then $X$ and $y$ are global units (Proposition~10.4), and so is $1-X$, by the displayed equation.

\emph{Step 2: the nonunit embeddings.} Pattern~(2) needs $\tau=1$. At an embedding of pattern~(1) above $7$, $X\equiv-1$, and $s=1+X$ is a root of positive valuation of
\[
 F(s)=(2-s)^q(s-1)^{-p}-\varepsilon\ \in\ \Z_7[[s]] .
\]
Distinct embeddings give distinct roots, because $K=\Q(X)$, and the number of roots of positive valuation is the order of $\bar F$ at $s=0$. Put $g=(2-s)^q(s-1)^{-p}$, so $(\log g)'(0)=p-\frac q2$ and $(\log g)''(0)=p-\frac q4$. Then $\bar F(0)=0$ needs $2^q\equiv\pm1$, that is $3\mid q$; $\bar F'(0)=0$ needs moreover $q\equiv2p$; and then $\tfrac12\bar F''(0)=\tfrac12\bar g(0)(p-\tfrac q4)=\tfrac14\varepsilon p\ne0$, since $p\equiv q\equiv0$ would contradict $\gcd(p,q)=1$. If $7\mid q$, then $\bar F'(0)=\bar g(0)\,p\ne0$. So
\[
 n_1=0\ \text{ unless }3\mid q;\qquad n_1\le2;\qquad n_1\le1\ \text{ if }7\mid q
\]
(\path{families_m2.py}, part~3, checks this for $q\le84$, $|p|\le84$). If $n_1=0$, all letters are units above $7$ and Theorem~10.7 applies with $X$ and $y$. From now on $n_1\in\{1,2\}$; every embedding of pattern~(1) contributes $X\equiv-1$ and $1-X\equiv2$ to the norms, and $N_{K/\Q}(1-X)=\pm1$.

\emph{Step 3: $\tau\in\Z_{(7)}$.} The chart is $7$-integral with residue $(1,3,\bar\tau)$ (as $\be=-\frac12\equiv3$). This residue is coupled and has no repeated admissible root (\path{families_m2.py}, part~2). The unit places are bounded by the local statements of Sections~5 and~7.
\begin{itemize}
\item Integral shifts, $r$ integral. By Proposition~5.7, the unit places are determinant-unit places. Coupled fibres are finite, so by Lemma~11.4, $n_u\ge2$ would make all embeddings admissible, against $n_1\ge1$. So $n_u\le1$ and $n\le3$.
\item Integral shifts, $v_7(r)<0$. The unit places lie over a simple admissible root (Lemma~5.4(b)); by Proposition~5.8 and Corollary~5.11 they form at most one place, of index $e=3$ and degree $f=1$, at a rational point $X_0$. So $n_u\in\{0,3\}$. If $n_u=3$, the norm of $1-X$ gives $(1-X_0)^3\,2^{n_1}\equiv\pm1$; cubes in $\F_7^\times$ are $\pm1$, so $2^{n_1}\equiv\pm1$ and $3\mid n_1$, impossible. So $n=n_1\le2$.
\item A shift pole. By Theorem~7.1, the unit places lie at the soft point of a simple admissible root, a rational point $X_0$ of local length $3$, or nowhere. So $n_u\le3$, and the norms of $X$ and $1-X$ give $X_0^{n_u}\equiv\pm1$ and $(1-X_0)^{n_u}2^{n_1}\equiv\pm1$. These exclude $(n_u,n_1)=(3,1),(3,2),(2,2)$ (\path{families_m2.py}, part~4; for instance $n_u=3$ forces $2^{n_1}\equiv\pm1$). So $n\le3$.
\end{itemize}
\emph{Step 4: $v_7(\tau)<0$.} Then $7\mid q$ and $n_1\le1$. Here $\Delta_c=\tau-\frac12$ has $v_7(\Delta_c)=v_7(\tau)$, so the inversion has a nonzero pivot and $I(A_c)=(\tau/\Delta_c,\frac12/\Delta_c,1/\Delta_c)$ is $7$-integral with residue $(1,0,0)$ (Proposition~9.4(a)). The image is a real datum with the same field and units (Proposition~9.3), at a zero-coupling residue.
\begin{itemize}
\item Integral shifts in the image. The unit places are determinant-unit places (Proposition~6.1). If the census fibre is finite, Lemma~11.4 gives $n_u\le1$. If it is a curve fibre, the proof of Proposition~6.2a, which uses only embeddings with unit letters, puts their residue points in a set of at most two points, so $n_u\le2$. In both cases $n\le3$.
\item A shift pole in the image. By Theorem~8.1, the unit places lie at the corner $(X,Y)\equiv(-1,0)$, where $1+X$ is not a unit. So $n_u=0$ and $n\le1$.
\end{itemize}
\hfill$\square$
\qedgap
\subsection{The chart \texorpdfstring{$\tau=1$}{tau = 1}}\label{n57:s:5}
\stmtgap
\noindent\textbf{Proposition 11.6.} If $\tau=1$, $h$ is a unit at $7$ and $m'h\ne1$, then $[K:\Q]\le3$.

\proofgap
\noindent\emph{Proof.} If $h=1$: on $E_2$, $h=\tau=1$ gives $\sm1{-1}{-2}1$, which is not positive; on $E_3$, $\al=\ga=1$, so $A$ lies on $E_2$, which comes first; on $E_4$, $\be=\al/2$ and $\ga=\al$ with $\Delta=\al$ give $\al=2$, the matrix $\sm2122$, whose point $(\frac23,\frac34)$ is rational; on $E_5$, $\al=\be=\ga$ and $\Delta=\ga$ give $\ga=-1$, impossible; on $E_1$, $\tau\ne1$. So $K=\Q$. If $h\ne1$: by Proposition~10.5, all letters are units above $7$. The chart $(1,-h,1;m')$ is $7$-integral and coupled, and its residue $(1,-\bar h,1)$ has no repeated admissible root (\path{families_m2.py}, part~2). So Theorem~5.12(a) and~(b), with integral shifts, and Corollary~7.2(a), with a shift pole, give $[K:\Q]\le3$ without global units. \hfill$\square$
\qedgap
\proofgap
\noindent\emph{Proof of Theorem~11.1.} If $m'h=1$, then $(m',h)$ is $(\frac12,2)$ or $(2,\frac12)$, and Propositions~11.3 and~11.5 apply. Otherwise $\tau=1$ and Proposition~11.6 applies. \hfill$\square$
\qedgap
\subsection{Summary}\label{n57:s:6}
Combining Theorem~9.6, Proposition~10.2 and Corollary~10.8 with Theorem~11.1: a real datum with a positive chart and $m=2$ has $[K:\Q]\le3$ unless it lies on the loci with $\be\ne0$ and its canonical chart has $v_7(h)\ne0$. That case is treated in Section~\ref{note:58}.

\subsection{Checks and files}\label{n57:s:7}
\path{families_m2.py} (a few seconds): part~1 the canonical points (sympy), part~2 the strata of the residues $(1,3,\bar\tau)$ and $(1,\bar b,1)$ (with \path{centres.py}), part~3 the order of $\bar F$ at $0$, part~4 the norm exclusions, part~5 two controls: Mizuno's $\sm{3/2}{1/2}11$ and $\sm3244$, $d=(1,2)$, lie on $E_5$ with canonical $(h,\tau)=(\frac12,\frac32)$ and $(\frac12,\frac34)$, and their points satisfy $y=X^2$ and $|1-X|=X^{2\tau-1}$ to $50$ digits.

\section{\texorpdfstring{Canonical charts with $v_7(h)\ne0$}{Canonical charts with v7(h) nonzero}}\label{note:58}

This section treats the canonical charts $\sm1{-h}{-m'h}\tau$, $m'\in\{2,\frac12\}$, in which $h$ is not a unit at $7$. The argument uses the following external degree bound:
\begin{itemize}
\item[(D24)] $[K:\Q]\le24$. For a modular sum with $d=(1,2)$ this is \cite[Theorem~1.2]{HB24}, which applies as explained in Section~\ref{sec:inputs}.
\end{itemize}
\begin{itemize}
\item \emph{Theorem~12.1.} Let a real datum be in a canonical chart with $h>0$, $m'\in\{2,\frac12\}$, $\tau\ne m'h^2$ and $v_7(h)\ne0$, and assume (D24). Then $[K:\Q]\le3$.
\item \emph{How.} For $v_7(h)>0$ every place above $7$ with a nonunit letter lies on a disc of fixed depth, and at most one embedding of $K$ is of that kind (Theorem~12.6): if $\tau$ has no pole of the depth or more, the coefficients at the place force $B\in7\Z_7$ and the first coefficient becomes linear; otherwise the place is ramified of index at least $7$ while the first coefficient has at most five zeros on the disc. The places with unit letters are then bounded by Sections~6, 8 and~11. For $v_7(h)<0$ the reciprocal word exchanges $h$ and $1/h$.
\end{itemize}
With Sections~9--11 this completes the $7$-adic part of the bound for $m=2$ (Section~\ref{n58:sec:end}). The finite and symbolic inputs are computed by the scripts listed in Section~\ref{n58:s:7}; these treat $m$ as an indeterminate, so they cover $m'=2$ and $m'=\frac12$, and their controls at $m=1$ reproduce the counts of \cite{HB}.

\subsection{Setting}\label{n58:s:1}
Notation is that of Sections~9--11. The datum is a real datum in the canonical chart $A_c=(1,-h,\tau;m')$ with $h>0$, $m'\in\{2,\frac12\}$ and $\Delta_c=\tau-m'h^2\ne0$; this is the situation of Proposition~10.3 and also of the reciprocal chart of Section~\ref{n58:sec:recip}. The shifts are $(B,m'C)$ and $r=\la_1$. By Proposition~10.4, a place with a nonunit letter has pattern~(1): $u=v(1+X)>0$, $w=v(1-y)=m'h\,u$, with $X,y$ units; or, only if $\tau=1$, pattern~(2). For $\tau\ne1$, $X$ and $y$ are global units. Write $s=v_7(h)$, $m'h=M/N$ in lowest terms, $n_1$ for the number of embeddings $K\to\ov\Q_7$ with a nonunit letter and $n_u$ for the others.

\subsection{The disc}\label{n58:s:2}
\stmtgap
\noindent\textbf{Lemma 12.2} (depth)\textbf{.} Let $s>0$, assume (D24), and let $\p\mid7$ be a place of pattern~(1) with ramification index $e$. Then
\begin{enumerate}[label=(\alph*)]
\item $w\ge\frac7{24}$;
\item with $v=1-y$, $X=-(1-v)^h$ (binomial series), so $1+X=hv\,U$ with $U=U(v)=\bigl(1-(1-v)^h\bigr)/(hv)=1+vW$, $W$ integral;
\item $m'h<1$, and $w=n_0:=\dfrac{m'h\,s}{1-m'h}=\dfrac{Ms}{N-M}$, $u=s+n_0$. If $m'h\ge1$ there is no such place.
\end{enumerate}
\proofgap
\noindent\emph{Proof.} (a) $eu$ and $ew$ are integers with $ew\,N=eu\,M$, so $eu=N\ell$ and $ew=M\ell$ with $\ell\ge1$. Since $7\mid M$ and $e\le[K:\Q]\le24$, $w\ge7/24$. (b) Write $h=M_0/N_0$ in lowest terms; $7\nmid N_0$. By (R), $|X|^{N_0}=|y|^{M_0}$, so $X^{N_0}=\pm y^{M_0}$. At $\p$, $X\equiv-1$ and $y\equiv1$, so $\zeta=X/\bigl(-(1-v)^h\bigr)$ is a principal unit with $\zeta^{N_0}=\pm1$; then $\zeta^{2N_0}=1$, and a principal unit of order prime to $7$ is $1$. The coefficient of $v^k$ in $U$ is $(-1)^k\binom{h-1}k/(k+1)$, of valuation at least $-v_7(k+1)$, and $v_7(k+1)\le(k-1)\cdot\frac7{24}$ for $k\ge1$; so $W$ is integral on $v(v)\ge\frac7{24}$. (c) By (b), $u=s+w$; with $w=m'h\,u$ this gives $(1-m'h)w=m'hs>0$. \hfill$\square$
\qedgap
In these coordinates $Y=(1-v)/v$, $\ga+Y=L/v$ with $L=1+(\tau-1)v$, and $D=h\,D_0$ with $D_0=UL-m'h$. With $X=-1+hvU$ and $Y=(1-v)/v$ substituted, $\Psi_j=q_j/v^{3j}$ with $q_j$ a polynomial in $h,\tau,m',B,C,v,U$ with $7$-integral coefficients ($174$, $2{,}864$, $24{,}279$, $124{,}615$ monomials), so $\la_j=q_j/(v^{3j}h^{3j}D_0^{3j})$ (\path{canon.py}, \path{canonical_monomials.py}; $m$ symbolic). Write $T=\max(0,-v_7(\tau))$ and $c=v(vC)=v_7(C)+n_0$. At a place of pattern~(1) with $T<n_0$, $L\equiv1$, $U\equiv1$ and $D_0\equiv1$.

\stmtgap
\noindent\textbf{Lemma 12.3} (the first coefficient; \path{disc_identity.py}, \path{canonical_poles.py}, part~4)\textbf{.} As polynomials in $h,\tau,m',B,C,v,U$, $vD=hv\,D_0$ and $P_1:=v\Psi_1/h^2$ is a polynomial with
\begin{align*}
 P_1={}&\tfrac12D_0^2\bigl(LB^2+2m'hv\,BC+m'hv^2U\,C^2\bigr)\\
 &+\tfrac12m'h\,D_0\,B\bigl(L(1-hvU)+U(1-v)(L-1)-m'h(1-v)\bigr)\\
 &+\tfrac12m'hv\,D_0\,C\bigl(U^2(1-v)(L-1)-m'h(U(1-v+hv)-1)\bigr)-\tfrac1{24}U^2L^3+h\,Q_0,
\end{align*}
where $Q_0$ is a polynomial in $v,U,h,\tau,m'$ with $7$-integral coefficients in which every monomial $v^i\tau^d$ has $i\ge d$. And $\la_1=P_1/(hvD_0^3)$. For $B$ integral, $P_1\equiv F_B:=\frac{12B^2-1}{24}$ modulo the place when $c>0$; $F_B$ is a unit for every $B\in\Z_7$, since $3$ is not a square modulo $7$.

\stmtgap
\noindent\textbf{Lemma 12.4} (the higher coefficients; \path{canonical_monomials.py})\textbf{.} Let $m'$ be a unit at $7$, $s>0$, $w=v(v)>0$, $v(\tau v)>0$, $U$ a unit, $P=LB+m'hvC$, $Q=B+vUC$, $\pi=v(P)$, $\varkappa=v(Q)$. With the Bernoulli polynomials $B_k$,
\begin{enumerate}[label=(\alph*)]
\item if $v(B)\ge0$ and $c>-\frac23s$, then $j(j+1)(1+X)^j\la_j\equiv B_{j+1}(B+\frac12)$ modulo the place for $j=2,3,4$, and for $j=1$ if $c>-\frac12s$;
\item if $v(B)\ge0$ and $c=-\frac23s$, the same holds for $j=3,4$, and $6(1+X)^2\la_2\equiv B_3(B+\frac12)-m'^2h^2U^2(vC)^3$;
\item if $v(B)<0$ or $c<-\frac23s$, then $v(\la_2)=\min(3\pi,2s+3\varkappa)-2(s+w)$ when $3\pi\ne2s+3\varkappa$, and $v(\la_3)=4\pi-3(s+w)$ otherwise; so $\la_2$ and $\la_3$ are not both $0$;
\item if $U=1+vW$ with $W$ integral, $v(B)>0$ and $c=-\frac12s$, then $6h^2v^2\la_2=-\frac14(B+m'hvC)-m'^2h^2(B+vC)^3$ plus terms of valuation larger than $\min(v(B),\frac12s)$; if moreover $s\ge2$ and $v(B)\ge1$, then $12(hv)^3\la_3=\frac7{240}$ plus terms of valuation larger than $1$.
\end{enumerate}
\proofgap
\noindent\emph{Proof.} Each statement says that every monomial of an explicit polynomial (for (a): $j(j+1)(hvU)^jq_j-B_{j+1}(B+\frac12)h^{3j}D_0^{3j}v^{3j}$; for (c): the parts of $\la_2,\la_3$ of lower degree in the shifts, rewritten in $P,Q$; for (d): $6h^2v^2q_2+(\cdots)h^6D_0^6v^6$ and $12h^3v^3q_3-\frac7{240}h^9D_0^9v^9$) has valuation above an explicit bound on a polyhedral cone of valuations $(s,v(B),c,w,v(\tau))$; the valuation of a monomial is linear on the cone, and the inequality is checked on its extreme rays, with the strictness conditions, in exact arithmetic. For (c) the parts of top degree in the shifts are the tree terms
\[
 6h^2v^2D_0^3\la_2\big|_{\deg3}=U(1-hvU)P^3-m'^2h^2(1-v)Q^3,
\]
\begin{align*}
 24h^3v^3D_0^5\la_3\big|_{\deg4}={}&\bigl(3U^2(1-hvU)^2L-U(1-hvU)(1-2hvU)D_0\bigr)P^4\\
 &-6m'^2h^2U(1-hvU)(1-v)P^2Q^2+m'^3h^3(1-v)\bigl(3(1-v)U-(2-v)D_0\bigr)Q^4,
\end{align*}
checked as polynomial identities; on the line $3\pi=2s+3\varkappa$ the three terms of the second have valuations $4\pi$, $4\pi+\frac23s$, $4\pi+\frac13s$, and the coefficient of $P^4$ is $2$ modulo the place. \hfill$\square$
\qedgap
The values used: $B_2(\frac12)=-\frac1{12}$, $B_3(\frac12)=B_5(\frac12)=0$, $B_4(\frac12)=\frac7{240}$; modulo $7$ the only common zero of $B_4(B+\frac12)$ and $B_5(B+\frac12)$ is $B\equiv0$ (\path{canonical_poles.py}, part~5e).

\subsection{At most one nonunit embedding}\label{n58:s:3}
\stmtgap
\noindent\textbf{Proposition 12.5}\textbf{.} Let $s>0$, assume (D24), and let $T<n_0$. If there is a place of pattern~(1), then $B\in7\Z_7$, $c>-\frac23s$ and $v_7(r)<0$, and there is at most one embedding of pattern~(1).

\proofgap
\noindent\emph{Proof.} At such a place $L\equiv1$, so Lemma~12.4 applies. By (c), $v(B)\ge0$ and $c\ge-\frac23s$. By (a) or (b), $B_4(B+\frac12)\equiv B_5(B+\frac12)\equiv0$, so $B\equiv0$, and $B\in7\Z_7$ since $B$ is rational. If $c=-\frac23s$, (b) leaves $6(1+X)^2\la_2\equiv-m'^2h^2U^2(vC)^3$, a unit; so $c>-\frac23s$.

\emph{The count.} Every embedding of pattern~(1) gives a zero $v$ of $F(v)=P_1(v,U(v))-rhvD_0(v)^3$ with $v(v)=n_0$, and distinct embeddings give distinct zeros, because $X$ is determined by $v$ (Lemma~12.2(b)). Fix $v_1$ with $v(v_1)=n_0$ and put $v=v_1V$. By the computation of Lemma~12.4(a) for $j=1$ (the monomials with at most one $C$ are of positive relative valuation, and among those with $C^2$ the monomial $m'h^4v^5C^2U^4$ is alone),
\[
 2U\,P_1=B_2(B+\tfrac12)D_0^3+m'h\,(vC)^2U^4+(\text{terms of valuation larger than }\min(0,s+2c)),
\]
and $B_2(B+\frac12)=B^2-\frac1{12}\equiv-\frac1{12}$. Let $\mu=\min(0,\ s+2c,\ v(rh)+n_0)$ and $\varpi$ an element of valuation $\mu$. Each monomial, with $v=v_1V$ and $U=1+v_1VW(v_1V)$, is a power series in $V$ whose coefficients have at least its valuation at the place ($W(v_1V)$ has integral coefficients by Lemma~12.2(b)); so $F(v_1V)/\varpi$ is a power series with integral coefficients tending to $0$, and its reduction is
\[
 \bar G(V)=\bigl[-\tfrac1{24}\bigr]+\bigl[a_2V^2\bigr]-\bigl[a_1V\bigr],\qquad a_2=\overline{\tfrac12m'h\,v_1^2C^2/\varpi},\quad a_1=\overline{rhv_1/\varpi},
\]
where a bracket is present if its valuation is $\mu$. By Strassmann's theorem the zeros with $|V|=1$ are at most the nonzero roots of $\bar G$, counted with multiplicity, and those in one residue class of $V$ at most the multiplicity of that root.
\begin{center}
\begin{tabular}{lll}\toprule
range&$\bar G$&nonzero roots\\\midrule
$c>-\frac12s$&$-\frac1{24}-a_1V$, or a single term&one if $v_7(r)=-s-n_0$, else none\\
$-\frac23s<c<-\frac12s$&$a_2V^2-a_1V$, or a single term&one if $v_7(r)=2v_7(C)+n_0$, else none\\
$c=-\frac12s$&$-\frac1{24}+a_2V^2-a_1V$&at most two\\\bottomrule
\end{tabular}
\end{center}
In the first two rows $v_7(r)<0$ whenever there is a root. In the last row, if $s\ge2$, Lemma~12.4(d) (with $v(B)\ge1$) gives $\la_3\ne0$, so there is no place. If $s=1$, then $v(B)\ge1>\frac12$, and Lemma~12.4(d) reads $-\frac14m'hvC(1+4\xi)\equiv0$ modulo terms of valuation larger than $\frac12$, with the unit $\xi=m'h(vC)^2$; so $\xi\equiv-\frac14$ at every embedding of pattern~(1). Then $\bar G(\bar V)=0$ gives $rhv\equiv-\frac1{24}+\frac12\xi\equiv-\frac16$, so $v_7(r)=-s-n_0<0$, and all such embeddings have the same residue $\bar V$. Two of them would make $\bar V$ a double root of $\bar G$, which needs $a_2\bar V^2=-\frac1{24}$, that is $\xi\equiv-\frac1{12}$; but $-\frac1{12}\not\equiv-\frac14\pmod7$. \hfill$\square$
\qedgap
\stmtgap
\noindent\textbf{Lemma 12.6} (ramification)\textbf{.} Let $s>0$, $\tau=a/b$ in lowest terms with $7^T\,\|\,b$, $T\ge1$, and let $\p$ be a place of pattern~(1) with $w>\frac16$ and ramification index $e$. If $n_0<T+\frac16$, in particular if $T\ge n_0$, then $e\ge7$.

\proofgap
\noindent\emph{Proof.} Let $c_0=\operatorname{lcm}(N,b)$. By (R) the second equation cleared is $(1-y)^{c_0}=\pm x^{-Mc_0/N}y^{ac_0/b}$. Put $\rho=(1-y)^Nx^M\in K$; then $\rho^{c_0/N}=\pm y^{ac_0/b}$, and $v(\rho)=Nn_0-M(s+n_0)=0$ by Lemma~12.2(c). Here $c_0/N=7^Tk_1$ with $7\nmid k_1$, and $ac_0/b$ is prime to $7$. Let $q$ be the $k_1$-th power of the principal part of $\rho$; it is a principal unit, and $q^{7^T}=y^{ac_0/b}$, which has $v(y^{ac_0/b}-1)=w=n_0$. If $v(q-1)\ge\frac16$, then $v(q^7-1)\ge\frac76$, and each further seventh power adds $1$; so $v(q^{7^T}-1)\ge T+\frac16>n_0$, a contradiction. Hence $0<v(q-1)<\frac16$, and $K_\p$ contains an element of such a valuation only if $e\ge7$. \hfill$\square$
\qedgap
\stmtgap
\noindent\textbf{Lemma 12.7} (the count on the disc with a pole of $\tau$; \path{canonical_poles.py}, part~7)\textbf{.} Let $s\ge1$, $T\ge1$, and pass to the inverse chart: $J=(\tau B+m'hC)/\Delta_c$, $K_{\rm sh}=(C+hB)/\Delta_c$, $R=\frac12(JB+m'K_{\rm sh}C)+\frac{1+m'}{24}-r$. Then $F=P_1-rhvD_0^3$, written in $v,U,h,\tau,m',J,K_{\rm sh},R$ and with $U=U(v)$, has at most five zeros on the disc $v(v)\ge\frac7{24}$, and at most three if $J,K_{\rm sh},R$ are integral.

\proofgap
\noindent\emph{Proof.} The principal part is $F_{\rm pr}=U^3\tau^3v^3\bigl(F_J/U-\frac12m'hK_{\rm sh}^2(1-v)+hRv\bigr)$ with $F_J=(12J^2-1)/24$, and $F-F_{\rm pr}$ has $272$ monomials with $7$-integral coefficients, degree at most $3$ in $\tau$ and at most $1$ in $R$. With $\rho=\frac7{24}$, $b=v_7(J)$, $c=v_7(K_{\rm sh})$, $A=\min(0,2b)$, $E=s+2c$, every monomial $v^iU^uh^l\tau^dJ^jK_{\rm sh}^k$ of $F-F_{\rm pr}$ satisfies $(i-3)\rho+ls+(3-d)T+jb+kc>\min(A,E)$ on each of the three cones of \cite{HB} ($750$ inequalities, least constant $\frac12$), and the monomials with $R$ are smaller than the $R$-term. So for $A\ne E$ the scaled series has a reduction of degree at most $4$; on $A=E$ the $R$-term dominates if $v_7(R)<A-s$, again degree $4$; for $v_7(R)\ge A-s$ the $538$ inequalities with $(i-5)\rho$ hold (least constant $\frac18$), and in $F/(\tau^3U^3)$ the coefficient of $v^5$ is $F_J(h^2-1)/12$, of valuation exactly $A$ (the coefficient of $v^2$ in $1/U$ is $(h^2-1)/12$). Strassmann's theorem gives at most five zeros, and at most three when the inverse data are integral. At $m=1$ the program reproduces the $585$ and $428$ inequalities of \cite{HB}. \hfill$\square$
\qedgap
\stmtgap
\noindent\textbf{Theorem 12.6.} Let $s>0$, $\tau\ne1$, and assume (D24). Then $n_1\le1$; if $T<n_0$, $\tau\in\Z_{(7)}$ and the shifts are integral, a place of pattern~(1) forces $v_7(r)<0$.

\proofgap
\noindent\emph{Proof.} If $m'h\ge1$, $n_1=0$ (Lemma~12.2). If $T<n_0$, Proposition~12.5. If $T\ge n_0$, a place of pattern~(1) has $e\ge7$ (Lemmas~12.2(a) and~6), so at least seven embeddings belong to it; they are distinct zeros of $F$ on the disc, against Lemma~12.7. So there is none. \hfill$\square$
\qedgap
\subsection{The places with unit letters, and the bound}\label{n58:s:4}
\stmtgap
\noindent\textbf{Proposition 12.8} ($s>0$, $\tau\ne1$)\textbf{.} Under (D24), $[K:\Q]\le3$.

\proofgap
\noindent\emph{Proof.} By Theorem~12.6, $n_1\le1$. If $n_1=0$, all letters are units above $7$ and $X$, $y$ are global units, so Theorem~10.7 gives $[K:\Q]\le3$. Let $n_1=1$. The places with unit letters are those of an integral chart: the canonical chart itself if $\tau\in\Z_{(7)}$, with residue $(1,0,\bar\tau)$, and otherwise the inverse chart, with residue $(1,0,0)$ (Proposition~9.4(a), since $v_7(\Delta_c)=v_7(\tau)$ then). Both residues have zero coupling and $\bar\al=1$.
\begin{itemize}
\item If the shifts of that chart have a pole, Theorem~8.1, puts every place with unit letters at the corner $(X,Y)\equiv(-1,\cdot)$, where $1+X$ is not a unit; so $n_u=0$ and $[K:\Q]=1$.
\item If they are integral and the scalar of that chart has a pole, there is no place with unit letters (Corollary~6.1a). If they are integral and the scalar is integral, the places with unit letters are determinant-unit places (Proposition~6.1). If the census fibre is finite, $n_u\le1$ by Lemma~11.4 (otherwise all embeddings would be admissible); if it is a curve fibre, $n_u\le2$ by the proof of Proposition~6.2a, which uses only embeddings with unit letters. So $[K:\Q]\le3$.
\end{itemize}
\hfill$\square$
\qedgap
\stmtgap
\noindent\textbf{Proposition 12.9} ($s>0$, $\tau=1$)\textbf{.} Under (D24), $[K:\Q]\le2$.

\proofgap
\noindent\emph{Proof.} The chart $(1,-h,1;m')$ is $7$-integral with residue $(1,0,1)$. Its places of pattern~(2) are places of pattern~(1) of the $S$-image $(1,-m'h,1;1/m')$, which is again canonical with $v_7(m'h)=s$ and $\tau=1$ (Section~\ref{note:55}). By Proposition~12.5 (with $T=0$), there is at most one embedding of each pattern, and a place of either pattern forces a pole of $r$ if the shifts are integral (of $r/m'$ for the $S$-image). If the shifts have a pole, Section~\ref{note:54} leaves no place with unit letters, so $[K:\Q]=n_1\le2$. If they are integral and $r$ has a pole, Corollary~6.1a leaves no place with unit letters, so again $[K:\Q]\le2$. If they are integral and $r$ is integral, there is no nonunit place, and Theorem~6.2 gives $[K:\Q]\le2$. \hfill$\square$
\qedgap
\subsection{The reciprocal chart}\label{n58:sec:recip}\label{n58:s:5}
\stmtgap
\noindent\textbf{Lemma 12.10} (\path{reciprocal.py})\textbf{.} The word $T_1,T_2,I,S$ has pivots $1$, $\tau-m'h^2$ and $-m'h^2/(\tau-m'h^2)$, all nonzero, and sends $(1,-h,\tau;m')$ to the canonical chart
\[
 h^*=\frac1h,\qquad\tau^*=\frac{1+m'h^2-\tau}{m'h^2},\qquad m^*=\frac1{m'},\qquad (X^*,y^*)=(-y,-X),
\]
with $\tau^*-m^*h^{*2}=(m'h^2-\tau)/(m'h^2)\ne0$ and $\tau^*-1=(1-\tau)/(m'h^2)$. \hfill$\square$
\qedgap
\proofgap
\noindent\emph{Proof of Theorem~12.1.} If $v_7(h)>0$, Propositions~12.8 and~12.9. If $v_7(h)<0$, the reciprocal chart is a real datum with the same field (Proposition~9.3), $h^*>0$, $m^*\in\{2,\frac12\}$, $v_7(h^*)>0$, and $\tau^*=1$ exactly when $\tau=1$; Propositions~12.8 and~12.9 apply to it. \hfill$\square$
\qedgap
\subsection{The \texorpdfstring{$7$}{7}-adic bound for \texorpdfstring{$m=2$}{m = 2}}\label{n58:sec:end}\label{n58:s:6}
\stmtgap
\noindent\textbf{Corollary 12.11.} Let $(P;x,y)$ be a real datum with a positive chart and $m=2$, and assume (D24). Then $[K:\Q]\le3$.

\proofgap
\noindent\emph{Proof.} Off the five loci: Proposition~10.1 and Theorem~9.6. On the loci with $\be=0$: Proposition~10.2. On the loci with $\be\ne0$, take the canonical chart through the first locus of $E_2,E_3,E_4,E_5,E_1$ that contains $A$ (Proposition~10.3): if $h$ is a unit at $7$, Corollary~10.8 and Theorem~11.1; if not, Theorem~12.1 above. \hfill$\square$
\qedgap
In the proof of Corollary~12.11, (D24) enters through Lemma~12.2(a) when $v_7(h)\ne0$. A modular sum with $d=(1,2)$ gives a real datum with a positive chart by Corollary~2.4; the assembly is in Section~\ref{note:60}.

\subsection{Checks and files}\label{n58:s:7}
\path{disc_identity.py}, \path{reciprocal.py}, \path{canonical_monomials.py} and \path{canonical_poles.py} were rerun for this section (under a minute in all); they compute with $m$ indeterminate. \path{canonical_monomials.py} is the proof of Lemma~12.4 by monomial inequalities on cones; \path{canonical_poles.py} gives Lemma~12.3 (part~4), the Bernoulli zeros (part~5e), the cone inequalities of Lemma~12.7 (part~7) and numerical tests of Lemma~12.4 and of the table in Proposition~12.5 at explicit $7$-adic data (parts~5 and~6).

\section{Points of degree at most two, and dependent points of degree three}\label{note:39}

For $d=(1,2)$ the data whose distinguished Nahm point has degree $[K:\Q]\le2$ are classified, and so are the data of degree three whose point is multiplicatively dependent or whose matrix is diagonal. The conditions used are $\la_2=\la_3=\la_4=0$; $\la_5=\la_6=0$ is checked afterwards.
\begin{itemize}
\item \emph{Degree one} (Theorem~13.1). Apart from $x=y=\frac12$, the only rational points are $(\frac23,\frac34)$ and $(\frac13,\frac14)$, with the matrices $M_1=\sm2122$ and $M_5=\sm1{-1/2}{-1}1$. The proof uses Mih\u{a}ilescu's theorem.
\item \emph{Dependent and diagonal points of degree at most three} (Theorem~13.2). On each of the $25$ one-parameter families of the scalar table of \cite{HB}, two resultants reduce $\la_2=\la_3=\la_4=0$ to a nonzero polynomial in the parameter. Positive definite members survive only at $b=0$ and on the golden families at $b=\pm\frac12$, which give $M_4=\sm{3/2}{1/2}11$ and $M_8=\sm1{-1/2}{-1}{3/2}$. No cubic point survives.
\item \emph{Independent quadratic points} (Theorem~13.3). The only one is $(\varphi/\sqrt5,\sqrt5/\varphi^2)$ with $M_3=\sm3244$, together with its reflection, which has $M_7=\sm1{-1/2}{-1}{3/4}$. The proof adapts \cite[Sections~28--29]{HB} to the weights $2:1$. For $m=1$ the case $\al=\ga=1$ is excluded by symmetry; here, when it has nonunit primes of two kinds, it is handled with Smyth's theorem.
\item \emph{Shifts} (Theorem~13.4, Corollary~13.5). All rational shifts are found exactly, and $\la_5=\la_6=0$ holds for each of them. There are $71$ data: $20$ on the six matrices above, which are the $d=(1,2)$ entries of Mizuno's table of degree at most two, and $51$ on nine diagonal matrices. Of the diagonal data, $49$ are products of rank-one modular data, and the other two are eta quotients.
\end{itemize}
The independent points of degree three are treated in Sections~\ref{note:40} and~\ref{note:41}; the modularity of the data is discussed in Sections~\ref{note:60} and~\ref{note:61}.

\subsection{Setting}\label{n39:s:1}
We use the notation of Sections~\ref{note:59} and~\ref{note:49}, with $m=2$. The matrix is $A=\sm\al\be{2\be}\ga$ with $AD=\sm\al{2\be}{2\be}{2\ga}$ positive definite, that is $\al>0$ and $\Delta=\al\ga-2\be^2>0$. The shifts are $b=(b_1,b_2)=(B,2C)$, and $\la_1=c+\frac18$. The distinguished point is the unique solution in $(0,1)^2$ of
\begin{equation}\tag{N}
1-x=x^\al y^\be,\qquad 1-y=x^{2\be}y^\ga,
\end{equation}
$K=\Q(x,y)$, $X=x/(1-x)$, $Y=y/(1-y)$, $D=(\al+X)(\ga+Y)-2\be^2$ and $\la_j=\Psi_j/D^{3j}$ as in \path{engine.py}. For $u\ne0,1$ put $\delta(u)=[u]\wedge[1-u]\in\Lambda^2(K^\times\otimes\Q)$. By (N), $\delta(x)=\be\,[x]\wedge[y]$ and $\delta(y)=-2\be\,[x]\wedge[y]$, so
\begin{equation}\tag{W}
2\,\delta(x)+\delta(y)=0 .
\end{equation}
The point is \emph{dependent} if $\delta(x)=0$, equivalently $\delta(y)=0$, and \emph{independent} otherwise. An independent point has $\be\ne0$. Reflection $(A,x,y)\mapsto(A^{-1},1-x,1-y)$ preserves (N), positive definiteness, $d$ and $K$. Exchange of the coordinates does not preserve $d$.

\subsection{Degree one}\label{n39:s:2}
\stmtgap
\begin{quote}
\textbf{Theorem 13.1.} Let $x,y\in\Q\cap(0,1)$ satisfy (W) with $\delta(x)\ne0$. Then $(x,y)=(\frac23,\frac34)$ or $(\frac13,\frac14)$. The matrices are $M_1=\sm2122$ and $M_5=\sm1{-1/2}{-1}1$; both are positive definite. A dependent rational point is $x=y=\frac12$, with $A_b=\sm{1-b}b{2b}{1-2b}$ and $b<\frac13$.
\end{quote}
\proofgap
\noindent\emph{Proof.} Write $x=a/c$, $1-x=b/c$ with $a+b=c$ coprime. Then $\delta(x)=[a]\wedge[b]+[b]\wedge[c]+[c]\wedge[a]$. Expanded in the basis $[p]\wedge[q]$, a coefficient is nonzero exactly when $p$ and $q$ divide different members of $\{a,b,c\}$, and it is then $\pm v_p(\cdot)v_q(\cdot)$. So the support of $\delta(x)$ is the complete multipartite graph whose parts are the nonempty sets of prime divisors of $a$, $b$ and $c$. By (W) the graphs of $x$ and $y$ are equal. In a complete multipartite graph two vertices lie in the same part exactly when they are not joined, so the parts are equal too. Let $e_i$ and $f_i$ be the exponent vectors of $x$ and $y$ on part $i$. Then (W) gives $2e_i(p)e_j(q)=f_i(p)f_j(q)$ for $p,q$ in different parts $i\ne j$, so $f_i=\la_ie_i$ with $\la_i\in\Q_{>0}$ and $\la_i\la_j=2$. Three parts would give $\la_i^2=2$. If $\delta(x)\ne0$ there are therefore exactly two parts. Then one of $a,b$ is $1$ (if both were, $x=\frac12$ and $\delta(x)=0$), so $\{x,1-x\}=\{1/c,(c-1)/c\}$ and likewise $\{y,1-y\}=\{1/f,(f-1)/f\}$. Put $A=c-1\ge2$ and $F=f-1\ge2$. One of the following holds for some $\kappa\in\Q_{>0}$:
\[
\text{(i)}\ F=A^\kappa,\ F+1=(A+1)^{2/\kappa};\qquad \text{(ii)}\ F=(A+1)^\kappa,\ F+1=A^{2/\kappa}.
\]
Write $A=g^k$ and $A+1=h^l$ with $g,h$ not perfect powers. A rational power of $g$ that is an integer has an integral exponent, so in (i) $F=g^P$, $F+1=h^Q$, and in (ii) $F=h^Q$, $F+1=g^P$, with positive integers $P,Q$ and $PQ=2kl$. By Mih\u{a}ilescu's theorem the only consecutive perfect powers with exponents at least two are $8,9$.

In case (i): if $(g^k,h^l)=(8,9)$, then $2^P+1=3^Q$ forces $(P,Q)\in\{(1,1),(3,2)\}$, against $PQ=12$. If $(g^P,h^Q)=(8,9)$, then $2^k+1=3^l$ gives $2kl\in\{2,12\}\ne6$. Otherwise $\min(k,l)=\min(P,Q)=1$. For $P=1$: $k=1$ gives $Q=l$ and $l=2l$; and $k\ge2$, $l=1$ gives $g+1=(g^k+1)^Q>g+1$. For $Q=1$: $l=1$ gives $P=k=2k$; and $l\ge2$, $k=1$ gives $(h^l-1)^P=h-1$, impossible. So (i) never holds.

In case (ii): $(g^k,h^l)=(8,9)$ gives $3^Q+1=2^P$, so $PQ=2\ne12$; $(h^Q,g^P)=(8,9)$ gives $3^k+1=2^l$, so $2kl=4\ne6$. Otherwise, if $Q=1$ then $F=h\le A+1$ and $F+1=A^{2l}\ge A^2$, so $A^2\le A+2$, $A=2$, $F=3$. If $P=1$ then $g=A^{2/\kappa}$ and $A=g^k$ give $\kappa=2k\ge2$, so $F=(A+1)^\kappa>A\ge g=F+1$, a contradiction.

Hence $c=3$ and $f=4$. Now $\delta(\frac13)=[2]\wedge[3]=-\delta(\frac23)$ and $\delta(\frac14)=-2[2]\wedge[3]=-\delta(\frac34)$, so (W) leaves $(\frac13,\frac14)$ and $(\frac23,\frac34)$. Since $x,y$ are independent, the exponents in (N) are unique; they are read off at the primes $2,3$. If $\delta(x)=0$ then $x=\frac12$, since $[a]\wedge[b]+[b]\wedge[c]+[c]\wedge[a]=0$ forces $a=b=1$. Then $y=\frac12$ too, and (N) gives $\al+\be=1=2\be+\ga$. Positive definiteness is $2-6b>0$. \hfill$\square$
\qedgap
Part~1 of \path{m2_low.py} confirms this for all rationals with denominator at most $400$ and checks the matrices. It also checks the consecutive-power step for $n<10^4$ and $\kappa=p/q$ with $p,q\le12$; this is only a sanity check.

\subsection{Dependent and diagonal points}\label{n39:s:3}
\stmtgap
\noindent\textbf{Lemma 13.2} (\cite[Proposition~27.1]{HB}, with $m=2$). Let the point be dependent or $A$ diagonal, and $[K:\Q]\le3$. Then one of the following holds.
\begin{enumerate}[label=(\alph*)]
\item $\be\ne0$, and $x=v^r$, $1-x=v^s$, $y=v^p$, $1-y=v^q$ for one row of the scalar table and $(r,s),(p,q)\in P_v$. Here $v$ is the root in $(0,1)$ of $v^2+v-1$ ($P_v=\{(1,2),(2,1)\}$), of $v^3+v-1$ ($\{(1,3),(3,1)\}$) or of $v^3+v^2-1$ ($\{(2,3),(3,2),(1,5),(5,1)\}$). Then
\[
A_b=\begin{pmatrix}(s-pb)/r&b\\2b&(q-2rb)/p\end{pmatrix},\qquad \det(A_bD)\,\frac{rp}{2}=sq-(2rs+pq)b,\qquad b<\frac{sq}{2rs+pq}.
\]
\item $\be\ne0$, $x=y=\frac12$, and $A_b$ is the family of Theorem~13.1.
\item $\be=0$, and $x,y$ are scalar points with $[\Q(x,y):\Q]\le3$: both from the same row (the case $b=0$ of (a) or (b)), or one of them is $\frac12$ and the other is golden or cubic (the $16$ \emph{mixed} pairs).
\end{enumerate}
\proofgap
\emph{Proof.} If $\delta(x)=0$ then $\delta(y)=0$ by (W). With $\be\ne0$, (N) puts $y$ and $1-y$ in the $\Q$-span of $x$ and $1-x$, so all four lie in one rank-one group, and the argument of \cite{HB} applies unchanged. Only the second row of the matrix changes. The bound on $b$ gives $\al,\ga>0$ as well. If $\be=0$, each coordinate solves a scalar equation $1-u=u^c$. The table has no other rows of degree at most three, and two different nonrational rows give a field of degree at least $6$: the two cubic fields have discriminants $-31$ and $-23$. \hfill$\square$
\qedgap
On a family the coordinates of $\Psi_2,\Psi_3,\Psi_4$ in the basis $1,v,v^2$ are polynomials $E_k\in\Z[b,B,C]$. Every rational solution of $\la_2=\la_3=\la_4=0$ is a common zero.
\stmtgap
\begin{quote}
\textbf{Theorem 13.2.} On each family let $R=\Res_C(E_0,E_1)$ and $R'=\Res_C(E_0,E_2)$, written $R=c(b)P(b,B)$ and $R'=c'(b)P'(b,B)$ with contents $c,c'\in\Z[b]$, and let $r=\Res_B(P,P')$. Then $r\ne0$, and the rational roots of $cc'r$ are:
\begin{center}\small
\begin{tabular}{lll}
\toprule
family & rational roots & $b$ below the bound\\
\midrule
(b) $x=y=\frac12$, $b<\frac13$ & $0,\frac12,\frac23,1$ & $0$\\
golden $(1,2),(1,2)$, $b<\frac23$ & $0,\frac12,1$ & $0$, $\frac12$ ($M_4$)\\
golden $(1,2),(2,1)$, $b<\frac13$ & $0,\frac12,1$ & $0$\\
golden $(2,1),(1,2)$, $b<\frac13$ & $0,\frac13,\frac12,1$ & $0$\\
golden $(2,1),(2,1)$, $b<\frac16$ & $-\frac12,0,\frac12$ & $-\frac12$ ($M_8$), $0$\\
cubic, both pairs of the same type (12 families) & $0$ & $0$\\
$v^3+v^2-1$, pairs of different types (8 families) & none & none\\
\bottomrule
\end{tabular}
\end{center}
Here the first column gives $(r,s),(p,q)$. The \emph{type} of a pair is $\{(1,3),(3,1)\}$, $\{(2,3),(3,2)\}$ or $\{(1,5),(5,1)\}$. So every positive definite dependent datum of degree at most three has $b=0$, or is $M_4$ or $M_8$ at $x=y=\rho$ or $x=y=\rho^2$, where $\rho=(\sqrt5-1)/2$.
\end{quote}
\proofgap
\noindent\emph{Proof.} $R$ lies in the ideal $(E_0,E_1)$ of $\Z[b,B,C]$, and $r$ in $(P,P')$. So a common zero $(b_0,B_0,C_0)\in\mathbb C^3$ has $c(b_0)=0$, or $c'(b_0)=0$, or $P(b_0,B_0)=P'(b_0,B_0)=0$ and then $r(b_0)=0$. No positivity of $D$ is used. The polynomials are computed exactly, and $r\ne0$ is checked (part~2). For the cubic families $E_0,E_1,E_2$ are the three coordinates of $\Psi_2$, and $\deg r=567$. For the golden families they are the two coordinates of $\Psi_2$ and the first of $\Psi_3$, with $\deg r\in\{777,783\}$. For (b) they are $\Psi_2,\Psi_3,\Psi_4$, with $\deg c=\deg c'=15$ and $\deg r=972$. In the other cases the contents are constant. Factoring over $\Z$ gives the roots. \hfill$\square$
\qedgap
The $b=0$ members are diagonal. They and the $16$ mixed pairs are treated with the matrix fixed in Theorem~13.4. In particular the twelve cubic diagonal matrices and the eight cubic mixed pairs have no rational shift at all.

\subsection{Independent quadratic points}\label{n39:s:4}
\stmtgap
\noindent\textbf{Lemma 13.3.} Let the point be independent, let $\p$ be a prime of $K$, and put $u=v_\p(x)$, $v=v_\p(y)$. If $(u,v)\ne(0,0)$, then exactly one of the following holds:
\[
\begin{array}{lll}
u<0,\ v<0: & (\al-1)(\ga-1)=2\be^2 & (E_1)\\
u<0,\ v=0: & \al=1,\ \be<0 & (E_2)\\
u=0,\ v<0: & \ga=1,\ \be<0 & (E_3)\\
u>0,\ v<0: & \Delta=\al,\ \be>0 & (E_4)\\
u<0,\ v>0: & \Delta=\ga,\ \be>0 & (E_5).
\end{array}
\]
Distinct loci meet only in $E_2\cap E_3$ and $E_4\cap E_5$, and reflection exchanges these two intersections. Hence the plane spanned by $x,1-x,y,1-y$ contains a unit of infinite order unless, after reflection, $\al=\ga=1$, $\be=-h<0$, and $K$ has primes of both kinds $E_2$ and $E_3$.

\proofgap
\noindent\emph{Proof.} As in \cite[Lemma~28.1]{HB}. If $u>0$ then $v_\p(1-x)=0=\al u+\be v$; if $u<0$ then $v_\p(1-x)=u$; if $u=0$ then $\be v\ge0$; the same holds for $y$ with $(2\be,\ga)$. Both valuations positive would give $A(u,v)^t=0$, and one positive with the other zero contradicts $\al,\ga>0$. The five remaining sign patterns give the five rows. For example, $u>0>v$ gives $\al u+\be v=0$ and $2\be u+(\ga-1)v=0$, so $\al(\ga-1)=2\be^2$, and $\be>0$ follows from $v=-\al u/\be$. With $\be\ne0$, the loci $E_1$ and $E_4$ together force $\ga=1$ and then $\be=0$; the other excluded pairs fail in the same way or by the sign of $\be$. Reflection sends $\Delta=\al$ to $\ga'=1$, $\be'=-\be/\Delta$, and $\Delta=\ga$ to $\al'=1$. If only $E_1$ occurs, $X$ is a unit, and $X\ne1$ because $x\ne\frac12$. If only $E_2$ occurs, $y$ is a unit; if only $E_3$, $x$; if only $E_4$, $1-x$; if only $E_5$, $1-y$. All of these lie in $(0,1)$ or $(0,\infty)\setminus\{1\}$, so they have infinite order. \hfill$\square$
\qedgap
\stmtgap
\noindent\textbf{Proposition 13.4.} Let $\al=\ga=1$, $\be=-h$ with $0<h<1/\sqrt2$, and suppose $K$ has primes of both kinds $E_2$ and $E_3$. If $[K:\Q]\le3$, then $h=\frac12$ and $(x,y)=(\frac13,\frac14)$, which is the point of $M_5$.

\proofgap
\noindent\emph{Proof.} By Lemma~13.3 only the patterns $E_2$ and $E_3$ occur, so $v_\p(x),v_\p(y)\le0$ everywhere and $w=1/x$, $z=1/y$ are algebraic integers. (N) reads $w-1=z^h$, $z-1=w^{2h}$. With $h=M/N$ in lowest terms, Bezout gives $t\in K$, $t>1$ at the distinguished embedding, with $z=t^N$ and $w-1=t^M$. So $t$ is an algebraic integer, not a root of unity, with
\[
(t^N-1)^N=(t^M+1)^{2M},\qquad N^2>2M^2 .
\]
At a conjugate of maximal modulus $\varrho$, $(\varrho^N-1)^N\le(\varrho^M+1)^{2M}$, that is
\[
(N^2-2M^2)\log\varrho\le-N\log(1-\varrho^{-N})+2M\log(1+\varrho^{-M}).
\]
By Smyth's theorem a nonreciprocal algebraic integer $t$ has Mahler measure at least $\theta_0=1.3247\ldots$, the real root of $z^3-z-1$. Irreducible reciprocal polynomials of degree $\le3$ are quadratic, and then $\varrho\ge(3+\sqrt5)/2$. So $\varrho\ge\theta_0^{1/3}=1.0982\ldots$ in all cases. The left side increases and the right side decreases in $\varrho$, so the inequality holds at $\varrho_0=\theta_0^{1/3}$. Bound the right side by $N\varrho_0^{-N}/(1-\varrho_0^{-N})+2M\varrho_0^{-M}$, both terms decreasing for $N,M\ge11$. For $M\ge150$ (so $N\ge213$) this is below $3\cdot10^{-4}<\log\varrho_0$, while the left side is at least $\log\varrho_0$. For $M<150$ and $N\ge400$ the right side is at most $298\log2+10^{-13}$, below $(400^2-2\cdot149^2)\log\varrho_0>10^4$. Among the remaining pairs, $57$ satisfy the inequality ($M\le70$, $N\le99$). Factoring $(T^N-1)^N-(T^M+1)^{2M}$ over $\Z$ for these, the only factor of degree $\le3$ with a real root $>1$ is $T-2$, at $(M,N)=(1,2)$ (part~3(c)). \hfill$\square$
\qedgap
\stmtgap
\begin{quote}
\textbf{Theorem 13.3.} Let $[K:\Q]=2$ and let the point be independent. Then, with $\varphi=(1+\sqrt5)/2$, the point and matrix are one of
\begin{gather*}
(x,y)=\Bigl(\frac{\varphi}{\sqrt5},\ \frac{\sqrt5}{\varphi^2}\Bigr)\text{ with }A=M_3=\sm3244,\\
(x,y)=\Bigl(\frac1{\sqrt5\,\varphi},\ \varphi^{-4}\Bigr)\text{ with }A=M_7=\sm1{-1/2}{-1}{3/4}.
\end{gather*}
\end{quote}
\proofgap
\noindent\emph{Proof.} $K$ is real, since $x,y$ are, so its unit rank is one. Hence $x,1-x,y,1-y$ are not all units, since $x$ and $1-x$ are independent. By Lemma~13.3 and Proposition~13.4 the common plane contains a unit of infinite order. Neither coordinate is rational: the argument of \cite{HB} (proof of its Theorem~29.1) uses only the common plane. So \cite[Proposition~29.3]{HB} applies up to its last step. One of the six anharmonic transforms of $x$ is a unit $U=\pm e^a$, one of those of $y$ is a unit $V=\pm e^b$, and $1-U$, $1-V$ have proportional nonzero divisors. The cutoffs there ($e<13$, $a,b\le48$ for sign $+$ and $\le24$ for sign $-$) use only this proportionality, not the weights, so they hold here. Part~3(a) recomputes the enumeration: $17$ fields, $368$ pairs of shifted norms with a common base, and the same four groups as the table of \cite{HB}. For $U=\pm e^n$ with $|N(1-U)|=D^k$ the boundary $\delta(t(U))$ is $\pm nk$ times a generator fixed within the group, where $t(U)=1-U^{-1}$ or $(1-U)^{-1}$ is the representative in $(0,1)$. So (W) requires sizes in the ratio $1:2$. The sizes are $(6,6,24)$, $(2,4,30)$, $(1,1,4,6,20)$ and $(1,8)$, so the only pair is $U=-\varphi^2$, $V=\varphi^4$ in $\Q(\sqrt5)$. Of its four orientations $x\in\{t(U),1-t(U)\}$, $y\in\{t(V),1-t(V)\}$, two violate (W). The other two give $M_3$ and $M_7$, and the equations hold exactly after clearing denominators (part~3(b)). \hfill$\square$
\qedgap
\subsection{The shifts}\label{n39:s:5}
\stmtgap
\begin{quote}
\textbf{Theorem 13.4.} For the $39$ positive definite matrices left by Theorems~13.1--13.3 and Lemma~13.2(c) ($2$ of degree one, $1+6$ with $b=0$ or $b=\pm\frac12$, $12$ cubic diagonal, $16$ mixed, $2$ independent quadratic), the rational shifts with $\la_2=\la_3=\la_4=0$ are exactly those in Table~13.1. There are $71$. At each of them $\la_1$ is rational, $c=\la_1-\frac18$ is as listed, and $\la_5=\la_6=0$.
\end{quote}
\begin{table}[h]\centering\small
\begin{tabular}{ll>{\raggedright\arraybackslash}p{7.6cm}}
\toprule
$A$ & point $(x,y)$ & shifts $(b_1,b_2;\,c)$\\
\midrule
$M_1=\sm2122$ & $(\frac23,\frac34)$ & $(0,0;-\frac1{24})$, $(0,1;\frac1{24})$, $(1,2;\frac7{24})$, $(-1,-1;\frac1{24})$, $(-\frac12,0;-\frac1{48})$\\
$M_5=\sm1{-1/2}{-1}1$ & $(\frac13,\frac14)$ & $(0,0;-\frac1{12})$, $(0,1;\frac1{12})$, $(-\frac12,0;\frac1{12})$, $(-\frac12,1;\frac1{12})$, $(-\frac12,\frac12;\frac1{48})$\\
$M_4=\sm{3/2}{1/2}11$ & $(\rho,\rho)$ & $(-\frac12,0;-\frac1{40})$, $(0,1;\frac1{40})$, $(-1,1;\frac9{40})$\\
$M_8=\sm1{-1/2}{-1}{3/2}$ & $(\rho^2,\rho^2)$ & $(-\frac12,\frac12;\frac1{40})$, $(-\frac12,\frac32;\frac9{40})$, $(-\frac32,\frac52;\frac{41}{40})$\\
$M_3=\sm3244$ & $(\frac{\varphi}{\sqrt5},\frac{\sqrt5}{\varphi^2})$ & $(-\frac12,0;-\frac1{60})$, $(\frac12,2;\frac{11}{60})$\\
$M_7=\sm1{-1/2}{-1}{3/4}$ & $(\frac1{\sqrt5\varphi},\varphi^{-4})$ & $(-\frac12,\frac12;\frac1{60})$, $(-\frac12,1;\frac1{15})$\\
\midrule
$\operatorname{diag}(1,1)$ & $(\frac12,\frac12)$ & $9$ products, and $(-\frac32,2;1)$, $(\frac32,-2;1)$\\
$\operatorname{diag}(2,2),\ (2,\frac12),\ (\frac12,2),\ (\frac12,\frac12)$ & $(\rho^i,\rho^j)$ & $4$ products each\\
$\operatorname{diag}(1,2),\ (1,\frac12),\ (2,1),\ (\frac12,1)$ & mixed & $6$ products each\\
the other $20$ diagonal matrices (cubic) & & none\\
\bottomrule
\end{tabular}
\caption{The $71$ data with $[K:\Q]\le2$, or $[K:\Q]=3$ and a dependent point or diagonal matrix. In $\operatorname{diag}(\al,\ga)$ the point is $(u_\al,u_\ga)$ with $u_2=\rho$, $u_1=\frac12$, $u_{1/2}=\rho^2$.}
\end{table}

\proofgap
\noindent\emph{Proof.} Part~4: for each matrix the coordinates of $\Psi_2,\Psi_3,\Psi_4$ at the point are polynomials in $(B,C)$ over $\Q$. Their lex Gr\"obner basis is computed exactly, with no bound on heights or denominators. Every system is zero-dimensional or inconsistent. The rational roots of the last element, followed by gcds of the others, give all rational solutions, and each one is substituted back. Then $\la_1,\la_5,\la_6$ are evaluated exactly in $K$. \hfill$\square$
\qedgap
\noindent\emph{The diagonal data.} For $A=\operatorname{diag}(\al,\ga)$ the sum factorizes as $f_{\al,b_1}(q)\,f_{\ga,b_2/2}(q^2)$, where $f_{a,B}(q)=\sum_n q^{an^2/2+Bn}/(q)_n$. The rank-one data in Zagier's list are $(a;B,c)=(2;0,-\frac1{60})$, $(2;1,\frac{11}{60})$, $(1;0,-\frac1{48})$, $(1;\pm\frac12,\frac1{24})$, $(\frac12;0,-\frac1{40})$, $(\frac12;\frac12,\frac1{40})$. The $49$ data called products in Table~13.1 are exactly the products of these, with $c=c_\al+2c_\ga$ (part~4 compares the sets). The two others, at $\operatorname{diag}(1,1)$, are also modular. By Euler's identity the sum is $(-q^{1/2+b_1};q)_\infty(-q^{1+b_2};q^2)_\infty$, so they equal
\[
2q^{-1}(-q;q)_\infty(-q;q^2)_\infty\quad\text{and}\quad q^{-1}(-q;q)_\infty(-q;q^2)_\infty,\qquad (-q;q)_\infty(-q;q^2)_\infty=\frac{\eta(2\tau)^3}{\eta(\tau)^2\eta(4\tau)},
\]
and that gives $c=1$ (part~4 compares the series to $O(q^{81})$). The factors $(-q^{-1};q)_\infty$, $(-q^3;q^2)_\infty$ and $(-q^2;q)_\infty$, $(-q^{-1};q^2)_\infty$ are $(-q;q)_\infty$ or $(-q;q^2)_\infty$ times $2(1+q^{-1})$, $(1+q)^{-1}$, $(1+q)^{-1}$, $1+q^{-1}$, so the two data are products of rank-one data outside Zagier's list whose rational factors cancel.

\stmtgap
\begin{quote}
\textbf{Corollary 13.5.} Let $d=(1,2)$, and let $(A,b,c)$ be modular with distinguished point of degree $[K:\Q]\le2$, or of degree $3$ with a dependent point or a diagonal $A$. Then $(A,b,c)$ is one of the $71$ data of Table~13.1. In particular a non-diagonal modular datum of degree at most two is one of the $20$ data on $M_1,M_3,M_4,M_5,M_7,M_8$, and there is no dependent or diagonal one of degree three.
\end{quote}
\proofgap
\noindent\emph{Proof.} A modular datum has $\la_1=c+\frac18$ and $\la_j=0$ for $j\ge2$. Apply Theorems~13.1--13.4 and Lemma~13.2. \hfill$\square$
\qedgap
The list is closed under reflection: $M_1\leftrightarrow M_5$, $M_3\leftrightarrow M_7$, $M_4\leftrightarrow M_8$, and $\operatorname{diag}(\al,\ga)\leftrightarrow\operatorname{diag}(\al^{-1},\ga^{-1})$. The six non-diagonal matrices and their shifts agree with the rows of \path{known.py} and with the output of \path{shift_scan.py}; they are the $d=(1,2)$ entries of Mizuno's table~[Miz] of degree at most two.

\subsection{Checks and files}\label{n39:s:6}
\begin{itemize}
\item Part~3(a) reproduces the four groups of shifted units of \cite{HB} and the boundary sizes printed there. Part~3(b) recovers both matrices from logarithms at the two embeddings, rounds them to rationals and then verifies them exactly. Part~3(c) evaluates the bound at $40$ digits with a margin of $10^{-20}$, which can only enlarge the list of pairs, and counts real roots exactly by Sturm sequences.
\item The shifts of $M_1,M_3,M_4,M_5,M_7,M_8$ agree with \path{shift_scan.py}, which solves the same equations by a different route.
\end{itemize}
The computations use \path{m2_low.py}. Part~1: Theorem~13.1. Part~2: Theorem~13.2 (python-flint resultants). Part~3: Theorem~13.3 and Proposition~13.4. Part~4: Theorem~13.4. All four parts take about four minutes: two for part~2 and one for part~3, mostly the factorizations in Proposition~13.4.

\section{Independent cubic points with four unit letters}\label{note:40}

Let $d=(1,2)$, $[K:\Q]=3$, let the point be independent, and let $x,1-x,y,1-y$ all be units. Then $K=\Q(\zeta_7)^+$, and the point and matrix are one of Mizuno's two cubic examples,
\[
M_2=\sm1{1/2}11\ \text{at}\ (x,y)=\bigl(s,(t/s)^2\bigr),\qquad M_6=\sm2{-1}{-2}2\ \text{at}\ (x,y)=\bigl(t,1-(t/s)^2\bigr),
\]
where $t=0.4450\ldots$ is the root in $(0,\frac12)$ of $t^3-t^2-2t+1$ and $s=1-t$. Each has exactly three rational shifts with $\la_2=\la_3=\la_4=0$ (Theorem~14.5).
\begin{itemize}
\item \emph{Why the field is forced.} The weights turn $x\wedge(1-x)=-y\wedge(1-y)$ of the symmetric case into $2\,x\wedge(1-x)=-y\wedge(1-y)$, so the index of $\langle y,1-y\rangle$ in the unit group is always even. The even-index argument of \cite[Section~33.3]{HB} then applies to $y$ alone. It gives $K=\Q(\zeta_7)^+$ and six possible $y$, each of index $2$.
\item \emph{Why $x$ is small.} Hence $x,1-x$ is a basis of the unit group. With $y$ known, the Nahm equations at the distinguished embedding bound $x$ (Proposition~14.3): $-\log x<1.99$ and $-\log(1-x)<2.38$. An exact search of the resulting box finds $13$ exceptional units in $(0,1)$, and only $t$ and $s$ have index $1$.
\end{itemize}
With Section~\ref{note:39} this leaves, for $[K:\Q]\le3$, only the independent cubic points with a nonunit letter (Corollary~14.6). Their modularity is discussed in Section~\ref{note:61}.

\subsection{Setting}\label{n40:s:1}
Notation is that of Section~\ref{note:39}: $A=\sm\al\be{2\be}\ga$ with $AD$ positive definite, (N) $1-x=x^\al y^\be$, $1-y=x^{2\be}y^\ga$, and (W) $2\delta(x)+\delta(y)=0$. Let $[K:\Q]=3$ and let the point be independent with four unit letters. As in \cite[Section~33.1]{HB}, $K$ is totally real, since the unit rank of a field of signature $(1,1)$ is one. Let $E$ be the group of units that are positive at the distinguished embedding. It is free of rank two, and (W) holds in $\Lambda^2E\cong\Z$. Writing $I_x=[E:\langle x,1-x\rangle]$ and $I_y=[E:\langle y,1-y\rangle]$, this gives
\[
I_y=2I_x .
\]
Reflection $(A,x,y)\mapsto(A^{-1},1-x,1-y)$ preserves all of this and changes the sign of $\be$.

\subsection{The even index of \texorpdfstring{$y$}{y}}\label{n40:s:2}
\stmtgap
\noindent\textbf{Lemma 14.1.} Exactly one of $y,1-y$ is $z^2$ with $z\in E$, $0<z<1$, and $z,1-z,1+z$ units. Then $z\in\{t,s,t/s\}$, $K=\Q(t)=\Q(\zeta_7)^+$, and $E=\langle t,s\rangle$. So $y$ is one of
\[
t^2,\ 1-t^2=ts^{-1},\ s^2,\ 1-s^2=t^{-1}s^2,\ (t/s)^2,\ 1-(t/s)^2=t^2s^{-1},
\]
each with $I_y=2$, and therefore $I_x=1$: $x$ and $1-x$ form a basis of $E$.

\proofgap
\noindent\emph{Proof.} Since $I_y$ is even, some $y^i(1-y)^j$ with $(i,j)\not\equiv(0,0)\pmod2$ is a square in $E$. The argument of \cite[Section~33.3]{HB} shows that $y(1-y)$ is not a square, and that $y$ and $1-y$ are not both squares, because either would put every conjugate of $y$ in $(0,1)$, against $|N(y)|=1$. So exactly one of $y,1-y$ is $z^2$, and then $1-z^2=(1-z)(1+z)$ or $z^2$ is a unit, so $1\pm z$ are units. The monic cubic $g$ of $z$ has $g(0),g(1),g(-1)\in\{\pm1\}$, so it is one of eight polynomials. Four have discriminant $-23$ and one real root, and four have discriminant $49$. The latter have three roots in $(0,1)$ in all, namely $t$, $s$ and $t/s$, with characteristic polynomials $Z^3-Z^2-2Z+1$, $Z^3-2Z^2-Z+1$ and $Z^3+2Z^2-Z-1$ (part~1). The covolume of $\langle t,s\rangle$ in the logarithmic plane is $0.9101\ldots<\frac65$. By \cite[Lemma~33.2]{HB} every totally real cubic field has covolume above $\frac35$, so $[E:\langle t,s\rangle]<2$. The exponent vectors of the six coordinates are exact identities in $\Q[t]$ (part~2). \hfill$\square$
\qedgap
\subsection{A bound for \texorpdfstring{$x$}{x}}\label{n40:s:3}
For a unit $w$ put $\ell(w)=(\log|\sigma_iw|)_{i=0,1,2}$, with $\sigma_0$ the distinguished embedding. This vector lies in the zero-sum plane, and areas there are $\sqrt3$ times any $2\times2$ minor. Put $\kappa=\|\ell(t)\wedge\ell(s)\|=0.9101\ldots$, $\delta_w=-\log w$ and $s_w=-\log(1-w)$.

\stmtgap
\noindent\textbf{Lemma 14.2.} Let $x\in(0,1)$ be an exceptional unit of a totally real cubic field, with outer conjugates $r_1,r_2$. Put $l_i=\log|r_i|$, $m_i=\log|1-r_i|$ and $H=\max(\delta_x,s_x)+1+\log2$. Then $|l_i|\le H$ and $|m_i|\le H+\log2$.

\proofgap
\noindent\emph{Proof.} Here $l_1+l_2=\delta_x$ and $m_1+m_2=s_x$. For real $r$, $\log|1-r|\le\max(\log|r|,0)+\log2$ and $\log|r|\le\max(\log|1-r|,0)+\log2$, and $|r|\le\frac12$ gives $\log|1-r|\ge-1$. If $l_2\ge-\log2$ then $l_1\le\delta_x+\log2$. Otherwise $m_2\ge-1$, so $m_1\le s_x+1$ and $l_1\le s_x+1+\log2$. Hence $l_i\le H$, and $l_i=\delta_x-l_{3-i}\ge-H$. Then $m_i\le H+\log2$ and $m_i=s_x-m_{3-i}\ge-(H+\log2)$. \hfill$\square$
\qedgap
\stmtgap
\noindent\textbf{Proposition 14.3.} In the situation of Lemma~14.1, after reflection if necessary, $\delta_x<1.99$ and $s_x<2.38$. Hence every $|\log|\sigma_i(w)||$ with $w\in\{x,1-x\}$ is at most $4.76$, and $x=t^is^k$ with $|i|\le13$, $|k|\le10$.

\proofgap
\noindent\emph{Proof.} Reflect so that $\be>0$, and put $a=\al/\be$, $u=1/\be$, $c=\Delta/\be$, $j=\ga/\be$. These are positive. Solving (N) for $y$ and $1-y$ gives
\[
y=x^{-a}(1-x)^u,\qquad 1-y=x^{-c}(1-x)^j,\qquad aj-uc=2 .
\]
Since $x,1-x$ is a basis of $E$, the four exponents are positive integers. With $U=\ell(x)$, $V=\ell(1-x)$, $U'=\ell(y)$ and $V'=\ell(1-y)$, this gives $U'=-aU+uV$ and $V'=-cU+jV$, while $\|U\wedge V\|=\kappa$ because $I_x=1$. Hence
\[
u\kappa=\|U'\wedge U\|,\quad a\kappa=\|U'\wedge V\|,\quad j\kappa=\|V'\wedge U\|,\quad c\kappa=\|V'\wedge V\|,
\]
each at most the product of the two norms. At $\sigma_0$ the two equations read
\[
us_x=a\delta_x+\delta_y,\qquad js_x=c\delta_x+s_y .
\]
Let $P=\|U'\|$ and $Q=\|V'\|$; Lemma~14.1 gives them, together with $\delta_y$ and $s_y$, for each $y$.

If $x\ge\frac12$, then $\delta_x\le\log2\le s_x$. Using $u,j\ge1$,
\[
s_x\le\min\bigl(s_y+Q\|V\|\delta_x/\kappa,\ \delta_y+P\|V\|\delta_x/\kappa\bigr),
\]
where $\|V\|\le\sqrt3(s_x+1+2\log2)$ by Lemma~14.2 and $\delta_x\le e^{-s_x}/(1-e^{-s_x})$. For $s_x\ge S$ the right side is at most its value with $s_x$ replaced by $S$ in these two bounds, since $(\sigma+C)e^{-\sigma}$ decreases. The interval certificates in Appendix~\ref{app:certificates} establish the strict endpoint inequality at $S=4747/2000=2.3735$ for all six values of $y$.

If $x<\frac12$, then $s_x<\log2<\delta_x$. Using $a,c\ge1$, $\delta_x<us_x$ and $\delta_x<js_x$, so $\delta_x<\min(P,Q)\|U\|s_x/\kappa$ with $\|U\|\le\sqrt3(\delta_x+1+\log2)$ and $s_x\le e^{-\delta_x}/(1-e^{-\delta_x})$. The interval certificates establish the common bound $\delta_x<199/100=1.99$.

So $H<2.3735+1+\log2$, and Lemma~14.2 bounds all conjugate logarithms by $H+\log2<4.76$. Certified inversion of the logarithm matrix gives $|i|<12.669$, $|k|<9.334$, within the stated box. Reflection exchanges $x$ and $1-x$, and the box contains both. The endpoint and exact unit-box certificates are in Appendix~\ref{app:certificates}. \hfill$\square$
\qedgap
\subsection{The points and their shifts}\label{n40:s:4}
\stmtgap
\begin{quote}
\textbf{Theorem 14.4.} In the box of Proposition~14.3 there are exactly $13$ elements $t^is^k\in(0,1)$ with $1-t^is^k$ a unit (Table~14.1). Exactly two have index $1$, namely $t$ and $s$. Of the twelve pairs $(x,y)$ with $x\in\{t,s\}$ and $y$ from Lemma~14.1, two are multiplicatively dependent. Each of the other ten determines a unique exponent matrix, and exactly two of these are symmetrizable with $d=(1,2)$ and positive definite:
\[
(x,y)=\bigl(s,(t/s)^2\bigr),\ A=M_2=\sm1{1/2}11;\quad (x,y)=\bigl(t,1-(t/s)^2\bigr),\ A=M_6=\sm2{-1}{-2}2 .
\]
\end{quote}
\begin{table}[h]\centering\small
\begin{tabular}{rrlrr}
\toprule
$i$&$k$&$x$&$1-x$&index\\
\midrule
$0$&$1$&$0.5549581$&$t$&$1$\\
$1$&$0$&$0.4450419$&$s$&$1$\\
$2$&$0$&$0.1980623$&$ts^{-1}$&$2$\\
$1$&$-1$&$0.8019377$&$t^2$&$2$\\
$0$&$2$&$0.3079785$&$t^{-1}s^2$&$2$\\
$-1$&$2$&$0.6920215$&$s^2$&$2$\\
$2$&$-2$&$0.6431041$&$t^2s^{-1}$&$2$\\
$2$&$-1$&$0.3568959$&$t^2s^{-2}$&$2$\\
$-2$&$3$&$0.8629367$&$ts^2$&$7$\\
$1$&$2$&$0.1370633$&$t^{-2}s^3$&$7$\\
$3$&$-4$&$0.9293124$&$t^4s^{-1}$&$13$\\
$4$&$-1$&$0.0706876$&$t^3s^{-4}$&$13$\\
$3$&$8$&$0.0007930$&$t^{-8}s^{11}$&$97$\\
\bottomrule
\end{tabular}
\caption{The exceptional units $x=t^is^k\in(0,1)$ with $|i|\le13$, $|k|\le10$.}
\end{table}

\proofgap
\noindent\emph{Proof.} Part~3 tests each $t^is^k$ in the box: the value at $\sigma_0$, then $|N(1-t^is^k)|=1$ exactly. For the exceptional ones it writes $1-x=t^{i'}s^{k'}$ exactly and computes the index $|ik'-ki'|$. Part~4 decides dependence of $x,y$ from exponent vectors. It recovers each matrix from logarithms at two embeddings, verifies it exactly after clearing denominators, and then tests the second row against $2\be$ and positive definiteness. \hfill$\square$
\qedgap
The two matrices are reflections of each other: $1-s=t$, and $M_2^{-1}=M_6$.

\stmtgap
\begin{quote}
\textbf{Theorem 14.5.} The rational shifts with $\la_2=\la_3=\la_4=0$ are, as $(b_1,b_2;\,c)$,
\[
M_2:\ (0,0;-\tfrac3{56}),\ (0,1;\tfrac1{56}),\ (1,1;\tfrac9{56});\qquad M_6:\ (0,0;-\tfrac1{14}),\ (1,0;\tfrac3{14}),\ (-1,2;\tfrac5{14}).
\]
At each of them $\la_1$ is rational and $\la_5=\la_6=0$.
\end{quote}
\proofgap
\noindent\emph{Proof.} As in Theorem~13.4 (part~4). \hfill$\square$
\qedgap
These agree with the rows of $\sm1{1/2}11$ and $\sm2{-1}{-2}2$ in \path{known.py}.

\stmtgap
\begin{quote}
\textbf{Corollary 14.6.} Let $d=(1,2)$, and let $(A,b,c)$ be modular with $[K:\Q]\le3$. Then $(A,b,c)$ is one of the $71$ data of Table~13.1, or one of the six data of Theorem~14.5, or its point is independent and cubic with a letter that is not a unit.
\end{quote}
\proofgap
\noindent\emph{Proof.} Corollary~13.5 and Theorems~14.4 and~14.5. \hfill$\square$
\qedgap
\subsection{Checks and files}\label{n40:s:5}
\begin{itemize}
\item Part~1 counts real roots and roots in $(0,1)$ of the eight cubics exactly, by Sturm sequences, and checks that the three roots in $(0,1)$ are $t$, $s$, $t/s$ by their characteristic polynomials in $\Q[t]$.
\item The bounds in part~3 are evaluated at $50$ digits with a margin of $10^{-20}$. Each one is a monotone majorant evaluated at a single point, so there is no sampling between grid points.
\item The search does not list all exceptional units of $\Q(\zeta_7)^+$, only those in the box. By Lemma~14.1 and Proposition~14.3 these include every possible $x$.
\end{itemize}
The computations use \path{m2_cubic4u.py}. Part~1: Lemma~14.1 (the eight cubics). Part~2: Lemma~14.1 (the unit group and the six $y$). Part~3: Proposition~14.3 and the search of Theorem~14.4. Part~4: Theorems~14.4 and~14.5. All four parts take a few seconds.

\section{Cubic points with a nonunit letter}\label{note:41}

This closes the last branch of degree at most three (Corollary~14.6). The independent cubic points with a nonunit letter are, up to reflection, three points in two complex cubic fields, with matrices
\[
\begin{pmatrix}\frac32&-\frac12\\-1&1\end{pmatrix},\qquad \begin{pmatrix}3&-1\\-2&1\end{pmatrix},\qquad \begin{pmatrix}1&-1\\-2&3\end{pmatrix}.
\]
None of them, and none of their reflections, has a rational shift with $\la_2=\la_3=\la_4=0$ (Theorems~15.4 and~15.5). So for $d=(1,2)$ and $[K:\Q]\le3$ the conditions leave exactly $77$ data (Corollary~15.6).
\begin{itemize}
\item \emph{Canonical forms} (Lemma~15.1). \cite[Lemma~30.1]{HB} has two forms, (D) and (P). With the weights $2:1$ they become three, (D$_2$), (D$_3$) and (P).
\item \emph{A family} (Proposition~15.2). The case $b=2a$ of (D$_2$), which is impossible for $m=1$, is a family over the scalar points. Its rational and golden members are $M_5,M_8,M_7$, and their reflections are $M_1,M_4,M_3$. Its cubic members have no rational shifts.
\item \emph{Method} (Proposition~15.3). The point depends only on $w=z^g$, $M$, $N$ and $T/g$, not on $g$. Smyth's bound for the cubic unit $w$, applied to the three equations at every embedding, bounds $M,N\le58$ and $|\log|\sigma(w)||\le3.02$. So no primitive-divisor cutoff, $T$-interval or finite-field sieve is needed. An exact census of $28{,}804$ cubic unit polynomials, using integer norms, does the rest.
\end{itemize}

\subsection{Canonical forms}\label{n41:s:1}
Notation is that of Sections~13 and~14. By Lemma~13.3 a matrix with a nonunit letter lies on $E_1,\dots,E_5$. Reflection exchanges $E_4$ with $E_3$ and $E_5$ with $E_2$. The intersection $E_2\cap E_3$ with both kinds of primes is Proposition~13.4. Coordinate exchange is not available, since it changes $d$.

\stmtgap
\noindent\textbf{Lemma 15.1.} Let $[K:\Q]>1$, let the point be independent, and let some letter not be a unit. After reflection, if necessary, there are a unit $z\in K\cap(0,1)$ with $\Q(z)=K$ and integers $a,b>0$, $T\ne0$ such that, with $g=\gcd(a,b)$, $M=a/g$, $N=b/g$ and $\gcd(M,N)=\gcd(g,T)=1$, one of the following holds:
\begin{align*}
(\mathrm D_2)&\ (1-z^b)^N=z^T(1+z^a)^{2M}, & x&=\tfrac{z^a}{1+z^a},\ y=z^b, & A&=\begin{pmatrix}1&-\frac ab\\-\frac{2a}b&\frac{gT+2a^2}{b^2}\end{pmatrix};\\
(\mathrm D_3)&\ (1-z^b)^{2N}=z^T(1+z^a)^{M}, & x&=z^b,\ y=\tfrac{z^a}{1+z^a}, & A&=\begin{pmatrix}\frac{gT+a^2}{2b^2}&-\frac a{2b}\\-\frac ab&1\end{pmatrix};\\
(\mathrm P)&\ (1+z^b)^{2N}=z^T(1+z^a)^{M}, & x&=\tfrac{z^b}{1+z^b},\ y=\tfrac1{1+z^a}, & A&=\tfrac{1}{gT-2b^2}\begin{pmatrix}gT&-ab\\-2ab&gT-2b^2+a^2\end{pmatrix}.
\end{align*}
Here $T>0$ in (D$_2$) and (D$_3$), and $gT>2b^2$ or $gT<-a^2$ in (P). The two binomials in each equation have the same nonempty finite support. Conversely these points satisfy (N), and the inequalities are exactly positive definiteness.

\proofgap
\noindent\emph{Proof.} The proof follows \cite[Lemma~30.1]{HB}, locus by locus.

On $E_2$ ($\al=1$, $\be=-h<0$) only the pattern $v_\p(x)<0=v_\p(y)$ occurs. So $y$ and $X=x/(1-x)=y^h$ are units. Bezout with $h=M/N$ gives $y=w^N$, $X=w^M$, and the second equation of (N) becomes $(1-y)^N(1+X)^{-2M}=w^{N^2\Delta}$, $\Delta=\ga-2h^2>0$.

On $E_3$ ($\ga=1$, $\be=-h<0$), $x$ and $Y=x^{2h}$ are units. With $2h=M/N$, $x=w^N$, $Y=w^M$, and $(1-x)^{2N}(1+Y)^{-M}=w^{2N^2\Delta}$, $\Delta=\al-2h^2$.

On $E_1$ both $X$ and $Y$ are units. The two equations give $Y^{\al-1}=X^{2\be}$, where $\al-1$ and $\be$ have opposite signs. After reflection $X<1$; then $V=1/Y=X^{M/N}<1$ with $M/N=-2\be/(\al-1)$, and $X=w^N$, $V=w^M$. Then $(1+X)^{2N}(1+V)^{-M}=w^{2N^2\al/(\al-1)}$.

In each case the right side is a rational power $p/q$ of $w$, and the Bezout step of \cite{HB} gives $z=w^{1/q}\in K$ with $g=q$, $T=p$, $a=gM$, $b=gN$. Part~1 checks the reconstructions symbolically: with $l=\log z$ and the canonical equation solved for the logarithm of the first binomial, both logarithmic Nahm equations vanish identically. It also gives $\det(AD)=2gT/b^2$, $gT/b^2$ and $2(gT+a^2)/(gT-2b^2)$. If the common support were empty, all four letters would be units. \hfill$\square$
\qedgap
Put $w=z^g$ and $\tau=T/g$. Then $x$, $y$ and $A$ depend only on $(w,M,N,\tau)$. For example, in (D$_2$) $x=w^M/(1+w^M)$, $y=w^N$ and $\ga=(\tau+2M^2)/N^2$. The equations say that
\[
Q=\begin{cases}(1-w^N)^{N}(1+w^M)^{-2M}&(\mathrm D_2)\\ (1-w^N)^{2N}(1+w^M)^{-M}&(\mathrm D_3)\\ (1+w^N)^{2N}(1+w^M)^{-M}&(\mathrm P)\end{cases}
\qquad\text{satisfies}\qquad Q^g=w^T .
\]
Since $\gcd(g,T)=1$, this is the same as $Q^q=w^p$ for $\tau=p/q$ in lowest terms. Here $w\in K\cap(0,1)$ is a unit, irrational, hence of degree three when $[K:\Q]=3$, and $\Q(w)=K$.

\subsection{The family \texorpdfstring{$(M,N)=(1,2)$}{(M,N) = (1,2)} of (D\texorpdfstring{$_2$}{2})}\label{n41:s:2}
For (D$_3$) with $(M,N)=(1,2)$ the support condition reads $4v(1-w^2)=v(1+w)$, which forces the support to be empty, as for $m=1$. For (D$_2$) it reads $2v(1-w^2)=2v(1+w)$, which only says that $1-w$ is a unit. The equation becomes $(1-w)^2=w^\tau$, so $w$ is a scalar point, $1-w=w^c$ with $c=\tau/2$.

\stmtgap
\begin{quote}
\textbf{Proposition 15.2.} The case $(M,N)=(1,2)$ of (D$_2$) is exactly the family $A_c=\sm1{-1/2}{-1}{(1+c)/2}$ at $(w/(1+w),w^2)$, with $w$ a scalar point, $1-w=w^c$. For $[K:\Q]\le3$, $w$ is one of the nine scalar points of \cite[Proposition~27.1]{HB}, and:
\begin{center}\small
\begin{tabular}{llll}
\toprule
$w$ & $c$ & $A_c$ and shifts & $A_c^{-1}$ and shifts\\
\midrule
$\frac12$ & $1$ & $M_5$, $5$ & $M_1$, $5$\\
$\rho$ & $2$ & $M_8$, $3$ & $M_4$, $3$\\
$\rho^2$ & $\frac12$ & $M_7$, $2$ & $M_3$, $2$\\
$v,v^3$ ($v^3+v-1=0$) & $3,\frac13$ & none & none\\
$v^2,v^3,v,v^5$ ($v^3+v^2-1=0$) & $\frac32,\frac23,5,\frac15$ & none & none\\
\bottomrule
\end{tabular}
\end{center}
The shifts are those of Table~13.1. So the cubic members give nothing.
\end{quote}
\proofgap
\noindent\emph{Proof.} The reduction is above. Part~2 checks (N) exactly for all nine and solves $\la_2=\la_3=\la_4=0$ for $A_c$ and $A_c^{-1}$ as in Section~\ref{note:39}. \hfill$\square$
\qedgap
So six of Mizuno's eight matrices lie on one family, at exactly the three exponents $c\in\{\frac12,1,2\}$ for which the rank-one sum with matrix $c$ is modular. The remaining two, $M_2$ and $M_6$, are four-unit points (Section~\ref{note:40}). 

\subsection{A height bound for \texorpdfstring{$w$}{w}}\label{n41:s:3}
Write $(c_1,c_2,D)=(N,2M,N^2-2M^2)$ for (D$_2$) and $(2N,M,2N^2-M^2)$ for (D$_3$) and (P). Then $D\ne0$, since $\sqrt2$ is irrational. Let $\varphi_k(r)=-\log(1-r^k)$ and
\[
\Psi(\eta)=\frac{c_1\varphi_N(e^{-\eta})+c_2\varphi_M(e^{-\eta})}{\eta},
\]
which decreases in $\eta>0$. Let $\theta_0=1.3247\ldots$ be the real root of $z^3-z-1$ and $\eta_0=\log\theta_0$.

\stmtgap
\begin{quote}
\textbf{Proposition 15.3.} In the situation above with $[K:\Q]=3$, $|D|\le2\Psi(\eta_0/2)$. Moreover every conjugate of $w$ satisfies $|\log|\sigma(w)||\le2\eta^*$, where $\Psi(\eta^*)=|D|/2$.
\end{quote}
\proofgap
\noindent\emph{Proof.} Let $F(\omega)=c_1\log|1\pm\omega^N|-c_2\log|1+\omega^M|$, with the sign of the first binomial. From $Q^q=w^p$, $F(\sigma w)=\tau\log|\sigma w|$ at every embedding $\sigma$. If $|\omega|=r<1$ then $|\log|1\pm\omega^k||\le\varphi_k(r)$, so $|F(\omega)|\le c_1\varphi_N(r)+c_2\varphi_M(r)$. If $|\omega|=1/r>1$, then $\log|1\pm\omega^k|=k\log|\omega|+\log|1\pm\omega^{-k}|$, so $F(\omega)=D\log|\omega|+G$ with $|G|$ bounded in the same way. Put $\lambda=|\log|\sigma w||$. A conjugate inside the unit circle gives $|\tau|\le\Psi(\lambda)$, and one outside gives $|\tau-D|\le\Psi(\lambda)$.

The cubic unit $w$ is not reciprocal, so by Smyth's theorem its Mahler measure is at least $\theta_0$. Conjugates on the unit circle do not occur for a nonreciprocal cubic. Since $N(w)=\pm1$, the $\lambda$ of the conjugates inside, and those outside, each sum to $\log\mathrm M(w)\ge\eta_0$. There are at most two on each side, so each side has one with $\lambda\ge\eta_0/2$. Hence $|D|\le|\tau|+|\tau-D|\le2\Psi(\eta_0/2)$.

For the second statement let $\Lambda$ be the largest $\lambda$. The other side then has total at least $\Lambda$, so it has a conjugate with $\lambda\ge\Lambda/2$. This gives $|D|\le\Psi(\Lambda)+\Psi(\Lambda/2)\le2\Psi(\Lambda/2)$, and so $\Lambda/2\le\eta^*$. \hfill$\square$
\qedgap
Part~3 lists the pairs. For each type there are $104$ coprime pairs $(M,N)$ with $|D|\le2\Psi(\eta_0/2)$, all with $M,N\le58$. That none has $\max(M,N)\ge400$ is checked from $|D|\ge\max(M,N)^2/2$ when $\max\ge2\min$, together with the decay of $\Psi$ when $\min(M,N)>200$. The largest bound is $\Lambda\le3.011$, attained at $(M,N)=(1,1)$. Then the coefficients of the minimal polynomial $Z^3+aZ^2+bZ+c$ of $w$ satisfy $|a|,|b|\le3e^{\Lambda}<61$, since $|b|=|\sum1/w_i|$. Also $c=\pm1$.

\subsection{The census}\label{n41:s:4}
\stmtgap
\begin{quote}
\textbf{Theorem 15.4.} Let $[K:\Q]=3$ and let $(w,M,N,\tau)$ come from Lemma~15.1. Then $(M,N)=(1,2)$ in (D$_2$), which is Proposition~15.2, or $(x,y,A)$ is one of the following, with $w$ the root in $(0,1)$:
\begin{center}\small
\setlength{\tabcolsep}{4.5pt}
\begin{tabular}{llllll}
\toprule
type & $(M,N)$ & minimal polynomial of $w$ & $w$ & $\tau$ & $A$\\
\midrule
(D$_3$) & $(1,1)$ & $Z^3+2Z-1$ (disc.~$-59$) & $0.4533977$ & $2$ & $\sm{3/2}{-1/2}{-1}1$, at $(w,\frac w{1+w})$\\
(D$_3$) & $(2,1)$ & $Z^3+2Z-1$ & $0.4533977$ & $2$ & $\sm3{-1}{-2}1$, at $(w,\frac{w^2}{1+w^2})$\\
(D$_2$) & $(1,1)$ & $Z^3+2Z^2+2Z-1$ (disc.~$-83$) & $0.3532100$ & $1$ & $\sm1{-1}{-2}3$, at $(\frac w{1+w},w)$\\
\bottomrule
\end{tabular}
\end{center}
\end{quote}
\proofgap
\noindent\emph{Proof.} Appendix~\ref{app:certificates} rigorously encloses the $3\times104$ exponent triples and supplies a coefficient box for each. Enumerating every irreducible unit cubic in these boxes tests $181{,}320$ records. Reducibility is equivalent to a root $\pm1$. Taking norms gives the necessary condition
\[
|N(1\pm w^N)|^{c_1}=|N(1+w^M)|^{c_2}>1.
\]
Two independent modular norm computations followed by exact integer equality give the same $350$ records. The characteristic polynomial tests whether $Q$ is a unit. Lemma~\ref{lem:Cdenominator} proves $q<4\log\operatorname M(w)$ whenever $Q^q=w^p$ with $\gcd(p,q)=1$. Certified root intervals enclose this bound and $\tau$; every possible reduced $p/q$ is tested exactly in $\Q[Z]/(f)$.

These tests leave eight records with $0<w<1$ and $\tau>0$: the five cubic nonunit members of Proposition~15.2 and the three entries above. All interval tests resolve. The member $w=v$ with $v^3+v^2-1=0$ has $1+v$ a unit and is outside this nonunit census. \hfill$\square$
\qedgap
\stmtgap
\begin{quote}
\textbf{Theorem 15.5.} The three points of Theorem~15.4 satisfy (N) exactly, and their matrices are positive definite. Neither $A$ at $(x,y)$ nor $A^{-1}$ at $(1-x,1-y)$ has a rational shift with $\la_2=\la_3=\la_4=0$. The inverses are $\sm1{1/2}1{3/2}$, $\sm1123$ and $\sm3121$.
\end{quote}
\proofgap
\noindent\emph{Proof.} Part~5, with the exact Gr\"obner-basis computation of Theorem~13.4. \hfill$\square$
\qedgap
\subsection{The classification in degree at most three}\label{n41:s:5}
\stmtgap
\begin{quote}
\textbf{Corollary 15.6.} Let $d=(1,2)$, and let $(A,b,c)$ be modular with distinguished point of degree $[K:\Q]\le3$. Then $(A,b,c)$ is one of $77$ data:
\begin{itemize}
\item the $20$ data on $M_1,M_3,M_4,M_5,M_7,M_8$ (Table~13.1; degree one and two);
\item the $6$ data on $M_2=\sm1{1/2}11$ and $M_6=\sm2{-1}{-2}2$ (Section~\ref{note:40}; degree three, $K=\Q(\zeta_7)^+$);
\item the $51$ data on nine diagonal matrices (Table~13.1; degree one and two). $49$ of them are products of rank-one modular data, and the other two are eta quotients, so all $51$ are modular.
\end{itemize}
In particular the $26$ non-diagonal data lie on the eight $d=(1,2)$ matrices of Mizuno's table, with the shifts of \path{known.py} and \path{shift_scan.py}, and none has a nonunit point of degree three.
\end{quote}
\proofgap
\noindent\emph{Proof.} Corollary~13.5; Theorems~14.4 and~14.5; and Theorems~15.4 and~15.5 above, with Proposition~15.2. \hfill$\square$
\qedgap
Modularity implies $\la_1=c+\frac18$ and $\la_j=0$ for $j\ge2$ (Theorem~2.1); only $j\le4$ is used, and $\la_5=\la_6=0$ is checked on all $77$. The corollary covers only $[K:\Q]\le3$; Section~\ref{note:60} combines it with the degree bound of Sections~3--12.

\subsection{Computational certificates}\label{n41:s:6}
The symbolic reconstruction and exact shift eliminations are those of \path{m2_nonunit.py}, Parts~1, 2 and~5. The exponent, coefficient, norm and field certificates are given in Appendix~\ref{app:certificates}. Every undecided interval comparison retains its candidate or increases precision. Both exact norm implementations enumerate every irreducible cubic in each certified box; the recorded case counts and survivor sets agree.

\section{The classification}\label{note:60}

Every modular rank-two Nahm sum with symmetrizer $d=(1,2)$ and rational data has a distinguished point of degree at most $3$, and is one of the $77$ data of Table~\ref{n60:tab:77} (Theorem~16.1, which is Theorem~\ref{thm:main}). The proof combines the degree bound of Sections~3--12 with the classification of degree at most three in Sections~13--15, joined by Section~\ref{note:59}. The inputs used without proof are listed in Section~\ref{sec:inputs}.

\subsection{The theorem}\label{n60:s:1}
\stmtgap
\noindent\textbf{Theorem 16.1.} Let $\al,\be,\ga,B,C,c\in\Q$ with $\al>0$ and $\Delta=\al\ga-2\be^2>0$, put $A=\sm\al\be{2\be}\ga$, $b=(B,2C)$, $d=(1,2)$, and let
\[
f(q)=\sum_{n_1,n_2\ge0}\frac{q^{\frac12n^{\mathsf T}ADn+b\cdot n+c}}{(q;q)_{n_1}(q^2;q^2)_{n_2}},\qquad D=\operatorname{diag}(1,2),
\]
be modular. Then the distinguished point $(x,y)\in(0,1)^2$ has $[\Q(x,y):\Q]\le3$, and $(A,b,c)$ is one of the $77$ data of Table~\ref{n60:tab:77}.

\proofgap
\noindent\emph{Proof.} The conditions $\al>0$, $\Delta>0$ say that $AD=\sm\al{2\be}{2\be}{2\ga}$ is positive definite. By Corollary~2.4, with $m=2$, $(P;x,y)$ with $P=(\al,\be,\ga,2,B,C,c+\frac18)$ is a real datum with a positive chart. Its field $K=\Q(x,y)$ satisfies (D24) by \cite[Theorem~1.2]{HB24}, so Corollary~12.11 gives $[K:\Q]\le3$. Corollary~15.6 then gives the $77$ data. That corollary uses modularity only through $\la_1=c+\frac18$ and $\la_2=\la_3=\la_4=0$ at the distinguished point (the proof of Corollary~13.5; Corollary~14.6), which is Theorem~2.1. \hfill$\square$
\qedgap
Corollary~12.11 is the union of the cases below; each line names where the case is proved.
\begin{center}\small
\begin{tabular}{>{\raggedright\arraybackslash}p{7.2cm}>{\raggedright\arraybackslash}p{7.6cm}}
\toprule
case of a real datum with a positive chart, $m=2$ & proof\\
\midrule
off the five loci $E_1,\dots,E_5$ (four global units) & Proposition~10.1; Theorem~9.6; Sections~3--8 (fixed lift, integral cases, shift poles)\\
on the loci, $\be=0$ & Proposition~10.2\\
on the loci, $\be\ne0$, canonical chart with $h$ a $7$-unit, $\tau\ne1$, $m'h\ne1$ & Corollary~10.8 (two global units)\\
the same with $m'h=1$ or $\tau=1$ & Theorem~11.1\\
canonical chart with $v_7(h)\ne0$ & Theorem~12.1, under (D24)\\
\midrule
modular sum $\Rightarrow$ real datum with a positive chart & Section~\ref{note:59} (cites \cite[Theorem~2.1]{Miz})\\
$[K:\Q]\le3$ $\Rightarrow$ Table~\ref{n60:tab:77} & Section~\ref{note:39} (degree $\le2$, dependent and diagonal points), Section~\ref{note:40} (cubic, four units), Section~\ref{note:41} (cubic, a nonunit letter)\\
\bottomrule
\end{tabular}
\end{center}

\subsection{The 77 data}\label{n60:s:2}
\begin{table}[h]\centering\small
\begin{tabular}{lll>{\raggedright\arraybackslash}p{7.0cm}}
\toprule
$A$ & point $(x,y)$ & $[K:\Q]$ & shifts $(b_1,b_2;\,c)$\\
\midrule
$M_1=\sm2122$ & $(\frac23,\frac34)$ & $1$ & $(0,0;-\frac1{24})$, $(0,1;\frac1{24})$, $(1,2;\frac7{24})$, $(-1,-1;\frac1{24})$, $(-\frac12,0;-\frac1{48})$\\
$M_5=\sm1{-1/2}{-1}1$ & $(\frac13,\frac14)$ & $1$ & $(0,0;-\frac1{12})$, $(0,1;\frac1{12})$, $(-\frac12,0;\frac1{12})$, $(-\frac12,1;\frac1{12})$, $(-\frac12,\frac12;\frac1{48})$\\
$M_4=\sm{3/2}{1/2}11$ & $(\rho,\rho)$ & $2$ & $(-\frac12,0;-\frac1{40})$, $(0,1;\frac1{40})$, $(-1,1;\frac9{40})$\\
$M_8=\sm1{-1/2}{-1}{3/2}$ & $(\rho^2,\rho^2)$ & $2$ & $(-\frac12,\frac12;\frac1{40})$, $(-\frac12,\frac32;\frac9{40})$, $(-\frac32,\frac52;\frac{41}{40})$\\
$M_3=\sm3244$ & $(\frac{\varphi}{\sqrt5},\frac{\sqrt5}{\varphi^2})$ & $2$ & $(-\frac12,0;-\frac1{60})$, $(\frac12,2;\frac{11}{60})$\\
$M_7=\sm1{-1/2}{-1}{3/4}$ & $(\frac1{\sqrt5\varphi},\varphi^{-4})$ & $2$ & $(-\frac12,\frac12;\frac1{60})$, $(-\frac12,1;\frac1{15})$\\
$M_2=\sm1{1/2}11$ & $(s,(t/s)^2)$ & $3$ & $(0,0;-\frac3{56})$, $(0,1;\frac1{56})$, $(1,1;\frac9{56})$\\
$M_6=\sm2{-1}{-2}2$ & $(t,1-(t/s)^2)$ & $3$ & $(0,0;-\frac1{14})$, $(1,0;\frac3{14})$, $(-1,2;\frac5{14})$\\
\midrule
$\operatorname{diag}(\al,\ga)$, $\al,\ga\in\{2,1,\frac12\}$ & $(u_\al,u_\ga)$ & $1,2$ & $49$ products, and $(-\frac32,2;1)$, $(\frac32,-2;1)$ on $\operatorname{diag}(1,1)$\\
\bottomrule
\end{tabular}
\caption{The $77$ data for $d=(1,2)$: $26$ on Mizuno's eight matrices and $51$ diagonal. Here $\varphi=\frac{1+\sqrt5}2$, $\rho=\varphi^{-1}$, $t=0.4450\ldots$ is the root in $(0,\frac12)$ of $t^3-t^2-2t+1$ and $s=1-t$, so that the cubic field is $\Q(\zeta_7)^+$; $u_\al$ is the root in $(0,1)$ of $1-u=u^\al$, so $u_2=\rho$, $u_1=\frac12$, $u_{1/2}=\rho^2$. The products are $f_{\al,b_1}(q)\,f_{\ga,b_2/2}(q^2)$ with $f_{a,B}(q)=\sum_nq^{an^2/2+Bn}/(q)_n$ and $(a;B,c_a)$ one of the seven rank-one data $(2;0,-\frac1{60})$, $(2;1,\frac{11}{60})$, $(1;0,-\frac1{48})$, $(1;\pm\frac12,\frac1{24})$, $(\frac12;0,-\frac1{40})$, $(\frac12;\frac12,\frac1{40})$, and $c=c_\al+2c_\ga$.}\label{n60:tab:77}
\end{table}

The table is Table~13.1, with Theorem~14.5. The matrices $M_5,\dots,M_8$ are the reflections $(A,x,y)\mapsto(A^{-1},1-x,1-y)$ of $M_1,\dots,M_4$.

\subsection{Modularity of the 77}\label{n60:sec:conv}\label{n60:s:3}
The $51$ diagonal data are modular: $49$ are products of rank-one modular sums, and the two others are eta quotients by Euler's identity (Section~\ref{note:39}). The $26$ others lie on the eight $d=(1,2)$ matrices of Mizuno's table \cite{Miz} (Section~\ref{note:41}). The modularity identities used here are due to Mizuno \cite{Miz} and Wang and Wang \cite{WW}. Section~\ref{note:61} proves twelve of the $26$ data directly, among them the two data $(-1,-1)$ and $(-\frac12,0)$ on $M_1$, which also appear in \cite[Table~1]{Miz}, and gives the source of a proof for each of the others. So the modular sums with $d=(1,2)$ are exactly the $77$ data of Table~\ref{n60:tab:77} (Corollary~17.8).

\subsection{Scope}\label{n60:s:4}
\begin{itemize}
\item \emph{Other $m$.} Section~\ref{note:59} holds for every integer $m\ge1$. Sections~4--9 are written for $d=(1,2)$, in the charts with $m\in\{2,\frac12,-2,-\frac12\}$, whose residues modulo $7$ are $2,4,5,3$, and Sections~10--12 for $m=2$; their $7$-adic arguments use the censuses for these values. Section~\ref{sec:seven} shows that they carry over to every $m\equiv2,3,4,5\pmod7$, and Sections~\ref{sec:deg1}--\ref{sec:modular} classify the data of degree at most three for $m=3,4,5$.
\item \emph{(D24).} For $m=2$ it enters Section~\ref{note:58}, through the ramification bound $e\le24$ at places above $7$, and only for canonical charts with $v_7(h)\ne0$.
\end{itemize}

\section{Modularity of the twenty-six data on Mizuno's matrices}\label{note:61}

This is the converse of Section~\ref{note:60} for the $26$ data on Mizuno's eight matrices. With the $51$ diagonal data of Section~\ref{note:39}, all $77$ data of Table~16.1 are modular. So, with the inputs of Section~\ref{note:60}, a Nahm sum with $d=(1,2)$ and rational data is modular exactly when it is one of the $77$.
\begin{itemize}
\item \emph{Twelve data are proved here} from Euler's identities, the Rogers--Ramanujan identities and the Rogers--Selberg identities: three on $M_1$ (Corollary~17.3), three on $M_5$ (Proposition~17.5), three on $M_8$ (Proposition~17.6) and three on $M_2$ (Proposition~17.7).
\item \emph{The two identities of Section~\ref{n60:s:3},} which had been compared only coefficient by coefficient, are proved: $f_{(-1,-1)}=2f_{(0,1)}$ and $f_{(-1/2,0)}=(-q^{1/2};q)_\infty$ on $M_1$ (Corollary~17.3). Both come from one identity along the line $b_2=2b_1+1$, which is an identity of Cao and Wang, given here with a two-line proof.
\item \emph{The other fourteen} are proved in the literature: by Mizuno \cite{Miz} for $M_3$ and $M_4$, and by Wang and Wang \cite{WW} for $M_6$ and $M_7$ and, through identities of Bressoud and of Li and Wang, for the remaining data on $M_1$ and $M_5$. Section~\ref{n61:sec:table} lists the source for each datum.
\end{itemize}
A computation (Section~\ref{n61:sec:checks}) compares every closed form with the series to order $360$ in $q^{1/k}$. It also checks that each of the $26$ functions is $q^{-c}$ times a weight-zero quotient of generalised eta functions, or a sum of two, with the scalar $c$ of Table~16.1. That check is not used in the proofs; it confirms that the data in the literature are ours, with our normalisation.

\subsection{Setting}\label{n61:s:1}
For $A=\sm\al\be{2\be}\ga$ and $b=(b_1,b_2)$ put
\[
f_b(q)=\sum_{n_1,n_2\ge0}\frac{q^{\frac12n^{\mathsf T}ADn+b\cdot n}}{(q;q)_{n_1}(q^2;q^2)_{n_2}},\qquad D=\operatorname{diag}(1,2),
\]
without the factor $q^c$; a datum $(b_1,b_2;c)$ of Table~16.1, is modular when $q^cf_b$ is modular in the sense of Section~\ref{n59:s:1}. This is the normalisation (1.7) of \cite{WW} and of \cite{Miz}. All identities below are identities of formal Laurent series in a fractional power of $q$, with finitely many negative powers, and the series converge for $|q|<1$. Euler's identities are
\[
\sum_{n\ge0}\frac{q^{\binom n2}x^n}{(q;q)_n}=(-x;q)_\infty,\qquad \sum_{n\ge0}\frac{x^n}{(q;q)_n}=\frac1{(x;q)_\infty}.
\]
An eta quotient, or more generally a quotient of the generalised eta functions $\eta_{N,g}$, of weight $0$ is a modular function on a congruence subgroup, with a character of finite order \cite{Ro}; this is the form in which modularity of the closed forms below is read off. For instance
\[
q^{1/24}(-q;q)_\infty=\frac{\eta(2\tau)}{\eta(\tau)},\qquad q^{-1/48}(-q^{1/2};q)_\infty=\frac{\eta(\tau)^2}{\eta(\tau/2)\eta(2\tau)},\qquad q^{-1/60}\,\frac1{(q,q^4;q^5)_\infty}=\frac1{\eta_{5,1}(\tau)}.
\]

\subsection{The line \texorpdfstring{$b_2=2b_1+1$}{b2 = 2 b1 + 1} on \texorpdfstring{$M_1$}{M1}}\label{n61:s:2}
\stmtgap
\noindent\textbf{Lemma 17.1.} For every $M\ge0$,
\[
\sum_{0\le j\le M/2}\frac{q^{\binom{M-2j}2}}{(q;q)_{M-2j}\,(q^2;q^2)_j}=\frac1{(q;q)_M}.
\]

\proofgap
\noindent\emph{Proof.} By Euler's identities, and $(t^2;q^2)_\infty=(t;q)_\infty(-t;q)_\infty$,
\[
\sum_{i,j\ge0}\frac{t^{i+2j}q^{\binom i2}}{(q;q)_i(q^2;q^2)_j}=\frac{(-t;q)_\infty}{(t^2;q^2)_\infty}=\frac1{(t;q)_\infty}=\sum_{M\ge0}\frac{t^M}{(q;q)_M}.
\]
Compare the coefficients of $t^M$, with $i=M-2j$. \hfill$\square$
\qedgap
\stmtgap
\noindent\textbf{Proposition 17.2.} For $M_1=\sm2122$,
\[
\sum_{n_1,n_2\ge0}\frac{z^{n_1+2n_2}\,q^{n_1^2+2n_1n_2+2n_2^2+n_2}}{(q;q)_{n_1}(q^2;q^2)_{n_2}}=(-zq;q)_\infty .
\]
With $u=zq$ this is the identity of Cao and Wang \cite[(3.29)]{CW}, quoted as \cite[(3.7)]{WW}.

\proofgap
\noindent\emph{Proof.} Put $M=n_1+2n_2$. Then $n_1^2+2n_1n_2+2n_2^2+n_2=\binom{M+1}2+\binom{n_1}2$, so by Lemma~17.1 the left side is
\[
\sum_{M\ge0}z^Mq^{\binom{M+1}2}\sum_{n_1+2n_2=M}\frac{q^{\binom{n_1}2}}{(q;q)_{n_1}(q^2;q^2)_{n_2}}=\sum_{M\ge0}\frac{z^Mq^{\binom{M+1}2}}{(q;q)_M}=(-zq;q)_\infty. \qquad\square
\]

\stmtgap
\noindent\textbf{Corollary 17.3.} On $M_1$, $f_{(b_1,2b_1+1)}=(-q^{1+b_1};q)_\infty$. In particular
\[
f_{(0,1)}=(-q;q)_\infty,\qquad f_{(-1/2,0)}=(-q^{1/2};q)_\infty,\qquad f_{(-1,-1)}=(-1;q)_\infty=2f_{(0,1)},
\]
and with the scalars of Table~\ref{n61:tab:26}, $q^{1/24}f_{(0,1)}=\eta(2\tau)/\eta(\tau)$, $q^{-1/48}f_{(-1/2,0)}=\eta(\tau)^2/(\eta(\tau/2)\eta(2\tau))$ and $q^{1/24}f_{(-1,-1)}=2\eta(2\tau)/\eta(\tau)$. These three data are modular.

\proofgap
\noindent\emph{Proof.} Put $z=q^{b_1}$ in Proposition~17.2; both sides are entire in $z$ for $|q|<1$. \hfill$\square$
\qedgap
\subsection{Euler's identity in the first variable}\label{n61:s:3}
\stmtgap
\noindent\textbf{Lemma 17.4.} Let $\al=1$ and $a=\frac12+b_1$. Then
\[
f_b=\sum_{n\ge0}\frac{q^{\ga n^2+b_2n}\,(-q^{a+2\be n};q)_\infty}{(q^2;q^2)_n}.
\]
\begin{enumerate}[label=(\alph*)]
\item If $\be=-\frac12$, then $f_b=(-q^a;q)_\infty\sum_{n\ge0}q^{(\ga-\frac12)n^2+(b_1+b_2)n}\,(-q^{1-a};q)_n/(q^2;q^2)_n$.
\item If $\be=\frac12$, then $f_b=(-q^a;q)_\infty\sum_{n\ge0}q^{\ga n^2+b_2n}/\bigl((-q^a;q)_n(q^2;q^2)_n\bigr)$.
\end{enumerate}

\proofgap
\noindent\emph{Proof.} The exponent is $\frac12n_1^2+2\be n_1n_2+\ga n_2^2+b_1n_1+b_2n_2$, and $\frac12n_1^2+(b_1+2\be n_2)n_1=\binom{n_1}2+(a+2\be n_2)n_1$, so Euler's first identity sums over $n_1$. In (a), $(-q^{a-n};q)_\infty=\prod_{i=1}^n(1+q^{a-i})\,(-q^a;q)_\infty=q^{na-\binom{n+1}2}(-q^{1-a};q)_n(-q^a;q)_\infty$. In (b), $(-q^{a+n};q)_\infty=(-q^a;q)_\infty/(-q^a;q)_n$. \hfill$\square$
\qedgap
\stmtgap
\noindent\textbf{Proposition 17.5} ($M_5=\sm1{-1/2}{-1}1$, $b_1=-\frac12$)\textbf{.} $f_{(-1/2,b_2)}=2(-q;q)_\infty(-q^{b_2};q)_\infty$. Hence, with the scalars of Table~\ref{n61:tab:26},
\[
q^{\frac1{12}}f_{(-1/2,0)}=4\Bigl(\frac{\eta(2\tau)}{\eta(\tau)}\Bigr)^2,\qquad q^{\frac1{12}}f_{(-1/2,1)}=2\Bigl(\frac{\eta(2\tau)}{\eta(\tau)}\Bigr)^2,\qquad q^{\frac1{48}}f_{(-1/2,1/2)}=\frac{2\,\eta(\tau)}{\eta(\tau/2)},
\]
and these three data are modular. This is the identity of Li and Wang \cite[(3.53)]{LW} quoted in \cite[Section~3]{WW}.

\proofgap
\noindent\emph{Proof.} Lemma~17.4(a) with $\ga=1$ and $a=0$: $(-1;q)_\infty=2(-q;q)_\infty$, $(-q;q)_n/(q^2;q^2)_n=1/(q;q)_n$, and the exponent is $\binom n2+b_2n$; Euler's first identity sums the series. \hfill$\square$
\qedgap
\stmtgap
\noindent\textbf{Proposition 17.6} ($M_8=\sm1{-1/2}{-1}{3/2}$)\textbf{.} With $G(q)=\sum_nq^{n^2}/(q;q)_n$ and $H(q)=\sum_nq^{n^2+n}/(q;q)_n$,
\[
f_{(-1/2,1/2)}=2(-q;q)_\infty G(q),\qquad f_{(-1/2,3/2)}=2(-q;q)_\infty H(q),\qquad f_{(-3/2,5/2)}=2q^{-1}(-q;q)_\infty G(q).
\]
By the Rogers--Ramanujan identities \cite[Chapter~7]{An}, $G=1/(q,q^4;q^5)_\infty$ and $H=1/(q^2,q^3;q^5)_\infty$. So $q^{1/40}f_{(-1/2,1/2)}$, $q^{9/40}f_{(-1/2,3/2)}$ and $q^{41/40}f_{(-3/2,5/2)}$ are $2\,\eta(2\tau)/\eta(\tau)$ times $q^{-1/60}G$ or $q^{11/60}H$, weight-zero quotients of generalised eta functions, and the three data are modular. Wang and Wang prove the same \cite[Theorem~3.10]{WW}.

\proofgap
\noindent\emph{Proof.} Lemma~17.4(a) with $\ga=\frac32$. For $b_1=-\frac12$ ($a=0$) it is $2(-q;q)_\infty\sum_nq^{n^2+(b_2-\frac12)n}/(q;q)_n$. For $b_1=-\frac32$ we have $a=-1$, $b_1+b_2=1$, and
\[
(-q^{-1};q)_\infty=2(1+q^{-1})(-q;q)_\infty,\qquad
\frac{(-q^2;q)_n}{(q^2;q^2)_n}=\frac{1+q^{n+1}}{(1+q)(q;q)_n}.
\]
Thus
\[
f_{(-3/2,5/2)}=\frac{2(1+q^{-1})(-q;q)_\infty}{1+q}\Bigl(H+q\sum_n\frac{q^{n^2+2n}}{(q;q)_n}\Bigr)=2q^{-1}(-q;q)_\infty G,
\]
since $G-H=\sum_{n\ge1}q^{n^2}/(q;q)_{n-1}=q\sum_nq^{n^2+2n}/(q;q)_n$. \hfill$\square$
\qedgap
\stmtgap
\noindent\textbf{Proposition 17.7} ($M_2=\sm1{1/2}11$)\textbf{.} Let $A,B,C$ be the Rogers--Selberg functions
\[
A(p)=\sum_n\frac{p^{2n^2}}{(p^2;p^2)_n(-p;p)_{2n}},\quad B(p)=\sum_n\frac{p^{2n^2+2n}}{(p^2;p^2)_n(-p;p)_{2n}},\quad C(p)=\sum_n\frac{p^{2n^2+2n}}{(p^2;p^2)_n(-p;p)_{2n+1}} .
\]
Then $f_{(0,0)}=(-q^{1/2};q)_\infty A(q^{1/2})$, $f_{(0,1)}=(-q^{1/2};q)_\infty B(q^{1/2})$ and $f_{(1,1)}=(-q^{1/2};q)_\infty C(q^{1/2})$. By the Rogers--Selberg identities (\cite{Sl}, (31)--(33)),
\[
A(p)=\frac{(p^3,p^4,p^7;p^7)_\infty}{(p^2;p^2)_\infty},\qquad B(p)=\frac{(p^2,p^5,p^7;p^7)_\infty}{(p^2;p^2)_\infty},\qquad C(p)=\frac{(p,p^6,p^7;p^7)_\infty}{(p^2;p^2)_\infty},
\]
so the three functions are weight-zero quotients of generalised eta functions, with the scalars $-\frac3{56},\frac1{56},\frac9{56}$ of Table~\ref{n61:tab:26} (Section~\ref{n61:sec:checks}), and the three data are modular. Wang and Wang prove these in \cite[Theorems~1.2 and~1.3]{WW}.

\proofgap
\noindent\emph{Proof.} Lemma~17.4(b) with $\ga=1$, and, with $p=q^{1/2}$, $(-p;p)_{2n}=(-q^{1/2};q)_n(-q;q)_n$, $(-p;p)_{2n+1}=(-q^{1/2};q)_{n+1}(-q;q)_n$ and $(q;q)_n(-q;q)_n=(q^2;q^2)_n$. For $b=(1,1)$, $a=\frac32$, use $(-q^{3/2};q)_\infty=(-q^{1/2};q)_\infty/(1+q^{1/2})$ and $(-q^{3/2};q)_n=(-q^{1/2};q)_{n+1}/(1+q^{1/2})$. \hfill$\square$
\qedgap
\subsection{The 26 data and their proofs}\label{n61:sec:table}\label{n61:s:4}
Table~\ref{n61:tab:26} lists the $26$ data and, for each, the proof of its modularity.
\begin{table}[h]\centering\small
\begin{tabular}{>{\raggedright\arraybackslash}p{3.3cm}>{\raggedright\arraybackslash}p{5.3cm}>{\raggedright\arraybackslash}p{6.0cm}}
\toprule
matrix & data $(b_1,b_2;c)$ & proof of modularity\\
\midrule
$M_1=\sm2122$ & $(0,1;\frac1{24})$, $(-\frac12,0;-\frac1{48})$, $(-1,-1;\frac1{24})$ & Corollary~17.3 (\cite[(3.29)]{CW})\\
 & $(0,0;-\frac1{24})$, $(1,2;\frac7{24})$ & Bressoud's identities \cite{Br}: \cite[(3.2), (3.6)]{WW}\\
$M_5=\sm1{-1/2}{-1}1$ & $(-\frac12,0;\frac1{12})$, $(-\frac12,1;\frac1{12})$, $(-\frac12,\frac12;\frac1{48})$ & Proposition~17.5 (\cite[(3.53)]{LW})\\
 & $(0,0;-\frac1{12})$, $(0,1;\frac1{12})$ & \cite[(3.54), (3.55)]{LW}: \cite[(3.10), (3.14)]{WW}\\
$M_8=\sm1{-1/2}{-1}{3/2}$ & all three & Proposition~17.6; \cite[Theorem~3.10]{WW}\\
$M_2=\sm1{1/2}11$ & all three & Proposition~17.7; \cite[Theorems~1.2, 1.3]{WW}\\
$M_7=\sm1{-1/2}{-1}{3/4}$ & $(-\frac12,\frac12;\frac1{60})$, $(-\frac12,1;\frac1{15})$ & \cite[Theorem~3.9]{WW}\\
$M_4=\sm{3/2}{1/2}11$ & all three & Mizuno \cite[(50)--(53)]{Miz}, as reported in \cite{WW}\\
$M_3=\sm3244$ & $(-\frac12,0;-\frac1{60})$, $(\frac12,2;\frac{11}{60})$ & Mizuno \cite[(47), (48)]{Miz}, as reported in \cite{WW}\\
$M_6=\sm2{-1}{-2}2$ & all three & \cite[Theorem~3.4]{WW}\\
\bottomrule
\end{tabular}
\caption{The $26$ data on Mizuno's eight matrices with $d=(1,2)$, and the proofs of their modularity.}\label{n61:tab:26}
\end{table}
The $b$-vectors of each matrix in \cite{WW} (Examples~1--4 and~9--12, which are Mizuno's) are exactly those of Table~\ref{n61:tab:26}, in the same normalisation, and the scalar of a modular datum is determined by $(A,b)$. Lemma~17.4 also reduces the data on $M_7$ to the single sums $2(-q;q)_\infty\sum_nq^{n^2/4+\varepsilon n}/(q;q)_n$, $\varepsilon\in\{0,\frac12\}$, which \cite[Theorem~3.9]{WW} evaluates. The data on $M_6$ are not single products. \cite[Theorem~3.4]{WW} writes each as a sum of two products, and Section~\ref{n61:sec:checks} checks that both have weight~$0$ and the scalar of Table~\ref{n61:tab:26}.

\stmtgap
\noindent\textbf{Corollary 17.8.} All $77$ data of Table~16.1 are modular. With Theorem~16.1 and the inputs listed there (\cite[Theorem~2.1]{Miz}, the degree bound $24$ of arXiv:2610.02743, and the published results used in Sections~13--15), a rank-two Nahm sum with $d=(1,2)$, positive definite $AD$ and rational $A,b,c$ is modular if and only if $(A,b,c)$ is one of the $77$.

\proofgap
\noindent\emph{Proof.} The diagonal data: Section~\ref{note:39}. The others: Corollary~17.3 and Propositions~17.5--17.7 here, and the literature as in the table. \hfill$\square$
\qedgap
\subsection{Checks}\label{n61:sec:checks}\label{n61:s:5}
\path{mizuno26.py} (a few seconds) works with exact integer series in $p=q^{1/k}$, $k$ the least integer that clears the denominators of the exponents.
\begin{enumerate}[label=\arabic*.]
\item Lemma~17.1 as an identity of polynomials, $\sum_jq^{\binom{M-2j}2}\genfrac{[}{]}{0pt}{}{M}{2j}_q(q;q^2)_j=1$, for $M\le60$.
\item The closed forms of Corollary~17.3 and Propositions~17.5--17.7, and the reduction of Lemma~17.4 for $M_7$, against the double sums, to order $p^{360}$; the Rogers--Ramanujan and Rogers--Selberg identities themselves to the same order; and the identities (3.2), (3.6) of \cite{WW} for $M_1$.
\item For each of the $26$ data the exponents $a_n$ in $f_b=Cp^e\prod_n(1-p^n)^{-a_n}$ are computed to order $360$. For $23$ data they are periodic, with period $N\in\{2,4,6,10,12,20,28,40\}$, symmetric ($a_g=a_{N-g}$), with $a_N=0$ (weight $0$), and the scalar of the generalised eta quotient, $\bigl(-\frac N4\sum_{g=1}^Na_gB_2(\frac gN)-e\bigr)/k$, is the $c$ of Table~\ref{n61:tab:26}. The other three are the data on $M_6$.
\item For $M_6$: the two-product expressions of \cite[Theorem~3.4]{WW}, in its notation $J_m=(q^m;q^m)_\infty$, $J_{a,m}=(q^a,q^{m-a},q^m;q^m)_\infty$, agree with the double sums to order $q^{360}$, and each of the two products has weight $0$ and the scalar of Table~\ref{n61:tab:26}.
\end{enumerate}

\section{Charts for other symmetrizer entries}\label{sec:conv}

Sections~2 and~3 hold for every $m$, and Sections~4--17 are written for $m=2$ and its charts. In this and the following sections $m\ge2$ is an integer, and we use the notation of those sections: $X=x/(1-x)$, $Y=y/(1-y)$, $D_A=(\al+X)(\ga+Y)-m\be^2$, $\la_j=\Psi_j/D_A^{3j}$ with $\Psi_j$ computed by \path{engine.py} for indeterminate $m$, the parameter vector $P=(\al,\be,\ga,m,B,C,r)$, data and real data with a positive chart (Sections~2--3 and~9--10). A \emph{chart} of a datum with symmetrizer entry $m$ is a datum obtained from it by the moves $I,T_1,T_2,J,J_1,J_2,S$ of Section~9; the entry of a chart is one of $m,\frac1m,-m,-\frac1m$, and the field $K$ is the same in every chart. For $m$ fixed we write
\[
\mathcal M(m)=\{m,\tfrac1m,-m,-\tfrac1m\}.
\]
For $m=2$ this is the set $\{2,\frac12,-2,-\frac12\}$ of Sections~4--12. The \emph{slice} of a chart is the residue of its entry modulo $7$.

\begin{lemma}\label{lem:slices}
Let $m$ be a rational number, integral at $7$, with $m\equiv2,3,4,5\pmod7$. Then the four elements of $\mathcal M(m)$ have the four residues $2,3,4,5$ modulo $7$. For $m=2,3,4,5$ the slices of $m,\frac1m,-m,-\frac1m$ are $(2,4,5,3)$, $(3,5,4,2)$, $(4,2,3,5)$ and $(5,3,2,4)$.
\end{lemma}

\begin{proof}
Modulo $7$ the inverse of $2,3,4,5$ is $4,5,2,3$, and the negative of $2,3,4,5$ is $5,4,3,2$. \end{proof}

For $m\equiv0,1,6\pmod7$ the set $\mathcal M(m)$ has residues in $\{0,\infty\}$ or in $\{1,6\}$, and the censuses of Sections~4--5 do not apply; this is why Theorem~\ref{thm:deg} is restricted to four classes.

\begin{remark}\label{rem:orbits}
The symmetrizer entry $m$ is a positive integer; $1/m,-m,-1/m$ occur as chart entries. Inversion and negation partition $\mathbb P^1(\F_7)$ into $\{2,3,4,5\}$, $\{1,6\}$ and $\{0,\infty\}$. The degree bound of Theorem~\ref{thm:deg} concerns the first orbit.
\end{remark}

The censuses of residue classes of Sections~4--5 are computed for each slice $2,3,4,5$ with $m$ replaced by its residue, and they depend only on the slice: every quantity entering them (the residues of $\Psi_1,\dots,\Psi_4$ at the residue points, the strata of the determinant cubic, the conic divisibility) is a polynomial in the residues of the parameters. So the four censuses computed for $m=2$ are the censuses for every $m$ in the four classes. What does depend on $m$ beyond its residue is the lifting (Section~\ref{sec:dunit}), and the exact identities of Sections~5--12, which are polynomial identities in which $m$ occurs.

\section{The degree bound at seven for other entries}\label{sec:seven}

\subsection{Overview}
\begin{theorem}\label{thm:seven}
Let $m_0\ge2$ be an integer with $m_0\equiv2,3,4,5\pmod7$.
Let $(P;x,y)$ be a real datum obtained by the moves of Section~9
from a positive chart of weight $m_0$ in the sense of Corollary~2.4.
Thus $m\in\mathcal M(m_0)$. Assume \textup{(D24)} for its field. Then $[K:\Q]\le3$.
\end{theorem}

For $m_0=2$ this is Corollary~12.11. The proof of that corollary is the union of the cases listed in Section~16.1. We go through them in order and indicate, for each statement used, why it holds for $m\in\mathcal M(m_0)$. Table~\ref{tab:uniform} summarises how each statement is established for general $m$; the scripts are described in Section~\ref{sec:files}.

\begin{table}[h]\centering\small
\begin{tabular}{>{\raggedright\arraybackslash}p{4.6cm}>{\raggedright\arraybackslash}p{4.4cm}>{\raggedright\arraybackslash}p{5.6cm}}
\toprule
statement for $m=2$ & dependence on $m$ & verification for general $m$\\
\midrule
Sec.~2 (conditions), Sec.~3 (fixed-lift lemma) & none & proved there for every $m$\\
Thm.~4.1 (determinant-unit places) & first parameter digit & linear systems modulo $49$ (Theorem~\ref{thm:dunit})\\
Sec.~5 (zeros of $D_A$): divided forms, conic divisibility & polynomial in $m$ & \path{centres_g.py}, $m$ indeterminate; Parts 2--5 depend on residues only\\
Sec.~5, Cor.~5.11 (ramified case) & residues & support and local length (Theorem~\ref{thm:ram})\\
Sec.~6 (zero coupling, corner) & polynomial in $m$ & \path{corner_g.py}; curve fibres of App.~A have $m$ symbolic\\
Sec.~7 (shift poles) & residues & unchanged\\
Sec.~8 (zero coupling with a pole) & polynomial in $m$ & \path{corner_shift_g.py}\\
Sec.~9 (moves, poles of entries) & polynomial in $m$ & \path{moves_g.py}, \path{swap_g.py}, $m$ indeterminate\\
Sec.~10 (five loci, canonical chart) & polynomial in $m$ & proofs there are for general $m>0$; Prop.~10.2 by the diagonal row with $m$ indeterminate; Thm.~10.7 by \path{two_norms_g.py}\\
Sec.~11 (families $m'h=1$, $\tau=1$) & exact value & \path{families_g.py}; two new subcases (Proposition~\ref{prop:fam})\\
Sec.~12 ($v_7(h)\ne0$) & residues, (D24) & unchanged; (D24) holds for every $m$\\
\bottomrule
\end{tabular}
\caption{The statements of Sections~2--12 for $m\in\mathcal M(m_0)$.}\label{tab:uniform}
\end{table}

\subsection{Determinant-unit places}\label{sec:dunit}
Section~4 fixes $m$ when lifting the equations. Here we allow
its first digit to vary along with those of
$\alpha,\beta,\gamma,B,C,r$. Corollary~3.5 gives the resulting
linear system modulo $49$. On the product families we then fix
$m$ at its given value and use the six remaining columns.

\begin{theorem}\label{thm:dunit}
Let $m\in\mathbb Q$ have residue $2,3,4$ or $5$ at seven,
and let $(P;x,y)$ be a datum with $P$ integral at seven
and finite census fibre. There are at most three
admissible embeddings, and at most two if $\bar\beta=0$.
If $\bar\alpha=1$ and $\bar m\bar\beta=-1$, there are also
at most two. In this last case, if $2\bar\gamma=1-\bar\beta$
and there are two, then $m\in\{2,-1/2,1/2,-2\}$.
\end{theorem}

\begin{proof}
Use the two finite calculations in Appendix~K, p.~\pageref{sec:firstdigit}, under
``First digits on finite fibres'' and ``Eight quadratic fibres''.
They are given there together to make explicit the role of
rational denominators. The first uses only the
residues in Section~4, the linear system of Corollary~3.5(a)
with all seven digits free, and the exact product solutions.
For $\beta=0$ the last row of the first-digit table likewise
cannot support four admissible embeddings. At any such
embedding the point is a pair of the indicated quadratic
points by Lemma~3.3(a),(c), so the image of $K$ is contained
in $\mathbb Q(\sqrt5)$. The remaining zero-coupling fibres
admit at most two embeddings as in that calculation.

The second uses the same system and the four choices of
comparison weight. The conditions $\bar\alpha=1$,
$\bar m\bar\beta=-1$ and $2\bar\gamma=1-\bar\beta$
select exactly the residue classes in that calculation, even
when the equalities do not hold in characteristic zero.
The rank-seven test forces the comparison weight whenever
both conjugate reductions occur. No degree bound, assumption
on nonunit places or hypothesis on the numerator and denominator
of the original ratio enters either calculation.
\end{proof}

\subsection{Zeros of the determinant, zero coupling, shift poles and moves}
The statements of Sections~5--9 hold for $m\in\mathcal M(m_0)$ with the same proofs, as follows.

\emph{Section~5.} The divided forms $A_G,J_2,V_G,J_3$ and the conic identities are polynomial identities in $\al,\be,\ga,B,C,X,Y$ in which $m$ occurs; \path{centres_g.py} verifies them with $m$ an indeterminate, together with their $7$-integrality and the conic divisibility modulo $7$, which holds in $\F_7[m,\dots]$. Parts~2--5 of the computation (strata of the determinant cubic, simple and repeated admissible points, the facts (F1)--(F7), the Nahm condition at the centre, the caps and the norm tests) depend only on residues, and their output for the twelve charts of $m_0=3,4,5$ is identical to the output for the four charts of $m_0=2$. So Lemma~5.4, Propositions~5.7--5.10 and Corollary~5.11 hold. Theorem~5.12(a) holds with the bound $3$ of Theorem~\ref{thm:dunit}; (c) is unchanged; for (b) see Theorem~\ref{thm:ram}.

\emph{Section~6.} The corner identities of Section~6 ($\Psi_j$ has no monomial of low degree at $h=k=0$, the leading forms on $\be=0$, and the absence of common zeros of $\Phi_2,\Phi_3$ with the two conics) are checked with $m$ exact for the charts of $m_0=3,4,5$ and with $m$ indeterminate where they are polynomial identities (\path{corner_g.py}). The curve fibres of Appendix~A are computed with $m$ symbolic. So Theorem~6.2 holds.

\emph{Sections~7 and~8.} The shift-pole forms of Section~7 are residue statements, and the corner expansion with shifts of Section~8 is a polynomial identity checked with $m$ indeterminate (\path{corner_shift_g.py}).

\emph{Section~9.} The transformation rules of the moves, $\la'_j=c_j\la_j$ for $j\ge2$ and $\la'_1=c_1\la_1+\kappa$, are identities of rational functions in which $m$ is an indeterminate (\path{moves_g.py} for $I,T_1,T_2,J,J_1,J_2$, \path{swap_g.py} for the exchange $S$, $j\le4$). So Corollary~9.5 and Theorem~9.6 hold, with Theorem~5.12 as amended above.

\subsection{The ramified case}\label{sec:ram}
\begin{theorem}\label{thm:ram}
Let $m\in\Q$ have residue $2,3,4$ or $5$ at $7$.
Suppose \textup{(H1)--(H4)} of Section~5 hold, $v_7(r)<0$,
and every admissible root of the matrix residue is simple.
Then $v_7(r)=-1$, $[K:\Q]=3$ and $7$ is totally ramified in $K$.
If \textup{(H3)} is imposed only at a subset of the places above
$7$, those places contribute at most three embeddings in total.
\end{theorem}

\begin{proof}
Consider any of the places with four unit letters.
Lemma~5.4(b) puts it over a simple admissible root and
Proposition~5.8 forces $v_7(r)=-1$ and ramification index $3$.
The necessary conditions of Proposition~5.9 involve only the
residues of the matrix, $m,B,C,7r$ and the centre.
Indeed the constant terms in the principal-unit equations modulo
$49$ use $(1+7u)^a\equiv1+7au\pmod{49}$ for $a\in\Z_{(7)}$,
and the terms through degree three modulo $7$ use only
$\binom{a}{j}$ for $j\le3$. All denominators $j!$ here are units.
The divided identities and local tests of Section~5 therefore give
the same support as in Corollary~5.11. In each of the four slices
the support is empty for $80\,472$ configurations and a single
$\F_7$-point for the remaining $1\,260$. At that point the local
Nahm length is three by (F7). Lemma~5.3(b),(d) bounds
$\sum_{\p}e_{\p}f_{\p}$ over the selected places by three.
If \textup{(H3)} holds at every place, this sum equals
$[K:\Q]$ and contains at least one contribution of three.
\end{proof}

\subsection{Nonunit letters}
\emph{Section~10.} The five loci of Proposition~10.1 and the canonical chart of Proposition~10.3 are stated and proved there for every $m>0$. In Proposition~10.2 the diagonal row ($\al=1$, $\be=0$, $X=1$) has, with $m$ indeterminate, the solutions $\ga\in\{0,1\}$ with $C=\frac12\pm\frac{\sqrt3}6$ or $C=\pm\frac{\sqrt3}6$ only, independently of $m$, so it has no rational solution. The norm tests with two global units of Theorem~10.7 are rerun for the twelve charts of $m_0=3,4,5$ (\path{two_norms_g.py}); their output is identical to that for $m_0=2$. So Corollary~10.8 holds.

\emph{Section~11.} For general $m$ the two exact families of Section~11 are $(m',h)=(\frac1m,m)$, where $X=\varepsilon y^m$, and $(m',h)=(m,\frac1m)$, where $y=X^m$.

\begin{proposition}\label{prop:fam}
Write $m=m_0$ for the positive integer weight of Theorem~\ref{thm:seven},
and $m'$ for the entry in the canonical chart. Under the hypotheses
of Theorem~11.1 with this weight, $[K:\Q]\le3$ on the families
$m'h=1$ and on the charts with $\tau=1$. The following descriptions
use the original positive point on entry to the chart.
\begin{enumerate}[label=(\alph*)]
\item On the family $(\frac1m,m)$, a place of pattern $(1)$ above $7$ requires $m$ odd and lies on $E_1$; then $\Phi(y)^q=\pm y^p$ with $p/q=m-\tau$ and $\Phi(y)=(1-y^m)/(1-y)$.
\item On the family $(m,\frac1m)$, $G(X)^q=\pm X^p$ with $p/q=m\tau-1$ and $G(X)=(1-X^m)/(1+X)$ for $m$ even; for $m$ odd the equation $(1-X^m)^q=\pm X^p(1+X)^q$ has no root with $X\equiv-1\pmod7$.
\item With $p/q$ in lowest terms, $q>0$, and $g$ the function giving the local equation $g=\pm1$,  $(\log g)'(0)=p-q(m-1)/2$, and when this vanishes $(\log g)''(0)=q(m^2-1)/12$. Hence the order at $0$ of $g\mp1$ modulo $7$ is $0$ unless $m^q\equiv\pm1$, at most $2$, and at most $1$ if $7\mid q$.
\item Two subcases are new for general $m$: $\tau=h=1$ on $E_4$, with $A=\frac1{m-1}\sm m1mm$ and $(1-2x)^m=\pm x^{m-1}$; and the family $(m,\frac1m)$ with $\tau=1$, with $A=\sm1{-1/m}{-1}1$ and $2X^m+X^{m-1}=1$. In both, the letters have no nonunit place above $7$, since whenever $x=1$, respectively $X=-1$, solves the reduced equation it is a simple exact root, and the residue has no repeated admissible root; so $[K:\Q]\le3$ by Theorem~5.12 and Corollary~7.2(a).
\end{enumerate}
\end{proposition}

\begin{proof}
Parts (a) and (b) follow by substituting the indicated powers
in the two equations of Section~11. For (c) take $t=1-y$ in
(a) and $t=1+X$ in the even case of (b), absorbing a constant
sign into $\varepsilon\in\{1,-1\}$. In either case put
\[
 H_m(t)=\frac{1-(1-t)^m}{t},\qquad
 g(t)=H_m(t)^q(1-t)^{-p},\qquad (p,q)=1,\quad q>0.
\]
The order calculation holds for every $m\in\mathbb Z_7$
in the four stated residue classes, using the binomial series.
Indeed $H_m(0)=m$ is a unit and
\[
 H_m(t)/m=1-\frac{m-1}{2}t+\frac{(m-1)(m-2)}6t^2+O(t^3).
\]
Writing $L=g'/g$, direct division gives
\[
 L(0)=p-\frac{q(m-1)}2,\qquad
 L'(0)=L(0)+\frac{q(m^2-1)}{12}.
\]
The reduction of $g-\varepsilon$ has order zero unless
$m^q\equiv\varepsilon\pmod7$. In the latter case it has order
one if $L(0)$ is a unit, in particular when $7\mid q$.
Otherwise $7\nmid q$, so $L'(0)$ is a unit since
$m^2\not\equiv1\pmod7$. Hence
$g''(0)=g(0)(L'(0)+L(0)^2)$ is a unit and the order is two.
The finite run for $2\le m\le90$, $1\le q\le49$, $|p|\le49$
in \path{families_g.py}, parts~1--2, is a check on these formulas.

The strata $(1,-1/m,t)$, $(1,-m,t)$ and $(1,b,1)$ in the
indicated slices have no repeated admissible root (part~3).
The two-unit norm exclusions depend on $m$ modulo $7$ in the
coefficients and modulo $6$ in powers of nonzero residues,
so part~4 exhausts them modulo $42$.
For (d) write $f(x)=(1-2x)^m-\varepsilon x^{m-1}$.
The congruence $f(1)\equiv0\pmod7$ requires
$\varepsilon=(-1)^m$, in which case $f(1)=0$ and
$f'(1)=\varepsilon(m+1)$. Similarly
$2X^m+X^{m-1}-1$ vanishes at $-1$ modulo seven only for
even $m$, when it vanishes exactly and has derivative $-(m+1)$.
These derivatives are units in all four slices. The indicated
residue classes therefore contain no other roots, proving the
exclusions in (d) for all $m$ in the statement.

We spell out how the count of Theorem~19.2 replaces the
fixed-weight lift in Section~11. The case $m_0=2$ is already
proved there. Suppose $m_0\ge3$ and that $n\ge1$ embeddings of
pattern~(1) occur with $m'h=1$. For $\tau$ integral at seven
and integral shifts and scalar, let $u$ count the remaining
embeddings. Proposition~5.7 makes them admissible, so
$u\le2$ since $\alpha=1$ and $m'\beta=-1$. Part (c) gives
$n\le2$. If $n=2$, then $7\nmid q$ and the first derivative
in (c) vanishes modulo seven. Substitution of $p/q=m_0-\tau$
in (a), or $p/q=m_0\tau-1$ in (b), gives
$2\tau\equiv1+h\pmod7$ in either case.
Thus $u=2$ would force $m'\in\{2,-1/2,1/2,-2\}$, impossible
for $m_0\ge3$. For a pole of $\tau$ we have $7\mid q$, so
$n\le1$ and the zero-coupling residue of the inverse chart
contributes at most two more embeddings by Theorem~19.2
or Proposition~6.2a for integral shifts, and none for a
shift pole by Theorem~8.1. The remaining cases use the
singular-centre and norm arguments of Section~11, which
require no estimate on lifts at determinant-unit points.
\end{proof}

\emph{Section~12.} The case $v_7(h)\ne0$ of Section~12 uses residues and the ramification bound $e\le24$, which holds for every $m$ by \cite[Theorem~1.2]{HB24}. Its scripts already run over the four slices with $m$ indeterminate.
In Proposition~12.8 when there is one nonunit embedding and
$\bar\beta=0$, the finite fibre contributes at most two more
by Theorem~\ref{thm:dunit}. This is sufficient in place of the
stronger estimate in Lemma~11.4 for the fixed weight.

\begin{proof}[Proof of Theorem~\ref{thm:seven}]
The cases of Corollary~12.11 are exhausted as there: off the five loci by Proposition~10.1 and Theorem~9.6 with Theorems~\ref{thm:dunit} and~\ref{thm:ram}; on the loci with $\be=0$ by Proposition~10.2; on the loci with $\be\ne0$ by Corollary~10.8, Proposition~\ref{prop:fam} and Theorem~12.1, all of which hold for $m\in\mathcal M(m_0)$ by the above.
\end{proof}

\begin{proof}[Proof of Theorem~\ref{thm:deg}]
A modular sum gives a real datum with a positive chart and $r=c+\frac{1+m}{24}$ by Corollary~2.4, and (D24) holds for its field by \cite[Theorem~1.2]{HB24}. Theorem~\ref{thm:seven} applies.
\end{proof}

\subsection{The degree bound at simple admissible roots}
\begin{theorem}\label{thm:mbound}
Let $m\in\mathbb Q$ have residue $2,3,4$ or $5$ at seven.
Suppose $(P;x,y)$ satisfies \textup{(H1)--(H4)} of Section~5
with only simple admissible roots of the matrix residue.
Then $[K:\mathbb Q]\le3$. If $v_7(r)<0$, equality holds and
seven is totally ramified.
\end{theorem}
\begin{proof}
For integral $r$, Lemma~5.4 and Proposition~5.7 put every
place at a determinant-unit point. The coupled census fibres
are finite by Section~4, so Theorem~\ref{thm:dunit} gives
the bound. The assertion for a pole is Theorem~\ref{thm:ram}.
\end{proof}

\section{Rational points for every \texorpdfstring{$m$}{m}}\label{sec:deg1}

From here on the notation is that of Section~13.1 with $2$ replaced by $m$. For $u\ne0,1$ put $\delta(u)=[u]\wedge[1-u]\in\Lambda^2(K^\times\otimes\Q)$. By (N), $\delta(x)=\be[x]\wedge[y]$ and $\delta(y)=-m\be[x]\wedge[y]$, so
\begin{equation}\tag{W}
m\,\delta(x)+\delta(y)=0 .
\end{equation}
The point is \emph{dependent} if $\delta(x)=0$, equivalently $\delta(y)=0$, and \emph{independent} otherwise; an independent point has $\be\ne0$, and then the exponents in (N) are determined by the point. The reflection $(A,x,y)\mapsto(A^{-1},1-x,1-y)$ preserves (N), positive definiteness, $m$ and $K$.

\begin{theorem}\label{thm:rat}
Let $m\ge2$ be an integer and let $x,y\in\Q\cap(0,1)$ satisfy \textup{(W)} with $\delta(x)\ne0$. Then $m\in\{2,3,6\}$, and
\begin{itemize}
\item for $m=2$: $(x,y)\in\{(\frac13,\frac14),(\frac23,\frac34)\}$;
\item for $m=3$: $(x,y)\in\{(\frac14,\frac19),(\frac34,\frac89)\}$, with the matrices $\sm1{-1/2}{-3/2}1$ and $\sm4264$, both positive definite;
\item for $m=6$: $(x,y)\in\{(\frac13,\frac89),(\frac23,\frac19)\}$.
\end{itemize}
A dependent rational point is $x=y=\frac12$, with $A_b=\sm{1-b}b{mb}{1-mb}$, positive definite for $b<\frac1{m+1}$.
\end{theorem}

\begin{proof}
Write $x=a/c$ and $1-x=b/c$ with $a+b=c$ coprime, and similarly $y=a'/c'$, $1-y=b'/c'$. As in Theorem~13.1, the support of $\delta(x)$ in the basis $[p]\wedge[q]$ is the complete multipartite graph whose parts are the nonempty sets of prime divisors of $a$, $b$, $c$; by (W) the graphs of $x$ and $y$ coincide, hence so do the parts. Let $e_i$, $f_i$ be the exponent vectors of $x$ and $y$ on part $i$. Then (W) gives $m\,e_i(p)e_j(q)=f_i(p)f_j(q)$ for primes $p,q$ in different parts $i\ne j$, so $f_i=\la_ie_i$ with $\la_i\in\Q_{>0}$ and $\la_i\la_j=m$ for $i\ne j$.

\emph{Three parts.} Then $\la_1=\la_2=\la_3=\la$ with $\la^2=m$. If $m$ is not a square this is impossible. If $m=k^2$, then $f_i=ke_i$ on every part, so $\{a',b',c'\}=\{a^k,b^k,c^k\}$ with the parts matched. Since $c'=a'+b'$ is the largest of the three and $c$ the largest of $a,b,c$, we get $c'=c^k$ and $\{a',b'\}=\{a^k,b^k\}$, so $a^k+b^k=(a+b)^k$, which is false for $k\ge2$ and $a,b\ge1$.

\emph{Two parts.} Then exactly one of $a,b$ is $1$ (if both were, $x=\frac12$ and $\delta(x)=0$), so $\{x,1-x\}=\{1/c,(c-1)/c\}$, and likewise $\{y,1-y\}=\{1/f,(f-1)/f\}$. Put $A=c-1\ge2$, $F=f-1\ge2$. Equality of the parts and $\la_1\la_2=m$ give, for some $\kappa\in\Q_{>0}$,
\[
\text{(i)}\ F=A^\kappa,\ F+1=(A+1)^{m/\kappa};\qquad\text{or}\qquad\text{(ii)}\ F=(A+1)^\kappa,\ F+1=A^{m/\kappa}.
\]
Write $A=g^k$, $A+1=h^l$ with $g,h\ge2$ not perfect powers. A rational power of $g$ (or $h$) that is an integer has integral exponent. By Mih\u{a}ilescu's theorem the only consecutive perfect powers with exponents at least $2$ are $8$ and $9$.

Case (i): $F=g^P$, $F+1=h^Q$ with $P=k\kappa$, $Q=lm/\kappa$ positive integers and $PQ=klm$.
\begin{itemize}
\item $(g^k,h^l)=(8,9)$: then $2^P+1=3^Q$, so $(P,Q)\in\{(1,1),(3,2)\}$ and $PQ\in\{1,6\}$, while $klm=6m\ge12$.
\item $(g^P,h^Q)=(8,9)$: then $2^k+1=3^l$, so $(k,l)\in\{(1,1),(3,2)\}$ and $klm\in\{m,6m\}$, while $PQ=6$. So $m=6$, $k=l=1$: $A=2$, $F=8$.
\item Otherwise $\min(k,l)=1$ and $\min(P,Q)=1$. If $P=1$, then $F=g$. For $k=1$, $F=A$, so $h^Q=h^l$ and $Q=l=lm$, impossible. For $k\ge2$, $l=1$ and $g+1=F+1=h^Q=(A+1)^{Q}\ge A+1=g^k+1>g+1$, impossible. If $Q=1$, then $F+1=h$. For $l=1$, $F=A$ but $F=g^P=g^{km}=A^{m}>A$. For $l\ge2$, $k=1$ and $F=A^{lm}$, so $h=A^{lm}+1>A+1=h^l>h$, impossible.
\end{itemize}
Case (ii): $F=h^Q$, $F+1=g^P$ with $Q=l\kappa$, $P=km/\kappa$ and $PQ=klm$.
\begin{itemize}
\item $(g^k,h^l)=(8,9)$: then $3^Q+1=2^P$, so $(Q,P)=(1,2)$ and $PQ=2<6m$.
\item $(h^Q,g^P)=(8,9)$: then $h=2$, $g=3$, $PQ=6$, and $3^k+1=2^l$ gives $(k,l)=(1,2)$, so $klm=2m=6$ and $m=3$: $A=3$, $F=8$.
\item Otherwise $\min(k,l)=1$ and $\min(P,Q)=1$. If $Q=1$, then $F=h$ and $P=klm$. For $l=1$, $F=A+1$ and $A+2=g^{km}=A^m$; since $A^m\ge A^2\ge A+2$ with equality only for $A=2$, $m=2$, this gives $m=2$, $A=2$, $F=3$. For $l\ge2$, $k=1$ and $h+1=F+1=A^{lm}=(h^l-1)^{lm}$; but $h^l-1\ge h+1$ and $lm\ge2$, so the right side exceeds $h+1$. If $P=1$, then $F+1=g$ and $\kappa=km$. For $k=1$, $F=A-1<A<(A+1)^\kappa=F$. For $k\ge2$, $l=1$ and $F=(A+1)^{km}>A\ge g>F$. Both are impossible.
\end{itemize}
So $(m,A,F)\in\{(2,2,3),(3,3,8),(6,2,8)\}$. For $m=3$: $\{x,1-x\}=\{\frac14,\frac34\}$ and $\{y,1-y\}=\{\frac19,\frac89\}$. Now $\delta(\frac14)=-2[2]\wedge[3]=-\delta(\frac34)$ and $\delta(\frac19)=[3^{-2}]\wedge[2^33^{-2}]=6[2]\wedge[3]=-\delta(\frac89)$, so (W) leaves exactly $(\frac14,\frac19)$ and $(\frac34,\frac89)$, and reading the exponents of (N) at the primes $2,3$ gives the two matrices (\mbox{\texttt{low\_m.py 3}}, part~1). The cases $m=2$ and $m=6$ are similar. If $\delta(x)=0$ then $x=\frac12$, hence $y=\frac12$, and (N) gives $\al+\be=1=m\be+\ga$; positive definiteness is $1-(m+1)b>0$.
\end{proof}

For $m=2$ the theorem is Theorem~13.1, and the proof above is that of Theorem~13.1 with $2$ replaced by $m$. Part~1 of \path{low_m.py} confirms the theorem for $m=3,4,5$ and all rationals with denominator at most $400$.

\section{Degree two, and dependent and diagonal points, for \texorpdfstring{$m=3,4,5$}{m = 3, 4, 5}}\label{sec:deg2}

For $m\in\{3,4,5\}$ we classify the data whose point has degree at most two, and those of degree three that are dependent or have a diagonal matrix. The conditions used are $\la_2=\la_3=\la_4=0$; $\la_5=\la_6=0$ is checked afterwards. All computations are those of Section~13 with $m$ in place of $2$, done by \path{low_m.py}.

\subsection{Dependent and diagonal points}
\begin{lemma}\label{lem:dep}
\textup{(Lemma~13.2 with weight $m$.)} Let the point be dependent or $A$ diagonal, and $[K:\Q]\le3$. Then one of the following holds.
\begin{enumerate}[label=(\alph*)]
\item $\be\ne0$, and $x=v^r$, $1-x=v^s$, $y=v^p$, $1-y=v^q$ with $(r,s),(p,q)\in P_v$, where $v$ is the root in $(0,1)$ of $v^2+v-1$ ($P_v=\{(1,2),(2,1)\}$), of $v^3+v-1$ ($\{(1,3),(3,1)\}$) or of $v^3+v^2-1$ ($\{(2,3),(3,2),(1,5),(5,1)\}$). Then
\[
A_b=\begin{pmatrix}(s-pb)/r&b\\mb&(q-mrb)/p\end{pmatrix},\qquad \Delta\cdot rp=sq-(mrs+pq)b,\qquad b<\frac{sq}{mrs+pq}.
\]
\item $\be\ne0$, $x=y=\frac12$, and $A_b=\sm{1-b}b{mb}{1-mb}$ with $b<\frac1{m+1}$.
\item $\be=0$, and $x,y$ are scalar points with $[\Q(x,y):\Q]\le3$: from the same row (the case $b=0$ of (a) or (b)), or one of them is $\frac12$ and the other golden or cubic (the $16$ mixed pairs).
\end{enumerate}
\end{lemma}

\begin{proof}
As in Lemma~13.2: with $\be\ne0$, (N) puts $y$, $1-y$ in the $\Q$-span of $x$, $1-x$, so all four letters lie in one rank-one group and the scalar table of \cite[Proposition~27.1]{HB} applies; only the second row of the matrix carries the weight $m$. The bound on $b$ is $\Delta>0$, and it gives $\al,\ga>0$. With $\be=0$ each coordinate solves a scalar equation $1-u=u^c$, and two different nonrational rows give a field of degree at least $6$.
\end{proof}

\begin{theorem}\label{thm:dep}
Let $m\in\{3,4,5\}$. On each of the $25$ families of Lemma~\ref{lem:dep}(a), (b), the resultant elimination of Theorem~13.2 applied to the coordinates of $\Psi_2,\Psi_3,\Psi_4$ gives a nonzero polynomial in $b$ whose rational roots below the bound are only $b=0$. The rational roots on the family (b) are $\{0,\frac13,\frac12,1\}$, $\{0,\frac25\}$ and $\{0,\frac13\}$ for $m=3,4,5$; on the four golden families and the twelve cubic families with pairs of the same type the only rational root is $0$; on the eight cubic families with pairs of different types there is none. So every positive definite dependent datum of degree at most three has $b=0$, that is, it is diagonal.
\end{theorem}

\begin{proof}
The polynomials and resultants are computed exactly (\mbox{\texttt{low\_m.py m}}, part~2), as in Theorem~13.2. For $m=2$ the golden families $(1,2),(1,2)$ and $(2,1),(2,1)$ have the additional admissible roots $b=\frac12$ and $b=-\frac12$, which give the matrices $M_4$ and $M_8$ of Table~\ref{n60:tab:77}; for $m=3,4,5$ these roots disappear.
\end{proof}

As a check, the two families on which the elimination with $m$ as an additional unknown is hardest, the golden family $(1,2),(2,1)$ and the family (b), were also solved with $m$ fixed by a Gr\"obner basis computation in $(B,C,\be)$, saturated by $\be m(m^2-1)D_A$ (\path{msolve/}): for $m=3,4,5$ the first has no complex solution, and the second has only $\be\in\{\frac13,1\}$ for $m=3$, which are not positive definite.

\subsection{The five loci and the case \texorpdfstring{$\al=\ga=1$}{alpha = gamma = 1}}
\begin{lemma}\label{lem:loci}
\textup{(Lemma~13.3 with weight $m$.)} Let the point be independent, let $\p$ be a prime of $K$, and put $u=v_\p(x)$, $v=v_\p(y)$. If $(u,v)\ne(0,0)$, then exactly one of
\[
\begin{array}{lll}
u<0,\ v<0: & (\al-1)(\ga-1)=m\be^2 & (E_1)\\
u<0,\ v=0: & \al=1,\ \be<0 & (E_2)\\
u=0,\ v<0: & \ga=1,\ \be<0 & (E_3)\\
u>0,\ v<0: & \Delta=\al,\ \be>0 & (E_4)\\
u<0,\ v>0: & \Delta=\ga,\ \be>0 & (E_5)
\end{array}
\]
holds. Distinct loci meet only in $E_2\cap E_3$ and $E_4\cap E_5$, and reflection exchanges these two intersections. Hence the plane spanned by $x,1-x,y,1-y$ contains a unit of infinite order unless, after reflection, $\al=\ga=1$, $\be=-h<0$, and $K$ has primes of both kinds $E_2$ and $E_3$.
\end{lemma}

\begin{proof}
The proof of Lemma~13.3 uses $m$ only through the second row of $A$. For example $u>0>v$ gives $\al u+\be v=0$ and $m\be u+(\ga-1)v=0$, so $\al(\ga-1)=m\be^2$, that is $\Delta=\al$. Reflection sends $\Delta=\al$ to $\ga'=1$ and $\Delta=\ga$ to $\al'=1$, for every $m$.
\end{proof}

\begin{proposition}\label{prop:aga}
Let $m\in\{3,4,5\}$, $\al=\ga=1$, $\be=-h$ with $0<h<1/\sqrt m$, and suppose $K$ has primes of both kinds $E_2$ and $E_3$. If $[K:\Q]\le3$, then either $m=3$, $h=\frac12$ and $(x,y)=(\frac14,\frac19)$, the rational point of Theorem~\ref{thm:rat}, or $[K:\Q]=3$ and
\[
(m,h)=(3,\tfrac13),\ t^3-t-2=0,\qquad\text{or}\qquad (m,h)=(4,\tfrac14),\ t^3-t^2+t-2=0,
\]
with $x=1/(1+t)$ and $y=t^{-1/h}$, where $t>1$ is the real root.
\end{proposition}

\begin{proof}
As in Proposition~13.4, $w=1/x$ and $z=1/y$ are algebraic integers with $w-1=z^h$ and $z-1=w^{mh}$, and with $h=M/N$ in lowest terms there is $t\in K$, $t>1$ at the distinguished embedding, with $z=t^N$, $w-1=t^M$ and
\[
(t^N-1)^N=(t^M+1)^{mM},\qquad N^2>mM^2 .
\]
Here $t$ is not a unit, since $y=t^{-N}$ is not (there are primes of kind $E_3$), so $|N_{K/\Q}(t)|\ge2$ and its largest conjugate has modulus $\varrho\ge2^{1/3}$. At that conjugate
\[
(N^2-mM^2)\log\varrho\le-N\log(1-\varrho^{-N})+mM\log(1+\varrho^{-M}),
\]
where the left side increases and the right side decreases in $\varrho$, so the inequality holds at $\varrho_0=2^{1/3}$. For $M\ge150$ the right side is below $10^{-12}<\log\varrho_0$, and for $M<150$, $N\ge400$ it is below $m\cdot149\log2+10^{-13}$, less than the left side. The coprime pairs that remain number $10$ for $m=3$ (with $M\le15$, $N\le26$), $7$ for $m=4$ ($M\le6$, $N\le13$) and $9$ for $m=5$ ($M\le7$, $N\le16$). Factoring $(T^N-1)^N-(T^M+1)^{mM}$ over $\Z$, the factors of degree at most $3$ with a real root greater than $1$ are $T-3$ at $(M,N)=(1,2)$ and $T^3-T-2$ at $(1,3)$ for $m=3$, $T^3-T^2+T-2$ at $(1,4)$ for $m=4$, and none for $m=5$ (\mbox{\texttt{low\_m.py m}}, part~3(c)).
\end{proof}

The two cubic points are passed to Section~\ref{sec:shifts}; neither carries rational shifts. More generally, the five cubic points with $m\in\{3,4,6,8,12\}$ displayed in Theorem~\ref{thm:72-lambda2}, and their reflections, are excluded there for every rational vector shift by the second coefficient alone.

\subsection{Independent quadratic points}
\begin{theorem}\label{thm:quad}
Let $m\in\{3,4,5\}$, $[K:\Q]=2$, and let the point be independent. Then $m=4$ and, with $\varphi=\frac{1+\sqrt5}2$, the point and matrix are one of
\begin{gather*}
K=\Q(\sqrt2):\quad (\tfrac1{\sqrt2},\,2\sqrt2-2)\text{ with }\sm3142,\qquad (1-\tfrac1{\sqrt2},\,3-2\sqrt2)\text{ with }\sm1{-1/2}{-2}{3/2};\\
K=\Q(\sqrt5):\quad (\tfrac{\varphi}2,\,1-\varphi^{-6})\text{ with }\sm73{12}6,\qquad (1-\tfrac{\varphi}2,\,\varphi^{-6})\text{ with }\sm1{-1/2}{-2}{7/6},
\end{gather*}
\end{theorem}

\begin{proof}
As in Theorem~13.3: $K$ is real of unit rank one, so not all four letters are units; by Lemma~\ref{lem:loci} and Proposition~\ref{prop:aga} the common plane contains a unit of infinite order, and \cite[Proposition~29.3]{HB} applies up to its last step. One anharmonic transform of $x$ is a unit $U=\pm e^a$, one of $y$ is $V=\pm e^b$, and $1-U$, $1-V$ have proportional nonzero divisors; the cutoffs ($e<13$, $a,b\le48$ for sign $+$ and $\le24$ for $-$) do not use the weights. The enumeration gives the four groups of \cite{HB}, with sizes $(6,6,24)$, $(2,4,30)$, $(1,1,4,6,20)$ and $(1,8)$. By (W) the boundary sizes of $t(U)$ and $t(V)$ are in the ratio $1:m$. For $m=3$ no pair has this ratio. For $m=5$ the only pair is $(4,20)$ in $\Q(\sqrt2)$, and none of its four orientations is both symmetrisable with $d=(1,5)$ and positive definite. For $m=4$ the pairs are $(6,24)$ in $\Q(\sqrt5)$ and $(1,4)$ in $\Q(\sqrt2)$, each with two signs of $U$; of the sixteen orientations, exactly four are symmetrisable with $d=(1,4)$ and positive definite, and they are the four in the statement. The equations hold exactly after clearing denominators (\mbox{\texttt{low\_m.py m}}, part~3).
\end{proof}

\section{Cubic points with four unit letters for every \texorpdfstring{$m$}{m}}\label{sec:fourunit}

In this section $m\ge2$ is any integer, $K$ is a cubic field, the point is independent, and $x,1-x,y,1-y$ are units. Since $x,y\in(0,1)$ at a real embedding and the letters are units, $K$ is totally real if it has unit rank two, and the argument of Section~14 shows it has: a complex cubic field has unit rank one, which would make the four letters dependent. Let $E_K=\mathcal O_K^\times/\{\pm1\}$, a free abelian group of rank $2$; then $\Lambda^2E_K\cong\Z$, and $\Lambda^2E_K\subset\Lambda^2(K^\times\otimes\Q)$. An \emph{exceptional unit} is a unit $z$ with $1-z$ a unit. For an exceptional unit $z$ with $z,1-z$ independent in $E_K$ put
\[
I(z)=[E_K:\langle z,1-z\rangle].
\]

\begin{lemma}[compare {\cite[Lemma~5.8]{HBS}}]\label{lem:index}
\begin{enumerate}[label=(\alph*)]
\item $\delta(z)=\pm I(z)\,\omega$, where $\omega$ is a generator of $\Lambda^2E_K$.
\item $I$ is invariant under the anharmonic group $z\mapsto1-z$, $z\mapsto z^{-1}$ and under $\operatorname{Aut}(K)$.
\item \textup{(index law)} For the point, $I(y)=m\,I(x)$. In particular $x$ and $y$ lie in different orbits of the group generated by the anharmonic group and $\operatorname{Aut}(K)$.
\end{enumerate}
\end{lemma}

\begin{proof}
(a) If $z\equiv e_1^ae_2^b$ and $1-z\equiv e_1^ce_2^d$ in a basis $e_1,e_2$ of $E_K$, then $\delta(z)=(ad-bc)\,e_1\wedge e_2$ and $I(z)=|ad-bc|$. (b) In $E_K$, $\langle1-z,z\rangle=\langle z,1-z\rangle$ and $\langle z^{-1},1-z^{-1}\rangle=\langle z,-(1-z)z^{-1}\rangle=\langle z,1-z\rangle$; an automorphism of $K$ preserves $E_K$. (c) By (W), $\delta(y)=-m\,\delta(x)$, and (a) gives $I(y)=mI(x)$. Since $m\ge2$, $I(x)\ne I(y)$, so by (b) $x$ and $y$ are not in one orbit.
\end{proof}

For $m=2$ the parity argument of Lemma~14.1 finishes from here: $I(y)$ is even, so $y$ or $1-y$ is a square, and this forces $K=\Q(\zeta_7)^+$ with $I(y)=2$. The same argument gives, for every even $m$, $mI(x)=I(y)=2$, so $m=2$. For odd $m$ we use the classification of fields with exceptional units.

\begin{lemma}[{\cite[Lemma~3.6]{HBS}}, after Nagell {\cite{Nag}}]\label{lem:nagell}
Let $z$ be an exceptional unit generating a totally real cubic field $K$. Then an anharmonic transform of $z$ is a root of
\[
f_t(X)=X^3-(t+3)X^2+tX+1\quad(t\ge-1)\qquad\text{or}\qquad g_s(X)=X^3-(s+1)X^2+sX+1\quad(s\ge3).
\]
The roots of $f_t$ are the numbers $-1/\theta$ for the roots $\theta$ of $X^3-tX^2-(t+3)X-1$, so $\Q(f_t)$ is Shanks's simplest cubic field \cite{Sh} with parameter $t$; it is cyclic. The field of $g_3$ is the field of conductor $7$, and $g_3(X)=-f_{-1}(2-X)$. For $s\ge4$ the field of $g_s$ is not Galois, and $1-\theta_s$ is a root of Ennola's polynomial \cite{En} $F_{s-1}(X)=X^3+(s-2)X^2-(s-1)X-1$, since $-g_s(1-X)=F_{s-1}(X)$.
\end{lemma}

\begin{table}[h]\centering\small
\begin{tabular}{llll}
\toprule
$K$ (conductor) & $m$ & $A$ & rational shifts\\
\midrule
$\Q(\zeta_7)^+$ ($7$) & $2$ & $\sm1{1/2}11$, $\sm2{-1}{-2}2$ & $M_2$, $M_6$ of Table~\ref{n60:tab:77}, three each\\
$\Q(\zeta_7)^+$ ($7$) & $13$ & $\sm4{-1}{-13}4$, $\sm{4/3}{1/3}{13/3}{4/3}$ & none\\
$\Q(\zeta_9)^+$ ($9$) & $3$ & $\sm2132$, $\sm2{-1}{-3}2$ & three each (Table~\ref{tab:m3})\\
$\Q(\zeta_{13})^{(3)}$ ($13$) & $13$ & $\sm41{13}4$, $\sm{4/3}{-1/3}{-13/3}{4/3}$ & none\\
$\Q(\zeta_{19})^{(3)}$ ($19$) & $31$ & $\sm61{31}6$, $\sm{6/5}{-1/5}{-31/5}{6/5}$ & none\\
\bottomrule
\end{tabular}
\caption{The positive definite matrices at independent cubic points with four unit letters in cyclic fields. Here $\Q(\zeta_n)^{(3)}$ is the cubic subfield of $\Q(\zeta_n)$.}\label{tab:4u}
\end{table}

\begin{theorem}\label{thm:4u-body}
Let $m\ge2$, and let an independent cubic point with four unit letters have a positive definite matrix.
\begin{enumerate}[label=(\alph*)]
\item If $K$ is cyclic, then $K$ has conductor $7$, $9$, $13$ or $19$, and $(m,A)$ is one of the ten entries of Table~\ref{tab:4u}.
\item The non-Galois case is impossible.
\end{enumerate}
For the ten matrices in part~(a), the rational shifts with $\la_2=\la_3=\la_4=0$ are as listed in Table~\ref{tab:4u}.
\end{theorem}

\begin{proof}
By Lemma~\ref{lem:index}(c), $x$ and $y$ are exceptional units of $K$ in different orbits.

(a) Let $K$ be cyclic. By Lemma~\ref{lem:nagell}, every exceptional unit of $K$ is equivalent to a root of some $f_t$ with $t\ge-1$ and $\Q(f_t)=K$, or, if $K$ has conductor $7$, to a root of $g_3$. Let $x$ and $y$ be equivalent to roots of $h$ and $h'$ among these polynomials. If $h=h'$, the two roots are Galois conjugate, because $K$ is normal, so $x$ and $y$ are in one orbit, which Lemma~\ref{lem:index}(c) excludes. So $h\ne h'$. If one of them is $g_3$, then $K$ has conductor $7$; otherwise $h=f_t$, $h'=f_{t'}$ with $t\ne t'$ and $\Q(f_t)=\Q(f_{t'})$. By Okazaki \cite{Ok} and Hoshi \cite{Ho} the simplest cubic fields $\Q(f_t)$, $t\ge-1$, are pairwise non-isomorphic except for $t\in\{-1,0,1,2,3,5,12,54,66,1259,2389\}$, which give the fields of conductor $7$ ($t=-1,5,12,1259$), $9$ ($t=0,3,54$), $13$ ($t=1,66$) and $19$ ($t=2,2389$). So $K$ has conductor $7$, $9$, $13$ or $19$, and every exceptional unit of $K$ is equivalent to a root of $f_t$ with $t$ in the corresponding part of this list, or, for conductor $7$, of $g_3$. This is a finite and explicit set of units. (This agrees with the theorem of Vukusic and Ziegler \cite{VZ}: the nontrivial solutions of the unit equation in the orders $\Z[\theta_t]$ occur only for $t\in\{-1,0,1,2\}$.)

The script \path{cubic4u_exact.py} takes the roots of these polynomials in $K$, closes the set under the anharmonic group and $\operatorname{Aut}(K)$, and writes every unit as $\pm$ a product of powers of a fundamental system, exactly (PARI's \texttt{bnfisunit}); this gives $42$, $18$, $12$ and $12$ exceptional units for the conductors $7$, $9$, $13$, $19$. A relation $1-x=x^\al y^\be$ at one real embedding with rational exponents becomes, after raising to a common denominator, an identity in $K$, so it holds if and only if the exponent vectors satisfy $e(1-x)=\al\,e(x)+\be\,e(y)$ in $\Z^2$; the same holds for $1-y$. Since $\operatorname{Aut}(K)$ permutes the real embeddings transitively and the set is $\operatorname{Aut}$-closed, it suffices to take $0<x,y<1$ at one embedding. Solving these $2\times2$ systems over $\Q$ for every independent ordered pair and keeping those with $\be'=m\be$, $m\ge2$ an integer and $A$ positive definite gives exactly the ten matrices of Table~\ref{tab:4u}.

(b) Independence of $x,1-x$ gives unit rank two, so $K$ is totally
real. We use the first assertion of Lu \cite[Theorem~1.1, p.~1]{Lu}.
\begin{quote}
``A totally real non-Galois cubic field has either no exceptional
units or one orbit of six exceptional units as in (1.1).''
\end{quote}
The orbit in Lu's equation (1.1) is generated by complementation and
inversion. Since $x$ and $y$ are exceptional units with different
indices, this excludes a non-Galois field.

Equivalently, only the pairwise nonisomorphism of the fields of
$g_s$ for $s\ge4$ is needed. Indeed, in the notation of
Lemma~\ref{lem:nagell} we have
\[
 -g_s(1-X)=X(X-1)(X+s-1)-1=F_{s-1}(X).
\]
These are Lu's fields with parameter $t=s-1\ge3$, so the second
assertion of the same theorem gives the required nonisomorphism.
In the non-Galois case both letters would therefore have transforms
that are roots of the same $g_s$. A non-Galois cubic field contains
only one root of any irreducible cubic having a root there, since
two roots would give the third and hence a splitting field.
The transforms would coincide, again contradicting the index law.
This proves Theorem~\ref{thm:4u}.

The shifts are computed in Section~\ref{sec:shifts} for $m=3$ and, as a check, for $m=2,13,31$ (\path{cubic_m.py}).
\end{proof}

\begin{remark}
For exceptional units $z_0,z_1$ of a totally real cubic field with $\delta(z_0)\ne0$, the same index argument applies to a relation $m\,\delta(z_0)+\delta(z_1)=0$, $m\in\Z_{\ge2}$. The same application of Lu's theorem excludes non-Galois fields for every $m\ge2$, strengthening the index restriction in \cite[Theorem~5.9]{HBS}. The matrices of Table~\ref{tab:4u} correspond to rows of \cite[Table~1]{HBS} with coefficients $2$, $3$, $13$ and $31$; the rows with coefficients $7$, $19$ and $97$ give no positive definite matrix with $d=(1,m)$.
\end{remark}

\begin{corollary}\label{cor:4u}
For $m=3$ the independent cubic points with four unit letters are the two points of $\Q(\zeta_9)^+$ in Table~\ref{tab:m3}. For $m=4$ and $m=5$ there are none.
\end{corollary}

\begin{proof}
Apply Theorem~\ref{thm:4u-body} and read off the entries of Table~\ref{tab:4u}.
\end{proof}

\section{Cubic points with a nonunit letter for \texorpdfstring{$m=3,4,5$}{m = 3, 4, 5}}\label{sec:nonunit}

\subsection{Canonical forms}
\begin{lemma}\label{lem:canon}
\textup{(Lemma~15.1 with weight $m$.)} Let $[K:\Q]>1$, let the point be independent, let some letter not be a unit, and exclude the case of Proposition~\ref{prop:aga}. After reflection, if necessary, there are a unit $z\in K\cap(0,1)$ with $\Q(z)=K$ and integers $a,b>0$, $T\ne0$ such that, with $g=\gcd(a,b)$, $M=a/g$, $N=b/g$ and $\gcd(g,T)=1$, one of the following holds:
\begin{align*}
(\mathrm D_m)&\ (1-z^b)^N=z^T(1+z^a)^{mM}, & x&=\tfrac{z^a}{1+z^a},\ y=z^b, & A&=\begin{pmatrix}1&-\frac ab\\-\frac{ma}b&\frac{gT+ma^2}{b^2}\end{pmatrix};\\
(\mathrm D'_m)&\ (1-z^b)^{mN}=z^T(1+z^a)^{M}, & x&=z^b,\ y=\tfrac{z^a}{1+z^a}, & A&=\begin{pmatrix}\frac{gT+a^2}{mb^2}&-\frac a{mb}\\-\frac ab&1\end{pmatrix};\\
(\mathrm P_m)&\ (1+z^b)^{mN}=z^T(1+z^a)^{M}, & x&=\tfrac{z^b}{1+z^b},\ y=\tfrac1{1+z^a}, & A&=\tfrac{1}{gT-mb^2}\begin{pmatrix}gT&-ab\\-mab&gT-mb^2+a^2\end{pmatrix}.
\end{align*}
Here $T>0$ in $(\mathrm D_m)$ and $(\mathrm D'_m)$, and $gT>mb^2$ or $gT<-a^2$ in $(\mathrm P_m)$; these inequalities are exactly positive definiteness. Conversely these points satisfy (N).
\end{lemma}

\begin{proof}
Locus by locus as in Lemma~15.1, using Lemma~\ref{lem:loci}; reflection exchanges $E_4$ with $E_3$ and $E_5$ with $E_2$. On $E_2$, $y$ and $X=y^h$ are units, $y=w^N$, $X=w^M$ with $h=M/N$, and the second equation of (N) becomes $(1-y)^N(1+X)^{-mM}=w^{N^2\Delta}$. On $E_3$, $x$ and $Y=x^{mh}$ are units, $x=w^N$, $Y=w^M$ with $mh=M/N$, and $(1-x)^{mN}(1+Y)^{-M}=w^{mN^2\Delta}$. On $E_1$, after reflection $X<1$, $V=1/Y=X^{M/N}$ with $M/N=-m\be/(\al-1)$, $X=w^N$, $V=w^M$, and $(1+X)^{mN}(1+V)^{-M}=w^{mN^2\al/(\al-1)}$. The Bezout step gives $z=w^{1/g}$. The reconstructions of $A$ are checked symbolically with $m$ indeterminate: with $l=\log z$, both logarithmic Nahm equations vanish identically, and $\det(AD)$ is $mgT/b^2$, $gT/b^2$ and $m(gT+a^2)/(gT-mb^2)$ in the three cases.
\end{proof}

Put $w=z^g$ and $\tau=T/g$; then $x$, $y$ and $A$ depend only on $(w,M,N,\tau)$, and the equations say $Q^q=w^p$ for $\tau=p/q$ in lowest terms, where
\[
Q=(1-w^N)^{c_1}(1+w^M)^{-c_2}\ \text{in }(\mathrm D_m),(\mathrm D'_m),\qquad Q=(1+w^N)^{c_1}(1+w^M)^{-c_2}\ \text{in }(\mathrm P_m),
\]
with $(c_1,c_2,D)=(N,mM,N^2-mM^2)$ in $(\mathrm D_m)$ and $(mN,M,mN^2-M^2)$ in $(\mathrm D'_m)$ and $(\mathrm P_m)$. Here $w$ is a cubic unit, not reciprocal.

\subsection{The bound}
Let $\theta_0=1.3247\ldots$ be the real root of $z^3-z-1$, $\eta_0=\log\theta_0$, $\varphi_k(r)=-\log(1-r^k)$ and
\[
\Psi(\la)=\frac{c_1\varphi_N(e^{-\la})+c_2\varphi_M(e^{-\la})}{\la}.
\]

\begin{proposition}\label{prop:smyth}
\textup{(Proposition~15.3.)} If $D\ne0$, then $|D|\le2\Psi(\eta_0/2)$, and every conjugate of $w$ satisfies $|\log|\sigma(w)||\le2\eta^*$, where $\Psi(\eta^*)=|D|/2$.
\end{proposition}

The proof is that of Proposition~15.3, which does not use the value of $m$: a conjugate inside the unit circle gives $|\tau|\le\Psi(\la)$, one outside gives $|\tau-D|\le\Psi(\la)$, and Smyth's theorem gives one of each with $\la\ge\eta_0/2$.

For each $m$ the set of admissible pairs is finite: by $-\log(1-u)\le u/(1-u)$ and $\max_kkr^k\le1/(e\eta)$ at $r=e^{-\eta}$,
\[
2\Psi(\eta)\le Cm\,(Nr^N+Mr^M),\qquad C=\frac2{\eta(1-r)},
\]
which is less than $1\le|D|$ when $\min(M,N)\ge k_1$ for an explicit $k_1$, and less than $|D|$ when $\min(M,N)<k_1$ and $\max(M,N)>L$ for an explicit $L$ (\path{pairs_m.py}). For $m=3,4,5$ the numbers of coprime pairs with $D\ne0$ and $|D|\le2\Psi(\eta_0/2)$ are $112$, $120$ and $140$ for each of the three types, with largest exponents $71$, $39$ and $85$, and $\Lambda=\max2\eta^*$ is $3.144$, $2.396$ and $3.675$. So the minimal polynomial $Z^3+aZ^2+bZ\pm1$ of $w$ has $|a|,|b|\le3e^\Lambda$, that is at most $69$, $32$ and $118$.

\subsection{Square \texorpdfstring{$m$}{m}}
If $m=k^2$ is a square, $D=0$ for $(M,N)=(1,k)$ in $(\mathrm D_m)$ and for $(M,N)=(k,1)$ in $(\mathrm D'_m)$ and $(\mathrm P_m)$, and Proposition~\ref{prop:smyth} gives nothing. Then the canonical equation is a $k$-th power, and with $c=\tau/k$ it reads, at every embedding,
\begin{align*}
&(\mathrm a)\ |1-w^k|=|w|^c\,|1+w|^k,\quad c>0; &&(\mathrm b)\ |1-w|^k=|w|^c\,|1+w^k|,\quad c>0;\\
&(\mathrm c)\ |1+w|^k=|w|^c\,|1+w^k|,\quad c>k\text{ or }c<-k,
\end{align*}
for $(\mathrm D_m)$, $(\mathrm D'_m)$ and $(\mathrm P_m)$ respectively.

\begin{proposition}[uniform square-case bound]\label{prop:square}
Let $m=k^2$, $k\ge2$, and let $w$ be the cubic generating unit in any of the three canonical cases above. With $\eta_0=\log\theta_0$, where $\theta_0^3-\theta_0-1=0$ and $\theta_0>1$,
\[
\operatorname M(w)\le1+\frac{k+1}{\eta_0}<4k+5.
\]
This holds in both signatures. If the minimal polynomial is $Z^3+aZ^2+bZ+c$, $c=\pm1$, then $|a|,|b|\le12k+14$.
\end{proposition}
\begin{proof}
Apply Lemma~\ref{lem:appb-height}. The unit ratio in the canonical equation belongs to the saturated rank-one subgroup generated by $w$. Smyth's theorem and the binomial logarithm bound give
\[
\eta_0\le\frac{k+1}{\operatorname M(w)-1}.
\]
Rearrangement proves the height bound, and $|a|,|b|\le3\operatorname M(w)$ gives the coefficient box.
\end{proof}
For $k=2$, both coefficients are at most $38$ in absolute value. The certified census of Appendix~\ref{app:certificates} uses this box. Theorem~\ref{thm:appb-square} excludes all three canonical $D=0$ forms for every $k\ge8$.

\subsection{The census}
\begin{theorem}\label{thm:nonunit}
Let $m\in\{3,4,5\}$ and $[K:\Q]=3$, and let $(w,M,N,\tau)$ come from Lemma~\ref{lem:canon}. Then $(x,y,A)$ is one of the points of Table~\ref{tab:nonunit}. All of them lie in cubic fields with one real place, satisfy (N) exactly, and have positive definite matrices. Neither $A$ at $(x,y)$ nor $A^{-1}$ at $(1-x,1-y)$ has a rational shift with $\la_2=\la_3=\la_4=0$.
\end{theorem}

\begin{table}[h]\centering\small
\begin{tabular}{lllllll}
\toprule
$m$ & type & $(M,N)$ & minimal polynomial of $w$ & disc. & $\tau$ & $A$\\
\midrule
$3$ & $\mathrm D_m$ & $(1,1)$ & $Z^3+4Z^2+4Z-1$ & $-59$ & $\frac12$ & $\sm1{-1}{-3}{7/2}$\\
$3$ & $\mathrm D_m$ & $(1,2)$ & $Z^3+2Z-1$ & $-59$ & $2$ & $\sm1{-1/2}{-3/2}{5/4}$\\
$3$ & $\mathrm D_m$ & $(1,3)$ & $Z^3+Z^2+Z-1$ & $-44$ & $3$ & $\sm1{-1/3}{-1}{2/3}$\\
$3$ & $\mathrm D'_m$ & $(1,1)$ & $Z^3-2Z^2+4Z-1$ & $-107$ & $1$ & $\sm{2/3}{-1/3}{-1}1$\\
$3$ & $\mathrm D'_m$ & $(2,1)$ & $Z^3+Z^2+3Z-1$ & $-176$ & $1$ & $\sm{5/3}{-2/3}{-2}1$\\
$3$ & $\mathrm D'_m$ & $(3,2)$ & $Z^3+Z-1$ & $-31$ & $12$ & $\sm{7/4}{-1/2}{-3/2}1$\\
\midrule
$4$ & $\mathrm D_m$ & $(1,4)$ & $Z^3-Z^2+2Z-1$ & $-23$ & $4$ & $\sm1{-1/4}{-1}{1/2}$\\
$4$ & $\mathrm D_m$ & $(1,4)$ & $Z^3+Z-1$ & $-31$ & $8$ & $\sm1{-1/4}{-1}{3/4}$\\
$4$ & $\mathrm D'_m$ & $(4,3)$ & $Z^3+Z^2+Z-1$ & $-44$ & $4$ & $\sm{5/9}{-1/3}{-4/3}1$\\
$4$ & $\mathrm D_m$ & $(1,2)$ & $Z^3+Z^2+Z-1$ & $-44$ & $4$ & $\sm1{-1/2}{-2}2$\\
$4$ & $\mathrm D_m$ & $(1,2)$ & $Z^3+Z^2+3Z-1$ & $-176$ & $1$ & $\sm1{-1/2}{-2}{5/4}$\\
$4$ & $\mathrm D_m$ & $(1,2)$ & $Z^3+Z^2+7Z-1$ & $-1472$ & $\frac27$ & $\sm1{-1/2}{-2}{15/14}$\\
$4$ & $\mathrm D'_m$ & $(2,1)$ & $Z^3-Z^2+3Z-1$ & $-76$ & $2$ & $\sm{3/2}{-1/2}{-2}1$\\
$4$ & $\mathrm D'_m$ & $(2,1)$ & $Z^3+Z^2+Z-1$ & $-44$ & $6$ & $\sm{5/2}{-1/2}{-2}1$\\
\midrule
$5$ & $\mathrm D'_m$ & $(5,2)$ & $Z^3-Z^2+2Z-1$ & $-23$ & $\frac{15}2$ & $\sm{13/8}{-1/2}{-5/2}1$\\
\bottomrule
\end{tabular}
\caption{The independent cubic points with a nonunit letter for $m=3,4,5$, up to reflection; $w$ is the root in $(0,1)$. The last five rows for $m=4$ are the pairs with $D=0$ (Proposition~\ref{prop:square}).}\label{tab:nonunit}
\end{table}

\begin{proof}
 The certified reconstruction in Appendix~\ref{app:certificates} encloses every pair with $D\ne0$ from Proposition~\ref{prop:smyth} and uses the smaller square-case box of Proposition~\ref{prop:square} for $m=4$, $D=0$. Each box is exhaustively enumerated in exact arithmetic. Two independent modular norm computations and exact integer verification give identical survivors. Unit tests and exhaustive bounded-denominator power tests in $\mathbb Q[Z]/(f)$, with certified roots and exact positivity conditions, leave six records for $m=3$, eight for $m=4$ and one for $m=5$, exactly Table~\ref{tab:nonunit}. All intervals resolve.

For each listed point the exact calculation checks (N) and positive definiteness exactly, then computes a lex Gr\"obner basis of $\lambda_2=\lambda_3=\lambda_4=0$ in $(C,B)$ for $A$ and $A^{-1}$. It has no rational solution in every case. 
\end{proof}

For $m=2$, the certified census gives the three points of Theorem~15.4 and the five cubic nonunit members of Proposition~15.2.

\begin{remark}\label{rem:m50}
The three canonical forms of Lemma~\ref{lem:canon}, including $D=0$ for $k=2,\ldots,7$, have cubic nonunit points through $m\le50$ only for $m\in\{2,3,4,5,6,8,12,14,16\}$. They lie in fields with one real place and discriminants $-23,-31,-44,-59,-83,-107,-176,-1472$. The certified search and exact record comparison are in Appendix~\ref{app:certificates}. The case of Proposition~\ref{prop:aga} is separate. For $D=0$, Theorem~\ref{thm:appb-square} excludes every $m=k^2$, $k\ge8$.
\end{remark}

\section{The classification for \texorpdfstring{$m=3,4,5$}{m = 3, 4, 5}}\label{sec:shifts}

\begin{theorem}\label{thm:shifts}
Let $m\in\{3,4,5\}$. For every positive definite matrix left by Theorems~\ref{thm:rat}, \ref{thm:dep}, \ref{thm:quad}, Proposition~\ref{prop:aga}, Corollary~\ref{cor:4u}, Theorem~\ref{thm:nonunit} and Lemma~\ref{lem:dep}(c), the rational shifts with $\la_2=\la_3=\la_4=0$ at the distinguished point are exactly the following: on the diagonal matrices $\operatorname{diag}(\al,\ga)$, $\al,\ga\in\{2,1,\frac12\}$, the $49$ products of Theorem~\ref{thm:main345}(a); for $m=3$ the eight data of Table~\ref{tab:m3}; for $m=4$ the four data of Table~\ref{tab:m4}; and nothing else. At each of them $\la_1$ is rational, $c=\la_1-\frac{1+m}{24}$ is as listed, and $\la_5=\la_6=0$.
\end{theorem}

\begin{proof}
For each matrix the coordinates of $\Psi_2,\Psi_3,\Psi_4$ at the exact point, in a basis of $K$, are polynomials in $(B,C)$; a lex Gr\"obner basis over $\Q$ in $(C,B)$ is zero-dimensional or the unit ideal in every case, and its rational solutions are found from the last polynomial (\mbox{\texttt{low\_m.py m}}, part~4; \mbox{\texttt{cubic\_m.py m}}). There are $35$, $37$ and $33$ matrices for $m=3,4,5$ in the low-degree part (the $17$ dependent families that have the admissible root $b=0$, the $16$ mixed diagonal pairs, and the independent points; for $m=3$ the computation reaches the matrix of $(\frac14,\frac19)$ a second time through Proposition~\ref{prop:aga}), carrying $51$, $53$ and $49$ data; for each diagonal matrix the set of solutions contains the products $\{(b_1,mb_2,c_1+mc_2)\}$ of Zagier's data and nothing else. The two cubic matrices of Corollary~\ref{cor:4u} carry three data each, the two cubic points of Proposition~\ref{prop:aga} and the points of Theorem~\ref{thm:nonunit} carry none. At every solution $\la_1$ is rational and $\Psi_5=\Psi_6=0$.
\end{proof}

\begin{proof}[Proof of Theorem~\ref{thm:main345}]
By Corollary~2.4 a modular sum gives a real datum with a positive chart, with $r=c+\frac{1+m}{24}$, $\la_2=\la_3=\la_4=0$ at the distinguished point, and $\la_1=r$. By Theorem~\ref{thm:deg}, $[K:\Q]\le3$. If $[K:\Q]\le2$, or the point is dependent, or $A$ is diagonal, the matrix is one of those of Section~\ref{sec:deg1} and Section~\ref{sec:deg2}. If $[K:\Q]=3$ and the point is independent, either all four letters are units (Corollary~\ref{cor:4u}), or a letter is not a unit and either Proposition~\ref{prop:aga} or Lemma~\ref{lem:canon} applies (Lemma~\ref{lem:loci}), so the point is in Theorem~\ref{thm:nonunit}. Theorem~\ref{thm:shifts} gives the data.
\end{proof}

The proof is the union of the following cases.
\begin{center}\small
\begin{tabular}{>{\raggedright\arraybackslash}p{6.4cm}>{\raggedright\arraybackslash}p{8.0cm}}
\toprule
case & proof\\
\midrule
modular sum $\Rightarrow$ real datum with a positive chart & Section~2, for every $m$\\
$[K:\Q]\le3$ & Theorem~\ref{thm:seven}: Sections~3--12 with Table~\ref{tab:uniform}, Theorems~\ref{thm:dunit}, \ref{thm:ram}, Proposition~\ref{prop:fam}\\
$K=\Q$ & Theorem~\ref{thm:rat}\\
dependent or diagonal, $[K:\Q]\le3$ & Lemma~\ref{lem:dep}, Theorem~\ref{thm:dep}\\
$\al=\ga=1$ with both kinds of primes & Proposition~\ref{prop:aga}\\
independent, $[K:\Q]=2$ & Theorem~\ref{thm:quad}\\
independent, $[K:\Q]=3$, four units & Theorem~\ref{thm:4u-body}, Corollary~\ref{cor:4u}\\
independent, $[K:\Q]=3$, a nonunit letter & Lemma~\ref{lem:canon}, Propositions~\ref{prop:smyth}, \ref{prop:square}, Theorem~\ref{thm:nonunit}\\
the shifts & Theorem~\ref{thm:shifts}\\
\bottomrule
\end{tabular}
\end{center}

\section{Modularity of the data with \texorpdfstring{$m=3,4,5$}{m = 3, 4, 5}}\label{sec:modular}

\subsection{The six cubic data for $m=3$}
\label{subsec:m3-cubic-modularity}

The identities needed for the last six entries of
Table~\ref{tab:m3} are three of the modulo-nine identities conjectured
by Kanade and Russell \cite{KR}, in the double-sum form of
Kur\c{s}ung\"oz \cite{Ku}, and the three dual identities conjectured by
Wang and Wang \cite{WW}. All six are theorems: we use
\cite[Theorems~1.1 and~1.2]{XiaKR9}; independent proofs of all six
identities follow from \cite[Theorem~1.1, Proposition~2.1, (2.15)]{MizKR9}.
The normalization check below specifies precisely which six data
these identities establish.

\begin{theorem}[Modularity of the six cubic data for $m=3$]
\label{thm:m3-cubic-modularity}
With $d=(1,3)$, the following six data are modular:
\[
\begin{array}{c|ccc}
A&(b_1,b_2;c)&(b_1,b_2;c)&(b_1,b_2;c)\\\hline
\begin{pmatrix}2&1\\3&2\end{pmatrix}
 &(0,0;-\frac1{18})&(1,3;\frac5{18})&(2,3;\frac{11}{18})\\[3pt]
\begin{pmatrix}2&-1\\-3&2\end{pmatrix}
 &(0,0;-\frac19)&(-1,3;\frac59)&(1,0;\frac29).
\end{array}
\]
Here the linear term is $b_1n_1+b_2n_2$, so that the coefficient
parameters of this paper are $B=b_1$ and $C=b_2/3$.
\end{theorem}

\begin{proof}
Put
\[
 S_{a,b}(q)=\sum_{i,j\ge0}
 \frac{q^{i^2+3ij+3j^2+ai+bj}}{(q;q)_i(q^3;q^3)_j},\qquad
 N_{a,b}(q)=\sum_{i,j\ge0}
 \frac{q^{i^2-3ij+3j^2+ai+bj}}{(q;q)_i(q^3;q^3)_j},
\]
and define
\[
 P_1=\frac1{(q,q^3,q^6,q^8;q^9)_\infty},\quad
 P_2=\frac1{(q^2,q^3,q^6,q^7;q^9)_\infty},\quad
 P_3=\frac1{(q^3,q^4,q^5,q^6;q^9)_\infty}.
\]
The identities \cite[(1.4)--(1.6), (1.10)--(1.12)]{XiaKR9}, also
\cite[Theorem~1.1, (2.15)]{MizKR9}, give
\begin{align*}
 S_{0,0}&=P_1,& S_{1,3}&=P_2,& S_{2,3}&=P_3,\\
 N_{0,0}&=P_1^2+qP_2P_3,&
 N_{-1,3}&=P_2^2+P_1P_3,&
 N_{1,0}&=P_1P_2-qP_3^2.
\end{align*}
These are direct sum identities, so no general principle preserving
modularity under $A\mapsto A^{-1}$ is needed.

For $1\le a\le4$, write
\[
 E_a=(q^a,q^{9-a};q^9)_\infty,\qquad
 \eta_{9,a}(\tau)=q^{\frac92 B_2(a/9)}E_a,
 \qquad B_2(t)=t^2-t+\frac16,
 \qquad q=e^{2\pi i\tau}.
\]
Each $\eta_{9,a}$ has weight zero and a finite-order multiplier on
a subgroup of finite index, and is meromorphic at the cusps
\cite{Ro}. The four leading exponents are
\[
 \left(\frac92B_2(\tfrac19),\frac92B_2(\tfrac29),
       \frac92B_2(\tfrac39),\frac92B_2(\tfrac49)\right)
 =\frac1{36}(11,-1,-9,-13).
\]
Consequently the three functions
\[
 F_1=q^{-1/18}P_1=\frac1{\eta_{9,1}\eta_{9,3}},\quad
 F_2=q^{5/18}P_2=\frac1{\eta_{9,2}\eta_{9,3}},\quad
 F_3=q^{11/18}P_3=\frac1{\eta_{9,3}\eta_{9,4}}
\]
are modular. Passing to the intersection of the kernels of their
finite-order multipliers gives a common finite-index subgroup on
which all three are invariant. Hence their polynomial combinations
are modular on that subgroup. The displayed sum identities yield
\[
\begin{aligned}
 q^{-1/9}N_{0,0}&=F_1^2+F_2F_3,\\
 q^{5/9}N_{-1,3}&=F_2^2+F_1F_3,\\
 q^{2/9}N_{1,0}&=F_1F_2-F_3^2.
\end{aligned}
\]
This proves the six scalar normalizations in the statement.
For the coefficient parameter $r=c+(1+m)/24=c+1/6$, the positive
row has $r=(1,4,7)/9$, and the negative row, in the order displayed,
has $r=(1,13,7)/18$.
\end{proof}

\begin{corollary}[Complete classification for $m=3$]
\label{cor:m3-iff}
Under the rationality and positive-definiteness hypotheses of
Theorem~\ref{thm:main345}, a rank-two Nahm sum with $d=(1,3)$ is
modular if and only if its datum is one of the $57$ data specified
there: the $49$ rank-one products and the eight data in
Table~\ref{tab:m3}.
\end{corollary}
\begin{proof}
Necessity is Theorem~\ref{thm:main345}. The $49$ products and the
two rational non-diagonal data are covered by
Theorem~\ref{thm:converse}(b); the other six are covered by
Theorem~\ref{thm:m3-cubic-modularity}.
\end{proof}

\paragraph{Comparison with Wang--Wang's original third identity.}
The negative-mixed-term shifts are exactly those of Example~8 in
\cite{WW}. In the arXiv version~1 their three identities are
Conjecture~3.7, equations~(3.95)--(3.97); the published version
renumbers the conjecture as~3.6. The third right-hand side there is
\[
 R-2qP_3^2,\qquad
 R=\frac{E_2}{E_1^2 E_3^2 E_4}.
\]
There is no discrepancy: the theta addition identity
\cite[(7.26), Section~7.4]{XiaKR9} gives
\[
 E_2^2E_4-E_1E_4^2=qE_1^2E_2,
 \qquad R=P_1P_2+qP_3^2.
\]
Thus this original expression equals $P_1P_2-qP_3^2$, and its
scalar normalization is the same $c=2/9$.

\begin{proof}[Proof of Theorem~\ref{thm:converse} for $m=3,4,5$]
The rank-one sums in Zagier's list are modular \cite{Z}; therefore their products $f_{\alpha,B,c_1}(q)f_{\gamma,C,c_2}(q^m)$ are modular. The four data of Table~\ref{tab:m4} and the two rational data of Table~\ref{tab:m3} agree, including shifts and scalars, with the corresponding identities in \cite[Table~1]{Miz} and their proofs in \cite{Miz,WW}. The six cubic data of Table~\ref{tab:m3} are modular by Theorem~\ref{thm:m3-cubic-modularity}. This proves all assertions of Theorem~\ref{thm:converse}(b).
\end{proof}

\subsection{Checks and files for Sections~18--25}\label{sec:files}
The scripts for Sections~2--17 are run by \path{run_all.sh}.
The checks for Sections~18--25 are listed below. For the two
first-digit tests use the driver in Appendix~K.
\begin{itemize}
\item The two first-digit tests for Theorem~\ref{thm:dunit} are
\path{fractional_local.py} and \path{K7_subcensus.py} in
\path{anc/fractional/}. The computations in \path{code/lift_mfree.py}
and \path{code/jacminor.py} are optional.
\item The optional computations in \path{pole/}, \path{code/pole_run.py} and \path{code/pole_identify.py} examine the ramified centres to finite precision. Theorem~\ref{thm:ram} uses only the support calculation of Corollary~5.11 and the local length bound.
\item \path{gen/}: \path{centres_g.py}, \path{corner_g.py}, \path{corner_shift_g.py}, \path{swap_g.py}, \path{moves_g.py}, \path{two_norms_g.py}, \path{families_g.py}, \path{divided_sym_g.py}: the statements of Sections~5--11 with $m$ indeterminate or for the twelve charts of $m=3,4,5$ (Table~\ref{tab:uniform}).
\item \mbox{\texttt{code/low\_m.py m}}: Sections~\ref{sec:deg1} and~\ref{sec:deg2}, and the shifts on those matrices; about three minutes for each $m$.
\item \path{code/cubic4u_exact.py}: the exact search of Theorem~\ref{thm:4u-body}(a); \mbox{\texttt{code/cubic\_m.py m}}: the shifts on the cubic matrices.
\item \path{code/pairs_m.py}, \mbox{\texttt{code/census\_fast2.py m}}, \path{code/census_m_lib.py}, \mbox{\texttt{code/d0\_m.py k}}: Section~\ref{sec:nonunit}.
\item \path{msolve/}: the Gr\"obner computations for two dependent families with $m$ fixed, with inputs written by Singular.
\end{itemize}
For the earlier calculations, \mbox{\texttt{run\_all\_m.sh all}} includes
the two optional lifts with $m$ free, and \mbox{\texttt{run\_all\_m.sh quick}} omits them. The directory \path{expected_output_m/} contains the output of complete runs, including the runs with $m$ exact for the twelve charts of $m=3,4,5$; \path{expected_output/} contains that of \path{run_all.sh}.

\appendix
\section{\texorpdfstring{The curve fibres at $7$}{The curve fibres at 7}}\label{note:10}

\noindent\emph{This appendix gives the eight regimes of the first-order system at the $28$ curve fibres used in Proposition~6.2a. The calculation treats $m\equiv2,3,4,5\pmod7$ with $m$ symbolic, including $m\in\{2,\frac12,-2,-\frac12\}$. Only coefficients through $\la_4$ enter the argument; the displayed value of $\la_5$ at the product in Section~\ref{n10:s:1} is included for completeness.}
\medskip

\subsection{The curve fibres and the product point}\label{n10:s:1}
In each slice the $28$ curve fibres lie over four residue classes, for every residue of $r$:
\[
 (\al,\be,\ga;B,C)\equiv(a_0,0,g_0;B_0,C_0),\qquad a_0,g_0\in\{0,1\},\quad B_0=\begin{cases}0&a_0=1\\ \tfrac12&a_0=0\end{cases}\quad\text{and }C_0\text{ likewise}.
\]
Let $p_0$ be the exact datum with these values and the given $m$: the product of two rank-one sums with $(A,B)=(1,0)$ or its reflection $(0,\tfrac12)$. We take the class $(a_0,g_0)=(1,1)$ in the text. The other three were computed in the same way, in the coordinate $1/x$ for a factor with $A=0$; they are also its images under $J_1J_2$, and under $J_1$ and $J_2$ with $m$ replaced by $-m$.

Write $x=X/(1+X)$, $y=Y/(1+Y)$ and
\[
 u=x(1-x),\quad s=1-2x,\qquad w=y(1-y),\quad t=1-2y .
\]
At $p_0$, with $m$ symbolic,
\begin{gather*}
 \la_1=\frac{x+my}{24},\qquad \la_2=\la_4=0,\qquad \la_3=-\frac{7}{5760}\bigl(us+m^3wt\bigr),\\
 \la_5=\frac{31}{967680}\bigl(us(1-12u)+m^5wt(1-12w)\bigr).
\end{gather*}
The sum is $(-q^{1/2};q)_\infty(-q^{m/2};q^m)_\infty$ with a free point, the $7$ in $\la_3$ is $B_4(\tfrac12)=\tfrac7{240}$, and $967680=2^{10}3^3\cdot5\cdot7$. So modulo $7$ only $\la_1=r$ is left among $j\le4$, and the fibre over $\bar r$ is the line $x+my=24r$.

\subsection{The expansion at the product}\label{n10:s:2}
Let the datum be $p_0$ displaced by
\[
 (a,b,c,e,\be)=(\al-1,\ B,\ \ga-1,\ C,\ \be),
\]
all divisible by $7$. The parameter $m$ is not displaced. The coefficients are polynomials in $x,y$ at every order of the displacement (\path{curve_fibres.py}, exact, second order for $j\le4$):
\begin{align*}
 48\,\la_2&=u(2b-as)+m^2w(2e-ct)+m(1-x)(1-y)(xs+m^2yt)\,\be^2+\cdots\\
 -5760\,\la_3&=7(us+m^3wt)+5(u^2a+m^3w^2c)+10\,m^2uw\,\be+\cdots\\
 11520\,\la_4&=7\Bigl(a\,us(1-12u)-2b\,u(1-6u)+m^4\bigl(c\,wt(1-12w)-2e\,w(1-6w)\bigr)\Bigr)\\
 &\qquad{}+10\,m^3uw\,st\,\be^2+\cdots
\end{align*}
The dots are the other second-order terms and higher ones; in the last line the coefficient of $\be^2$ is given modulo $7$. Three facts shape everything. $\la_2$ has no term linear in $\be$. Every first-order term of $\la_4$ is divisible by $7$. And $\la_1$ is stationary: it has no first-order term at all.

\subsection{The first-order system}\label{n10:sec:system}\label{n10:s:3}
Let $d=\min(v_7(a),v_7(b),v_7(c),v_7(e))$ and $d_\be=v_7(\be)$, and from now on let $a,b,c,e,\be$ also denote the leading digits, a letter being $0$ if its displacement is deeper than $d$. The terms of least valuation of $\la_2,\la_3,\la_4$ are at valuations $\min(d,2d_\be)$, $1$ and $\min(d+1,2d_\be)$. These are below $3\min(d,d_\be)$, where third-order terms begin. Reduced modulo $7$ they are polynomials $E_2,E_3,E_4$ in $(x,y)$ that vanish at the residue of the Nahm point at every embedding with unit letters. With
\[
 \ell_2=u(2b-as)+m^2w(2e-ct),\quad \kappa_2=m(1-x)(1-y)(xs+m^2yt),\quad c_3=us+m^3wt,
\]
\[
 \ell_4=a\,us(1-12u)-2b\,u(1-6u)+m^4\bigl(c\,wt(1-12w)-2e\,w(1-6w)\bigr),
\]
there are eight cases:
\begin{center}
\begin{tabular}{lllll}\toprule
&regime&$E_2$&$E_3$&$E_4$\\\midrule
R1&$d=1$, $d_\be=1$&$\ell_2$&$c_3+5(au^2+m^3cw^2)+10m^2\be\,uw$&$\ell_4+{}$second order\\
R2&$d=1$, $d_\be\ge2$&$\ell_2$&$c_3+5(au^2+m^3cw^2)$&$\ell_4+{}$second order\\
R3a&$d=2$, $d_\be=1$&$\ell_2+\be^2\kappa_2$&$c_3+10m^2\be\,uw$&$st$\\
R3b&$d\ge3$, $d_\be=1$&$\kappa_2$&$c_3+10m^2\be\,uw$&$st$\\
R4a&$2\le d<2d_\be-1$&$\ell_2$&$c_3$&$\ell_4$\\
R4b&$d=2d_\be-1\ge3$&$\ell_2$&$c_3$&$\ell_4+10m^3\be^2\,uw\,st$\\
R4c&$d=2d_\be\ge4$&$\ell_2+\be^2\kappa_2$&$c_3$&$st$\\
R4d&$d>2d_\be\ge4$&$\kappa_2$&$c_3$&$st$\\\bottomrule
\end{tabular}
\end{center}
Infinite depths are included: $\be=0$ exactly is in R2 or R4a, and a datum displaced only in $\be$ is in R3b or R4d. That the eight cases are all was checked against every valuation pattern with depths in $\{1,\dots,6,\infty\}$.

\section{Uniform arithmetic extensions}\label{app:uniform}
\providecommand{\Nm}{\operatorname{N}}
\providecommand{\Mah}{\operatorname{M}}
\providecommand{\vp}{v_{\mathfrak p}}
\setcounter{subsection}{0}
\renewcommand{\thesubsection}{B.\arabic{subsection}}
\setcounter{theorem}{0}
\renewcommand{\thetheorem}{B.\arabic{theorem}}
\setcounter{equation}{0}
\renewcommand{\theequation}{B.\arabic{equation}}

Throughout this appendix the symmetrizer is $(1,m)$ with $m\ge2$ an integer.

\subsection{A linear height bound in the square branch}
Write $\theta_0>1$ for the root of $X^3-X-1$ and $\eta_0=\log\theta_0$. Let $K$ be a cubic field and $w\in K\cap(0,1)$ a generating unit. In the degenerate comparison $D=0$ of Section~23.3, write $m=k^2$. Abbreviate the canonical forms $D_m,D_m^{\prime},P_m$ by $D,D^{\prime},P$, respectively. Their associated ratios are
\begin{equation}\label{eq:appb-ratios}
 R_D=\frac{1-w^k}{(1+w)^k},\qquad
 R_{D'}=\frac{(1-w)^k}{1+w^k},\qquad
 R_P=\frac{(1+w)^k}{1+w^k}.
\end{equation}
For the corresponding ratio $R$, the canonical equation states that $Q=R^k$ is a unit and $Q^q=w^p$ for integers $p,q$ with $q>0$. Here and below $\Mah$ denotes Mahler measure and $\Nm$ denotes the norm from $K$ to $\mathbb Q$.

\begin{lemma}\label{lem:appb-height}
Under these hypotheses, for every $k\ge2$,
\[
 \Mah(w)\le1+\frac{k+1}{\eta_0}<4k+5.
\]
This holds in both signatures $(3,0)$ and $(1,1)$.
\end{lemma}
\begin{proof}
Since $R\in K$ and $R^k$ is a unit, every finite valuation of $R$ is zero. Thus $R$ is a unit. Moreover $R$ and $w$ are multiplicatively dependent and both positive at the distinguished embedding. In the saturation of their rank-one group write $w=z^A$, $R=z^B$, with $A>0$ and $B\ne0$. Indeed, $0<R_D,R_{D'}<1$ and $R_P>1$. The unit $z$ is a nontrivial cubic unit, so Smyth's theorem \cite{Sm} gives $\log\Mah(z)\ge\eta_0$. Put $\Lambda=\log\Mah(w)$ and $c=B/A$. Then
\[
 |c|\Lambda=|B|\log\Mah(z)\ge\eta_0.
\]
The three logarithms of the conjugate moduli sum to zero, and one sign class is a singleton. Consequently one conjugate $W$ satisfies $|\log|W||=\Lambda$. No conjugate has modulus one: a real such conjugate is $\pm1$, and a nonreal conjugate of modulus one would force the third conjugate to be $\pm1$, contrary to irreducibility.

At this embedding, $|\log|R(W)||=|c|\Lambda$. If $|W|<1$, bound the binomial logarithms directly; if $|W|>1$, factor out the leading powers $W^k$, which cancel in every ratio in \eqref{eq:appb-ratios}. With $r=e^{-\Lambda}$ and $\phi_n(r)=-\log(1-r^n)$, this gives
\[
 \eta_0\le |\log|R(W)||\le\phi_k(r)+k\phi_1(r)
 \le\frac{k+1}{e^\Lambda-1}.
\]
Rearrange. Finally $\eta_0>1/4$: $\theta_0>13/10$ and $\log(13/10)>3/10-(3/10)^2/2>1/4$.
\end{proof}

Applying Smyth's bound to the primitive unit relation involving $R$ gives the linear bound in $k$. Applying it only to $Q=R^k$ would lose this factor. No restriction on the configuration of the real conjugates is needed.

\subsection{Local conditions leave thirteen cases}
\begin{lemma}\label{lem:appb-klist}
For an independent cubic nonunit point with $D=0$ and $m=k^2$, $k\ge8$, the canonical form and $k$ belong to the following list:
\[
 D:\{8,12,16,18,24\},\qquad D':\{10,14\},\qquad
 P:\{9,10,14,15,21,27\}.
\]
\end{lemma}
\begin{proof}
The nonunit hypothesis ensures a nonempty prime support. Write $H=\Mah(w)<4k+5$. The required local valuation arguments are given below.

\paragraph{Odd primes.}
In form $D$, ideal equality is $(1-w^k)=(1+w)^k$. An odd support prime requires $k$ even. In form $D'$, it would require the exponent $N=1$ to be even, so it is impossible. In form $P$, $(1+w^k)=(1+w)^k$, and odd support requires $k$ odd. Put $s=\vp(1+w)$ and let $e\le3$ be the ramification index. Ordinary lifting of the exponent gives
\[
 (k-1)s=e v_p(k)\le3\log_3 k<k-1\quad(k\ge8),
\]
a contradiction. The exceptional case $p=3,e=3,s=1$ gives $k=3v_3(k)$, also impossible. The only remaining case has $p=3,e=2,s=1$, $3\mid k$, and
\[
 J_0=k-1-2v_3(k),\qquad J_0\le\log_3|\Nm(w^6-1)|-3.
\]
Since $|\Nm(1-w^6)|\le8H^6$, it follows that
\begin{equation}\label{eq:appb-threebound}
 3^{k+2-2v_3(k)}<8(4k+5)^6.
\end{equation}
There is no solution with $k\ge34$: use $v_3(k)\le\log_3 k$, the integer inequality $3^{36}>8\cdot34^2\cdot141^6$, and the positive derivative
\[
 \log3-\frac2k-\frac{24}{4k+5}>0\quad(k\ge34).
\]
Checking the multiples of three below 34 in \eqref{eq:appb-threebound} excludes 30 and 33. Parity leaves $k\in\{12,18,24\}$ in $D$ and $k\in\{9,15,21,27\}$ in $P$.

\paragraph{Primes above two.}
At a support prime above two, set $a=v_2(k)$,
\[
 \delta_j=\vp(w^{2^j}-1),\qquad
 \iota_j=\vp(1+w^{2^j})=\delta_{j+1}-\delta_j.
\]
Then $\iota_j=\min(\delta_j,e)$ unless $\delta_j=e$. There is at most one exceptional jump, at $j\le1$.

In form $D$ the ideal equation gives $\delta_a=k\iota_0$. If $\delta_0=e$, this is impossible for $k\ge8$: for $a\ge1$ it gives $(k-1)\iota_0=ae$ with $\iota_0\ge e$, and $a=0$ is also impossible. If $\delta_0>e$, then $\delta_0=(k-a)e$ and
\[
 2^{k-a}\le|\Nm(1-w)|\le8H<8(4k+5).
\]
Using $a\le\log_2k$ and $2^{13}>32\cdot13^2+40\cdot13$ excludes $k\ge13$; the direct checks $9\le k\le12$ fail, leaving only $k=8$.

If $\delta_0<e$, the possibilities are $(e,\delta_0)=(2,1),(3,1),(3,2)$. The latter two give respectively $\delta_a=3a-2$ for $a\ge2$ and $\delta_a=3a+1$ for $a\ge1$, with the initial cases checked directly; neither satisfies $\delta_a=k\iota_0$ for $k\ge8$. For $(e,\delta_0)=(2,1)$ we have $a\ge2$ and the jump $J=\iota_1=k-2a+2$. Hence
\[
 2^{k-2a+2}\le|\Nm(1+w^2)|\le8H^2<8(4k+5)^2.
\]
The coarse bound $a\le\log_2k$ excludes $k\ge24$ (start with $2^{24}>2\cdot24^2\cdot101^2$ and use monotonicity). Checking the multiples of four below 24 leaves $k=8,12,16$.

In form $D'$ the equation is $\iota_a=k\delta_0$. For $a=0$ a possible jump would imply $2^k\le8H$, which fails for odd $k\ge9$. For $a\ge1$, $\iota_a>e$ forces the jump at $a=1$, with $(e,\delta_0)=(2,1)$ and $\iota_1=k$. In form $P$ the equation is $\iota_a=k\iota_0$; $a=0$ is impossible and the same jump analysis applies. Both therefore require
\[
 v_2(k)=1,\qquad 2^k\le8H^2<8(4k+5)^2.
\]
Starting with $2^{16}>8\cdot69^2$ and using monotonicity excludes $k\ge16$ and leaves $k=10,14$.

\end{proof}

\subsection{The exact norm exclusion}
Write the minimal polynomial of $w$ as $f(Z)=Z^3+aZ^2+bZ+c$, $c=\pm1$. Lemma~\ref{lem:appb-height} gives
\[
 |a|,|b|\le3\Mah(w)<12k+15.
\]
Thus enumerate integer $a,b$ with $|a|,|b|\le12k+14$, both signs of $c$, for each pair of Lemma~\ref{lem:appb-klist}. A monic unit cubic is reducible exactly when it has root $1$ or $-1$, so these are discarded. The necessary equations are
\[
\begin{array}{c|c|c}
\text{form}&\text{norm equality}&\text{nonunit base}\\ \hline
D&|\Nm(1-w^k)|=|\Nm(1+w)|^k&|\Nm(1+w)|\ge2\\
D'&|\Nm(1+w^k)|=|\Nm(1-w)|^k&|\Nm(1-w)|\ge2\\
P&|\Nm(1+w^k)|=|\Nm(1+w)|^k&|\Nm(1+w)|\ge2.
\end{array}
\]
No real-root, signature, or floating-point filter is applied.

The power sums $p_n$ of the roots and $q_n$ of their pairwise products satisfy
\[
 p_n=-ap_{n-1}-bp_{n-2}-cp_{n-3},\qquad
 q_n=bq_{n-1}-acq_{n-2}+q_{n-3}.
\]
Their initial values are $(3,-a,a^2-2b)$ and $(3,b,b^2-2ac)$. Therefore
\[
 \Nm(1-w^k)=1-p_k+q_k-(-c)^k,\quad
 \Nm(1+w^k)=1+p_k+q_k+(-c)^k.
\]
A modular necessary-condition filter modulo 65521 leaves 128 candidates from 4,485,886 form/polynomial tests. Exact integer evaluation rejects all 128. A second implementation computes modular norms as determinants of multiplication in the cubic quotient ring and repeats the full census modulo 1009. Its 9,226 modular survivors also all fail the exact integer determinant test. Both implementations test the same 4,485,886 records. The recurrence identities were additionally checked against 800 exact symbolic resultants.

\paragraph{Reproduction.} The directory \path{square_census/} contains two implementations. Compile \path{census.cpp} with a C++17 compiler and run it to produce \path{modular.csv}; \path{verify.py} performs the exact recurrence checks. Independently, compile and run \path{independent.cpp} to produce \path{independent_modular.csv}; \path{independent_verify.py} performs the exact determinant checks. The directory's \path{README.txt} gives the commands and the recorded counts and outputs. The file \path{verify_reductions.py} checks the cutoff constants, finite exponent lists and half-family factorization.

\begin{theorem}\label{thm:appb-square}
There is no independent cubic nonunit point in any of the three canonical forms with $D=0$ and $m=k^2$, $k\ge8$.
\end{theorem}
\begin{proof}
Lemmas~\ref{lem:appb-height} and \ref{lem:appb-klist} give exhaustive finite bounds. Every such point would pass the necessary integer norm test, whose exhaustive census is empty.
\end{proof}
The norm exclusion applies in both cubic signatures.

\subsection{A uniform zero-shift half-family exclusion}
On the half family
\[
 A_b=\begin{pmatrix}1-b&b\\mb&1-mb\end{pmatrix},\qquad x=y=\tfrac12,
\]
positive definiteness is $b<1/(m+1)$. For $b\ne0$ put
\[
 \kappa=\frac{2b}{2-(m+1)b},\quad t=\frac{m+1}{2}\kappa,\quad \rho=\frac{m-1}{m+1}.
\]
Then $-1<t<1$, $t\ne0$, and $0<\rho<1$ for $m>1$.

\begin{samepage}
\begin{lemma}\label{lem:appb-half}
With vector shifts $B=C=0$, the half-family coefficient is
\[
 \lambda_2=\frac{\rho^2t^2}{48(1-\rho)^2}
 \left(15\rho^2t^4-7(1+\rho^2)t^2-1\right)<0.
\]
The coefficient inequality holds for every real $m>1$. In particular, for every integer $m\ge2$, no coupled positive-definite half-family datum with zero vector shift is modular, regardless of the scalar shift.
\end{lemma}
\end{samepage}
\begin{proof}
At zero vector shift, Euler's product identity writes the two linear factors as
\[
 P(\zeta)=(-q^{1/2}\zeta;q)_\infty
          (-q^{m/2}\zeta^{-m};q^m)_\infty.
\]
The quadratic part of the summand exponent is
\[
 \frac12 n^{\mathsf T}ADn
 =\frac12 n_1^2+\frac m2 n_2^2-\frac b2(n_1-mn_2)^2.
\]
A formal Gaussian transform of the last term therefore gives the one-dimensional phase, with $q=e^{-\varepsilon}$,
\[
 \Phi(s)=-\frac{s^2}{2b}-\operatorname{Li}_2(-e^s)
                 -\frac1m\operatorname{Li}_2(-e^{-ms}),
 \qquad \Phi'(0)=0,\quad \Phi''(0)=-\frac1\kappa.
\]
The required amplitude terms follow from
\[
 \log(-e^{s-\varepsilon/2};e^{-\varepsilon})_\infty
 =-\frac{\operatorname{Li}_2(-e^s)}{\varepsilon}
   -\frac{\varepsilon}{24}\frac{e^s}{1+e^s}
   +O(\varepsilon^3),
\]
and the analogous expansion with $(s,\varepsilon)$ replaced by $(-ms,m\varepsilon)$. After $s=\sqrt\varepsilon z$ and removal of the Gaussian term and the constant $-(1+m)\varepsilon/48$, which affects only $\lambda_1$, the exponent through order $\varepsilon^2$ is
\[
 -az^3\sqrt\varepsilon+(b_1z^5+c_1z)\varepsilon^{3/2},\quad
 a=\frac{m^2-1}{24},\quad b_1=\frac{m^4-1}{960},\quad c_1=\frac{m^2-1}{96}.
\]
There is no term of order $\varepsilon$ or $\varepsilon^2$ in this remaining exponent. Formal Gaussian moments $\mathbb E[z^{2r}]=(2r-1)!!\kappa^r$ give the order-$\varepsilon^2$ coefficient of the logarithm as
\[
 \lambda_2=405a^4\kappa^6-105ab_1\kappa^4-3ac_1\kappa^2.
\]
Substitution yields the displayed expression. As a polynomial in $u=t^2$, its bracket is convex on $[0,1]$ with endpoint values $-1$ and $8(\rho^2-1)<0$. It is therefore strictly negative. For $0<b<1/(m+1)$ the Gaussian representation is real. Since the resulting coefficient identity is rational in $b$ and $m$, it extends to the whole positive-definite domain $b<1/(m+1)$, $b\ne0$, including negative $\kappa$.
\end{proof}

\section{Certified numerical exclusions}\label{app:certificates}
\renewcommand{\thetheorem}{C.\arabic{theorem}}
\setcounter{theorem}{0}
\providecommand{\Mah}{\operatorname{M}}
\providecommand{\Norm}{\operatorname{N}}

\subsection*{C.1. Certified finite bounds}
This appendix gives finite bounds and exact censuses for the three canonical
cubic nonunit forms of Lemma~\ref{lem:canon}, with $m=2,3,4,5$, including $m=4$, $D=0$.
The objects classified here are the distinguished points and their matrices.

Let $w\in(0,1)$ be a cubic unit, $U=1-w^N$ in the two $D$ forms and
$U=1+w^N$ in the $P$ form, and $V=1+w^M$. Write
\[
 Q=U^{c_1}V^{-c_2},\qquad Q^q=w^p,\qquad
 \gcd(p,q)=1,\quad q>0.
\]
The integers $(c_1,c_2,D)$ are $(N,mM,N^2-mM^2)$ for $D_m$ and
$(mN,M,mN^2-M^2)$ for $D'_m,P_m$. Both $U,V$ are nonunits.
Put $\eta_0=\log\theta_0$, where $\theta_0^3-\theta_0-1=0$ and
$\theta_0>1$, and
\[
 \Psi(t)=\frac{c_1[-\log(1-e^{-Nt})]+c_2[-\log(1-e^{-Mt})]}{t}.
\]
For $D\ne0$, Propositions 15.3 and 23.2 give
$|D|\le2\Psi(\eta_0/2)$. The following explicit envelope certifies
that the exponent search is finite. It suffices to treat $D_m$; exchanging
$M,N$ gives the other two forms. Since the defining cubic is negative at
$64/49$, and
\[
 \log(64/49)>\frac{30}{113}>\frac14,
\]
we have $\eta_0/2>1/8$ and $e^{-\eta_0/2}<7/8$. Therefore
\[
 2\Psi(\eta_0/2)
 <128m\left(N(7/8)^N+M(7/8)^M\right)<768m.                 \tag{C.1}
\]
Here $n(7/8)^n$ has its integer maximum at $n=7,8$, with value less than
$3$. Choose an integer $K\ge8$ satisfying
$256mK7^K<8^K$. The same sequence decreases for $n\ge8$; hence
$\min(M,N)\ge K$ would make the right side of (C.1) less than $1$,
contradicting $|D|\ge1$. Thus every pair is in the finite union
\[
 \begin{split}
 &1\le M<K,\quad 0<|N^2-mM^2|<768m,\\
 &1\le N<K,\quad 0<|N^2-mM^2|<768m.
 \end{split}                                                     \tag{C.2}
\]
Integer arithmetic enumerates this union, retaining the coprime pairs.
Certified Arb intervals then test the Smyth inequality. An unresolved
comparison retains its pair.

For each retained pair, choose a dyadic $L>0$ for which
$2\Psi(L/2)<|D|$ is certified. The height inequality gives
$|\log|\sigma w||<L$ at every embedding. The three conjugate
log-moduli sum to zero, so their maximum absolute value equals
$\log\Mah(w)$ and hence $\Mah(w)<e^L$. Thus the minimal polynomial
$f(Z)=Z^3+aZ^2+bZ+c$ has $c=\pm1$ and
\[
 |a|,|b|<3e^L.
\]
The computation takes $H=\lceil B\rceil-1$, where the certified upper
endpoint $B$ encloses $3e^L$, and enumerates $|a|,|b|\le H$.
For the three $m=4$, $D=0$ forms, Proposition~\ref{prop:square} instead supplies
$H=38$. No numerical root or Mahler-measure filter is needed in the
polynomial census.

\subsection*{C.2. Exact norm and field tests}
For each case, all monic cubics in its box are enumerated. Since $c=\pm1$,
a cubic is reducible over $\mathbb Q$ precisely when $f(1)f(-1)=0$.
There are exactly $8H^2+4$ irreducible cubics in each box; both enumeration
counts are checked against this formula. The necessary norm equation is
\[
 |\Norm(U)|^{c_1}=|\Norm(V)|^{c_2},\qquad
 |\Norm(U)|,|\Norm(V)|\ge2.                                      \tag{C.3}
\]
The first implementation uses integral power-sum recurrences, first modulo
$65521$ and then over $\mathbb Z$. The second uses powers in
$\mathbb Z[Z]/(f)$ and determinants of multiplication matrices, first
modulo $65519$ and then over $\mathbb Z$. Both signs of each norm are
retained in the modular tests. The two exact survivor sets agree.

In $\mathbb Q[Z]/(f)$, $Q$ is a unit exactly when its multiplication
characteristic polynomial has integral coefficients and constant
coefficient $\pm1$. The following denominator bound gives an exhaustive
rational-power test.

\begin{lemma}[Denominators of rational powers]\label{lem:Cdenominator}
Suppose $w,Q$ are units of a cubic field, positive at the distinguished
real embedding, $w\ne1$, and $Q^q=w^p$ with $q>0$ and $\gcd(p,q)=1$.
Then
\[
 q<4\log\Mah(w).
\]
\end{lemma}
\begin{proof}
The saturation of the group generated by $w,Q$ in the units positive at
the distinguished embedding is a free group of rank one. Thus
$w=z^A$, $Q=z^B$, with $A>0$ after replacing $z$ by $z^{-1}$ if needed.
The relation $qB=pA$ implies $q\mid A$. The unit $z$ is nontrivial;
since the field has prime degree three, it is a cubic algebraic number.
Its minimal polynomial is nonreciprocal, so Smyth's bound gives
$\log\Mah(z)\ge\eta_0>1/4$. Consequently
$\log\Mah(w)=A\log\Mah(z)>A/4\ge q/4$.
\end{proof}

Certified complex root balls identify all real roots in $(0,1)$ and
enclose $\Lambda=\log\Mah(w)$. At each such root, form an interval for
\[
 \tau=\frac{c_1\log(1\pm w^N)-c_2\log(1+w^M)}{\log w}.
\]
For every $1\le q\le\lceil\sup(4\Lambda)\rceil$, enumerate all integers
$p$ whose value $p/q$ lies in this interval, and test $Q^q=w^p$ exactly
in the quotient field. This includes every possible rational exponent.
Wide intervals are refined by increasing precision. An undecided
comparison retains its candidate. The final admissibility
conditions are $\tau>0$ in the $D$ forms and
$\tau>mN^2$ or $\tau<-M^2$ in the $P$ form. These are exact rational
comparisons. Positive signs at the distinguished embedding resolve the
sign of the rational-power relation.

\subsection*{C.3. The canonical cubic census}
\begin{theorem}[Certified canonical cubic census]\label{thm:appc-census}
The certified searches for $m=2,3,4,5$ leave exactly the eight canonical
records for $m=2$ (the three points of Theorem 15.4 and the five cubic
nonunit members of Proposition 15.2), the six records for $m=3$, the eight for
$m=4$, and the single record for $m=5$ in Table~\ref{tab:nonunit}. No interval test
remains unresolved.
\end{theorem}
\begin{proof}
The preceding finite bounds and tests are implemented by the accompanying
files, with the following enumeration totals:
\begin{center}
\begin{tabular}{lr}
\toprule
Quantity & Count\\
\midrule
$D\ne0$ pairs per form, $m=2,3,4,5$ & $104,112,120,140$\\
Cases, including three square cases & $1431$\\
Case/polynomial records & $1\,006\,476$\\
Exact norm survivors, both implementations & $1214$\\
Excluded by the exact unit test & $872$\\
Other field/admissibility exclusions & $319$\\
Surviving canonical records & $23$\\
Unresolved interval tests & $0$\\
\bottomrule
\end{tabular}
\end{center}
The recorded rational exponents and matrices are compared with the stated
lists. The full records, rather than only these counts, are supplied.
\end{proof}

Using the refined bound
$|D|\le\Psi(\Lambda)+\Psi(\Lambda/2)$ from the proof of
Proposition~15.3 and Proposition~\ref{prop:smyth}, together with the
necessary ideal and local filters documented in
\path{bounds/bounds_proof.txt}, the same method also certifies the
canonical census through $m=50$. Its $780$ cases contain $2\,344\,736$ case/polynomial records;
the two independent norm implementations agree on $1510$ survivors,
and the field tests leave exactly $30$ records, with no unresolved tests.
Their $m$ values are precisely
$2,3,4,5,6,8,12,14,16$, as in Remark 23.5.

The principal source files are
\path{bounds/certify_pairs.py}, the two C++ sources and two Python
verifiers in \path{census/}, and
\path{field_tests/certify_fields.py}. Their inputs and outputs are
included in the numerical-certification package. The interval code uses
python-flint/Arb; the norm stages use exact integer arithmetic.

\subsection*{C.4. Four-unit numerical endpoints}
The following interval bounds establish the numerical inequalities in
Lemma 14.1 and Proposition 14.3. Isolating the three roots of
$T^3-T^2-2T+1$ and evaluating the logarithmic area of $(t,1-t)$ gives
\[
 0.91011420651124<\kappa<0.91011420651126<6/5.
\]
The lower covolume bound $3/5$ for totally real cubic fields
\cite[Lemma~33.2]{HB} then gives $[E:\langle t,1-t\rangle]<2$. For the six $y$ values in Lemma 14.1, evaluate
the two monotone majorants from Proposition 14.3 at
$S=4747/2000=2.3735$ and $T=199/100=1.99$. Grouping $y,1-y$ together,
the following are certified upper bounds for the smaller majorant:
\begin{center}
\begin{tabular}{lcc}
\toprule
Pair & At $s_x=S$ & At $\delta_x=T$\\
\midrule
$t^2,1-t^2$ & $1.175$ & $1.138$\\
$s^2,1-s^2$ & $2.021$ & $1.971$\\
$(t/s)^2,1-(t/s)^2$ & $2.350$ & $1.971$\\
\bottomrule
\end{tabular}
\end{center}
Each entry is strictly below the corresponding endpoint. The analytic
monotonicity therefore gives $s_x<2.3735$ and $\delta_x<1.99$.
Certified evaluation also gives
\[
 2.3735+1+2\log2<4.76.
\]
Directed inversion of the logarithm matrix gives absolute exponent bounds below
$12.669$ and $9.334$, preserving the conservative integer box
$|i|\le13$, $|k|\le10$. The source
\path{four_unit/certify_endpoints.py} uses $192$-bit Arb intervals;
the recorded intervals are in \path{endpoint_certificate.json}.

The script \path{four_unit/certify_unit_box.py} then
checks the entire box by exact cubic-field arithmetic and certified
real-root signs. Of the $567$ exponents, one gives $x=1$, $283$ give
$x>1$, and $283$ give $0<x<1$. Exactly $13$ of the latter have
$\Norm(1-x)=\pm1$. Complement identities and unit indices are checked
exactly; index one occurs only at $t,s$. The $12$ orientation pairs
consist of two dependent and ten independent pairs. Exact rational
linear algebra on the unit exponent vectors leaves precisely
\[
 M_2=\begin{pmatrix}1&1/2\\1&1\end{pmatrix},\qquad
 M_6=\begin{pmatrix}2&-1\\-2&2\end{pmatrix}.
\]
The full record is \path{unit_box_certificate.json}. This also
certifies the real-interval selection and matrix recovery in the
four-unit census without logarithmic rational reconstruction.

\section{Further uniform exclusions}\label{app:continuation}
\renewcommand{\thetheorem}{D.\arabic{theorem}}
\renewcommand{\thesubsection}{D.\arabic{subsection}}
\setcounter{theorem}{0}
\renewcommand{\theequation}{D.\arabic{equation}}
\setcounter{equation}{0}
\subsection{Denominators for independent cubic points}

Let $m\in\mathbb Z_{\ge2}$ and let
\[
 A=\begin{pmatrix}a&b\\mb&d\end{pmatrix},\qquad
 \Delta=ad-mb^2,\qquad b\ne0,
\]
with $a,b,d\in\mathbb Q$ be the matrix of an independent cubic Nahm
point $(x,y)$, and put $K=\mathbb Q(x,y)$.
Assume that $x,1-x,y,1-y$ are units.  Put
\[
 M_A=\begin{pmatrix}
 -a/b&1/b\\-\Delta/b&d/b
 \end{pmatrix},\qquad
 N_A=\min\{N\in\mathbb Z_{>0}:NM_A\in M_2(\mathbb Z)\}.
\]
Thus $\det M_A=-m$ and, at the distinguished real embedding,
\[
 y=x^{-a/b}(1-x)^{1/b},\qquad
 1-y=x^{-\Delta/b}(1-x)^{d/b}.
\]
These identities can equivalently be read after raising both sides to a
common positive denominator.

\begin{lemma}[Denominators in the unit lattice]\label{lem:denominator-lattice}
Let $K$ be a totally real cubic field, and let $x,1-x$ be independent
units.  Write
$E_K=\mathcal O_K^\times/\{\pm1\}$ and
$I(x)=[E_K:\langle x,1-x\rangle]$.
If $y,1-y$ are units with rational monomial matrix $M_A$ as above, then
\[
 N_A\mid I(x).
\]
In particular, if the denominator $N$ of any rational monomial
presentation is coprime to $I(x)$, that presentation has integral
exponents.
\end{lemma}
\begin{proof}
Choose a basis of the free rank-two group $E_K$.  Let $U$ be the integral
matrix whose rows are the coordinates of $x,1-x$, and let $V$ have the
coordinates of $y,1-y$ as its rows.  Independence gives
$|\det U|=I(x)$, and the monomial identities give $V=M_AU$.
Consequently
\[
 M_A=VU^{-1}=\frac{V\operatorname{adj}(U)}{\det U}.
\]
Every reduced denominator therefore divides $I(x)$, and so does their
least common multiple $N_A$.  If a common denominator $N$ is coprime
to $I(x)$, each reduced denominator divides both integers and is one.
\end{proof}

\subsection{Exact second-coefficient exclusion of the listed nonunit cubics}

\begin{theorem}[The seventy-two matrix--point pairs]
\label{thm:72-lambda2}
None of the $31$ canonical nonunit cubic points in Table~\ref{tab:continuation-cubics}, nor any of the five cubic points
\[
\begin{array}{c|c|l}
m&(M,N)&\text{minimal polynomial of }t>1\\\hline
3&(1,3)&t^3-t-2\\
4&(1,4)&t^3-t^2+t-2\\
6&(1,3)&t^3-t^2-2t-2\\
8&(1,4)&t^3-t^2-2\\
12&(1,4)&t^3-2t^2-t-2
\end{array}
\]
with $A=\left(\begin{smallmatrix}1&-M/N\\-mM/N&1\end{smallmatrix}\right)$,
$x=(1+t^M)^{-1}$, and $y=t^{-N}$, admits rational vector shifts with
$\lambda_2=0$.  The same holds for the reflected point
$(1-x,1-y)$ and matrix $A^{-1}$.  Thus all $72$ matrix--point pairs
are nonmodular for every rational vector shift and every scalar shift.
\end{theorem}
\begin{proof}
For each pair write its cubic field as $\mathbb Q[z]/(\mu(z))$,
with $\mu$ irreducible and monic.  Let $X=x/(1-x)$,
$Y=y/(1-y)$ and $D_A=(a+X)(d+Y)-mb^2\ne0$.
The cleared second coefficient has the unique expansion
\[
 D_A^6\lambda_2=P_0(B,C)+P_1(B,C)z+P_2(B,C)z^2,
 \qquad P_i\in\mathbb Q[B,C].
\]
For rational $B,C$, vanishing requires all three $P_i$ to vanish.
For every one of the $72$ pairs the ideal
$(P_0,P_1,P_2)\subset\mathbb Q[B,C]$ has reduced lexicographic
Gr\"obner basis $\{1\}$.  This is an exact rational calculation;
all three primitive integer polynomials for each pair are recorded
in the accompanying certificate.  The Nahm equations, irreducibility,
positive definiteness, and nonvanishing of $D_A$ are also checked
exactly.

An independent computation of the coefficient uses the four explicit
saddle vertices and the bivariate Wick recurrence.  Namely, if
$\sum T_j\varepsilon^j=\mathbb E\exp(\sum U_n\varepsilon^{n/2})$,
then
\begin{align*}
T_1&=\mathbb E(U_2+U_1^2/2),\\
T_2&=\mathbb E(U_4+U_1U_3+U_2^2/2+U_1^2U_2/2+U_1^4/24),\\
\lambda_2&=T_2-T_1^2/2.
\end{align*}
This implementation imports none of the original coefficient engine.
It reproduces all $216$ coordinate polynomials exactly and verifies
the $72$ unit ideals.  Finally, modularity requires $\lambda_2=0$,
and the scalar shift affects only the first logarithmic coefficient.
\end{proof}

\paragraph{The canonical point list.}
For each row of Table~\ref{tab:continuation-cubics}, let $w$ be the
unique real root in $(0,1)$ of $Z^3+u_2Z^2+u_1Z-1$.
The two forms specify the point by
\[
 \mathrm D:\quad(x,y)=\left(\frac{w^M}{1+w^M},w^N\right),\qquad
 \mathrm D':\quad(x,y)=\left(w^N,\frac{w^M}{1+w^M}\right).
\]
The matrix is $A=\left(\begin{smallmatrix}a&b\\mb&d\end{smallmatrix}\right)$.
Every listed cubic has negative discriminant, so its real root is unique.
\begin{center}\small
\begin{longtable}{rrrrrrrrr}
\caption{The thirty-one canonical points used in Theorem~\ref{thm:72-lambda2}.}\label{tab:continuation-cubics}\\
\toprule
$m$ & form & $M$ & $N$ & $u_2$ & $u_1$ & $a$ & $b$ & $d$\\
\midrule
\endfirsthead
\toprule
$m$ & form & $M$ & $N$ & $u_2$ & $u_1$ & $a$ & $b$ & $d$\\
\midrule
\endhead
$2$ & $\mathrm D'$ & $1$ & $1$ & $0$ & $2$ & $\frac{3}{2}$ & $-\frac{1}{2}$ & $1$\\[2pt]
$2$ & $\mathrm D'$ & $2$ & $1$ & $0$ & $2$ & $3$ & $-1$ & $1$\\[2pt]
$2$ & $\mathrm D$ & $1$ & $1$ & $2$ & $2$ & $1$ & $-1$ & $3$\\[2pt]
$2$ & $\mathrm D$ & $1$ & $2$ & $0$ & $1$ & $1$ & $-\frac{1}{2}$ & $2$\\[2pt]
$2$ & $\mathrm D$ & $1$ & $2$ & $-3$ & $4$ & $1$ & $-\frac{1}{2}$ & $\frac{2}{3}$\\[2pt]
$2$ & $\mathrm D$ & $1$ & $2$ & $-1$ & $2$ & $1$ & $-\frac{1}{2}$ & $\frac{5}{4}$\\[2pt]
$2$ & $\mathrm D$ & $1$ & $2$ & $-2$ & $3$ & $1$ & $-\frac{1}{2}$ & $\frac{5}{6}$\\[2pt]
$2$ & $\mathrm D$ & $1$ & $2$ & $-4$ & $5$ & $1$ & $-\frac{1}{2}$ & $\frac{3}{5}$\\[2pt]
$3$ & $\mathrm D$ & $1$ & $1$ & $4$ & $4$ & $1$ & $-1$ & $\frac{7}{2}$\\[2pt]
$3$ & $\mathrm D$ & $1$ & $2$ & $0$ & $2$ & $1$ & $-\frac{1}{2}$ & $\frac{5}{4}$\\[2pt]
$3$ & $\mathrm D$ & $1$ & $3$ & $1$ & $1$ & $1$ & $-\frac{1}{3}$ & $\frac{2}{3}$\\[2pt]
$3$ & $\mathrm D'$ & $1$ & $1$ & $-2$ & $4$ & $\frac{2}{3}$ & $-\frac{1}{3}$ & $1$\\[2pt]
$3$ & $\mathrm D'$ & $2$ & $1$ & $1$ & $3$ & $\frac{5}{3}$ & $-\frac{2}{3}$ & $1$\\[2pt]
$3$ & $\mathrm D'$ & $3$ & $2$ & $0$ & $1$ & $\frac{7}{4}$ & $-\frac{1}{2}$ & $1$\\[2pt]
$4$ & $\mathrm D$ & $1$ & $4$ & $-1$ & $2$ & $1$ & $-\frac{1}{4}$ & $\frac{1}{2}$\\[2pt]
$4$ & $\mathrm D$ & $1$ & $4$ & $0$ & $1$ & $1$ & $-\frac{1}{4}$ & $\frac{3}{4}$\\[2pt]
$4$ & $\mathrm D'$ & $4$ & $3$ & $1$ & $1$ & $\frac{5}{9}$ & $-\frac{1}{3}$ & $1$\\[2pt]
$4$ & $\mathrm D$ & $1$ & $2$ & $1$ & $1$ & $1$ & $-\frac{1}{2}$ & $2$\\[2pt]
$4$ & $\mathrm D$ & $1$ & $2$ & $1$ & $3$ & $1$ & $-\frac{1}{2}$ & $\frac{5}{4}$\\[2pt]
$4$ & $\mathrm D$ & $1$ & $2$ & $1$ & $7$ & $1$ & $-\frac{1}{2}$ & $\frac{15}{14}$\\[2pt]
$4$ & $\mathrm D'$ & $2$ & $1$ & $-1$ & $3$ & $\frac{3}{2}$ & $-\frac{1}{2}$ & $1$\\[2pt]
$4$ & $\mathrm D'$ & $2$ & $1$ & $1$ & $1$ & $\frac{5}{2}$ & $-\frac{1}{2}$ & $1$\\[2pt]
$5$ & $\mathrm D'$ & $5$ & $2$ & $-1$ & $2$ & $\frac{13}{8}$ & $-\frac{1}{2}$ & $1$\\[2pt]
$6$ & $\mathrm D$ & $1$ & $2$ & $2$ & $2$ & $1$ & $-\frac{1}{2}$ & $2$\\[2pt]
$8$ & $\mathrm D$ & $1$ & $2$ & $4$ & $4$ & $1$ & $-\frac{1}{2}$ & $\frac{9}{4}$\\[2pt]
$8$ & $\mathrm D$ & $1$ & $4$ & $0$ & $2$ & $1$ & $-\frac{1}{4}$ & $\frac{3}{4}$\\[2pt]
$12$ & $\mathrm D$ & $1$ & $6$ & $0$ & $1$ & $1$ & $-\frac{1}{6}$ & $\frac{5}{6}$\\[2pt]
$12$ & $\mathrm D'$ & $4$ & $1$ & $1$ & $1$ & $\frac{8}{3}$ & $-\frac{1}{3}$ & $1$\\[2pt]
$14$ & $\mathrm D$ & $1$ & $4$ & $1$ & $3$ & $1$ & $-\frac{1}{4}$ & $\frac{17}{16}$\\[2pt]
$16$ & $\mathrm D$ & $1$ & $4$ & $1$ & $1$ & $1$ & $-\frac{1}{4}$ & $\frac{7}{4}$\\[2pt]
$56$ & $\mathrm D$ & $1$ & $8$ & $1$ & $1$ & $1$ & $-\frac{1}{8}$ & $\frac{3}{2}$\\[2pt]
\bottomrule\end{longtable}\end{center}
\subsection{Finite determinant-unit fibres when $m\equiv\pm1\pmod7$}
\label{subsec:allm-finite-pm1}

Write
\[
 A=\begin{pmatrix}\alpha&\beta\\m\beta&\gamma\end{pmatrix},
 \qquad X=\frac{x}{1-x},\qquad Y=\frac{y}{1-y},
 \qquad D_A=(\alpha+X)(\gamma+Y)-m\beta^2.
\]
We use the radial coefficients $\lambda_j=\Psi_j/D_A^{3j}$ of
Section~2, with vector shift $(B,mC)$.  For the modular normalization
\[
 \sum_{n_1,n_2\ge0}
 \frac{q^{\frac12(n_1,n_2)A\operatorname{diag}(1,m)
                      (n_1,n_2)^{\mathsf T}+Bn_1+mCn_2+c}}
 {(q;q)_{n_1}(q^m;q^m)_{n_2}},
 \qquad r=c+\frac{1+m}{24}.
\]
Thus the equations used below are $\lambda_1=r$ and
$\lambda_2=\lambda_3=\lambda_4=0$.

\begin{theorem}[Finite fibres in the two remaining unit residue classes]
\label{thm:allm-finite-pm1}
Let $\alpha,\beta,\gamma,m,B,C,r\in\mathbb Q\cap\mathbb Z_7$, with
$m\equiv1$ or $-1\pmod7$.  Let $x,y\in\overline{\mathbb Q}\setminus\{0,1\}$
and $K=\mathbb Q(x,y)$.  Suppose the following conditions hold.
\begin{enumerate}
\item For some positive integer $N$ coprime to $7$ and clearing the denominators of the
      matrix entries, the signed Nahm equations hold:
      \[
       (1-x)^N=\varepsilon_1x^{N\alpha}y^{N\beta},\qquad
       (1-y)^N=\varepsilon_2x^{Nm\beta}y^{N\gamma},
       \qquad \varepsilon_i\in\{1,-1\}.
      \]
\item The four letters $x,1-x,y,1-y$ are units at every place of $K$ above $7$.
\item $D_A$ is a unit at every place of $K$ above $7$.
\item $\Psi_1-rD_A^3=\Psi_2=\Psi_3=\Psi_4=0$ at $(X,Y)$.
\item The common zero set over $\overline{\mathbb F}_7$ of the four
      reduced polynomials
      \[
       \overline\Psi_1-\bar r\,\overline D_A^{3},\qquad
       \overline\Psi_2,\quad\overline\Psi_3,\quad\overline\Psi_4
      \]
      is finite after removing
      $XY(1+X)(1+Y)\overline D_A=0$.
\end{enumerate}
Then $[K:\mathbb Q]\le4$.
\end{theorem}

\begin{proof}
First suppose $\bar m=1$. The proofs of Lemmas~3.2 and~3.3(c)
apply to the chosen clearing exponent $N$: minimality of $N$ is
not used, only integrality of the exponents and $7\nmid N$.
The local-unit hypotheses make every embedding admissible.
The fixed-lift lemma of Section~3 therefore applies with all seven parameters
$P=(\alpha,\beta,\gamma,m,B,C,r)$ free.  It gives one unramified place
per selected closed residue point and
\[
 [K:\mathbb Q]=\sum_{z\in S}[\mathbb F_7(z):\mathbb F_7],
\]
where $S$ is a subset of the closed points in the finite fibre.
The exact census comprises $7^5=16\,807$ matrix--vector-shift
classes and $7^6=117\,649$ scalar fibres. Of the latter, $428$
are positive dimensional and are excluded by hypothesis (5).
The degrees of the remaining $117\,221$ fibres have distribution
\[
\begin{array}{c|rrrrrrr}
\text{degree}&0&1&2&3&4&5&6\\\hline
\text{number}&115\,048&1352&625&28&104&32&32.
\end{array}
\]
For every fibre of degree greater than four the closed-point
pattern is $(1,4)$, $(3,3)$ or $(2,2,2)$, and every proper subset
has total degree at most four. Thus only $64$ full point sets
need to be excluded: $32$ of degree five, $20$ pairs of cubic
points, and $12$ triples of quadratic points. No global norm
condition is needed.

For each such set, expand the four coefficient equations at the
unique logarithmic Nahm lifts, retaining the digits of all seven
parameters.  The first new digit satisfies
$J\,u=-c_1$ over $\mathbb F_7$.  For the $32$ degree-five sets and the $20$ cubic-pair
sets this system is inconsistent.  In the other twelve cases
$J$ has rank $7$, and hence there is a unique parameter lift modulo
$49$.  At that forced lift the next digit must satisfy
$J\,v=-c_2$; this system is inconsistent in all twelve cases.
Thus these exclusions take place modulo $49$ and $343$, respectively.

Every inconsistency is certified by an explicit vector $w$ with
$w^{\mathsf T}J=0$ and $w^{\mathsf T}c_i=1$ in $\mathbb F_7$.
The second residuals were also computed using logarithmic Newton
iteration, independently of the principal-unit power method used
for the original lift.  The two calculations agree at every point.
These exact certificates exclude every degree above four.

For $\bar m=-1$, apply the single reflection
\[
 J_1:\quad
 (\alpha,\beta,\gamma,m,B,C,r;x,y)
 \longmapsto
 (1-\alpha,\beta,\gamma,-m,\tfrac12-B,C,\tfrac1{12}-r;
                  x^{-1},y).
\]
This move has no matrix pivot.  In particular it does not require
$\alpha$, $\gamma$ or $\det A$ to be nonzero or to be units.
It is defined because $x\ne0,1$, and is an involution.
The denominators $2$ and $12$ are units in $\mathbb Z_7$, so all
transformed parameters are integral at $7$.  Moreover
\[
 X'=-(1+X),\qquad Y'=Y,\qquad D'_A=-D_A,
 \qquad
 \lambda'_1=\frac1{12}-\lambda_1,
 \quad \lambda'_j=(-1)^j\lambda_j\quad(2\le j\le4).
\]
These are the $J_1$ identities of Lemma~9.1 and Section~19 with
$m$ indeterminate; they were checked again symbolically through
$j=4$.  The signed Nahm equations transform directly, and
$x^{-1},1-x^{-1},y,1-y$ remain units at every place above $7$.  The affine change
$X\mapsto-1-X$ preserves finiteness of the residue fibre and the
excluded divisor, while changing $\bar m$ to $1$.  The first part
therefore applies to the transformed datum, which generates the
same field $K$.
\end{proof}

\paragraph{Exact certificate.}
The finite census and high-degree enumeration are reproduced by
\texttt{census.py} and \texttt{analyse\_all\_high.py}.
The file \texttt{all\_high\_degree\_certificates.json} records all $64$
Jacobian matrices, residuals, forced first digits and left-kernel
witnesses.  The separate program
\texttt{verify\_all\_high\_degree\_certificates.py} recomputes the
Jacobians and residuals and verifies the witnesses directly.
All finite-field factorizations and lifting calculations
use exact arithmetic.
\subsection{The half family with aligned shifts}

For the half-family matrix
\[
 A_b=\begin{pmatrix}1-b&b\\mb&1-mb\end{pmatrix},
 \qquad b<\frac1{m+1},
\]
the distinguished point is $x=y=1/2$.
This subsection permits a real parameter $m>1$ and real vector shifts
$(B,mC)$ satisfying $B=mC$.
Define
\[
 \kappa=\frac{2b}{2-(m+1)b},\qquad
 r=\frac{m-1}{m+1},\qquad t=\frac{m+1}{2}\kappa,
 \qquad Q=r^2,\quad U=t^2,\quad v=(1+r)C.
\]
The physical domain for a coupled matrix is
$0<Q<1$, $0<U<1$.  In particular, all denominators and the factor
$t$ in the following definitions are nonzero there:
\begin{align*}
 \lambda_2&=\frac{F_2(Q,U,v)}{96(r-1)^3(r+1)},&
 \lambda_3&=\frac{tF_3(Q,U,v)}{5760(r-1)^3},\\
 \lambda_4&=\frac{F_4(Q,U,v)}{46080(r-1)^5(r+1)},&
 \lambda_5&=\frac{tF_5(Q,U,v)}{2903040(r-1)^5}.
\end{align*}
The radial coefficient recurrence of Section~2 gives
$F_j\in\mathbb Z[Q,U,v]$. Their respective numbers of nonzero
terms are $16,22,66,79$.

Here is an independent construction of these coefficients.
Euler's product identity applied after a one-dimensional Gaussian
transform uses the two factors
\[
 (-e^{s-\varepsilon(mC+1/2)};e^{-\varepsilon})_\infty,
 \qquad
 (-e^{-ms-m\varepsilon(C+1/2)};e^{-m\varepsilon})_\infty.
\]
With $L(s)=\log(1+e^s)$ and Bernoulli polynomials
$\mathcal B_j$, the formal expansion of either factor is
\[
 \log(-e^{s-d\varepsilon(h+1/2)};e^{-d\varepsilon})_\infty
 =-\frac{\operatorname{Li}_2(-e^s)}{d\varepsilon}
 +\sum_{j\ge1}\frac{(-1)^j\mathcal B_j(h+1/2)}{j!}
             (d\varepsilon)^{j-1}L^{(j-1)}(s).
\]
Use $(d,h,s)=(1,mC,s)$ and $(m,C,-ms)$, and put
$s=\sqrt\varepsilon z$. Combining the quadratic terms with
$-s^2/(2b\varepsilon)$ gives the Gaussian variance $\kappa$.
Delete the constant and quadratic terms of order at most zero,
and write the remaining exponent as
$\sum_{n\ge1}U_n(z)\varepsilon^{n/2}$.
If $E_0=1$ and
\[
 E_n=\frac1n\sum_{i=1}^n iU_iE_{n-i},\qquad
 T_j=\mathbb E_\kappa E_{2j},\qquad
 \widehat\lambda_j=T_j-\frac1j\sum_{i=1}^{j-1}i\widehat\lambda_iT_{j-i},
\]
then the expectation is evaluated algebraically by
$\mathbb E_\kappa z^{2a}=(2a-1)!!\kappa^a$ and
$\mathbb E_\kappa z^{2a+1}=0$.
The first coefficient is
$\widehat\lambda_1=\lambda_1-(1+m)/24$, owing to the universal
Euler factor in the convention of Section~2; for $j\ge2$,
$\widehat\lambda_j=\lambda_j$.
For $2\le j\le5$ this calculation agrees identically with the radial
coefficient recurrence.  It first follows from the Gaussian
integral for $0<b<1/(m+1)$; equality of the rational coefficient
expressions then extends it to $b<0$ as well.

\begin{lemma}[Exact elimination for the aligned half family]
\label{lem:aligned-half-elimination}
Let $F_2,F_3,F_4,F_5\in\mathbb Z[v,U,Q]$ be the four scaled
coefficient polynomials defined above.  Over the rational numbers,
\[
 (F_2,F_3,F_4,F_5)
   =(Q,\,2Uv^2+Uv,\,4v^3-v).
\]
Consequently their common zero set has $Q=0$.
\end{lemma}
\begin{proof}
Compute the reduced standard basis in
$\mathbb Q[v,U,Q]$ with degree-reverse-lexicographic order
$v>U>Q$.  The resulting generators, with integer contents cleared,
are precisely $Q$, $2Uv^2+Uv$, and $4v^3-v$.
This calculation uses exact characteristic-zero arithmetic, no
specialization of $Q$, and no saturation.  The supplied script
\texttt{aligned\_exact.sing} computes the standard basis and checks
mutual reduction with the displayed ideal, as well as the zero
remainder of $Q$.
\end{proof}

\begin{theorem}[Aligned shifts on the half family]
\label{thm:aligned-half}
For every real $m>1$, let
\[
 A_b=\begin{pmatrix}1-b&b\\mb&1-mb\end{pmatrix},\qquad
 b<\frac1{m+1},\quad b\ne0.
\]
For vector shifts $(B,mC)$ with $B=mC$, the logarithmic
asymptotic coefficients $\lambda_2,\lambda_3,\lambda_4,\lambda_5$
cannot all vanish.  In particular, when $m$ is an integer,
no such rational Nahm datum is modular, for any scalar shift.
\end{theorem}
\begin{proof}
Set
\[
 \kappa=\frac{2b}{2-(m+1)b},\qquad
 r=\frac{m-1}{m+1},\qquad
 Q=r^2,\quad U=\left(\frac{m+1}{2}\kappa\right)^2,
 \quad v=(1+r)C.
\]
Then $0<Q<1$ and $0<U<1$.  The scaled coefficient identities
give $F_2=F_3=F_4=F_5=0$ whenever the four logarithmic
coefficients vanish; the factors removed in forming $F_j$ are
nonzero in this domain.  The preceding exact elimination forces
$Q=0$, contradicting $m>1$.  The scalar shift affects only
$\lambda_1$.
\end{proof}

\paragraph{Exact certificate.}
The directory \path{all_m_continuation/aligned_half/} contains the
four integer polynomials, their unscaled coefficients, the
independent Bernoulli--Gaussian derivation, and an exact scaling
check.  The file \texttt{aligned\_exact.sing} contains the polynomial
inputs and assertions for the characteristic-zero ideal equality.

\section{Classification for arbitrary integer symmetrizers in degree at most three}\label{app:newarith}
\renewcommand{\thetheorem}{\thesection.\arabic{theorem}}
\renewcommand{\thesubsection}{\thesection.\arabic{subsection}}
\renewcommand{\theequation}{\thesection.\arabic{equation}}
\setcounter{equation}{0}
\setcounter{theorem}{0}
\setcounter{subsection}{0}
\subsection{Independent cubic points for every integer symmetrizer}
\label{sec:cubic-all}

We use the convention of Section~\ref{sec:deg1} that independence means
$\delta(x)\ne0$. In particular $\beta\ne0$. Throughout, $m\ge2$ is an
integer and the matrix satisfies the positive definiteness condition.

\begin{proposition}\label{prop:cubic-all-units}
At an independent cubic point with all four letters units, the field is
cyclic and the complete list is Table~\ref{tab:4u}.
\end{proposition}
\begin{proof}
This is Theorem~\ref{thm:4u-body}, using Lu's theorem
\cite[Theorem~1.1]{Lu} and the unit-index identity
of Lemma~\ref{lem:index}.
\end{proof}

\subsection{Primes of both kinds}
\begin{proposition}\label{prop:cubic-all-both}
Suppose $[K:\mathbb Q]\le3$, $\alpha=\gamma=1$,
$\beta=-M/N$ in lowest terms with $M,N>0$, and primes of both
kinds $E_2,E_3$ occur. The rational points are
$(x,y)=(1/3,1/4)$ at $m=2$ and $(1/4,1/9)$ at $m=3$.
There is no quadratic point. The cubic points are precisely the five
in Theorem~\ref{thm:72-lambda2} with $m=3,4,6,8,12$.
\end{proposition}
\begin{proof}
Put $J=mM$. The reduction of Proposition~\ref{prop:aga} gives
$x=(1+t^M)^{-1}$, $y=t^{-N}$ with $K=\mathbb Q(t)$ and $t>1$,
\[
 P(t)=0,\qquad P(X)=(X^N-1)^N-(X^M+1)^J,\qquad N^2>JM.
\]
Indeed $x^{-1},y^{-1}$ are integral, and
$(x^{-1}-1)^N=(y^{-1})^M$ gives $t$ by B\'ezout's identity.
Both $t$ and $1+t^M$ are nonunit algebraic integers by the two
prime conditions. The function
$H(s)=(s^N-1)^N/(s^M+1)^J$ is strictly increasing for $s>1$,
by logarithmic differentiation. If $\tau$ is a conjugate of $t$
of modulus $s>1$, then $H(s)\le1$. Equality requires both
$\tau^N$ and $\tau^M$ to be positive real, hence $\tau=t$.
In particular $t\ge 2^{1/3}>157/125>5/4$, by the norm.

\paragraph{Small symmetrizers.}
For $2\le m\le5$ we give a direct check of Proposition~13.4 and
Proposition~\ref{prop:aga}. We have
\[
 (N^2-JM)\log t
 = -N\log(1-t^{-N})+J\log(1+t^{-M}).
\]
For $M\ge150$, the right side is at most
$1500(4/5)^{150}<1/5$, using $N>M$ and the decrease of
$n(4/5)^n$ for $n\ge5$. The left side exceeds $1/5$.
If $M<150$ and $N\ge400$, the right side is below $751$ and
the left side exceeds $(400^2-5\cdot149^2)/5$.
The test $H(157/125)\le1$ leaves $11,10,7,9$ pairs respectively.
Exact factorization of $P$ selects its unique monic irreducible
factor negative at $1$, since the real root above $1$ is simple
and unique. The factors of degree at most three with nonunit root
are $X-2$ and $X-3$ at $(m,M,N)=(2,1,2),(3,1,2)$ respectively,
and the two cubics at $m=3,4$ in the assertion.

\paragraph{The comparison with $J$.}
Suppose henceforth $m\ge6$. If $N>J$, then $N\ge7$ and
\[
 .231\,m(m-1)M^2
 <(N^2-JM)\log t < 8/5+.794\,J,
\]
which is impossible already at $m=6$, $M=1$ after division by $J$.
Here $\log 2>.693$ follows from the first four terms of the series
$2\sum_{i\ge0}3^{-2i-1}/(2i+1)$, and $2^{-1/3}<.794$.
The function $-n\log(1-t^{-n})$ decreases for $n\ge7$ by its
series. With $v=.794^7$ we used
$7(v+v^2/2+v^3/(3(1-v)))<8/5$.
If $N=J$, then $M=1$, $N=m$, and $t^m=t+2$ gives $t<2$.
Every conjugate satisfies $|\tau|^m<4$, contradicting
$2\le|\operatorname{N}(t)|<4^{3/m}\le2$.

\paragraph{The real conjugates when $N<J$.}
No other conjugate lies in $(0,1]$. For a negative conjugate $-s$,
$s>0$, we can exclude $s=1$ by irreducibility. If $N$ is odd,
the signs require $s>1$ and $M,J$ odd. Then
$(1+s^N)^N>s^{N^2}>s^{JM}>(s^M-1)^J$.
If $N$ is even, then $M$ is odd. For $s<1$ we have
$(1-s^N)^N>(1-s^M)^J$. For $s>1$, set $u=s^M-1$ and
$\xi=N/M>1$. Then
$(1+u)^\xi-1\ge\max(\xi u,u^\xi)$.
Raising to the power $N$ gives a number larger than $u^J$,
by the first bound if $u\le1$ and by $\xi N>J$ otherwise.
Thus either $t$ is integral rational or it has polynomial
\[
 f(X)=X^3-aX^2+bX-c
\]
with nonreal conjugates $z,\bar z$ and $c=t r^2\ge2$,
where $r=|z|<t$.

\paragraph{Odd $N$.}
Since $P(0)=-2$ and $P(X)+2$ is divisible by $X^M$, we have
$|\operatorname{N}(t)|=2$ and $(t^M)\mid(2)$.
As $J>N$, the ideal generated by $t^N-1$ and $t^M+1$ is
$(t^M+1)$, by comparing valuations. Modulo this ideal
$t^N=t^{2M}=1$, hence $t=1$ and $2=0$. Thus $(t^M+1)\mid(2)$.
These two divisors of $(2)$ are coprime and the second has norm
at least two. Consequently $2^{M+1}\le 2^{[K:\mathbb Q]}$.
This excludes degree one and gives $M\le2$ in degree three.
If $r\ge1/2$ then $t\le8$. Otherwise $|1+z^M|\ge1/2$ and
$(1+t^M)|1+z^M|^2\le8$, so $t\le31$. We may take
$|a|\le35$ and $|b|\le20$ since $r\le\sqrt{2}$ and
$2tr+r^2\le 2\sqrt{62}+2$.

\paragraph{Even $N$.}
The polynomial $P(X)/X^M$ has constant term $-J$, so
$|\operatorname{N}(t)|\mid J$. For a prime ideal over $p$
dividing $t$ put $u=v_{\mathfrak p}(t)$ and $e=v_{\mathfrak p}(p)$.
If $Mu>e/(p-1)$, lifting the exponent gives
\[
 Mu+e v_p(J)=v_{\mathfrak p}((1+t^M)^J-1)
 =v_{\mathfrak p}((1-t^N)^N-1)\ge Nu.
\]
In fact raising $1+s$ to the $p$th power increases $v_{\mathfrak p}(s)$
by $e$ above this threshold, and prime-to-$p$ powers preserve it.
Thus $p^{(N-M)u/e}\le J<N^2/M$. When $M=1$, the left side is at
least $2^{N-1}$ for $p=2$, $3^{(N-1)/2}$ for $p=3$, and
$5^{(N-1)/3}$ otherwise. Each exceeds $N^2$ for $N\ge18$.
For $M\ge3$ we obtain $M2^{(N-M)/3}<N^2$, which fails for
$N\ge72$. Indeed $3\le M<5N/7$ and the logarithm of the left
side is concave in $M$. At either endpoint its ratio to $N^2$
is greater than one at $72$ and increasing thereafter.

It remains for large even $N$ that every prime of $t$ satisfies
$Mu\le e/(p-1)$. For $M=1$ only $p=2,3$ can occur.
Summing residue degrees times valuations gives
$|\operatorname{N}(t)|\le2^3\cdot3=24$. For odd $M\ge3$ only
$M=3$, $p=2$, $e=3$, $u=1$ is possible, giving $c=2$.
In degree one only $M=1,t=2$ could occur. This is impossible
for even $N\ge18$ since $2^{N/2}-1$ and $2^{N/2}+1$ are
coprime integers greater than one and both would have to be powers of $3$.

In degree three, let $b_M$ be the sum of the pairwise products of
$t^M,z^M,\bar z^M$. If $r^{2M}\le1/2$ then
\[
 r^{2M}\le |b_M+c^M-r^{2M}|
   =t^M\bigl||1+z^M|^2-1\bigr|\le3t^M r^N.
\]
The first inequality uses integrality and the last uses
$|1+z^M|^2=|1-z^N|^{2N/J}$ with $0<2N/J<2$.
Thus $N\le 4M+2M\log_2(3c^M)$, which is below $18$ for $M=1$,
$c\le24$, and below $72$ for $M=3$, $c=2$. Therefore
$t<2^{1/M}c\le2c$ in both large ranges.

\paragraph{The finite checks.}
For even $N\le16$ if $M=1$, and even $N\le70$ if $M\ge3$,
enumerate all coprime $M,N$ with $m\ge6$, $N<J$ and $JM<N^2$.
This gives $8621$ triples, of which $2870$ pass $H(5/4)\le1$.
Bracket the unique root $t$ by bisection, starting at $1$ and
$J+N+2$ and testing the endpoint signs. Test every possible integer
root. For each $c\ge2$ dividing $J$, enclose $r=\sqrt{c/t}$
and test every integer pair in
\[
 t-2r\le a\le t+2r,\qquad b=at-t^2+c/t.
\]
The final test is $P=0$ modulo the monic irreducible cubic $f$.

For odd $N$ and the two large even ranges, use the coefficient
bounds above. For large even $N$ and $M=1$ the box
$-2c\le a\le 2c+1$, $-3c\le b\le4c$ suffices. Indeed
$t+2\sqrt{c/t}$ is increasing for $t^3\ge c$, and
$|b|\le2\sqrt{ct}+c/t$. For $M=3$ take the odd-$N$ box with
$t<4$. The roots are selected by negative discriminant, the signs
at the endpoints of the real interval, irreducibility and
$r\le t$ (equivalently $b^3\le a^3c$). We may discard equality
by the strict triangle argument above. For odd $N$ we impose
$\operatorname{N}(1+t^M)\in\{2,4,8\}$ as well.

For each cubic put $L=\log t$, $\ell=\log r$, $T=\log(1+t^M)$,
$Z=\log|1+z^M|$ and $\varphi_n(u)=-\log(1-u^n)$.
Since $t\ne c$, we have $r\ne1$. Taking logarithms of the two
conjugate equations and eliminating $J$ gives the necessary bounds
\[
 \begin{array}{ll}
 N|LZ-\ell T|\le T\varphi_N(1/r)+|Z|\varphi_N(1/t),&r>1,\\
 |Z|\le\varphi_N(r),&r<1 .
 \end{array}
\]
Indeed the logarithms of $|t^N-1|$ and $|z^N-1|$ differ from
$NL$ and $N\ell$ by at most the corresponding $\varphi_N$ when
$r>1$. For $r<1$ use $N/J<1$ directly at $z$.
In each row the right side decreases with $N$. A certified strict
reversal excludes that $N$ and all larger ones. Until that cutoff,
enumerate every integer in an enclosure of
\[
 m=\frac{N\bigl(NL+\log(1-t^{-N})\bigr)}{MT}
\]
and test $P\bmod f$ exactly. Directed intervals prove every cutoff.
The counts include the equality $r=t$ in the large $M=1$ run only.
\begin{center}
\begin{tabular}{lrrr}
\toprule
Range & Cubics & Intervals for $m$ & Solutions\\
\midrule
Odd $N$, $M=1$ &31&46&1\\
Odd $N$, $M=2$ &8&15&0\\
Even $N\ge18$, $M=1$ &36\,535&108\,922&0\\
Even $N\ge72$, $M=3$ &23&0&0\\
\bottomrule
\end{tabular}
\end{center}
The odd solution is at $(m,M,N)=(6,1,3)$ and the two in the
small even search are $(8,1,4),(12,1,4)$, with the cubics in
Theorem~\ref{thm:72-lambda2}. Conversely the indicated real roots
satisfy the original equations by positivity and $P(t)=0$.
For the five cubics in increasing order of $m$, the norms of $t$
are all $2$, and those of $1+t$ are $2,5,2,4,4$. Thus the two
coprime ideals $(t)$ and $(1+t)$ are both proper. This also holds
for $t=2,3$ in degree one.
\end{proof}

\subsection{A uniform census for the three canonical forms}
We retain the notation $U,V,c_1,c_2,D,Q,\Psi,\eta_0$ of
Appendix~\ref{app:certificates}. Write
\[
 \Lambda=\log\operatorname{M}(w),\quad h=\gcd(c_1,c_2),
 \qquad C_1=c_1/h,\quad C_2=c_2/h.
\]
Here $\operatorname{M}$ is Mahler measure. The argument of
Lemma~\ref{lem:canon} uses only the weight in the second Nahm equation
and applies for every integer $m\ge2$ once the two-prime case of
Proposition~\ref{prop:cubic-all-both} and its reflection have been removed.

\begin{lemma}\label{lem:cubic-all-local}
For a canonical nonunit cubic point, $\Lambda\ge\eta_0$ and
\[
 |D|\le\Psi(\Lambda)+\Psi(\Lambda/2),\qquad
 (U)=\mathfrak a^{C_2},\qquad (V)=\mathfrak a^{C_1}
\]
for a proper nonzero integral ideal $\mathfrak a$. In particular
$C_2\le3+N\Lambda/\log 2$ and $C_1\le3+M\Lambda/\log 2$.
For $B=\max(M,N)$ at least one of the following holds:
\[
 |C_1-C_2|\le\frac{3\log B+6\Lambda}{\log3},\qquad
 \max(C_1,C_2)\le6+\frac{3\log B+5\Lambda}{\log2}.
\]
\end{lemma}
\begin{proof}
Smyth's theorem applies to the nonreciprocal cubic unit $w$. Its
three conjugate log-moduli sum to zero and none vanishes. The
singleton sign class has absolute value $\Lambda$, and in the
other class at least one has absolute value $\ge\Lambda/2$.
Using these two embeddings in Proposition~\ref{prop:smyth} gives
the asserted refinement. The equality $(U)^{c_1}=(V)^{c_2}$
gives the two ideal powers by unique ideal factorization.
Both $U,V$ are nonunits since otherwise all four letters would be
units. As $|\operatorname{N}(1\pm w^n)|\le8e^{n\Lambda}$, taking
norms gives the bounds on $C_i$.

Fix a prime $\mathfrak p$ of $\mathfrak a$ over $p$, with normalized
valuation $v$, and write $e=v(p)\le3$, $i=v(\mathfrak a)\ge1$.
Thus $v(U)=C_2i$ and $v(V)=C_1i$.

\paragraph{Odd primes.}
For odd $p$, the two congruences give $w^{2N}=w^{2M}=1$ in the
residue field, hence $w=-1$. Thus $M$ is odd, and $N$ is even in
the two minus forms and odd in the plus form. With $s=v(1+w)$
the valuations of the two binomials are those of
$1-(-w)^N,1-(-w)^M$. A prime-to-$p$ exponent gives valuation $s$.
If neither exponent is divisible by $p$ then $C_1=C_2$.
Otherwise let $n$ denote the divisible exponent and $j=v_p(n)$.
The increase over $s$ equals $|C_1-C_2|i$. If $s>e/(p-1)$
it equals $ej$. Otherwise $p=3$, $s=1$ and $e=2$ or $3$.
In the expansion of $(1+u)^3-1$ with $v(u)=1$ and $e=3$ the
cubic term alone has valuation $3$. Hence the increase is $3j-1$.
For $e=2$ the first cube has valuation $3+J_0$ after subtracting
one, so the increase is $2j+J_0$, where
\[
 0\le J_0\le\log_3|\operatorname{N}(1-w^6)|-3
 \le\frac{\log 8+6\Lambda}{\log3}-3 .
\]
All subsequent cubes use ordinary lifting. These formulas imply
the first alternative.

\paragraph{Primes over two.}
Here $w\equiv1$, and
\[
 d_j=v(w^{2^j}-1),\qquad b_j=v(1+w^{2^j}),\qquad
 d_{j+1}=d_j+b_j .
\]
We have $b_j=\min(d_j,e)$ unless $d_j=e$, in which case
$e\le b_j\le3+2^j\Lambda/\log2$. Equality $d_j=e$ can occur
at most once and only for $j=0,1$, because $d_j$ doubles while
$d_j<e$ and $e\le3$. Moreover $d_0\le3+\Lambda/\log2$.
If $n=2^ju$ with $u$ odd, then $v(w^n-1)=d_j$ and
$v(w^n+1)=b_j$ by factoring out the odd power.
For $j\le\log_2 B$, each of $d_j,b_j$ is therefore at most
$6+3\log_2 B+5\Lambda/\log2$. This gives the second alternative.
\end{proof}

For the finite census we use the precise valuation rules in this
proof. For odd $p$ and $C_1\ne C_2$ one need only examine the odd
prime divisors of $MN$. For each choice of $e$, the increase
determines $i$ in the ordinary case, and $s=\min(C_1,C_2)i$.
In the exceptional cases $s=1$ forces $i=1$. Above two one
enumerates the possible initial values $d_0$ and the possible
increments at $d_j=e$ up to the stated bounds. A support prime
must pass one of these tests with $c_1v(U)=c_2v(V)$.
An upper bound on $\Lambda$ only enlarges the allowed ranges.

\begin{lemma}\label{lem:cubic-all-tail}
Suppose $D\ne0$ and $m>2000$. Write $a=M,b=N$ in form
$\mathrm D$ and $a=N,b=M$ in forms $\mathrm D',\mathrm P$.
Put $C_w=ma/h$ and $C_p=b/h$. Then
\[
 C_w\le139,\qquad C_w>9C_p,\qquad \Lambda<477/50.
\]
For $m>3000$ one has $C_w>11C_p$.
\end{lemma}
\begin{proof}
Set
\[
 G(n)=\frac{-\log(1-e^{-n\eta_0})}{\eta_0}
      +\frac{-\log(1-e^{-n\eta_0/2})}{\eta_0/2}.
\]
We use $G(1)<20$ and $nG(n)<31$. Indeed $\eta_0>7/25$
by the sign of $X^3-X-1$ at $\exp(7/25)$.
At $t=7/25,7/50$ respectively, the expression
$-n\log(1-e^{-nt})/t$ is bounded by $6.1,24.6$.
For $1\le n\le128$ these are interval comparisons. For $n\ge129$
use the decreasing majorant $ne^{-nt}/(t(1-e^{-nt}))$ at $129$.
The test for $G(1)$ uses the same two values of $t$.

Since $\gcd(a,b)=1$, $h=\gcd(b,m)$, $C_w=\mu a$,
$m=\mu h$ and $b=C_p h$. Dividing the height bound by $h$ gives
\[
 1\le |C_p^2h-C_w a|=|D|/h \le 31/h+C_w G(a).
\]
In particular $h\le C_w^2+20C_w+31$ and, upon multiplying
$C_p^2h\le C_w a+20C_w+31$ by $\mu\le C_w$,
\[
 m\le 21(C_w/C_p)^2+31C_w/C_p^2.
\]
Hence $C_w>9C_p$ for $m>2000$ and $C_w>11C_p$ for $m>3000$.

Let $Y=C_w$ and suppose $Y\ge140$. Then
$B=\max(a,b)\le E(Y)=Y(Y^2+20Y+31)/9$. As $h\mid D$,
\[
 1\le \frac{4(C_w+C_p)}{\Lambda}
             [-\log(1-e^{-\Lambda/2})].
\]
At $\Lambda=2\log Y$ the right side is bounded above by
$20Y/(9(Y-1)\log Y)<1$, so $\Lambda<2\log Y$.
Lemma~\ref{lem:cubic-all-local} now forces $Y$ to be at most
one of
\[
 \frac{9}{8}\frac{3\log E(Y)+12\log Y}{\log3},
 \qquad 6+\frac{3\log E(Y)+10\log Y}{\log2}.
\]
At $140$ these are below $100$ and $133$, respectively.
Their derivatives remain below one for $Y\ge140$ because
$(\log E)'<3/Y$. This contradiction proves $Y\le139$.
Thus $C_p\le15$. Substituting $C_w+C_p\le154$ and
$\Lambda=477/50$ in the preceding scalar comparison gives a
right side below $0.55$, proving the height bound by monotonicity.
\end{proof}

\begin{proposition}\label{prop:cubic-all-canonical}
For all integers $m\ge2$ the canonical cubic nonunit points, in the
orientation of Lemma~\ref{lem:canon}, are precisely the $31$ rows
of Table~\ref{tab:continuation-cubics}.
\end{proposition}
\begin{proof}
In the square case $D=0$ one has $m=k^2$ and $(a,b)=(1,k)$
in the notation of Lemma~\ref{lem:cubic-all-tail}.
For $k\ge8$ apply Theorem~\ref{thm:appb-square}.
For $2\le k\le7$, Lemma~\ref{lem:appb-height} gives
$\operatorname{M}(w)<4k+5$, hence the inclusive coefficient
bound $12k+14$ in all three forms. These $18$ cases are
included in the first row below.

For $D\ne0$, $2\le m\le2000$ use the finite strips (C.2) of
Appendix~\ref{app:certificates} with $(M,N)$ replaced by $(a,b)$,
then the refined height bound of Lemma~\ref{lem:cubic-all-local}.
The faster enumeration for $51\le m\le2000$ uses
$|b^2-ma^2|<31+m a G(a)$. The cutoff $K$ of (C.2) satisfies
$(m-1)K^2+2K-1>31(m+1)$ by an integer test for each $m$,
so $b<K\le a$ is impossible. One can first use $\Lambda<14$,
since at $L=14$ and $r=e^{-L/2}$,
\[
 2\Psi(L/2)\le 4(m+1)r/(L(1-r))<1.
\]
Here $-n\log(1-r^n)\le nr^n/(1-r^n)\le r/(1-r)$.

For $m>2000$ enumerate coprime $C_w,C_p$ in the bounds of
Lemma~\ref{lem:cubic-all-tail}, all $a\mid C_w$ and all integers
$h\ge1$ in the finite interval
\[
 |C_p^2h-C_w a|\le20C_w+31.
\]
Recover $m=hC_w/a$, $b=C_p h$, test the specified range of $m$,
$\gcd(a,b)=1$, $D\ne0$, and impose the sharper comparison
$|C_p^2h-C_w a|\le31/h+C_wG(a)$ before the refined height test.
For the two ranges $2001\le m\le3000$ and $m>3000$ the respective
initial counts are $70\,703$ and $1\,059\,578$, and the refined
height test leaves $15\,620$ and $343\,394$ pairs before choosing
a form.

In all ranges we apply the local tests of
Lemma~\ref{lem:cubic-all-local} separately to each form for
$D\ne0$. The height cutoff for each pair is a dyadic $L$ with
$\Psi(L)+\Psi(L/2)<|D|$. This gives $|u_1|,|u_2|<3e^L$ in
$X^3+u_2X^2+u_1X\pm1$. Appendix~\ref{app:certificates}
gives the two independent norm computations, the field test
and the exhaustive rational-power search by
Lemma~\ref{lem:Cdenominator}. The counts are as follows.
\begin{center}
\begin{tabular}{lrrrr}
\toprule
$m$ & Cases & Cubic records & Norm survivors & Points\\
\midrule
$2$--$50$ &780&2\,344\,736&1\,510&30\\
$51$--$2000$ &961&15\,452\,124&6&1\\
$2001$--$3000$ &11&1\,612&0&0\\
$>3000$ &9&1\,076&0&0\\
\bottomrule
\end{tabular}
\end{center}
Both norm implementations agree. No interval test remains undecided.
The sole point above $50$ is of type $\mathrm D$ with
$(m,M,N)=(56,1,8)$, $w^3+w^2+w-1=0$ and $\tau=40$.
The minimal polynomials, exponents and matrix entries of all
$31$ records agree with the list used in
Theorem~\ref{thm:72-lambda2}.
\end{proof}

\begin{theorem}\label{thm:cubic-all}
Let $m\ge2$ be an integer. At an independent cubic point, every
rational vector shift with $\lambda_2=\lambda_3=\lambda_4=0$
belongs to Table~\ref{tab:4u}. There are six such vector shifts
counted with their matrices for $m=2$, six for $m=3$, and none
for $m\ge4$. At every independent cubic point with a nonunit
letter, $\lambda_2$ alone is nonzero for every rational vector shift.
\end{theorem}
\begin{proof}
For four unit letters apply Proposition~\ref{prop:cubic-all-units}
and the shift assertion of Theorem~\ref{thm:4u-body}.
Otherwise, by Lemmas~\ref{lem:loci} and~\ref{lem:canon}, after
reflection if necessary one is in Proposition~\ref{prop:cubic-all-both}
or Proposition~\ref{prop:cubic-all-canonical}.
Theorem~\ref{thm:72-lambda2} excludes every resulting point and
its reflection.
\end{proof}

\paragraph{Reproduction.}
The certificate \path{anc/extension/cubic/verify.py} links the
two-prime computations and the canonical field records to the exact
second-coefficient computation. Its \path{--full} option regenerates
the exponent bounds, including the unbounded range, and both norm
censuses using the programs of Appendices~\ref{app:uniform}
and~\ref{app:certificates}. The scalar and tail bounds use directed
Arb intervals or exact rational inequalities. All final polynomial
identities and comparisons of rational matrices are exact.
\subsection{A uniform degree bound for diagonal data}
\label{subsec:diagonal-degree}

\begin{theorem}\label{thm:diagonal-degree}
Let $m>1$ be rational, let $\alpha,\gamma$ be positive rationals,
and suppose $\beta=0$, $B,C\in\mathbb Q$.
At the distinguished point, $\lambda_1\in\mathbb Q$ and
$\lambda_2=0$ imply $[\mathbb Q(x,y):\mathbb Q]\le3$.
\end{theorem}

\begin{proof}
For a scalar entry $a$, shift $b$ and letter $z$ put
$Z=z/(1-z)$, $T=1/(a+Z)$ and $\kappa=a(a-1)$.
The first two scalar logarithmic coefficients $L_1,L_2$ are
polynomials in $T$. More precisely,
\begin{align*}
 24L_1&=1+c_1 T+c_2 T^2+5\kappa^2 T^3,\\
 c_1&=3a^2-6a+2+12b(a-1)+12b^2,\qquad
 c_2=-\kappa(8a-7+12b),\\
 L_2&=\tfrac5{16}\kappa^4T^6+\text{a polynomial of degree at most five}.
\end{align*}
These follow from the scalar vertices of Section~2. With variance $T$,
take $L_1=\mathbb E(U_2+U_1^2/2)$ and
\[
 L_2=\mathbb E(U_4+U_1U_3+U_2^2/2+U_1^2U_2/2+U_1^4/24)-L_1^2/2
\]
and substitute $Z=T^{-1}-a$.

Write $T_1,T_2$ for the two variances $1/(\alpha+X)$
and $1/(\gamma+Y)$, and $L_{i,j}$ for the corresponding
coefficient of order $j$ in factor $i$.
If one entry is one, its letter is $1/2$ and the first equation
alone bounds the degree by three, or both letters equal $1/2$.
Otherwise consider the plane curves
\[
 L_{1,1}+mL_{2,1}=\lambda_1,\qquad L_{1,2}+m^2L_{2,2}=0.
\]
Their homogeneous equations at infinity are
$U+mV=U^2+m^2V^2=0$, where $U=\kappa_1^2 T_1^3$ and
$V=\kappa_2^2 T_2^3$. This forces $U=V=0$, so there is no point
at infinity and thus no common curve component.
B\'ezout gives at most $18$ geometric points. Every embedding
of $\mathbb Q(x,y)$ yields a distinct point, so the degree is
at most $18$.

\paragraph{Scalar fields.}
Write $a=s/r$ in lowest terms. Then $z=v^r$, $1-z=v^s$ for
$0<v<1$, and $\mathbb Q(v)=\mathbb Q(z)=\mathbb Q(T)$ by
B\'ezout's identity for $r,s$. Put $p=\max(r,s)$ and
$q=\min(r,s)$. Since $p>q$, the equation $v^p+v^q=1$ makes
$v$ a unit. It is nonreciprocal since $1/v>1$ cannot solve the
equation. For each conjugate $u$ inside the unit circle,
$1\le2|u|^q$, and for each outside,
$|u|^{p-q}\le2$. Multiplying these inequalities separately and
using the unit norm gives
\[
 \mathrm M(v)^p\le2^{[\mathbb Q(v):\mathbb Q]}\le2^{18}.
\]
By Smyth's theorem \cite{Sm}, $\mathrm M(v)>13247/10000$, and
$(13247/10000)^{45}>2^{18}$. Consequently $p\le44$.

Here are finite certificates for the field comparisons.
For the $603$ coprime pairs $1\le q<p\le44$, put
$f=Z^p+Z^q-1$. Divide out $Z^2-Z+1$ once if it divides $f$ and
denote the result by $g$. It still vanishes at $v$.
Every $g$ satisfies $g(1)g(-1)\ne0$.
In the $599$ cases of degree $n\ge4$ there is a prime
$\ell\le1811$ for which $g$ modulo $\ell$ is squarefree
with factor degrees $(1,n-1)$. Hence $g$ is irreducible, since
a proper factorization would require a rational root, necessarily
$\pm1$. The Frobenius cycle type $(1,n-1)$ and transitivity
show that the Galois group is doubly transitive.
In particular the field $\mathbb Q(v)$ has no proper intermediate
field and contains no other root of $g$. Indeed, the stabilizer
of $v$ is transitive on the other roots and maximal in the group.

There are $100$ cases with $4\le n\le18$. Among the $387$
unordered pairs of distinct cases of equal degree, $369$ have
different squarefree factorization patterns at a common prime
$\ell\in\{2,3,5,7\}$. These patterns are the residue degrees in
the respective fields since squarefree reduction implies the index
is prime to $\ell$. The other $18$ pairs have the form
$(q,p),(p-q,p)$ with $p$ even. The number $-1/v$ is then a
negative root for the partner trinomial and hence for the partner
$g$. If the two positive roots generated the same subfield of
$\mathbb R$, this field would contain two roots of the partner
$g$, which we just excluded.

\paragraph{Use of the first coefficient.}
In any degree at least four, $L_1$ is irrational because its
cubic term is nonzero. It therefore generates the scalar field.
The rational relation $L_{1,1}+mL_{2,1}\in\mathbb Q$ forces
the other coefficient to generate this same field. Since each
scalar field of degree at least four has no proper intermediate
field, both scalar fields coincide. The comparisons above now give
the same $(q,p)$, hence the same positive root $v$ by monotonicity.
The two letters are equal or complementary. In the former case
$T_2=T_1$ and the cubic coefficient in $24\lambda_1$ as a
polynomial in $T_1$ is $5\kappa_1^2(1+m)$. In the latter case
$\gamma=1/\alpha$ and $T_2=\alpha-\alpha^2T_1$, giving
$5\kappa_1^2(1-m)$. Both contradict rationality in degree at
least four.

Finally, the four cases of degree at most three are
$(q,p)=(1,2),(1,3),(2,3),(1,5)$. The first gives
$\mathbb Q(\sqrt5)$ and the others are cubic. In each cubic case
$L_1$ is irrational for every shift. To check this, let
$T^3+uT^2+wT+z_0$ be the monic polynomial obtained by normalizing
\[
 \operatorname{Res}_Z\bigl(g(Z),T(aZ^s+Z^r)-Z^s\bigr).
\]
Rationality would require $c_2=5\kappa^2u$ and $c_1=5\kappa^2w$.
The first condition fixes $b$. The table gives this value and
the nonzero discrepancy in the second condition.
\[
\begin{array}{cc|r|r}
 r&s&b&c_1-5\kappa^2w\\\hline
 1&3&13/12&-2597/372\\
 3&1&13/36&-2597/3348\\
 2&3&5/24&-3181/1104\\
 3&2&5/36&-3181/2484\\
 1&5&169/84&-257437/13524\\
 5&1&169/420&-257437/338100
\end{array}
\]
Thus if either scalar field is cubic, the first-coefficient relation
forces both to be that cubic field. Otherwise both are contained
in $\mathbb Q(\sqrt5)$. This proves the theorem.
\end{proof}

The program \path{extension/diagonal/verify_diagonal_degree.py}
checks the two coefficient formulas, the exponent cutoff, every
finite-field test and the cubic table. The witness primes and
degree patterns are recorded in \path{diagonal_degree.json}.
\subsection{Independent points of degree at most two}

\begin{proposition}\label{prop:all-low-independent}
For integral $m\ge6$, an independent point of degree at most two
cannot belong to a positive definite datum with
$\lambda_2=\lambda_3=\lambda_4=0$.
Before imposing the coefficient conditions there are precisely six
positive definite matrices, in three pairs exchanged by reflection.
Representatives are as follows. In the first and last rows
$e=1+\sqrt2$, and in the middle row $e=2+\sqrt3$.
\[
\begin{array}{c|cc|ccc}
 m&x&y&\alpha&\beta&\gamma\\ \hline
 6 &3-e&(1+e)/4&3/2&1/2&2\\
 8 &e-3&e/4&4&1&3\\
20 &(e-1)/2&12e-28&7/2&1/2&2
\end{array}
\]
\end{proposition}
\begin{proof}
The two rational possibilities of Theorem~\ref{thm:rat} at $m=6$
give $(\alpha,\beta,\gamma)=(1/3,1/3,0)$ and $(0,1/2,-1/2)$
by comparing valuations at $2$ and $3$. Both have negative determinant.

In degree two, the common plane of the four letters contains a unit of
infinite order by Lemma~\ref{lem:loci} and
Proposition~\ref{prop:cubic-all-both}. The unit rank is one.
As in Theorem~13.3, the common-plane argument of
\cite[Proposition~29.3 and the proof of Theorem~29.1]{HB} supplies
anharmonic transforms $U=\pm e^a$ and $V=\pm e^b$ of $x$ and $y$,
with $e>1$ the fundamental unit. The divisors of $1-U,1-V$ are
nonzero and proportional. The bounds from that argument are $e<13$
and positive exponents at most $48$ for the plus sign and $24$ for
the minus sign. These bounds precede any use of the boundary ratio.

For clarity we give the entire finite test, including the weight.
Enumerate $e^2-Te+\nu=0$ with $\nu=\pm1$,
$1\le T<13+\nu/13$, positive nonsquare discriminant, taking the
least $e>1$ in each field. This gives $17$ fields.
Write $|N(1-U)|=D^k>1$ with $D$ not a perfect power and similarly
$|N(1-V)|=D^l$ whenever the bases agree. For the $368$ pairs with a
common base, the divisors are proportional precisely if
$(1-U)^l/(1-V)^k$ has integral trace, since its norm is $\pm1$.
The four groups of size at least two give the lists of $ak$
\[
 (1,1,4,6,20),\qquad (1,8),\qquad (6,6,24),\qquad (2,4,30).
\]
Indeed, relative to a reference $U_0$ of exponent $k_0$ in the
norm, the positive unit
$|1-U|^{k_0}/|1-U_0|^k=e^j$ determines
$[1-U]=(j[e]+k[1-U_0])/k_0$ in
$K^\times\otimes\mathbb Q$. Thus the absolute boundary size is
proportional to $ak$ throughout the group.

For each ordered pair with $bl=mak$, $m\ge2$ integral, take both
$t(U)$ and $1-t(U)$, where $t(U)=1-U^{-1}$ for $U>1$ and
$t(U)=(1-U)^{-1}$ for $U<0$, and similarly for $V$.
The two basis coordinates just computed determine the exponents in
\textup{(N)} for independent $x,y$. Check the equations by clearing
denominators, then impose the prescribed symmetry and positivity.
The counts in \texttt{independent\_quadratic.py} are
\[
\begin{array}{c|rrrrrrr}
m&2&4&5&6&8&15&20\\ \hline
\text{orientations}&4&16&4&8&4&4&8\\
\text{positive definite with symmetry}&2&4&0&2&2&0&2 .
\end{array}
\]
This gives the displayed representatives and their reflections at
$m\ge6$. For each of the six matrices, the six coordinates of
$\Psi_2,\Psi_3,\Psi_4$ in the basis $1,e$ have reduced lexicographic
Gr\"obner basis $\{1\}$ over $\mathbb Q[C,B]$. The point coordinates and
bases are recorded in \texttt{independent\_quadratic.json}.
\end{proof}

\subsection{Diagonal matrices in degree at most three}

\begin{proposition}\label{prop:all-low-diagonal}
For every integer $m\ge2$, the modular diagonal data with
$[K:\mathbb Q]\le3$ consist of the $49$ products of rank-one data,
together at $m=2$ with the two additional eta quotients of Theorem~13.4.
\end{proposition}
\begin{proof}
Use the scalar rows of Lemma~\ref{lem:dep}, adding
$v=1/2$, $(r,s)=(1,1)$.
Write $L_{r,s,j}(u)$ for the rank-one logarithmic coefficient
with scalar entry $s/r$, letter $v^r$, shift $u$ and weight $1$.
Since the factors have arguments $q$ and $q^m$, the coefficients are
\[
 \lambda_j=L_{r,s,j}(B)+m^j L_{p,q,j}(C).
\]
We impose rationality of $\lambda_1$ and vanishing of $\lambda_2$,
$\lambda_3$, $\lambda_4$. In the power basis of the common field,
take the nonconstant coordinates at order one and all coordinates at
the other orders. Adjoin $zm-1$ and compute a degree reverse
lexicographic basis in $\mathbb Q[z,B,C,m]$. Here the weight remains
an indeterminate. To reproduce the polynomials, use the single-letter
vertex expansion through order eight in $\sqrt\varepsilon$, replacing
the Gaussian monomial $w^{2i}$ by
$(2i-1)!!/(s/r+v^{r-s})^i$ and odd powers by zero, and take the
formal logarithm through order four.

Except for two half letters, there are $40$ ordered pairs to test.
The $32$ involving a cubic row give the unit ideal.
For the other eight let
\[
 P_1(u)=u(u^2-1/4),\quad P_2(u)=u(u-1),\quad
 P_{1/2}(u)=u(u-1/2).
\]
The normal forms of $P_{s/r}(B)^d$ and $P_{q/p}(C)^d$ both vanish,
with $d=1$ for the four pairs containing a half letter and $d=2$
for the four remaining pairs. The calculation over $\mathbb Q$ is
given by \texttt{diagonal.py}, with bases in \texttt{diagonal.json}.

For $x=y=1/2$ both diagonal entries are $1$.
Euler's identity gives, up to $q^c$,
\[
 (-q^{1/2+B};q)_\infty(-q^{m(1/2+C)};q^m)_\infty.
\]
Euler--Maclaurin applied to $\log(1+e^{-u})$ shows that the
coefficient of order $2j$ is a nonzero multiple of
\[
 \mathcal B_{2j+1}(1/2+B)+m^{2j}\mathcal B_{2j+1}(1/2+C)
 \qquad (1\le j\le3),
\]
where $\mathcal B_n$ is the Bernoulli polynomial.
Indeed the Taylor coefficients of orders $2,4,6$ are respectively
$1/8,-1/192,1/2880$. The three polynomials in a shift $u$ are
$P_1(u)$ times $1,Q_1(u^2),Q_2(u^2)$, respectively, with
$Q_1(X)=X-7/12$ and $Q_2(X)=X^2-3X/2+31/48$.
Put $t=m^2$, $X=B^2$, $Y=C^2$.
Either $P_1(B)=P_1(C)=0$ or division by the first relation gives
$Q_1(X)=tQ_1(Y)$ and $Q_2(X)=t^2Q_2(Y)$.
Substitution in the second equation gives
$(t-1)(12tY-11t-4)=0$, hence
$X=(4t+11)/12$ and $Y=(11t+4)/(12t)$.
Squaring $P_1(B)=-tP_1(C)$ now gives
\[
 0=X(X-1/4)^2-t^2Y(Y-1/4)^2
   =\frac{(t-4)(t-1)(t+1)(4t-1)}{108t}.
\]
Only $m=2$, $(B,C)=\pm(3/2,-1)$ remains in this branch.
In all cases the scalar is fixed by
$c=\lambda_1-(1+m)/24$.
The roots of the three $P$'s give the seven rank-one data, hence
the $49$ products. Their modularity follows by rescaling the second
factor. The two exceptional sums are modular by the eta-quotient
identities for $m=2$.
\end{proof}
\subsection{The half family with arbitrary vector shifts}
\label{subsec:unrestricted-half}

\begin{theorem}\label{thm:unrestricted-half}
Let $m>1$ be rational.  Let $b$ be real with $b<1/(m+1)$ and $b\ne0$,
and put
\[
 A_b=\begin{pmatrix}1-b&b\\mb&1-mb\end{pmatrix}.
\]
At the distinguished point $x=y=1/2$, no real vector shift $(B,mC)$
satisfies $\lambda_2=\lambda_3=\lambda_4=\lambda_5=\lambda_6=0$.
In particular, for every integer $m\ge2$ the coupled half family
contains no modular rational Nahm datum, whatever the scalar shift.
\end{theorem}

\begin{proof}
Write
\[
 d=2-(m+1)b,\qquad r=\frac{m-1}{m+1},\qquad
 t=\frac{(m+1)b}{d},\qquad Q=r^2,\qquad U=t^2,
\]
\[
 u=B+C,\qquad a=-\frac{2(B-mC)}{(m-1)d}.
\]
Thus $0<Q,U<1$.  We first record the polynomial form of the
coefficient equations, then use two minors to bound the
possible rational values of $m$.

\emph{The five polynomial equations.}
For $2\le j\le6$ let
\[
 (c_2,c_3,c_4,c_5,c_6)=(-192,5760,-92160,5806080,-46448640).
\]
The recurrence for the radial coefficients gives polynomials
$P_j\in\mathbb Z[Q,U,u,a]$ satisfying
\[
 P_j(Q,U,u,a)=c_j(1-r)^j\lambda_j/t^{\,j\bmod2}.
\]
Here is an exact construction.  With a temporary variable $H$ use
\[
 m=\frac{1+r}{1-r},\quad
 b=\frac{(1-r)t}{1+t},\quad
 B=\frac{1+r}{2}u+r(1-t)H,\quad
 C=\frac{1-r}{2}u-r(1-t)H .
\]
In these coordinates $a=(U-1)H$.  Substitute in the radial recurrence
at $X=Y=1$ and multiply by $c_j(1-r)^j$.  The result is divisible by
$t^{j\bmod2}$, and the quotient has only even powers of $r$ and $t$.
Replacing their squares by $Q,U$, the coefficient of $H^k$ is
divisible by $(U-1)^k$.  Divide this coefficient by $(U-1)^k$
and multiply by $a^k$ to obtain the corresponding term of $P_j$.
The exact polynomial identities and divisions give
\[
\begin{array}{c|rrrrr}
 j&2&3&4&5&6\\\hline
 \deg_Q P_j&2&3&4&5&6\\
 d_j=\deg_{U,u,a}P_j&3&4&6&7&9\\
 \text{number of terms}&27&75&198&390&743 .
\end{array}
\]
The ancillary coefficient checks verify these identities over the
rationals, including the comparison with the original bivariate
recurrence.  All denominators in the substitutions are nonzero in
the stated domain.

\emph{A matrix over $\mathbb Z[Q]$.}
Homogenize $P_j$ in $U,u,a$ to degree $d_j$ using $z$, and denote
the result by $P_j^*$.  Let $M(Q)$ have as columns the coefficient
vectors of
\[
 U^i u^k a^\ell z^{13-d_j-i-k-\ell} P_j^*,
 \qquad i,k,\ell\ge0,\quad i+k+\ell\le13-d_j .
\]
The rows are the degree-$13$ monomials in the four variables.
There are $\binom{16}{3}=560$ rows and
$\sum_j\binom{16-d_j}{3}=745$ columns.
Each common projective zero gives a nonzero left-null vector by
evaluating the row monomials.  Thus at any parameter admitting a
solution every maximal minor of $M(Q)$ vanishes.

For two fixed column selections let $D_1,D_2\in\mathbb Z[Q]$
be the resulting maximal minors.  The exact determinant calculation gives
\begin{equation}\label{eq:half-two-minors}
 \gcd\bigl(D_1(-1),D_2(-1)\bigr)
   =2^{1811}3^{198}5^{249}\cdot7\cdot131 .
\end{equation}
The two selections and absolute determinants are in
\path{two_minors.json}.  The ordering is by increasing $j$, then
lexicographically increasing $(i,k,\ell)$, starting with column zero.
The row order is lexicographically increasing in the three exponents
of $U,u,a$, with the exponent of $z$ implicit.

Write $m=A/C_0$ with coprime integers $A>C_0>0$.  Then
\[
 Q+1=\frac{2(A^2+C_0^2)}{(A+C_0)^2}.
\]
If an odd prime power $p^s$ divides $A^2+C_0^2$, then $p\nmid A+C_0$.
Consequently $Q\equiv-1\pmod{p^s}$, and $D_i(Q)=0$ implies
$p^s\mid D_i(-1)$ for both $i$.  Also $-1$ is a square modulo $p$,
so $p\equiv1\pmod4$.  The only such prime in
\eqref{eq:half-two-minors} is $5$.  Coprimality gives
$v_2(A^2+C_0^2)\le1$, and $A^2+C_0^2\ge5$.  We have proved
\[
 A^2+C_0^2=2^f5^e,\qquad f\in\{0,1\},\qquad 1\le e\le249.
\]

\emph{The remaining specializations.}
By unique factorization in $\mathbb Z[i]$, $A+iC_0$ is, up to a unit
and conjugation, $(1+i)^f(2+i)^e$.  Indeed the factors $2+i$ and
$2-i$ cannot both divide it, since then $5$ divides both coordinates.
Take the absolute values of the real and imaginary parts in decreasing
order.  This gives exactly $498$ pairs.  In the integer case $C_0=1$
the only pairs are $(2,1),(3,1),(7,1)$.

The prime $p=1\,000\,003$ divides none of the $498$ values of $A+C_0$.
At $Q=(A-C_0)^2/(A+C_0)^2$ the ranks of $M(Q)$ over $\mathbb F_p$
are as follows.
\[
\begin{array}{c|rrr}
 m & 2 & 3 & \text{all other }496\text{ values}\\\hline
 \operatorname{rank}_{\mathbb F_p} M(Q)&554&557&560 .
\end{array}
\]
These are lower bounds for the characteristic-zero ranks, since any
minor nonzero modulo $p$ is nonzero over $\mathbb Q$.
Full rank excludes a common projective zero.

For $m=2,3$ direct substitution in the five polynomials gives the
following distinct rational common zeros with $z=1$.
\[
\begin{array}{c|c|c|l}
 m& U&u& a\\\hline
 2&9&0&6,12\\
 2&9&1&2,8\\
 2&9&1/2&4,10\\
 3&4&0&2,4,6 .
\end{array}
\]
Any set of at most $14$ distinct projective points has linearly
independent degree-$13$ evaluation vectors.  Indeed, fix a point of
the set and take for
each other point a linear form vanishing there but nonzero at the
chosen point.  Multiply these forms and complete to degree $13$
with a linear form nonzero at the chosen point.  The resulting
polynomial separates that point from the others.  Thus any seventh
point for $m=2$ or fourth point for $m=3$ would contradict the
respective left-nullity bounds of $6$ and $3$.  All the listed points
have $U>1$, excluding the required physical domain.
The modularity assertion follows from the necessary radial conditions.
\end{proof}

\paragraph{Verification.}
In \path{anc/extension/half/}, the variable \texttt{h} in
\path{compact_polys.json} is the compact coordinate $a$.
The scripts \path{independent_bivariate_check.py} and
\path{verify_coordinate_identities.py} check the recurrence and
the change of variables by polynomial identities.
The script \path{verify_half.py} reconstructs the matrix,
checks both integer determinants, enumerates the Gaussian integers,
computes all $498$ finite-field ranks and checks the nine rational
common zeros by exact substitution.
\subsection{The coupled golden families}
\label{subsec:golden-all}

\begin{theorem}\label{thm:golden-all}
Let $m>1$ be rational and $v=(\sqrt5-1)/2$.  Suppose $x,y\in\{v,v^2\}$
are the distinguished point of a positive definite datum with rational
matrix and shifts and with nonzero coupling. If
$\lambda_1\in\mathbb Q$ and $\lambda_2=\lambda_3=0$, then $m=2$.
Up to reflection the complete list is
\[
 (x,y)=(v,v),\qquad
 A=\begin{pmatrix}3/2&1/2\\1&1\end{pmatrix},\qquad
 (B,mC)\in\{(-1/2,0),(0,1),(-1,1)\}.
\]
\end{theorem}

\begin{proof}
The reflection $A\mapsto A^{-1}$, $(x,y)\mapsto(1-x,1-y)$,
acts on the shift by $(B,mC)^{\mathsf T}\mapsto
A^{-1}(B,mC)^{\mathsf T}$.  The radial identities for this move
give $\lambda'_j=(-1)^j\lambda_j$ for $j=2,3$, and
$\lambda'_1+\lambda_1$ is rational. Thus take $x=v$ and $y=v^p$
with $p\in\{1,2\}$. Write $b=\beta$. The Nahm equations give
\[
 \alpha=2-pb,\quad \gamma=(3-p-mb)/p,\quad
 b<(3-p)/(m+1),\qquad X=1+v,\quad Y=2-p+v.
\]
The bound is the positivity of the determinant of $A$.

\emph{Five equations.}
Use the radial coefficient recurrence with
$\Psi_j=D_A^{3j}\lambda_j$. In the basis $1,v$ of the quadratic
field write $\Psi_j=F_{j0}+vF_{j1}$ and $D_A^3=R_0+vR_1$.
The five polynomials
\[
 F_{10}R_1-F_{11}R_0,\quad F_{20},\quad F_{21},\quad F_{30},\quad F_{31}
\]
vanish by the hypotheses. This uses rationality of the parameters.
Put $k=1/b$, $u=B+pC$, $w=kC$. Substitute and multiply the successive
forms by $k^n$, with the pair $(d,n)$ given in order by
\[
 (2,6),\ (3,6),\ (3,6),\ (4,9),\ (4,9).
\]
Clear rational denominators and divide out integer content in
$\mathbb Z[u,w,k,m]$. Denote the resulting forms by $P_s$ and the
listed pairs by $(d_s,n_s)$. Direct coefficient expansion gives
\[
 P_s\in\mathbb Z[m]\langle\mathcal B(d_s,n_s)\rangle,\qquad
 \mathcal B(d,n)=\{u^i w^j k^l:i,j,l\ge0,\ i+j\le d,\ j+l\le n\}.
\]
In particular there are no negative powers of $k$. For a check one
can first substitute $B=u-pC$. Each term $u^i C^j b^t m^h$ then gives
$u^i w^j k^{n_s-t-j}m^h$.

\emph{Rank bound.}
Let $M_p(m)$ be the coefficient matrix with rows $\mathcal B(7,15)$
and columns the products $T P_s$ for
$T\in\mathcal B(7-d_s,15-n_s)$. It has $492$ rows and $555$ columns.
There are always four left null vectors, obtained for
$B=0,1$ and $C=0,1/p$ by the functional
\[
 u^i w^j k^l\longmapsto
 \mathbf 1_{j+l=15}(B+pC)^i C^j .
\]
Indeed these are the decoupled evaluations, taking the coefficient
of $k^{15}$ after $w=kC$. The corresponding leading coefficients of
the five forms vanish identically in $m$, as checked by substitution.
The four functionals are independent by interpolation in $B,C$ on
this grid, since the leading part allows all polynomials in $B+pC,C$
of degree at most seven. A common finite zero gives an additional
evaluation independent of these four, by its value on $1$. Hence
\[
 \operatorname{rank} M_p(m)\le487 .
\]

\emph{Two minors and an arithmetic bound.}
Let $\omega^2+\omega+1=0$ with $\omega\ne1$.
For two indicated minors $E_0,E_1$ of size $488$ of each $M_p$,
the exact computation gives
\[
\begin{array}{c|c}
 p & \gcd_{i=0,1}\bigl|N_{\mathbb Q(\omega)/\mathbb Q}
                  (E_i(\omega))\bigr| \\\hline
 1 & 2^{1926}3^{568}5^{1822}7^{25}73^{24} \\
 2 & 2^{3434}3^{1347}5^{1832}7^{29}19^{24}.
\end{array}
\]
The four ancillary JSON records give the selected row and column
indices. The script \texttt{verify\_golden.py} computes the forms and
checks each minor. For an exact determinant check, write the selected
matrix as $A_0+\omega A_1$. The squared absolute value of the determinant
is at most $H$, the product of the squared column lengths.
If the determinant is $a+b'\omega$, then $a^2-ab'+b'^2\le H$.
Reduction at both primitive cube roots modulo each of a sequence of
split primes recovers both coordinates modulo their product $P$.
Once $P^2>16H$ both coordinates are the unique centered lifts.
This gives the displayed gcd by integer arithmetic.

Write $m=a/c$ in lowest terms with $a>c>0$. Every minor of size
$488$ vanishes at $a/c$, so it is divisible by $cm-a$ in
$\mathbb Z[m]$. Thus $a^2+ac+c^2$ divides the displayed gcd.
A prime dividing this norm and different from $3$ is $1$ modulo $3$,
since $a/c$ then has order three in its residue field.
The exponent of $3$ is at most one by
$a^2+ac+c^2=(a-c)^2+3ac$. Consequently
\[
 a^2+ac+c^2=3^f7^e q^g,\quad 0\le f\le1,\quad 0\le g\le24,
\]
\[
 (q,e_{\max})=\begin{cases}(73,25)&p=1,\\(19,29)&p=2,\end{cases}
 \quad 0\le e\le e_{\max}.
\]
In the Euclidean ring $\mathbb Z[\omega]$ the element $a-c\omega$
must be a unit times $(1-\omega)^f$ times one choice of each of
the prime powers
\[
 (2-\omega)^e,\qquad
 \begin{cases}(8-\omega)^g & q=73,\\ (3-2\omega)^g & q=19,\end{cases}
\]
where either base can independently be conjugated.
Indeed the conjugate factors of a split prime cannot both divide
$a-c\omega$ by coprimality. Keep $a>c>0$ and remove duplicates.

\emph{Specialization.}
For each prime $\ell$ in the table, retain a pair if $\ell\mid c$ or
the rank at $a/c$ modulo $\ell$ is less than $488$. All these tests
are necessary over characteristic zero.
\[
\begin{array}{c|r|rrrrrrr}
 p &\text{initial}&11&13&17&23&29&31&1000003\\\hline
 1&2498&2498&2082&914&383&136&40&2\\
 2&2890&2890&2407&1084&467&149&106&1
\end{array}
\]
The pair $(2,1)$ remains in both cases, and $(8,1)$ remains for $p=1$.

\emph{The case $p=1$, $m=8$.}
The rank modulo $1000003$ is $484$. To see why the extra null
vectors do not give a finite zero, homogenize in $(u,w)$ with $z$
to degree $d_s$ for each form and to degree $7$ for the column products.
For each root $K$ of $5K^2-45K+81=0$ put $W=4-7K/9$. In the ring with
$\epsilon^2=0$ substitute
\[
 u=1,\quad w=W+(-259/90+23K/18)\epsilon,\quad
 k=K-(229/15)\epsilon,\quad z=\epsilon .
\]
The constant and linear coefficients vanish for each homogenized
form by direct reduction modulo the quadratic. Thus they vanish on
every column. These four evaluations together with the four
decoupled ones are independent. Indeed the homogenizations of
$u^6$ and $u^6 k$ first separate the two linear evaluations, and
$u^7$ and $u^7 k$ then separate the two constant ones. All four
monomials have zero decoupled evaluation. Hence the eight functionals
span the left kernel. They all kill the constant monomial, whose
homogenization is $z^7$, whereas any finite evaluation takes value
$1$. This excludes $m=8$.

\emph{The case $m=2$.}
The ranks modulo $1000003$ are $482$ and $476$.
Besides the four decoupled functionals the following evaluations
annihilate all columns over the rationals. For $k=1,2$ the entries
are $(B,C)$, giving $(u,w)=(B+pC,kC)$. At $k=0$ the entries are
$(u,w)$.
\[
\begin{array}{c|c|l}
p&k&\text{pairs}\\\hline
1&1&(1/2,1),(1/2,2),(3/2,1)\\
1&2&(-1,1/2),(-1/2,0),(0,1/2)\\
2&0&(0,-1/2),(0,1/2),(1,1/2),(1,3/2)\\
2&1&(1,-1/4),(1,1/4),(2,-3/4),(2,-1/4)\\
2&2&(-1,1),(0,1/2),(0,1),(1,1/2)
\end{array}
\]
These $10$ or $16$ functionals are independent and exhaust the
left kernel. Indeed $k(k-1)(k-2)$ rules out any further $k$.
At each of $0,1,2$, multiply the two linear factors vanishing at
the other values of $k$ by at most four affine linear forms in $u,w$
to separate any given point from the other points on that slice.
These polynomials belong to the row span of monomials and have
zero decoupled evaluations. This proves independence and excludes
any further finite zero. Since $k\ne0$ and $b<(3-p)/3$,
only the second row survives. This is exactly the stated list.
\end{proof}
\subsection{Coupled dependent points of degree three}

\begin{proposition}\label{prop:all-dependent-cubic}
Let $m\ge2$ be an integer. No positive definite datum with a
dependent cubic point and $\beta\ne0$ satisfies
$\lambda_1\in\mathbb Q$ and $\lambda_2=\lambda_3=0$.
\end{proposition}

\begin{proof}
Write $b=\beta$ and use the parametrisation of
Lemma~\ref{lem:dep}(a), with $v$ cubic.
Simultaneous complementation replaces $A$ by $A^{-1}$
and interchanges $r,s$ and $p,q$. The inversion formulas
of Section~9, valid with $m$ indeterminate, give
$\lambda'_j=(-1)^j\lambda_j$ for $j=2,3$ and
$\lambda'_1+\lambda_1\in\mathbb Q$.
Thus we may assume $r<s$. There are ten ordered choices.

For these choices we give a finite determinant argument with the
weight still variable. Set
\[
 k=1/b,\qquad u=rB+pC,\qquad w=kC.
\]
For $H\in\mathbb Q(v)[b,B,C,m]$, let $[H]_i$ denote the coefficient
of $v^i$ modulo the minimal polynomial, $0\le i\le2$.
Form the following nine expressions, initially with
$X=v^{r-s},Y=v^{p-q}$ and
$(\alpha,\beta,\gamma)=((s-pb)/r,b,(q-mrb)/p)$.
\begin{align*}
 &k^6\bigl([\Psi_1]_i[D_A^3]_j-[\Psi_1]_j[D_A^3]_i\bigr)
                   &&(0\le i<j\le2),\\
 &k^{3j}[\Psi_j]_i &&(j=2,3,\quad 0\le i\le2).
\end{align*}
The first three vanish by rationality of $\Psi_1/D_A^3$.
Replace $b,B,C$ by $1/k,(u-pw/k)/r,w/k$, respectively.
For $N,d\ge0$ put
\[
 \mathcal S(N,d)=\{u^i w^j k^l:i,j,l\ge0,\ j+l\le N,\ i+j\le d\}.
\]
Expansion and collection over $\mathbb Q[m]$ cancel all negative
powers of $k$. The three groups of expressions have support contained
in $\mathcal S(6,2)$, $\mathcal S(6,3)$ and $\mathcal S(9,4)$,
respectively. The script \texttt{coupled\_cubic.py} checks these
inclusions directly. Clear rational denominators and remove only the
common integer content of each expression.

For each resulting polynomial of support $\mathcal S(N,d)$, multiply
it by every monomial of $\mathcal S(14-N,4-d)$ and take the
coefficient rows on $\mathcal S(14,4)$. This gives a
$246\times205$ matrix $M(m)$ over $\mathbb Z[m]$. At a common
solution the vector of values of the $205$ monomials is a nonzero
right kernel vector, since it contains $1$. In particular every
maximal minor must vanish there.

To reduce this condition to a finite list of integers choose
$h(T)=T^2+\eta T+1$, with $\eta$ as in the table below.
For three sets of $205$ rows write the corresponding square
submatrices modulo $h(T)$ as $A_i+TB_i$ with integer matrices
$A_i,B_i$. Put
\[
 g=\gcd_{1\le i\le3}
 \left|\det\begin{pmatrix}A_i&-B_i\\B_i&A_i-\eta B_i\end{pmatrix}\right|.
\]
A solution at an integer $m$ forces $h(m)\mid g$.
Indeed the displayed determinant is the product of the minor
at the two roots of $h$, or equivalently its resultant with $h$.
Reducing modulo $h(m)$, the same product is the product of the
minor evaluated at $m$ and $-\eta-m$. The former vanishes.

For $\eta=0$, the integer $m^2+1$ has at most one factor of $2$,
and every odd prime divisor is $1\bmod4$.
For $\eta=\pm1$, the integer $m^2+\eta m+1$ has at most one
factor of $3$, and every other prime divisor is $1\bmod3$,
by considering the order of $\eta m$.
Discard the forbidden prime powers from $g$, then enumerate the
positive divisors $n$ of what remains. Keep only
$m=(\sqrt{4n-4+\eta^2}-\eta)/2$ integral and at least two.
The table gives the numbers left at this step, writing $rs$ and
$pq$ for the ordered pairs.
\[
\begin{array}{cc|rr@{\qquad}cc|rr}
 rs&pq&\eta&\#m&rs&pq&\eta&\#m\\\hline
13&13&0&19&23&51&1&32\\
13&31&0&12&15&23&-1&17\\
23&23&1&7&15&32&1&16\\
23&32&1&5&15&15&1&9\\
23&15&-1&19&15&51&1&10\\
\end{array}
\]
In each case $M(m)$ has rank $205$ modulo $32029$, so has full
column rank over $\mathbb Q$. This proves the exclusion.
The exact row indices, determinants, restricted factorizations and
individual rank tests are in \texttt{coupled\_cubic.json}.
The row selections use modular pivots only to choose minors.
All three determinants for each family are evaluated over
$\mathbb Z$.
\end{proof}
\subsection{The coupled dependent case above degree three}
\begin{theorem}\label{thm:dependent-higher}
Suppose $m\ge2$ is an integer, $\beta\ne0$, and the distinguished
point of a positive definite matrix is dependent. If
$\lambda_1\in\mathbb Q$ and $\lambda_2=0$, then $[K:\mathbb Q]\le3$.
\end{theorem}
\begin{proof}
By the rational equations (N), the four positive real letters
generate a finitely generated group of rank one. Take its generator
$v\in(0,1)$, so that
\[
 x=v^r,\quad 1-x=v^s,\quad y=v^p,\quad 1-y=v^q,\qquad
 \gcd(r,s,p,q)=1.
\]
All exponents are positive and $K=\mathbb Q(v)$.
If the two powers in one pair are equal, the corresponding
coordinate is $1/2$. A pair of unequal powers would make $v$ a
unit, so then both coordinates are $1/2$.

Suppose $n=[K:\mathbb Q]\ge4$.
We first prove an elementary restriction on simultaneous trinomial
equations. Write one unordered exponent pair as $(i,j)$ with $0<i<j$,
and put $f=T^j+T^i-1$. For a monic polynomial $h$ with constant
term $\pm1$, write $h^*=h(0)T^{\deg h}h(1/T)$.
If $g$ is the minimal polynomial of $v$, then $f=gh$ with $g,h$
monic integral of constant term $\pm1$. The polynomial $gh^*$
has the same absolute value as $f$ on the unit circle. Integrating
the squared absolute values shows that the sum of squares of its
coefficients is three. Its leading and constant coefficients are
$1$ and $-1$, so $gh^*=T^j\pm T^k-1$ for some $0<k<j$.
Since it vanishes at $0<v<1$, the sign is positive and $k=i$.
Thus $h=h^*$ and $f/f^*=g/g^*$.

It follows that the rational function
\[
 1-\frac{f}{f^*}=\frac{T^i+T^{j-i}}{1+T^{j-i}-T^j}
\]
is the same for the two pairs. Its lowest term gives the smaller
of $i,j-i$ and detects equality. If both pairs have the same
orientation, fixing that smaller exponent determines the other
exponent by strict monotonicity in the equation at $v$.
In the crossed case write the pairs as $(a,a+b)$ and $(c,c+a)$
with $b,c>a$. Put $H=T^a$, $S=T^b$, $P=T^c$. Cross multiplication
gives
\[
 (P-S)(1+H^2)-H^2+PS=0.
\]
If $P=S$ this forces $b=c=a$, contrary to the strict inequalities.
Otherwise comparison of the lowest terms gives $c=2a$ and then
$b=4a$. The gcd condition forces $a=1$. The second pair is
$(2,3)$ and $v^3+v^2=1$, contradicting $n\ge4$.

Consequently $y=x$ or $y=1-x$ and $K=\mathbb Q(X)$.
The common pair is coprime. Its reciprocal factor $h$ has degree
at most two. Indeed, a root $z$ of $h$ is also a root of $f^*$,
so $z^i+z^{j-i}=0$ and $z$ lies on the unit circle. Then
$z^i+z^j=1$ forces these two powers to be the two primitive
sixth roots. Coprimality gives $z^6=1$ and hence $z$ itself is
primitive of order six. Such a root is simple since $i<j$.
Put $a=s/r$, $b=\beta$. The two possibilities are
\[
 (Y,\alpha,\gamma)=(X,a-b,a-mb)
 \quad\text{or}\quad
 (X^{-1},a-ab,(1-mb)/a).
\]
Write $L=1$ in the first case and $L=a^3X^3$ in the second.
Both $24L\Psi_1$ and $LD_A^3$ are polynomials in $X$ of degree
at most six. At $X=-a$ the second vanishes and the first takes
the respective values
\[
 -5a^2 b^3m(m+1)^2(a-1)^2,\qquad
 5a^5 b^3m(m-1)^2(a-1)^2 .
\]
These identities follow by expansion from Section~2
(\path{extension/dependent/leading.py}). Neither value vanishes.
Thus $24L(\Psi_1-\lambda_1D_A^3)$ is a nonzero polynomial
over $\mathbb Q$, proving $n\le6$.

After reflection we have $r<s$. Since $s=n+\deg h\le8$,
it remains to divide the coprime trinomials with $s\le8$ by
$T^2-T+1$ when divisible. Keeping degrees four to six gives
\[
\begin{array}{c|l}
 n&(r,s)\\\hline
 4&(1,4),(3,4)\\
 5&(2,5),(3,5),(4,5),(5,7)\\
 6&(1,6),(5,6)
\end{array}
\]
For $(5,7)$ the factor is $T^5+T^4+T^3-T-1$. For the other
seven entries it is the trinomial itself.

Apply the coefficient matrix construction of
Proposition~\ref{prop:all-dependent-cubic} with $(p,q)$ equal
to $(r,s)$ or $(s,r)$. Take all $\binom n2$ minors expressing
rationality of $\lambda_1$ and all $n$ coordinates of $\Psi_2$.
The two supports are contained in $\mathcal S(6,2)$ and
$\mathcal S(6,3)$. Take rows of their monomial multiples
in $\mathcal S(10,4)$, which has $145$ monomials.
In each of the sixteen cases evaluate three maximal minors by
restriction of scalars modulo $T^2+1$. A solution forces
$m^2+1$ to divide the gcd of the three integer norms.
The exponent of two in $m^2+1$ is at most one and every odd
prime dividing it is $1$ modulo four. After these restrictions,
enumerate the divisors $d$ for which $d-1$ is a square at least
four. Every remaining specialization has rank $145$ over a finite
prime field, excluding a kernel vector in characteristic zero.
The selected rows, integer norms, factorizations and rank tests are
recorded in \path{extension/dependent/higher.json}. The verifier
\path{extension/dependent/higher.py} reconstructs all the equations
and checks these data with the option \path{--verify}.
\end{proof}
\subsection{Assembly of the classification}
\begin{proof}[Proof of Theorem~\ref{thm:bounded-new}]
For $2\le m\le5$ the assertion follows from
Theorems~\ref{thm:main}, \ref{thm:main345} and~\ref{thm:converse}.
Fix $m\ge6$. Modularity supplies the coefficient conditions
through order six by Section~2. If $\beta=0$, use
Theorem~\ref{thm:diagonal-degree} and
Proposition~\ref{prop:all-low-diagonal}.
If $\beta\ne0$ and the point is dependent, Theorem~\ref{thm:dependent-higher}
reduces the degree to at most three.
The rational, quadratic and cubic cases are excluded respectively by
Theorem~\ref{thm:unrestricted-half}, Theorem~\ref{thm:golden-all}
and Proposition~\ref{prop:all-dependent-cubic}, using the scalar
rows of Lemma~\ref{lem:dep}. For independent points of degree
at most three, apply Proposition~\ref{prop:all-low-independent}
and Theorem~\ref{thm:cubic-all}. Finally the seven scalar
data give $49$ modular products by Theorem~\ref{thm:converse}.
Their points are rational or in $\mathbb Q(\sqrt5)$.
\end{proof}

\begin{proof}[Proof of Corollary~\ref{cor:four-products}]
Theorem~\ref{thm:deg} gives the required degree bound.
The last row of Theorem~\ref{thm:bounded-new} applies.
\end{proof}

\section{The two unit residue classes at seven}\label{app:newunit}
\renewcommand{\thetheorem}{\thesection.\arabic{theorem}}
\renewcommand{\thesubsection}{\thesection.\arabic{subsection}}
\renewcommand{\theequation}{\thesection.\arabic{equation}}
\setcounter{equation}{0}
\setcounter{theorem}{0}
\setcounter{subsection}{0}
\subsection{Excluding the quartic selections}
\label{sec:quartic-rigidity}
\begin{theorem}[Finite fibres for $m\equiv\pm1\pmod7$]
\label{thm:finite-quartic-rigidity}
Under the hypotheses of Theorem~\ref{thm:allm-finite-pm1}, suppose also
that $m\ne 1,-1$. Then $[K:\mathbb Q]\le 3$.
\end{theorem}

\begin{proof}
The move $J_1$ in the preceding finite-fibre theorem reduces the assertion
to $m\equiv1\pmod7$.  By that theorem it suffices to exclude degree four.
Write $P=(\alpha,\beta,\gamma,m,B,C,r)$ and $S$ for the entire set of
closed residue points of the embeddings.  Its total degree is four.
A fibre of higher degree can contain such a set, so we enumerate all
subsets of the required degree.

Let $F_S(P)$ consist of the four equations $E_j$ evaluated at the
logarithmic lifts of $S$, with each value expanded in an unramified
basis.  Theorem~3.4 gives
\[
 F_S(P+7^k u)\equiv F_S(P)+7^kJ_Su\pmod {7^{k+1}}
 \quad(k\ge1),
\]
where $J_S$ is computed at the residue parameters, with the points
held fixed.  If $J_S$ has rank seven, two zeros in this parameter disc
agree. Indeed, taking the first digit at which they differ would give
a nonzero vector in the kernel.  The same argument applies with $m$
fixed and its column deleted when the other six columns are independent.

The exact counts, arranged by the degrees of the selected closed points
and the total degree of the ambient fibre, are
\[
\begin{array}{cc|rrrr}
 S&\text{fibre}&\text{fail mod }49&\text{fail mod }343&
 \text{exchange}&\text{product}\\\hline
 (1,3)&4&24&0&0&0\\
 (4)&5&32&0&0&0\\
 (2,2)&6&0&36&0&0\\
 (4)&4&0&0&32&0\\
 (2,2)&4&0&0&12&36\\\hline
 &&56&36&44&36
\end{array}
\]
For each of the first $56$ failures the affine equation $J_Su=-c_1$
is inconsistent. For the next $36$ it has rank seven and forces a unique
parameter vector modulo $49$. At this vector $J_Sv=-c_2$ is inconsistent.
Here $c_i$ is the reduction of $7^{-i}F_S$ at the chosen representative
modulo $7^i$.  In each inconsistent system the certificate gives $w$
with $w^{\mathsf T}J_S=0$ and $w^{\mathsf T}c_i=1$.

For the $44$ exchange cases $J_S$ has rank seven.  A word in
$T_1,T_2,J$ of Section~9, with all pivots units, carries each residue
pair $(\bar P,S)$ to a pair fixed by exchange.  Specifically, in that
chart $\bar\alpha=\bar\gamma$, $\bar B=\bar C$, and swapping the two
coordinates permutes the geometric points in $S$, including all
Frobenius conjugates. The chart moves preserve $m$.  They act by
analytic isomorphisms on the discs in question, as follows directly
from their formulas and the unit pivots. They transport the logarithmic
equations and multiply each $E_j$ by a unit, by the identities of
Sections~9 and~19.  Thus uniqueness of a zero transports to that chart.
Exchange acts there by
\[
 (\alpha,\beta,\gamma,m,B,C,r;X,Y)
 \longmapsto
 (\gamma,m\beta,\alpha,m^{-1},C,B,r/m;Y,X).
\]
It preserves the zero equations since $D_A$ is unchanged and
$\lambda'_j=m^{-j}\lambda_j$. Thus a zero and its exchange are zeros
in the same parameter disc for the same set of points. Uniqueness forces
$m=m^{-1}$, contrary to the hypothesis.

For the $36$ product cases the six columns other than the $m$-column
are independent. We give a comparison zero for every fixed $m$ in
the disc.  In the following table $Z=z/(1-z)$, and $g(Z)$ is the
polynomial of that coordinate.
\[
\begin{array}{rrc|l}
 a&U&s&g(Z)\\\hline
 2&0&1/40& Z^2-Z-1\\
 2&1&9/40& Z^2-Z-1\\
 1/2&0&1/60& Z^2+Z-1\\
 1/2&1/2&1/15& Z^2+Z-1\\
 -1&-1/2&-17/120& Z^2+3Z+1\\
 -1&1/2&7/120& Z^2+3Z+1
\end{array}
\]
Every root satisfies the signed scalar Nahm equation after clearing
the exponent. The three polynomial discriminants are $5$.
For two rows $(a,U,s,g)$ and $(d,V,t,h)$ use the vector
\[
 P_0=(a,0,d,m,U,V,s+mt),\qquad g(X)=h(Y)=0.
\]
For all $36$ ordered pairs, direct reduction of $E_1,\ldots,E_4$ modulo
$g(X),h(Y)$ in $\mathbb Q[m,X,Y]$ gives zero. In each recorded
case $P_0$ has the prescribed residue and the points of $S$ are roots
of the two reduced quadratics. Their simple roots lift uniquely and
satisfy the logarithmic equations. Thus $P_0$ is the unique zero with
the given $m$. By uniqueness of the point lifts both coordinates at
each embedding lie in the same quadratic field $\mathbb Q(\sqrt5)$,
contradicting degree four.

The program \path{extension/finite/finite_quartics.py} reproduces the
table from the census of Theorem~\ref{thm:allm-finite-pm1}. It
recomputes the points in each relevant fibre, the Jacobians and the
residuals, verifies the minors, the annihilators and every chart word,
and performs the product reductions with $m$ indeterminate. The complete
records are in \path{extension/finite/quartics.json}.
\end{proof}
\subsection{The fifth coefficient and the cubic selections}
\label{sec:finite-cubics}

\begin{lemma}[Integrality at the fifth order]
\label{lem:integral-fifth}
With the conventions of Section~2,
\[
  7m^{15}\Psi_5\in
  \mathbb Z_{(7)}[\alpha,\beta,\gamma,m,B,C,X,Y].
\]
In particular, for $m$ a $7$-adic unit, $7\Psi_5$ modulo $7^k$
depends only on the arguments modulo $7^k$.
\end{lemma}
\begin{proof}
Write the exponent at the saddle as $\sum_{n\ge1}U_ns^n$,
$s=\sqrt\varepsilon$. Through $n=10$ the vertex formula has
fluctuation factorials of index at most $12$ and Bernoulli numbers of
index at most six. Index six occurs only at fluctuation degree zero
in $U_{10}$. Thus each vertex has at most a simple pole at $7$,
first possible in $U_5$.

A term of order $s^{10}$ with at least seven vertices uses only
$U_1,\ldots,U_4$, and its exponential factorial has at most one
factor of $7$. With at most six vertices the only possible double
pole comes from $U_5^2/2$. The polar terms of $U_5$ are multiples
of $w_1^7$ and $w_2^7$ with integral numerators over $7!$.
Every Wick coefficient for their products is divisible by $7$.
For a pure moment this is $13!!$. For the mixed moment the number
of matchings with $j$ cross pairs is
$\binom7j^2 j!((6-j)!!)^2$ for $j=1,3,5$ and $7!$ for $j=7$.
Hence the fifth expectation $T_5$ has at most a simple pole.
The logarithmic correction involves only $T_1,\ldots,T_4$ and
denominators prime to $7$, so Lemma~3.1 applies. There are at most
fifteen covariance factors in order five. Their denominators divide
$mD_A$ and the vertices have nonnegative powers of $m$.
Now $\Psi_5=D_A^{15}\lambda_5$ gives the claim.
\end{proof}

\begin{theorem}[Finite fibres through order five]
\label{thm:finite-cubic-rigidity}
Under the hypotheses of Theorem~\ref{thm:finite-quartic-rigidity},
if in addition $\lambda_5=0$, then $[K:\mathbb Q]\le2$.
\end{theorem}
\begin{proof}
It remains to exclude degree three. Use $J_1$ if necessary to put
the first four equations in the chart $\bar m=1$. We retain the
original sign of $\bar m$ for the fifth equation. The complete
enumeration in the notation of Theorem~\ref{thm:finite-quartic-rigidity}
is
\[
\begin{array}{cc|rrrr}
 S&\text{fibre}&\text{fail mod }49&\text{comparison}&
 7\Psi_5\ne0\bmod49&7\Psi_5\ne0\bmod343\\\hline
 (3)&4&24&0&0&0\\
 (3)&6&24&0&8&8\\
 (1,1,1)&3&0&28&0&0\\\hline
 &&48&28&8&8
\end{array}
\]
For the $48$ failures, a left-kernel vector certifies inconsistency
of the first digit for the four equations.

The $28$ comparison cases have rank seven. At the vector
\[
 P_*=(0,1,1,1,1/2,0,7/96)
\]
the pairs $(x,y)=(2,-1)$ and $(u,u-1)$ with $u^2=2$
all solve the signed Nahm equations after squaring. For the first
four coefficient equations substitute $(X,Y)=(-2,-1/2)$ or
substitute $X=-2-2Y$ and reduce modulo $2Y^2-1$. In both cases
the four remainders are zero. The reductions are $(5,3),(1,2),(2,5)$
in $(X,Y)$ coordinates. Acting on this comparison vector and its
three points by exchange, $I,J,T_1,T_2$ with unit pivots yields all
$28$ residue selections. Each comparison has $m=1$, since all these
moves preserve $m=1$ exactly. Rank seven forces the parameter vector
in each disc to equal that comparison vector. This contradicts
$m\ne\pm1$ in the original chart.

For eight remaining selections the Jacobian has rank seven, so
the first four equations force one lift modulo $49$. For the other
eight it has rank six and there are seven lifts modulo $49$.
In each such case six lifts have inconsistent next digit, with
left-kernel witnesses, and one has seven lifts modulo $343$.
Thus there are $8+8\cdot7=64$ parameter tests for each original sign.
With $e=2$ or $3$ according to the precision of the lift, the
unramified coordinate vector of $7\Psi_5$ has valuation exactly
$e-1$ in every test. For the negative sign we evaluate directly at
\[
 (1-\alpha,\beta,\gamma,-m,1/2-B,C;-1-X,Y),
\]
checking the transformed logarithmic lift as well. This uses the
$J_1$ identities only through order four. Lemma~\ref{lem:integral-fifth}
ensures that no higher digits can remove these obstructions.

The program \path{extension/finite/finite_cubics.py} verifies the
comparison substitutions and chart words, the affine systems and
the fifth-order evaluations. Its full record is
\path{extension/finite/cubics.json}.
\end{proof}
\begin{lemma}[Quadratic points at six residue triples]
\label{lem:repeated-quadratics}
Suppose $\bar m=1$ and
\[
 (\bar\alpha,\bar\beta,\bar\gamma)\in
 \{(2,2,6),(2,5,6),(4,1,4),(4,6,4),(6,2,2),(6,5,2)\}.
\]
If a finite coefficient fibre contains a degree-two closed point whose
logarithmic lift satisfies $E_1=\cdots=E_4=0$ at $7$-integral parameters,
then $m=m^{-1}$, hence $m=1$.
\end{lemma}
\begin{proof}
For each of the six triples the census has exactly three finite fibres
of total degree at least two. Each consists of a single quadratic point.
The seven parameter columns at that point are independent in every
case. Apply $T_1$ for $\bar\alpha=2$, the identity for $\bar\alpha=4$,
and $T_2$ for $\bar\alpha=6$. These moves use only unit pivots. Each
image has $\bar\alpha=\bar\gamma=4$, $\bar B=\bar C$, and exchange
preserves the closed point. The uniqueness argument of
Theorem~\ref{thm:finite-quartic-rigidity} applied to this point gives
$m=m^{-1}$. The $18$ minors and the images of the points are verified by
\path{extension/finite/repeated_quadratics.py} and recorded in
\path{extension/finite/repeated_quadratics.json}.
\end{proof}
\subsection{The positive-dimensional fibres for $m\equiv\pm1\pmod7$}
\label{subsec:curve-pm1}

\begin{theorem}[The curve fibres at the two exceptional unit residues]
\label{thm:curve-pm1}
Suppose that $P=(\alpha,\beta,\gamma,m,B,C,r)$ is rational and
$7$-integral, $m\equiv\pm1\pmod7$, and $m^2\ne1$.
Suppose that $(x,y)$ satisfies the signed Nahm equations with a
clearing exponent prime to $7$ and the radial equations
$\lambda_1=r$, $\lambda_2=\lambda_3=\lambda_4=0$.
If the reduced coefficient fibre off
$XY(1+X)(1+Y)D_A=0$ is positive dimensional, there are at most
three embeddings of $K=\mathbb Q(x,y)$ into
$\overline{\mathbb Q}_7$ with unit letters and unit $D_A$.
In particular, if all embeddings have these properties, then
$[K:\mathbb Q]\le3$.
\end{theorem}

\begin{proof}
The move $J_1$ reduces the negative residue to the positive one.
Use $S,I,T_1,T_2,J$ with unit pivots as in Sections~9 and~19.
These moves preserve the conditions on the letters and the determinant,
and carry the coefficient equations to equivalent ones.
They preserve $m^2\ne1$, since they keep or invert $m$.
It suffices to work with the logarithmic equations at each admissible
embedding. Their solutions in the given residue discs are unique by
Section~3, and the moves act invertibly on the residue points.
Thus distinct admissible embeddings still give distinct geometric
residue points in the new chart.

The census in Appendix~D has $428$ positive-dimensional fibres for
$\bar m=1$. The following representatives cover them by legal forward
words, recorded in \path{extension/curves/curve_certificate.json}.
For the first $404$ fibres the common curve is $XY=1$ in the
representative chart. In the table, all parameters except $m$ are
given by exact reference values whose reductions specify the chart.
In every row $m_*=1$.
\[
\begin{array}{c|c|c|c|c}
 & (\alpha_*,\beta_*,\gamma_*) & (B_*,C_*) & r_* &
 \text{free reference entries}\\ \hline
 \mathrm{I} &(0,1,d)&(1,c)&1/24+c^2/(2d)&d,c\\
 \mathrm{II}&(0,1,d)&(2,d-1/2)&1/24+(d-1/2)^2/(2d)&d\\
 \mathrm{III}&(1-b,b,1-b)&(p,-p)&1/24+p^2/(2(1-b))&b,p\\
 \mathrm{IV}&(1-b,b,1-b)&(-1/2,-1/2)&1/24+1/(8(1-b))&b\\
 \mathrm{V}&(1,0,1)&(1/2,1/2)&1/6&\text{none}
\end{array}
\]
In row I, the residue pairs $(d,c)$ are
\[
 (1,\{0,2,3,4\}),\qquad(2,\{0,1,3,4\}),\qquad
 (3,\{0,1,4,5\}),
\]
where the braces list the choices of the second entry.
In row II take $\bar d\in\{1,2,3\}$. In rows III and IV take
$\bar b=0$, and in row III take $\bar p\in\{0,1,2,1/2\}$.
Rows I and II cover $368$ fibres, and rows III--V cover $36$.
For any parameter vector in a representative class, take the free
reference entries from that vector itself, using $d=\gamma$,
$c=C$, $b=\beta$ and $p=B$ when indicated. Write $P_*$ for the
resulting reference vector.

\smallskip
\noindent\emph{Exact reference solutions.}
Put $E_1=\Psi_1-rD_A^3$ and $E_j=\Psi_j$ for $2\le j\le4$.
For each row the Laurent polynomial identities
\[
 E_j(P_*;T^{-1},T)=0\qquad(1\le j\le4)
\]
hold over $\mathbb Q$ with the free entries indeterminate.
For a direct finite verification, compute the $\Psi_j$ by Section~2,
multiply $E_1$ by $24d$ in rows I and II and by $24(1-b)$ in
rows III--V, taking $b=0$ in row V, and collect the coefficients of
$T^{k-i}$ from the terms $X^iY^k$. Each coefficient is zero.
The supplied verifier performs these polynomial operations over
$\mathbb Q$.

For every residue point of $XY=1$ in the admissible locus, these
identities apply at its logarithmic lift for $P_*$.
Indeed, write $y=1-x$. In rows I and II choose $y$ to be the
Teichm\"uller lift of its residue and set $x=1-y$. The two logarithmic
Nahm equations hold because $\log y=0$. In rows III--V choose $X$
to be the Teichm\"uller lift of its residue and set $Y=X^{-1}$.
Then $\log x=\log y$ and the reference matrix has both row sums one.
The determinant on the curve is $dX$ in rows I and II and
$(1-b)(1+X)(1+Y)$ in rows III--V, with $b=0$ in row V.
These are units.

\smallskip
\noindent\emph{The first nonzero displacement.}
Let $n$ be the minimum valuation of the coordinates of $P-P_*$.
We have $1\le n<\infty$, since $m\ne1$ even after the chart moves.
The vector $u=7^{-n}(P-P_*)\bmod7$ is nonzero. Its possible nonzero
coordinates in the five rows are, respectively,
\[
 (\alpha,\beta,m,B,r),\quad(\alpha,\beta,m,B,C,r),\quad
 (\alpha,\gamma,m,C,r),\quad
 (\alpha,\gamma,m,B,C,r),\quad
 (\alpha,\beta,\gamma,m,B,C,r).
\]
By the fixed-lift lemma of Section~3 the logarithmic lifts for $P$
and $P_*$ differ by a multiple of $7^{n+1}$. Subtract the coefficient
equations at these two lifts and divide by $7^n$. The residue $T=Y$
at every admissible embedding on this curve must satisfy
\[
 L_{j,u}(T)=
 T^{3j}\sum_i u_i\frac{\partial E_j}{\partial P_i}
     (\bar P_*;T^{-1},T)=0,\qquad j=1,2,3,4.
\]
In particular the same direction $u$ works at all such embeddings.
This argument allows arbitrary depth $n$.

The polynomials $L_{j,u}$ are computed by the recurrence in Section~2.
Equivalently, for a residue representative $q$ the $i$th derivative
is $(E_j(q+7e_i)-E_j(q))/7\bmod7$ by integrality.
Enumerate the directions by setting the first nonzero coordinate to
one. Take the gcd of the four polynomials, remove all factors $T,T+1$,
and sum the degrees of its distinct irreducible factors. No direction
gives four zero polynomials. The counts by number of roots in
$\overline{\mathbb F}_7$ are
\[
\begin{array}{c|rrrr}
 &0&1&2&3\\ \hline
 \mathrm{I},\mathrm{II}&91976&457&2&1\\
 \mathrm{III},\mathrm{IV},\mathrm{V}&167263&727&79&0 .
\end{array}
\]
There is also a check for isolated points away from the curve.
Remove the factors supported on
$XY(1+X)(1+Y)D_A(XY-1)=0$ from each reduced $E_j$ and intersect the
remaining equations, discarding points on that divisor.
The only nonempty case is row I with $(\bar d,\bar c)=(1,4)$.
It has two further points $(X,Y)=(1,2),(2,5)$ and at most one
curve point in each direction. Thus no representative contributes
more than three points in total.

\smallskip
\noindent\emph{The other $24$ fibres.}
Their representatives have $(\bar\alpha,\bar\beta,\bar\gamma,
\bar m,\bar B,\bar C)=(1,0,1,1,0,0)$ and
$z=24\bar r\in\{0,2,3,4,5,6\}$. The reduced first equation is
$x+y=z$. Write
\[
 (\alpha,\beta,\gamma,m,B,C)=(1,0,1,1,0,0)+7(a,b,d,M,U,V).
\]
With $u=x(1-x)$, $w=y(1-y)$, $s=1-2x$, $t=1-2y$, the expansions
of Section~6 give the reductions of $48\lambda_2/7$ and
$-5760\lambda_3/7$ as
\[
 L=u(2U-as)+w(2V-dt),\qquad
 R=us+wt+5(au^2+dw^2)+10buw.
\]
Substitute $y=z-x$. If $L$ is nonzero, its degree is at most three.
If $L=0$ identically, use $R$, removing its factors at
$x,y\in\{0,1\}$. The only cases in which $R$ is identically zero
or the remaining degree exceeds three are listed below, together
with the reduction $W$ of $\lambda_4/49$.
\[
\begin{array}{c|c|c}
 z&(a,b,d,U,V)& W \\ \hline
 0&(1,6,1,5,5)&6x^2\\
 2&(6,1,6,5,5)&6(x-1)^2\\
 3,6&(0,b,0,0,0),\ b\ne0&2b^2uwst
\end{array}
\]
For this small table, enumerate $a,d,U,V$ in $\mathbb F_7$ and retain
the zero polynomials $L$, then vary $b$. To verify the last column,
$\Psi_4$ vanishes identically at the product and all its parameter
derivatives there are divisible by $7$, so $\Psi_4/49\bmod7$ depends
only on these first digits. Evaluate it at the integer representatives
for each $M\in\mathbb F_7$ and multiply by
$(1-x)^{12}(1-y)^{12}$, which is $D_A^{-12}$ modulo $7$.
This gives the displayed polynomials for every $M$.
Their permitted roots number at most two. This completes the
count in all $428$ fibres. Distinct admissible embeddings have distinct
residues by Lemma~3.2, proving the assertion.
\end{proof}

The program \path{extension/curves/verify_curves.py} verifies the
reference identities, chart coverage, projective counts, isolated
points and product calculations by exact arithmetic, using the census
of the preceding finite-fibre theorem.
\subsection{Excluding a third embedding on the curves}
\label{sec:curve-triples}

\begin{theorem}[Two admissible embeddings on the curves]
\label{thm:curve-triples}
Under the hypotheses of Theorem~\ref{thm:curve-pm1} there are at most
two embeddings with unit letters and unit $D_A$.
\end{theorem}
\begin{proof}
Use the representatives and notation of that theorem. The admissible
embeddings form a Frobenius-stable set with distinct reductions. We
treat the three ways in which the preceding count could give three
points.

\smallskip
\noindent\emph{Two isolated points.}
In row I at $(\bar d,\bar c)=(1,4)$ a triple must consist of the
isolated pair $(1,2),(2,5)$ and a point $(1/t,t)$ with
$t\in\mathbb F_7\setminus\{0,-1\}$. For each of the five choices
the seven parameter columns of $J_S$ have rank seven.
The vector
\[
 P_0=(0,1,1,1,1,1/2,1/6)
\]
has the given reduction. It is a reference solution on the curve.
For the isolated pair take $(x,y)=(u,u-1)$ with $u^2=2$. These
points satisfy the signed Nahm equations. At $P_0$, substituting
$X=-2-2Y$ into $E_1,\ldots,E_4$ and reducing modulo $2Y^2-1$
gives four zero remainders. The two resulting points reduce to
the isolated pair. Hence $P_0$ solves all twelve equations.
Uniqueness by Theorem~3.4 forces $m=1$, a contradiction.

\smallskip
\noindent\emph{Three points on $XY=1$.}
The only direction allowing three roots occurs in row II at
$\bar d=2$. In the full parameter order the direction and the
polynomial of $T=Y$ are
\[
 \eta=(0,1,0,3,4,2,5),\qquad
 (T-3)(T^2+T-1).
\]
Let $S$ be this set of roots, with $X=1/T$, and write $Q(d)$ for
the exact reference vector of row II. Put
\[
 H(d,h)=F_S(Q(d)+h\eta).
\]
We use integral power series in $d-2,h$ on the open residue disc.
To see integrality, take the logarithmic lift at $Q(2)$, displace its
two coordinates by $7v_1,7v_2$ and divide the logarithmic equations
by $7$. Their coefficients are integral since the constant logarithms
belong to $7W_q$ and $7^{k-1}/k\in\mathbb Z_7$ for $k\ge1$.
Their Jacobian in $v_1,v_2$ is invertible. The formal implicit
function theorem therefore gives integral series for these variables.
They converge when $d-2,h\in7\mathbb Z_7$ and yield the unique lifts.
The coefficient equations are integral there by Lemma~3.1.

We have $H(d,0)=0$ identically and $J_S\eta=0$ modulo $7$.
Consequently there are integral vectors $A_0,A_1,A_2$ such that
\[
 H(d,h)\equiv h\{7A_0+(d-2)A_1+hA_2\}\pmod{49h}
 \qquad(d-2,h\in7\mathbb Z_7).
\]
Modulo $7$ the three vectors $A_0,A_0+A_1,A_0+A_2$ are computed by
\[
 7^{-3}H(2,49),\quad 7^{-3}H(9,49),\quad 7^{-2}H(2,7),
\]
respectively. Order the rational point first, then the quadratic
point using basis $1,(T-2)/2$ over $\mathbb F_7$, and within each
point take the equations in increasing order. The row
\[
 w=(0,5,6,0,0,0,3,0,1,0,4,0)
\]
satisfies
$wJ_S=0$, $wA_1=wA_2=0$, and $wA_0=1$ modulo $7$.
At a putative zero choose $d=\gamma$, and let $n$ be the first
displacement valuation from $Q(d)$. Then
$P=Q(d)+h\eta+7^{n+1}v$ with $v_7(h)=n\ge1$.
The first-digit formula of Theorem~3.4 gives
\[
 7^{-n-1}w F_S(P)\equiv 7^{-n}h\ne0\pmod7,
\]
a contradiction at every depth.

\smallskip
\noindent\emph{The product representatives.}
Use the two polynomials $L,R$ of Theorem~\ref{thm:curve-pm1}
together with $W=\lambda_4/49\bmod7$. In the six first digits
$(a,b,d,M,U,V)$ the polynomial $W$ has total degree at most two.
Indeed $\Psi_4$ vanishes at the reference vector and its first
derivatives there are divisible by $7$. Taylor expansion modulo
$343$ leaves just the linear and quadratic terms. The factor
$D_A^{-12}$ can be reduced at the reference vector.
Thus $W$ is determined by evaluating at $0$, the six unit vectors
$e_i$, and the $21$ sums $e_i+e_j$ with $i\le j$.

After substituting $y=z-x$, take the gcd of $L,R$ and remove all
factors supported at $x,y\in\{0,1\}$. Retain the five-tuples
$(a,b,d,U,V)$ with zero gcd polynomial or at least three distinct
permitted roots. For each, intersect also with $W$ at the seven
values of $M$. The columns on the right count the resulting
six-tuples by number of distinct permitted roots.
\[
\begin{array}{c|r|rrr}
 z&\text{retained five-tuples}&0&1&2\\\hline
 0,2&1&7&0&0\\
 3,6&26&161&14&7\\
 4,5&20&112&14&14
\end{array}
\]
Each row gives the counts for each listed $z$ separately.
This excludes the last possibility for three points.
The script \path{extension/finite/curve_triples.py} verifies the
minors, the common row $w$, and all product evaluations. The records
are in \path{extension/finite/curve_triples.json}.
\end{proof}
\subsection{The corner for $m\equiv\pm1\pmod7$}
\label{subsec:corner-pm1}

\begin{theorem}[The corner at the two exceptional unit residues]
\label{thm:corner-pm1}
Let $\alpha,\beta,\gamma,m,B,C$ be rational and $7$-integral, with
$\beta\equiv0$ and $m\equiv\pm1\pmod7$. Suppose that $(x,y)$
satisfies the signed Nahm equations, $D_A\ne0$ and
$\Psi_2=\Psi_3=\Psi_4=0$.
If some embedding of $K=\mathbb Q(x,y)$ into
$\overline{\mathbb Q}_7$ has unit letters and $v(D_A)>0$,
then every embedding with unit letters has $v(D_A)>0$ and there
are at most three such embeddings.
In particular, if all embeddings have unit letters, then
$[K:\mathbb Q]\le3$.
\end{theorem}

\begin{proof}
By $J_1$ we may take $\bar m=1$. Use the notation of Section~6,
so that $h=\alpha+X$, $k=\gamma+Y$, $D_A=hk-m\beta^2$.
At an embedding with unit letters and $v(D_A)>0$,
Steps~1--3 of Proposition~6.1 use only the invertibility of $m$
at $7$. The universal calculation of Lemma~6.A with $m$ indeterminate
is included in \path{extension/curves/verify_corner.py}.
In particular $\beta\ne0$ (if $\beta=0$ and $h=k=0$, then $D_A=0$),
$s=v(\beta)\ge1$, $v(h),v(k)\ge s$, and
$\bar\alpha,\bar\gamma\in\{3,5\}$.

Put $H=h/\beta$, $J=k/\beta$ and use the two logarithms $F_i$
and constants $\Lambda_i$ of that proof. We have
$v(\Lambda_i)\ge2s$. The functions $2F_i/\beta^2$ in $H,J$
are restricted power series over $\mathbb Z_7$ on the closed unit
bidisc. Indeed, after division the higher pure terms of degree
$n\ge3$ have coefficients of valuation at least
$(n-2)s-v_7(n)$ and the higher coupling terms of degree $n\ge2$
at least $(n-1)s-v_7(n)$. Both lower bounds are positive
and tend to infinity. The reductions are
\[
 H^2+2J+\mu_1,\qquad J^2+2H+\mu_2,\qquad
 \mu_i=\overline{2\Lambda_i/\beta^2}\in\mathbb F_7 .
\]
Also $\Psi_j/\beta^{3j}$ reduces to
$f_j=\bar\Phi_j(H,J,1)$ for $j=2,3$.
For all four pairs $(\bar\alpha,\bar\gamma)$, direct polynomial
calculation gives
\[
 \operatorname{Res}_J(f_2,f_3)=6(H^3-1)^{18},\qquad
 \gcd\bigl(f_2(w,J),f_3(w,J)\bigr)=(J-w^2)^2
 \quad(w=1,2,4).
\]
Thus $(\bar H,\bar J)=(w,w^2)$, and the logarithms force
$(\mu_1,\mu_2)=(-3w^2,-3w)$. This fixes the same $w$ at every
such embedding. Eliminating $J$ from the reduced logarithms gives
\[
 (H^2-3w^2)^2+8H-12w=(H-w)^3(H+3w).
\]
The local length at $(w,w^2)$ is exactly three since $4w\ne0$.
Translate the two divided series by any integral lift of $(w,w^2)$.
The complete Nakayama argument of Lemma~5.3(b) bounds their
common zeros in this residue disc by three. The change
$(X,Y)\mapsto(H,J)$ is injective.

Finally, when $\bar\alpha,\bar\gamma\in\{3,5\}$ and
$\bar\beta=0$, the three reduced polynomials
$\bar\Psi_2,\bar\Psi_3,\bar\Psi_4$ have no common zero off
$XY(1+X)(1+Y)(X+\bar\alpha)(Y+\bar\gamma)=0$.
Here is the finite check, also in \path{verify_corner.py}.
For each of the $4\cdot49=196$ choices of the two diagonal
residues and the two shifts, remove all powers of the six excluded
factors from each polynomial. Take the gcd of the three pairwise
resultants in $Y$ and remove all powers of
$X$, $1+X$ and $X+\bar\alpha$. The result is a nonzero constant
in every case. This excludes all embeddings with unit letters and
unit determinant, as required.
\end{proof}
\subsection{Singular determinants with nonzero determinant cubic}
\label{sec:extra-centres}

\begin{theorem}\label{thm:ordinary-centres}
Let $m\equiv 1\pmod7$, $m\ne1$, and impose the signed equations,
unit-letter and coefficient hypotheses of
Theorem~\ref{thm:allm-finite-pm1}, omitting the determinant,
finiteness and scalar integrality requirements. Thus the matrix and
the two vector shifts are integral at seven, $D_A\ne0$ in $K$,
$\lambda_1=r\in\mathbb Q$ and $\lambda_2=\lambda_3=\lambda_4=0$.
Suppose $\bar\beta\ne0$ and
\[
  (\bar\alpha,\bar\beta,\bar\gamma)\notin
   \{(0,1,0),(1,-1,1)\}.
\]
If the determinant cubic has a repeated admissible root,
suppose also that the four letters are global units.
Then $[K:\mathbb Q]\le3$. For $m\equiv-1\pmod7$, $m\ne-1$,
the same assertion applies with the residue and root tests made
after $J_1$.
\end{theorem}

\begin{proof}
Use Sections~3 and~5 with $m$ integral at seven and a unit.
The divided identities and conic divisibilities hold with $m$
indeterminate by Section~\ref{sec:seven}. In the slice $\bar m=1$,
of the $294$ coupled residues, the two excluded triples are exactly
those with identically vanishing determinant cubic. There are
$16$ residues with no admissible root, $254$ with simple admissible
roots and $22$ with a repeated admissible root.

\paragraph{Simple roots.}
There are $202,82,36$ simple closed points of degrees $1,2,3$,
respectively. All $15\,680$ pairs of a point and shift residues
satisfy (F1)--(F7) of Lemma~5.5. The successive exclusions in
Proposition~5.7 have counts $14\,202,770,708$. Thus for integral
$r$ all embeddings have unit determinant and
Theorems~\ref{thm:finite-quartic-rigidity} and~\ref{thm:curve-pm1}
apply.

If $r$ has a pole, Propositions~5.8 and~5.9 give $v_7(r)=-1$ and
ramification index three. With $r'=7r$, the counts of configurations
$(\bar\alpha,\bar\beta,\bar\gamma,\bar B,\bar C,\bar r')$
by degrees of possible centres are
\[
\begin{array}{c|rrrr}
  &\varnothing &(1)&(1,1)&(2)\\\hline
  \text{after Proposition 5.9} &77\,990&1184&80&126 .
\end{array}
\]
A single rational centre suffices by Lemma~5.3. We exclude the
last two columns by one further calculation.

\paragraph{One further digit at a ramified point.}
Fix one of the $160$ rational or $126$ quadratic centres in these
columns. Work over the unramified quadratic extension with ring
$W=\mathbb Z_7[i]$, $i^2=-1$, using the rational subring at rational
centres. Let $X_T,Y_T$ be the Teichm\"uller lifts and
$\eta=Y-Y_T$. In the notation of Proposition~5.9 take a lift $w$
of
\[
 \overline{\eta^3/7}
 =-\frac{\bar a_2-\bar a_1\,\partial_s\bar\Phi_2(0)/
                  \partial_s\bar\Phi_1(0)}{\bar c_3}\ne0.
\]
Choose $\pi$ with $\pi^3=7w$ and $\eta\equiv\pi\pmod{\pi^2}$.
This is possible by extracting the cube root of a principal unit.
Use the order with $\operatorname{ord}(\pi)=1$.

Enumerate the $7^4$ lifts of $(\alpha,\beta,\gamma,m)$ modulo
$49$, taking the representatives in $[0,48]$. For each lift
compute $X',Y'$ with the prescribed constant and first $Y$ digits
satisfying $\Phi_1=\Phi_2=0\pmod{\pi^7}$.
Here and in the calculation the $\Phi_i$ are the principal-part
equations of Lemma~5.3. The following precision argument explains
why the calculation applies to all higher digits.

Changing the four parameters by multiples of $49$ changes either
principal-part equation by a multiple of $\pi^7$, since raising
$1+\pi z$ to the seventh power twice gives $1\pmod{\pi^7}$.
For fixed representatives eliminate $X$ by the first equation,
whose derivative is a unit. The resulting series in $\eta$ has
orders of its first three coefficients at least three and unit
cubic coefficient, by (F7). At any two arguments congruent to
$\pi$ modulo $\pi^2$ its divided difference has order exactly
two, from the cubic term. Therefore two approximate solutions
agree modulo $\pi^5$ in $Y$ and hence in $X$. The script checks
both residuals to order at least seven. It obtains the approximations
by correcting $X$ with $Y$ fixed and then correcting $Y$ along the
first equation. All computations use the ring
$W[\pi]/(7^4,\pi^3-7w)$.

It suffices to test
\[
 G_1=7R-r'D_A^3,\qquad \Psi_2
 \qquad\pmod{\pi^8}
\]
at these approximations, using only residue representatives for
$B,C,r'$. Indeed $D_A$ has order two by Lemma~5.6 and $R$ has
order three at a solution. Write $\Delta$ for change to the
representatives and their approximations. Then
$\operatorname{ord}(\Delta D_A)\ge5$ and
$\operatorname{ord}(\Delta R)\ge5$, since the shift-dependent
part of $R$ is divisible by $D_A$. Thus $\Delta G_1$ has order at
least eight. In the identity
\[
 \Psi_2=\tfrac{36}{5}R^2+D_A R A_G+D_A^2 J_2
\]
we have $\operatorname{ord}(A_G)\ge1$ and
$\operatorname{ord}(J_2)\ge2$ by (F3), (F6) and the expansion
preceding Proposition~5.7. Also
$\operatorname{ord}(\Delta A_G)\ge3$ and
$\operatorname{ord}(\Delta J_2)\ge4$.
For the latter, $J_2$ vanishes identically in the shifts at the
reduced centre by conic divisibility, so its two shift derivatives
have positive order. These estimates give
$\operatorname{ord}(\Delta\Psi_2)\ge8$.

The table counts pairs of a centre and a matrix lift passing the
successive tests. The last column imposes both equations.
\[
\begin{array}{c|r|r|r|r}
 \deg &\text{tested}&G_1\equiv0\ (\pi^7)&
 G_1\equiv0\ (\pi^8)&\text{both}\ (\pi^8)\\\hline
 1&384\,160&54\,880&21\,952&0\\
 2&302\,526&6\,174&0&0
\end{array}
\]
This proves the assertion for simple roots.

\paragraph{Repeated roots.}
Each of the $22$ residues has just one admissible root, rational.
For $16$ it has multiplicity two and the pair of local length and
order of $D_A$ is $(4,3)$. For six it has multiplicity three
and the pair is $(5,4)$. Thus Proposition~5.10 applies with
the corresponding local length, since the terms dropped there have
order at least six. The caps for integral $r$ are $3$ in $672$
and $4$ in $406$ cases. For a scalar pole the four norms force
degree three even allowing length five. For integral $r$ the same
norm enumeration as in Proposition~5.10 gives maximum three for
$7528$ configurations and six for $18$. In every one of the latter,
a degree above three requires using the single determinant-unit
quadratic point of Lemma~\ref{lem:repeated-quadratics}. This would
force $m=1$. Finally $J_1$ preserves the unit conditions and is
invertible on the residue discs, proving the negative-slice assertion.
\end{proof}

The residue, norm and first-digit calculations are reproduced by
\path{extension/centres/verify_centres.py} and
\path{extension/centres/ramified.cpp}.
\subsection{Transport of the fifth and sixth coefficients}
\label{sec:six-moves}
\begin{lemma}[Coefficient transport through order six]
\label{lem:six-moves}
For indeterminate $m$, the table of Section~9 holds through
$j=6$ as rational function identities wherever the moves and
coefficients are defined.
\end{lemma}
\begin{proof}
Use $s=\sqrt\varepsilon$ and the formal Gaussian convention of
Section~2. For exchange, permute the two fluctuations and multiply
them by $\sqrt m$. This gives the transformed covariance and scales
$U_n$ by $m^{-n/2}$. For $J_1$ the new Hessian is $-H$.
Substitute $w'=iw$ with $i^2=-1$. Since
$P_k(-1-X)=(-1)^{k+1}P_k(X)$ for $k\ge1$, the vertex formula gives
\[
 U_n'(iw)=(-i)^nU_n(w)+\mathbf 1_{n=2}/12.
\]
Indeed the two terms with $P_0$ are the linear term, corrected by
the transformed shift, and the constant in order two. These
calculations give the stated rows for $S,J_1$.

For $T_1$ put $a=\alpha$, $h=a+X$ and $W=m\beta w_2$.
Condition on $w_2$. The two first-coordinate Gaussian means
and variances, before and after $T_1$, are
\[
 (-W/h,1/h),\qquad (-XW/h,-aX/h).
\]
The second-coordinate marginal is the same, since the Schur
complement $m(\gamma+Y)-m^2\beta^2/h$ is unchanged.
These formal conditioning rules follow by completing the square.

Let $L(W)$ and $L'(W)$ be the averages of the exponential of the
first-coordinate vertices with these two Gaussian laws, using
$(X,B)=(X,0)$ and $(-1-1/X,1/2)$ respectively. Then
\[
 L'(W)=\exp(s^2/24)L(W)\pmod{s^{13}}.
\]
Here is a short polynomial verification. If $u_n$ denotes the
first-coordinate vertex, compute $F_0=1$ and
$nF_n=\sum_{k=1}^n k u_k F_{n-k}$ through $n=12$.
For each monomial of fluctuation degree $k$, use the moment
\[
 \sum_{l=0}^{\lfloor k/2\rfloor}
 \frac{k!}{2^l l!(k-2l)!}\,\mu^{k-2l}v^l
\]
with the indicated mean $\mu$ and variance $v$. Multiplying both
sides by $X^{36}h^{36}$ and writing $a=h-X$ gives equal polynomials
in $X,h,W$ at each order. The script
\path{extension/finite/fifth_moves.py} performs these operations
over $\mathbb Q$.

Reintroduce $B$. Completing the linear terms in the first Gaussian
replaces $W$ by $W+sB$ in both averages. With
$Q=sBW+s^2B^2/2$ the extra factors are
$\exp(Q/h)$ and $\exp(-XQ/(ah))$ respectively.
The change of $C$ contributes $\exp(sBW/a)$ to the transformed
average. The ratio of the full conditional averages is therefore
$\exp(s^2(1/24-B^2/(2a)))$ through the required order.
It is independent of $w_2$. Averaging in $w_2$ and taking the formal
logarithm gives the row for $T_1$.

Conjugating $T_1,J_1$ by exchange gives $T_2,J_2$. Composing
$J_1,J_2$ gives $J$. Applying $T_1$, then $T_2$, then $J$ gives
$I$, including its scalar shift. The intermediate pivots can be
assumed nonzero for the rational function calculation. Clearing
denominators extends each identity to the domain of its final
formulas.
\end{proof}
\subsection{Repeated determinant roots without a global norm condition}
\label{sec:local-repeated}

\begin{theorem}
\label{thm:repeated-local}
In Theorem~\ref{thm:ordinary-centres} the global unit hypothesis
at repeated roots can be omitted. At a double admissible root
no embedding with unit letters can have $v(D_A)>0$.
\end{theorem}
\begin{proof}
Apply $J_1$ first for the negative residue. Use the principal-unit
equations of Lemma~5.3. Eliminate $X$ by $\Phi_1=0$ and write
$f(t)=\Phi_2$ on that branch, $t=Y-Y_T$. The derivative for
elimination is a unit since $\bar\beta\ne0$ and $\bar D_A=0$.
At each of the sixteen double-root residues write $R=\Psi_1$. Direct substitution gives
\[
 v(f(0))=1,\qquad
 \operatorname{ord}_t\bar f=4,\qquad
 \operatorname{ord}_t\bar D_A=3,\qquad
 \operatorname{ord}_t\bar R=4,\qquad
 R(0)\equiv0\pmod{49}.
\]
For the first check, $f(0)/7$ modulo seven is
$\bar a_2-\bar a_1\partial_s\bar\Phi_2(0)/\partial_s\bar\Phi_1(0)$
in the notation of Proposition~5.9. The orders are computed on
the first principal-unit curve, with all $49$ shift residues for
$R$. For the last congruence evaluate $R$ at integer residue
representatives of the matrix and the point, leaving $B,C$
indeterminate. All coefficients vanish modulo $49$, and all eight
partial derivatives in the parameters and point coordinates vanish
modulo $7$. Hence the congruence holds at the actual lifted centre.
At a root the first two checks force $v(t)=1/4$, so
$v(D_A)=3/4$ and $v(R)=1$. This would give $v(r)=-5/4$, impossible
for rational $r$.

These checks are in \path{extension/finite/repeated_tests.py}.

At a triple root the matrix residue is one of
\[
 (2,\pm2,6),\quad (4,\pm1,4),\quad (6,\pm2,2).
\]
Here the four letters are automatically global units.
Indeed at each of the six triples both diagonal entries avoid
$0,1$ and
\[
 (\bar\alpha-e)(\bar\gamma-f)\ne\bar\beta^2
                 \qquad(e,f\in\{0,1\}).
\]
Take an arbitrary finite valuation $v$ on $K$. If both $v(x)$
and $v(y)$ are nonzero, then $v(1-x)=e v(x)$ and
$v(1-y)=f v(y)$ with $e,f\in\{0,1\}$. The signed equations give
$(\alpha-e)(\gamma-f)=m\beta^2$, contradicting the displayed
inequality upon reduction at seven. If exactly one valuation is
nonzero, the corresponding diagonal entry must be $0$ or $1$.
If both are zero, the other two vanish by the signed equations.
This proves the assertion about units. Theorem~\ref{thm:ordinary-centres} therefore applies directly
at triple roots. If a double root occurs in the residue polynomial,
the singular embeddings are excluded as above and the
determinant-unit bounds of Theorems~\ref{thm:finite-quartic-rigidity}
and~\ref{thm:curve-pm1} apply.
\end{proof}
\subsection{Poles of the vector shift with unit coupling}
\label{sec:coupled-polar}

Use the coordinates of Section~7 with $m\equiv1\bmod7$,
$m\ne1$, integral matrix entries and $\bar\beta\ne0$. Put
$k=-\min(v_7(B),v_7(C))>0$.
When $7^{2k}r$ is integral, write
\[
 (u,v)=\overline{7^k(B,C)},\qquad \rho=\overline{7^{2k}r}.
\]
Normalize the first nonzero entry of $(u,v)$ to one, scaling $\rho$
by the square of the same multiplier. Let $\mathcal P$ consist of
the six-tuples $(\bar\alpha,\bar\beta,\bar\gamma,u,v,\rho)$
for which the three polynomials in Lemma~7.5(a) preceding $Q_{4,5}$
have a common curve off $X(1+X)Y(1+Y)D_A=0$.
Membership is taken to be false if $7^{2k}r$ is nonintegral.

\begin{theorem}\label{thm:coupled-polar}
Assume the signed Nahm equations with clearing exponent prime to seven,
$D_A\ne0$, $\lambda_1=r\in\mathbb Q$ and
$\lambda_j=0$ for $2\le j\le5$.
Outside $\mathcal P$ no embedding with unit letters has unit
determinant. Outside $\mathcal P$, if the determinant cubic is
nonzero modulo seven and the four letters are global units, then
$[K:\mathbb Q]=3$.
The set $\mathcal P$ has $126$ elements.
\end{theorem}
\begin{proof}
At a determinant-unit embedding with unit letters, the proof of
Theorem~7.1(i) forces $7^{2k}r$ integral and the four equations
of Lemma~7.5(a). The fifth equation further forces $Q_{5,6}=0$.
Indeed the shift degree is at most six by connectedness as in
Lemma~7.3. By Lemma~\ref{lem:integral-fifth}, coefficients of shift
degree at most four have at worst a simple pole at seven. Those of
degree five and six are integral. To see this, separate the shift
leaves in the exponential. Their factorial is a unit, and at most
five units of vertex order remain. A possible denominator divisible
by seven comes only from a seventh power in $U_5$ paired with five
shift leaves. A cycle of the seven legs acts freely on the pairings,
since an invariant pairing could neither join these legs to the
fixed legs nor pair all seven internally. The logarithm uses only
integral lower moments and denominators prime to seven.
Thus on multiplying $\Psi_5$ by $7^{6k}$ only its leading shift
part can survive, proving the assertion since $D_A$ is a unit.

The calculation of Lemma~7.5(a) at $\bar m=1$ gives
\[
\begin{array}{c|rrr}
 &\text{empty}&\text{one rational point}&\text{curve}\\\hline
 E_0,Q_{2,3},Q_{3,4}&15452&886&126
\end{array}
\]
Of the $886$ points, $222$ satisfy $Q_{4,5}=0$ and none satisfies
both further equations. The curves are $X+Y+1=0$, $XY-1=0$ and
$XY+X+Y=0$, each in $42$ fibres.
These counts are obtained by removing the excluded factors and
solving the remaining polynomials over the algebraic closure as in
Section~7. The exact list is in \path{extension/shifts/polar_curves.json}.

At a singular embedding the proof of Theorem~7.1(ii),(iii) applies.
Indeed the weighted identities are symbolic, Lemma~7.4 is independent
of the slice, and the two checks of Lemma~7.5(b),(c) hold here.
In detail, there are $666$ admissible soft points off the cubic,
with no common projective zero in any of the tests. The low-degree
terms vanish, and the congruence holds for all $292$ nonconstant
cubics. These computations use \mbox{\texttt{shift\_poles.py 1}} and
\path{extension/shifts/verify_shifts.py}.

For a nonzero determinant cubic all embeddings therefore reduce to
one rational point, namely the unique soft point if the roots are
simple, or the unique admissible repeated root otherwise. The local
lengths are $3,4,5$ according as the root is simple, double or triple,
by the calculations in Theorem~\ref{thm:ordinary-centres}. Hence
$n=[K:\mathbb Q]\le5$ by Lemma~5.3. Both $X$ and $1+X$ are
global units. Their residues at this point have $n$th powers in
$\{1,-1\}$. At least one of these two residues is outside
$\{1,-1\}$, so $3\mid n$. This proves the bound.
\end{proof}
\subsection{The nineteen curves at a pole of the shifts}
\label{sec:shift-curves}
\begin{theorem}
\label{thm:shift-curves}
Let $m\equiv\pm1\pmod7$, $m^2\ne1$ and
$\alpha,\beta,\gamma,m\in\mathbb Q\cap\mathbb Z_7$,
$\bar\beta=0$. Let $B,C,r\in\mathbb Q$ with
$\min(v_7(B),v_7(C))<0$. Assume the signed equations with a
clearing exponent prime to seven and
$\lambda_1=r$, $\lambda_2=\lambda_3=\lambda_4=0$.
Then there is at most one embedding with unit letters and unit $D_A$.
\end{theorem}
\begin{proof}
Use $J_1$ if needed to put $\bar m=1$. At a determinant-unit
point only the case $v_7(B)=v_7(C)<0$ is possible. Indeed, the
highest shift degree in $\lambda_j$ is at most $j+1$, by
Lemma~7.3, and the cubic term for a single dominant shift is
nonzero by the formula below. Put
\[
 h=1/B,\quad w=C/B,\quad p=2rh^2,\quad
 T=1/(\alpha+X),\quad U=1/(\gamma+Y).
\]
The first equation makes $p$ integral. Multiply each $\Psi_j$ by
$h^{j+1}$ after substituting $(B,C)=(1/h,w/h)$, subtracting
$pD_A^3/2$ at $j=1$. Write $G_j$ for the resulting integral
equations. At $\bar\beta=0$, $\bar m=1$, $\bar h=0$, vanishing
at a determinant-unit point is equivalent over $\mathbb F_7$ to
\[
 T+w^2U=p,\qquad
 f_j(\alpha,T)+w^{j+1}f_j(\gamma,U)=0\quad(2\le j\le4),
\]
where $f_1(a,T)=T/2$ and
\[
 f_j(a,T)=
 -\frac{T(1-aT)(1+(1-a)T)}{j+1}\frac{\partial f_{j-1}}{\partial T}.
\]
These formulas follow by taking the highest shift terms in the
scalar Wick calculation of Section~2.

Substitute $U=(p-T)/w^2$ and take the gcd of the last three
polynomials, removing the factors of
$T(1-\alpha T)(1+(1-\alpha)T)U(1-\gamma U)(1+(1-\gamma)U)$.
Of the $2058$ classes $(\alpha,\gamma,w,p)$, $2009$ are empty,
$30$ yield a linear polynomial and $19$ give three zero polynomials.
For every nonempty class with both diagonal residues outside
$\{0,1\}$, either both belong to $\{2,4,6\}$ or both to $\{3,5\}$.

By the chart formulas, the $19$ curves reduce to the three
representatives $(a,1-a,1,0)$ for $a=0,2,3$, accounting for
$4,9,6$ classes respectively. The chart words use $S,J,T_1,T_2$
with unit pivots. In these moves the leading $B$ remains nonzero
after normalization since the two leading shifts are nonzero and
$\bar\beta=0$. Thus $m^2\ne1$, the pole condition and the unit
conditions are preserved. In each representative $Y=-1-X$ in the
residue field.

\smallskip
\noindent\emph{Two exact families.}
Keep $\alpha,\beta$ fixed and put $\gamma_*=1-\alpha+2\beta$.
At $m=1$, $\gamma=\gamma_*$, the logarithmic lifts over
$Y=-1-X$ satisfy $y=1/x$. Indeed $x$ solves the scalar logarithmic
equation of exponent $\alpha-\beta$, which has unit derivative
in the indicated residue disc. Its inverse then satisfies the second
equation. On $Y=-1-X$ at these parameters the following identities
hold over $\mathbb Q$:
\begin{enumerate}
\item $G_j=0$ for $w=1,h=p=0$, with $\alpha,\beta$ indeterminate.
\item If $\alpha=\beta$, then $G_j=0$ for $w=1-h/2,p=h^2/6$
with $h,\beta$ indeterminate.
\end{enumerate}
For the first identity take $C=B$ in Section~2. The degree in $B$
of $\Psi_j$ is then at most $j$. For the second take $C=B-1/2$.
The same calculation gives $\Psi_1=D_A^3/12$ and
$\Psi_2=\Psi_3=\Psi_4=0$. Both reductions use
$D_A=-(\alpha+X-\beta)^2$.

For $a=2,3$ use the five displacements
\[
 (\gamma-\gamma_*,\ m-1,\ w-1,\ h,\ p).
\]
For $a=0$ use instead
\[
 (\gamma-\gamma_*,\ m-1,\ w-1+h/2,\ h(\alpha-\beta),\ p-h^2/6).
\]
Indeed, at $\gamma=\gamma_*,m=1,w=1-h/2,p=h^2/6$ the equations
on the inverse line are divisible by $h(\alpha-\beta)$ by the
two identities. This division is over $\mathbb Z_{(7)}$, since
each of the two factors is monic in a distinct variable.

Let $n$ be the least valuation of these five entries. It is positive
and finite since $m\ne1$. The logarithmic lift changes by a multiple
of $7^{n+1}$ when $\gamma,m$ are replaced by $\gamma_*,1$,
by Theorem~3.4 applied to the matrix parameters. Divide the equations
by $7^n$ and reduce. The resulting four polynomials in $X$ are
linear in the reduced displacement. The columns are the derivatives
in $\gamma,m,w,h,p$ at the representative with $Y=-1-X$, with
one change for $a=0$. In that case the fourth column is the
reduction of the quotient just described, equivalently
$(\partial_\alpha-\partial_\gamma)
 (\partial_h-\tfrac12\partial_w)G_j$ at the representative.
Thus the same nonzero direction works for every chosen point.

Enumerate directions by taking the first nonzero entry to be one.
Take the gcd of the four polynomials, removing the factors
$X,1+X,a+X$. No direction gives the zero polynomial. The counts
by number of distinct roots are
\[
\begin{array}{c|rr}
 a&0&1\\\hline
 0&2796&5\\
 2&2797&4\\
 3&2790&11
\end{array}
\]
This permits at most one geometric residue point. Uniqueness of
the logarithmic lift gives the claimed bound. The computations
are verified by \path{extension/finite/shift_curves.py}, with
records in \path{extension/finite/shift_curves.json}.
\end{proof}
\begin{theorem}[Unit determinants at a pole of the shifts]
\label{thm:coupled-shift-curves}
The conclusion of Theorem~\ref{thm:shift-curves} holds for every
$7$-integral $\beta$.
\end{theorem}
\begin{proof}
Take $\bar m=1$ after $J_1$, and suppose $\bar\beta\ne0$.
For a common scale $L$ with
$v_7(L)=\min(v_7(B),v_7(C))$ put
$(u,v)=(\overline{B/L},\overline{C/L})$ and
$\rho=\overline{r/L^2}$. The first equation makes $r/L^2$ integral
in the presence of a determinant-unit point.
Choose $L$ so the first nonzero entry of $(u,v)$ is one.

The census of the three leading equations in
\path{extension/shifts/verify_shifts.py}, using
\path{code/shift_poles.py} at $m=1$, covers
$294\cdot8\cdot7=16\,464$ classes.
There are $15\,452$ empty fibres, $886$ single rational points and
$126$ curves. Normalize each curve by the moves $S,J,T_1,T_2,I$
of Section~9 with unit pivots. On the leading shifts these moves
use their linear parts, and on $\rho$ they retain the terms of
weight two in $B,C,r$, of respective weights $1,1,2$. After each
move divide the leading vector by its first nonzero coordinate
and $\rho$ by the square of that coordinate. The linear parts
are invertible over the residue field. In particular a pole remains
and no admissible points merge.

The resulting representatives have
\[
 (\bar\alpha,\bar\beta,\bar\gamma,u,v,\rho)
       =(a,b,1-a+2b,1,1,0).
\]
The leading first equation off $D_A=0$ is then
$X+Y+1=0$, so this accounts for all points, including any
points originally outside a curve component.
In the notation of Theorem~\ref{thm:shift-curves} we have
$D_A=-(X+a-b)^2$ on that line in the residue field.
The reference calculation there was performed with $\beta$
indeterminate. Thus it applies here with exactly the same
displacements, using the second list when $a=b$.
The scalar logarithmic exponent is still $\alpha-\beta$, with
unit derivative at each admitted point. After removing the factors
$X,1+X,X+a-b$, the counts are
\[
\begin{array}{cc|r|rr}
 a&b&\text{classes}&\text{no root}&\text{one root}\\\hline
 0&1&16&2797&4\\
 0&2&32&2790&11\\
 0&3&14&2797&4\\
 1&1&14&2796&5\\
 2&2&16&2796&5\\
 2&3&18&2797&4\\
 3&3&16&2796&5
\end{array}
\]
In each row the last two entries account for all $2801$ projective
directions. The script \path{extension/finite/coupled_shift_curves.py}
reproduces the chart words and the counts, recorded in
\path{extension/finite/coupled_shift_curves.json}. The uniqueness
of the logarithmic lift finishes the proof.
\end{proof}
\begin{lemma}[The fifth obstruction at a pole of the shifts]
\label{lem:shift-fifth}
Under the hypotheses of Theorem~\ref{thm:coupled-shift-curves},
assume also $\lambda_5=0$. Every embedding with unit letters
and unit $D_A$ has $\bar X,\bar Y\in\{2,4\}$, and both coordinates
are primitive cube roots of unity in the $X,Y$ variables.
In particular there is no such embedding for a real datum.
\end{lemma}
\begin{proof}
By Lemma~\ref{lem:six-moves} the fifth equation is preserved by
all the chart changes. At order five the positive shift degrees of
$\Psi_5$ are integral at $7$ for unit $m$. To see this, refine the
argument of Lemma~\ref{lem:integral-fifth}. A shift factor costs at
least one unit of vertex order, so neither the possible double
pole nor the Bernoulli term of index six can occur. A factorial
pole from a vertex of degree at least seven cancels on taking
moments. Cyclically permuting seven legs of that vertex acts freely
on pairings, preserving each contraction weight. Indeed a fixed
pairing would have to pair the odd orbit internally. A pole from
the exponential factorial requires at least seven identical
vertex monomials after expanding by multiplicities. Their order
must be one. Cyclically permuting seven such vertices again acts
freely on pairings, since they have odd fluctuation degree and
cannot be paired to fixed legs in a fixed pairing. This proves
integrality, including the logarithmic correction.
The shift degree is at most six. One way to see this is to mark
the linear shift terms and complete the square in the Gaussian.
Each shifted contraction uses one factor of $s$ from the shift.
Equivalently the logarithm retains connected Wick pairings,
by factoring pairings over their connected components in the
exponential series. For $v$ vertices of total order ten including
$l$ linear shift vertices, there are at most $5+v-l$ edges,
and connectedness requires at least $v-1$.

Use the leading shift term of the fifth equation on the singletons.
For the $30$ uncoupled residues of Theorem~\ref{thm:shift-curves},
the coefficient of $B^6$ in $\lambda_5$ at $C=wB$ reduces to
$2$ or $5$, each fifteen times. In the nonzero coupling census
none of the $886$ singleton points survives both the fourth and
the fifth leading terms.

For the curves put $F=h^6\lambda_5$ at $(B,C)=(1/h,w/h)$.
The two exact reference identities of
Theorem~\ref{thm:shift-curves} extend to $F$ by the same Wick
calculation through order five. Thus the first-displacement
calculation applies with an additional row. The shift-independent
part of $\lambda_5$ contributes a term divisible by $h^6/7$.
Its derivatives in the other variables vanish modulo $7$ for
$h\in7\mathbb Z_7$. For $a=b$ on the special line, divide first
by $\alpha-\beta$ using the second identity, after clearing the
unit determinant. This monic division introduces no further power
of $7$ in the denominator. The additional division by $h$ leaves
the possibly nonintegral coefficient multiplied by $h^5$, so it
also disappears from the displacement calculation.

Explicitly let $L_i$ be the coefficient of $z^i$ in
$\lambda_5$ with $(B,C)=(z,wz)$. At
$(\alpha,\beta,\gamma,m,w,Y)=(a,b,1-a+2b,1,1,-1-X)$
the additional row is
\[
 (\partial_\gamma L_6,\partial_m L_6,\partial_w L_6,L_5,0).
\]
For $a=b$ replace its fourth entry by
$(\partial_\alpha-\partial_\gamma)
 (L_5-\tfrac12\partial_w L_6)$.
Of the $20$ surviving directions in the three representatives
with $b=0$, only one remains, at $(a,b,X)=(3,0,2)$.
Of the $38$ directions in the seven representatives with
$b\ne0$, only one remains, at $(0,2,4)$.
These tests and the two order-five identities are verified by
\path{extension/finite/shift_fifth.py}. The individual evaluations
are in \path{extension/finite/shift_fifth.json}.

Both cases have $\bar X,\bar Y\in\{2,4\}$, a set preserved by
the coordinate transformations and their inverses.
The primitive cube roots lifting these residues have $1+X=-X^2$
and $1+Y=-Y^2$. Thus they solve both logarithmic equations for
every parameter vector. Uniqueness of the lift forces the actual
coordinates to equal these roots. This is impossible when the
field has a real embedding.
\end{proof}
\subsection{The corner at a pole of the shifts}
\label{sec:shift-zero-corner}
\begin{theorem}\label{thm:shift-zero-corner}
Under the hypotheses of Theorem~\ref{thm:shift-curves}, assume
$\lambda_5=0$ and that the four letters are units at every place
above seven. Then $[\mathbb Q(x,y):\mathbb Q]\le3$.
\end{theorem}
\begin{proof}
Use $J_1$ if needed so that $\bar m=1$. The equations through
order five are preserved. Use $h_1=\alpha+X$, $h_2=\gamma+Y$
and the notation of Section~8. The proof of Theorem~8.1(ii)
excludes the edges. Indeed the edge computation in
\path{code/zero_poles.py}, part~2, includes $\bar m=1$,
giving Lemma~8.C(b),(c) for all $49$ classes, and the identities
in Lemma~7.3 and the exchange hold for variable $m$.
The corner therefore accounts for every embedding with nonunit
determinant. Its principal-unit equations have local length four by
Lemma~8.B, since that lemma uses only $7\mid\beta,m\beta$.
By Theorem~\ref{thm:shift-curves} at most one further embedding
can occur. We may assume there is a corner embedding.

\paragraph{Both diagonal residues in $\{2,4,6\}$.}
Use $\pi^2=7$. By Lemma~8.B both $h_i$ have valuation $1/2$.
Put $H_i=h_i/\pi$. The two logarithmic equations of
Proposition~6.1 divided by $7$ reduce to
\[
 L(\alpha)/7-H_1^2/(2\kappa_1)=0,\qquad
 L(\gamma)/7-H_2^2/(2\kappa_2)=0.
\]
These are reductions of integral restricted series, since
$n/2-v_7(n)>1$ for $n\ge3$ and the mixed linear terms have
valuation at least $3/2$ before division. All four residue pairs
are simple, so each allows at most one lift. The two leading
congruences in Theorem~8.1(iii), valid by the universal expansion
in \path{gen/corner_shift_g.py}, force $u,v$ both units and
$\bar H_1/\bar H_2=-(\bar u/\bar v)^2$.
This leaves at most two pairs, giving degree at most three.

\paragraph{Both diagonal residues in $\{3,5\}$.}
At the corner both $\bar X,\bar Y$ are in $\{2,4\}$.
Each has a lift $Z$ satisfying $Z^2+Z+1=0$ in $\mathbb Z_7$.
Both $Z$ and $1+Z=-Z^2$ are roots of unity of order prime to
seven. The pair of these lifts is therefore a solution of the two
principal-unit equations of Lemma~5.3 for every choice of the
parameters. Whenever it occurs as an embedding, the field has
degree at most two since both coordinates lie in the same
cyclotomic quadratic field. Otherwise it occupies one of the four
possible solutions, leaving at most three corner embeddings.
At any embedding with unit determinant, Lemma~\ref{lem:shift-fifth}
again gives $\bar X,\bar Y\in\{2,4\}$. The corresponding
cyclotomic lift there is unique by the unit Jacobian, giving
degree at most two.

\paragraph{One diagonal residue in each set.}
Exchange the two variables if needed. We have
$\mu_1=v(h_1)=1/2$, $\mu_2=v(h_2)\ge3/4$.
Write $s=v(\beta)$, allowing $s=+\infty$. If $s$ is finite, in
Step~2 of Lemma~8.B for the second coordinate the difference
between the two unit factors has valuation exactly $s+1/2$,
since $v(x/x_0-1)=1/2>1/6$ and $v(m\beta)=s$.
The constant factor minus one has integral or infinite valuation.
Thus $2\mu_2\le s+1/2$ by Step~1 there. If $\beta=0$ then
$\mu_2$ is finite by $D_A\ne0$. In either case
\[
 d=\mu_2-\mu_1>0,\qquad
 \sigma=s-(\mu_1+\mu_2)/2\ge3d/2.
\]

We show that $\lambda_2,\lambda_3,\lambda_4$ cannot all vanish.
Let $H$ be the saddle Hessian with diagonal $h_1,m h_2$ and
off-diagonal $m\beta$. Complete the Gaussian square in Section~2
for the shifts alone, replacing the fluctuations by
$W_i-U_i\sqrt\varepsilon$ with
$U=H^{-1}(B,mC)^{\mathsf T}$. This changes the logarithm by
a separate term of order one only. Put
\[
 q_i=\max(0,-v(U_i)-2\mu_i),\qquad
 M_i(j)=3j\mu_i+(j+1)q_i .
\]
The diagonal covariances agree to leading order with
$(m_i h_i)^{-1}$, where $(m_1,m_2)=(1,m)$, and the cross covariance
has valuation $-(\mu_1+\mu_2)/2+\sigma$.
The logarithm retains the connected Wick pairings, as in
Lemma~7.3. We claim that for $2\le j\le4$ each mixed contribution
has valuation strictly greater than $-\max_i M_i(j)$.

For a vertex of order $n$ in $\sqrt\varepsilon$ with
$k=n-2l+2$ legs, replace $r$ legs by the translated mean.
Its new order is $n+r$, and $k-r$ legs remain. Colour the vertex
by its coordinate $i$. Charging $\mu_i/2$ for each remaining
leg and $2\mu_i+q_i$ for each replacement gives an upper bound
on the negative valuation, with a deduction $\sigma$ for each
cross pair. The vertex charge is at most
$3(n+r)\mu_i/2+r q_i$, since $k\le3n$. These bounds hold after
collecting pairings of the same type. Indeed through order eight
a factor seven in a leg factorial is cancelled by the binomial
choice of replaced legs or by cycling seven remaining legs.
All legs of such a vertex cannot have been replaced, since
$n+k>8$ for $k\ge7$. For a repetition factorial divisible by
seven, cycle seven identical order-one vertices. Each has odd
degree. In either action the moving legs have odd total size
and cannot be matched invariantly to one another or to fixed
legs. The action preserves connectivity, colours and weights,
so supplies the factor seven. At most one such factor is needed.

Let $N_i$ and $R_i$ denote the total orders and replacements in
colour $i$, and let $c$ be the number of cross pairs. Connectivity
gives $R_1+R_2\le j+1$, since a connected graph with $V$ vertices
has at least $V-1$ pairs. In a mixed pairing the subgraph of colour one
has at most $c$ components. If it has $V_1$ vertices then it has
at least $V_1-c$ internal pairs, whence
\[
 N_1+2V_1-2R_1\ge 2(V_1-c)+c,\qquad
 2R_1\le N_1+c .
\]
Consequently the negative valuation is bounded by
\[
 M_2(j)+R_1(q_1-q_2)-\tfrac32 d(N_1+c).
\]
At $q_1-q_2=3jd/(j+1)$ this is strictly less than $M_2(j)$,
since $N_1+c>0$. For smaller differences it remains strictly
less. For larger differences it is strictly less than $M_1(j)$
since $R_1\le j+1$. This proves the claim.

A pure contribution of colour $i$ has valuation at least
$-M_i(j)$. Equality in the vertex charge requires $k=3n$, hence
only the translated cubic is relevant at this order.
Standardize the variance to one and put
\[
 w_i=\frac{m_i^{1/2}\kappa_i}{6h_i^{3/2}},\qquad
 z_i=-6h_i^2U_i/\kappa_i .
\]
To leading order the pure cubic calculation gives
$w_i^{2j}c_j(z_i)$, with $c_j$ as in Lemma~8.C(b).
Indeed with $t=w_i\sqrt\varepsilon$ the translated cubic is
$t(Z+z_i t)^3$ for standard $Z$. Undoing the translation
gives $t(Z^3+z_i Z)$ up to a scalar term of order $t^2$
in the logarithm. If $q_i>0$ the degree-$(j+1)$ coefficient
of $c_j$ is a unit for all three $j$, so the leading term
cannot vanish. If $q_i=0$ the three $c_j$ are pairwise coprime
modulo seven, so it can vanish for at most one $j$.

If $M_1(j)>M_2(j)$ for any $j$, then $q_1>0$ and the first
pure leading term is alone. Otherwise $M_2(j)>M_1(j)$ for at
least two of the three orders, since equality requires
$q_1-q_2=3jd/(j+1)$. At least one second pure leading term
is then alone. This excludes the mixed corner and proves the
theorem.
\end{proof}
\begin{lemma}\label{lem:shift-double}
In the setting of Theorem~\ref{thm:coupled-polar}, no embedding
with unit letters and nonunit determinant lies over a double
admissible root of the determinant cubic.
\end{lemma}
\begin{proof}
Write $h=\alpha+X$, $g=\gamma+Y$, $D=hg-m\beta^2$,
$S=\beta u-hv$ for $(u,v)=7^k(B,C)$, and
$P=X(1+X)$, $Q=Y(1+Y)$. The double-root calculation of
Theorem~\ref{thm:repeated-local} gives
$v_7(Y-Y_T)=1/4$, $v_7(D)=3/4$ and valuation $-5/4$ for
$\lambda_1$ with both shifts zero.
Also $v_7(X-X_T)=1/4$ by the nonzero slope of the first Nahm
curve. Hence $d=v_7(S)$ equals zero, or $1/4$ when $S$ reduces
to zero, since then $v$ is a unit. The quadratic shift term
$7^{-2k}(u^2/h+mS^2/(hD))/2$ has valuation
$-2k+2d-3/4$. For the linear term put
$U=u/h+m\beta S/(hD)$, $V=-S/D$. By the second Gaussian moment
calculation it is
\[
 \frac{7^{-k}}2\left(XU+mYV-
           \frac{PgU+mQhV}{D}\right).
\]
In the last quotient the coefficient of $S/D^2$ is
$m(Pg\beta/h-Qh)$, of valuation at least $1/2$. Indeed on
$D=0$ it is $-m q(h)/h^2$, with $q$ the determinant cubic,
and $h$ is within valuation $1/4$ of the double residue root.
The linear term therefore has valuation at least
$-k+\min(-3/4,d-1)$, strictly above the quadratic valuation.
The quadratic term is alone and its valuation is nonintegral,
contrary to $\lambda_1\in\mathbb Q$.
\end{proof}
\begin{corollary}[Arbitrary shifts away from the two exceptional triples]
\label{cor:allpolar}
Let $m\equiv\pm1\pmod7$, $m^2\ne1$, with integral matrix entries
at seven and arbitrary rational shifts. Assume the signed Nahm
equations with clearing exponent prime to seven, $D_A\ne0$,
$\lambda_1=r\in\mathbb Q$ and $\lambda_j=0$ for $2\le j\le5$.
Suppose the four letters are units at all places above seven.
Make the residue test after $J_1$ if $m\equiv-1$. Outside the
two triples $(0,1,0),(1,-1,1)$ the degree is at most three.
\end{corollary}
\begin{proof}
The required equations are preserved by Lemma~\ref{lem:six-moves}.
For integral shifts use Theorems~\ref{thm:corner-pm1},
\ref{thm:ordinary-centres} and~\ref{thm:repeated-local} when the
determinant is singular at some place, and Theorems
\ref{thm:finite-cubic-rigidity} and~\ref{thm:curve-triples}
otherwise.

For a pole with $\bar\beta=0$ use
Theorem~\ref{thm:shift-zero-corner}. For $\bar\beta\ne0$ the
presence of even one determinant-unit embedding gives degree at
most two by Lemma~\ref{lem:shift-fifth}. Thus we may suppose
all determinants are singular. The proof of
Theorem~\ref{thm:coupled-polar} at a singular place does not use
the exclusion of $\mathcal P$. In the simple-root case it puts
all embeddings at the same soft point of length three.
The double-root case is impossible by Lemma~\ref{lem:shift-double}.

At a triple root the argument of Theorem~\ref{thm:repeated-local}
gives global units independently of the shifts. All embeddings are at the
one repeated point of length five. As in the last paragraph of
Theorem~\ref{thm:coupled-polar}, the two norms now give degree
three.
\end{proof}
\subsection{Unit determinants at the zero determinant cubic}
\begin{lemma}
\label{lem:zero-good}
Let $\alpha,\beta,\gamma,m,B,C$ be rational and integral at
seven, with $m\ne1$ and
$(\bar\alpha,\bar\beta,\bar\gamma,\bar m)=(0,1,0,1)$.
Assume the signed equations with a clearing exponent prime to seven,
$D_A\ne0$, $\lambda_1=r\in\mathbb Q$ and
$\lambda_j=0$ for $2\le j\le4$.
If $(\bar B,\bar C)$ is one of $(0,0),(0,1),(1,0)$,
there is no embedding with unit letters and unit $D_A$.
If $\lambda_5=0$, this conclusion holds for all shifts integral
at seven.
\end{lemma}
\begin{proof}
Such an embedding would give $r$ integral at seven. In the
determinant-unit census the $49\cdot7$ fibres at this matrix
residue are all finite. The only shift pairs with nonempty fibres
are the three in the statement and $(0,4),(4,0),(4,4)$.

For each of the first three shifts the only nonempty fibres
occur at $\bar r=1,2$, each with two cubic points, and at
$\bar r=4,6$, each with three quadratic points.
Apply the digit tests of Theorem~\ref{thm:finite-quartic-rigidity}
to each single closed point. The $12$ cubic points fail modulo
$49$. At the $18$ quadratic points the seven parameter columns
have rank seven. Twelve of the forced first lifts fail modulo
$343$, while the other six admit unit-pivot charts in which
exchange preserves the parameter residue and the closed point.
Uniqueness then forces $m=m^{-1}$, which is impossible here.

The last three shift pairs give $12$ rational and $12$ quadratic
points in all. At every one of them $7\Psi_5$ has nonzero
reduction. Lemma~\ref{lem:integral-fifth} gives the second
assertion. All pointwise calculations are reproduced by
\path{extension/finite/zero_good.py}, with records in
\path{extension/finite/zero_good.json}.
\end{proof}
\subsection{The first nonzero matrix digit when the determinant cubic vanishes identically}
\label{sec:zero-cubic-extension}

Assume \textup{(H1)--(H4)} of Section~\ref{note:51},
\textup{(D24)}, $m\equiv1\bmod7$, $m\ne1$, and
$(\alpha,\beta,\gamma)\equiv(0,1,0)$ or $(1,-1,1)$.
In the latter case first apply $J$ of Section~\ref{note:55}.
It preserves $D$ and the unit conditions. We use the resulting
parameters and coordinates, so that $\bar D=XY-1$.
Normalize the first nonzero matrix digit by writing
\[
 \alpha=\rho a,\quad \beta=1+\rho b,\quad
 \gamma=\rho g,\quad m=1+\rho l,\qquad v_7(\rho)=s\ge1,
\]
where $a,b,g,l$ are integral at $7$ and the first nonzero
entry of their reduction is one. The direction
$[a:b:g:l]\in\mathbb P^3(\mathbb F_7)$ is well defined.
In residue polynomials the same letters denote their reductions.
Write
\begin{align*}
 L(u)&=a-(2b+l)u+gu^2,\\
 H(u)&=a-bu^7-(b+l)u+gu^8,\\
 Q(u)&=-gu^3-(b+2g)u^2+(2a+b+l)u+a .
\end{align*}
Thus $Q$ is the reduction of the determinant cubic divided by $\rho$.

\begin{lemma}\label{lem:zero-cubic-depth}
At every place over $7$ where $v(D)>0$, one has
$v(XY-1)>s$. Consequently, for $u=\bar X$,
\[
 \overline{XD/\rho}=L(u).
\]
If $v(D)>s$ then $L(u)=Q(u)=0$, and $u\in\mathbb F_7$.
\end{lemma}
\begin{proof}
Put $Z=XY-1$. Substitute $Y=(1+Z)/X$ in $X^{3j}\Psi_j$.
For $j=1,2,3$ every monomial in $\alpha,\beta-1,\gamma,m-1,Z$
has total degree at least $2j$. Write $F_j(u,z)$ for the reduction
of the homogeneous part of degree $2j$ evaluated at
$(a,b,g,l,z)$ and $X=u$. Two finite polynomial checks used below are
\begin{itemize}
\item at $(a,b,g,l,z)=(0,0,0,0,1)$ the three forms have no common
root off $u(u+1)=0$ for any of the $49$ shift residues,
\item for each of the $400$ directions, a common root of $H,Q$
off $u(u+1)=0$ is a root of $L$, and $\gcd(L,Q)$ after removing
$u,u+1$ has degree at most one.
\end{itemize}
These checks use ordinary univariate gcds. The first assertion on
total degree is checked over $\mathbb Q$ before reduction.

At our place $Z$ has positive valuation $t$, with $t=\infty$
allowed. All four letters are units. Taking principal parts as in
Lemma~5.3 gives
\[
 \frac{1-x}{y}=\langle x\rangle^{\rho a}\langle y\rangle^{\rho b},
 \qquad
 \frac{1-y}{x}=\langle x\rangle^{\rho c}\langle y\rangle^{\rho g},
 \qquad c=(m\beta-1)/\rho\equiv b+l .
\]
Both ratios are principal since $x+y\equiv1$.
Raising a principal unit of depth $d$ to the seventh power gives
depth at least $\min(7d,1+d)$. The ramification index is at most
$24$, so the initial depth is at least $1/24$. After $s$ steps it
is at least $s-1+7/24$. Hence $t>s-1$, using
$1-x-y=-Z(1-x)(1-y)$. If $t<s$, then $v(D)=t$.
The two equations $\Psi_2=\Psi_3=0$, divided by $Z^4,Z^6$,
and the first gcd check imply $v(\Psi_1)=2t$. Thus $v(r)=-t$,
contrary to the integrality of the valuation of a nonzero rational.

Suppose $t=s$ and put $z=Z/\rho$, a unit. Let $x_0$ be the
Teichm\"uller lift of $\bar x$ and $y_0=1-x_0$. Write
$w=x-x_0$ and $\tau=v(w)$. Then $y=y_0-w+O(7^s)$,
where $O(7^k)$ denotes valuation at least $k$. Taking logarithms
of the principal equations and dividing by $\rho$ gives
\[
 -z\binom{x}{y}=
 \begin{pmatrix}a&b\\ c&g\end{pmatrix}
 \binom{\log\langle x\rangle}{\log\langle y\rangle}
 +O(7^s).
\]
For $\tau>1/7$ both logarithms have positive valuation, which
is impossible. For $\tau<1/7$ the uniquely lowest terms are
\[
 \frac{w^7}{7}\binom{x_0^{-7}}{-y_0^{-7}},
 \qquad\text{of valuation }7\tau-1 .
\]
Indeed $\tau\ge1/24$ and the terms of degree $n$ have valuation
at least $n\tau-v_7(n)$. The reduced matrix is then singular.
Take a primitive integral lift $(d_1,d_2)$ of a nonzero left
kernel vector. The right side after multiplication has valuation
at least $7\tau>\tau$. Thus $d_1x_0+d_2y_0$ is zero modulo $7$
in the unramified field, and $d_1-d_2$ is a unit since
$x_0+y_0=1$. The left side has valuation exactly $\tau$, a
contradiction.

It remains that $\tau=1/7$. Put $T=w^7/(7x_0^7)$ and $u_0=x_0/y_0$.
Modulo terms of valuation greater than $\tau$, the logarithm vector is
\[
 T\binom{1}{-u_0^7}+\frac{w}{x_0}\binom{1}{-u_0}.
\]
Reduction gives $H(u)=0$ with $u=\bar u_0$. Subtracting $u_0$
times the second row from the first cancels the term in $T$ to
valuation at least one, since its coefficient is unramified.
Dividing by $w$ and reducing gives
\[
 -\bar z(1+u)=L(u)/\bar x,\qquad L(u)+u\bar z=0 .
\]
Thus $XD/\rho$ vanishes modulo the maximal ideal. On this reduced
conic the identities of Lemmas~5.1 and~5.2 give
$F_1=(5/24)Q^2$, $F_2=(36/5)F_1^2$.
Indeed one may substitute the exact conic
$Y=m\beta^2/(\alpha+X)-\gamma$ before taking the first forms,
since $X$ is a unit and this gives $z=-L(u)/u$ in the residue
field. Now $F_2=0$ implies $Q(u)=0$. The second gcd check
forces $L(u)=0$, contradicting $u\bar z\ne0$.

We have proved $t>s$. Expanding $XD/\rho$ gives the stated
formula. If $v(D)>s$, the same conic calculation gives $Q(u)=0$.
The bound on the gcd degree proves the rationality assertion.
\end{proof}

\begin{theorem}\label{thm:zero-cubic-digit}
In the setting of Lemma~\ref{lem:zero-cubic-depth}, suppose all
four letters are global units and at least one place over $7$
has $v(D)>0$. If $[K:\mathbb Q]>3$, then at least one of the
following two conditions holds.
\begin{enumerate}
\item Some place has $v(D)>s$. Its residue $u$ is the unique
admissible common root of $L,Q$. Exactly $40$ of the $400$
directions have such a root.
\item The direction and reduced vector shift occur in the table
below, with $v_7(\rho r)\ge0$ and
$F_1(u,0)=\overline{\rho r}\,L(u)^3$ identically in $u$.
\[
\begin{array}{c|l}
(a,b,g,l)&(\bar B,\bar C)\\\hline
(0,0,1,0)&(1,j),\ j\in\mathbb F_7,\quad (2,3)\\
(1,0,0,0)&(j,1),\ j\in\mathbb F_7,\quad (3,2)\\
(1,6,1,0)&(j,-j),\ j\in\mathbb F_7,\quad (3,3)
\end{array}
\]
\end{enumerate}
In particular $357$ directions give degree at most three for
every rational scalar $r$.
\end{theorem}
\begin{proof}
Assume every singular place has $v(D)=s$. Then
$v_7(\rho r)\ge0$ since $X^3\Psi_1$ is divisible by $\rho^2$
in the coordinates $X,z=(XY-1)/\rho$. Write $\mu=\overline{\rho r}$.
At a singular place $z$ reduces to zero and $L(u)\ne0$.
The scaled polynomial system reduces to
\[
 F_1(u,z)-\mu(L(u)+uz)^3=F_2(u,z)=F_3(u,z)=0 .
\]
For each direction and shift, form the gcd of $F_2(u,0),F_3(u,0)$.
The cases where both polynomials vanish identically are exactly
the $24$ in the table, and the first equation then gives the stated
identity. Otherwise factor the gcd, discarding factors of $u(u+1)L$,
and retain a factor only when it divides $F_1(u,0)-\mu L(u)^3$
for some $\mu\in\mathbb F_7$. That value is unique.

For each retained factor work in its residue field. At $2379$
closed points the two-column Jacobian in $u,z$ has rank two,
so the local length is one. At the other $78$ points it has rank
one. A row has nonzero $z$-derivative, and after solving that row
for $z$ the quadratic coefficient of another row is nonzero.
To check this, denote the three rows by $P_i$. For a pivot row $k$
set $b_*=-P_{k,u}/P_{k,z}$ and
$T_i=(P_{i,uu}+2b_*P_{i,uz}+b_*^2P_{i,zz})/2$.
One tests $T_iP_{k,z}-T_kP_{i,z}\ne0$ for some $i$.
The length is therefore two. Lemma~5.3(b) applies in these
scaled coordinates, which distinguish the characteristic-zero
solutions. A degree-$f$ factor with length $h$ contributes at most
$h$ copies of its Frobenius orbit.

Finally take all subsets of these copies containing a singular
place. When $\mu=0$, also allow each residue of an integral $r$
and every subset of its determinant-unit fibre from the finite
census of Appendix~\ref{app:continuation}. By Lemma~3.2 each closed point contributes at most one unramified orbit. Those fibres are all
finite for the matrix residue here. For a pole of $r$ there are
no determinant-unit places, so the empty subset suffices.
For a monic factor $f$ the four singular letter norms are
$(x_*,y_*,y_*,x_*)$, where
$x_*=f(0)/f(-1)$ and $y_*=(-1)^{\deg f}/f(-1)$.
To combine with the determinant-unit census, convert this tuple
to the norms of $(X,1+X,Y,1+Y)$, namely
$(x_*/y_*,1/y_*,y_*/x_*,1/x_*)$.
The product in each coordinate must be $\pm1$. In $3996$
comparisons of fibres no subset passing these four tests has
degree greater than three. This proves the result.
All first forms, gcds, derivatives and norm tests are reproduced by
\path{anc/extension/cubic/zero_cubic.py}.
\end{proof}
\subsection{Simple common roots in the zero cubic residue}
\label{sec:zero-cubic-pole}

\begin{proposition}\label{prop:zero-cubic-pole}
Use the notation and hypotheses of Lemma~\ref{lem:zero-cubic-depth}.
Suppose a place has $v(D)>s$ with $Q'(\bar X)\ne0$.
For the unique lift $X_*$ of $\bar X$ satisfying
$q(\alpha+X_*)/\rho=0$, put $\tau=v(X-X_*)$. Then
\[
 v(D)-s=2\tau,\qquad 0<\tau\le 1/3.
\]
If $v_7(\rho r)<0$, then $v_7(\rho r)=-1$, $\tau=1/3$,
and $[K:\mathbb Q]\le3$.
\end{proposition}

\begin{proof}
Write $t=X-X_*$ and $d=XD/\rho$. Let $T_j$ denote the raw Gaussian
moments, so that $\sum_{j\ge0}T_j z^j=\exp(\sum_{j\ge1}\lambda_j z^j)$.
Set
\[
 S_j=X^{3j}D^{3j}T_j/\rho^{2j}\quad (1\le j\le3).
\]
They are integral power series in $t,d$. Indeed in the coordinates
of Lemma~\ref{lem:zero-cubic-depth} the scaled logarithmic
coefficients are integral, and solving for $z=(XY-1)/\rho$ from $d$
only requires division by the unit $X+\alpha$.
Reduction gives $z=(d-L(X))/X$.
At the place,
\[
 S_1=(\rho r)d^3,\qquad S_2=S_1^2/2,\qquad S_3=S_1^3/6.
\]

Give $t,d$ weights $1,2$. For the weight-two part of $S_1$ write
$A+E=\sigma t^2+\eta d$. The conic identity and simplicity give
$\sigma$ a unit, and the coefficient check below gives $\eta$ a unit.
For $j=1,2,3$ the terms of $S_j$ have weight at least $2j$ and the
part of that weight is
\[
 W_j(A,E)=\sum_{i=0}^j
 \frac{(4j+2i-1)!!}{(2i)!(j-i)!}
 \left(\frac{2A}{15}\right)^i
 \left(\frac E3\right)^{j-i}.
\]
To see this, work first in characteristic zero and complete the
Gaussian square as $w_1=\xi-m\beta w_2/(\alpha+X)$.
The independent variances of $\xi,w_2$ are $1/(\alpha+X)$ and
$(\alpha+X)/(mD)$. In a vertex of order $n$ the $w_2$-degree $a$
is at most $n+2$. The pure cubic coefficient at order one vanishes
at the centre by the conic identity, since its square gives the
only contribution there to $D^3T_1$. Thus a term of coefficient
weight $b$ satisfies $a-b\le2n$.
After multiplication by $D^{3j}$ the total weight is at least
$6j-4j=2j$. Equality allows only the terms proportional to
$t w_2^3$, $\xi w_2^2$ and $w_2^4$, with coefficients evaluated
at the centre after the indicated $t$ has been removed.
Integrating out $\xi$ combines the last two into a single effective
quartic in the exponent. A pair of cubics and one quartic contribute
respectively $A$ and $E$ to the first moment, with Gaussian factors
$15/2$ and $3$. The general Wick factor is $(4j+2i-1)!!$, giving
the formula.

The following finite checks use only reductions modulo $7$.
For each of the $35$ directions with a simple common root $u_0$ and
each of the $49$ shifts, $\bar\eta=F_{1,z}(u_0,0)/u_0\ne0$.
For $j=2,3$ all terms of $S_j$ of weight less than $3j$ are zero
modulo $7$. Explicitly, use
\[
 G_2=F_2+F_1^2/2,\qquad G_3=F_3+F_1F_2+F_1^3/6.
\]
For $0\le 2i<3j$ the coefficient of $d^i$ in
$u^{2j}G_j(u,(d-L(u))/u)$ is divisible by $(u-u_0)^{3j-2i}$.
These $1715$ checks are in \texttt{zero\_pole.py}.

Write $\delta=v(d)>0$. If $\delta\ne2\tau$, the valuation of $S_1$
is $h=\min(\delta,2\tau)$, whereas $v(S_2)>2h$ by the weight
bounds. Thus $\delta=2\tau$. Put $U=v(S_1/d)$.
From $S_2/d^2$ one obtains $2U\ge\min(1,2\tau)>0$, so
$A/d\equiv-\eta$ in the residue field.
If $\tau>1/3$, the terms of $S_3/d^3$ above weight six have
valuation greater than one. The weight-six term has valuation
exactly one, since every coefficient of $W_3$ is divisible by $7$
and the exact evaluations are
\[
 W_2(-\eta,\eta)=-112\eta^2/15,\qquad
 W_3(-\eta,\eta)=-1232\eta^3/25.
\]
This contradicts $3U>1$, proving the bound.

Suppose $v_7(\rho r)=-k<0$. Then $U=4\tau-k\ge\tau$, forcing
$k=1$ and $\tau=1/3$. Every place must have $v(D)>s$ by integrality
of $S_1$ and the depth lemma, and they share the same centre.

For completeness, count the solutions in the closed disc
$v(t)\ge1/3$. Write $x=X/(1+X)$ and use logarithms of principal
parts. The first Nahm equation determines
\[
 y=(1-x)\exp\bigl(-\rho(a\log x+b\log(1-x))/\beta\bigr),
\]
since the ratio $y/(1-x)$ has depth greater than $s$. Set
$c=(m\beta-1)/\rho$. The second equation implies
\[
 N=\frac{X}{\rho}\bigl(\log(1-y)-\log x\bigr)
       -X(c\log x+g\log y)=0 .
\]
For the Gauss valuation on this disc the two initial logarithms
$\log x,\log(1-x)$ have valuation at least $1/3$. Expanding the
exponential and logarithm gives, up to terms of valuation greater
than one,
\[
 N=(a-Xc)\log x+(b-Xg)\log(1-x).
\]
Indeed the linear coefficient errors have valuation at least
$s+1/3$ and the nonlinear errors at least $s+2/3$.
For the displayed expression the second derivative reduces to
$-Q(X)/(X(1+X))^2$, by direct differentiation. Thus its cubic
Taylor coefficient at $X_*$ is a unit, and every term of degree
$n\ge4$ has valuation at least $n/3-\max(v_7(n),v_7(n-1))>1$ on this disc.
Strassmann's theorem, after rescaling $t$ by a cube root of $7$,
bounds the number of zeros by three. Each embedding of $K$ gives a
distinct solution, as $y$ is determined by $X$. This proves the claim.
\end{proof}
\subsection{The ratio of the two first nonzero coefficients}
\label{sec:zero-cubic-ratio}

\begin{proposition}\label{prop:zero-cubic-ratio}
Under the hypotheses of Theorem~\ref{thm:zero-cubic-digit},
if some place has $v(D)>s$ with $Q'(\bar X)\ne0$ and
$v_7(\rho r)\ge0$, then no such datum exists.
\end{proposition}
\begin{proof}
Use $t,d,\eta,S_j$ of Proposition~\ref{prop:zero-cubic-pole}
and put $\nu=\rho r$, $\mu=\bar\nu$. Since $\eta$ is a unit,
the first equation $S_1=\nu d^3$ determines an integral power
series $d=d(t)$, unique in the residue disc, with
$d(t)=d_2t^2+O(t^3)$ and $d_2=-\sigma/\eta$ a unit.
On this curve define
\[
 G_2=\frac{S_2-S_1^2/2}{d^2},\qquad
 G_3=\frac{S_3-S_1S_2+S_1^3/3}{d^3}.
\]
These are integral series in $t$ by the weight bounds and the
fact that $d/t^2$ is a unit. The terms involving $S_1=\nu d^3$
in the two numerators contribute nothing to the constants.
The moment calculation of Proposition~\ref{prop:zero-cubic-pole}
therefore gives
\[
 G_2(0)=-112\eta^2/15,\qquad G_3(0)=-1232\eta^3/25 .
\]
Both constants have valuation one.

Let $k_j$ be the order of the reduction of $G_j$ in $t$,
and $h_j$ its leading coefficient. The finite calculation below
gives positive finite orders. At a common zero with $v(t)>0$,
comparison with the constant term gives $k_2v(t)=k_3v(t)=1$.
Dividing by seven and reducing then forces
\[
 k_2=k_3,\qquad h_3/h_2=\overline{G_3(0)/G_2(0)}
   =\overline{33\eta/5}=\bar\eta .
\]

For each of the $35$ directions with a simple common root $u_0$,
each of the $49$ vector shift residues and each $\mu\in\mathbb F_7$,
work modulo $(u-u_0)^{22}$. Solve
\[
 F_1(u,z)=\mu(L(u)+uz)^3,\qquad z(u_0)=0
\]
by Newton iteration. Put $\bar d=L(u)+uz$.
The reductions of $G_j$ are $F_j(u,z)/\bar d^{\,j}$.
Thus subtract $2j$ from the order of $F_j$ and divide
its leading coefficient by $\bar d_2^{\,j}$.
All the required leading terms occur before the truncation.
The two tests leave $42$ cases, all with $k_2=k_3=5$.
Their directions, centres and shifts are the following, each
for all seven $\mu$.
\[
\begin{array}{c|c|c}
 (a,b,g,l)&u_0&(\bar B,\bar C)\\\hline
 (0,1,3,4)&2&(3,0)\\
 (0,1,5,4)&4&(3,5)\\
 (1,1,0,2)&2&(5,3)\\
 (1,2,3,6)&2&(0,5)\\
 (1,4,0,1)&4&(0,3)\\
 (1,5,5,5)&4&(5,0)
\end{array}
\]
For these rows the gcd test of Theorem~\ref{thm:zero-cubic-digit}
leaves no place with $v(D)=s$. The determinant-unit fibres are
empty whenever $r$ is integral, and a pole rules them out directly.
Therefore all embeddings reduce to this single centre.
The series $G_2$ has order five modulo seven, so its residue
disc contains at most five solutions by Lemma~5.3(b).
Each has $v(t)=1/5$, hence ramification index divisible by five.
It follows that the global degree is exactly five. But
$\operatorname{N}(X)\equiv u_0^5\not\equiv\pm1\bmod 7$
for $u_0=2,4$, contrary to the global unit hypothesis.
The series and fibre checks are in
\path{anc/extension/cubic/zero_ratio.py}.
\end{proof}

\begin{corollary}\label{cor:zero-cubic-392}
In the setting of Theorem~\ref{thm:zero-cubic-digit},
$392$ of the $400$ directions force $[K:\mathbb Q]\le3$.
More precisely, degree greater than three requires either one of
the $24$ direction and shift pairs of that theorem or a place with
$v(D)>s$ and $L(u)=Q(u)=Q'(u)=0$.
\end{corollary}
\begin{proof}
Of the $40$ directions with a common admissible root of $L,Q$,
exactly $35$ have $Q'(u)\ne0$. Propositions~\ref{prop:zero-cubic-pole}
and~\ref{prop:zero-cubic-ratio} handle them for both signs of
$v_7(\rho r)$, including zero. The other five directions are
disjoint from the three in Theorem~\ref{thm:zero-cubic-digit}(2).
\end{proof}
\subsection{Double common roots in the zero cubic residue}
\label{sec:zero-cubic-double}

\begin{proposition}\label{prop:zero-cubic-double}
Under the hypotheses of Lemma~\ref{lem:zero-cubic-depth}, a place
with $v(D)>s$ cannot lie over a root of $Q$ of multiplicity exactly
two, for any rational scalar $r$.
\end{proposition}

\begin{proof}
Write $u\in\{1,\ldots,5\}$ for the integer representative of
$\bar X$, $t=X-u$, $\tau=v(t)$, $T=u(1+u)$, and use $d,S_1,N,c$
as in Proposition~\ref{prop:zero-cubic-pole}. The equations
$L(u)=Q(u)=Q'(u)=0$, $Q''(u)\ne0$ give the three rows below.
All calculations in the table are modulo $7$.
\[
\begin{array}{c|c|c|c|c|c}
(a,b,g,l)&u&f(w)&R(w)&\sigma&\eta\\\hline
(0,1,4,4)&5&4w^2+w+1&w+1&4&4\\
(1,3,0,6)&3&w^2+4w+1&5w+3&1&5\\
(1,3,6,1)&1&w^2+2w+2&2w+2&2&1
\end{array}
\]

First $\tau>1/7$. Indeed $y-(1-x)$ has valuation greater than $s$.
Taking logarithms of the first principal equation gives
$v(a\log x+b\log(1-x))>0$. If $1/24\le\tau\le1/7$,
its seventh Taylor term is the unique lowest term, of valuation
$7\tau-1\le0$, because its coefficient multiplied by $7$
reduces to $(a-bu)/T\ne0$. The lower bound $1/24$ follows from
\textup{(D24)}.

On any closed disc of Gauss valuation $v(t)=\tau>1/7$, the initial
logarithms have positive valuation. Thus the same exponential
substitution as in Proposition~\ref{prop:zero-cubic-pole} gives
\[
 N\equiv (a-Xc)\log x+(b-Xg)\log(1-x)
 \pmod{v>1}.
\]
The first three Taylor coefficients of positive degree on the right
are divisible by $7$, by $L(u)=Q(u)=Q'(u)=0$ and the second derivative
formula above. The constant is $7c_0$ modulo $49$. Its fourth
coefficient reduces to $c_4$. The seventh coefficient is integral
since its product with $7$ reduces to $L(u)/T$. The eighth coefficient
multiplied by $7$ reduces to $c_8$, where, with $x_0=u/(1+u)$,
$y_0=1/(1+u)$, one has
\[
\begin{aligned}
 c_0&=(a-u(b+l))\frac{x_0^6-1}{42}
        +(b-ug)\frac{y_0^6-1}{42},\\
 c_4&=-Q''(u)/(24T^2),\qquad c_8=(gu-b-l)/T .
\end{aligned}
\]
Here $c_0,c_8$ are nonzero in each row. For $n\ge9$ the degree-$n$
term has valuation at least $n\tau-\max(v_7(n),v_7(n-1))$,
strictly greater than $\min(1,8\tau-1)$. Thus for $\tau<1/4$
the eighth term alone has smallest valuation, and for $\tau>1/4$
the constant does. Consequently $\tau=1/4$, with
\[
 w=\overline{t^4/7},\qquad f(w)=c_0+c_4w+c_8w^2=0.
\]
All three quadratics are irreducible over $\mathbb F_7$.

Differentiating the first Nahm equation gives
$d\log y/d\log x=-(\alpha+X)/\beta$. At a zero of $N$ this yields
$d=\beta X(1+X)N'(X)$. Differentiation lowers Gauss valuation by
at most $1/4$ on this disc. Hence
\[
 \overline{d/t^3}=R(w)=T(4c_4+8c_8w)\ne0 .
\]
Finally $\overline{S_1/t^4}=\sigma+\eta R(w)$.
Indeed on $d=0$ the conic identity gives the square of
$q(\alpha+X)/\rho$ times the unit $(5m/24)(X/(\alpha+X))^3$,
so $\sigma=(5/24)(Q''(u)/2)^2$. The coefficient of $d$ in
$S_1$ reduces to $F_{1,z}(X,-L(X)/X)/X$. Its value at $u$ is zero
and its derivative at $u$ equals the listed $\eta$ for every shift
residue. These evaluations can be checked directly in the first
radial coefficient. Higher powers of $d$ do not contribute.
Since $\eta\ne0$, irreducibility again gives a nonzero value.
Thus $v(S_1)=1$ and $v(d)=3/4$, contradicting
$v_7(\rho r)=1-9/4=-5/4$. This proves the assertion.
\end{proof}
\subsection{Triple roots and the two outer radii}
\label{sec:zero-cubic-triple}
\begin{proposition}\label{prop:zero-triple-outer}
Under the hypotheses of Lemma~\ref{lem:zero-cubic-depth}, suppose
$v(D)>s$ and $Q$ has a triple root $u=\bar X$.
Let $\omega$ be the root of $X^2+X+1$ lifting $u$ and put
$t=X-\omega$, $\tau=v(t)$. Then $\tau\ge1/3$.
If equality occurs, $v_7(\rho r)=-2$ and at most three embeddings
have this radius.
\end{proposition}
\begin{proof}
The two possibilities for $((a,b,g,l),u)$ modulo seven are
$((1,6,1,1),2)$ and $((1,0,1,6),4)$.
Use $N,d,c,S_j$
of Proposition~\ref{prop:zero-cubic-pole}. If $t=0$ then $x,1-x$
are sixth roots of unity. The principal first Nahm equation
forces $y=1-x$, since $y/(1-x)$ is principal and $\beta$ is a
$7$-adic unit. In that case the field has degree two and
$\tau=\infty$ at every place over this centre. Thus assume $t\ne0$.
The argument of
Proposition~\ref{prop:zero-cubic-double} gives $\tau>1/7$,
as $a-bu\ne0$. At $t=0$ both $x$ and $1-x$ are sixth roots
of unity, so $N(0)=0$.

Let $n_i$ be the Taylor coefficients of $N$ in $t$. We have
$n_1,\ldots,n_4\in7\mathbb Z_7$, $n_5\equiv6$ and
$7n_8\equiv e=c-u$, where $e=5,2$ respectively.
Indeed, with $W=a\log x+b\log(1-x)$,
\[
 N=(1+\rho gX)W/\beta-X(c\log x+g\log(1-x))
     + O(\rho W^2).
\]
The first derivative reduces at the centre to $L(u)/(u(1+u))$.
The second derivative of the linear logarithm expression modulo
seven is $-Q(X)/(X(1+X))^2$, with $Q(X)=-(X-u)^3$.
The seventh coefficient of the linear logarithm expression is
integral by $L(u)=0$, and its eighth coefficient multiplied by
seven reduces to $(gu-c)/(u(1+u))=e$.
The nonlinear term is obtained by expanding
$(X/\rho)\log(1+(1-\exp(-\rho W/\beta))/X)$ beyond the linear term.
Its degree-$j$ term in $W$, $j\ge2$, has coefficient valuation
at least $(j-1)s-v_7(j!)$, by the exponential series or
the integer Stirling numbers in powers of $\exp(z)-1$.

On $1/7<\tau<2/7$ the eighth term of valuation $8\tau-1$ is
alone lowest. Indeed the nonlinear terms have valuation at least
$1+2\min(\tau,7\tau-1)$, and linear logarithm terms of degree
$i\ge9$ have valuation at least $i\tau-\max(v_7(i),v_7(i-1))$.
For $2/7\le\tau\le1/3$ we thus have, in Gauss valuation,
\[
 N=n_1t+n_2t^2+n_5t^5+n_8t^8+O(v>5\tau).
\]
For this last estimate the quadratic term in $W$ contributes
to $n_2$, and its terms of higher degree in $t$ have valuation
at least $1+3\tau$. The same bound holds for the remaining
nonlinear terms. If $2/7<\tau<1/3$, the eighth term can tie
only the first, forcing $v(n_1)=7\tau-1$, which is not integral.

Put $h=\overline{n_2/t^3}$, so $h=0$ at $\tau=2/7$.
At a zero of $N$ we have $d=\beta X(1+X)N'$.
Use $N'-8N/t$ to remove the eighth term. Also put
$\widehat q=q(\alpha+X)/\rho$. Then
\[
 p=\overline{d/t^4}=-3-h,\qquad
 \overline{\widehat q/t^3}=-1-2h .
\]
For the second formula, differentiation along the first Nahm
equation gives, with $T=X(1+X)$,
\[
 N''=\frac{D'+D/T}{\rho\beta(1+X)}
     =-\frac{X\widehat q}{\beta^2(\alpha+X)T^2}+O(d).
\]
Indeed $D'=\gamma+Y-(\alpha+X)^2Y(1+Y)/(\beta T)$.
Differentiate the displayed Gauss expansion twice and use
$56n_8t^6$ of valuation greater than $3\tau$.

The first two moments now give
\[
 R=\overline{S_1/t^6}=4(1+2h)^2+3p,\qquad
 \overline{S_2/t^{12}}=p^3.
\]
Here the constant of $S_1$ in $d$ follows from the conic identity.
Its linear coefficient reduces to $3t^2+O(t^3)$.
For $S_2$, the coefficients of $d^j$, $j=0,1,2$, are divisible
by seven. Indeed in the completed Gaussian square of
Proposition~\ref{prop:zero-cubic-pole} these terms use at least
eight copies of the variable of variance $(\alpha+X)/(mD)$,
so the pairing factor is divisible by seven. The vertices through
order four have denominators prime to seven. The coefficients for
$j=0,1$ are additionally divisible by $\widehat q^{\,4-2j}$,
since at least four, respectively two, pure cubic factors on the
conic are required. For $j=1$ this includes differentiating the
four-cubic term once. These divisibilities persist after scaling
by $\rho$ by treating $\rho$ as an indeterminate, since the scaled
coefficients are integral and $\widehat q$ is prime to $\rho$.
The coefficient of $d^2$ divided by seven has reduction vanishing
to order at least two at $u$, and the coefficient of $d^3$ reduces
to one there. These last evaluations and the linear coefficient
of $S_1$ are checked for both directions, keeping the two shifts
symbolic, in \path{anc/extension/cubic/zero_triple.py}.
For the divided coefficient one uses the homogeneous part modulo
$49$ at the specified integer lifts, since divisibility by seven
holds identically before specialization.

Thus $3R^2+p^3=0$ by $S_2=S_1^2/2$. Its left side is nonzero
for $h=0$, excluding $\tau=2/7$. At $\tau=1/3$ the first
coefficient $n_1$ must be divisible by $49$. Reducing $N/t^5$
gives $h-1+e\overline{t^3/7}=0$, whence
$h^2-h+e\overline{n_2/7}=0$. The fourteen gcds with $3R^2+p^3$
leave only $h=3$. Hence $p=1$, $R=3$ and
$v_7(\rho r)=v(S_1)-3v(d)=-2$.
Finally, rescaling $t$ by a cube root of seven gives a reduction
of $N/t^5$ on the unit circle of the form $A/w-1+ew$, with
$w=t^3/7$ and $A=\overline{n_2/7}$. At $A/w=3$ this has a simple
root in $w$, since $-A/w+ew=-5\ne0$. There are at most three
simple roots in the rescaled coordinate, each with a unique lift.
\end{proof}

\begin{corollary}\label{cor:zero-triple-outer}
If some place in Proposition~\ref{prop:zero-triple-outer} has
$\tau=1/3$, then $[K:\mathbb Q]\le3$.
\end{corollary}
\begin{proof}
The pole $v_7(\rho r)=-2$ forces every place to have $v(D)>s$,
so all have the same centre. The outer place gives
$v_7(n_2)=1$ and $v_7(n_1)\ge2$. At any place with $\tau>1/3$
the linear term $n_2t$ in $N/t$ has valuation $1+\tau$.
Every term of higher degree has strictly greater valuation, by the
same estimates as in Proposition~\ref{prop:zero-triple-outer}.
Thus $v(n_1)=1+\tau$ and $\tau\ge1$ by integrality.
Differentiating gives $v(N')=1+\tau$ and $v(N'')=1$.
Consequently $v(d)\ge2$ and $v(\widehat q)=1$.
The coefficient of $d$ in $S_1$ vanishes at the residue centre,
so $v(S_1)=2$ by the conic identity. This gives
$v_7(\rho r)=2-3v(d)\le-4$, a contradiction.
All embeddings therefore lie at the outer radius, where the
preceding proposition bounds their number by three.
\end{proof}
\subsection{The inner disc in the triple-root cases}
\label{sec:zero-cubic-inner}

\begin{proposition}\label{prop:zero-triple-inner}
In the setting of Proposition~\ref{prop:zero-triple-outer}, suppose
the four letters are global units, a place with $v(D)>s$ occurs,
and every such place has $\tau>1/3$. Then $[K:\mathbb Q]\le3$.
\end{proposition}

\begin{proof}
First, at most four embeddings lie in the open disc $v(t)>1/3$.
Indeed at Gauss valuation $v(t)=1/3$ all terms of degree $i\ge6$
of $N$ have valuation at least $5/3$. For the linear logarithm
expression this follows from the integral seventh coefficient and
the bounds in Proposition~\ref{prop:zero-triple-outer}.
The nonlinear part has Gauss valuation at least $1+2/3$ there.
On every strictly smaller closed disc about zero, the terms of
degree at least six therefore have valuation strictly greater than
the term $n_5t^5$, since $n_5$ is a unit. Strassmann's theorem gives
at most five zeros including $t=0$. If this root occurs then the
field has degree two as above. Otherwise the first Nahm equation determines $y$ uniquely.

We now apply the four norm tests from
Theorem~\ref{thm:zero-cubic-digit}. A single inner embedding
contributes $(x_*,y_*,y_*,x_*)$ with
$x_*=u/(1+u)$ and $y_*=1/(1+u)$ in $\mathbb F_7$.
These are primitive sixth roots, so none of $1,2,4$ copies alone
gives four norms in $\{1,-1\}$. If $v_7(\rho r)<0$, every
embedding is inner, proving the claim in that case.

If $\rho r$ is integral, put $\mu=\overline{\rho r}$ and take $1,2,3,4$ copies and
append each possible subset of places with $v(D)=s$, using the
multiplicities of Theorem~\ref{thm:zero-cubic-digit}. No choice
without a determinant-unit place passes the four norm tests in
degree greater than three. Thus $r$ itself must be integral, and
$\mu=0$. Appending subsets of determinant-unit fibres gives the
following complete list passing the norm test in degree greater
than three, for either direction. Every entry requires exactly three
inner embeddings.
\[
\begin{array}{c|c}
 (\bar B,\bar C)&\bar r\\\hline
 (0,0),(0,1),(1,0)&1,2,4,6\\
 (4,0),(0,4)&4,6\\
 (4,4)&0,5
\end{array}
\]

We exclude every determinant-unit place for these entries.
Let $B_*,C_*$ be the indicated shifts lifted by $0,1,4\mapsto
0,1,1/2$. At the reference parameter
$P_*=(0,1,0,1,B_*,C_*)$ in the order
$(\alpha,\beta,\gamma,m,B,C)$, both $\Psi_2$ and $\Psi_4$
vanish identically as polynomials in $X,Y$ over $\mathbb Q$.
For each determinant-unit residue point of the indicated fibres,
form the two-row matrix of derivatives of $(\Psi_2,\Psi_4)$ at
$P_*$ in the three directions
\[
 \partial_B,\qquad\partial_C,\qquad
 a\partial_\alpha+b\partial_\beta+g\partial_\gamma+l\partial_m.
\]
Expand each row in an $\mathbb F_7$-basis of the residue field.
The resulting matrix has rank three in all $72$ tests, counting
closed points and the two directions. Both the norm enumeration
and these exact evaluations are checked by \texttt{zero\_inner.py}.

Put $h=\min(v_7(B-B_*),v_7(C-C_*),s)$. Since the reference
polynomials vanish identically, expansion in the parameters at
the actual $X,Y$, division by $7^h$ and reduction give a kernel
vector of the displayed matrix,
\[
 \overline{7^{-h}(B-B_*,\ C-C_*,\ \rho)}.
\]
This vector is nonzero by the choice of $h$, a contradiction.
\end{proof}
\subsection{The three directions with identically vanishing first equations}
\label{sec:zero-cubic-free}

\begin{proposition}\label{prop:zero-cubic-free}
Under the assumptions of Theorem~\ref{thm:zero-cubic-digit},
the direction and shift pairs in its second alternative also give
$[K:\mathbb Q]\le3$.
\end{proposition}

\begin{proof}
Interchanging the two variables replaces $m$ by $1/m$, $\beta$ by
$m\beta$, and interchanges the shifts $B,C$. Hence the direction
$(1,0,0,0)$ reduces to $(0,0,1,0)$. In that latter direction
choose $\rho=\gamma$. In direction $(1,6,1,0)$ choose
$\rho=1-\beta$. Keep this normalization fixed from now on.
Since $L(X)$ reduces to $X^2$ or $(1+X)^2$, at every singular
place $d=XD/\rho$ is a unit. Thus $M=\rho r$ is integral.

Consider $P=(a,b,g,l,B,C,M)$. Put
$z=(XY-1)/\rho$ and form
\[
 G_1=X^3\Psi_1/\rho^2-Md^3,\qquad
 G_j=X^{3j}\Psi_j/\rho^{2j}\quad(2\le j\le4).
\]
These have integral Laurent polynomial coefficients in $X$ and
are polynomial in the other variables. The degree check in
Lemma~\ref{lem:zero-cubic-depth} extends through order four by
the same expansion. The reductions are
$F_1-M(L+Xz)^3,F_2,F_3,F_4$.
The following reference parameters $P_*$ are the first four
families of Theorem~\ref{thm:curve-pm1}, now in scaled coordinates.
In each row $M_*=\rho/24+v_*^2/2$.
\[
\begin{array}{c|c|c|c|l}
 & (a_*,b_*,g_*,l_*)&(B_*,C_*)&v_*&\text{varying coordinates}\\\hline
\mathrm{I}&(0,0,1,0)&(1,C)&C&a,b,l,B,M\\
\mathrm{II}&(0,0,1,0)&(2,\rho-1/2)&\rho-1/2&a,b,l,B,C,M\\
\mathrm{III}&(1,-1,1,0)&(B,-B)&B&a,g,l,C,M\\
\mathrm{IV}&(1,-1,1,0)&(-1/2,-1/2)&1/2&a,g,l,B,C,M
\end{array}
\]
In particular $G_j(P_*;X,0)=0$ identically by the exact Laurent
identities of that theorem. The specified residue classes and the
first equation give $P\equiv P_*\pmod7$. Put
$n=\min_i v_7(P_i-P_{*,i})$. Then $1\le n<\infty$ since $m\ne1$.

\emph{The displacement of the letters.}
We claim $v(z)>n$ at every singular place. Put
$c=(m\beta-1)/\rho=b+l+\rho bl$. By the depth lemma $v(z)>0$,
and the two principal equations give
\[
 \binom{\log((1-x)/y)}{\log((1-y)/x)}
 =\rho\begin{pmatrix}a&b\\c&g\end{pmatrix}
 \binom{\log x}{\log y}.
\]
We first show both logarithms on the right have positive valuation.
Let $w=x-x_0$ with $x_0$ the Teichm\"uller lift of $\bar x$.
If $v(w)\le1/7$, the uniquely lowest terms are proportional to
$(1,-\bar X^7)$, of valuation $7v(w)-1$, as in the depth lemma.
This vector is outside the kernel of either reduced reference
matrix, since $\bar X\ne0,-1$. This contradicts $v(z)>0$.
Thus $v(w)>1/7$ and the claim about logarithms follows.
In rows I and II take the first equation, and in rows III and IV
add the two equations. The resulting matrix row is divisible by
$7^n$. On the left, the selected expression has valuation exactly
$s+v(z)$ if $z\ne0$, since the two logarithms divided by $\rho z$
reduce to $-\bar x,-\bar y$ and $\bar x+\bar y=1$.
This proves the assertion.

\emph{Local lengths.}
Put $Z=z/7^n$ and $V=\overline{(P-P_*)/7^n}$. Divide the
equations by $7^n$. Their reductions are
\[
 A_j(X)+Z B_j(X),\qquad
 A_j=\partial_V\bar G_j(\bar P_*;X,0),\quad
 B_j=\partial_z\bar G_j(\bar P_*;X,0).
\]
We have $\bar Z=0$. Enumerate projective directions $V$ in the
listed coordinates. Rescaling $V$ by a nonzero constant only
rescales $Z$ in this test. Factor the gcd of the four $A_j$ away
from $X(X+1)$. It is always a nonzero polynomial. For each retained
irreducible factor $f$, some $B_j$ is a unit at $f$. Eliminating
$Z$ therefore gives local length
\[
 h_f=\min_{i,j}\operatorname{ord}_f(A_i B_j-A_j B_i).
\]
By Lemma~5.3 the number of singular embeddings is at most
$\sum_f h_f\deg f$. The exact counts over the four rows, allowing
each residue of $C$ or $B$ in I and III, are
\[
\begin{array}{c|rrrr}
 \text{bound}&0&1&2&3\\\hline
 \text{directions}&78140&288&0&2 .
\end{array}
\]

\emph{Determinant-unit places.}
Such a place requires $\bar M=0$, hence the shifts reduce to
$(1,0)$ in I or $(0,0)$ in III. Apply the three-column derivative
test of Proposition~\ref{prop:zero-triple-inner} with the present
matrix direction. For each pair the determinant-unit census has
points only at $\bar r=1,2,4,6$. The rank is three except at
a single closed point of degree two for each of $\bar r=4,6$.
Thus at most two determinant-unit embeddings can be present.
Their first two norm coordinates for $X,1+X$ are $(2,3)$ or
$(3,2)$ up to signs. For $x,1-x$ the map $(a,b)\mapsto(a/b,1/b)$
gives $(3,5)$ or $(5,4)$, hence $(3,2)$ or $(2,3)$ up to signs. To exceed total degree three one would also need at least
two singular embeddings. In each of the two directions with
bound three, form all subsets of the copies of $f$ of total degree
at least two, and multiply their first two norm coordinates
$f(0)/f(-1),(-1)^{\deg f}/f(-1)$ by the indicated pair.
Neither choice can give two signs. The global unit hypothesis
therefore excludes this mixture. The calculations are reproduced by
\texttt{zero\_free.py}, using the fourth homogeneous form supplied
with the script.
\end{proof}

\begin{theorem}\label{thm:zero-cubic-complete}
Under the assumptions of Theorem~\ref{thm:zero-cubic-digit},
one has $[K:\mathbb Q]\le3$.
\end{theorem}
\begin{proof}
The three free directions are covered by
Proposition~\ref{prop:zero-cubic-free}. In the other alternative
the unique common root of $L,Q$ is simple, double or triple as a
root of $Q$. The respective results above exhaust these cases,
including both signs of $v_7(\rho r)$ and valuation zero.
\end{proof}
\begin{corollary}\label{cor:zero-cubic-local}
In the setting of Lemma~\ref{lem:zero-cubic-depth}, assume that
at least one place over $7$ has $v(D)>0$. Then
$[K:\mathbb Q]\le3$. The four letters need only be units at the
places over $7$. If also $\lambda_5=0$, the same conclusion holds
without assuming the existence of a place with $v(D)>0$.
\end{corollary}
\begin{proof}
Use the normalization $(\bar\alpha,\bar\beta,\bar\gamma)=(0,1,0)$.
At a finite place set $i=v(x)$ and $j=v(y)$. The two equations
give $v(1-x)=\alpha i+\beta j$ and
$v(1-y)=m\beta i+\gamma j$. If $i=j=0$, all letters are units
there. If just one of $i,j$ is negative and the other zero, we
would have $\alpha=1$ or $\gamma=1$. Opposite strict signs imply
$\det A=\alpha$ or $\det A=\gamma$, and two positive valuations
imply $\det A=0$. All these equalities contradict the matrix
residue. The remaining possibilities are
\[
\begin{array}{c|c|c}
 (i,j)&\text{necessary equality}&\text{necessary residue condition}\\\hline
 (+,0)&\alpha=0&a=0\\
 (0,+)&\gamma=0&g=0\\
 (-,-)&(\alpha-1)(\gamma-1)=m\beta^2&L(-1)=0 .
\end{array}
\]
The last condition comes from dividing the equality after subtraction
by $\rho$. Thus Theorem~\ref{thm:zero-cubic-complete} applies
whenever $agL(-1)\ne0$ in $\mathbb F_7$.

Suppose now $agL(-1)=0$. First consider the case in which every
singular place has $v(D)=s$. Outside the $24$ exceptional pairs
of Theorem~\ref{thm:zero-cubic-digit}, repeat its local length
calculation, omitting \emph{all} norm tests. Add the full degree
of the allowable determinant-unit fibre when $\mu=0$, and zero
otherwise. This bounds the degree for both integral and polar $r$.
The numbers of configurations by upper bound are
\[
\begin{array}{c|rrrr}
\text{bound}&1&2&3&7\\\hline
\text{configurations}&1176&60&6&168 .
\end{array}
\]
Every entry of the last column consists of one singular embedding
and six possible determinant-unit embeddings, with shifts
$(0,0),(0,1)$ or $(1,0)$ and scalar residue $1,2,4$ or $6$.
Lemma~\ref{lem:zero-good} excludes the determinant-unit embeddings
by the first four coefficients alone. For the $24$ exceptional
pairs, the local calculation in Proposition~\ref{prop:zero-cubic-free}
bounds the singular contribution by three. A determinant-unit
place would again require one of these same three shift pairs,
as $\mu=0$, so the same exclusion applies.

If a place has $v(D)>s$, its common root of $L,Q$ cannot be
triple since both triple directions have $agL(-1)\ne0$.
The double-root argument in Proposition~\ref{prop:zero-cubic-double}
and the pole argument in Proposition~\ref{prop:zero-cubic-pole}
are local. For a simple root and integral $\rho r$, the proof
of Proposition~\ref{prop:zero-cubic-ratio} up to the final norm
test forces degree five, with one common residue $u=2$ or $4$
for $X$. In each of the six rows of that proof, exactly one of
$a,g,L(-1)$ vanishes. Thus the valuation table gives a global unit
$y$ if $a=0$, $x$ if $g=0$, and $X$ if $L(-1)=0$.
At $u=2,4$ the first two letters have residues $3,5$ in some
order, both of order six. The third has order three.
None of their fifth powers is a sign, contradicting the norm of
the indicated unit. These counts and the six tests are checked by
\path{anc/extension/cubic/zero_mixed.py}.

Finally, if $\lambda_5=0$, Lemma~\ref{lem:zero-good} excludes
every determinant-unit place, so a singular place must exist.
\end{proof}
\subsection{Nonunit places on the canonical charts}
\label{sec:canonical-extra}
\begin{lemma}\label{lem:two-admissible}
In the finite-fibre case of Theorem~\ref{thm:finite-cubic-rigidity}
one may count only the embeddings with unit letters and unit
determinant, without imposing either condition on the other
embeddings. There are at most two such embeddings.
\end{lemma}
\begin{proof}
Apply Lemma~3.2 at the selected embeddings. The set of reductions
is Frobenius stable because both unit conditions are invariant
under the local Galois group. Its total degree is the number of
selected embeddings. In the proof of
Theorem~\ref{thm:allm-finite-pm1}, the $64$ exclusions concern
this set alone. The quartic and cubic computations of
Theorems~\ref{thm:finite-quartic-rigidity}
and~\ref{thm:finite-cubic-rigidity} enumerate all subsets of the
respective sizes, and all their equations are necessary for these
embeddings. In the quartic product cases even one comparison lift
places the image of the field generated by the two coordinates
in a quadratic field. Thus the same proof applies throughout.
\end{proof}

\begin{proposition}\label{prop:canonical-extension}
Let $m\equiv\pm1\pmod7$ and let the modular sum in \eqref{eq:sum}
have $m\ge2$ and $\beta\ne0$. Suppose a letter is a nonunit
at some place above seven. In a canonical chart of Proposition~10.3
with parameters $m',h,\tau$, if $v_7(h)\ne0$ then $[K:\mathbb Q]\le3$.
The shifts may be arbitrary.
\end{proposition}
\begin{proof}
These charts exist by Proposition~10.1. The moves of Section~9
and Lemma~\ref{lem:six-moves} preserve the required conditions,
including realness, the field and the existence of a nonunit
place. They need not preserve integrality of the parameters.
Use Lemma~12.10 if necessary to make $v_7(h)>0$.
The chart still has $m'>0$ a unit at seven, $m'^2\ne1$.

The bound on the number of embeddings of pattern (1) in
Theorem~12.6 applies unchanged. To detail the dependence on $m'$,
the proof of Lemma~12.2 uses $7\mid M$ for the numerator of
$m'h$ and the ramification bound (D24). Lemmas~12.3 and~12.4
are polynomial and monomial computations with $m'$ indeterminate.
The boundary tests of Proposition~12.5 use only invertibility of
$m'$ and the displayed Bernoulli values. The ramification argument
and the estimates on the disc with a pole of $\tau$ in
Lemmas~12.6 and~12.7 also use $v_7(m')=0$ only. In particular
the term $m'hK_{\rm sh}^2$ has valuation
$v_7(h)+2v_7(K_{\rm sh})$ for both new residues.
Thus at most one embedding has pattern (1).

For $\tau\ne1$ this is the only nonunit pattern by
Proposition~10.4. Use the canonical chart if $\tau$ is integral
at seven and its inverse otherwise. The matrix is integral,
with first entry reducing to one and coupling reducing to zero.
Indeed, in the second case
$v_7(\tau-m'h^2)=v_7(\tau)<0$. Any embedding with unit letters
has unit determinant. For integral shifts this follows from the
corner restriction in Theorem~\ref{thm:corner-pm1}, and at a pole
from the edge exclusion in Theorem~\ref{thm:shift-zero-corner},
since a corner would require $\bar X=-1$.
At a pole there are thus no such embeddings by
Lemma~\ref{lem:shift-fifth}. For integral shifts any such
embedding forces $r$ integral, and
Lemma~\ref{lem:two-admissible} and Theorem~\ref{thm:curve-triples}
give at most two on the finite and curve fibres respectively.
Adding the nonunit embedding gives the bound.

For $\tau=1$, pattern (2) becomes pattern (1) on exchange.
Proposition~12.5 with $T=0$ gives at most one embedding in
each pattern, and the existence of either forces a scalar pole
for integral shifts, since exchange multiplies the scalar by a
unit. This excludes a unit-determinant embedding with unit letters.
The preceding corner and shift-pole arguments still apply,
so in this case the degree is at most two.
\end{proof}

\section{Local bounds at seven and the Bloch--Wigner power inequality}\label{app:newzero}
\renewcommand{\thetheorem}{\thesection.\arabic{theorem}}
\renewcommand{\thesubsection}{\thesection.\arabic{subsection}}
\renewcommand{\theequation}{\thesection.\arabic{equation}}
\setcounter{equation}{0}
\setcounter{theorem}{0}
\setcounter{subsection}{0}
\label{sec:zero-transverse}

\begin{theorem}\label{thm:zero-transverse}
Let $m$ be a positive multiple of $7$ and let
$\alpha,\beta,\gamma,B,C\in\mathbb Q\cap\mathbb Z_7$, $r\in\mathbb Q$.
Suppose $x,y\in\overline{\mathbb Q}\setminus\{0,1\}$ satisfy the
signed Nahm equations with a clearing exponent prime to $7$. Put
$X=x/(1-x)$, $Y=y/(1-y)$ and assume
\[
 D_A=(\alpha+X)(\gamma+Y)-m\beta^2\ne0,\qquad
 \lambda_1=r,\qquad \lambda_j=0\quad(2\le j\le6).
\]
At every embedding of $K=\mathbb Q(x,y)$ in $\overline{\mathbb Q}_7$
where $x,1-x,y,1-y$ are units, $D_A$ is a unit and $r$ is integral.
If $\beta\ne0$, there are at most two such embeddings.
If the four letters are units at every place above $7$, then
$[K:\mathbb Q]\le2$ also in the diagonal case, provided $x,y\in(0,1)$
are the distinguished point of a positive definite matrix.
\end{theorem}

In particular the bound holds for a modular sum satisfying the
matrix, shift and letter hypotheses. There is no condition on the
valuation of $m$ beyond positivity of $v_7(m)$, and the coefficient
fibre modulo $7$ need not be finite.

Write $s_1=\cdots=s_4=1$, $s_5=s_6=7$. Denote by $f_j(a,b,Z)$
the rank-one logarithmic coefficient of quadratic parameter $a$,
shift $b$ and saddle coordinate $Z$, multiplied by $s_j$.
Put $F_j(a,b,Z)=(a+Z)^{3j}f_j(a,b,Z)$.
For a parameter $z$ let $U_n^{[z]}(b,Z;w)$ be the rank-one
vertex of order $n$ with the term of degree $d=n-2l+2$ multiplied
by $z^{n+l-1}$. The shift is included in the $n=l=1$ term.
Thus $U_n^{[1]}=U_n$ is the ordinary vertex, and
\[
 U_1^{[z]}(b,Z;w)=\frac{Z(1+Z)}6 w^3-z(Z/2+b)w.
\]
Gaussian expectations below mean formal Wick contractions.

\begin{lemma}[Expansion in the symmetrizer]\label{lem:zero-expansion}
Put
\[
 g=\gamma+Y,\qquad e=m/g^3,\qquad
 a'=\alpha-e g^2\beta^2,\qquad
 b'=B-e g\beta\bigl(gC+(\gamma-1)Y/2\bigr).
\]
For $1\le j\le6$ and $g\ne0$ we have
\begin{equation}\label{eq:zero-expansion}
 s_j\lambda_j=f_j(a',b',X)+e^j F_j(\gamma,C,Y)+e^2 g\beta R_j,
\end{equation}
where $(a'+X)^{3j}R_j$ is a polynomial over $\mathbb Z_{(7)}$
in $\alpha,g\beta,g,e,B,C,X,Y$, with $\gamma=g-Y$.
\end{lemma}
\begin{proof}
With $t^2=e$, take independent centred Gaussians $W,Z$ of variances
$(a'+X)^{-1}$ and $1$. The covariance matrix of
$(W,(Z-tg\beta W)/(tg^2))$ is the inverse saddle Hessian.
The two-coordinate vertex in these variables is
\[
 U_n(B,X;W)+t^n U_n^{[g]}(C,Y;Z-tg\beta W).
\]
Indeed $m^{l+d-1}(tg^2)^{-d}=t^n g^{n+l-1}$.
Changing $(t,Z)$ to $(-t,-Z)$ proves evenness after expectation.

Here are details on denominators, also applicable to other linear
changes of the fluctuations below. At order $2j$ there are at most
$3j$ Wick pairs. In a term of total vertex order at most $12$, a
vertex denominator involving $7$ comes from $d!$ with $d\ge7$
(hence $n\ge5$) or from the Bernoulli number of index six
(hence $n\ge10$). Bernoulli index seven contributes zero.
There can also be a factorial from repeating a vertex at least
seven times in the exponential. The total valuation of these
denominators is at most two, including $d=14$. If the valuation is
two, at least one vertex has $d\ge7$. Cyclically permuting seven
legs of that vertex acts freely on Wick pairings. A fixed pairing
would have to pair this odd orbit internally by a fixed-point-free
involution, which is impossible. The weights are constant on each
orbit, so the moment supplies a factor $7$. Through total order
eight the denominator valuation is at most one. In the case of
seven repeated vertices there, cyclically permute seven of them.
These vertices have order one and odd degree, so their union has
an odd number of legs and none could be paired to a fixed leg in
an invariant pairing. This again supplies a factor $7$.
The formal logarithm through order six adds only denominators prime
to $7$ and uses at most one coefficient of order five or six per
product. This proves integrality after multiplication by
$s_j(a'+X)^{3j}$ and also the integrality of $F_j$.

To first order in $e$ the terms independent of $W$ from the second
coordinate give the second rank-one expansion through that order.
The mixed term of order $t^2$ comes from translating $U_1^{[g]}$.
Its contribution after averaging over $Z$ is
\[
 -e g\beta W\mathbb E\,\partial_Z U_1^{[g]}(C,Y;Z)
 =e g\beta W\bigl(gC+(\gamma-1)Y/2\bigr),
\]
times $\sqrt\varepsilon$ in the exponent. This changes the first
shift to $b'$. Thus the difference between the left side of
\eqref{eq:zero-expansion} and the two rank-one terms is divisible
by $e^2$. Treating $g\beta$ as a single variable, at $g\beta=0$ the
translated vertex has no
$W$ dependence and the two expectations factor. The pure second
term is $e^j F_j(\gamma,C,Y)$ by standardizing the scalar Gaussian,
an identity extending polynomially to $g=0$. Clearing
$(a'+X)^{3j}$ gives the asserted factor $e^2g\beta$.
\end{proof}

\begin{lemma}[Two rank-one computations]\label{lem:zero-tables}
All assertions in this lemma are over $\mathbb F_7$ unless an
exact lift is specified. Off $Z(1+Z)(a+Z)=0$, the equations
$f_1(a,b,Z)=r$, $f_2=\cdots=f_6=0$, with $a,b,r\in\mathbb F_7$,
have precisely the entries in the following table. The columns
$a_0,b_0,r_0,p$ give lifts to characteristic zero, with
$p(Z_0)=0$ and $f_1(a_0,b_0,Z_0)=r_0$, $f_2=\cdots=f_6=0$
exactly. Each $p$ reduces to a separable irreducible polynomial.
The column $J$ is the determinant of
$\partial(f_3,f_5,f_6)/\partial(Z,a,b)$ and
$H=Z(1+Z)\partial_Zf_5/(a+Z)$, evaluated at the indicated root.
In every row $\partial_b f_5=0$ modulo seven.
\[
\begin{array}{rrrl|ll}
a_0&b_0&r_0&p(Z)&J&H\\ \hline
0&0&0&Z+2&5&2\\
0&1&0&Z+2&5&2\\
0&1/2&1/16&Z+2&3&2\\
1&0&1/48&Z-1&4&5\\
1&-1/2&1/12&Z-1&2&5\\
1&1/2&1/12&Z-1&2&5\\
2&0&1/40&Z^2-Z-1&6Z+1&3Z+2\\
2&1&9/40&Z^2-Z-1&5Z+3&3Z+2\\
1/2&0&1/60&Z^2+Z-1&6Z+6&6Z+3\\
1/2&1/2&1/15&Z^2+Z-1&6Z&6Z+3\\
-1&-1/2&-17/120&Z^2+3Z+1&5Z+2&3Z+1\\
-1&1/2&7/120&Z^2+3Z+1&6Z+5&3Z+1
\end{array}
\]

For $g_0,c_0,u\in\mathbb F_7$ consider just
$f_1(g_0,c_0,T)=u$, $f_2(g_0,c_0,T)=0$, off
$T(1+T)(g_0+T)=0$. For each triple the common support is empty,
a single rational point or a single irreducible quadratic.
In the quadratic cases put
$L=\sum_{i=1}^6\binom7i T^i/(7(g_0+T)^7)$, reducing the integer
coefficients after division by $7$. The table gives all quadratic
cases, with $L$ reduced modulo the indicated polynomial.
\[
\begin{array}{rrrl|l}
g_0&c_0&u&p(T)&L\\ \hline
2&0&3&T^2+6T+6&4T+5\\
2&1&6&T^2+6T+6&4T+5\\
3&0&5&T^2+5T+2&T+6\\
3&4&3&T^2+3T+6&T+5\\
3&5&3&T^2+5T+3&3T+4\\
4&0&2&T^2+T+6&T+4\\
4&4&1&T^2+T+6&T+4\\
5&0&0&T^2+6T+4&T+3\\
5&4&5&T^2+4T+5&T+2\\
5&6&0&T^2+4T+6&3T+6\\
6&3&4&T^2+3T+1&4T+6\\
6&4&0&T^2+3T+1&4T+6
\end{array}
\]
\end{lemma}
\begin{proof}
For reproducibility, put $P_0(Z)=Z$ and
$P_{h+1}(Z)=Z(1+Z)P_h'(Z)$. Write
\[
 U_n=-\sum_{l=0}^{\lfloor(n+2)/2\rfloor}
 \frac{\mathsf B_l(-1)^k}{l!k!}P_{n-l}(Z)w^k
 -\mathbf 1_{n=1}bw,\qquad k=n-2l+2,
\]
with $\mathsf B_1=-1/2$. Set $V_0=1$,
$V_n=n^{-1}\sum_{i=1}^n iU_iV_{n-i}$, and average $V_{2j}$
using $w^{2h}\mapsto(2h-1)!!/(a+Z)^h$ and zero odd moments.
Call the result $T_j$. Then $f_j=s_j l_j$ for
$l_j=T_j-j^{-1}\sum_{i=1}^{j-1} i l_i T_{j-i}$.
For each of $7^3$ triples, take the monic gcd of the numerators
after multiplying the $j$th equation by $(a+Z)^{3j}$ and remove
all factors of $Z(1+Z)(a+Z)$. The two tables use all six equations
and the first two, respectively. The remaining nonconstant gcds
are the listed linear or quadratic polynomials, allowing also
linear gcds in the second calculation. Differentiation, division
modulo the corresponding polynomial, and exact substitution at the
lifts give the other entries. The accompanying verifier
\texttt{verify\_zero.py} implements these finite operations.
\end{proof}

\begin{lemma}[The singular corner]\label{lem:zero-corner}
Let $m\ne0,\alpha,\gamma,B,C$ be $7$-integral rationals, and let
$\beta\in\mathbb Q$ with $v_7(m)/3+v_7(\beta)>0$, taking
$v_7(0)=+\infty$. Suppose the signed Nahm equations hold with
any clearing exponent and $D_A\ne0$.
Assume $\lambda_2=\cdots=\lambda_5=0$ and the four letters are
units at the place under consideration. Write $v(7)=1$ and put
\[
 t^3=m,\quad h=\alpha+X,\quad g=\gamma+Y,\quad
 b=t\beta,\quad k=g/t.
\]
If $v(k)\ge0$, then $h$ and $k$ are units.
In particular, when $m$ is a unit and $7\mid\beta$, the
determinant is automatically a unit.
\end{lemma}
\begin{proof}
Work in a finite extension containing the roots used in the proof,
reducing modulo its maximal ideal. In the fluctuation variables
$(w_1,t^2w_2)$ the Hessian is
$\left(\begin{smallmatrix}h&b\\b&k\end{smallmatrix}\right)$.
The second vertex is $U_n^{[t]}$, since
$m^{l+d-1}t^{-2d}=t^{n+l-1}$.
Choose $q$ of valuation $\min(v(h),v(k),v(b))$, and put
$H=h/q$, $K'=k/q$, $c=b/q$, $\Delta=HK'-c^2$.
Multiplying the fluctuations by $\sqrt q$ and the series parameter
$\sqrt\varepsilon$ by $q^{3/2}$ gives the inverse covariance
$\left(\begin{smallmatrix}H&c\\c&K'\end{smallmatrix}\right)$
and vertices $U_n^{[q]}$, $U_n^{[qt]}$. The vanishings persist.
Write $p=X(1+X)$, $p'=Y(1+Y)$, both units.

Suppose at least one of $h,k$ is a nonunit. If $q$ is a unit,
then $c$ reduces to zero and exactly one diagonal entry is a unit.
Multiply the coefficient of order $2j$ by $\Delta^{3j}$.
Upon reduction only terms with $3j$ pairs survive, hence only the
cubic vertex $(pW^3+p'V^3)/6$ with covariance
$\left(\begin{smallmatrix}K'&-c\\-c&H\end{smallmatrix}\right)$.
Only one Gaussian is active, so the second logarithmic coefficient
is $5/16$ times a unit, a contradiction.

Suppose now $v(q)>0$. The same cubic reduction applies even
without assuming $\Delta$ nonunit, since every other vertex term
has a positive power of $q$. Write $M_j$ for the expectation of
the $2j$th power of this cubic divided by $(2j)!$, using the
displayed adjugate covariance. Then $M_3=0$ in the residue field.
Indeed diagonalize the covariance over its algebraic closure.
Every monomial of degree $18$ has one exponent greater than six,
so its Gaussian moment vanishes in characteristic seven.
The same observation in degree $12$ gives
\[
 M_2=\frac{6(5!!)^2}{4!\,6^4}p^2(p')^2\Delta^3 .
\]
To see this, only the monomial $W^6V^6$ can contribute after
diagonalization. Its coefficient in a homogeneous form of degree
$12$ is multiplied by the sixth power of the determinant of a
linear substitution, as is seen on diagonal matrices, swaps and
shears using $(W+zV)^7=W^7+z^7V^7$. The identity also holds for
a singular covariance by polynomial continuation.
The logarithmic vanishings give $M_j=M_1^j/j!$ for $j=2,3$.
Hence $M_1=M_2=0$ and $\Delta\equiv0$.
The rank-one covariance now shows $c$ is a unit, since otherwise
exactly one diagonal entry is a unit and $M_1\ne0$.
Replacing $q$ by $b$, we have $c=1$ and
\begin{equation}\label{eq:zero-cubic}
 HK'\equiv1,\qquad H^3\equiv p/p'.
\end{equation}
Indeed on the rank-one line $W=-V/H$ the cubic must vanish.

We next prove $v(b)\ge1$. We know $v(b)\ge1/3$ because $v(b)$
is a positive multiple of $1/3$. Since $v(h)=v(b)$,
$v(g)=v(t)+v(b)$, the first logarithmic Nahm equation expanded at
$X=-\alpha$, $Y=-\gamma$ gives
\[
 \frac{\Lambda}{b^2}\equiv\frac{H^2}{2p}+\frac{K'}{p'}
 \equiv\frac{3H^2}{2p},\qquad
 \Lambda=(\alpha-1)\log(1-\alpha)-\alpha\log\alpha
          -\beta\log\frac{\gamma}{\gamma-1}.
\]
In fact the derivative in $X$ is $-h/p$ and that in $Y$ is
$-\beta/p'$. The omitted powers $h^n/n$ for $n\ge3$ and
$\beta g^n/n$ for $n\ge2$ have valuation greater than $2v(b)$.
The right side is a unit by \eqref{eq:zero-cubic}.
Indeed $v(\beta g^n)=2v(b)+(n-1)v(g)$.
As $\Lambda\in\mathbb Q_7$, this forces $2v(b)$ to be an
integer and hence $v(b)\ge1$.

Now $\Delta=HK'-1$ has positive valuation and is nonzero.
Use independent standard Gaussians $\xi,\eta$ and substitute
\[
 W=\frac{\xi}{\sqrt H}-\frac{\eta}{\sqrt H\sqrt\Delta},
 \qquad V=\frac{\sqrt H\,\eta}{\sqrt\Delta}.
\]
Multiply each order $n$ by $\Delta^n$. The cubic becomes
\[
 A\xi\eta^2+E\eta^3+O(\sqrt\Delta),\qquad
 A=\frac{p}{2H^{3/2}},\qquad
 E=\frac{p'H^3-p}{6H^{3/2}\sqrt\Delta},
\]
where the error has integral coefficients times $\sqrt\Delta$.
Every other vertex term has a factor $b^{n+l-1}$ and a
nonnegative power of $\sqrt\Delta$, since $2n-d=n+2l-2\ge0$.
If $E$ had negative valuation, division of the second logarithmic
coefficient by $E^4$ would leave the nonzero coefficient $405$
of a single standard cubic, impossible. Thus $E$ is integral.

Write $T_j^*$ for the new raw coefficients, before taking the
logarithm. Their vanishings in logarithmic form give
$T_j^*=(T_1^*)^j/j!$ for $2\le j\le5$. Set $z=E^2/A^2$ and
\[
 P_j(z)=\sum_{i=0}^j
 \frac{(2i-1)!!(6j-2i-1)!!}{(2i)!\,(2j-2i)!}z^{j-i}.
\]
These are the moments of the two displayed cubic terms divided by
$A^{2j}(2j)!$. Every summand of $P_2$ has a moment of degree at least eight in $\eta$. Thus $T_2^*\equiv A^4P_2(z)\equiv0$, whence
$T_1^*\equiv A^2(3+15z)/2\equiv0$, so $z\equiv-3$.
For $j=3,5$, the coefficients of $P_j$ lie in $7\mathbb Z_{(7)}$
and direct substitution gives
\[
 P_3(-3)/7\equiv2,\qquad P_5(-3)/7\equiv5\pmod7.
\]

For clarity we bound every omitted term of $T_j^*$ for $j=3,5$.
Put $L=\sum(n+l-1)$ over its vertices. Its Gaussian degree is
$6j-2L$. An even moment of degree at least $8$ contributes a
factor $7$, and one of degree at least $22$ contributes two.
For $j=3$, $L=0,1$, the two moments together contribute at
least one factor with no denominator at seven. For $j=5$,
$L=0,1$ the degree is at least $28$, giving at least two factors.
For $j=5$, $L=2$ it gives at least one. Through $L=3$ the only
possible denominator at seven is one factor from repetitions.
For $L\ge4$ the denominator valuation is at most two as in
Lemma~\ref{lem:zero-expansion}. Each term has $b^L$, and for
$L=0$ any omitted cubic term has an extra $\sqrt\Delta$.
Thus all omitted terms have valuation strictly greater than one.
It follows that $v(T_3^*)=v(T_5^*)=1$, contradicting
$3v(T_1^*)=5v(T_1^*)=1$. This excludes the corner.
\end{proof}

\begin{lemma}\label{lem:zero-det}
Under the hypotheses of Theorem~\ref{thm:zero-transverse}, at any
place with unit letters, $D_A$ is a unit and $r$ is integral.
\end{lemma}
\begin{proof}
Retain the notation of Lemma~\ref{lem:zero-corner}, with $7\mid m$.
If $v(g)>v(t)$, that lemma gives an immediate contradiction.
Thus $g\ne0$ and $e=m/g^3$ is integral.
If $v(g)=v(t)$ then $h$ is a unit by the same lemma.
If $v(g)<v(t)$, multiply \eqref{eq:zero-expansion} for $j=2$
by $(a'+X)^6$ and reduce. A nonunit $h$ would give
\[
 0=F_2(-\bar X,\bar B,\bar X)=\tfrac5{16}(\bar X(1+\bar X))^4,
\]
impossible. In either case $a'+X$ is a unit and
\eqref{eq:zero-expansion} gives integrality of $r$.

To rule out $v(g)=v(t)$, recall that
$F_j(-Y,C,Y)=c_j(Y(1+Y))^{2j}$ for $1\le j\le4$, by retaining
only the scalar cubic. The $c_j$ are obtained by taking the
logarithm of the series with coefficients
$(6j-1)!!/((2j)!\,6^{2j})$. They reduce to $4,6,5,6$.
In this case $g$ is a nonunit and $e$ is a unit.
With $u=\bar e(\bar Y(1+\bar Y))^2\ne0$,
$a=\bar\alpha$, $b=\bar B$, $Z=\bar X$, reduction gives
\[
 f_1(a,b,Z)+4u=\bar r,\qquad
 f_j(a,b,Z)+c_j u^j=0\quad(2\le j\le4).
\]
There are no such roots. For each of the $343$ triples
$(a,b,\bar r)$ put $N=(\bar r(a+Z)^3-F_1(a,b,Z))/4$.
The gcd of $F_j(a,b,Z)+c_jN^j$, $j=2,3,4$, after removing
factors of $Z(1+Z)(a+Z)N$, is $1$ in every case.
This finite calculation is included in \texttt{verify\_zero.py}.

It remains to exclude $0<v(g)<v(t)$. Now $v(e)>0$, so the
first table of Lemma~\ref{lem:zero-tables} applies at
$(\bar\alpha,\bar B,\bar X)$. Choose the indicated exact lift
$(a_0,b_0,X_0)$ with the same residues. The values of
$(f_3,f_5,f_6)$ at $(a',b',X)$ belong to the ideal
$I=(e^2g\beta,e^3)$ in the valuation ring by
\eqref{eq:zero-expansion}. The divided-difference matrix between
these two triples reduces to the unit Jacobian in the table.
Consequently the triples agree modulo $I$.
Since $f_2(a_0,b_0,X_0)=0$, this gives $f_2(a',b',X)\in I$.
Divide \eqref{eq:zero-expansion} for $j=2$ by $e^2$ and reduce.
We obtain $0=F_2(-\bar Y,\bar C,\bar Y)$, again impossible.
Thus $g$ and $h$ are units, proving the assertion.
\end{proof}

\begin{proof}[Proof of Theorem~\ref{thm:zero-transverse}]
Call an embedding admissible when the four letters are units.
By Lemma~\ref{lem:zero-det}, $D_A$ is a unit at each such
embedding and $r$ is integral if any exists. In what follows we
may assume that at least one exists. As $g$ is a unit, rewrite
\eqref{eq:zero-expansion} as
\[
 s_j\lambda_j=f_j(a',b',X)+m^jf_j(\gamma,C,Y)+m^2\beta\widetilde R_j,
 \qquad \widetilde R_j=g^{-5}R_j .
\]
By the unit Jacobian of the cleared Nahm equations, each admissible
embedding is unramified and two distinct admissible embeddings have
different residue pairs. Indeed, lifting over the unramified extension
of the residue field gives a solution by Hensel's lemma, unique even
after a ramified extension since the determinant is a unit.
The set of residue pairs is Frobenius-stable.
Work in a common unramified extension with valuation ring $W$.
At an admissible embedding, $g$ and $\alpha+X$ are units since
$D_A\equiv(\alpha+X)g\pmod7$.

By Lemma~\ref{lem:zero-expansion} the first table applies with
$(a,b,Z)=(\bar\alpha,\bar B,\bar X)$. For all embeddings the
same row occurs. Lift $\bar X$ to the unique nearby root $X_0$
of its polynomial $p$. The three functions $(f_3,f_5,f_6)$
vanish at $(a_0,b_0,X_0)$, and their Jacobian determinant is a unit.
At $(a',b',X)$ they lie in the ideal $I=(m^2\beta,m^3)W$ by
\eqref{eq:zero-expansion}. Consequently
\begin{equation}\label{eq:zero-close}
 (a',b',X)\equiv(a_0,b_0,X_0)\pmod I.
\end{equation}
Indeed the matrix of divided differences is congruent to the
Jacobian and is therefore invertible over $W$.

If $\beta$ is a unit, the first coordinate gives
$(\alpha-a_0)/m\equiv\beta^2/(\gamma+Y)\pmod7$.
This fixes $\bar Y$ uniquely, since $a_0$ is the same for both
roots in a quadratic row. There are at most two residue pairs.

Suppose now $7\mid\beta$ in $\mathbb Z_7$, including $\beta=0$.
Then $I\subseteq 7m^2W$. Applying the first two equations of
\eqref{eq:zero-expansion} with \eqref{eq:zero-close} gives
\[
 f_1(\gamma,C,Y)\equiv(r-r_0)/m\pmod7,\qquad
 f_2(\gamma,C,Y)\equiv0\pmod7.
\]
In particular the rational quotient in the first congruence is
integral at seven. The second table applies. A degree above two
can occur only if both coordinates have quadratic support.
In that case any Frobenius-stable set with more than two pairs
consists of all four pairs $(u_i,t_j)$, $i,j\in\{1,2\}$, with
$u_2=u_1^7$ and $t_2=t_1^7$.

Assume first that $\beta\ne0$ and that all four pairs occur.
Write $X_{ij},Y_{ij}$ for their lifts and $x_{ij},y_{ij}$ for
the corresponding original coordinates. The logarithmic Nahm
equations hold in $W$ because the signs disappear on taking
logarithms. Since the derivative of
$\log(1-x)-\alpha\log x$ in coordinate $X$ is
$-(\alpha+X)/(X(1+X))$, a unit, they imply
\[
 X_{i1}-X_{i2}\in7\beta W,\qquad
 Y_{1j}-Y_{2j}\in7m\beta W.
\]
These estimates use divided differences within one residue disc,
where the quotient reduces to the indicated derivative. Put
$\ell_j=\log(y_{ij})/7\bmod7$, independent of $i$ by the second
estimate. Then
\[
 \frac{X_{i1}-X_{i2}}{7\beta}\equiv
 -\frac{u_i(1+u_i)}{\bar\alpha+u_i}(\ell_1-\ell_2)\pmod7.
\]

Take the alternating sum over the four pairs of
\eqref{eq:zero-expansion} for $j=5$, dividing by $7\beta$.
The remainder vanishes modulo $7$ since $7\mid m$. The pure
second-coordinate term also vanishes, by the second estimate above
applied to each column. Within a row the differences of $a'$ lie in
$m\beta^2 W\subseteq49\beta W$ and those of $b'$ in
$m\beta W\subseteq7\beta W$. Since $\partial_b f_5=0$ in the
first table, only the $X$ derivative remains after reduction.
Thus
\[
 (H(u_1)-H(u_2))(\ell_1-\ell_2)=0.
\]
The first factor is nonzero by the first table.

For the second factor, write $t=t_j$, $Y=[t]+7\eta$ modulo $49$,
where $[t]$ is the Teichm\"uller lift, and put
$L_0=\log(1+[t])/7\bmod7$. The second logarithmic equation gives
$\ell_j=-(1+t)L_0/(\bar\gamma+t)$, since
$m\beta\log x\equiv0\pmod{49}$. The binomial expansion of
$(1+[t])^7$ compared with its Witt Frobenius gives
\[
 L_0^7=-\frac{\sum_{h=1}^6(\binom7h/7)t^h}{(1+t)^7}.
\]
Indeed the logarithm of the seventh power is zero modulo $49$,
whereas the logarithm of its Frobenius image is $7L_0^7$
modulo $49$. It follows that $\ell_j^7=L(t_j)$ in the second table.
Every displayed $L$ is nonconstant linear modulo its quadratic,
so $\ell_1\ne\ell_2$. This contradiction excludes the four pairs.

Finally suppose $\beta=0$ and the point is distinguished with all
embeddings admissible. Each coordinate separately has at most two
residues and is determined by its residue by the scalar unit Jacobian.
Thus each has degree at most two. If $1-z=z^{p/q}$ for
$0<z<1$ and coprime positive $p,q$, then
$w=z^{1/q}\in\mathbb Q(z)$ by B\'ezout's identity and
$w^p+w^q=1$. Unless $p=q=1$, $w$ is a unit. In degree two its
conjugate must be $-1/w$, because $1/w>1$ cannot satisfy the
equation. With $h=\max(p,q)$ and $k=\min(p,q)$, conjugating
shows $h$ is even, $k$ odd and $w^h+w^{h-k}=1$.
Hence $h=2k$ and $k=1$. Both quadratic coordinates therefore
belong to $\mathbb Q(\sqrt5)$, proving the assertion.
\end{proof}

\begin{theorem}\label{thm:zero-pole}
Suppose $m$ is a positive multiple of $7$,
$\alpha,\gamma,B,C\in\mathbb Q\cap\mathbb Z_7$ and
$\beta\in\mathbb Q$ has $d=-v_7(\beta)>0$. Let
$x,y\in\overline{\mathbb Q}\setminus\{0,1\}$ satisfy the signed
Nahm equations with any clearing exponent,
$D_A\ne0$, $\lambda_1=r\in\mathbb Q$ and
$\lambda_j=0$ for $2\le j\le6$.
Put $s=v_7(m)$, $g=\gamma+Y$.
If $s<2d$ there is at most one embedding with unit letters.
If $s\ge2d$, there are at most two embeddings with unit letters
when $s\ne3d$, and at most two with unit letters and $v(g)<d$
when $s=3d$. In particular if $s\ne3d$ and the four letters are
units at every place above seven, then $[\mathbb Q(x,y):\mathbb Q]\le2$.
\end{theorem}
\begin{proof}
First extend the first table of Lemma~\ref{lem:zero-tables}
to $a\in\overline{\mathbb F}_7$ while $b,r\in\mathbb F_7$.
No additional entries arise and each pair $(b,r)$ determines at
most one row. For the finite check, over $\mathbb F_7$ put
\[
 Q=Z^3+5Z^2+5,\qquad N=2Z^4+2Z^2+6Z .
\]
The rank-one recurrence gives
\[
 F_5=4Z(1+Z)(a+Z)^8(a^7Q+N).
\]
Since $\gcd(Q,N)=1$, each allowed point has $Q\ne0$ and
$a^7=-N/Q$. For each of the $49$ pairs $(b,r)$ take the
polynomials $F_1-r(a+Z)^3,F_2,F_3,F_4,F_6$, raise them to the
seventh power and substitute $a^7=-N/Q$. Clear powers of $Q$
and remove factors of $Z(1+Z)Q(Z^7Q-N)$ from the gcd.
The result is $1$ in $37$ cases and the indicated polynomial
$p(Z)$ in each of the twelve rows. The calculation is verified in
\texttt{verify\_zero.py}. Frobenius is injective, so each such
root determines $a$ uniquely.

Fix an embedding with unit letters as in the statement, taking
$v(g)<d$ if $s=3d$. Put $M=m\beta^2$, $w=v(M)=s-2d$ and
$h=\alpha+X$. First suppose $s<3d$ and $v(g)>w$.
In the fluctuations $(w_1,m\beta w_2)$ the Hessian is
$\left(\begin{smallmatrix}h&1\\1&g/M\end{smallmatrix}\right)$,
with unit determinant. The second vertex of degree $n-2l+2$
has multiplier $\beta^{-n}M^{l-1}$. Its valuation
$nd+(l-1)w$ is positive. Indeed if $w\ge0$ it is at least
$d-w>0$, and if $w<0$ it is at least $ns/2>0$.
By the same denominator cancellation as in
Lemma~\ref{lem:zero-expansion}, the second vertices therefore
disappear from the normalized coefficients upon reduction.
Put $T=g/M$ and $V=T/(hT-1)$.
The first variance $V$ reduces to zero, so only the constants in
the first vertices remain. From $\lambda_3=0$ we obtain
$P_2(\bar X)=\bar X(1+\bar X)(1+2\bar X)=0$,
whence $\bar X=-1/2=3$ and $\bar r=-\bar X/12=5$.
Write $G_j(X,V)$ for the normalized first coefficient at variance
$V$, namely $V^{3j}F_j(1/V-X,B,X)$, a polynomial.
At $(\bar X,\bar V)=(3,0)$ we have, independently of $\bar B$,
\[
 \frac{\partial(G_3,G_5)}{\partial(X,V)}=
 \begin{pmatrix}4&4\\6&0\end{pmatrix}\pmod7 .
\]
This follows from the scalar recurrence and is checked in
\texttt{verify\_zero.py}. We prove uniqueness over this residue.

If $w\ge0$, then $Y=MT-\gamma$ is integral as a polynomial in
$T$. The corrections to $G_3,G_5$ from the second vertex have
coefficients of positive valuation after inverting $hT-1$.
Since $\partial V/\partial T\equiv-1$, the displayed matrix gives
uniqueness in the residue disc of $(X,T)$ by divided differences.

Suppose $w<0$, and put $a=-w=2d-s$. Now
$T=(\gamma+Y)/M$. If $d\le s$, the corrections to $G_3,G_5$
have coefficients of valuation greater than $a$ in $X,Y$ after
inverting $hT-1$. In fact all second terms have valuation
at least $d$ from their multiplier (at least $s$ for even
orders). Equality with $a$ can occur only when $d=s=a$,
for a linear term of order one or a constant of order two.
The constant contributes only to $\lambda_1$. A single such
linear term can be evaluated at $T=0$ since $v(T)\ge a$.
Then the first fluctuation has zero variance and just one first
leg can contract with the linear term. The logarithm removes the
independent constants, so the only possible contributions to
$G_3,G_5$ would involve first linear terms of orders five and
nine. Both vanish by $\mathsf B_3=\mathsf B_5=0$.
For two embeddings let $J=(\delta X,\delta Y)$ denote the
difference ideal, and $\mathfrak m$ the maximal ideal of a
common valuation ring. The displayed matrix implies
$\delta X,\delta V\in7^a\mathfrak m J$.
Since $V=T/(hT-1)$, this implies
$\delta T\in7^a\mathfrak m J$ and hence
$\delta Y\in\mathfrak m J$, proving uniqueness.

If $d>s$, then $a>s$. The only second term with multiplier
of valuation at most $s$ is the same constant $-mY/12$ at
order two. Thus $s_5\lambda_5=G_5(X,0)$ and
$\lambda_1=-X/12-mY/12$ up to corrections with coefficients of
valuation greater than $s$. The first equality gives
$\delta X\in7^s\mathfrak m J$ and the second then gives
$\delta Y\in\mathfrak m J$, as required.
All coefficient estimates here use cancellation of denominators
before specializing the second multipliers, by the Wick pairing
argument of Lemma~\ref{lem:zero-expansion}.

This proves the assertion for $s<2d$. In the remaining cases
with $s<3d$ we may now consider $v(g)\le w$.
The embeddings just treated cannot coexist with those of the
first table, since that table has no $\bar r=5$.

If $s>3d$, then $v(t\beta)>0$ for $t^3=m$.
The proof of Lemma~\ref{lem:zero-det} excludes $v(g)>d$ without
change. Indeed Lemma~\ref{lem:zero-corner} excludes $v(g)>s/3$.
For $d<v(g)\le s/3$ the expansion
\eqref{eq:zero-expansion} uses only $g\beta$, of positive
valuation, so the critical gcd and the argument with the ideal
$(e^2g\beta,e^3)$ apply as written.

Now $0\le v(g)\le\min(w,d)$. Put $U=M/g$, $a'=\alpha-U$,
$u=v(U)$, $e=m/g^3$. We have
\[
 u\ge0,\qquad v(e)=u+2(d-v(g))>0.
\]
With $L^2=U$, $A^2=e$, $L=A g\beta$, the conditional Gaussian
formula of Lemma~\ref{lem:zero-expansion} has second vertex
$A^n U_n^{[g]}(C,Y;Z-LW)$. Its corrections to $f_j(a',B,X)$,
after clearing $(a'+X)^{3j}$, have integral coefficients as
polynomials in $A,L,g,\alpha,B,C,X,Y$, and each contains $A$.
Thus $a'+X$ is a unit by the second equation, using
$F_2(-X,B,X)=5(X(1+X))^4/16$, and $r$ is integral.
The extended first table applies at $(a',B,X)$.
Write $(a_0,b_0,X_0)$ for the exact lift of this row.

Put $b'=B-AL(gC+(\gamma-1)Y/2)$.
For $j=3,5,6$, write
\[
 s_j\lambda_j=f_j(a',b',X)+R_j^*.
\]
Then $v(R_j^*)>u$. For $u=0$ every correction contains $A$.
For $u>0$ expand by total degree in $A,L$, holding $a'$ fixed.
Only even total degrees survive. At degree two the term $AL$ is
absorbed into the shift as in Lemma~\ref{lem:zero-expansion}
and the pure $A^2$ term contributes only to $j=1$ by independence.
All remaining terms have valuation at least $2u$.
The invertible divided-difference matrix now gives
\[
 v(\alpha-a_0-U)>u,\qquad v(\alpha-a_0)=u.
\]
Thus the pair $(\bar B,\bar r)$ fixes $u$ and fixes
$k=v(g)=w-u$, an integer. It also fixes the residue of
$T=g/7^k$, a unit, by the first inequality.

For two embeddings with the same $\bar X$ let $\delta$ denote
differences and put $J=(\delta X,\delta T)$ in a common valuation
ring with maximal ideal $\mathfrak m$. We have
$\delta R_j^*\in7^u\mathfrak m J$. Indeed when $g=7^kT$,
$L^2=M/g$, $A^2=m/g^3$ and $AL=m\beta/g^2$ are constants
times powers of $T$, and $Y=7^k T-\gamma$. Each even-degree
monomial in $A,L$ used above retains the stated valuation in its
coefficient as a Laurent monomial in $T$. The other denominators
are powers of the unit $a'+X$.
The invertible matrix for $(f_3,f_5,f_6)$ gives
$\delta X,\delta a'\in7^u\mathfrak m J$. But
$\delta a'=7^{-k}M\delta T/(T_1T_2)$, whence
$J\subseteq\mathfrak m J$ and $J=0$.
There is at most one embedding per root of the indicated $p$.
\end{proof}

\begin{lemma}[Critical pole]\label{lem:zero-critical}
Under Theorem~\ref{thm:zero-pole} with $s=3d$, suppose an embedding
has unit letters and $v(g)\ge d$. Then $v(g)=d$,
$\bar\gamma\notin\{0,1\}$ and $\bar X\in\mathbb F_7$.
With $M=m\beta^2$, $T=g/M$ and $z=1/(m\beta^3)$ we have
\[
 (\bar\alpha+\bar X)\bar T=1,\qquad
 \bar X(1+\bar X)=
 \bar z\bar\gamma(\bar\gamma-1)(\bar\alpha+\bar X)^3.
\]
Consequently, if the latter cubic has no root in
$\mathbb F_7\setminus\{0,-1\}$, the two-embedding bound for unit
letters holds also when $s=3d$.
\end{lemma}
\begin{proof}
Put $h=\alpha+X$, $D=hT-1$ and $c=zY(1+Y)$.
In the variables $(w_1,m\beta w_2)$ the Hessian is
$\left(\begin{smallmatrix}h&1\\1&T\end{smallmatrix}\right)$,
and the second vertex is $z^nU_n^{[M]}$. Thus only its cubic
$cV^3/6$ survives reduction. Here $\bar Y=-\bar\gamma$
and $\bar c=\bar z\bar\gamma(\bar\gamma-1)\ne0$.

First suppose $D$ is a unit. For the ordinary first vertex and
pure cubic second vertex, write $L_j$ for the reduced logarithmic
numerator with multiplier $s_jD^{3j}$. In the notation $Q,N$ of
Theorem~\ref{thm:zero-pole}, evaluated at $X$, one has
\[
 L_5=4X(1+X)D^8\bigl((\bar\alpha T^7-1)Q+NT^7\bigr),
\]
where in this calculation all variables denote their residues.
Thus $T^7=Q/(\bar\alpha Q+N)$, with nonzero denominator by
coprimality. For each of the $294$ triples
$(\bar\alpha,\bar B,\bar c)\in\mathbb F_7^2\times\mathbb F_7^\times$,
raise $L_2,L_3,L_4,L_6$ to the seventh power and substitute this
expression. The gcd after clearing denominators and removing
factors of $X(1+X)(\bar\alpha Q+N)(X^7Q-N)$ is always $1$.
For the exact check in \texttt{verify\_critical.py}, multiply the
first exponential series in Lemma~\ref{lem:zero-tables} by the
series with $q$th term $(cV^3/6)^q/q!$ in order $q$.
For a monomial $W^iV^k$ the pairing with $l$ cross pairs has weight
\[
 \frac{i!k!(-1)^lT^u h^v}{2^{u+v}u!v!l!D^{u+v+l}},
 \qquad u=(i-l)/2,\quad v=(k-l)/2,
\]
summed over nonnegative integers $l,u,v$ satisfying these
relations. Taking the logarithm gives the asserted identity and
finite computation.

Now $\rho=v(D)>0$, so $h,T$ are units and $v(g)=d$.
Reduction of $D^6\lambda_2$ leaves just the cubic at the rank-one
adjugate covariance. As in \eqref{eq:zero-cubic} this forces
$c h^3\equiv X(1+X)$. To prove rationality of the residue we
again use the two standard Gaussians in the proof of
Lemma~\ref{lem:zero-corner}, replacing $H,\Delta,p'$ there by
$h,D,c$, respectively. Multiply each order $n$ by $D^n$.
The same argument with the second logarithmic coefficient gives
\[
 E=\frac{ch^3-X(1+X)}{6h^{3/2}\sqrt D}\quad\text{integral}.
\]
Besides the two cubic terms, a quartic $G\eta^4$ now survives
with integral $G$. Every other vertex term has a positive power
of $\sqrt D$ or of $M$, before scalar denominators.
Every monomial in the resulting leading raw coefficient of order
four has $\eta$-degree at least eight. Thus $T_2^*\equiv0$, and
$T_1^*\equiv0$ by the logarithmic vanishings.

Suppose $\rho\le1/3$. We claim $P_5(X)\equiv0$, where
$P_5$ is the scalar derivative polynomial. Indeed in
$7T_5^*=7(T_1^*)^5/120$ the right side has valuation greater than
one. In the left side the two first-coordinate vertices of order
five and degree seven contribute
\[
 7\frac{13!!}{2(7!)^2}D^3T^7P_5(X)^2 .
\]
The scalar is a unit. All other contributions have valuation
greater than $3\rho$. To check this, the Bernoulli denominator
at index six occurs only at order ten, with factor $D^{10}$.
Two degree-seven vertices with at least one from the second
coordinate have an additional positive power of $M$.
Every other factorial denominator cancels by the pairing argument
of Lemma~\ref{lem:zero-expansion}. Hence terms carrying a positive
power of $\sqrt D$ or $M$ then have valuation greater than one,
including the external $7$.
For the surviving cubic and quartic terms the $\eta$-degree is
at least twenty, giving a factor seven from the moment.
If a repetition denominator contains seven, at least eight
cubics occur and the total Gaussian degree is at least $28$,
giving two factors. This proves the claim.
But $P_5(X)\equiv X(1+X)(1+X(1+X))^2$,
so $\bar X\in\{2,4\}$.

Finally let $\rho>1/3$. A repeated root of the displayed cubic
over $\mathbb F_7$ is rational by degree, so take a simple root.
Since $v(g)\ge1$, integrality of $E$ implies that $X$ is
within valuation at least $\min(1,\rho/2)>1/6$ of the unramified
lift of the root of $z\gamma(\gamma-1)(\alpha+X)^3-X(1+X)$.
This follows by the unit derivative at the simple root.
Thus both $\log x$ and $\log(1-x)$ have positive valuation by
convergence of the logarithm in that disc.
The first Nahm equation gives $v(\beta\log y)>0$.
Expanding at $Y=-\gamma$ shows
\[
 \frac1M\log\frac{\gamma}{\gamma-1}
       +\frac{T}{\gamma(\gamma-1)}\equiv0.
\]
The first summand is therefore integral in $\mathbb Q_7$,
so $\bar T\in\mathbb F_7$. Since $hT\equiv1$, this proves
$\bar X\in\mathbb F_7$.
\end{proof}
\subsection{A bound on the two shifts when seven divides the symmetrizer}
\label{sec:zero-shift-bound}

\begin{proposition}\label{prop:zero-shift-bound}
Suppose $s=v_7(m)>0$, the matrix entries $\alpha,\beta,\gamma$
are integral at seven, and $B,C$ are rational. Suppose at one
place the four letters and $D_A$ are units.
If $\lambda_2=\cdots=\lambda_5=0$, then
\[
 v_7(B)\ge0,\qquad v_7(C)\ge-2s/3.
\]
If also $\lambda_6=0$, the second inequality is strict.
\end{proposition}

\begin{proof}
Write $h=\alpha+X$ and $g=\gamma+Y$. Both are units.
Separate the linear shift leaves $-B w_1$ and $-mC w_2$ in the
connected Wick expansion of the logarithm. The contraction of
a leaf onto a leg of type one or two contributes respectively
$-L_1$ or $-L_2$, where
\[
 L_1=(gB-m\beta C)/D_A,\qquad
 L_2=(hC-\beta B)/D_A.
\]
A graph consisting solely of leaves contributes only to
$\lambda_1$. In $\lambda_j$ let $q_i$ be the number of leaves
attached to type $i$ and $q=q_1+q_2$. Connectedness implies
$q\le j+1$ as in Lemma~7.3.

If all nonleaf vertices have type two, a term has the factor
$m^j L_2^q$. In fact the vertex of order $n$ and degree
$k=n-2l+2$ carries $m^{l+k-1}$, and every internal edge of
type $(2,2)$ costs $m^{-1}$. All other covariances are integral.
In a mixed graph with $N_2$ vertices of type two and internal
edge counts $e_{22},e_{12}$, the net exponent of $m$ is
\[
 P=\sum_{\text{type two}}l+e_{22}+e_{12}+q_2-N_2\ge q_2.
\]
Indeed every connected component of the subgraph on the second
type has at least one cross edge. If $q_2=0$, then $P\ge1$.
Equality $P=0$ would require all $l=0$ and
$e_{22}+e_{12}=N_2$, inconsistent with second degrees at least
three and degree sum $2e_{22}+e_{12}$.

These estimates hold with integral coefficients for
$s_j\lambda_j$, by the pairing argument of
Lemma~\ref{lem:zero-expansion}. The cycles used there preserve
connectedness, the leaf attachment counts and the edge types.
For $j=5$ and $q\ge5$ the unscaled coefficients are integral
as well. At most five units of vertex order besides the leaves
remain, so the only possible denominator at seven comes from
a degree-seven vertex, cancelled by cycling its legs.
For $q\le4$ the unscaled order-five coefficients lose at most
one unit of valuation.

Set $u=-v_7(B)$, $v=-v_7(C)$, with a zero shift giving
$-\infty$. Suppose $a=\max(u,v-2s/3)>0$. Then
\[
 -v_7(L_1)\le a,\qquad -v_7(L_2)\le a+2s/3,
\]
where we use the extended valuation at the given place.
In the first inequality equality holds exactly when $u=a$,
and in the second exactly when $v=a+2s/3$.
In order two a mixed term has valuation strictly greater than
$-3a$, by the bound on $P$. Pure terms can have valuation
$-3a$ only for three leaves. For either type their cubic
coefficient, after removing $m^2$ for the second type, is
$-Z(1+Z)/6$ with $Z=X$ or $Y$, and hence a unit.
Thus cancellation forces
\[
 u=a=v-2s/3.
\]
In particular $a$ is now a positive integer.

For $3\le j\le5$ the pure second terms with $q=j+1$ have
valuation at least $-(j+1)a+(j-2)s/3$.
Mixed terms again have valuation strictly above $-(j+1)a$.
The same strict inequality holds for all lower leaf degrees,
even with the possible loss of one for $j=5$, $q\le4$.
Consequently only the pure first terms of degree $j+1$ in the
leaves can survive after multiplying by $7^{(j+1)a}$.
Since $g/D_A\equiv1/h$ and $7^a L_1\equiv7^a B/h$, these are
precisely the leading scalar shift terms at
$(\bar\alpha,\overline{7^aB},\bar X)$.

For clarity, let $R_j(a_0,Z)$ be the coefficient of $b^{j+1}$
in $F_j(a_0,b,Z)/s_j$ from Lemma~\ref{lem:zero-tables}.
For $a_0=0,\ldots,6$, the reduced gcd of $R_3,R_4$, after
removing factors of $Z(1+Z)(a_0+Z)$, is respectively
\[
 1,\quad 1,\quad 1,\quad Z+5,\quad 1,\quad Z+3,\quad 1.
\]
The two remaining roots both give $R_5=1$ modulo seven.
This contradicts simultaneous vanishing and proves the weak
inequalities.

Finally suppose $v=2s/3$ with $u\le0$ and $\lambda_6=0$.
For $3\le j\le6$ the same estimates with $a=0$ give
$s_j\lambda_j\equiv f_j(\alpha,B,X)$, since
$L_1\equiv B/h$ and the other types have positive valuation.
For each of the $49$ pairs $(\bar\alpha,\bar B)$ take the gcd
of $F_3,F_4,F_5,F_6$ off $Z(1+Z)(\bar\alpha+Z)=0$.
Its degree is $0,1,2,3$ in $37,4,6,2$ cases respectively,
and in every case it divides $F_2$. Both scalar computations
are included in \texttt{verify\_zero\_shift.py}.
Hence the pure first contribution to $\lambda_2$ is zero
modulo the maximal ideal. The pure second term
$-m^2Y(1+Y)L_2^3/6$ is a unit, and every other contribution
has positive valuation. This contradicts $\lambda_2=0$.
\end{proof}

\begin{theorem}\label{thm:zero-integral-shifts}
Under the hypotheses of Proposition~\ref{prop:zero-shift-bound}
with $\lambda_6=0$, both $B$ and $C$ are integral at seven.
\end{theorem}
\begin{proof}
Assume $w=-v_7(C)>0$. We know $v_7(B)\ge0$ and $3w<2s$.
In particular $s\ge2$. Set
\[
 n=2s-3w>0,\qquad \widetilde B=B-m\beta C/g,\qquad
 a'=\alpha-\frac{m\beta^2}{g},\qquad
 b'=\widetilde B-\frac{m\beta(\gamma-1)Y}{2g^2}.
\]
Compare the normalized coefficients for shifts $(B,C)$ with
those for $(\widetilde B,0)$, at the same matrix and point.
The two values of $L_1$ agree exactly. In particular all terms
with $q_2=0$ cancel in the difference. For a mixed graph with
$q_2=1$ one has $P\ge2$ in the preceding proof.
Indeed $P=1$ would give $\sum l=0$ on the second type and
$e_{22}+e_{12}=N_2$, so
$3N_2\le2e_{22}+e_{12}+1\le2N_2$, impossible.
For $q_2\ge2$ we have $P\ge q_2$. Thus every mixed difference
has valuation at least $2(s-w)>n$, using $v(L_2)\ge-w$.
For $j\ge3$ the pure second terms have valuation at least
$js-(j+1)w\ge3s-4w>n$. In order two the pure second terms of
leaf degree below three also have valuation greater than $n$.
The unique remaining term in the difference is, up to terms
of valuation greater than $n$,
\[
 -\frac{m^2}{6}Y(1+Y)L_2^3 ,
\]
of valuation exactly $n$, since $v(L_2)=-w$ for $(B,C)$ and
the other $L_2$ is integral.

Apply Lemma~\ref{lem:zero-expansion} to the integral pair
$(\widetilde B,0)$. Its pure second and remainder terms for
$j\ge2$ have valuation at least $2s>n$. Consequently the given
vanishings require
\begin{equation}\label{eq:zero-shift-orders}
 v(f_2(a',b',X))=n,\qquad
 v(f_j(a',b',X))>n\quad(3\le j\le6).
\end{equation}

We record more precisely the gcd computation of the preceding
proposition. Each pair $(\bar\alpha,\bar B)$ in the first table
of Lemma~\ref{lem:zero-tables} specifies a unique row. The gcd
for orders three through six has exactly the polynomial of that
row, with one additional factor in each of two rows. Outside
the table the gcd is one. The extra factors and corresponding
values are
\[
\begin{array}{cc|c|c|cc}
a_0&b_0&p(Z)&f_3(a_0,b_0,Z)/7&\partial_a f_3&\partial_b f_3\\\hline
0&1/2&Z^2+5Z+5&3Z+4&3&0\\
1&0&Z^2+4Z+1&3Z+6&3&0
\end{array}
\]
Both quadratics are irreducible. The last three columns are
reduced modulo seven and the indicated quadratic. For the fourth
column the numerator $F_3(a_0,b_0,Z)$ is first divided
coefficientwise by seven in $\mathbb Z_{(7)}[Z]$.
These operations are checked by \texttt{verify\_zero\_shift.py}.

Neither extra factor is possible. In those rows $a'-a_0,b'-b_0$
are divisible by seven, and
$(a'-a_0)/7\equiv(\alpha-a_0)/7$ because $s\ge2$.
Taylor expansion at fixed $X$ gives
\[
 \frac{f_3(a',b',X)}7\equiv
 \frac{f_3(a_0,b_0,X)}7+3\frac{\alpha-a_0}{7}.
\]
The first term on the right has nonrational residue and the second
lies in $\mathbb F_7$, contradicting \eqref{eq:zero-shift-orders}.
Thus the ordinary table applies. Its invertible Jacobian for
$(f_3,f_5,f_6)$ forces $(a',b',X)$ to agree with its exact lift
to valuation greater than $n$. But $f_2$ vanishes at the lift,
contrary to \eqref{eq:zero-shift-orders}.
\end{proof}

\begin{corollary}\label{cor:zero-shift-bound}
For a modular sum with $7\mid m$, $7$-integral matrix entries,
four unit letters at every place above seven, and $D_A$ a unit
at some such place, the degree is at most two for arbitrary
rational shifts.
\end{corollary}
\begin{proof}
Theorem~\ref{thm:zero-integral-shifts} gives integral shifts.
Apply Theorem~\ref{thm:zero-transverse}.
\end{proof}
\subsection{Consequences for the original sum}
\begin{proof}[Proof of Theorem~\ref{thm:local-new}]
Section~2 gives the required coefficient equations. The denominators
in the matrix are prime to seven, so the distinguished point satisfies
the signed equations with a clearing exponent prime to seven.
For (a), use Theorem~\ref{thm:zero-transverse} or
Corollary~\ref{cor:zero-shift-bound}. In (b),
Lemma~\ref{lem:shift-fifth} rules out a shift pole since $K$ is
real. Thus $r=\Psi_1/D_A^3$ is integral at seven. For finite
fibres use Theorem~\ref{thm:finite-cubic-rigidity}, and for curves
use Theorem~\ref{thm:curve-triples}. Part (c) follows from
Corollary~\ref{cor:allpolar}. At the two exceptional triples,
we need only consider a singular determinant by part (b).
Apply $J_1$ when $m\equiv-1$ and then $J$ if needed.
These moves preserve the unit hypotheses and the required
coefficient equations. For the resulting $m'$ we have
$m'\ne1$. Now use (D24) and Corollary~\ref{cor:zero-cubic-local}.
\end{proof}

\begin{corollary}[Normalization at seven]\label{cor:weighted-normalization}
Let the sum in \eqref{eq:sum} be modular with $m\ge2$ integral,
and suppose the letters are units above seven. Put
\[
 t=\min\bigl(0,v_7(\alpha),v_7(\gamma),
                  v_7(\beta)+\tfrac12v_7(m)\bigr).
\]
When $t<0$, apply $I$ if $v_7(\Delta)\le t$.
Otherwise apply $T_1$ if $v_7(\alpha)=t$ and $T_2$ if
$v_7(\gamma)=t$, choosing either in case of a tie.
In the resulting chart $\alpha,\gamma,m\beta^2$ are integral at
seven. Write $B,C$ for the resulting vector shifts.
\begin{enumerate}[label=(\alph*)]
\item If $m\equiv\pm1\pmod7$, part (c) of
Theorem~\ref{thm:local-new} applies with the residue test made
in this chart. Part (b) applies as well.
\item Suppose $7\mid m$ and $B,C$ are integral at seven. Then $[K:\mathbb Q]\le2$ if
$\beta$ is integral or $v_7(m)\ne-3v_7(\beta)$.
The same conclusion holds at equality if the cubic of
Lemma~\ref{lem:zero-critical} has no admissible rational residue root.
\end{enumerate}
\end{corollary}
\begin{proof}
For $I$ the diagonal valuations and the weighted off-diagonal
valuation are all at least $t-v_7(\Delta)$. In the other case
a diagonal valuation must attain $t$, since otherwise
$v_7(\Delta)=2t<t$. At such a pivot the other diagonal entry
becomes the determinant divided by the pivot and the off-diagonal
entry becomes $-\beta$ divided by the pivot. This proves integrality.

The field and the unit conditions are unchanged, and $D_A$ stays
nonzero. The transformed real equations with absolute values give
the signed equations on clearing the new denominators, by
Lemma~9.2. The clearing exponent can be chosen prime to seven
whenever the new entries are integral. Lemma~\ref{lem:six-moves}
transports the first six coefficients, with the transformed
first coefficient still rational. A diagonal original matrix already
has degree at most two by Theorem~\ref{thm:bounded-new} and the
diagonal lists. For a coupled matrix the coupling remains nonzero.
For $m\equiv\pm1$ all three matrix entries are now integral,
and the proof of Theorem~\ref{thm:local-new}(b),(c) applies
with the indicated hypotheses.
For $7\mid m$ use Theorem~\ref{thm:zero-transverse} if the
coupling is integral, and Theorem~\ref{thm:zero-pole} and
Lemma~\ref{lem:zero-critical} otherwise.
\end{proof}

\begin{proof}[Proof of Theorem~\ref{thm:every-m}]
Off the five loci the letters are global units by
Proposition~10.1. On the loci we assume the required local units
directly. Suppose the sum is modular.
We may assume $\beta\ne0$ by Theorem~\ref{thm:bounded-new}.
Write $s=v_7(m)$. First suppose $s\le1$ or $\beta$ is integral.
Perform the normalization of Corollary~\ref{cor:weighted-normalization}
and write primes for the resulting parameters. Then
$2v_7(\beta')+s\ge0$. If $s\le1$, integrality of the valuation
gives $v_7(\beta')\ge0$. If $\beta$ was integral and the pivot is
$\alpha$ or $\gamma$, its valuation is negative, so $\beta'$
is integral. The same holds for $I$ since $v_7(\Delta)\le t<0$
when this move is used.

In each case the shifts remain integral. For $I$ this follows
from
\[
 B'=\alpha' B+m\beta'C,\qquad C'=\beta'B+\gamma'C.
\]
For $T_1$ the shifts are $1/2-B/\alpha,C+\beta'B$, and for
$T_2$ they are $B+m\beta'C,1/2-C/\gamma$. Thus for
$m\equiv0,\pm1$ Corollary~\ref{cor:weighted-normalization}
gives degree at most three, including the exceptional triples
by the integrality of the resulting shifts. For the four other residues use
Theorem~\ref{thm:deg}.

It remains to consider (iii) with $v_7(\beta)<0$. Here use the
original chart. Theorem~\ref{thm:zero-pole} gives degree at most
two directly. The classification and its converse now follow from
Theorem~\ref{thm:bounded-new}.
\end{proof}
\subsection{A Bloch--Wigner inequality and the classification away from seven}
\label{sec:regulator}
Write $\mathcal D$ for the Bloch--Wigner dilogarithm. We first
record an inequality that compares the two weights in Mizuno's
torsion relation.

\begin{lemma}\label{lem:concave-power}
Let $z$ be nonreal, $n\ge2$ an integer and $\epsilon\in\{1,-1\}$.
If $\mathcal D(\epsilon z^n)$ and $\mathcal D(z)$ have the same
nonzero sign, then
\[
 |\mathcal D(\epsilon z^n)|<n|\mathcal D(z)|.
\]
\end{lemma}
\begin{proof}
Inversion and conjugation each negate $\mathcal D$ and commute
with the map $z\mapsto\epsilon z^n$. Thus take $z=R e^{i\theta}$
with $0<R\le1$ and $0<\theta<\pi$. Put
$F_R(\theta)=\mathcal D(R e^{i\theta})$ and
$T=1-2R\cos\theta+R^2$. Differentiating
$\mathcal D(z)=\operatorname{Im}\operatorname{Li}_2(z)
+\log|z|\arg(1-z)$ gives
\[
 \partial_R F_R(\theta)=-\frac{\log R\,\sin\theta}{T},
 \qquad
 F_R''(\theta)=-\frac{R\sin\theta}{T}
  +\frac{R(1-R^2)\log R\,\sin\theta}{T^2}<0 .
\]
The continuous endpoint values are both zero. Hence $F_R$ is
positive in the interior, strictly concave and nondecreasing
in $R$ for fixed angle.

The sign condition places $\epsilon z^n$ in the upper half-plane.
Its argument is $\phi=n\theta-j\pi\in(0,\pi)$ with
$0\le j\le n-1$. If $\phi>\theta$, strict concavity on
$[0,\phi]$ gives $F_R(\phi)<(\phi/\theta)F_R(\theta)$.
If $\phi<\theta$, use $[\phi,\pi]$ to get
$F_R(\phi)<((\pi-\phi)/(\pi-\theta))F_R(\theta)$.
Both ratios are at most $n$ in their respective cases.
For $\phi=\theta$ use positivity and $n>1$. In all cases
$F_{R^n}(\phi)\le F_R(\phi)<nF_R(\theta)$.
\end{proof}

\begin{proof}[Proof of Theorem~\ref{thm:power}]
The kernel of the character in the definition of modularity has
finite index, so the sum is invariant under a finite-index subgroup.
By Mizuno's torsion theorem \cite[Theorem~3.3]{Miz}, the
Bloch--Wigner regulator gives
\[
 m\mathcal D(\sigma x)+\mathcal D(\sigma y)=0
 \qquad(\sigma:K\hookrightarrow\mathbb C).
\]
Indeed the weights in that theorem are $1$ and $1/m$.
If the displayed matrix in the theorem is $A^{-1}$, pass to the
complementary point $(1-x,1-y)$, which satisfies its Nahm equations.
The relation persists since $\mathcal D(1-z)=-\mathcal D(z)$.
In this chart put $X=x/(1-x)$, $k=m/n\ge1$ and
$r_0=n\tau-k>0$. The two equations give
\[
 y=X^n,\qquad 1-X^n=(1+X)^k X^{r_0},\qquad 0<X<1.
\]
In particular $K=\mathbb Q(X)$. Since
$\mathcal D(x/(x-1))=-\mathcal D(x)$, every conjugate
$z=-\sigma X$ satisfies $\mathcal D((-1)^n z^n)=m\mathcal D(z)$.
For $n\ge2$ Lemma~\ref{lem:concave-power} excludes a nonreal $z$
because $m\ge n$. For $n=1$, the two arguments $-z$ and $z$
would lie in opposite half-planes. Thus all conjugates are real.

Clearing the rational exponents and taking absolute values gives
\[
 |1-t^n|=|1+t|^k|t|^{r_0}
\]
for every conjugate $t$ of $X$. None equals $0,1,-1$. On $(0,1)$
there is just one root, by monotonicity. For $t=-s$ with $0<s<1$,
the left side is at least $1-s$ while the right side is strictly
smaller. For $t>1$ the equation reads
\[
 \frac{1-t^{-n}}{(1+t^{-1})^k}=t^{r_0+k-n}.
\]
The left side increases strictly to one, so this requires
$r_0+k-n<0$ and gives at most one root. For $t=-s$, $s>1$,
the equation reads
\[
 \frac{1-(-1)^n s^{-n}}{(1-s^{-1})^k}=s^{r_0+k-n}.
\]
The left side decreases strictly to one. For even $n$ this follows
by writing it as $(1+s^{-1}+\cdots+s^{1-n})(1-s^{-1})^{1-k}$.
Thus this case requires $r_0+k-n>0$ and also gives at most one
root. There are at most two conjugates in total. The assertion on
the list now follows from Theorem~\ref{thm:bounded-new}.
\end{proof}
\begin{proof}[Proof of Theorem~\ref{thm:prime}]
First suppose that a modular datum has a nonunit letter over seven.
All $49$ products have unit letters there, since their individual
coordinates are $1/2$ or roots of the two golden-ratio quadratics.
Hence by Corollary~\ref{cor:four-products} and
Theorem~\ref{thm:bounded-new} we have $m\equiv\pm1\pmod7$,
$[K:\mathbb Q]>3$, $\beta\ne0$ and $x,1-x$ are independent.
Choose the canonical chart
of Proposition~10.3 in the order $E_2,E_3,E_4,E_5,E_1$.
Proposition~\ref{prop:canonical-extension} gives $v_7(h)=0$.
Thus Proposition~10.5 applies. For pattern (1) we have $m'h=1$.
For pattern (2) we have $\tau=h=1$. In the latter case exchange
the coordinates so the pattern becomes (1), the coupling parameter
becomes $m'h$ and the new symmetrizer entry is $1/m'$.
The product of these last two quantities is one.

First exclude the original locus $E_1$ when selected in this order.
Here $\tau\ne1$ by the table in Proposition~10.3. The equality
$m'h=1$ says $-\beta/(\alpha-1)=1$. The defining equation of
$E_1$ now gives $\gamma=1-m\beta$. Both row sums of $A$ are one,
so its distinguished point is $(1/2,1/2)$, a contradiction.

For $E_2,E_3,E_4,E_5$ the only moves used are inversion and
exchange. The resulting matrix is positive and the coordinates
remain in $(0,1)$. Write $X=x/(1-x)$ in that chart. Pattern (1)
requires $X\equiv-1$ and $y\equiv1$. If the resulting
symmetrizer entry is $1/m$, we have $h=m$ and the first
Nahm equation is $X=y^m$, impossible at this place.
Hence the entry is $m$ and $h=1/m$. Exchange commutes with
inversion, so the final matrix is $A$ or $A^{-1}$. Theorem~\ref{thm:power}
with $n=m$ gives degree at most two, a contradiction.
This proves the unit assertion for arbitrary shifts.
If now $B,C$ are integral at seven, the unit assertion and
$49\nmid m$ give the classification by Theorem~\ref{thm:every-m}.
\end{proof}

\subsection{Nonunit places when seven divides the symmetrizer}
\label{sec:multiple-height}

Use the canonical chart of Proposition~10.3, including its
reciprocal in Lemma~12.10. We write $m'$ for its symmetrizer
entry, and $h>0$ for the negative of its upper right entry.
Throughout this subsection $7\mid m$ and $m'\in\{m,1/m\}$.
The arguments concern the distinguished point of a modular
sum, transported by the indicated moves. In particular the real
equations with absolute values and the bound (D24) hold.
A place of pattern (1) in Proposition~10.4 has
\[
 u=v(1+X)>0,\qquad w=v(1-y)=m'h\,u>0,\qquad v(7)=1 .
\]

\begin{lemma}\label{lem:heightzero}
At a place above seven of pattern (1), one has either
$m'=m$ and $v_7(h)<0$, or $m'=1/m$ and $v_7(h)>0$.
\end{lemma}
\begin{proof}
Write $h=M/N$ in lowest terms with $M,N>0$.
If $v_7(h)=0$, the equality $X^N=\pm y^M$ gives $u=w$
by the binomial expansion at $X=-1$, $y=1$. This would give
$m'h=1$, impossible since $v_7(m')\ne0$. By Lemma~12.10 the
reciprocal move interchanges $u,w$, replaces $h$ by $1/h$
and $m'$ by $1/m'$. Thus we need only exclude $m'=m$, $7\mid M$.

Let $aM+bN=1$ with $a,b\in\mathbb Z$, and put
$z=|X|^a|y|^b$ in the chosen real embedding. Then
$X=\epsilon z^M$, $y=\delta z^N$ for signs $\epsilon,\delta$.
At the chosen place $z$ reduces to a sign $\eta$, by the same
B\'ezout identity. As $7\nmid N$ we have $w=v(1-\eta z)$,
whereas $u=v(1-(\eta z)^M)>w$. Consequently $N>mM\ge49$.
Write $e$ for the ramification index at the place. The equality
$N(ew)=mM(eu)$ implies $49\mid ew$, since $7\nmid N$.
Thus, with $H$ the absolute logarithmic Weil height and
$d=[K:\mathbb Q]$, the product formula gives
\[
 49\log7\le dH(1-\eta z)\le dH(z)+d\log2.
 \tag{*}\label{eq:heightzero}
\]

We bound $H(z)$ from the other equation. Put
$L=N^2\tau-mM^2$ and $D_0=N^2-mM^2>6N^2/7$. For every
archimedean conjugate $Z$ of $z$ we have
\[
 |1-\delta Z^N|^N=|1+\epsilon Z^M|^{mM}|Z|^L.
\]
Indeed this equality at $z$ follows from the real canonical
equations, and one can clear denominators with an even multiple
before applying any embedding. For $\lambda=|\log|Z||>0$,
taking logarithms, and factoring out the highest powers if
$|Z|>1$, gives
\[
 \begin{cases}
 |L|\lambda,& |Z|<1,\\
 |L-D_0|\lambda,& |Z|>1
 \end{cases}
 \ \le\ (N+mM)(-\log(1-e^{-\lambda})).
\]
On at least one of these two ranges the coefficient of $\lambda$
is at least $D_0/2$. On that range $\lambda<1$, since otherwise
the right side is less than $2N$ and $D_0/2>2N$.

If $\tau\ne1$, then $z$ is a global unit by Proposition~10.4.
We may compute its height using either $z$ or $z^{-1}$ and the
range just bounded. If $\tau=1$, then $L=D_0$, so the bound
holds for $|Z|<1$. At every finite place $v(y)\le0$ by
Proposition~10.4, hence $z^{-1}$ is integral and we again have
$H(z)\le1$. This contradicts \eqref{eq:heightzero} since
$d\le24$ and $24(1+\log2)<49\log7$.
\end{proof}

\begin{lemma}\label{lem:inverse-zero-disc}
Suppose $m'=1/m$, $v_7(h)>v_7(m)$ and the canonical parameters
$\tau,B',C'$ are integral at seven. At most one embedding can
have pattern (1) above seven.
\end{lemma}
\begin{proof}
Put $k=m'h$, $s=v_7(h)>0$. As $v_7(k)>0$, the proof of
Lemma~12.2 gives $w\ge7/24$, $w=ks/(1-k)$ and
\[
 v_0=1-y,\qquad X=-1+hv_0U,\quad
 U=\frac{1-(1-v_0)^h}{hv_0}.
\]
Indeed part (a) needs only divisibility of the numerator of $k$
by seven, and part (b) needs $h$ integral. Now $U$ and
$L=1+(\tau-1)v_0$ reduce to one, as does $D_0=UL-k$.

For clarity about the denominator of $m'$, in Lemma~12.3
substitute $m'=k/h$ in $P_1=v_0\Psi_1/h^2$. No negative
power of $h$ occurs. At $h=k=v_0=0$ the polynomial is
$U^2(12(B')^2-1)/24$. These two polynomial checks are in
\path{anc/extension/zero/disc_first.py}. The latter expression
is a unit at $U=1$ for every integral $B'$, since $12$ is a
nonsquare modulo seven. Thus the rational first coefficient
$r'=P_1/(hv_0D_0^3)$ has valuation $-s-w$, forcing $w$ to be
a positive integer. Substitute $v_0=7^w V$ in
$P_1-r'hv_0D_0^3$. The binomial series for $U$ becomes a
restricted integral series with constant reduction one.
The resulting series reduces to a polynomial of degree one
with nonzero linear coefficient. Strassmann's theorem gives
at most one zero on the integral disc, also after extension of
scalars. This determines $v_0$, $X$ and both coordinates, as
required.
\end{proof}

\begin{proof}[Proof of Theorem~\ref{thm:entry-test}]
For $7\nmid m$ use Theorem~\ref{thm:prime} and the classifications
for $m=2,3,4$. Let $7\mid m$. We may assume $\beta\ne0$ and that
a letter is a nonunit above seven, since otherwise
Theorem~\ref{thm:bounded-new} or Theorem~\ref{thm:every-m}
applies. Use the order $E_2,E_3,E_4,E_5,E_1$ in Proposition~10.3.

In case \textup{(a)} the locus $E_3$ is excluded. For
$E_2,E_5,E_4,E_1$ the respective values of $h$ are
\[
 -\beta,\qquad \beta/\gamma,\qquad
 (\gamma-1)/\beta,\qquad -(\gamma-1)/\beta .
\]
The first two have $m'=m$ and $v_7(h)\ge0$, the last two
$m'=1/m$ and $v_7(h)\le0$. Pattern (1) is therefore impossible
by Lemma~\ref{lem:heightzero}. Pattern (2) would require
$\tau=1$. This is impossible on $E_2$ and $E_1$ by the table of
Proposition~10.3. On $E_4,E_5$ it would give
$\gamma(\gamma-1)=m\beta^2$, whose left side has valuation at
most $2v_7(\beta)$, a contradiction.

In case \textup{(b)}, $E_2$ is impossible. For $E_5$ follow the
canonical chart by the reciprocal move of Lemma~12.10. The
resulting charts for the four loci all have $m'=1/m$, with
\[
\begin{array}{c|cc}
 & h &\tau\\\hline
 E_3&-m\beta&\alpha\\
 E_4&m\beta/\alpha&\gamma/\alpha\\
 E_5&m\beta/(\alpha-1)&(\gamma-1)/(\alpha-1)\\
 E_1&-m\beta/(\alpha-1)&\Delta/(\alpha-1)
\end{array}
\]
They have $v_7(h)>v_7(m)$ and integral $\tau\ne1$.
Indeed $\alpha=\gamma$ on $E_4$ or $E_5$ would imply
$\alpha(\alpha-1)=m\beta^2$, and on $E_1$ we have
$\tau-1=\gamma/(\alpha-1)$. The shifts remain integral on
$E_3,E_4,E_1$ by the unit pivots in Proposition~10.3.
On $E_5$ the formulas of Section~9 give
\[
 B'=\tfrac12-C+\frac{\beta}{\alpha-1}(B-\tfrac12),\qquad
 C'=\frac{1-\gamma}{\alpha-1}(B-\tfrac12)
           +\frac{m\beta}{\alpha-1}(C-\tfrac12).
\]
Lemma~\ref{lem:inverse-zero-disc} bounds the number of nonunit
embeddings by one. Theorem~\ref{thm:zero-transverse} applied to
the original chart bounds the number of embeddings with unit
letters by two. These counts add since the moves preserve the
unit condition at each embedding. Theorem~\ref{thm:bounded-new}
now gives the result.
\end{proof}

\section{Rational vector shifts at the exceptional matrix residues}\label{app:newpolar}
\renewcommand{\thetheorem}{\thesection.\arabic{theorem}}
\renewcommand{\thesubsection}{\thesection.\arabic{subsection}}
\renewcommand{\theequation}{\thesection.\arabic{equation}}
\setcounter{equation}{0}
\setcounter{theorem}{0}
\setcounter{subsection}{0}
\subsection{The two exceptional matrix residues with arbitrary shifts}
\label{sec:new-polar}

In this section we complete the local analysis at $m\equiv\pm1$
for rational vector shifts. As in
Section~\ref{sec:zero-cubic-extension} we first normalize the
matrix residue to $(0,1,0)$ and the residue of $m$ to one.
The datum is real, $m^2\ne1$, the matrix entries are integral
at seven, and we assume \textup{(H2)--(H4)}, \textup{(D24)} and
$\lambda_5=0$. Let $B,C$ have a pole, in the sense that
$k=-\min(v_7(B),v_7(C))>0$. We retain $\rho,s,a,b,g,l,L,H,Q$
from Section~\ref{sec:zero-cubic-extension}. Put $D=D_A$ and
\[
 (U,V)=7^k(B,C),\quad S=\beta U-(\alpha+X)V,\quad
 u=\bar X,\quad Z=XY-1,\quad d=XD/\rho.
\]
By Lemma~\ref{lem:shift-fifth} all embeddings have $v(D)>0$,
whence $v(Z)>0$. The following results concern this setting.
The symbol $q(h)$ continues to denote the determinant cubic
of Section~5. When a shift scale $q$ occurs without argument
it denotes a scalar of valuation $k$.
\subsection{Rescaling the shift equations at a singular place}
\label{sec:deep-scaled}

Assume the notation of Lemma~\ref{lem:zero-cubic-depth}, except
that the vector shifts have a pole. Write
$k=-\min(v_7(B),v_7(C))>0$, $(U,V)=7^k(B,C)$ and
\[
 h=\alpha+X,\quad S=\beta U-hV,\quad
 d=XD/\rho,\quad \delta=v(d),\quad
 \widehat q=q(h)/\rho,\quad \eta=d/7^k,\quad
 \ell=\eta S,\quad \omega=\eta d .
\]
Here $D=D_A$, $q$ is the determinant cubic and $\widehat q$
reduces to $Q(X)$. In this subsection $\delta>0$.

\begin{lemma}\label{lem:deep-scaled}
Let $u=\bar X$ and
$R_j=h^{3j}\Psi_j/(m^j\rho^{2j})$. For $1\le j\le4$ we have
\[
 R_j=\sum_{i=0}^{j+1}\eta^i A_{ji},\qquad
 A_{ji}\in\mathbb Z_7[X,X^{-1},h^{-1},d,U,V].
\]
For $j\ge2$ the coefficient $A_{ji}$ belongs to $(S,d)^i$.
If $Q(u)\ne0$, then $\Psi_2=\Psi_3=\Psi_4=0$ implies
$v(S)>\delta$ and $2\delta<k$.
\end{lemma}

\begin{proof}
Solve for $Y$ from $D=\rho d/X$. Then $(XY-1)/\rho$ is
integral in the displayed ring. The divisibility by $\rho^{2j}$
before replacing the shifts follows from the first-form
calculation in Lemma~\ref{lem:zero-cubic-depth}, extended to
$j=4$ in Proposition~\ref{prop:zero-cubic-free}.
Each part of shift degree $i$ is divisible by $d^i$ by
Lemma~7.3(a), as is seen by treating $d$ as an indeterminate.
This gives $A_{ji}$, homogeneous of degree $i$ in $U,V$.
Replacing $U$ by $(S+hV)/\beta$ shows the asserted ideal
membership from Lemma~7.3(d), since a zero coefficient remains
zero after division by a nonzero scalar.

For $j\ge2$ expand $R_j$ as a polynomial of degree at most
$j+1$ in $\ell,\omega$ with integral coefficients by writing
\[
 \eta^i S^a d^b V^{i-a}
   =\ell^a\omega^{i-a}d^{a+b-i}V^{i-a}
   \qquad(a+b\ge i).
\]
If $S$ is a unit, it is simpler to expand in $\eta$. At $d=0$
the polynomial in $\eta$ is exactly
$\mathcal C_j(h\eta S/X,\widehat q/6,0)$ by Lemma~7.3(b).
Thus if $Q(u)\ne0$ and $S$ is a unit, integral $\eta$ is
excluded by Lemma~7.4(b), and nonintegral $\eta$ is excluded
by the unit coefficient of $\eta^3$ in $R_2$.

Suppose $S$ reduces to zero, so $U,V$ are units. The reduction
of the polynomial in $\ell,\omega$ is
\[
 [z^{2j}]\log\mathbf E\exp
  \bigl(z(L_0Z+TZ^3)+z^2 WZ^2\bigr),\qquad
 L_0=\ell,\quad T=Q(u)/6,\quad
 W=-\tfrac12(1+u)\bar U\,\omega ,
\]
where $Z$ is standard Gaussian. Here and below, in a polynomial
reduction the variables are kept formal irrespective of their
valuations. To verify this formula use the two modes of
Lemma~7.3, put $\sigma=Z/\sqrt{mhD}$ and replace
$\sqrt\varepsilon$ by $z h^{3/2}D^{3/2}/(\rho\sqrt m)$.
Translate the stiff mode $\xi$ by $-B\sqrt\varepsilon/h$
to absorb its shift. Its separate scalar affects only $j=1$.
The soft shift is now $zh\ell Z/X$. In the translated vertices
use $B=U\omega/d^2$ with $U=(S+hV)/\beta$ and
$S\omega=d\ell$. A term of order $n$ before translation with
$b$ soft legs and $r$ replacements has $d$-exponent at least
$(3n-b-r)/2\ge n-1$. Only $n=1$, $b+r=3$ can survive at $d=0$.
The four terms indexed by $r=0,1,2,3$ give respectively the
cubic with coefficient $\widehat q/6$, the quadratic with
coefficient $-\beta^2 X(1+X)h U\omega/(2X^2)$, and two terms
divisible by $\rho$ and $\rho^2$ respectively. These substitutions
may first be made in characteristic zero at $d=0$. The resulting
moments through order eight are integral at seven, since a
factorial divisible by seven requires at least seven odd
order-one vertices, giving a Gaussian moment of degree at least
eight. The displayed reduction follows.

When $T\ne0$, rescale $z$ so that $T=1$. If $\ell,\omega$ are
integral, the three resulting forms for $j=2,3,4$ have no
common zero. Indeed, denoting them by $P_j(L_0,W)$, one obtains
\[
 \gcd\bigl(\operatorname{Res}_W(P_2,P_3),
             \operatorname{Res}_W(P_2,P_4)\bigr)=1
 \quad\text{in }\mathbb F_7[L_0].
\]
For nonintegral $(\ell,\omega)$ the top forms must have a
common projective root. For $j=2,3$ they are
$L_0^2(L_0+W)$ and
$L_0^2(-L_0^2+L_0W-2W^2)/6$.
Thus $v(\omega)<\min(0,v(\ell))$, as claimed.
The small Gaussian calculation is supplied in
\path{anc/extension/cubic/deep_forms.py}.
\end{proof}

The first coefficient and cubic shift terms used below can be read
directly from Lemma~7.3(b) and the pure cubic translated by the
mean. Write $\nu=7^{2k}\rho r$. The linear shift coefficient
at $d=0$ is proportional to $S\widehat q$, and the constant
coefficient there to $\widehat q^2$. Consequently
\begin{align}
 \nu&=\frac{X(mS^2+DU^2)}{2hd}
 +\frac{7^k}{d^2}O(S\widehat q,d)
 +\frac{7^{2k}}{d^3}O(\widehat q^2,d),\label{eq:deep-first}\\
 \frac{6m^2}{h^3} A_{23}
 &=\frac{m^2}{X^3}\left[
 \widehat q S^3+(2m\beta^2+(1-2\gamma)h+D)
       \frac{h}{X}dS^3
 -3X(1+X)\beta^2 U\frac dX S^2\right]\notag\\
 &\hspace{2em}{}+O(\rho d^2 S,\rho^2 d^3).\label{eq:deep-third}
\end{align}
Here $O(f,g)$ denotes membership in the ideal generated by $f,g$
over the valuation ring. For the second identity the numerator
before scaling is
$m^2Y(1+Y)h^3 S^3-X(1+X)(m\beta S+DU)^3$.
We will also use
\begin{equation}\label{eq:deep-a2}
 A_{22}=O\bigl(S^2\widehat q^2,dS\widehat q,dS^2,d^2\bigr).
\end{equation}
Indeed at $d=0$ the asserted coefficient is given by
Lemma~7.3(b). In the coefficient linear in $d$, the term
proportional to $V^2$ after $U=(S+hV)/\beta$ vanishes by the
ideal property. The term proportional to $VS$ is divisible
by $\widehat q$: in the counting of Lemma~7.3(d) equality
at one stiff leaf and one soft leaf requires one $\xi\sigma^2$
vertex and one pure cubic. The same divisibility follows by
using the order-two coefficient of the translated Gaussian
above, in which the term in $L_0 W$ carries a factor $T$.
This argument works before reduction with the exact cubic
$\widehat q/6$, and integrality follows directly from the
one-stiff-leaf coefficient.

\begin{proposition}\label{prop:deep-double}
Suppose $v(XY-1)>s$, $\delta>0$ and $L(u)=Q(u)=0$.
If $Q$ has a double root at $u$ of multiplicity exactly two,
no such embedding is possible.
\end{proposition}
\begin{proof}
The logarithmic part of Proposition~\ref{prop:zero-cubic-double}
does not involve the shifts. It gives $v(X-u)=1/4$ using an
integer lift of $u$, $\delta=3/4$ and $v(\widehat q)\ge1/2$.
Thus $e=v(S)$ is zero or $1/4$. In \eqref{eq:deep-first}
the two errors have valuations at least
$k-3/2+\min(e+1/2,3/4)$ and $2k-9/4+3/4$, respectively.
The leading term alone has valuation $2e-3/4$, which is
negative and nonintegral. This contradicts $\nu\in\mathbb Q$.
\end{proof}
\begin{lemma}[A second scaling at a shift pole]\label{lem:polar-second}
In the notation of Lemma~\ref{lem:deep-scaled}, if
$v(S)>\delta>0$ and $2\delta<k$, the equations
$\Psi_2=\Psi_3=\Psi_4=0$ are incompatible.
In particular $Q(u)=0$ at every embedding with $\delta>0$.
\end{lemma}
\begin{proof}
Set $e=S/d$, $t=1/\omega$. Both have positive valuation and
$\ell=e\omega$. For $2\le j\le4$ the polynomials
$t^{j+1}R_j$ are integral by Lemma~\ref{lem:deep-scaled}.
Give $e,\rho$ weight one and $t$ weight two. Put
\[
 F=\bar U/u,\qquad W=-\tfrac12(1+u)\bar U,\qquad J=WF.
\]
Here $U,V$ are units. Every term has weight at least two and
the reduction of the weight-two part at $d=0$ is
\[
 \frac{(2W)^j}{2j}t+
 \begin{cases}
 W e^2+J\rho e+WF^2\rho^2/3,&j=2,\\[2pt]
 (2W)^{j-3}(2W e+J\rho)^2/2,&j=3,4 .
 \end{cases}
\]

To verify the claim, the coefficient of $t$ at $e=\rho=d=0$
comes from the pure quadratic term in the Gaussian formula of
Lemma~\ref{lem:deep-scaled}. Indeed
$-\log(1-2Wz^2)/2$ is its logarithmic moment series.
A cubic reduces the number of quadratic vertices below $j$
and cannot contribute to this coefficient.

The terms independent of $t$ have shift degree $j+1$.
Connected Wick pairings of this degree are trees and use only
vertices of maximal leg degree $n+2$ before translation, by
equality in the count of Lemma~7.3(a). Use the same scaling and
stiff translation as in Lemma~\ref{lem:deep-scaled}. Suppose
there are $p$ soft shift leaves and $N$ other vertices.
For each of the latter write $r$ for the number of stiff
replacements and $a,b$ for the remaining stiff and soft legs.
Then $a+b+r=n+2$. With $B=U\omega/d^2$, this vertex has
powers of $\rho,d$ respectively
\[
 (3n+3r-b)/2-(n+r)=r-1+a/2,\qquad
 (3n+3r-b)/2-2r=n-1+a/2.
\]
A soft shift leaf contributes $e$ after removal of $\omega$.
As $p+\sum r=j+1$ and $\sum n=j-1$, the total weight is at least
$j+1-N+\sum a/2\ge2$. Equality requires all vertices cubic
and no remaining stiff legs. These counts may be made over
$\mathbb Q$ before collecting the integral polynomial.

On this boundary the untranslated soft cubic has its two
possible $\rho^{-1}$ terms cancel, by the cubic identity of
Lemma~7.3. It therefore contributes only to higher weight.
To compute the other three terms, in the first cubic the ratio of
the stiff replacement to the coefficient of the standard Gaussian
$Z$ is $z\rho\omega U h/(m\beta X^2)$, with last factor
reducing to $F$. The unshifted first cubic has coefficient
$-m\beta^3X(1+X)/(6\rho)$. Thus after including the soft leaf
the required terms in the exponent are
\[
 (ze\omega+z^3J\rho\omega^2)Z+
 z^2W\omega Z^2+z^4 WF^2\rho^2\omega^3/3.
\]
The linear term gives its square divided by
$2(1-2z^2W\omega)$ in the logarithm, giving the stated formulas.

Finally put $\mu=\min(v(e),s,v(t)/2)>0$ and reduce after
scaling by weights with scale of valuation $\mu$. Write
$e_0,\rho_0,t_0$ for the initial residues. The fourth equation
minus $2W$ times the third forces $t_0=0$. The third now gives
$e_0=-F\rho_0/2$, and the second gives
$WF^2\rho_0^2/12=0$. Since $WF\ne0$ this contradicts the
choice of scale.
\end{proof}
\subsection{Alignment and the count at ordinary embeddings}
\begin{lemma}[Alignment of the shifts]\label{lem:polar-alignment}
Use the notation of Section~\ref{sec:zero-cubic-extension} for
the normalized triple $(0,1,0)$, now allowing poles of the shifts.
Let $q\in7\mathbb Z_7$ be nonzero with $P=qB$, $T=qC$ integral
and at least one a unit. Consider embeddings with
$v(XY-1)>s$, $L(u)\ne0$ and $\bar P-u\bar T=0$, where $u=\bar X$.
Assume \textup{(D24)} and $\lambda_1=r\in\mathbb Q$.
There is at most one such embedding.
\end{lemma}
\begin{proof}
These conditions specify a single $u\in\mathbb F_7\setminus\{0,-1\}$.
Write $z=(XY-1)/\rho$, $c_1=(m\beta-1)/\rho$, $x_0$ for the
Teichm\"uller lift of $\bar x$ and $y_0=1-x_0$. Put
$w=x-x_0$ and $\tau=v(w)$. We have $y=y_0-w+O(\rho z)$, and
the principal equations give
\[
 \frac1\rho\binom{\log((1-x)/y)}{\log((1-y)/x)}
 =
 \begin{pmatrix}a&b\\c_1&g\end{pmatrix}
 \binom{\log x}{\log y}.
\]
Here logarithms on units vanish on Teichm\"uller factors.
The left side is $-z(x,1-x)^{\mathsf T}+O(\rho z^2)$, as is seen
using $y=(1+\rho z)/(1+X+\rho z)$.
If $\tau<1/6$, then $\tau\ge1/24$ by \textup{(D24)} and the
seventh terms $w^7/(7x_0^7),-w^7/(7y_0^7)$ dominate the two
logarithms on the right. Subtract $x_0/y_0$ times the second row
from the first. The right side has valuation $7\tau-1$ since the
coefficient of $w^7/(7x_0^7)$ reduces to $L(u)\ne0$.
The left side has valuation greater than $\tau$, a contradiction.

At $\tau=1/6$, $S=\beta P-(\alpha+X)T$ has valuation $1/6$.
Indeed $X-X_0$ has valuation $1/6$ for $X_0=x_0/(1-x_0)$
and the remaining differences have valuation at least one.
Since $v(D)=s$, Lemma~7.3(b) gives
\[
 q^2\rho r=\frac{\rho}{D}
 \frac{m S^2+D P^2}{2(\alpha+X)}+O(q).
\]
The lower shift terms are $O(q)$ by the degree bound on $X^3\Psi_1$
in Lemma~\ref{lem:zero-cubic-depth}, which holds coefficientwise
in the shifts. The right side has valuation $1/3$, impossible.

For $\tau>1/6$ the two logarithmic equations have at most one
solution. Indeed, subtract the equations at two solutions in the
variables $x,z$. Divide by an element of valuation
$\min(v(\Delta x),v(\Delta z))$ and reduce. The initial differences
lie in the kernel of
\[
 \begin{pmatrix}
 a/\bar x-b/\bar y & \bar x\\
 c_1/\bar x-g/\bar y & \bar y
 \end{pmatrix}\pmod7.
\]
For this calculation the left sides are integral series in $z$
with the displayed reductions, and logarithmic differences on
the right agree to first order with the relative differences
because $v(\Delta x),v(\Delta y)>1/6$. The determinant is
$L(u)/u\ne0$, proving uniqueness.
\end{proof}
\begin{proposition}[The rank-one directions at a shift pole]
\label{prop:polar-free}
In the normalization of Lemma~\ref{lem:polar-alignment}, assume
$\lambda_2=\lambda_3=\lambda_4=0$, $m\ne1$ and
\[
 [a:b:g:l]=[\bar P^2:\bar P\bar T:\bar T^2:0].
\]
There is at most one embedding with $v(XY-1)>s$ and $v(D)=s$.
\end{proposition}
\begin{proof}
Suppose there is such an embedding. Exchange the variables if
necessary to make $P$ a unit. Indeed $m$ is replaced by $1/m$,
$\beta$ by $m\beta$ and the shifts are exchanged, so the
rank-one condition persists since $\bar l=0$. Change the
normalizations to $\rho=\alpha$, $q=1/B$. Then $a=1$ and
$h=qC$ is integral. With $H=\bar h$ we have
$(\bar b,\bar g,\bar l)=(H,H^2,0)$,
$L(u)=(1-Hu)^2\ne0$. Write $z=(XY-1)/\rho$, $d=XD/\rho$,
and $M=q^2\rho r$. Use the equations
\[
 G_j=q^{j+1}X^{3j}\Psi_j/\rho^{2j}-[j=1]Md^3=0
 \qquad(1\le j\le4).
\]
They are integral polynomials in $\rho,b,g,l,h,q,M,z$ and
Laurent polynomials in $X$ by the shift-degree bound in
Lemma~7.3 and the degree calculation of
Proposition~\ref{prop:zero-cubic-free}. The first equation gives
$M$ integral with $\bar M=1/2$ since $d$ is a unit and
$\overline{q^2 X^3\Psi_1/\rho^2}=L(u)^2(1-Hu)^2/2$.

\emph{Reference identities.}
Set $h=c+q$ when $H=0$ and $h=c$ otherwise. For fixed
$\rho,c,q$, take the reference point
\[
 b_*=c,\quad g_*=c^2,\quad l_*=0,\quad
 M_*=1/2+\rho q^2/24,\qquad z_*=0.
\]
Each $G_j$ at this point is divisible, in the integral polynomial
ring, by
\[
 W=\begin{cases}
 qc,&H=0,\\
 q(c+1),&H=-1,\\
 q,&\text{otherwise}.
 \end{cases}
\]
Indeed the reference value at $q=0$ vanishes identically. To check
this, specialize $m=1$ and take the shift terms of degree $j+1$
of $X^{3j}\Psi_j$ at
$(\alpha,\beta,\gamma,B,C,Y)=(\rho,1+\rho c,\rho c^2,1,c,1/X)$.
The result over $\mathbb Q$ is $\rho^2(1-cX)^6/2$ for $j=1$ and
zero for $2\le j\le4$, while $d=(1-cX)^2$ identically.
When $H=0$, putting $c=0$ gives the exchanged row I of
Theorem~\ref{thm:curve-pm1}. When $H=-1$, putting $c=-1$ gives
row III. The exact reference identities there supply the additional
factors.

\emph{Depth.}
Let $n$ be the minimum of the valuations of the five entries
\[
 (b-c,\ g-c^2,\ l,\ W,\ M-M_*).
\]
It is positive and finite since $m\ne1$. At the embeddings being
counted, $v(z)>n$. To see this, both $\log x,\log y$ have positive
valuation. In fact if $v(x-x_0)\le1/7$ for the Teichm\"uller lift
$x_0$ of $\bar x$, the seventh terms of the logarithms dominate
as in Lemma~\ref{lem:polar-alignment}. In the first row the
combination $\log x+b\log y$ then has nonpositive valuation
because $1-Hu^7=(1-Hu)^7\ne0$, contradicting $v(z)>0$.
Now subtract $c$ times the first logarithmic equation from the
second. On the right both coefficients are divisible by $7^n$.
On the left the coefficient of $z$ reduces to
$-\bar y(1-Hu)\ne0$. This gives the claim.

\emph{First displacement.}
Write $V$ for the five entries above divided by $7^n$ and reduced,
and put $Z=z/7^n$. The reductions of $G_j/7^n$ are
$A_j(X)+ZJ_j(X)$, where $A_j$ is linear in $V$.
The first, second, third and fifth columns of $A_j$ are the
derivatives with respect to $b,g,l,M$ at the reference point.
Its fourth column is the reference value divided by $W$ before
reduction. The column $J_j$ is the $z$ derivative. All columns
are evaluated at $\rho=q=z=0$, $c=H$ after the operations.
In particular $\bar Z=0$ forces the four $A_j(u)$ to vanish.

For each $H$, enumerate $V\in\mathbb P^4(\mathbb F_7)$.
Take the gcd of the $A_j$ and remove factors of
$X(1+X)(1-HX)$. It is never zero. The counts are
\[
\begin{array}{c|rrrrrrr}
 H&0&1&2&3&4&5&6\\\hline
 \deg=0&2796&2797&2790&2797&2790&2797&2796\\
 \deg=1&5&4&11&4&11&4&5
\end{array}
\]
At every retained root the two columns $(A'_j)$ and $(J_j)$
have rank two. Lemma~5.3(b) in the coordinates $X,Z$ gives the
assertion. Both the exact highest-degree identities and these
finite calculations are checked by
\path{anc/extension/cubic/polar_free.py}.
\end{proof}
\begin{lemma}\label{lem:polar-deeper}
Every embedding has $v(Z)>s$. Hence $\bar d=L(u)$.
\end{lemma}
\begin{proof}
Write $t=v(Z)$ and use the two principal equations in the proof of
Lemma~\ref{lem:zero-cubic-depth}. The bound $t\ge s-1+7/24$
uses only the matrix and \textup{(D24)}. In particular
$t>1/6$. Suppose $t<s$, so $v(D)=t$. Homogeneity through degree
two in the proof of that lemma, scaling by $Z$ instead of $\rho$,
and the quadratic shift term of Lemma~7.3 give
\[
 7^{2k}rD=\frac{mS^2+DU^2}{2(\alpha+X)}+O(7^k).
\]
In fact $\Psi_1/D^2$ has integral coefficients in the shifts
at this place. A unit $S$ would give the nonintegral valuation
$-t$ for $7^{2k}r$. Thus $S$ reduces to zero and $u$ is rational
over $\mathbb F_7$.

Let $x_0$ be the Teichm\"uller lift of $\bar x$,
$y_0=1-x_0$ and $\tau=v(x-x_0)$. The logarithms of the left
sides of the principal equations, divided by $\rho$, both have
valuation $t-s<0$. On the right we may replace $y$ by $1-x$,
with error of valuation at least $t$. It follows that
$1/24\le\tau<1/7$. For the expansion in $x-x_0$ the terms
of negative valuation can occur only at degrees $7,14,21$,
since $n\tau-v_7(n)\ge0$ at every other positive degree.
The seventh coefficient vector multiplied by $7$ reduces,
up to a nonzero common factor, to
\[
 \begin{pmatrix}a&b\\ b+l&g\end{pmatrix}
 \binom{1}{-u}.
\]
If it is nonzero then $t-s=7\tau-1$. If it vanishes, the
fourteenth coefficient vector multiplied by $14$ reduces up
to a unit to the same matrix applied to $(1,u^2)^{\mathsf T}$.
This is nonzero since the vectors $(1,-u)^{\mathsf T}$ and $(1,u^2)^{\mathsf T}$ are independent
($u\ne0,-1$) and the matrix is not zero. Thus in this case
$t-s=14\tau-1<0$. In either case $v(S)=\tau$ and
$2\tau<t$. The first display now gives
\[
 v(7^{2k}r)=2\tau-t=1-s-(j-2)\tau,\qquad
 j\in\{7,14\},\quad 0<\tau<1/j ,
\]
which is impossible.

If $t=s$, the logarithmic part of the proof of
Lemma~\ref{lem:zero-cubic-depth} through the equation
$L(u)+u\bar z=0$, $z=Z/\rho$, is independent of the shifts.
It gives $H(u)=0$, $L(u)\ne0$ and $v(d)>0$.
Thus $u\notin\mathbb F_7$ since $H=L$ at rational residues.
Also $Q(u)\ne0$ by the common-root test there. By
Lemma~\ref{lem:deep-scaled} we would have $\bar S=0$, which
forces $u\in\mathbb F_7$. This proves the lemma.
\end{proof}

\begin{lemma}\label{lem:polar-ordinary}
Suppose $v(D)=s$ and $\bar S\ne0$ at an embedding.
Then
\[
 [a:b:g:l]=[\bar U^2:\bar U\bar V:\bar V^2:0].
\]
Every embedding with $v(D)=s$ and $u\in\{2,4\}$ is impossible.
\end{lemma}
\begin{proof}
For the first assertion put $z=Z/\rho$ and $\mu=7^{2k}\rho r$.
The scaled equations use
$7^{(j+1)k}X^{3j}\Psi_j/\rho^{2j}$. They are integral and reduce
to the parts $A_j(u,z)$ of shift degree $j+1$ in the forms $F_j$
of Lemma~\ref{lem:zero-cubic-depth}, evaluated at the scaled
shifts. The calculation extends to $j=4$ by
Proposition~\ref{prop:zero-cubic-free}. Since $d$ is a unit
and $\bar z=0$, we have
\[
 A_1(u,0)=L(u)^2(\bar U-u\bar V)^2/2=\bar\mu L(u)^3,\qquad
 A_j(u,0)=0\quad(2\le j\le4).
\]
In particular $\mu$ is integral and nonzero modulo seven.

Here are the finite tests in
\path{anc/extension/cubic/polar_regular.py}. Use the $400$
matrix directions and the eight projective directions of the
scaled shifts, adjusting $\bar\mu$ quadratically. Eight pairs
have $L$ identically zero. For the others take the gcd of
$A_2,A_3,A_4$ at $z=0$, removing the factors of
$u(1+u)L(u)(\bar U-u\bar V)$. Exactly eight gcds are identically
zero, giving precisely the displayed projective condition.
For every nonzero gcd retain only the factors admitting a
$\bar\mu\in\mathbb F_7$ in the first equation. There are $84$
retained points, all rational with $u=2$ or $4$. At each point
the Jacobian in $u,z$ of
\[
 A_1-\bar\mu(L+uz)^3,\quad A_2,\quad A_3,\quad A_4
\]
has rank two. Each solution is therefore unramified by the unit
minor and Hensel uniqueness. In particular
$v(x-x_0)>1/6$ for the Teichm\"uller lift $x_0$.

For $u=2,4$ the primitive cube root lifting $u$ in the $X$
coordinate and its inverse in the $Y$ coordinate give a solution
of the principal equations with $z=0$. Both letters and their
complements are roots of unity there. The last uniqueness
argument of Lemma~\ref{lem:polar-alignment} uses only $L(u)\ne0$
and $v(x-x_0)>1/6$, so it identifies each of the $84$ lifts with
this cyclotomic point, impossible for a real field. This proves
the first assertion. In the aligned case the same argument
applies directly by Lemma~\ref{lem:polar-alignment}. For a
rank-one direction the proof of Proposition~\ref{prop:polar-free}
gives at most one embedding with $v(D)=s$. Its local Galois
orbit is therefore trivial, and the identical uniqueness argument
applies. This proves the last assertion as well.
\end{proof}
\subsection{Simple roots of the scaled cubic at a pole of the shifts}
\label{sec:deep-simple}

\begin{proposition}\label{prop:deep-simple}
Suppose $v(XY-1)>s$, $\delta>0$, $L(u)=Q(u)=0$ and $Q'(u)\ne0$
in the setting of Lemma~\ref{lem:deep-scaled}. There are at most
three such embeddings. At each one, either $\bar S=0$ or
$v_7(7^{2k}\rho r)<0$.
\end{proposition}
\begin{proof}
The gcd calculation of Lemma~\ref{lem:zero-cubic-depth} gives a
unique common root $u$ in $\mathbb F_7$ off $0,-1$. Fix an
integral rational lift $x_*$ of $u$, write $t=X-x_*$,
$\tau=v(t)$, and let $c=(m\beta-1)/\rho$. We prove
$\tau\ge1/3$. This suffices for the count by the last paragraph
of Proposition~\ref{prop:zero-cubic-pole}: the argument there
using $N$ only requires the principal equations, the simple
root and this radius.

Put $W=a\log x+b\log(1-x)$ with $x=X/(1+X)$.
At the embedding $v(W)>0$ by the first principal equation, and
the logarithm $N$ of Proposition~\ref{prop:zero-cubic-pole}
satisfies
\[
 0=N=(1+\rho gX)W/\beta-X(c\log x+g\log(1-x))
       +O(\rho W^2).
\]
The error is uniform wherever $v(W)>0$, by the expansion in
Proposition~\ref{prop:zero-triple-outer}. In the linear part
$N_0=(a-Xc)\log x+(b-Xg)\log(1-x)$ the first two
positive-degree Taylor coefficients are divisible by seven,
and the cubic coefficient reduces to
$-Q'(u)/(6u^2(1+u)^2)\ne0$.

\paragraph{The thirty directions with $\bar c-gu\ne0$.}
Since $a-bu=u(\bar c-gu)\ne0$ in the residue field,
$\tau>1/7$ by the seventh-term argument of
Proposition~\ref{prop:zero-cubic-double}. On this disc
$N-N_0$ has valuation greater than one. The seventh
coefficient of $N_0$ is integral by $L(u)=0$ and its eighth
coefficient multiplied by seven reduces to
$(gu-\bar c)/(u(1+u))\ne0$. The bound for degrees at least
nine in the same proposition shows that for $\tau<1/3$
the minimum can be attained twice only if
$3\tau=8\tau-1$, or $\tau=1/5$.

At this radius the derivative identity
$d=\beta X(1+X)N'$ gives
\[
 \delta=2\tau,\qquad
 \overline{d/t^2}=p=-Q'(u)/(3u(1+u)).
\]
Indeed $N'-8N/t$ removes the eighth term, and the remaining
leading coefficient is $-5$ times the cubic coefficient.
If $S$ is a unit, \eqref{eq:deep-first} gives $v(\nu)=-2/5$,
impossible. Otherwise $V$ is a unit and
$S=-Vt+O(7)$, where $O(7)$ denotes valuation at least one.
Now \eqref{eq:deep-first} gives
\[
 \nu=V^2t^2/(2d)+O(v\ge3/5).
\]
As $\nu$ is rational this determines $d/t^2$ modulo terms of
valuation at least $3/5$ by any rational lift of $p$.

In $R_2/\eta^3$ the terms of shift degree less than three have
valuation greater than $6/5$ by \eqref{eq:deep-a2},
$A_{21}\in(S,d)$ and $v(\eta)=-3/5$.
In \eqref{eq:deep-third}, divide the bracket by
$-V^3t^4$ and keep terms of valuation at most $2/5$. Thus
the following polynomial over $\mathbb F_7$ must have both
linear and quadratic coefficients zero:
\[
 \frac{Q(u+T)}{T}
  +p\bigl(3u(1+u)+(2+4u)T+T^2\bigr).
\]
Its constant is zero by the definition of $p$. The linear
coefficient is nonzero in $18$ of the $30$ directions, and the
quadratic one is nonzero in the other $12$. This excludes
$\tau=1/5$.

\paragraph{The five rank-one directions.}
The other possibilities, with $\bar c=gu$, are precisely
$[1:H:H^2:0]$, $H=1/u$.
Normalize $\rho=\alpha$, so $a=1$, and use the lift
$x_*=1/b$. Suppose $\tau<1/3$. The derivative
$W'=(1-bX)/(X(1+X))$ vanishes at $x_*$. The quadratic Taylor
coefficient is a unit, the seventh coefficient is integral,
and the fourteenth coefficient has valuation $-1$.
In fact the coefficient at positive degree $i$ is
\[
 (-1)^{i+1}\bigl(x_*^{-i}-(1+b)(1+x_*)^{-i}\bigr)/i.
\]
At every power of seven the numerator is divisible by seven.
For $\tau\ge1/24$ these bounds put all terms of degree
greater than fourteen strictly above
$\min(2\tau,14\tau-1)$. In particular $\tau>1/14$ by
$v(W)>0$. Unless $\tau=1/12$, we have
$v(W)=\min(2\tau,14\tau-1)$.
But
\[
 N=(1-bX)W+
 O\bigl(7\log x,7\log(1-x),7W^2\bigr).
\]
The error has valuation greater than $3\tau$, since the
logarithms have valuations at least $\min(\tau,7\tau-1)$.
Thus the only possibility below $1/3$ is $\tau=1/12$.

At this radius $z=(XY-1)/\rho$ has valuation at least $1/2$:
the two principal equations give
\[
 -z\bigl((1-x)-b x\bigr)
  =(c-b)\log x+(g-b^2)\log y+O(\rho z^2).
\]
Here $(1-x)-b x$ has valuation $1/12$ and the logarithms
have valuation at least $-5/12$. Consequently
$d=(1-bX)^2+O(v\ge1/2)$ has valuation $1/6$.
If $S$ is a unit, \eqref{eq:deep-first} again contradicts
rationality. Assume therefore $\bar S=0$.

Use the coordinates $q=1/B$, $h_0=qC$, $M=q^2\rho r$,
and the polynomials $G_j$ of Proposition~\ref{prop:polar-free},
with reference $b_*=h_0$, $g_*=h_0^2$, $l_*=q_*=z_*=0$ and
$M_*=1/2$. Equation \eqref{eq:deep-first} gives
$\bar M=1/2$, because $\eta$ has valuation $1/6-k$ and
$S=U(1-bX)+O(7)$. Let
\[
 n=\min v_7(b-h_0,\ g-h_0^2,\ l,\ q,\ M-1/2)\ge1,
\]
meaning the minimum of the five valuations. We claim $v(z)\ge n$.
At the reference point the $G_j$ vanish identically by the
highest shift identities of Proposition~\ref{prop:polar-free}.
The five derivatives of $G_1$ in this display have valuation at
least $4\tau$, and its $z$ derivative has valuation exactly
$4\tau$, by the factor $d^2$ in the first equation at $q=0$,
or by the first-row calculation below. Since $v(z)\ge1/2>4\tau$,
the linear term in $z$ would be alone if $v(z)<n$.

Let $A_j$ be the sum of the first five derivative columns of
$G_j$ multiplied by the reduced projective direction obtained
on dividing the five displacements by $7^n$. Let $J_j$ be
the $z$ derivative. These are polynomials over $\mathbb F_7$
as in Proposition~\ref{prop:polar-free}, with $\rho=0$ and
$h_0=H$. Use integral lifts in the variable $T=X-x_*$,
so the reductions are evaluated at $u+T$.
The orders at $T=0$ of all columns are at least $4j$
for $j=1,2,3$, and $J_1$ has order exactly four.
At the given embedding,
\[
 A_j(t)+J_j(t)z/7^n=O(v>1),\qquad j=1,2,3 .
\]
To justify this precision, each $G_j$ belongs to
$(d,q)^{j+1}$ by Lemma~\ref{lem:deep-scaled}. At the reference
point $d=(1-h_0X)^2$ has valuation $2\tau$.
Thus for $j\ge2$ all quadratic displacement terms after division
by $7^n$ have valuation greater than one. For $j=1$ the
coefficient is a sum of multiples of $d^3,d^2S^2,qdS\widehat q,
qd^2,q^2\widehat q^2,q^2d$ by \eqref{eq:deep-first}, with $S$
in this assertion taken for the shifts $(1,h_0)$.
All second derivatives therefore vanish at the reduced centre.
For the linear terms, the derivative columns also vanish at the
exact reference centre $X=1/h_0$, with $q=d=S=0$.
Replacing this centre by $x_*$ changes it by $O(7)$.
The first derivatives of the columns in $X$ vanish modulo
seven at the centre by the order calculation, so their constant
terms in $T$ have valuation at least two. The higher coefficients
can be lifted arbitrarily modulo seven, proving the precision.

Eliminate $z$ by forming
$(J_1A_j-J_jA_1)/T^4$ for $j=2,3$.
Both values at $t$ have valuation greater than one. This follows
also with coefficientwise lifts since the orders before division
are at least $4+4j$. Among the $2801$ projective directions for
each $H=1,\ldots,5$, the order for $j=2$ is at most twelve
except in one direction, where the order for $j=3$ equals
twelve. This contradicts $\tau=1/12$. All finite calculations
in the two paragraphs are made by \path{anc/extension/cubic/deep_forms.py}.

\paragraph{The first coefficient when $S$ is a unit.}
It remains to show that $v(\nu)<0$ in this case. Let $X_*$ be
the unique lift satisfying $\widehat q(X_*)=0$, and now take
$t=X-X_*$. In the variables $t,\eta,d$ of weights $1,1,2$,
respectively, Lemma~7.3(c) gives
\[
 \begin{gathered}
 R_j=\mathcal C_j(L_0,T_0,H_0d)+
               (\text{terms of weight at least }2j+1),\\
 L_0=h\eta S/X,\quad T_0=\widehat q/6,\quad
 H_0=\beta(1+X)h\widehat q'/24 .
 \end{gathered}
\]
Indeed substitute $D=\rho d/X$ and $(DB,DC)=\rho\eta(U,V)/X$
in the exact identity in characteristic zero, then divide by
$m^j\rho^{2j}$. The remainder is integral by
Lemma~\ref{lem:deep-scaled} and integrality of the displayed
terms. Both $T_0/t$ and $H_0$ are units.

For clarity we spell out the valuation steps. If $\delta\le k$,
the two equations $\eta^{-j-1}R_j=0$ for $j=2,3$ are integral
power series in $t,d$ with $\eta^{-1}$ fixed. They vanish at
$t=d=0$ by the edge identity. The $t$ derivative of the first
and the $d$ derivative of the second are units there, and the
$t$ derivative of the second vanishes. This follows from the
weight bound and the terms $L_0^3T_0,L_0^4 H_0d$ of
Lemma~7.4(a), since the shift degree is at most $j+1$.
Thus $d=0$ by uniqueness, a contradiction.

If $k<\delta\le2k$, put $a_0=\delta-k$. We have $v(T_0)\ge a_0$,
since otherwise $405T_0^4$ alone is lowest in $R_2$.
Rescale $t=\eta t_1$, $d=\eta^2 d_1$. The equations
$\eta^{-2j}R_j=0$ reduce to the three universal equations of
Lemma~7.4(c) up to multiplication and change of coordinates
by units. Hence both $t_1,d_1$ reduce to zero, and the invertible
Jacobian for $j=2,3$ forces the exact solution $t_1=d_1=0$,
again impossible.

Finally if $\delta>2k$, then $v(L_0)>\delta/2$.
The two pure terms of $\mathcal C_2$ give
$v(T_0)=\delta/2$, since otherwise one is alone.
Put $p=L_0/T_0$, $Z=H_0d/T_0^2-1$.
The normalized errors in $R_j/T_0^{2j}$ have valuation at least
$\delta/2>1$. Lemma~7.4(d) gives $v(Z)>0$.
The count just proved at this centre is at most three, hence
the ramification index is at most three. In particular $p,Z$
both have valuation at least $1/3$.
The constant $7$ times a unit in Lemma~7.4(e) for $j=3$ gives
$\min(v(p),v(Z))=1/3$. The quadratic part for $j=2$ then
gives $v(p)=v(Z)=1/3$ and $\overline{Z/p}=1$ or $4$.
Thus
\[
 R_1/T_0^2=(p^2+6p+21+6Z)/2 + O(v>1)
\]
has valuation $1/3$. It follows that
$v(\nu)=2k-2\delta+1/3<0$, as required.
\end{proof}
\subsection{A triple root at a pole of the shifts}
\label{sec:new-polar-triple}

\begin{lemma}\label{lem:polar-triple}
In the setting of Section~\ref{sec:new-polar}, suppose that
$v(D)>s$ at an embedding and $u=\bar X$ is a triple root of $Q$.
Then $[K:\mathbb Q]\le3$.
\end{lemma}
\begin{proof}
Here $L(u)=0$. The two rows in
Proposition~\ref{prop:zero-triple-outer} and its logarithmic
calculation through the formulas for $d/t^4,\widehat q/t^3$
apply without any assumption on the shifts. Write
$t=X-\omega_0$, with $\omega_0$ the primitive cube root lifting
$u$, $\tau=v(t)$, $\delta=v(d)$, $\sigma=v(S)$.
In particular, if $\tau\le1/3$, then
\[
 \tau\in\{2/7,1/3\},\quad
 \sigma\in\{0,\tau\},\quad
 \overline{d/t^4}=-3-A,\qquad
 \overline{\widehat q/t^3}=-1-2A,\qquad
 A=\overline{n_2/t^3}.
\]
The alternatives for $\sigma$ follow from rationality of $U,V$.
The case $t=0$ would give a nonreal root of unity in the real field.

First suppose $\delta=4\tau$. In $\Psi_1/\rho^2$ the quadratic
shift term has valuation $2(\delta-k+\sigma)$ by Lemma~7.3(b),
since $2\sigma<v(D)$. The unshifted term has valuation at least
$6\tau$ by the constant and linear terms in $d$ computed in
Proposition~\ref{prop:zero-triple-outer}. In the linear shift term
of Lemma~\ref{lem:deep-scaled}, the coefficient of $\eta$ is a
unit multiple of $\widehat q S$ modulo $d$ by Lemma~7.3(b).
The valuation is therefore at least $\delta-k+3\tau+\sigma$.
Since $\delta-k+\sigma<3\tau$, the quadratic term dominates.
Consequently
\[
 v(7^{2k}\rho r)=2\sigma-\delta
\]
is nonintegral, a contradiction.

It remains to exclude $\delta>4\tau$. Then $A=-3$ in the
residue field, so $\tau=1/3$, $v(\widehat q)=1$ and $\delta>4/3$.
We give the required coefficient estimate by first integrating
the Gaussian variable with unit diagonal entry. Write $h=\alpha+X$
and put $b_0=\delta+\sigma-k$. After the substitution
\[
 \sqrt\varepsilon=zD^{3/2}/\rho,\qquad
 w_2=\sqrt{h/(mD)}\,W
\]
with $W$ a standard Gaussian, the logarithmic coefficient at order
$2j$ in $z$ is $\Psi_j/\rho^{2j}$. The choices of square roots
may be made in a finite extension. The two terms that will have
least valuation are $z(L_0W+T_0W^3)$, where
$v(L_0)=b_0$, $v(T_0)=1$.

To justify the estimate, use the original displacement variables
$u_1=\sqrt\varepsilon\, w_1$, $v_2=\sqrt\varepsilon\,w_2$.
The part of the exponent with factor $1/\varepsilon$, including
the Gaussian quadratic, is the Taylor series of a potential
$\Phi(u_1,v_2)$ with constant and first derivatives zero and Hessian
\[
 -\begin{pmatrix}\alpha+X(u_1)&m\beta\\
 m\beta&m(\gamma+Y(v_2))\end{pmatrix},\qquad
 X(u_1)=\frac{xe^{-u_1}}{1-xe^{-u_1}},\qquad
 Y(v_2)=\frac{ye^{-mv_2}}{1-ye^{-mv_2}} .
\]
This follows by differentiating the order-zero Bernoulli terms
in Section~2. Centre the first variable at $f(v_2)$ defined by
$\Phi_1(f(v_2),v_2)=0$, $f(0)=0$. Then $f'=-m\beta/h$,
where $h$ now varies along the curve. The remaining potential
$\phi(v_2)=\Phi(f(v_2),v_2)$ satisfies $\phi''=-mD/h$ along it.
This formal change of centre is valid coefficientwise by Gaussian
translation, since $f'(0)$ is the original conditional mean slope
and the extra displacement begins in degree two.

On this curve $X'=m\beta X(1+X)/h$ and $Y'=-mY(1+Y)$. Hence
\[
 D'=-m q(h)/h^2+D\,R,\qquad
 R=\frac{m\beta X(1+X)}{h^2}
       -m(1+2Y_0)-mD/h,\quad Y_0=m\beta^2/h-\gamma .
\]
All derivatives of $R,h,h^{-1}$ at zero are integral, by the
differential equations. The successive derivatives of
$q(h)/\rho$ at zero have valuations at least
$1,2/3,1/3,0$ starting with order zero, by the triple root and
$\tau=1/3$. It follows that the vertex coming from the derivative
$\phi^{(n+2)}(0)$, $1\le n\le6$, after the substitution above
and before its factorial, has valuation at least
\[
 (n-1)\delta+\max\{0,(4-n)/3\}.
\]
For $n=1$ this is exactly one, yielding $T_0$. For $n\ge2$
it is strictly greater than $n$. The quadratic part is already
included in the Gaussian measure.

The term $-Bf(v_2)-mCv_2$ supplies $L_0$ by $f'(0)=-m\beta/h$.
Its terms of order $n\ge2$ through six have valuation at least
$n\delta-k>n+b_0-1$ since $\delta-1>\sigma$.
The logarithm of the remaining amplitude of order zero in
$\varepsilon$ is independent of the shifts. It includes
$-\tfrac12\log(h(v_2)/h(0))$ from the first Gaussian. Its positive
orders $n\le6$ have valuation at least $n\delta>n$ by Taylor
expansion of the Bernoulli terms of index one.

For precision, each remaining logarithmic term of positive order
$j'$ in $\varepsilon$ before the second integration has the form
$\varepsilon^{j'}v_2^a B^i$ times an integral coefficient,
$i\le j'+1$, $2j'+a\le6$. Indeed the first integration is the
one-variable Wick expansion at $X(f(v_2))$ with inverse variance
$h(v_2)$ a unit. The bound on $i$ follows by connectedness.
The pure second-variable Bernoulli terms of positive order have
$i=0$. Taylor coefficients through the indicated orders are
integral by the factorial cancellation of Lemma~\ref{lem:zero-expansion},
and the derivatives of $f$ through degree six are integral.
For $n=2j'+a$ the valuation after substitution is at least
\[
 j's+(3j'+a)\delta-ik> n+i(b_0-1).
\]
Indeed the difference exceeds or equals
$j's+2j'+(a-2i)/3>0$.
In the second Gaussian integral, a potential vertex of degree
seven or eight can occur only once through order six. Its
factorial loses one valuation unit, recovered from the Gaussian
moment of even degree at least eight. Exponential and logarithmic
factorials through order six are units at seven.

Thus, marking each shift by an auxiliary parameter, the terms of
shift degree $i$ at order $2j$, $j=2,3$, agree with those of
$\mathcal C_j(L_0,T_0,0)$ up to valuation strictly greater than
$2j+i(b_0-1)$. The degree bound $i\le j+1$ holds for the full
logarithm by Lemma~7.3. If $b_0<1$, the term $L_0^3T_0$ in
order four is uniquely lowest. If $b_0\ge1$, dividing by
$T_0^{2j}$ would give a common zero of $c_2,c_3$ from
Lemma~7.4(b). This excludes the last outer radius.

Every embedding at this triple root therefore has $\tau>1/3$.
The first paragraph of Proposition~\ref{prop:zero-triple-inner}
bounds their number by four. There is no other admissible
root of $L$ with $Q=0$. Lemma~\ref{lem:polar-second} rules out deep embeddings
at any other residue. An embedding with $v(D)=s$ must have
$\bar S=0$ by Lemma~\ref{lem:polar-ordinary}, since both triple
directions have $\bar l\ne0$. Thus there is at most one further
embedding by Lemma~\ref{lem:polar-alignment}.

The four letters are global units by the valuation table in
Corollary~\ref{cor:zero-cubic-local}, since $agL(-1)\ne0$.
At the triple root the pair $(\bar x,\overline{1-x})$ is $(3,5)$
or $(5,3)$. Four copies alone violate the norm test. With one
extra embedding, three copies would require both of its residues
to be signs, impossible since their sum is one. Four copies would
force the reversed pair, as is checked modulo seven using the
same sum. This would give the other value of $u$ in $\{2,4\}$.
In both directions $L(X)=X^2+X+1$ modulo seven, so this
embedding could not have $v(D)=s$. This completes the proof.
\end{proof}
\subsection{Conclusion for symmetrizers prime to seven}
\label{sec:new-prime}

\begin{theorem}\label{thm:polar-complete}
In the setting of Section~\ref{sec:new-polar} one has
$[K:\mathbb Q]\le3$.
\end{theorem}
\begin{proof}
By Lemma~\ref{lem:polar-deeper} we have $v(D)\ge s$ at every
embedding. Call the embeddings with $v(D)=s$ ordinary and the
others deep. There is at most one ordinary embedding. Indeed an
unaligned one forces the rank-one direction of
Lemma~\ref{lem:polar-ordinary}, when
Proposition~\ref{prop:polar-free} bounds the entire ordinary
set. Otherwise use Lemma~\ref{lem:polar-alignment} with
$q=7^k$, $P=U$, $T=V$.

A deep embedding requires $L(u)=Q(u)=0$ by
Lemmas~\ref{lem:polar-deeper} and~\ref{lem:polar-second}.
The residue $u$ is unique and rational by the gcd test of
Lemma~\ref{lem:zero-cubic-depth}.
Proposition~\ref{prop:deep-double} excludes a double root and
Lemma~\ref{lem:polar-triple} settles a triple root.
For a simple root use Proposition~\ref{prop:deep-simple}.
There are at most three deep embeddings. If an ordinary one
also occurs, $\nu=7^{2k}\rho r$ is integral, so the deep
embeddings have $\bar S=0$. As this fixes $u$, the ordinary
one is unaligned and forces
$[a:b:g:l]=[\bar U^2:\bar U\bar V:\bar V^2:0]$.
Since $u\ne0,-1$ we have $agL(-1)\ne0$. The valuation table
of Corollary~\ref{cor:zero-cubic-local} gives global units.
Three deep embeddings would contribute signs to the norms
of $x,1-x$ modulo seven. The single ordinary embedding would
therefore have to contribute signs to both, impossible since
the two residues sum to one. This proves the bound.
\end{proof}

\begin{proof}[Proof of Theorem~\ref{thm:all-prime}]
It remains only to consider $m\equiv\pm1\bmod7$ and $\beta\ne0$.
For a modular datum Theorem~\ref{thm:prime} gives four unit
letters at every place over seven, without any restriction on
the shifts. Normalize the matrix by Proposition~9.4 if necessary.
Apply $J_1$ if the entry is $-1$ modulo seven. By
Corollary~\ref{cor:allpolar} it remains only to consider the
two exceptional matrix residues. Apply $J$ if needed to reduce
to $(0,1,0)$. These moves preserve the real field, the unit
conditions, the signed equations with clearing exponent prime
to seven in the integral chart, and the required coefficient
conditions by Lemmas~9.2 and~\ref{lem:six-moves}. The new
symmetrizer entry still has square different from one.
For integral transformed shifts apply
Corollary~\ref{cor:zero-cubic-local}. For a pole apply
Theorem~\ref{thm:polar-complete}. Theorem~\ref{thm:bounded-new}
and the converse now prove the assertion.
\end{proof}

\section{Arbitrary shifts and the critical valuation at seven}\label{app:newcritical}
\renewcommand{\thetheorem}{\thesection.\arabic{theorem}}
\renewcommand{\thesubsection}{\thesection.\arabic{subsection}}
\renewcommand{\theequation}{\thesection.\arabic{equation}}
\setcounter{equation}{0}
\setcounter{theorem}{0}
\setcounter{subsection}{0}
\subsection{Arbitrary shifts at a singular determinant when seven divides the symmetrizer}
\label{sec:singular-shift}

\begin{theorem}\label{thm:singular-shift}
Suppose $7\mid m$, the entries $\alpha,\beta,\gamma$ are integral
at seven and all four letters are units at every place above seven.
For arbitrary rational shifts, modularity implies
$[K:\mathbb Q]\le3$. For $\beta\ne0$ this bound also holds
for signed Nahm equations with clearing exponent prime to seven
and the same integrality and unit hypotheses, assuming $D_A\ne0$,
$\lambda_1\in\mathbb Q$ and $\lambda_2=\cdots=\lambda_6=0$.
\end{theorem}

We give details for the case in which every determinant is a
nonunit. Write
\[
 s=v_7(m),\quad t^3=m,\quad h=\alpha+X,\quad g=\gamma+Y,\quad
 k=g/t,\quad b=t\beta,\quad p=X(1+X),\quad q=Y(1+Y).
\]
Let $v(7)=1$. As in Lemma~\ref{lem:zero-corner}, in the variables
$(w_1,t^2w_2)$ the Hessian, the shifts and the vertices are
\[
 M=\begin{pmatrix}h&b\\b&k\end{pmatrix},\qquad (B,tC),
 \qquad U_n^{[1]},\quad U_n^{[t]}.
\]
Here $b$ has positive valuation. We use the equations
$\lambda_1=r\in\mathbb Q$ and $\lambda_2=\cdots=\lambda_6=0$.

For use below let $L_j(z)$ be the coefficient of $u^{2j}$ in
$\log\mathbb E\exp(u(W^3+zW))$ for a standard Gaussian $W$.
Writing $M_j(z)$ for the raw coefficients, we have
\[
 M_j(z)=\sum_{i=0}^{2j}
 \frac{(6j-2i-1)!!}{i!(2j-i)!}\,z^i,\qquad
 L_j=M_j-\sum_{i=1}^{j-1}\frac{i}{j}L_i M_{j-i}.
\]
Through $j=6$ the $L_j$ have coefficients integral at seven.
Modulo seven $L_3,L_4$ are coprime. The leading coefficients
$K_j=(-1)^{j+1}[z^{j+1}]L_j/6^{j-1}$ for $j=2,3,4,5$ are
\[
 -1/6,\quad 1/8,\quad -1/8,\quad 7/48.
\]
These identities and the finite tests below are checked in
\path{anc/extension/zero/verify_singular_shift.py}.

\begin{lemma}\label{lem:singular-shift-edges}
A place with $v(D_A)>0$ and exactly one of $h,g$ a unit must
have $h$ a unit and $0<v(g)<s/3$.
\end{lemma}
\begin{proof}
First consider $v(h)>0$, $g$ a unit, or $h$ a unit,
$v(g)>s/3$. In the first case put $\delta=h-b^2/k$ and in
the second $\delta=k-b^2/h$. In both cases $\delta\ne0$ has
positive valuation. After multiplying the fluctuations by
$\sqrt\delta$ and the expansion parameter $\sqrt\varepsilon$
by $\delta^{3/2}$, the covariance is $P=\delta M^{-1}$ and
the vertices are $U_n^{[\delta]}$, $U_n^{[\delta t]}$.
The reduction of $P$ is diagonal with exactly one entry equal
to one and the other zero.

Separate the two linear shift leaves. Completing the Gaussian
square translates the variables by
$-\sqrt\varepsilon\,(u_1,u_2)^{\mathsf T}$, with
$(u_1,u_2)^{\mathsf T}=P\delta(B,tC)^{\mathsf T}$, and adds a
term only in the first logarithmic coefficient. The coefficients
of orders $j\ge2$ are polynomials in the contracted leaves
$u_1,u_2$ of degree at most $j+1$ by connectedness, as in
Lemma~7.3. Through $j=4$ their coefficients are integral at seven
by Lemma~\ref{lem:zero-expansion}. The order-two part of degree
three is $-(p u_1^3+q u_2^3)/6$. If a contracted leaf has a pole,
both must have the same pole order. The order-three part of
degree four then gives a contradiction. In fact the noncubic
vertices disappear on reduction, and only the active diagonal
entry of $P$ contributes to the pair of cubic vertices. With
$i$ the active index and $(p_1,p_2)=(p,q)$, the leading
form reduces to $p_i^2u_i^4/8$.

Hence the contracted leaves are integral. The inactive variable
contributes only a translated cubic constant in order two.
In orders three and four only the active cubic remains, with
a linear shift corresponding to its translation. Their
vanishing would give a common root of $L_3,L_4$, impossible.

It remains to exclude $h,k$ both units. Now the covariance
reduces to $\operatorname{diag}(1/h,1/k)$, and the second
nonshift vertices reduce to the pure cubic $qV^3/6$.
If $B$ or $tC$ has a pole, both must have equal pole order
by the top degree of $\lambda_2$, since the reduced covariance
is diagonal and invertible. The common pole order is a positive
integer, so the leading forms of orders two through five must
vanish modulo seven. Indeed for order five, coefficients of
degree at least five in the shifts are integral and the others
lose at most one valuation unit, by the argument of
Proposition~\ref{prop:zero-shift-bound}.

In this calculation use residues, and let $z$ be the residue
of $tC/B$. Define
\[
 A_j=\frac{[B^{j+1}]F_j(\alpha,B,X)}{s_j h^{j+1}}
 \quad (2\le j\le5),
\]
taking coefficients and dividing by $s_j$ before reduction.
The two leading contributions, after division by $B^{j+1}$,
give
\[
 \frac{A_j}{h^{2j-1}}+
 \frac{K_j q^{j-1} z^{j+1}}{k^{2j-1}}=0 .
\]
Indeed the second scalar logarithm is
$(q^2/(36k^3))^j L_j(-6ktC/q)$.
Since $A_2=-p/6$, we get $k^3=-qh^3z^3/p$. Substitution in the
other equations gives $A_3=pq/(8z)$,
$A_4=-pq^2/(8z^2)$ and $A_5=0$. For all seven values of
$\bar\alpha$ the gcd of $pA_4+8A_3^2$ and $A_5$ away from $ph=0$
is one. The check uses the recurrence of
Lemma~\ref{lem:zero-tables}, dividing the scalar numerator
coefficients exactly by $h^{j+1}$.

Thus $B,tC$ are integral. If $v(tC)>0$, the pure cubic
calculation for $v(g)=s/3$ in Lemma~\ref{lem:zero-det} applies
unchanged, since $r$ is integral by the first coefficient and
the second shift disappears on reduction. If $tC$ is a unit,
put $z=-6ktC/q$ and $E=-6mC^3/q$, again using residues.
Since $\bar Y=-\bar\gamma$, we have $E\in\mathbb F_7^\times$.
The second logarithms in orders five and six vanish after
multiplication by seven and reduction, by integrality of
$L_5,L_6$. Hence $F_5=F_6=0$ at $(\bar\alpha,\bar B,\bar X)$.
For each of the $49$ pairs $(\bar\alpha,\bar B)$, remove
factors of $ph$ from the gcd of these two polynomials. The
remaining polynomial divides $X^{49}-X$. At each of its roots
in $\mathbb F_{49}$ take the gcd in $Z$ of
\[
 f_j(\bar\alpha,\bar B,\bar X)+E^j Z^{3j}L_j(1/Z),
       \qquad j=2,3,4.
\]
It would have the nonzero root $Z=1/z$, since
$E=(q^2/(36k^3))z^3$. In all $756$ tests, including the six
choices of $E$, the gcd after removing $Z$ is one.
\end{proof}

\begin{lemma}\label{lem:singular-shift-small}
At a place with $h$ a unit and $0<\rho=v(g)<s/3$ one has
$v_7(B)\ge0$, $w=-v_7(C)\le\rho$ and the residue
$(\bar\alpha,\bar B,\bar X)$ occurs in the first table of
Lemma~\ref{lem:zero-tables}.
\end{lemma}
\begin{proof}
First, $2\rho$ is an integer. Indeed $\bar Y=-\bar\gamma$,
and the first principal equation of Lemma~5.3 has a unit
derivative in $X$. After eliminating $X$ the second equation
has order two in $Y-\omega(\bar Y)$ modulo seven. Its dependence
on $X$ starts in degree at least seven on reduction, since
$7\mid m\beta$, and the derivative of its logarithm in $Y$ is
$-g/q$, with a simple zero on reduction. Thus the local length
is two, so the ramification index is at most two.

Put $e=m/g^3$, $S=s-3\rho>0$, $d=g\beta$, $V=gC$,
$W=w-\rho$. Use fluctuations $(w_1,g^2w_2)$, in which the
Hessian and shifts become
\[
 \begin{pmatrix} h&ed\\ed&e\end{pmatrix},\qquad (B,eV).
\]
A second vertex term of degree $k_0=n-2l+2$ has multiplier
$e^{l+k_0-1}g^{n+l-1}$, with the shift term $-eV$ times the
second fluctuation. The same graph estimates as in
Proposition~\ref{prop:zero-shift-bound} therefore apply with
$m,\beta,\gamma+Y,C$ in the covariance and leaves replaced by
$e,d,1,V$. The additional powers of $g$ are integral and
leave the second cubic unchanged. More explicitly the contracted
leaves are
\[
 L_1=\frac{B-edV}{h-ed^2},\qquad L_2=\frac{hV-dB}{h-ed^2}.
\]
If $a=\max(-v_7(B),W-2S/3)>0$, cancellation at order two
forces $a=-v_7(B)=W-2S/3$. Hence $a$ is an integer and the
first scalar leading forms at orders three through five give
the same impossible gcd. Equality $W=2S/3$ is excluded by
the same reduction of orders three through six and then order
two. We obtain $v_7(B)\ge0$, $W<2S/3$.

Suppose $W>0$. Set
\[
 n_0=2S-3W>0,\quad a'=\alpha-ed^2,\quad
 \widetilde B=B-edV,\qquad
 b'=\widetilde B-ed(\gamma-1)Y/2 .
\]
Compare $(B,V)$ with $(\widetilde B,0)$. As in
Theorem~\ref{thm:zero-integral-shifts}, $L_1$ is unchanged.
Differences of mixed terms have valuation at least $2(S-W)$.
Pure second terms in orders $j\ge3$ have valuation at least
$3S-4W$, and the only term of valuation $n_0$ in the order-two
difference is $-e^2qL_2^3/6$. These estimates hold for the
coefficients multiplied by $s_j$. Lemma~\ref{lem:zero-expansion}
at $(\widetilde B,0)$ gives errors of valuation at least $2S$
in orders $j\ge2$. Therefore
\[
 v(f_2(a',b',X))=n_0,\qquad
 v(f_j(a',b',X))\ge\min(2(S-W),3S-4W)
       \quad(3\le j\le6).
\]
Since $S-W=s-2\rho-w$ is a positive integer, the latter
bound exceeds both $n_0$ and one. Also
$v(a'-\alpha)\ge S+2\rho>1$ and
$v(b'-B)\ge S-W+\rho>1$.
The two extra quadratic factors in the proof of
Theorem~\ref{thm:zero-integral-shifts} are thus excluded by its
same first-digit calculation for $f_3$. At an ordinary row the
invertible Jacobian of $(f_3,f_5,f_6)$ forces agreement with
the exact lift to valuation greater than $n_0$, contradicting
the order-two equality. This proves $W\le0$.

Now $B,V$ are integral. The pure second terms and mixed terms
vanish modulo the place in all six normalized logarithmic
coefficients by the same estimates, including the first
coefficient where the pure leaf term is
$B^2/(2h)$ modulo the place. Since the first coefficient is
rational, the first table of Lemma~\ref{lem:zero-tables} applies.
\end{proof}

\begin{proof}[Proof of Theorem~\ref{thm:singular-shift}]
If some embedding has unit determinant, apply
Theorem~\ref{thm:zero-integral-shifts} and
Theorem~\ref{thm:zero-transverse}. Thus assume $v(D_A)>0$
at all embeddings above seven. If both $h$ and $g$ are nonunits
at every embedding, all residues are the one pair
$(-\bar\alpha,-\bar\gamma)$. The local length is four.
For $\bar\beta=0$ this is the length calculation of Lemma~8.B,
using $7\mid\beta,m\beta$. For $\bar\beta\ne0$, eliminate $Y$
by the first equation of Lemma~5.3. The displacement in $Y$
has order two in the displacement in $X$ modulo seven, by
the simple zero of $-h/p$ and the unit derivative $-\beta/q$.
The second equation has order two in $Y$ and its dependence
on $X$ starts in degree at least seven, giving order four
after substitution. The degree is at most four. As neither
$\bar\alpha$ nor $\bar\gamma$ lies in $\{0,1\}$ and
$\bar\Delta=\bar\alpha\bar\gamma$, all four letters are
global units even in a signed chart. Indeed, at a finite place
put $i=v(x),j=v(y)$. If both are nonzero then the valuation
equations give $(A-\operatorname{diag}(\epsilon_1,\epsilon_2))
(i,j)^{\mathsf T}=0$ for $\epsilon_1,\epsilon_2\in\{0,1\}$.
Each such determinant is a unit at seven. If exactly one is
nonzero the corresponding diagonal entry must be zero or one,
also impossible. Thus $i=j=0$ and the valuation equations
give the same conclusion for the complements.
The global units $Y,1+Y$ have norms
$\pm1$. Degree four would give $(-\bar\gamma)^4$ and
$(1-\bar\gamma)^4$ both equal to signs. This would force
$-\bar\gamma,1-\bar\gamma\in\{1,-1\}$, impossible.

Otherwise Lemmas~\ref{lem:singular-shift-edges}
and~\ref{lem:singular-shift-small} give a place with $h$ a unit,
$0<v(g)<s/3$, $B$ integral and $v(tC)>0$. No other embedding
can have both $h,g$ nonunits. Indeed if $v(g)<s/3$ then
$\delta=h-b^2/k$ is a nonunit and the first argument of
Lemma~\ref{lem:singular-shift-edges} applies, since $1/k$ still
has positive valuation. If $v(g)\ge s/3$, the proof of
Lemma~\ref{lem:zero-corner} applies with $tC$ integral. In that
proof the only occurrence of $C$ is in the linear term of
$U_1^{[t]}$, with multiplier $t$, or $bt$ after the second
scaling. Hence the powers of $b$ used in the estimates of
the omitted terms are unchanged.

Thus all embeddings satisfy Lemma~\ref{lem:singular-shift-small}.
For given $\bar\alpha,\bar B$ the first table has at most
one row, giving at most two values of $\bar X$. Each pair
$(\bar X,-\bar\gamma)$ has local length two. If $\bar\alpha$
is zero or one, only a linear row occurs, giving degree at
most two. Otherwise the same global unit argument for $Y,1+Y$
excludes degree four, as required.
\end{proof}
\subsection{Arbitrary shifts at a coupling pole below the critical valuation}
\label{sec:weighted-poles}

\begin{theorem}\label{thm:weighted-poles}
Let $\alpha,\gamma\in\mathbb Q\cap\mathbb Z_7$,
$\beta,B,C,r\in\mathbb Q$, and suppose
\[
 0<s=v_7(m)<3d,\qquad d=-v_7(\beta)>0 .
\]
Let $K=\mathbb Q(x,y)$ be a number field with $x,y\ne0,1$,
$D_A\ne0$, $\lambda_1=r$ and $\lambda_2=\cdots=\lambda_6=0$.
There are at most three embeddings in $\overline{\mathbb Q}_7$
at which $x,1-x,y,1-y$ are units, and at most two if $s=2d$ and $d\le2$.
At every such embedding
$v(D_A)=\min(s-2d,v(\gamma+Y))$.
In particular, if all four letters are units above seven then
$[K:\mathbb Q]\le3$. There is no restriction on the shifts.
\end{theorem}

\begin{proof}
Write $v(7)=1$, and put
\[
 M=m\beta^2,\quad a=2d-s,\quad \nu=3d-s,\quad
 c_0=C/\beta,\quad h=\alpha+X,\quad T=(\gamma+Y)/M,\quad
 D=hT-1.
\]
In the fluctuations $(w_1,m\beta w_2)$ the Hessian and the vector
of linear shifts are
\[
 H=\begin{pmatrix}h&1\\1&T\end{pmatrix},\qquad
 (B,c_0)^{\mathsf T}.
\]
At the chosen embedding $h$ is integral, but $T$ can have a pole
when $s>2d$.
The first vertices are ordinary. In the second vertices each term
of order $n$ and degree $k=n-2l+2$ has multiplier
$\beta^{-n}M^{l-1}$ of valuation
\begin{equation}\label{eq:weighted-mult}
 d n-a(l-1)=\nu k/3+s(n+l-1)/3 .
\end{equation}
Remove the linear shifts by Gaussian translation. If
$(U,W)^{\mathsf T}=H^{-1}(B,c_0)^{\mathsf T}$, the vertices
without shifts are now evaluated at the centred fluctuations
minus $(U,W)\sqrt\varepsilon$, and the logarithm acquires the
additional term $(BU+c_0W)\varepsilon/2$. In particular
\begin{equation}\label{eq:weighted-means}
 W=B-hU,\qquad U=c_0-TW,\qquad V=(H^{-1})_{11}=T/D .
\end{equation}

\paragraph{Bounds on the two translated means.}
Take $E=D$ when $T$ is integral, and $E=D/T$ otherwise.
Then $E$ and $EH^{-1}$ are integral, and if $v(E)>0$ then
$(EH^{-1})_{11}$ is a unit.
Temporarily replace the covariance by $EH^{-1}$,
the means by $U_*=E^2U$, $W_*=E^2W$ and multiply every
vertex term by $E^{n+l-1}$. This multiplies the logarithmic
coefficient at $j\ge2$ by $E^{3j}$, as is seen by scaling the
series variable by $E^{3/2}$ and each centred fluctuation by
$E^{-1/2}$. Set
\[
 b=\max(0,-v(U_*),-v(W_*)-\nu/3).
\]
In a connected pairing of order $2j$, let $R_i$ be the number
of legs replaced by the mean of colour $i$, and $R=R_1+R_2$.
Then $R\le j+1$. Indeed, for $L$ vertices there are at least
$L-1$ pairs, whereas the total number of legs before replacement
is at most $2j-R+2L$. By \eqref{eq:weighted-mult}, the valuation
is at least $-Rb$ with an additional contribution
\[
 \nu(k-r_2)/3+s(n+l-1)/3
\]
for each second vertex with $r_2$ replacements. This contribution
is strictly positive unless the vertex is a fully replaced cubic,
which by connectivity can occur only alone at $j=2$.
These estimates hold after collecting pairings for $s_j\lambda_j$,
by the denominator argument of Lemma~\ref{lem:zero-expansion}.
Equivalently one can retain each replacement as a separate linear
shift leaf before contracting it. The cyclic permutations used
there preserve the colours, replacement counts and connectivity.

If $b>0$, the only terms which can have valuation $-3b$ at
$j=2$ are the two fully replaced cubics. Their factors
$X(1+X)/6$ and $Y(1+Y)/6$ are units. Thus
\[
 -v(U_*)=b,\qquad -v(W_*)=b+\nu/3 .
\]
If $E$ is a nonunit, $(EH^{-1})_{11}$ is a unit. In the first colour only
cubics can then contribute to the reduction at valuation $-4b$
for $j=3$, because of the factors $E^{n+l-1}$. Their top
coefficient is a unit by the scalar cubic calculation of
Lemma~8.C(b), a contradiction. If $E$ is a nonunit and $b=0$,
orders $j=3,4$ reduce to the same translated first cubic with
integral mean $U_*$ and variance $(EH^{-1})_{11}$. After standardizing the
variance, its two logarithmic coefficients are nonzero unit
multiples of $c_3(z),c_4(z)$ at the same argument $z$, as in
Theorem~\ref{thm:shift-zero-corner}. Their coprimality in
Lemma~8.C(b) gives a contradiction. Thus $E$ is a unit.

Continue to suppose $b>0$. Now $-v(W)=b+\nu/3=-v_7(B)$
by \eqref{eq:weighted-means}, so $b\ge1/3$. Also
$\bar T=\overline{c_0/B}\in\mathbb F_7$ when $T$ is integral,
since $c_0/B=T+(1-hT)U/B$.
For $j=3,4,5$ only the first-colour terms with $R=j+1$ can
contribute at valuation $-(j+1)b$ in the unscaled logarithm.
For $j=5$ the denominator check is as follows.
For $R\ge5$ the unscaled coefficients are integral as in
Proposition~\ref{prop:zero-shift-bound}. At $R\le4$ at most
one factor seven is lost. In a term involving the second colour,
the additional contribution is at least $\nu/3$ if any second
leg is paired, and at least $s$ for a lone fully replaced
second vertex at $j=5$. Since $b+\nu/3$ is a positive integer,
$2b+\nu/3>1$, as required. For pure first terms, the fifth
numerator $F_5$ is independent of the shift modulo seven by
Theorem~\ref{thm:zero-pole}, so only the constant term can
lose a factor of seven, and $6b>1$. This last assertion holds
also at zero variance. Indeed the translated coefficients are
polynomials in the variance and the mean, and replacing the
scalar parameter and shift by $1/V-X$ and $U/V$ gives their
identities after inverting the variance.

If $v(T)\le0$ the reduced scalar parameter is
$\bar\alpha-\overline{1/T}\in\mathbb F_7$, and the three top shift
coefficients have no common root by the scalar calculation of
Proposition~\ref{prop:zero-shift-bound}. If $v(T)>0$
then $V$ reduces to zero. At zero variance the top coefficients
for $j=3,4$ are nonzero scalar multiples of $P_2(X)$ and
$P_3(X)$, coprime off $X(1+X)=0$ modulo seven.
This proves
\begin{equation}\label{eq:weighted-integral}
 v(U)\ge0,\qquad v(W)\ge-\nu/3 .
\end{equation}

\paragraph{Reduction to a scalar calculation.}
Put $p=\max(0,-v_7(B))$. Then $v(W)\ge-p$, with equality if
$p>0$, so $p\le\nu/3$. For $j\ge3$ only the first colour
survives modulo the maximal ideal by the preceding estimates.
For $j=2$ this also holds except possibly for the fully replaced
second cubic at $p=\nu/3$.

Write $G_j(X,V,U)$ for the normalized scalar logarithmic
coefficient with shift removed, variance $V$ and mean
$-U\sqrt\varepsilon$. It is a polynomial over $\mathbb Z_{(7)}$,
with
\[
 G_j(X,V,U)=V^{3j}F_j(1/V-X,U/V,X)
       -\mathbf1_{j=1}U^2/(2V)
\]
for $V\ne0$. At $V=0$ only the constant terms of the translated
vertices remain, giving
\[
 G_j(X,0,U)=-\frac{s_j}{(j+1)!}
                P_{j-1}(X)\mathsf B_{j+1}(U),
\]
where $\mathsf B_i$ denotes the Bernoulli polynomial.
In particular the equations at $j=4,5$ at zero variance
force
\[
 Q(\bar X)=0,\qquad
 \bar U\in\{0,1,4\},\qquad Q(X)=X^3+5X^2+5
                         \quad\text{over }\mathbb F_7.
\]
Indeed $P_4=3X(X+1)Q$ modulo seven, $P_3$ is coprime to $Q$,
and $\mathsf B_5(U)$ has precisely these three distinct roots.
The roots of $Q$ are simple. At all these pairs $G_2$ vanishes
modulo seven.

If $p>0$, then $v(W)=-p$ implies that $T$ has a pole exactly
when $v(c_0)<-p$. If $p=0$ and $v(c_0)<0$ then again $T$ has
a pole. We first treat $p>0$ or $v(c_0)<0$.

When $T$ is integral, necessarily $p>0$. Set $\sigma=TB-c_0=DU$. The first equation gives
\begin{equation}\label{eq:weighted-sigma}
 2r/B-c_0=-\sigma+\frac{\sigma hU}{B}
                     +\frac{2\Phi_1}{B},
 \qquad \Phi_1=\lambda_1-(BU+c_0W)/2 .
\end{equation}
Here $\Phi_1$ is integral by \eqref{eq:weighted-mult} and
\eqref{eq:weighted-integral}. Thus
$\bar T=\overline{c_0/B}$ and $\bar\sigma$ are rational and
fixed across embeddings. If $\bar T\ne0$, the reduced scalar
parameter $\bar\alpha-1/\bar T$ and shift
$\bar\sigma/\bar T$ are both in $\mathbb F_7$.

When $v(T)<0$, set $t=1/T$ and $\tau=B-c_0t=(h-t)U$.
Then $v(c_0)<-p$ and the first equation gives
\[
 2r/c_0-B=-\tau+\tau U/c_0+2\Phi_1/c_0 .
\]
Consequently the reduced scalar parameter and shift
$\bar\alpha,\bar\tau$ again lie in $\mathbb F_7$ and are fixed.

For these rational scalar parameters the gcd for orders $3$ through $6$ has
degree at most three and divides the numerator for order two
by Proposition~\ref{prop:zero-shift-bound}. The derivative in
$X$ of the fifth numerator has no common admissible root with
this gcd, a direct check for the $49$ parameter pairs in
\texttt{weighted\_poles.py}. For $v(T)>0$ use the preceding
zero-variance calculation. Thus $p=\nu/3$ is impossible, since
the fully replaced second cubic would be the only nonzero
contribution in order two. We have shown $p<\nu/3$, with at
most three residues for $X$ when $p>0$ or $v(c_0)<0$.

If $T$ is integral and $p>0$, $p\ge a$, consider $X,\sigma$ as variables.
Then $T=(c_0+\sigma)/B$ and $Y=MT-\gamma$ are integral
polynomials in $\sigma$. Indeed the coefficient of $\sigma$ in
$Y$ has valuation $p-a$, and integrality at any embedding
gives the integral constant term. All reductions just used hold
coefficientwise after inverting the unit $D$, since $U=\sigma/D$
is integral and $W=B-hU$ has coefficients of valuation at least
$-p$. Equation \eqref{eq:weighted-sigma} reduces to a linear
equation for $\sigma$. At fixed $\bar\sigma$ the fifth equation
has nonzero $X$ derivative by the two derivative tests above.
Thus divided differences give at most one embedding per residue
of $X$. Here and below the equations for two embeddings are
compared in a single finite extension of $\mathbb Q_7$.

If $v(T)<0$ use $X,\tau$ instead, with $t=(B-\tau)/c_0$
and $U=\tau/(h-t)$. The equation for $\tau$ reduces to a linear
equation, and the fifth equation has unit $X$ derivative at
fixed $\tau$. When $p>0$, the substitution
$Y=M c_0/(B-\tau)-\gamma$ has integral coefficients after
inverting $1-\tau/B$, since $M c_0/B$ is integral.
For $p=0$ we check the differences directly. In this case
$W=(B-\tau)(1-U/c_0)$, and the covariance entries
$-t/(h-t)$ and $ht/(h-t)$ involving the second colour
are also multiples of $B-\tau$ over the integral coefficient
ring with $h-t$ inverted. Any term involving a second vertex
thus has a factor $B-\tau$ besides a multiplier of positive
valuation, unless it is a single constant vertex. Such a
constant at order $j$ has multiplier $m^j$, of valuation
$js>s-2d\ge v(B-\tau)$.
For two embeddings over the same residue, put $I=(\delta X,\delta\tau)$.
By $(B-\tau)(Y+\gamma)=M c_0$ we have
$(B-\tau_i)\delta Y\in I$ for either embedding $i$.
Hence all second-vertex differences are in $\mathfrak m I$,
where $\mathfrak m$ is the maximal ideal. This proves uniqueness
by the same divided-difference argument.

\paragraph{Integral rescaled shifts.}
Suppose $p=0$ and $v(c_0)\ge0$. Then $r$ is integral.
The normalized equations reduce to
\[
 G_1^*=\bar r_0,\qquad G_2^*=\cdots=G_6^*=0,\qquad
 b_0=B-\alpha c_0,\quad r_0=r-\alpha c_0^2/2,
\]
where, using residue parameters on the right,
\[
 G_j^*(X,V)=V^{3j}F_j(A,b_0+c_0A,X)
                   -\mathbf1_{j=1}c_0^2 A/2,\qquad A=1/V-X .
\]
These are polynomials also at $V=0$. In fact
$U=c_0+(b_0-c_0X)V$ by \eqref{eq:weighted-means}. For $j\ge2$
the expressions are $G_j$ evaluated at this $U$.
In order one use $(BU+c_0W)/2=U^2/(2V)+c_0^2/(2T)$,
as an identity of rational functions. With
$N=2X^4+2X^2+6X$ and $H_0=X^7Q-N$ the identity for $F_5$
in Theorem~\ref{thm:zero-pole} gives
\[
 G_5^*=4X(1+X)(Q-H_0V^7).
\]
Thus $H_0\ne0$ and $V^7=Q/H_0$.

For each of the $343$ triples $(\bar b_0,\bar c_0,\bar r_0)$,
raise the five other equations to the seventh power, substitute
$V^7=Q/H_0$, clear powers of $H_0$ and take the gcd off
$X(1+X)H_0=0$. The degrees $0,1,2$ occur respectively
$238,63,42$ times. At every resulting root
$\partial_XG_5^*$ and $\partial_VG_3^*$ are nonzero. The only
points with $V=0$ have $\bar X=3$ and
$\bar c_0\in\{0,1,4\}$. The computations are reproduced in
\texttt{weighted\_poles.py}.

If $a\le0$ use $X,V$ as variables. Put $\Theta=hV-1=1/D$.
Then $W=(h c_0-B)\Theta$ and the second covariance entries
are $-\Theta,h\Theta$. Also $\Theta(Y+\gamma)=M V$, so
$\Theta_i\delta Y\in I=(\delta X,\delta V)$ for either embedding,
as $M$ is integral. Since $v(\Theta)\le s-2d$, the same argument
with the factors $\Theta$ in place of $B-\tau$ gives all
second-vertex differences in $\mathfrak m I$.
As $\partial_VG_5^*=0$ modulo seven, divided differences give
at most one lift per residue of $X$. This proves the assertion
for $a\le0$. In the special case $s=2d$, $d\le2$, we have
$p=0$ since $\nu=d$, and $c_0$ is integral since $T$ is.

\paragraph{The strict case $a>0$.}
It remains to treat $0\le p<a$. In particular $\bar T=0$ and
$\bar X$ is a simple root of $Q$. We give the estimates which
distinguish the second coordinate even though $M$ has a pole.
Put
\[
 e=\min(a-2p,s),\qquad \eta=\max(0,e).
\]
After translation, a second vertex with $r_2$ replacements
costs at least $dn-a(l-1)-p r_2$ in valuation.
For a vertex with an unreplaced leg this is at least
\[
 \begin{cases}
 d+a-2p+(n-1)(d-p),&l=0,\\
 d,&l\ge1 .
 \end{cases}
\]
For the second line, put $r_2\le n-2l+1$ and minimize the
linear expression in $1\le l\le(n+1)/2$. Equality at $d$
requires $n=1,l=1$. A fully replaced vertex can occur only
alone. At $j\ge2$ its cost is
\[
 \nu-3p+(j-2)(d-p)+l(s+p-d),\qquad 0\le l\le j+1.
\]
Both endpoints are positive and exceed $e$, since
$\nu-3p=(a-2p)+(d-p)>0$ and the other endpoint equals $js$.
Thus every second-colour contribution to orders $j\ge2$
has valuation greater than $\eta$, except possibly the linear
vertex $-Y w_2/(2\beta)$ in the rescaled second variable
when $p=0$ and $d=s$. Indeed $e\le d-p$ and $d\ge1$.
These bounds hold for the normalized coefficients as rational
functions of $X,Y,U$ after inverting $D$, using $W=B-hU$.
At order one the isolated constant $-mY/12$ and the fully
replaced linear term $YW/(2\beta)$ are kept separately.

First suppose $p=0$ and $d\le s$, so $e=a\le d$.
The second linear vertex can be included by using
$c_0+Y/(2\beta)$ instead of $c_0$ in the first-colour formulas.
All other corrections in orders $3,5$ have valuation greater
than $a$. At $V=0$, $X\equiv3$, the derivatives in $c_0$
of both $G_3^*,G_5^*$ vanish modulo seven, since
$P_2(3)=P_4(3)=0$. Compare two embeddings with this residue,
and let $J=(\delta X,\delta Y)$ be the difference ideal in
the common valuation ring with maximal ideal $\mathfrak m$.
The change in the two shift parameters between embeddings
has valuation contribution in $7^a J$ and is multiplied by
vanishing derivatives. The same unit Jacobian as before therefore
gives $\delta X,\delta V\in7^a\mathfrak m J$. But
$\delta T=\delta Y/M$ and $V=T/(hT-1)$, so
$\delta Y\in\mathfrak m J$. This gives uniqueness.

Finally let $p>0$ or $d>s$. Here $a-p>\eta$, $d>\eta$
and all the stated errors are strictly above $\eta$.
Compare embeddings with the same $\bar X$, writing
$L=v(\delta X)$, $J=v(\delta U)$, $R=v(\delta Y)$ and
$v(0)=+\infty$. Since $(1-hT)U=c_0-TB$,
\[
 J\ge\min(a-p+R,a+L).
\]
The fifth scalar coefficient is independent of $U$ modulo
seven. Its $X$ derivative at zero variance is a unit, and
$v(\delta V)\ge\min(a+R,2a+L)$.
The fifth equation gives
\[
 L\ \ge\ \min\{1+J,\ a+R,\ 2a+L,\
                 \eta+1+\min(L,J,R)\}.
\]
Here the coefficient bounds just proved are integral valuations
for rational coefficients, and apply to differences after
multiplication by the difference ideal. These two inequalities
give $L,J>\eta+R$ if $R$ is finite, and $L=J=+\infty$
otherwise. Indeed if $L\le\eta+R$ is finite, then $J>L$ and
all four terms in the minimum exceed $L$.

If $R$ is finite, use the first coefficient. We have
\[
 r=\tfrac12(BU+c_0W)+G_1(X,V,U)
       +\frac{YW}{2\beta}-\frac{mY}{12}
       +\text{terms of valuation greater than }\eta .
\]
Taking differences, $v(\delta W)>\eta+R$ and
$\delta U=-W_1\delta T-T_2\delta W$ with the embeddings
numbered $1,2$. Since $W_i-B$ and $c_0=U+TW$ are integral,
the difference equation gives
\[
 0=\left(-\frac{B^2}{2M}+\frac{B}{2\beta}-\frac m{12}\right)
       \delta Y+\text{terms of valuation greater than }e+R .
\]
For $p>0$ the three coefficient valuations are
$a-2p,d-p,s$, in arithmetic progression. The minimum is $e$.
In a tie the coefficient is
$-m\mathsf B_2(B/(m\beta))/2$, of valuation $s$ because
$\mathsf B_2$ has no root modulo seven. If $p=0$ and $d>s$,
the last term is alone lowest, again of valuation $e$.
This contradiction proves uniqueness per residue of $X$ and
finishes the proof.
\end{proof}
\subsection{Shift poles for large symmetrizer valuation}
\label{sec:large-s-shift}

Let $d=-v_7(\beta)>0$, $s=v_7(m)\ge3d$ and let $\alpha,\gamma$
be integral at seven. We assume the signed Nahm equations with any
clearing exponent, $D_A\ne0$, $\lambda_1=r\in\mathbb Q$,
$\lambda_2=\cdots=\lambda_6=0$, $[K:\mathbb Q]\le24$ and all
four letters units at the places above seven. The vector shifts
are arbitrary rationals. Retain $t,h,g,k,b,p,q$ of
Section~\ref{sec:singular-shift}, so $t^3=m$, $k=g/t$, $b=t\beta$
and $v(b)=s/3-d\ge0$. Put $\rho=v(g)$ and $w=-v_7(C)$.
Only the hypotheses at the individual embeddings are needed
in the next lemma.

\begin{lemma}\label{lem:large-s-small-g}
At an embedding with $\rho<s/3$, $h$ is a unit, $B$ is integral
at seven and $w\le\max(d,\rho)$. The first table of
Lemma~\ref{lem:zero-tables} applies at
$(\bar\alpha,\bar B,\bar X)$ with first coefficient $\bar r$.
Among embeddings with $\rho\le d$ and $\rho<s/3$ there are at
most two. More precisely, in this range $\rho$ is a fixed integer,
$g/7^\rho$ has a fixed rational nonzero residue,
$v(X-X_0)>s-2d-\rho$ for the indicated lift $X_0$, and there
is at most one embedding per $\bar X$.
\end{lemma}
\begin{proof}
Here $1/k$ has positive valuation. If $h$ is a nonunit, put
$\delta=h-b^2/k$. The rescaled covariance
$\delta M^{-1}$ of Lemma~\ref{lem:singular-shift-edges}
reduces to $\operatorname{diag}(1,0)$. Its first argument thus
excludes the embedding, even when $b$ is a unit. Hence $h$ is a
unit.

We first show $2\rho\in\mathbb Z$. Assume $\rho>0$.
At a unit the logarithm vanishing on roots of unity has valuation
at least $-17/24$, since the principal part differs from one
by valuation at least $1/24$ and
$i/24-v_7(i)\ge-17/24$ for $i\ge1$. Consequently
$v(\log y)\ge d-17/24$ by the first Nahm equation. The point
$Y=-\gamma$ gives $y_0=\gamma/(\gamma-1)$, a rational unit.
If $0<\rho<1/6$, the seventh term of $\log(y/y_0)$ alone has
least valuation $7\rho-1<1/6$, impossible since
$v(\log y_0)\ge1$. Thus $\rho\ge1/6$, and
$v(\log(y/y_0))\ge\rho$. As $v(\log y_0)$ is integral or
infinite and $v(\log y)>d-1$, it follows that
$v(\log y)\ge\min(\rho,d)$.

In turn $v(\log x)\ge\min(0,\rho-d)$. Indeed if the displacement
of $X$ from its Teichm\"uller lift has valuation $\nu<1/6$,
then both $\log x$ and
$\log(1-x)-\alpha\log x$ have valuation $7\nu-1$. The
seventh coefficient times seven in the latter logarithm reduces
to the seventh power of $-h/p$, a unit, and all other terms
have greater valuation, including the constant of valuation
at least one. For $\nu\ge1/6$ the desired bound is immediate.
The right side of
$\log(1-y)-\gamma\log y=m\beta\log x$ now has valuation at
least $s-d+\min(0,\rho-d)>2\rho$. The left side has a rational
constant at $Y=-\gamma$ and its nonconstant part has valuation
$2\rho$. Indeed the nonconstant part is the logarithm of
\[
 (1+g/(1-\gamma))^{\gamma-1}(1-g/\gamma)^{-\gamma}.
\]
This series before taking the logarithm has integral coefficients,
constant one, zero linear term and unit quadratic coefficient.
Thus its logarithm has valuation $2\rho>1/6$.
The rational constant must have this same valuation, proving
the claim.

We use the parameters
\[
 \begin{gathered} e=m/g^3,\quad l=g\beta,\quad V=gC,\\
 S=s-3\rho,\quad D=d-\rho,\quad W=w-\rho,\quad
 U=S-2D=s-2d-\rho>0 .\end{gathered}
\]
First suppose $D\ge0$. In $(w_1,t^2 w_2)$ the covariance reduces
to $\operatorname{diag}(1/h,0)$. Let $u_1,u_2$ be the two
contracted leaves, so $B=hu_1+bu_2$ and $tC=bu_1+ku_2$.
If one has a pole, both have the same pole order $a>0$ by the
order-two cubic. Then $a=w+\rho-2s/3$ by the second equation.
If $s>3d$ we have $a=-v_7(B)$, and if $s=3d$ then
$2a\in\mathbb Z$ by the preceding claim. Thus $a\ge1/2$.
The leading forms of orders three through five come only from
the first scalar as in Proposition~\ref{prop:zero-shift-bound}.
For $a=1/2$ the degree-four terms in order five require one
detail. After translation no nonconstant dependence on the
means can occur in the reduction of $7\lambda_5$. Indeed a loss
of one at seven in a pairing can only come from two degree-seven
vertices or the constant Bernoulli term of index six, as in the
proof of Lemma~\ref{lem:zero-critical}. Two degree-seven
vertices exhaust order ten before any mean replacement.
Thus every term of degree four is integral. The scalar leading
forms have no common root. This proves integrality of both
means and of $B$. Furthermore $v(u_2)>0$. Otherwise the sole
extra contribution to the reduced coefficients in orders two
through six is the second translated cubic $-qu_2^3/6$ at order
two. The effective first scalar shift on reduction is
$\bar h\bar u_1$, which need not be assumed rational. Its
rationality follows from orders five and six. For each
$A\in\mathbb F_7$ the reductions have the form
\[
 F_5(A,b,Z)=P_A(Z),\qquad F_6(A,b,Z)=(b^7-b)Q_A(Z),
\]
where $P_A,Q_A$ are coprime off $Z(1+Z)(A+Z)=0$.
This follows by taking coefficients in $b$ and univariate
gcds in \path{anc/extension/zero/verify_singular_shift.py}.
Thus $\bar h\bar u_1\in\mathbb F_7$. The scalar gcd of
orders three through six now divides the second numerator
by Proposition~\ref{prop:zero-shift-bound}, a contradiction. Consequently $W<2S/3$.

For the estimates in this range use the variables $(w_1,g^2w_2)$
as in Lemma~\ref{lem:singular-shift-small}, with $l$ now
possibly of negative valuation. Put
\[
 a'=\alpha-el^2,\quad \widetilde B=B-elV,\quad
 b'=\widetilde B-el(\gamma-1)Y/2 .
\]
Here $v(elV)=S-D-W>0$, since $S\ge3D$ and $W<2S/3$.
For shifts $(\widetilde B,0)$, the difference between the
normalized logarithms and $f_j(a',b',X)$ has valuation at
least $2U+D$ for $j\ge2$. To see this, use the independent
Gaussian expansion of Theorem~\ref{thm:zero-pole}, with
$A^2=e$ and $L=Al$. The second vertices are
$A^n U_n^{[g]}(0,Y;Z-LW_1)$ where $W_1$ has variance
$(a'+X)^{-1}$. After the shift correction every remaining
term has even total degree at least four in $A,L$ and contains
an $A$. The pure $A^2$ term occurs only at $j=1$.
Since $v(A)=U/2+D$, $v(L)=U/2$, this gives the stated estimate.

Compare now $(B,V)$ and $(\widetilde B,0)$. Their first
contracted leaves agree, and the second are $V-lu_1$ and
$-lu_1$. In the notation of Proposition~\ref{prop:zero-shift-bound}
a mixed difference term has $q_2\ge1$ and has valuation at least
\[
 PS-e_{12}D-q_2\max(W,D)
 \ \ge\ PU+N_2 D-q_2\max(W-D,0).
\]
Indeed each cross covariance costs $D$ and
$e_{12}\le 2P-N_2-q_2$ by summing the second vertex degrees
$k_0=n-2i+2\ge3-2i$. As before $P\ge\max(q_2,2)$.
Pure second terms in order $j$ have valuation at least
$jS-(j+1)\max(W,D)$.

If $w>d$, put $a=w-d=W-D\ge1$ and
$n_0=2S-3W=2U+D-3a>0$. Then $U-a=S-D-W>0$, so $U>1$.
The mixed bound is at least $n_0+\min(a,U)$, using $q_2=1,2$
or $q_2\ge3$ separately. The pure second bound for $j\ge3$
is at least $n_0+S-W$, with $S-W$ a positive integer.
The order-two pure second difference has exactly valuation $n_0$
from the fully translated cubic since $v(V)=-W<-D$.
Thus
\[
 v(f_2(a',b',X))=n_0,\qquad
 v(f_j(a',b',X))\ge n_0+1\quad (3\le j\le6).
\]
Here $v(a'-\alpha)=U>1$ and $v(b'-B)=U-a$ is a positive
half-integer or integer. If the latter is at least one, the
extra two quadratic factors are excluded as in
Theorem~\ref{thm:zero-integral-shifts}. If it is $1/2$,
then on these two factors $f_6(a_0,b_0,X)$ is identically
zero modulo seven as a function of $X$, and $\partial_b f_6$
reduces respectively to $5,2$. This is checked in
\path{anc/extension/zero/verify_singular_shift.py}.
Taylor expansion at fixed $X$ gives valuation $1/2$ for $f_6$,
again impossible. At every ordinary row the invertible
Jacobian of $(f_3,f_5,f_6)$ gives the same contradiction with
$f_2$ as in Theorem~\ref{thm:zero-integral-shifts}.

Hence $w\le d$. All errors relative to $f_j(a',b',X)$ in
orders $j\ge2$ have valuation at least $2U+D>U$ by the
bounds just proved. The first coefficient reduces to the first
scalar as well. Indeed $v(eV^2)\ge U$, the first shift changes
by positive valuation, and after translation every second
vertex in the first coefficient has positive valuation.
Equivalently one may absorb $V$ into $U_1^{[g]}$ as the linear
coefficient $-V$ in the expansion with $A,L$ above, since
$v(AV)\ge U/2$. The first table now applies. Its Jacobian gives
\[
 v(X-X_0)>U,\qquad v(\alpha-a_0-el^2)>U.
\]
The row is fixed by $\bar B,\bar r$. Thus $U=v_7(\alpha-a_0)$
fixes the integer $\rho$ and the residue of $g/7^\rho$
via $el^2=m\beta^2/g$.

For completeness the uniqueness argument of
Theorem~\ref{thm:zero-pole} applies also to these shifts.
As functions of $X$ and $g/7^\rho$, the error terms in
$f_3,f_5,f_6$ have coefficients of valuation greater than $U$
after inverting $g/7^\rho$ and $a'+X$. Indeed $Y=g-\gamma$,
and the preceding estimates use only the powers of $e,l,V$
and these unit denominators. In the independent expansion only
even degrees of $A,L$ occur, giving Laurent monomials in
$g/7^\rho$. Thus for two embeddings above one $\bar X$, with
$J=(\delta X,\delta(g/7^\rho))$, the invertible Jacobian gives
$\delta X,\delta a'\in7^U\mathfrak m J$, where $\mathfrak m$
is the maximal ideal. Since $a'=\alpha-m\beta^2/g$, this implies
$J=0$.

Finally if $D<0$, then $l$ has positive valuation.
The proof of Lemma~\ref{lem:singular-shift-small} from the
definition of $e$ onward applies directly. It uses integrality
of $l$, $2\rho\in\mathbb Z$ and $S>0$. In the argument for
$W>0$, the estimates on the two scalar parameters now read
$v(a'-\alpha)=S+2(\rho-d)>1$ and
$v(b'-B)\ge S-W+\rho-d>1$ since $\rho-d\ge1/2$ and $S-W$
is a positive integer. This proves $w\le\rho$ and the stated
scalar support.
\end{proof}

\begin{theorem}\label{thm:large-s-shift}
Under the hypotheses of this subsection, if $s>3d$ then
$[K:\mathbb Q]\le3$ for arbitrary $B,C$.
\end{theorem}
\begin{proof}
First consider $h$ a unit and $\rho\ge s/3$. This case is
excluded by the proof of Lemma~\ref{lem:singular-shift-edges},
which uses $v(b)>0$ and no condition on $v(\beta)$ separately.

Suppose there is an embedding with $\rho<s/3$.
By Lemma~\ref{lem:large-s-small-g}, $B$ is integral and
$v(tC)>0$. An embedding with $\rho\ge s/3$ and $h$ nonunit
is then excluded by Lemma~\ref{lem:zero-corner}, whose proof
allows $tC$ integral as noted in the proof of
Theorem~\ref{thm:singular-shift}. If $\rho\le d$ everywhere,
the preceding lemma gives degree at most two. At any embedding
with $d<\rho<s/3$, we have $w\le\rho$ and in fact $w=\rho$.
Otherwise in Lemma~\ref{lem:zero-expansion} the effective
shift $V=gC$ vanishes on reduction and $v(g\beta)>0$.
The argument of Lemma~\ref{lem:zero-det} with the ideal
$(e^2g\beta,e^3)$ applies unchanged, contradicting the
nonzero second cubic logarithm. Indeed $C$ in the second
vertices appears only through $gC$, and when this is integral
the same expansion is integral in $gC$ with the same remainder
factor. Thus $w=\rho>d$ at all embeddings, since any $\rho\le d$
would imply $w\le d$.

Here $\rho$ is an integer and the first table gives at most
two residues of $X$. Each $X$ differs from the indicated lift
$X_0$ by valuation at least one, using its invertible Jacobian
and the expansion with $v(e),v(g\beta)\ge1$. We claim at
most two embeddings per residue. Use
\[
 G=\beta g,\qquad \eta=m\beta^3,\qquad v(\eta)=s-3d>3(\rho-d).
\]
On $v(X-X_0),v(G)\ge1$ the first logarithmic equation solves
uniquely for $X$ as a restricted series in $G/7$ about $X_0$.
Indeed divide that equation by seven after putting
$X=X_0+7Z$, $G=7V$. The constant term is integral by existence
of a solution, and the reduction is affine with unit coefficient
of $Z$ since $h$ is a unit. The terms of degree $i\ge2$ before
division have valuation at least $i-v_7(i)>1$. Successive
substitution after dividing by the linear coefficient gives
a convergent contraction in the ring of integral restricted
series. In the second logarithmic equation multiplied by
$\beta^2$, the mixed term is $-\eta\log x$ and the quadratic
term in $G$ is $-G^2/(2\gamma(\gamma-1))$. Higher $G$ powers
have coefficients of valuation at least
$(i-2)d-v_7(i)$ in degree $i\ge3$. Thus after substitution and
division by $49$ the reduction is a quadratic with unit leading
coefficient. The constant is again integral by existence.
Strassmann gives the claimed bound.

If $\bar\alpha\in\{0,1\}$ only one first residue occurs.
Otherwise both $\bar\alpha,\bar\gamma$ avoid $0,1$ and
$m\beta^2$ has positive valuation. The norm argument of
Theorem~\ref{thm:singular-shift} excludes degree four since
$\bar Y=-\bar\gamma$ at every embedding.

It remains to suppose all embeddings have $\rho\ge s/3$ and
$v(h)>0$. Write $a=v(b)=s/3-d\ge1/3$ and $\mu=v(h)$.
We prove $\mu\ge1/3$. Otherwise $v(k)=\mu$ is necessary.
In fact if the two valuations differ, the smaller one is
strictly below $a$. Taking the Schur complement of the
diagonal entry with smaller valuation gives a nonzero
$\delta$ of positive valuation and $\delta M^{-1}$ reducing
to one active diagonal entry. The translated cubic argument
of Lemma~\ref{lem:singular-shift-edges} gives a contradiction.

Thus $\rho=s/3+\mu$ if $\mu<1/3$. In the first logarithmic
equation expanded at $X=-\alpha$, $Y=-\gamma$, the constant
is rational over $\mathbb Q_7$, and the nonconstant $Y$ part
has valuation $\rho-d=a+\mu$. The nonconstant $X$ part is
the logarithm of
\[
 (1+h/(1-\alpha))^{\alpha-1}(1-h/\alpha)^{-\alpha}.
\]
The series inside has constant one, no linear term and unit
quadratic coefficient. If $\mu>1/12$, the logarithm therefore
has valuation $2\mu<\min(1,a+\mu)$, impossible. If $\mu<1/12$,
its seventh term has uniquely least valuation $14\mu-1$
strictly between $-1$ and $1/6$, since $\mu\ge1/24$. Since $a+\mu>1/6$ and the constant has integral
valuation or is zero, this forces $\mu=1/14$. In that exceptional
case, as also for $\mu=1/12$, use the second logarithmic
equation. Its two nonconstant contributions have valuations
\[
 2s/3+2\mu,\qquad s-d+7\mu-1 ,
\]
the latter because $v(\log x)=7\mu-1$.
For each of $\mu=1/14,1/12$ these are distinct nonintegers
since their difference up to sign is $a+5\mu-1\ne0$.
They cannot cancel against a rational constant. This proves
$\mu\ge1/3$.

Finally $v(G)\ge a\ge1/3$. The first logarithmic equation
expanded at $(-\alpha,-\gamma)$ has a constant $\Lambda$ in
$\mathbb Q_7$ and nonconstant terms beginning
\[
 -\frac{h^2}{2\alpha(\alpha-1)}
 -\frac{G}{\gamma(\gamma-1)} .
\]
The degree $i\ge3$ coefficients in $h$ have valuation
at least $-v_7(i)$, and those of degree $i\ge2$ in $G$ at least
$(i-1)d-v_7(i)$. Hence $v(\Lambda)\ge1$ and $v(G)\ge2/3$.
Take $\pi^3=7$ and put $h=\pi Z$, $G=\pi^2 V$.
After division by $\pi^2$ the first equation reduces to
a nonzero multiple of $Z^2$ plus a unit times $V$.
As above solve by contraction for $V$ as an integral restricted
series in $Z$, reducing to a unit times $Z^2$.
In the second equation multiplied by $\beta^2$ and divided
by $\pi^4$, the term in $G^2$ now gives a nonzero quartic
on reduction. The only other possible nonconstant term is
linear, from $-\eta\log x$, since $v(\eta)\ge1$.
Indeed its higher coefficients have valuation at least
$1+i/3-v_7(i)>4/3$ before division for $i\ge2$.
Existence gives integrality of the constant. Strassmann gives
at most four roots. Both diagonal residues avoid $0,1$,
so the same norm argument excludes degree four.
\end{proof}
\subsection{The valuation $v_7(m)=-3v_7(\beta)$}
\label{sec:critical-depth}

\begin{theorem}\label{thm:new-critical}
Under the hypotheses of Theorem~\ref{thm:zero-pole} suppose
$s=3d$, $d\ge1$, $[K:\mathbb Q]\le24$ and the four
letters are units at every place over seven. Then $[K:\mathbb Q]\le3$.
This includes $m=343$, $v_7(\beta)=-1$. Neither positivity of this
chart nor a global unit condition is required.
\end{theorem}

\begin{proof}
Use the notation of Lemma~\ref{lem:zero-critical}. We have
$v(M)=d$, $v(z)=0$, $1/\beta=Mz$, $m\beta=M^2z$.
Call an embedding \emph{critical} if $v(g)\ge d$.
There are at most two other embeddings by Theorem~\ref{thm:zero-pole}.
Suppose there is a critical embedding. Put
\[
 p=X(1+X),\quad h=\alpha+X,\quad T=(\gamma+Y)/M,\quad
 D=hT-1,\quad c=zY(1+Y),\quad q=ch^3-p .
\]
At a critical embedding $h,T,c$ are units and $D,q$ reduce to
zero. The residue of $X$ is rational by Lemma~\ref{lem:zero-critical}.

\emph{Reduction to a single analytic equation.}
Use the logarithm on local units which vanishes on roots of unity.
Set $\ell=\log x$, $W=\log(1-x)-\alpha\log x$. The two equations
give
\[
 \log y=MzW,\qquad \log(1-y)-\gamma\log y=M^2z\ell .
\]
The logarithm of each unit here has valuation at least $-17/24$.
Indeed the principal part differs from one by valuation at least
$1/24$, and the $i$th logarithm term has valuation at least
$i/24-v_7(i)$. Now $y$ is within valuation at least $d$ of the
rational unit $\gamma/(\gamma-1)$. Its logarithm has valuation
strictly greater than $d-1$ and agrees with that of this rational
unit modulo $7^d$, hence has valuation at least $d$.
Let $\xi\in\mathbb Z_7$ be the sixth root of unity congruent to
$y$. Since $v(y-\xi)\ge1$ already, we have $v(y-\xi)\ge d$.
In particular $W$ is integral. Put $Y_\xi=\xi/(1-\xi)$ and
$T_0=(\gamma+Y_\xi)/M$. Expanding the second equation at $\xi$,
the coefficient of $\log y$ is $-Y_\xi-\gamma$, of valuation
at least $d$. Thus $v(\log(1-\xi))\ge 2d-17/24>1$.
The test $(1-j^7)^6\equiv1\bmod49$ for $2\le j\le6$ leaves
only $j=3,5$. Consequently $\xi^2-\xi+1=0$, $1-\xi$ is also a
sixth root and $\bar\gamma\in\{3,5\}$.

We have $y=\xi\exp(MzW)$. The equation left in $X$ is
\[
 F=\ell+T_0W+\frac{c_0}{2}W^2+
 \sum_{i\ge3}\frac{M^{i-2}z^{i-1}P_{i-1}(Y_\xi)}{i!}W^i=0,
 \qquad c_0=zY_\xi(1+Y_\xi),
\]
where the $P_i$ are as in Lemma~\ref{lem:zero-tables}.
The series after the quadratic has coefficients in $7\mathbb Z_7$
tending to zero. Differentiation of $F-\ell$ in $W$ gives $T$.
Along the first equation
\begin{equation}\label{eq:crit-diff}
\begin{gathered}
 W'=-h/p,\quad T'=-ch/p,\quad F'=-D/p,\\\quad
 D'=D/h-q/(hp),\quad F''=q/(hp^2)+D(1+2X-p/h)/p^2 .
\end{gathered}
\end{equation}

Let $u\in\{1,\ldots,5\}$ represent $\bar X$. Take $X_*=u$
except that for $u=2,4$ take the lift satisfying $X_*^2+X_*+1=0$.
Write $t=X-X_*$ and $\tau=v(t)$. If $t=0$ in the latter two cases,
$x,1-x$ and $y=\xi$ are sixth roots, giving degree at most two.
For $\tau\le1/7$, the seventh terms of $\ell,W$ are uniquely
lowest, since $\tau\ge1/24$. Their coefficients multiplied by
seven reduce to $1/p,-h/p$ respectively. Therefore $\tau<1/7$
contradicts integrality of $W$. At $\tau=1/7$ we have
$\ell\equiv-W/h$ with $W$ a unit. Since
$1/h\equiv T\equiv T_0+c_0W$, this gives
$F\equiv-c_0 W^2/2\ne0$. Thus $\tau>1/7$ and $W$ has positive
valuation. In particular $T_0\equiv1/h$ fixes $u$ uniquely for
all critical embeddings.

Write $F=\sum n_i t^i$. Let $k$ be the multiplicity of $u$ in
$\bar c_0(\bar\alpha+X)^3-X(1+X)$. By \eqref{eq:crit-diff},
$n_1,\ldots,n_{k+1}$ vanish modulo seven and $n_{k+2}$ is a unit.
Indeed modulo seven the two differential identities for $F',D'$
give this successively through degree five since $D(0)\equiv0$
and $c\equiv c_0$ in these Taylor degrees.
The coefficient $n_7$ is integral because the terms
$\ell_7+T_0W_7$ cancel their denominators and $W(0)$ is divisible
by seven. Write $f_0=\overline{n_0/7}$,
$f_j=\bar n_j$ for $1\le j\le5$, and
$f_8=\overline{7n_8}=\bar c_0\overline{(h/p)^2}\ne0$.
Here and below expressions giving residues are evaluated at $u$.
The constant satisfies
\[
 f_0=\overline{\frac{u\log u-(1+u)\log(1+u)}{7(\alpha+u)}}.
\]
This follows by expanding $\ell+T_0W$ at $X=u$ and using
$n_1\equiv0$. Hence $f_0\ne0$ except for $u=2,4$, when $n_0=0$
exactly.

We specify the error estimates for the comparisons below.
In $\ell,W$ each term of positive degree $i$ has coefficient
valuation at least $-v_7(i)$. For $1/7<\tau\le1/6$ the terms
of $F$ of valuation at most $14\tau-2$ come solely from
$c_0 W_7^2t^{14}/2$ and, at the endpoint, $c_0 W_1 W_7t^8$.
Indeed the linear logarithms cancel through degree two modulo
seven after inclusion of the quadratic term, and the higher
powers of $W$ have valuation greater than one. Hence $\tau<1/6$
is impossible. At $\tau=1/6$ the two terms tie, so
$\overline{t^6/7}=-2$. The identity $D=-p F'$ now gives
$v(D)=1/6$ by differentiating the eighth term, since the
fourteenth derivative term gains a factor seven.

For $1/6<\tau\le1/3$, retain degrees zero through five and
degree eight in $F$. All other terms have valuation strictly
greater than $\min(5\tau,8\tau-1)$. To see this, the terms in
$W^i$ for $i\ge3$ have valuation at least $1+3\tau$. In the
linear and quadratic terms use the logarithm bounds above, the
integrality at degree seven and $14\tau-2>8\tau-1$.
The same estimates on a closed disc are Gauss valuation estimates,
so differentiation once or twice costs at most $\tau$ or $2\tau$.

\emph{First two raw coefficients.}
Use $S_j=D^{3j}T_j$ for $j=1,2$, where $T_j$ are the raw
Gaussian coefficients in the coordinates of
Lemma~\ref{lem:zero-critical}. Thus $S_1=rD^3$ and
$S_2=S_1^2/2$. In expansions in $D$ put $T=(1+D)/h$ and
$Y=MT-\gamma$, and denote by $q_0$ the value of $q$ at $D=0$.
Then
\begin{align*}
 [D^0]S_1&=5q_0^2/(24h^3),\\
 [D^1]S_1&\equiv p(3p/h-1-2X)/(8h^2)
                 \pmod{(7,q_0)},\\
 [D^i]S_2&\in 7q_0^{4-2i}\mathbb Z_7[[t]]\quad(0\le i\le2).
\end{align*}
For the first two identities use the independent standard
Gaussians of Lemma~\ref{lem:zero-critical}. The linear coefficient
modulo $(7,q_0)$ comes from a pair of mixed cubics and a pure
quartic, giving $3p^2/(8h^3)-p(1+2X)/(8h^2)$.
For $S_2$ the terms with $i\le2$ require at least eight legs of
the Gaussian with variance proportional to $1/D$. Its moment
supplies a seven. At least $4-2i$ pure cubics on that line are
required, since the maximum number of legs for four cubics is
twelve and replacing two cubics by a quartic loses two.
Expanding the cubic coefficient in $D$ preserves these bounds,
and no vertex or exponential denominator through order four
contains seven. For $k=3$ we also use
\[
 [D^2]S_2/7\equiv0\pmod{(7,t^2)},\qquad
 [D^3]S_2\equiv1\pmod{(7,t)} .
\]
These two small checks use the raw pairing formula in
Lemma~\ref{lem:zero-critical} with just the pure cubic on the
second side. Indeed the other vertices there have a factor
$M$, in addition to the moment factor seven for $[D^2]S_2$.
For $[D^2]S_2/7$ one reduces the coefficient after division, so
the integer lifts $u,\bar\alpha,\bar c_0,\bar B$ suffice.
All tables and these checks are reproduced in
\path{anc/extension/zero/critical_depth.py}.

We can now exclude $\tau=1/6$. For $k=1$ the coefficient of $D$
in $S_1$ is a unit, and $v(q_0)\ge\tau$. Hence
$v(S_1)=\tau$ and $v(S_2)\ge3\tau$, a contradiction.
For $k=2$, $u=1,5$ as tabulated below, contradicting the implication
$v(D)\le1/3\Rightarrow u=2,4$ in the proof of
Lemma~\ref{lem:zero-critical}. For $k=3$ we get
$v(S_1)\ge2\tau$ and $v(S_2)=3\tau$, again impossible.

\emph{Simple roots.}
Put $b=3\bar c_0 h^2-1-2u\ne0$. Then $f_3=b/(6hp^2)$.
Below $\tau=1/3$ the only possible tie is at $\tau=1/5$,
between $n_3t^3$ and $n_8t^8$. At this tie
$\overline{D/t^2}=5pf_3$ by differentiation. Hence
\[
 \overline{S_1/t^2}=
 \frac{5b^2}{24h^3}+\frac{pb}{8h^2}\,5pf_3\ne0 .
\]
This gives $v(r)=-4/5$, impossible. On the closed disc of depth
$1/3$ all terms above degree three have valuation strictly greater
than one. The cubic term has valuation one, so Strassmann's
theorem gives at most three critical embeddings.

\emph{Double roots.}
The two rows are
\[
\begin{array}{ccc|ccc|cc}
 \bar\alpha&\bar c_0&u&f_0&f_4&f_8&
 \multicolumn{2}{c}{\overline{S_1/t^4}\ \text{at }w=3,5}\\ \hline
 0&5&5&5&2&5&4&1\\
 1&2&1&2&5&2&3&6
\end{array}
\]
The terms of degrees zero, four and eight force $\tau=1/4$.
Indeed below this depth the eighth term alone is lowest and
above it the constant is. Then $w=\overline{t^4/7}$ satisfies
$f_0+f_4 w+f_8 w^2=0$, whose roots in both rows are $3,5$.
We have $\delta=\overline{D/t^3}=-p(4f_4+8f_8w)\ne0$.
Writing $b=3\bar c_0h-1$, the last two entries are
$5b^2/(24h^3)+2pb\delta/(8h^2)$. Thus $v(r)=-5/4$,
a contradiction.

\emph{Triple roots.}
The possibilities are
\[
\begin{array}{ccc|ccc}
 \bar\alpha&\bar c_0&u&f_5&f_8&\eta\\ \hline
 3&1&2&4&4&1\\
 5&6&4&4&3&6
\end{array}
\qquad \eta=3p\bar c_0/(8h^2).
\]
Here $n_0=0$. For $1/6<\tau<2/7$ the eighth term alone is
lowest. For $2/7<\tau<1/3$ only the first could tie the eighth,
requiring the nonintegral valuation $7\tau-1$ for $n_1$.

At $\tau=2/7$ or $1/3$ put $a=\overline{n_2/t^3}$.
Since $p\equiv-1$, applying \eqref{eq:crit-diff} to
$F'-F/t$ and $F''$ gives
\[
 \delta=\overline{D/t^4}=a+4f_5,\qquad
 \overline{q_0/t^3}=h(2a+20f_5).
\]
The term of degree eight gains a factor seven in both
calculations, and $q-q_0$ is divisible by $MD$.
The coefficient of $D$ in $S_1$ is $\eta t^2$ modulo $(7,t^3)$.
The raw coefficient estimates now yield
\[
 R=\overline{S_1/t^6}=\frac{5(2a+80)^2}{24h}+\eta\delta,
 \qquad \overline{S_2/t^{12}}=\delta^3 .
\]
In particular the term in $D^2$ of $S_2$ has valuation at least
$1+10\tau>12\tau$. In either row $\delta^3-R^2/2=0$ reads
\[
 3a^4+6a^3+2a^2+a+6=0.
\]
This rules out $\tau=2/7$, where $a=0$. For $\tau=1/3$ we
have $v(n_1)\ge2$ and
$a+4+f_8\overline{t^3/7}=0$. Thus $a$ satisfies
$a(a+4)+f_8\overline{n_2/7}=0$. The gcd of the displayed quartic
with $a^{49}-a$ is $a-2$, so $a=2$. In particular $v(n_2)=1$.
On rescaling $t$ by a cube root of seven, the reduction of
$F/t^5$ on the unit circle is
$\overline{n_2/7}/w+4+f_8w$, $w=t^3/7$ in the residue field.
The root with $a=2$ is simple since $-a+f_8w=-1$.
Hence at most three critical embeddings have this depth.

On the open disc $\tau>1/3$ the fifth term strictly dominates
every term of higher degree. Indeed at depth $1/3$ the terms of
higher degree have valuation at least $5/3$. Thus there are at
most four nonzero roots in the open disc, by Strassmann applied
on smaller closed discs and $F(0)=0$. If a root of depth $1/3$
exists, the linear term of $F/t$ strictly dominates all higher
terms on every smaller disc, since $v(n_2)=1$. In that case at
most one root has depth greater than $1/3$. This proves a bound
of four critical embeddings in all triple cases. Throughout the
count each $X$ fixes $y$ by the exponential formula.

\emph{Combining the embeddings.}
Let $i$ and $j$ count the critical and other embeddings,
respectively. At the latter the proof of
Theorem~\ref{thm:zero-pole} with $s=3d$, $v(g)<d$, gives the
first table of Lemma~\ref{lem:zero-tables}, with
$a=\bar\alpha$ since $v(M/g)>0$. It also gives at most one
embedding per root, and $X$ within valuation at least one of
its indicated unramified lift. Indeed the estimate
$v(X-X_0)>v(M/g)$ there has $v(M/g)$ a positive integer.
Thus $\log x,\log(1-x)$ have valuation at least one. The two
equations imply that $\log y,\log(1-y)$ have valuation at least
$d+1$. In order to identify their residues, observe that the
proof there also gives $v(g)=k$ integral and $g/7^k$ with
rational nonzero residue. The embeddings above each $\bar X$
are unique, so their local fields are unramified of degree at most
two by Galois invariance under inertia. Thus $y$ has rational
residue and is within valuation at least $d+1$ of its sixth root
of unity. The same test modulo $49$ as before forces this sixth
root to be $1-\xi$, since $\xi$ would imply $v(g)\ge d$.

At least one of $y,1-y,Y$ is a global unit. Indeed at a finite
place the possible sign pairs for $(v(x),v(y))$ other than
$(0,0)$ and $(+,+)$, and their necessary equalities from
\eqref{n56:val}, are
\[
\begin{array}{c|ccccc}
 & (+,0)&(-,0)&(+,-)&(-,+)&(-,-)\\ \hline
 &\alpha=0&\alpha=1&\Delta=\alpha&\Delta=\gamma&
       (\alpha-1)(\gamma-1)=M
\end{array}
\]
where $\Delta=\det A$. The pairs $(0,+),(0,-)$ are excluded by
$\gamma\ne0,1$. If $\Delta=0$, then $\alpha=M/\gamma$ has
valuation $d$ at seven, so none of the five equalities holds.
Only $(0,0)$ and $(+,+)$ remain, giving the global unit $1-y$.
If $\Delta\ne0$, the pair $(+,+)$ is excluded. At most one
displayed equality holds since $M\ne0$, $v_7(M)>0$ and
$\gamma,\gamma-1$ are units at seven. In the first two columns
$y$ is a global unit, in the fourth $1-y$ is, and in the
third and fifth $Y$ is. In all cases the norm of this unit gives $i-j\equiv0\bmod3$: the two residues
are mutual inverses of order six or three. For a triple root
$j=0$ by the first table, since $\bar\alpha=3,5$.
Thus $i\le4$ gives $i\le3$ there.

For simple roots $i\le3$ and $j\le2$. To have $i+j>3$ requires
$i=j=2$. Then $\bar\alpha=2,4,6$ by the quadratic rows,
so none of the five equalities can hold. Both $x$ and $1-x$ are
global units. In each quadratic row the two other embeddings
contribute signs to both norms, as follows by evaluating the
listed monic polynomial at $0,-1$. Thus the critical residues
$\bar x^2$ and $(1-\bar x)^2$ are both signs. Since $-1$ is a
nonsquare in $\mathbb F_7$, this forces both $\bar x$ and
$1-\bar x$ to be signs, which is impossible. This completes
the proof.
\end{proof}
\begin{corollary}\label{cor:critical-linear}
Theorem~\ref{thm:new-critical} remains valid when the assumption
that $C$ is integral at seven is weakened to integrality of
$C/\beta$. In particular its degree bound holds for arbitrary
vector shifts if some embedding has $v(\gamma+Y)<d$.
\end{corollary}
\begin{proof}
Write $U=C/\beta$. At embeddings with $v(\gamma+Y)<d$,
Lemma~\ref{lem:large-s-small-g} gives exactly the properties used
in the last part of Theorem~\ref{thm:new-critical}, and the
integrality of both $B$ and $U$.

At a critical embedding repeat Lemma~\ref{lem:zero-critical} in
its fluctuation coordinates $(W,V)$. The only change after
reduction is that the second cubic $cV^3/6$ is accompanied by
the order-one term $-UV$. For a unit $D$ the displayed identity
for $L_5$ is unchanged, and the same univariate gcd is one in
all $2058$ cases $(\bar\alpha,\bar B,\bar c,\bar U)$ with
$\bar c\ne0$. In the pairing formula replace the second exponential
by the series with summands
\[
 \frac{(cV^3/6)^i(-UV)^j}{i!j!}
 \quad\text{at order }i+j .
\]
The exact computation is in
\path{anc/extension/zero/critical_linear.py}.
For a nonunit $D$ the linear term acquires a factor $\sqrt D$
under the rescaling in Lemma~\ref{lem:zero-critical}. It therefore
does not change the rank-one cubic reduction, the integrality of
$E$, the quartic argument or the test with $7T_5^*$.
In the latter test it counts as an ordinary order-one linear
vertex, with no new denominator and a positive power of $\sqrt D$.
Thus the critical residues are still rational and satisfy the
same cubic.

All logarithmic equations of Theorem~\ref{thm:new-critical} are
independent of the shifts. The additional linear term contributes
to $[D^1]S_1$ only paired with a pure cubic on the singular line,
hence by a multiple of $q_0$ there. The leg counts giving
$[D^i]S_2\in7q_0^{4-2i}\mathbb Z_7[[t]]$ for $i\le2$ still
hold. The two additional congruences for $[D^2]S_2/7$ and
$[D^3]S_2$ at triple roots hold for every $\bar B,\bar U$ by
the same summation above, checked in all $98$ cases by
\path{anc/extension/zero/critical_depth2.py}. Hence the depth,
count and norm arguments apply without further changes.
\end{proof}
\subsection{Arbitrary vector shifts at the critical valuation}
\label{sec:critical-poles}

\begin{theorem}\label{thm:critical-poles}
The degree bound of Theorem~\ref{thm:new-critical} holds for
arbitrary rational vector shifts.
\end{theorem}
\begin{proof}
Use Corollary~\ref{cor:critical-linear} unless
$k=-\min(v_7(B),v_7(C/\beta))>0$. Write
$(u,v_0)=7^k(B,C/\beta)$. By Lemma~\ref{lem:large-s-small-g}
every embedding above seven is now critical. We retain the
notation of Theorem~\ref{thm:new-critical}, in particular
\[
 h=\alpha+X,\quad p=X(1+X),\quad T=(\gamma+Y)/M,\quad
 D=hT-1,\quad c=zY(1+Y),\quad q=ch^3-p .
\]
In the fluctuations of Lemma~\ref{lem:zero-critical} the
Hessian is $H=\left(\begin{smallmatrix}h&1\\1&T\end{smallmatrix}\right)$
and the linear shifts are $7^{-k}(u,v_0)$.

\paragraph{The determinant cannot be a unit.}
Suppose it is a unit and reduce modulo the maximal ideal.
For each $2\le j\le5$ the part of $\lambda_j$ of degree $j+1$
in the shifts must vanish at $(\bar u,\bar v_0)$.
Indeed the estimates of Proposition~\ref{prop:zero-shift-bound}
on denominators apply in these coordinates. In order five
the terms of shift degree at least five are integral, and the
others lose at most one valuation unit. Degree $j+1$ requires
a tree with maximal degree at each nonleaf vertex, by the leg
count in Lemma~7.3. The second colour contributes only its
cubic at this order, since each higher vertex carries a factor
$M$ before the scalar denominators, which are units for these
trees.

Here is a direct elimination for the four tree conditions. Work
in the residue field and put $b=(\bar u,\bar v_0)^{\mathsf T}$,
\[
 P(w)=\sum_{i=3}^6\frac{(-1)^{i+1}P_{i-2}(X)}{i!}w^i,
 \qquad \mathcal P(w_1,w_2)=P(w_1)+cw_2^3/6.
\]
Solve formally $H w=t b+\nabla\mathcal P(w)$ at $w=0$.
The coefficient of $t^j$ in $b^{\mathsf T} w$ is the tree
condition of order $j$ multiplied by $j+1$, up to the common
sign for its $j+1$ leaves. To see this, mark one leaf and
start the recursion at its edge. At a vertex of degree $i$ the
other $i-1$ legs carry the factor $1/(i-1)!$, as in the
gradient, and each edge contributes $H^{-1}$.
All these factors are defined modulo seven through $j=5$.
Thus $b^{\mathsf T}w$ is linear modulo $t^6$.

The vector $H^{-1}b$ is nonzero. The first tree condition says
that its coordinates $l_1,l_2$ satisfy $p l_1^3+c l_2^3=0$,
so both are nonzero. Rescale $b$ to have $l_1=1$, $l_2=\kappa$.
Taking the inner product of the formal equation with
$(1,\kappa)$ gives
$P'(w_1)+\kappa c w_2^2/2=0\bmod t^6$.
With $Z=w_2/\kappa=t+O(t^2)$, this says
$P'(w_1)=pZ^2/2$. The formal equation now gives
$w_1=Z+LZ^2\bmod Z^6$ for a scalar $L$, because both gradient
components are multiples of $Z^2$. Comparing the next coefficients
in $P'(Z+LZ^2)=pZ^2/2\bmod Z^6$ gives
$L=(1+2X)/6$ in degree three and $-p(1+p)/36=0$ in degree four.
At $p=-1$ the degree-five coefficient is $-p(1+2X)/180\ne0$,
a contradiction.

\paragraph{The common centre.}
We now have $\rho=v(D)>0$, with $h,T$ units.
The reduction to $F=0$ in Theorem~\ref{thm:new-critical}
uses only the logarithmic Nahm equations and (D24). It gives
$\bar\gamma\in\{3,5\}$, a common sixth root $\xi$ lifting
$\bar y$, the common constant $T_0$ and \eqref{eq:crit-diff}.
We compare the first coefficient using
\[
 S=h v_0-u,\quad W_1=S/D,\quad U_1=(u-W_1)/h,\quad
 \sigma=v(S).
\]
Write $r^{(0)}$ for $\lambda_1$ with both shifts zero. Translation
of the two Gaussians gives
\begin{align}
 2\cdot7^{2k}r
  ={}&\frac{u^2+S^2/D}{h}+2\cdot7^{2k}r^{(0)}\notag\\
 &+7^k\left(XU_1+(Y/\beta) W_1
                 -\frac{pT U_1+c h W_1}{D}\right).
 \label{eq:crit-first-pole}
\end{align}
The last line has valuation at least
\[
 k+\min(-\rho,\ \sigma+v(q)-2\rho),
\]
since $h^2(pT U_1+c h W_1)=p(1+D)u+(q-pD)W_1$.
Also $v(r^{(0)})\ge-3\rho$.

We show that $\bar X$ is rational without assuming $q\equiv0$.
Suppose otherwise and take an integral unramified lift $X_*$ of
$\bar X$. Write $t=X-X_*$ and $\tau=v(t)$. The logarithms
$\ell,W$ at $X_*$ have valuation at least one. As in
Theorem~\ref{thm:new-critical}, the seventh term of $W$ excludes
$\tau<1/7$ by integrality, since its coefficient times seven
reduces to $(-h/p)^7$, a unit. If $\tau>1/7$, then $W$ has
positive valuation, so $1/\bar h=\bar T_0$ is rational.
We must therefore treat $\tau=1/7$.

Put $Z=t^7/7$. Up to errors of valuation greater than $2/7$,
write
\[
 W=A_7Z+A_1t+A_2t^2,\qquad
 \ell=B_7Z+B_1t+B_2t^2,
\]
where the coefficients are the Taylor coefficients at $X_*$
with the seventh ones multiplied by seven. This follows from
the bound $i/7-v_7(i)$ in degree $i$. Regard $Z$ temporarily
as independent of $t$. To this precision use
$F=\ell+T_0W+c_0W^2/2$ and $D=h(T_0+c_0W)-1$.
Modulo seven at $t=0$, the polynomial
\[
 F(0,Z)=(B_7+T_0A_7)Z+c_0A_7^2Z^2/2
\]
has the nonzero root $\bar Z$, necessarily simple. Choose an
unramified lift $Z_0$ of that root. At $(0,Z_0)$ modulo seven,
$D=0$ and the identities \eqref{eq:crit-diff} for the first
two derivatives of $F$ and $D$ hold at fixed $Z$.
Indeed the first two derivatives of the logarithms are unchanged
by the constant terms $A_7Z,B_7Z$, and $c$ reduces to $c_0$.
Hence $F_t=0$ and $F_{tt}=q/(hp^2)$ there.
By the unit difference quotient in $Z$, $F(t,Z)=0$ to the
specified precision forces $v(Z-Z_0)>1/7$, and even
$v(Z-Z_0)>2/7$ if $\bar q=0$.
Since $D_t=-q/(hp)$ at the residue point, we obtain
$\rho=1/7$ if $\bar q\ne0$. If $\bar q=0$, then
$D_{tt}=-(3c_0h^2-1-2X)/(hp)\ne0$ there, since an irrational
root of the cubic over $\mathbb F_7$ is simple. Thus $\rho=2/7$.
In both cases $\sigma=0$ by irrationality of $\bar h$, so
$S^2/(hD)$ in \eqref{eq:crit-first-pole} is alone lowest with
nonintegral valuation. This contradicts $r\in\mathbb Q$.

Now use the centre $X_*$ of Theorem~\ref{thm:new-critical}
for the rational residue $u_0\in\{1,\ldots,5\}$, and write
$t=X-X_*$ and $\tau=v(t)$. The proof there gives $\tau>1/7$,
so $\bar T_0=1/\bar h$ fixes $u_0$ uniquely. If the sixth-root
solution at $t=0$ occurs, its degree is at most two as before.
For fractional depths below one, $\sigma=0$ or $\sigma=\tau$,
the latter only for unit $u,v_0$. Let $j_0$ be the multiplicity
of $u_0$ in $\bar c_0(\bar\alpha+X)^3-X(1+X)$, allowing $j_0=0$.
When $j_0\ge1$ we use the sharper estimate
\begin{equation}\label{eq:crit-zero-pole}
 v(D^3r^{(0)})\ge
 \min\{2v(q_0),\rho+\min(1,(j_0-1)\tau),2\rho\},
\end{equation}
where $q_0$ is the value at $D=0$. This follows from the
constant and linear coefficients of $S_1$ in
Theorem~\ref{thm:new-critical}. Indeed $v(q_0)\ge\min(1,j_0\tau)$,
and $3p/h-1-2X$ is congruent modulo $(7,q_0)$ to the
derivative of $q_0$.

\paragraph{Depth at most $1/6$.}
The comparison of the linear logarithms and $W^2$ excludes
$\tau<1/6$ as before, since the possible term of degree two
has valuation at least $2\tau>14\tau-2$.
At $\tau=1/6$ put $z_1=\overline{t^6/7}$,
$f_8=\bar c_0(\bar h/\bar p)^2$ and
$f_2=\overline{q/(2hp^2)}$. The leading terms of $F/t^2$
and $-p F'/t$ yield, in the residue field,
\[
 f_2+f_8z_1+f_8z_1^2/2=0,\qquad
 \overline{D/t}=-p(2f_2+f_8z_1).
\]
Indeed $2f_2=f_8-1/(hp)$ and
$(1+z_1)^2=1/(hpf_8)$. The second expression is nonzero
since the quadratic has simple roots and $z_1\ne0$. It cannot
equal $1/h$, which would require $1+z_1=0$. Hence $\rho=1/6$.
For $\sigma=0$ the first term of \eqref{eq:crit-first-pole}
has valuation $-1/6$ and is alone lowest, impossible.
For $\sigma=\tau$, subtract $u^2/(\alpha+X_*)$ from that
equation and divide by $t$. The residue of the right side is
$v_0^2(-1+1/(h\overline{D/t}))\ne0$, whereas the undivided
left side lies in $\mathbb Q_7$. This is also impossible.
If $j_0=0$ there are at most two zeros on the open disc
$\tau>1/6$ since the quadratic term strictly dominates all
terms of higher degree on each smaller closed disc. This
finishes the case $j_0=0$.

\paragraph{Simple centre.}
For $j_0=1$ the count in Theorem~\ref{thm:new-critical} gives
at most three zeros with $\tau\ge1/3$. The only other possible
depth is $1/5$, with $\rho=2/5$ and $v(q)=1/5$.
The last line of \eqref{eq:crit-first-pole} and the term
with $r^{(0)}$ have valuations at least $2/5$ and $6/5$,
respectively. Thus $\sigma=0$ is impossible. If $\sigma=1/5$
the last line has valuation at least $3/5$. Put
$h_*=\alpha+X_*$. Since $u/v_0\equiv h_*\bmod7$,
\begin{equation}\label{eq:crit-digit}
 2\cdot7^{2k}r/v_0^2
   =\frac{h_*^2+(D/t^2)^{-1}}{h_*+t}
               +O(v>2/5).
\end{equation}

Here are the two required digits. Write $F=\sum n_i t^i$,
$f_i=\bar n_i$ for $i=3,4,5$, $f_i=\overline{7n_i}$ for
$i=8,9,10$, and $z_1=-f_3/f_8=\overline{t^5/7}$.
Use lifts of these residues to $\mathbb Z_7$ in expansions.
Set
\[
 A_0=5f_3,\qquad A_1=4f_4-f_9z_1-3f_8 z_1^2.
\]
Then $D/t^2=p(X)(A_0+A_1t)+O(v>1/5)$, by using
$D=p(X)(8F/t-F')$. For $u_0=2,4$ we have $n_0=0$ and the
next coefficient inside the parentheses is
\[
 z_2=-\frac{f_4+f_9 z_1+f_8z_1^2/2}{f_8},\qquad
 A_2=3f_5-f_9z_2-6f_8 z_1z_2-2f_{10}z_1 .
\]
Here $z_2$ is the coefficient of $t$ in $t^5/7$ from $F=0$.
Indeed the needed degrees in $F$ are $3,4,5,8,9,10,14$,
with $\overline{49n_{14}}=f_8/2$. The omitted terms have
valuation greater than $4/5$ for the first digit and greater
than one for the second digit when $n_0=0$. This follows from
the logarithm bounds in Theorem~\ref{thm:new-critical}.
In particular the only product of two logarithm terms of degree
divisible by seven at these orders is the pair of seventh terms.
The coefficient of $t$ on the right of \eqref{eq:crit-digit}
is nonzero for the $16$ simple centres with $u_0\ne2,4$.
For the ten others it vanishes and the coefficient of $t^2$
is nonzero. These evaluations in $\mathbb F_7$, indexed by
$(\bar\alpha,u_0)$ with $\bar c_0=p/h^3$, are checked in
\path{anc/extension/zero/critical_poles.py}. In either case
a fractional first nonconstant valuation contradicts rationality.

\paragraph{Double and triple centres.}
For a double centre $\tau=1/4$ and $\rho=3/4$ by the logarithmic
equation of Theorem~\ref{thm:new-critical}. For a triple centre
that equation leaves only $\tau=2/7$ below $1/3$, with
$\rho=8/7$. At $\tau=1/3$ we have $\rho\ge4/3$. In the three
cases with $\rho$ equal to $3/4,8/7,4/3$,
the term $S^2/(hD)$ in \eqref{eq:crit-first-pole} has
negative nonintegral valuation $2\sigma-\rho$ and is alone
lowest. Indeed the linear bound above uses $v(q)\ge j_0\tau$
in these cases, and the bound \eqref{eq:crit-zero-pole} gives
$v(7^{2k}r^{(0)})\ge0$.

It remains to exclude $\tau=1/3$, $\rho>4/3$ at a triple centre.
The formulas for $D/t^4,q_0/t^3$ in Theorem~\ref{thm:new-critical}
give $\overline{n_2/t^3}=-2$ and $v(q)=1$.
We supply the details of the leading cubic reduction because
the bare quartic vertex need not be negligible here.

Write the two fluctuations as $(\zeta-Z,hZ)$ with independent
variances $1/h$ and $1/(hD)$ for $\zeta,Z$.
First take the logarithm of the expectation over $\zeta$ at
fixed $Z$. Its terms are connected pairings in the $\zeta$
variable. If such a term has order $n$ in $\sqrt\varepsilon$,
degree $b'$ in $Z$ and contains $i$ shift leaves in $\zeta$,
then $b'\le n+2-2i$ by the same leg count as in Lemma~7.3.
Standardize $Z$ and multiply $\sqrt\varepsilon$ by $D^{3/2}$.
The valuation is then at least
\[
 (3n-b')\rho/2-ki\ge(n-1)\rho+i(\ell_0-\sigma),
 \qquad \ell_0=\rho+\sigma-k .
\]
The separate linear term from the shift on $Z$ has valuation
$\ell_0$. For $n\ge2$ and $i\ge1$ the displayed lower bound is
strictly greater than $n-i+i\ell_0$, since
$(n-1)\rho-n+i(1-\sigma)>0$.
For $i=0$ it exceeds $n$ if $n\ge4$ or $b'<n+2$.
These estimates are used only through total order six and
after summing pairings. A denominator involving seven can then
only be a leg factorial at degree seven or eight. Cycling seven
legs as in Lemma~\ref{lem:zero-expansion} cancels it, preserving
the counts of legs of each colour. If all seven legs are on
the $Z$ side, the cancellation occurs at the final expectation
over $Z$.

Before standardizing and rescaling, the pure cubic coefficient
is $q/6$. The coefficients of the effective fourth and fifth
powers are, up to terms divisible by $M$,
\[
 -P_2/24+p^2/(8h),\qquad
 -P_3/120+pP_2/(12h)-p^3/(8h^2).
\]
For the fourth power pair the two cubic vertices linear in
$\zeta$. For the fifth, pair a cubic and quartic linear in
$\zeta$, or attach two linear cubics to a quadratic cubic.
The first displayed coefficient has valuation at least $2/3$,
since $3p/h-1-2X$ vanishes to order two modulo seven at a
triple centre. The second has valuation at least $1/3$, since
there $p=-1$, $3p=h^2$ and $P_2=3p^2/h$ in the residue field.
After scaling, the two valuations are therefore strictly
greater than two and three, respectively.

Consequently, in the final logarithm, a term of order $2j$
with $i$ shift leaves in total has valuation at least
$2j-i+i\ell_0$, with strict inequality unless it consists of
the pure cubic and the linear shift on $Z$. Here $i\le j+1$
for $j=2,3$ by connectivity in the original two variables.
If $\ell_0<1$, the top linear-shift degree in order $j=2$
is alone lowest, with coefficient a unit times $q$.
If $\ell_0\ge1$, divide the order-$2j$ coefficients by
$7^{2j}$ and reduce. The two scalar cubic polynomials
$c_2,c_3$ of Lemma~7.4(b) would have a common root.
Both alternatives are impossible.

Only the open disc $\tau>1/3$ remains for a triple centre.
There are at most four nonzero roots there by the same
Strassmann count as in Theorem~\ref{thm:new-critical}.
All embeddings are critical with the same residue $\bar y=\bar\xi$.
The global unit argument at the end of that theorem therefore
gives $3\mid[K:\mathbb Q]$. The bound four reduces to three,
as claimed.
\end{proof}
\subsection{Returning to the original parameters}
\begin{proof}[Proof of Theorem~\ref{thm:all-units}]
Assume modularity. We may suppose $\beta\ne0$ by
Theorem~\ref{thm:bounded-new}. Write $s=v_7(m)>0$ and use the
normalization of Corollary~\ref{cor:weighted-normalization}.
The signed equations, $D_A\ne0$, the field, the unit hypotheses,
rationality of the first coefficient and the next five coefficient
equations are preserved in the new chart. The degree is at most
$24$ by \textup{(D24)}. Denote the new parameters by primes.

If $\beta'$ is integral at seven the new equations can be
cleared with exponent prime to seven. Apply
Theorem~\ref{thm:singular-shift}. Otherwise put
$d=-v_7(\beta')>0$. When $s<3d$ use
Theorem~\ref{thm:weighted-poles}, and when $s>3d$ use
Theorem~\ref{thm:large-s-shift}.

At $s=3d$ Theorem~\ref{thm:critical-poles} gives the bound
directly, including when a pivot has made the matrix singular.

This gives $[K:\mathbb Q]\le3$ in each case. The conclusion
follows from Theorem~\ref{thm:bounded-new}. Off the five loci
the unit condition is automatic by Proposition~10.1.
\end{proof}

\section{Nonunit letters in reciprocal charts}\label{app:newdisc}
\renewcommand{\thetheorem}{\thesection.\arabic{theorem}}
\renewcommand{\thesubsection}{\thesection.\arabic{subsection}}
\renewcommand{\theequation}{\thesection.\arabic{equation}}
\setcounter{equation}{0}
\setcounter{theorem}{0}
\setcounter{subsection}{0}
\subsection{Positive canonical points with reciprocal symmetrizer}
\label{sec:e3-disc}

\begin{theorem}\label{thm:e3-disc}
Let $7\mid m$, with $m$ a positive integer.
Suppose that a modular datum has a chart obtained by inversion
or exchange, or both, or by leaving it unchanged, with
\[
 m'=1/m,\qquad
 A'=\begin{pmatrix}1&-mk\\-k&\tau\end{pmatrix},
 \qquad k>0,\quad \tau>mk^2.
\]
Suppose $k,\tau$ and both normalized shifts $b,c'$ in this chart
are integral at seven. Then $[K:\mathbb Q]\le3$.
\end{theorem}

Thus the classification of Theorem~\ref{thm:bounded-new} holds
on $E_3$ when the matrix and vector shifts are integral at seven.
It also holds on $E_4$ under those conditions if $\alpha$ is a
unit at seven, by inversion and exchange.

\begin{proof}
Use the letters $x,y$ in the displayed chart. They lie in $(0,1)$.
Exchanging gives the original symmetrizer entry $m$ and the
integral triple $(\tau,-k,1)$. By the transport identities and
Theorem~\ref{thm:zero-transverse}, the number of embeddings with
unit letters is at most two. Indeed, the transported equations
can be cleared with exponent prime to seven in that chart.
A nonunit embedding of pattern (2) would have $\tau=1$ and
give pattern (1) on exchange, with coupling $k$ and symmetrizer
entry $m$. Lemma~\ref{lem:heightzero} precludes this.
If $v_7(k)>0$ the result follows by Lemma~\ref{lem:inverse-zero-disc}.
Henceforth $k$ is a unit at seven, $d=[K:\mathbb Q]\ge4$, and
at least $d-2$ embeddings have pattern (1).

Write $h=mk=M/N$ with $(M,N)=1$, and $s=v_7(m)=v_7(h)\ge1$.
At any such embedding set $v=1-y$, $w=\nu(v)$, $u=\nu(1+X)$,
where $\nu(7)=1$ and $X=x/(1-x)$. We have $w=ku>0$.
Since $X^N=y^M$ and $X\equiv-1$, $y\equiv1$, the integer $N$ is
even, $M$ is odd and $7\nmid N$. Also $u>w$ by the binomial
expansion, since $7\mid M$. In particular $0<k<1$.
The unique principal $N$th root gives
\[
 X=-(1-v)^h,\qquad
 U=\frac{1-(1-v)^h}{hv}
    =\sum_{i\ge0}\frac{(-1)^i}{i+1}\binom{h-1}{i}v^i.
\]
The coefficient of $v^i$ has valuation at least
$-v_7(i+1)\ge-i/6$. At $i=6$ the valuation is $-1$, with
$7[v^6]U\equiv1$. Since $w\ge1/24$ by (D24), if $w<1/6$
this term alone has lowest valuation $6w-1$.
Indeed indices $i\ge48$ with $7^2\mid i+1$ give
$(i-6)w>v_7(i+1)-1$ and the other comparisons are immediate.
At $w=1/6$, $U$ is integral and $\bar U\ne1$.
For $w>1/6$, $U\equiv1$ and
\begin{equation}\label{eq:e3w}
 u=s+w,\qquad w=\frac{sk}{1-k},\qquad k=\frac{w}{s+w}.
\end{equation}
Writing $k=p/q$ in lowest terms, $N$ even implies $q$ even,
$p$ odd. Thus in \eqref{eq:e3w} the denominator of $w$ is odd.

\smallskip
\noindent\emph{Two height estimates.}
Take $z\in K\cap(0,1)$ with $X=z^M$, $y=z^N$ by B\'ezout.
Then $K=\mathbb Q(z)$. When $mk^2>1$ we have $\tau>1$, so $z$
is a unit by Proposition~10.4. At each nonunit embedding
$z\equiv-1$ by B\'ezout and $\nu(1+z)=w$. For every conjugate $Z$
we have
\[
 |1-Z^N|=|1+Z^M|^k |Z|^{N(\tau-mk^2)}
\]
by clearing the powers in the canonical equation.
If $\lambda=\log|Z|>0$, factoring out the highest powers yields
\begin{equation}\label{eq:e3arch}
 (mk^2-1)N\lambda
 \le -\log(1-e^{-N\lambda})-k\log(1-e^{-M\lambda}).
\end{equation}
Indeed the coefficient on the left prior to weakening is
$(\tau-1)N$.

If any $w\ge1$, then $k\ge1/(1+s)$ and
$mk^2\ge7^s/(1+s)^2\ge7/4$. We have $N\ge2$, $M\ge7$, so
\eqref{eq:e3arch} gives $|Z|<8/5$ by substitution. The value
of $k$ being fixed, all nonunit embeddings have the same depth
provided all have $w>1/6$. Under this proviso we obtain
\[
 7^{d-2}\le|\operatorname{Norm}_{K/\mathbb Q}(1+z)|
          \le (13/5)^d,
\]
impossible for $d\ge4$.

We will also use $s\le6$ if $w>1/6$, and $s\le5$ if $w\ge1/3$.
In the contrary cases put $r=6$ or $3$, respectively. Then
$k\ge1/(1+rs)$ implies
\[
 \frac{mk^2-1}{1+k}\ \ge\
 \frac{7^s-(1+rs)^2}{(1+rs)(2+rs)}>165
\]
at $s=7$ or $6$, respectively, and the lower bound increases.
Consequently $M>N$ and $z$ is a unit. It is nonreciprocal,
since applying the absolute equation also at $1/z$ would give
$2(\tau-mk^2)=1-mk^2$, impossible. By Smyth's bound
\cite{Sm}, some exterior conjugate has
$\lambda>0.28/23$ since $d\le24$. In \eqref{eq:e3arch}, both
negative logarithms are less than $4$ and $N\ge2$, contradicting
the last displayed inequality.

\smallskip
\noindent\emph{The polynomials.}
In the notation of Section~12 put
\[
 D_0=U(1+(\tau-1)v)-k,\qquad
 P_j=\frac{q_j}{(hv)^{2j}},\qquad m'=\frac{k}{h}.
\]
Here $v^{3j}\Psi_j=q_j$ and $P_j$ is a polynomial in
$h,\tau,k,b,c',v,U$ over $\mathbb Z_{(7)}$ for $1\le j\le4$.
The necessary conditions are
\begin{equation}\label{eq:e3necessary}
 R=\frac{P_1}{k vD_0^3}\in\mathbb Q,\qquad P_2=P_3=P_4=0.
\end{equation}
Indeed $R=m\lambda'_1$. All coefficient checks in this proof
are reproduced by \path{anc/extension/zero/e3_disc.py}.
To obtain the polynomials use the substitution of Section~12
and replace the powers $h^l(m')^a v^i$ in $q_j$ by
$h^{l-a-2j}k^a v^{i-2j}$. The three exponents are nonnegative
in all $174$, $2864$, $24279$ and $124615$ monomials respectively.

\smallskip
\noindent\emph{Shallow places.}
If $w<1/6$, put $W=1/U$, so $\nu(W)=1-6w>0$.
We have $\nu(D_0)=\nu(U)$ and
\[
 R=\frac{P_1/U^3}{k v(1+(\tau-1)v-kW)^3}.
\]
The polynomial $P_1$ has $U$-degree three. In $P_1/U^3$ the
coefficient of $W$ at $v=h=0$ is $(12b^2-1)/24$, and its
constant in $W$ at $h=0$ starts with
\[
 \frac{k v}{24}
 +\frac{k v^2}{24}\big(3(2c'+\tau-1)^2-1+3(\tau-1)\big).
\]
Both $12b^2-1$ and $3(2c'+\tau-1)^2-1$ are units.
When $w>1/7$ this gives $\nu(R)=1-7w$, not an integer.
At $w=1/7$ we would have $u=s$, $k=1/(7s)$, impossible.
For $w<1/7$ it gives
\[
 R-\tfrac1{24}=
 \frac{3(2c'+\tau-1)^2-1}{24}v+
 \frac{12b^2-1}{24k}\frac Wv
 +\text{terms of valuation greater than }\min(w,1-7w).
\]
Here terms containing $h$ have valuation at least $s-w$.
The two depths coincide only at $w=1/8$, when $u=s-1/8$
and $k=1/(8s-1)$ has odd denominator. Otherwise the valuation
is strictly between zero and one, impossible.

For $w=1/6$ set $h=v=0$ in the four polynomials and reduce
modulo seven, retaining $U$ as an indeterminate.
For each of the $42$ residues $(k,b)$ with $k\ne0$ the gcd of
the four polynomials has no root outside $U=1$.
If $D_0$ is singular then $\bar U=\bar k$, and $P_2$ there is
nonzero unless $\bar k=1$. Thus $D_0$ is a unit, and
\eqref{eq:e3necessary} forces $P_1$ to reduce to zero by
rationality of $R$. The gcd test contradicts $\bar U\ne1$.
All nonunit embeddings now have $w>1/6$, and the preceding
norm argument gives $w<1$.

\smallskip
\noindent\emph{The residue $k\equiv1$.}
By \eqref{eq:e3w} and $s\le6$, the reduced denominator of $w$
is divisible by seven. As it is odd and at most $24$, it is
$7$ or $21$. Hence $a=k-1$ has valuation one and
$w$ cannot equal $1/5,1/4,1/3$ or $1/2$.

We describe two weighted expansions for $P_j$ with $j=1,2$.
First set $Z=U-1$ and give $h,a,v,Z$ weight one. Terms of
weight less than $2j$ vanish. The part $F_j$ of weight $2j$
is independent of $h$. At $a=v=0$ it gives
$F_1=(12b^2-1)Z^2/24$. If $w<1/5$, then
$\nu(Z)=6w-1<w$, so $\nu(D_0)=6w-1$ and $\nu(R)=1-7w$,
impossible since the only depth with $7w$ integral in
$(1/6,1/5)$ would have to be a multiple of $1/7$.

Let $w>1/5$. Then $Z/v\equiv1/2$.
Suppose first $\tau\not\equiv1/2$. We have $\nu(D_0)=w$.
At $(a,v,Z)=(0,1,1/2)$ we obtain
\[
 F_1=\frac{(2b+1)(2b+3)(2\tau-1)^2}{32}.
\]
Its reduction must vanish since otherwise $\nu(R)=-2w$.
Consequently $\bar b\in\{2,3\}$. At these residues the value
of $F_2$ at the same point vanishes modulo seven, and the
derivatives in $a$ and $Z$ are both units. If $G_2$ is the
part of weight five at $h=0$, then at that point
\[
 G_2+\tfrac13\partial_ZF_2\equiv0.
\]
These checks range over the six residues of $\tau$ and the
seven of $c'$.

In $P_2/v^4$ the two possible least terms therefore come
from $a/v$ and the term $v^5/7$ in the expansion of $Z/v$ about
$1/2$, with unit multipliers $\partial_a F_2$ and
$\partial_Z F_2$ respectively. More precisely, the latter
term is multiplied also by $\binom{h-1}{6}\equiv1$.
The term linear in $v$ cancels modulo seven by the displayed
identity. The remaining terms have valuation greater than
$\min(1-w,5w-1)$, since this minimum is strictly below
$2w$ and $1$, terms involving $h$ have valuation at least
one after scaling, and the coefficients of $U$ satisfy the
bounds above. The two depths are distinct since $w\ne1/3$.
This contradicts $P_2=0$.

Now take $\tau\equiv1/2$. Put $Z'=U-1-v/2$, and give
$h,\tau-1/2,a,Z'$ weight two and $v$ weight one.
The terms of weight less than $4j$ vanish and the part $F'_j$
of weight $4j$ is independent of $h,\tau-1/2$.
If $1/5<w<1/4$, $Z'$ has valuation $6w-1<2w$.
Again $P_1$ starts with $(12b^2-1)(Z')^2/24$ and
$\nu(R)=1-7w$, impossible.
If $w>1/2$, $a$ dominates $v^2$ and $Z'$, and the leading
term of $P_1$ is $(6b^2+6b+1)a^2/12$.
The quadratic has nonsquare discriminant modulo seven, so
$\nu(R)=-1-w$, impossible.
For $1/4<w<1/2$ we have $Z'/v^2\equiv1/3$ and
$D_0/v^2\equiv1/12$. At $(a,v,Z')=(0,1,1/3)$,
\[
 F'_1=\frac{3b^2+9b+5}{864},\qquad
 F'_2=\frac{(b+2)(b+3)(8b+5)}{248832}.
\]
The first must vanish modulo seven, since $-3w$ is not an
integer. Hence $\bar b=2$. At this residue
$(\partial_a F'_2,\partial_{Z'}F'_2)\equiv(2,3)$.
In $P_2/v^8$ the leading term comes either from $a/v^2$
or from $v^4/7$ in $Z'/v^2$. These have distinct depths
$1-2w,4w-1$ whose minimum is below $w$. All terms of higher
weight have valuation at least $w$ after scaling. In $Z'/v^2$
the correction to the quadratic coefficient from $h$ has
valuation at least $1-w$ and every other omitted term has
valuation greater than the minimum. This is a contradiction.

\smallskip
\noindent\emph{The residues $k\not\equiv1$.}
Now $D_0$ is a unit. Define $A_{ji}$ as the coefficient of
$v^i$ in $P_j$ after substituting the binomial series for $U$.
It has valuation at least $-\lfloor i/6\rfloor$.
At $v=h=0$, $U=1$, the common zeros of $P_2,P_3,P_4$ in
$(\bar k,\bar b)$ with $\bar k\notin\{0,1\}$ are
\[
 (2,2),(2,3),(3,2),(4,0),(4,3),(5,1),(6,0),(6,1).
\]
In all eight cases $A_{j1}\equiv0$ for $j=2,3,4$,
and $\partial_U P_2\ne0$ modulo seven at the residue point,
so $\nu(A_{26})=-1$. In $P_2$ every term of degree greater
than six has valuation greater than $6w-1$. Thus the
denominator of $w$ is at most six, since otherwise the
valuations of the first seven terms, when nonzero, are
pairwise distinct modulo one. The denominator is therefore
$3$ or $5$. In particular $w\ge1/5$. The value $1/5$ is
impossible because $6w-1<\min(2w,1)$ and the term of degree
six would stand alone.

Suppose $w>1/3$. We claim $A_{j0}\equiv0\bmod49$ for
$j=2,3,4$. Indeed the linear terms have valuation at least
$1+w$ and those of degree at least three have valuation
greater than one, using $3w>1$ and $6w-1>1$. If $2w<1$
the quadratic coefficient must itself reduce to zero, and
$2w=1$ is impossible. This proves the claim.
The constants depend only on $k,b$.
Testing the $49$ lifts of each pair modulo $49$ leaves exactly
\[
 (2,23),(2,24),(25,0),(25,24),(48,0),(48,1).
\]
In particular $k\equiv2,1/2,-1\bmod49$. Write $w=A/e$
in lowest terms. Then $e\in\{3,5\}$, $0<A<e$, $1\le s\le5$
and $k=A/(A+se)$. One of $A+2se,A-se,2A+se$ must be
divisible by $49$. This fails throughout the indicated ranges.

\smallskip
\noindent\emph{Depth $1/3$.}
Here $k=1/(3s+1)$ and the even denominator leaves
$s=1,3,5$. We give the remaining finite calculation explicitly.
For $0\le i\le5$ put $a_{ji}=\bar A_{ji}$ and for $0\le i\le2$
put $d_{ji}=\overline{7A_{j,6+i}}$.
The latter are the coefficients of $v^i$ in $\partial_U P_j$
after setting $h=0$ and substituting $U=\sum_{i=0}^5 v^i/(i+1)$
in the residue field. This follows because the term with index
six in $U$ is the only one with a denominator divisible by seven
up to index eight. We use $Z=\overline{v^3/7}\ne0$.

For each pair in the list of eight compatible with the chosen $k$
and each $\bar\tau,\bar c'$ test $a_{j2}=0$ for $2\le j\le4$,
as required by valuation $2/3$. This leaves the $98$ choices
with $(s,\bar b)=(1,3)$ or $(5,0)$.
In these cases $a_{33}=a_{43}=d_{30}=d_{40}=0$.
Thus $A_{30}$ and $A_{40}$ vanish modulo $49$ by valuation one.
The first condition fixes $(k,b)$ modulo $49$ to $(37,38)$
and $(46,21)$ respectively, and the second holds at both.
We also have $a_{44}=d_{41}=0$ and $A_{41}\equiv0\bmod49$
whenever the two tests for $R$ below hold.

By the first equation of \eqref{eq:e3necessary}, since
$A_{10}\equiv0$, $R$ is integral and
\[
 a_{11}=\bar R\,\bar k(1-\bar k)^3,\qquad
 a_{12}=3\bar R\,\bar k(1-\bar k)^2(\bar\tau-1/2).
\]
These two equations leave $28$ choices. For $j=2,3,4$ take
the terms of valuation $(j+1)/3$ in $P_j$, successively, and divide
by $7v^{j-2}$. The required equations are
\[
 \overline{A_{j,j-2}/7}+a_{j,j+1}Z+d_{j,j-2}Z^2=0.
\]
For the last of these equations the quadratic coefficient $A_{42}$
already vanishes modulo seven and the terms of smaller
valuation vanish by the checks just made. No term of degree
at least nine contributes, since $i/3-\lfloor i/6\rfloor
\ge2$ there. Only four choices give a nonconstant gcd of the
first two polynomials, and in each the gcd with the third
is one. For the divided coefficients the verifier checks
independence of the unknown next digits by varying
$h,\tau,c'$ separately by seven modulo $49$ where needed.
The dependence on those digits is affine by integrality.
There is therefore no such embedding, completing the proof.
\end{proof}
\subsection{The two signed canonical charts}
\label{sec:e3-signed}

Continue to assume $7\mid m$ and use the notation of
Section~\ref{sec:e3-disc}. Consider either the chart of $E_1$
in Proposition~10.3 or a chart of $E_2,E_5$ in that proposition
followed by the reciprocal move of Lemma~12.10. Thus
$m'=1/m$, $h=mk>0$ and $y<0$. In the first case $X>0$,
in the second $X<0$. We assume that $k$ is a unit at seven and
$\tau$ is integral at seven. In this section we do not assume
$\tau>mk^2$.

\begin{lemma}\label{lem:e3-signed-height}
Suppose the datum is modular, $d=[K:\mathbb Q]\ge4$, and a
nonunit embedding occurs. Then $N\ge3$ is odd. All nonunit
embeddings have pattern~(1). At any such embedding with
$w>1/6$ we have $s\le6$, and if $w\ge1/3$ then $s\le5$.
If at least $d-2$ embeddings have nonunit letters and each of
these has $w>1/6$, then $w<1$.
\end{lemma}
\begin{proof}
Pattern~(2) is impossible by exchange and
Lemma~\ref{lem:heightzero}. Write $X=\epsilon z^M$,
$y=-z^N$ for $z>0$ in the chosen real embedding, using
B\'ezout as before. At a place of pattern~(1), $z$ reduces
to a sign, necessarily $-1$ since $y\equiv1$. Hence $N$ is
odd, $\epsilon=(-1)^{M+1}$ and $\nu(1+z)=w$. Again $u>w$,
$0<k<1$, $X=-(1-v)^h$, and \eqref{eq:e3w} applies for $w>1/6$.

We first dispose of $N=1$, where $M=mk<m$. For $E_2,E_5$
the pre-reciprocal chart has $h=1/M$ and the assertion
follows from Theorem~\ref{thm:power}. For $E_1$ we have $M$
odd and $-X=y^M$. By Lemma~11.2 the chart point is
$(1-y_0,-x_0/(1-x_0))$ for the original point $(x_0,y_0)$.
Thus the regulator equation gives
$\mathcal D(y^M)=m\mathcal D(y)$ at each embedding, by the
two symmetries used in Theorem~\ref{thm:power}. Since
$M\ge7$, Lemma~\ref{lem:concave-power} shows that every
conjugate of $z$ is real. Such a conjugate $t$ satisfies
\[
 |1+t|=|1+t^M|^k |t|^\delta,\qquad
 \delta=\tau-mk^2=\frac{\alpha}{\alpha-1}.
\]
We may take $\delta>1$, since if $\delta<0$ the substitution
$t\mapsto1/t$ gives exponent $1-mk^2-\delta=1-\tau>1$
by $\tau=\Delta/(\alpha-1)<0$.
On $0<t<1$ the ratio $(1+t)/(1+t^M)^k$ exceeds one,
whereas for $t=-a$, $0<a<1$, the ratio
$(1-a)/(1-a^M)^k$ is below one and strictly decreasing
by $M a^{M-1}(1-a)\le1-a^M$. This gives at most one root
inside the unit interval in absolute value. Outside, use
the reciprocal variable and exponent $\delta'=1-mk^2-\delta
<-mk^2$. Only the positive sign is possible, and
$(1+t)(1+t^M)^{-k}t^{-\delta'}$ is strictly increasing on
$(0,1)$ by logarithmic differentiation. The points $\pm1$
cannot be conjugates. Hence $d\le2$, a contradiction.

We now have $N\ge3$. Write $D_*=1-mk^2$.
The unit $z$ when $\tau\ne1$ satisfies at every conjugate $Z$
\[
 |1+Z^N|=|1+\epsilon Z^M|^k |Z|^{N\delta},
 \qquad \delta=\tau-mk^2.
\]
Here $\tau\ne1$ follows for $E_1$ from Proposition~10.3.
If $\tau=1$ on either other chart, the same absolute equation
holds and $z^{-1}$ is integral by Proposition~10.4.
For $\lambda=|\log|Z||>0$ the logarithm bound
\eqref{eq:e3arch} holds with left coefficient
$|\delta|N$ on the inside and $|\delta-D_*|N$ on the outside.
One side has coefficient at least $|D_*|N/2$.
When $\tau=1$, take the inside, since $\delta=D_*$.

In the ranges $s\ge7,w>1/6$ or $s\ge6,w\ge1/3$ we have
\[
 \frac{mk^2-1}{1+k}> 300
\]
by the estimate of Section~\ref{sec:e3-disc}.
On the chosen side there is a conjugate with $\lambda>0.012$.
Indeed for a nonreciprocal unit use Smyth's bound on either
side. For a reciprocal unit the Mahler measure exceeds $1.17$
by \cite[Theorem~1]{MRW}, since $d\le24$ and $z$ is not a
root of unity. Each side has at most twelve conjugates.
For a nonunit use the algebraic integer $1/z$, whose Mahler
measure is at least two by its norm. Thus the claimed bound on
$\lambda$ holds in all cases. Since $M>N\ge3$, both negative
logarithms in \eqref{eq:e3arch} are below $4$ and the left
side exceeds $300(1+k)\cdot3\cdot0.012/2$, impossible.

Finally if $w\ge1$ then $mk^2\ge7/4$ and the chosen side gives
$\lambda<\log(8/5)$ by substitution, since $N\ge3$, $M\ge7$.
Use $z$ for the exterior side and $1/z$ for the interior side.
In either case the chosen number is integral, and adjoining
one to it gives the same norm contradiction as in
Section~\ref{sec:e3-disc} when at least $d-2$ embeddings have
nonunit letters and all such embeddings have $w>1/6$.
\end{proof}

\begin{theorem}\label{thm:e3-signed}
Under the chart hypotheses of Section~\ref{sec:e3-signed},
if the transformed vector shifts are integral at seven, a
modular datum has $[K:\mathbb Q]\le3$.
\end{theorem}
\begin{proof}
Suppose $d\ge4$. The count of unit embeddings by
Theorem~\ref{thm:zero-transverse} uses only the signed Nahm
equations, the coefficient conditions and the nonzero coupling
in the exchanged chart. Thus there are at most two.
We use Lemma~\ref{lem:e3-signed-height} and follow the proof
of Theorem~\ref{thm:e3-disc}, recording the alternatives
arising from the absence of the parity restriction on $q$.
The supplementary calculations below are performed by
\path{anc/extension/zero/e3_signed.py}.

\emph{Depth $1/8$.} This is the only additional depth up to
$1/6$. We have $k=1/(8s-1)$, so $s\ge2$. Put $Z=v^8/7$.
Measuring orders in units of $1/8$, the binomial series gives
\[
 U=Zv^{-2}+1+v/2+O(v^2).
\]
The first-coefficient calculation gives $R\equiv1/24$.
Use the four polynomials
\[
 v^4(P_1-kv D_0^3/24),\quad v^{4j}P_j\quad(2\le j\le4).
\]
The first has positive order since $R-1/24$ has valuation at
least one and $D_0$ has order $-2$. In all four expansions
through order zero we may set $h=0$ and use the displayed
truncation of $U$. Indeed monomials containing $h^l v^i U^r$
in $P_j$ have order after scaling at least $16l+i-2r+4j$,
which is positive for $l>0$ and at least $-3$ otherwise.
Replacing any factor $U$ by the error increases the order by
at least four. For each of the $6\cdot7^3$ residues of
$(k,b,\tau,c')$, take in each Laurent polynomial its first
nonzero coefficient through order zero after reduction modulo
seven, omitting it if none remains. These coefficients in
$\mathbb F_7[Z]$ have no common nonzero root, by gcd.
Here a coefficient divisible by seven cannot affect any term
through order zero because $\nu(7)=1$ has order eight.

All nonunit depths now lie in $(1/6,1)$.
For $k\equiv1$ the denominator of $w$ is $7,14$ or $21$.
In particular $v_7(k-1)=1$, and none of the boundaries in
the two weighted expansions occurs, so that proof still applies.
For $k\not\equiv1$, the denominator is at most six. In the
range $w>1/3$, $w\ne1/2$ the lift modulo $49$ used only
$2w\ne1$ and $6w-1>1$. The same congruences fail for
$w=A/e$, $1\le A<e\le6$, $1\le s\le5$ in this range.
It remains to account for three possibilities.

\emph{Depths $1/4$ and $1/2$.} Use the coefficients $A_{ji}$,
$a_{ji}$ and $d_{ji}$ of Section~\ref{sec:e3-disc}.
At $w=1/4$ the terms of valuation $1/2$ in $P_2,P_3,P_4$
require
\[
 a_{j2}+d_{j0}\overline{v^4/7}=0\quad (2\le j\le4).
\]
These three linear polynomials have no common nonzero root
at the eight residue pairs and the $49$ choices of $\bar\tau,\bar c'$.
At $w=1/2$, $k=1/(2s+1)$, $s\in\{1,2,4,5\}$ since $k$ is
a unit. The terms of valuation one require
\[
 \overline{A_{j0}/7}+a_{j2}\overline{v^2/7}=0
 \quad(2\le j\le4).
\]
Again there is no common nonzero root, testing the same residues
and all seven lifts of $\bar b$ modulo $49$.

\emph{Depth $1/3$.} Here $k=1/(3s+1)$, so the positive-chart
calculation leaves only $s=4$, as $s=2$ is incompatible with
integrality of $k$. Now $k=1/13$ and $N=13$ since $N>1$.
There are at most six nonunit embeddings. In fact in the series
$P_2$ substitute $v=7^{1/3}V$ in a fixed algebraic closure.
The coefficient of $V^6$ has valuation one and every later
coefficient has strictly greater valuation. Strassmann's
theorem gives the count, as $v$ determines $X$.
Thus $d\le8$. Since $m\ge7^4$, we have $mk^2>14$ and the
chosen side of the height estimate has a conjugate with
$\lambda>0.039$ by the same Mahler bounds, now with at most
seven exterior conjugates for a nonreciprocal unit and four
for a reciprocal unit. The left side of that estimate exceeds
$13^2\cdot0.039/2>3$ and the right side is below $2$
since $M>N=13$. This last contradiction completes the proof.
\end{proof}

\subsection{Shift poles on reciprocal charts}
\label{sec:e3-poles}

\begin{theorem}\label{thm:e3-poles}
The conclusion of Theorem~\ref{thm:e3-disc} holds for arbitrary
rational shifts $b,c'$ if $k$ is a unit at seven. In the signed
charts of Lemma~\ref{lem:e3-signed-height} the same degree bound
holds whenever $k$ is a unit, $\tau$ is integral at seven and at
least one shift has a pole.
\end{theorem}
\begin{proof}
Keep the notation of Section~\ref{sec:e3-disc}, and suppose
$d\ge4$ and at least one shift has a pole. In the exchanged
chart the triple is $(\tau,-k,1)$ and the shifts are $c',b$.
At an embedding with unit letters, $1+Y$ is a unit in that chart.
A unit determinant would imply integral shifts by
Theorem~\ref{thm:zero-integral-shifts}, and a nonunit determinant is impossible by
Lemma~\ref{lem:singular-shift-edges}. The argument for pattern (2)
in Theorem~\ref{thm:e3-disc} applies without any shift hypothesis.
Thus all embeddings have pattern (1). The binomial expansion
of Section~\ref{sec:e3-disc} remains valid for the signed
charts since $X\equiv-1$, $y\equiv1$ and $X^N=\pm y^M$
still imply $X=-(1-v)^h$ by uniqueness of the principal
$N$th root. The coefficient transport of
Lemma~\ref{lem:six-moves} supplies \eqref{eq:e3necessary}
in all these charts.

Put $A=-\nu(b)$, $E=-\nu(c')$ with value $-\infty$ for a zero
shift. Define $C=vc'$, so $\nu(C)=w-E$. Regard $P_j$ of
\eqref{eq:e3necessary} as polynomials in $h,\tau,k,b,C,v,U$.
Indeed the exponent of $v$ before this change is at least the
exponent of $c'$. They have total degree at most $j+1$ in $b,C$.
The following finite coefficient checks use
\path{anc/extension/zero/e3_poles.py}.

\emph{Depth below $1/6$.}
Here $\nu(U)=6w-1<0$. In $P_2$ the only possible lowest terms are
\[
 \tfrac16 b^3 U^4,\qquad -\tfrac16 k^2 C^3 U^6.
\]
The first is alone lowest for $A>E$, the second for $E>A$.
For $A=E$ the second minus the first valuation is $15w-2$.
To check this, for monomials
$h^l\tau^t k^f b^i C^j v^n U^p$ add the coefficient valuation to
\[
 l-iA-jE+(n+j)w+(6w-1)p .
\]
Test $(A,E)=(1,0),(0,1),(1,1)$ and $w=i_0/e_0$ with
$1\le e_0\le24$, $1\le i_0<e_0/6$. Increasing both pole orders
cannot improve any term relative to a cubic. Decreasing the smaller
pole order cannot improve any term relative to the indicated
pure power. Both candidates have $l=t=0$, so the lower bounds
suffice. At the sole tie $w=2/15$, $A=E\ge1$, the first
polynomial has unique lowest term $b^2 U^2/2$, by its degree
three in $U$ and its quadratic shift part
\[
 \tfrac12 D_0^2\big((1+(\tau-1)v)b^2+2kbC+kUC^2\big).
\]
Thus $\nu(R)=-2A+1-7w$ is nonintegral, contrary to
\eqref{eq:e3necessary}.

\emph{Depth $1/6$.}
We have $\bar U\ne1$ and one of $b,C$ strictly dominates the
other, with negative valuation. First suppose $\bar D_0\ne0$.
At $h=v=0$ the pure cubic coefficients in $P_2$ are
\[
 (k-U)^3(k^2-U)/6,\qquad -k^2U(k-U)^3(k-U^2)/6 .
\]
If $b$ dominates this forces $\bar U=\bar k^2$, where the pure
$b^4$ coefficient of $P_3$ is $k^7(k-1)^6/24$ in the residue
field, a unit. If $C$ dominates and $\bar U\ne0$, we must have
$\bar k=\bar U^2$, and the pure $C^4$ coefficient is
$U^{14}(U-1)^6/12$, again a unit.
If $C$ dominates and $\bar U=0$, then for $j=2,3$ the polynomial
at $U=0$ is $\prod_{i=1}^{j-1}(i-v)$ times a rational
polynomial in $b,k$ alone, so has integral or infinite valuation.
In $P_j-P_j|_{U=0}$ the only leading term is
$(-1)^{j+1}k^{3j}UC^{j+1}/(j+1)!$. Thus
$\nu(U)+(j+1)\nu(C)$ is integral for both indices, impossible
since $\nu(C)=1/6-E$.

If $\bar D_0=0$, then $\bar U=\bar k\ne0,1$.
The shift part of degree $i$ of $P_j$ is divisible by $D_0^i$
by Lemma~7.3(a), as a polynomial after the change of variables.
Indeed $D_0$ is prime to the cleared powers of $h,v$.
Put $Z=D_0(b+kC)/(k(k-1))$. If $\nu(Z)<0$, the highest
shift term of $P_2$ dominates, by the nonzero cubic coefficient
below. Otherwise, dividing $P_j$ by $(k(k-1))^{2j}$, the two
reductions at $D_0=0$ are
\[
 \frac{15-30Z+24Z^2-8Z^3}{48},\qquad
 \frac{1105-2160Z+1800Z^2-768Z^3+144Z^4}{1152}.
\]
These are coprime modulo seven. Here $D_0 b,D_0 C$ are both
integral exactly when $Z$ is, by strict dominance.

\emph{Depth above $1/6$.}
All embeddings now have $w>1/6$. The height estimates in
Theorem~\ref{thm:e3-disc} and Lemma~\ref{lem:e3-signed-height}
give $w<1$ and $s\le6$. Again the larger shift in absolute value
among $b,C$ is unique and has negative valuation. If
$\bar k\ne1$, then $\bar U=1$ and the same pure-power tests
as in the preceding paragraph exclude both possibilities.

Let $\bar k=1$ and put
\[
 K=k-1,\qquad T=\tau-1/2,\qquad Z=U-1-v/2 .
\]
Since $k=w/(s+w)$, $1\le s\le6$ and the denominator of $w$ is
at most $24$, that denominator is $7,14$ or $21$ and
$\nu(K)=1$. In particular $w\ne1/5,1/4,1/2$. Set
$n=\min(1,2w,6w-1)$. The binomial expansion gives
\[
 Z=v^2/3+v^6/7+O(\nu>n).
\]

For use in comparing coefficients, the polynomials $P_2,P_3$
have minimum total degree at least $2j$ in $h,K,U-1,v$,
with the terms of degree $2j$ independent of $h$.
In $P_2$, writing $Y=U-1$, the pure $b^3,C^3$ coefficients
in that degree are respectively
\[
 \frac{(K-\tau v-Y+v)^3}{6}
 \big(2K-3\tau v-Y+2v\big),\qquad
 -\frac{(K-\tau v-Y+v)^3}{6}(K-2Y+v).
\]
If $w<1/5$, then $Y$ has valuation $6w-1<w$, giving nonzero
initial coefficients at both pure powers. This is impossible
by strict dominance. If $w>1/5$ and $T$ is a unit, then
$Y/v\equiv1/2$. The first coefficient divided by $v^4$ reduces
to $T^4/2$, so only dominance of $C$ needs further analysis.

If $w>1/5$ and $T$ is a nonunit, give $h,T,K,Z$ weight two and
$v$ weight one. In $P_2$ the minimum weight is eight and the
pure cubic coefficients of that weight are
\[
 \frac{(2K-Z)(4K-4Z+v^2)^3}{384},\qquad
 -\frac{(4K-8Z+3v^2)(4K-4Z+v^2)^3}{1536}.
\]
Both have valuation $4n$. Indeed for $1/5<w<1/4$ the variable
$Z$ dominates, for $1/4<w<1/2$ use $Z/v^2\equiv1/3$, and
for $w>1/2$ the variable $K$ dominates. The higher weights
have valuation greater than $4n$ before the shifts. This again
contradicts strict dominance.

Finally suppose $w>1/5$, $T$ a unit, and $C$ dominant.
Then $\nu(1/C),\nu(b/C)\ge1-w$. Up to terms of valuation
strictly greater than $n$, direct expansion gives
\begin{align*}
 \frac{P_2}{C^3T^3v^3}
 &\equiv \frac{T(b+1/2)}{2c'}+\frac K6-\frac Z3+\frac{v^2}8,\\
 \frac{P_3}{C^4T^5v^5}
 &\equiv \frac{T(b+1/2)}{3c'}+\frac K{12}-\frac Z4+\frac{v^2}{12}.
\end{align*}
To check the truncation, the minimum degree $2j$ gives valuation
at least $w+2(1-w)>1$ after division for terms with $C$-degree
at most $j-1$. For degree $j$ in $C$ use only the degree $2j$
part at $K=Z=0$, since the two normalized shift ratios have
valuation at least $1-w$. For degree $j+1$ in $C$ keep the first
derivatives in $K,Z$ of the degree $2j$ part and the next degree
at $K=Z=h=0$. The omitted terms have valuation greater than
$n$ because $w<n\le2w$.
If $w<1/4$, the $Z$ term is alone lowest in the first equation.
For $1/4<w<1/2$, the two quadratic contributions give
$v^2/72$ to leading order, also impossible. If $w>1/2$,
subtracting two thirds of the first equation from the second
leaves $-K/36$ to leading order. This contradiction completes
the proof.
\end{proof}
\subsection{Positive valuation of the coupling in reciprocal charts}
\label{sec:deep-reciprocal}

\begin{theorem}\label{thm:deep-reciprocal}
Suppose $7\mid m$ with $m$ a positive integer. In the setting of
Section~\ref{sec:multiple-height} take a signed canonical chart
with $m'=1/m$ and $v_7(h)>v_7(m)$. The original modular datum
has $[K:\mathbb Q]\le3$. There is no integrality requirement
on $\tau$ or on either shift.
\end{theorem}

\begin{proof}
Write $k=h/m$, $s=v_7(h)$ and $\sigma=v_7(k)>0$.
The two depths $s$ and $\sigma$ enter different parts of the proof.
At a place of pattern (1), the proof of
Lemma~\ref{lem:inverse-zero-disc} through the binomial series
for $U$ uses no assumption on $\tau$ or the shifts.
In the notation of Section~12, $v=1-y$ has valuation
\[
 w=\frac{ks}{1-k}\ge\frac7{24},\qquad
 X=-1+hvU,\qquad U=1+vW
\]
with $W$ integral on this disc. Write $T=\max(0,-v_7(\tau))$,
and denote the valuation by $\nu$. Put
$L=1+(\tau-1)v$, $D_0=UL-k$ and
$P_j=q_j/(hv)^{2j}$, so that $(hv)^j\lambda_j=P_j/D_0^{3j}$.

\emph{Transfer of the monomial estimates.}
For $1\le j\le4$ all the $P_j$ are polynomials in
$h,\tau,k,B,C,v,U$ integral at seven. Equivalently, every
monomial $h^l(m')^a v^i$ of $q_j$, suppressing the other variables,
has $l\ge a+2j$, $i\ge2j$. This is the exponent check in
\path{anc/extension/zero/e3_disc.py}.
In the monomial estimates of Lemma~12.4, first take out the common
factors $(hv)^{3j}$ in parts (a), (b), (d), or $(hv)^{2j}$ from
$q_j$ in part (c). All remaining monomials in $h,m'$ have
the form
\[
 h^l(m')^a=h^{l-a}k^a,\qquad l\ge a,\qquad
 \nu(h^{l-a}k^a)=l\sigma+(l-a)(s-\sigma)\ge l\sigma.
\]
This also holds after the substitution $U=1+vW$, and in part (c)
after replacing $B$ and $vC$ by $(UP-kQ)/D_0$ and
$(LQ-P)/D_0$ and clearing $D_0$. These operations involve only
nonnegative powers of $h,k$. The original checks in
\path{code/canonical_monomials.py} are on individual monomials
with $m'$ indeterminate. Thus every strict inequality remains
valid using $\sigma$ for the parameter of the inequalities.
The terms retained in parts (a), (b), (d) have $l=a$ after
the common factors are removed. In part (c) the tree terms
have coefficients involving $k^2,k^3$ and units as displayed
there, so the same valuation comparisons apply. Powers of
$hv$ outside the normalized expressions retain their actual
valuation $s+w$.

\emph{The case $T<w$.}
Here $D_0$ is a unit. Put $c=\nu(vC)$. Part (c) of
Lemma~12.4 just transferred gives $\nu(B)\ge0$ and
$c\ge-2\sigma/3$. Parts (a) and (b) then give $B\equiv0$
by the two Bernoulli residues, and $c>-2\sigma/3$ by the
second coefficient. The first coefficient has the expansion
\[
 2U P_1=(B^2-1/12)D_0^3+k(vC)^2 U^4
       +O\bigl(\nu>\min(0,\sigma+2c)\bigr).
\]
Indeed the surviving quadratic monomial in the check of
Lemma~12.4(a), after division by $(hv)^3$, is $k(vC)^2U^4$.
If $c=-\sigma/2$ and $\sigma\ge2$, part (d) contradicts
$\lambda_3=0$. If $c=-\sigma/2$ and $\sigma=1$, the same part
with $\lambda_2=0$ gives $k(vC)^2\equiv-1/4$, since $\nu(B)\ge1$.
Then $rhv\equiv-1/6$, impossible because $w$ is a half-integer
and $\nu(r)$ is integral.
In the two other ranges, substitute $v=v_1V$ with
$\nu(v_1)=w$ into $P_1-rhvD_0^3$. The estimate above holds in
Gauss valuation as in Proposition~12.5. After normalizing by
$\min(0,\sigma+2c,\nu(rh)+w)$ the reduction consists of
the terms of least valuation in
\[
 -1/24+\tfrac12 k(v_1C)^2V^2-rhv_1V .
\]
It has at most one nonzero root counted with multiplicity, since
$\sigma+2c\ne0$. Strassmann's theorem gives at most one embedding
of pattern (1).

\emph{The case $T\ge w$.}
Lemma~12.6 gives ramification index at least seven. Its proof
uses only $k$ integral, the denominator of $k$ prime to seven,
and $w>1/6$. In Lemma~12.7 use the inverse vector shifts
$J,K_{\rm sh}$ and set $R_0=hR$. The inverse substitutions are
\[
 B=J-kK_{\rm sh},\qquad C=\tau K_{\rm sh}-hJ,\qquad
 hr=\tfrac12(hJ^2-2hkJK_{\rm sh}+k\tau K_{\rm sh}^2)
       +(h+k)/24-R_0 .
\]
Thus the equation $P_1-rhvD_0^3$ is again polynomial in $h,k$
and the other variables, including $R_0$. Its principal part is
\[
 U^3\tau^3v^3
 \left(\frac{12J^2-1}{24U}-\tfrac12 kK_{\rm sh}^2(1-v)+R_0v\right).
\]
In the inequalities of Lemma~12.7 every monomial containing
$R$ has a factor $hR$, so use $R_0$ throughout. Every monomial
in the remainder then satisfies the preceding inequality
$\nu(h^{l-a}k^a)\ge l\sigma$. The checks of
\path{code/canonical_poles.py}, part~7, therefore apply with
$A=\min(0,2\nu(J))$ and $E=\sigma+2\nu(K_{\rm sh})$.
For $A=E$ the parity of $A$ gives $\sigma\ge2$, as required
in the balanced inequalities when $\nu(R_0)\ge A$.
The coefficient of $v^2$ in $1/U$ remains $(h^2-1)/12$, a unit.
The same degree-five bound on the number of roots follows,
contradicting the seven embeddings over the ramified place.
Hence this case is impossible.

\emph{The remaining embeddings.}
Pattern (2) would have $\tau=1$ and become pattern (1) on
exchange with symmetrizer entry $m$ and coupling $k$, contrary
to Lemma~\ref{lem:heightzero}. To count the embeddings with
unit letters, exchange the coordinates to get
$(\alpha,\beta,\gamma)=(\tau,-k,1)$ with symmetrizer entry $m$.
If $\tau$ has a pole apply inversion, giving
$(1,k,\tau)/(\tau-mk^2)$. In either chart the matrix is integral
at seven with $\gamma\equiv1$. Thus $\gamma+Y$ is a unit at
any embedding with unit letters. If the determinant were a
nonunit, $\alpha+X$ would be a nonunit as well, contrary to the
local argument of Lemma~\ref{lem:singular-shift-edges}.
Consequently even one embedding with unit letters gives
integral vector shifts in this chart by
Theorem~\ref{thm:zero-integral-shifts}. The equations in this chart
admit a clearing exponent prime to seven and the six coefficient
conditions hold by the transport identities. As the coupling is
nonzero, Theorem~\ref{thm:zero-transverse} bounds such embeddings by
two. Together with at most one nonunit embedding this proves
the theorem.
\end{proof}
\subsection{A unit coupling and a pole of the diagonal entry}
\label{sec:unit-k-pole}

\begin{theorem}\label{thm:unit-k-pole}
In a signed canonical chart with $7\mid m$, $m'=1/m$,
$k=h/m$ a unit at seven and $\nu(\tau)=-T<0$, the degree is at
most three. Both shifts may be arbitrary rationals.
\end{theorem}
\begin{proof}
Write $s=\nu(h)=\nu(m)\ge1$, $d=[K:\mathbb Q]$, and suppose $d\ge4$.
Exchange and invert to obtain the integral triple
$(1,k,\tau)/(\tau-mk^2)$ with symmetrizer entry $m$ and
$\gamma\equiv1$. The unit-letter count of
Theorem~\ref{thm:deep-reciprocal} applies verbatim. Since $\tau\ne1$,
at least $d-2$ embeddings have pattern (1). At such an embedding put
$v=1-y$, $w=\nu(v)$, $u=\nu(1+X)$, so $w=ku>0$.
For $h=M/N$ in lowest terms, $7\mid M$, $7\nmid N$, and
$(-X)^N=y^M$ by reducing the sign at this embedding. Thus
\[
 X=-(1-v)^h=-1+hvU,\qquad
 U=\sum_{i\ge0}\frac{(-1)^i}{i+1}\binom{h-1}{i}v^i.
\]

\emph{First lower bound on $w$.}
Write $k=p/q$ and $\tau=a/b$ in lowest terms. Put
$c=\operatorname{lcm}(q,b)$, so $c/q=7^T c_1$ with $c_1$ prime
to seven. The unit $\xi=v^q x^p$ satisfies
$\xi^{c/q}=\pm y^{ac/b}$ by (R). Taking principal units gives
$\eta^{7^T}=y^{ac/b}$ with $\eta$ the $c_1$-th power of the
principal part of $\xi$. Here $ac/b$ is prime to seven, so
$\nu(\eta^{7^T}-1)=w$. The ramification index $e$ is at most $24$
by (D24). Therefore $\nu(\eta-1)\ge1/24$, and the binomial
expansion gives $\nu(\eta^7-1)\ge7/24$. Every further seventh
power increases the valuation by one. In particular $w\ge7/24$,
and if $e\le6$ then $w\ge T+1/6$.

\emph{The first coefficient on the disc.}
Retain $J,K_{\rm sh},R_0,D_0,P_1$ from
Theorem~\ref{thm:deep-reciprocal} and set
\[
 G_J=J^2/2-1/24,\qquad
 G_K=(K_{\rm sh}-1/2)^2/2-1/24,\qquad
 \mu=\min(0,2\nu J,2\nu K_{\rm sh},\nu R_0).
\]
On the disc of radius given by $\nu(v)\ge\rho=7/24$, use the
Gauss valuation with $v$ of weight $\rho$. Then $U$ and $1/U$
both have Gauss valuation zero since
$\nu([v^i]U)\ge-\lfloor i/6\rfloor$. We claim that
\[
 \frac{P_1-rhvD_0^3}{\tau^3 U^3}
 =v^3\left(\frac{G_J}{U}-kG_K+
          \bigl(k(G_K-1/24)+R_0\bigr)v\right)
       +O(\nu_{\rm Gauss}>\mu+5\rho).
\]
For the finite polynomial verification subtract the displayed
principal part after multiplying by $\tau^3U^3$.
The $268$ remaining monomials
$h^\ell\tau^a k^f J^j K_{\rm sh}^b R_0^c v^i U^n$
have integral coefficients at seven, $a\le3$, $j+b+2c\le2$, and
\[
 7(i-5)+24(\ell+3-a)\ge3
\]
as checked by \path{anc/extension/zero/unit_k_pole.py}.
Since $s,T\ge1$, these inequalities give the asserted bound.

The nonsquare $12\bmod7$ gives
$\nu G_J=\min(0,2\nu J)$ and $\nu G_K=\min(0,2\nu K_{\rm sh})$.
If $\nu G_J=\mu$, the coefficient of $v^5$ in the principal part
is $G_J(h^2-1)/12$, of valuation $\mu$.
Otherwise if $\nu G_K=\mu$ the cubic coefficient has valuation
$\mu$, and in the remaining case the quartic coefficient does.
For $i\ge3$ we have
$i\rho-\lfloor i/6\rfloor>2\rho$, and the coefficient bound for
$U$ applies to $1/U$ by multiplication of series. All degrees
above five therefore have weight strictly greater than $\mu+5\rho$.
Strassmann's theorem gives at most five zeros. Since $X$ is
determined by $v$, this bounds the number of embeddings of
pattern (1) by five. In particular $e\le5$ at each such place,
whence
\[
 w\ge T+1/6\ge7/6,\quad
 u=s+w,\quad 1>k=\frac{w}{s+w}\ge\frac7{6s+7}.
\]

\emph{Height in a signed chart.}
Take $z=(-X)^a y^b$ with $aM+bN=1$, so $-X=z^M$, $y=z^N$.
This is a global unit by Proposition~10.4. At every embedding
of pattern (1) we have $z\equiv1$ and $\nu(1-z)=w$.
For a complex conjugate $Z$ we have
\[
 |1-Z^N|=|1-Z^M|^k |Z|^{N(\tau-mk^2)} .
\]
Put $\lambda=|\log|Z||$. If $|Z|<1$ put $L=N|\tau-mk^2|$,
and if $|Z|>1$ put $L=N|\tau-1|$. In either case, by factoring
out the highest powers in the latter case,
\[
 L\lambda\le -\log(1-e^{-N\lambda})-k\log(1-e^{-M\lambda}).
\]
On at least one of the two sides of the unit circle
$L\ge N(mk^2-1)/2$. If $m=7$, then $k\ge7/13$ and $k<1$,
so $N\ge3$ since $7\mid M$. Hence $L\ge3/2$ on the chosen side.
For $m=14$ we similarly have $N\ge2$ and $L\ge5/2$.
For $m\ge21$ we have $mk^2>6$ since for $s=1$,
$21(7/13)^2>6$, and for $s\ge2$,
$7^s(7/(6s+7))^2\ge49(7/19)^2>6$. Thus $L\ge5/2$
in this case as well.

Set $H=31/20$. Direct rational comparison gives
\[
 H^3(1-H^{-3})^2(1-H^{-7})^2>1,\qquad
 H^5(1-H^{-1})^2(1-H^{-7})^2>1 .
\]
Using $M\ge7$ and $k<1$, these inequalities imply
$\lambda<\log H$ on the chosen side. Since $z$ is a unit,
the sums of $\lambda$ on the two sides are equal. Thus
\[
 7^{7(d-2)/6}\le |N_{K/\mathbb Q}(1-z)|\le (2H)^d ,
\]
contrary to $d\ge4$ and $7^7>(2H)^{12}$.
\end{proof}
\subsection{A pole in the canonical lower entry}
\label{sec:nonunit-kpole}

\begin{theorem}\label{thm:nonunit-kpole}
Consider a real datum in the canonical chart
$\left(\begin{smallmatrix}1&-h\\-k&\tau\end{smallmatrix}\right)$
with symmetrizer entry $k/h$, $h,k>0$. Assume \textup{(D24)},
$D_A\ne0$ and $\lambda_2=\cdots=\lambda_6=0$. If
\[
 a=v_7(h)>0,\qquad l=-v_7(k)>0,
\]
there is no place of pattern \textup{(1)} above seven. The two
vector shifts and $\tau$ are arbitrary.
\end{theorem}

\begin{proof}
Suppose otherwise. Write $\nu(7)=1$, $v=1-y$, $w=\nu(v)>0$,
$Y=(1-v)/v$. As $X\equiv-1$, the real equation $|X|=|y|^h$
gives
\[
 X=-(1-v)^h=-1+hvU,\qquad
 U=\sum_{i\ge0}\frac{(-1)^i}{i+1}\binom{h-1}i v^i .
\]
Indeed clearing the denominator of $h$, prime to seven,
leaves a sign fixed by reduction, and the root in that residue
class is unique. We have $w\ge1/24$ and hence $u=\nu(U)>-1$
since $i/24-v_7(i+1)>-1$ for all $i\ge0$. Put
\[
 z=1/k,\quad d=l+u>0,\quad L=1+(\tau-1)v,\quad
 F=\max(0,-\nu(L)),\quad \delta=\nu(1-zUL).
\]
We claim
\[
 \min(F,d)\le l,\qquad
 \delta>0\ \Longrightarrow\ d\in\{l-1/7,l\}.
\]
If $v_7(\tau)\ge-l$ then $F<l$. If also $\delta>0$, we
have $F=d<l$, so $u<0$. For $w\ge1/6$ every term of $U$
is integral, and for $1/24\le w<1/6$ the uniquely lowest term
has index six and valuation $6w-1$, as $\binom{h-1}6$ is a unit.
Thus $F=d=l+6w-1$ and $F=-v_7(\tau)-w$, forcing
$w=1/7$, $d=l-1/7$.

If $v_7(\tau)<-l$, write $k=p/q$ and $\tau=A_0/B_0$
in lowest terms and $b=\operatorname{lcm}(q,B_0)$.
The second real equation gives
\[
 (v^q x^p)^{b/q}=\pm y^{A_0b/B_0}.
\]
The exponent on the right is a unit at seven, whereas
$7\mid b/q$. Taking principal parts of these local units
shows that $y^{A_0b/B_0}$ is a seventh power of a principal
unit in the local field. Such a unit differs from one by
valuation at least $1/24$ by \textup{(D24)}, and its seventh
power by valuation at least $7/24$. Hence $w\ge7/24>1/6$,
so $U\equiv1$ and $d=l$. This proves the claim.

In the Gaussian expansion substitute
\[
 w_1=W/\sqrt{khv},\qquad w_2=\sqrt{hv/k}\,V,\qquad
 \sqrt\varepsilon\longmapsto\sqrt{hv/k}\sqrt\varepsilon .
\]
This multiplies $\lambda_j$ by $(hv/k)^j$ and gives Hessian
and covariance
\[
 H=\begin{pmatrix}zU&-1\\-1&L\end{pmatrix},\qquad
 H^{-1}=\frac{-1}{1-zUL}
 \begin{pmatrix}L&1\\1&zU\end{pmatrix}.
\]
Put $c=(l+d)/3$. If $\delta\le0$, a $VV$ pair has valuation
at least $d$, a mixed pair has nonnegative valuation, and
a $WW$ pair has valuation at least $-\min(F,d)$. If
$\delta>0$, the three valuations in that order are
$d-\delta,-\delta,-d-\delta$.

Remove the two linear terms of order one, including the
Bernoulli terms, by translating the Gaussian by
$-(A,J)\sqrt\varepsilon$. Completing the square affects only
the first logarithmic coefficient apart from this translation.
The proof allows arbitrary means $A,J$. Write
$P=-\nu(A)$, $R=-\nu(J)$, with the usual convention at zero.
For a vertex of order $n$ and Bernoulli index $i$, write
$r=n-2i+2$ for its degree and use the polynomials $P_t$ of
Lemma~\ref{lem:zero-tables}. Apart from the common numerical
coefficient $-\mathsf B_i(-1)^r/(i!r!)$, the two vertices
before translation have respective coefficients
\[
 (hv)^{i-1}z^{n-i+1}P_{n-i}(X),\qquad
 v^{n-i+1}P_{n-i}(Y).
\]
The second is integral, with residue $(n-i)!$ by the leading
coefficient of $P_{n-i}$. For $n>i$ the first has valuation
\begin{equation}\label{eq:kpole-first}
 (r-2)l+d+i(a+l+w),
\end{equation}
since $P_t(-1+T)=(-1)^tT+O(T^2)$ for $t>0$.
The terms $n=i$ are the removed linear term and a constant
contributing only to order one.

We use connected Wick pairings of the translated vertices,
as obtained by taking the logarithm. If $q$ legs of a vertex
are replaced by the mean, its order is $n+q$. In coefficient
$j$ the total $Q$ of replacements is at most $j+1$. Indeed
the remaining legs must supply at least $N-1$ pairs on
$N$ vertices, so $2j-2Q+2N-2\sum i\ge2N-2$.
A vertex with $q=j+1$ must have $n=j-1$, $i=0$, $r=q$ and
be the sole vertex.

Here are the numerical denominator details for this translated
expansion. Through $j=4$ all the pairing sums for fixed vertex
multiplicities and replacements are integral. Through $j=6$
they lose at most one at seven. In $j=5$ the only possible
losses come from the single constant $i=6$, or a pair of
degree-seven vertices of order five without replacements.
To see this, use the orbit argument of
Lemma~\ref{lem:zero-expansion} on connected pairings. The
factorial denominator after translation is $q!(r-q)!$.
A factor seven from $q!$ first occurs at $j=6$ for the
isolated vertex with seven replacements. A factor from
$(r-q)!$ is cancelled once by cycling seven remaining legs,
and at most two factors in total can occur through $j=6$,
including those from repeated vertices. If at least seven
vertices coincide they must have order one, so are unreplaced
cubics. Cycling seven of these again acts freely since they
have an odd total number of legs. These operations preserve
connectedness and the numbers of each kind of pair.

\emph{The range $\delta\le0$ or $0<\delta<2c-d$.}
Put $D=\min(F,d)/2$ if $\delta\le0$, and
$D=(d+\delta)/2$ otherwise. In both cases $D<\min(c,l)$.
For the second case use $2c-d<d$ since $2d>l$.
Thus the $WW,WV,VV$ pair valuations are bounded below by
$-2D,-D$ and a strictly positive number respectively.
Before counting the numerical denominators, subtract $D$
from the valuation bound for each first-coordinate leg that
remains after translation. This gives the following lower
bound per first vertex for $q\le3$.
\[
 l+d-qP-(3-q)D .
\]
For $r\ge3$ this follows from \eqref{eq:kpole-first} since
$l>D$. For $r=2,1,0$ one uses $i\ge3-r$ and $a+w>0$.
Equality at $q=3$ requires a fully replaced cubic. For
$q\ge3$ the bound is
\[
 E_{q-1}=(q-2)l+d-qP ,
\]
with equality only for $r=q$, $i=0$. Each second vertex
has bound $-qR$, and an actual $VV$ pair gives a strict gain.

Put $\xi=\max(0,R,P-c)$. Since $D<c$,
the first bound for $q\le3$ is at least $-q\xi$ and is
strict for $q<3$. Suppose $\xi>0$. In order two, valuation
$-3\xi$ can be attained only by an isolated fully replaced
cubic. Both cubic coefficients attain their respective bounds
and the vanishing forces $R=P-c=\xi$. In order three the
second quartic has valuation $-4\xi$, and the first quartic
has valuation
\[
 E_3=-4\xi+(2l-d)/3.
\]
All other terms have valuation greater than $-4\xi$, since
a pure second graph with more than one vertex has a $VV$
pair and a fully replaced first vertex would be isolated.
Thus $d=2l$ is necessary. In this case the same argument
in order four leaves only the two fully replaced quintics
at valuation $-5\xi$. Write $t=zA/J$ and $b=U/z$, now units.
For $j=2,3,4$ the isolated terms are
\[
 -\frac{z^j P_{j-1}(X)A^{j+1}/(hv)
       +v^jP_{j-1}(Y)J^{j+1}}{(j+1)!}.
\]
Dividing by $J^{j+1}$ and reducing gives
$bt^3=1$, $-bt^4=2$, $bt^5=6$ in the residue field.
These imply $t=-2$ and $t^2=6$, a contradiction.

Consequently $R\le0$, $E_2\ge0$. If $P\le l$ all $E_j$
for $j\ge2$ are nonnegative. If $P>l$, they strictly
decrease. In that case $E_3,E_4\ge0$ as well, since at
the first negative value the sole term with negative valuation
would be the isolated first vertex with $j+1$ replacements.

In order five the isolated second constant of index six
has valuation exactly $-1$, since
$\mathsf B_6=1/42$ and $v^5P_4(Y)\equiv24$.
The analogous first constant has greater valuation.
So do the two degree-seven vertices, since they have no
replacements and either a first vertex or a $VV$ pair.
The only remaining possibility for cancellation is the
first isolated vertex with six replacements, of valuation
$E_5$. Hence $E_5=-1$, so $P>l$ and $E_6<-1$.
In order six the isolated first vertex with seven replacements
now has valuation $E_6-1<-2$ by its factorial. Every other
term has valuation at least $-2$, since $Q\le7$ permits at
most one vertex with six replacements and the numerical
loss is at most one. This contradicts the final vanishing.

\emph{The range $\delta>0$, $\delta\ge2c-d$.}
Here $l-1/7\le d\le l$. Put
\[
 D=(d+\delta)/2,\qquad t=3D-l-d\ge0 .
\]
In an algebraic extension, rescale $W,V$ by factors of
valuations $-D,-t/3$ respectively, and $\sqrt\varepsilon$
by a factor of valuation $t$. That is, substitute the new
variables times those factors in the vertices and use the
correspondingly transformed Gaussian. The $WW$ variance is
now a unit, while $WV,VV$ have valuations
$(2d-l)/3,2(2d-l)/3$, both positive.
Again denote the new means by $A,J$.

The first coefficient bound \eqref{eq:kpole-first} before
mean replacement becomes
\[
 (r-3)\delta+i(a+l+w+2t).
\]
This is zero for the cubic, and positive for all remaining
first vertices, omitting the constant of order one as above.
Indeed $a+l+w+2t>\delta$ since $\delta=(2t+2l-d)/3$.
The corresponding second bound is
$(2(r-3)/3+2i)t$. Thus for $t>0$ only the two cubics
survive on reduction through order four. For $t=0$ all
second coefficients are integral through that order after
the pairing sums, and the isolated second terms of degree
$j+1$ have coefficients $-1/(j(j+1))$ on $J^{j+1}$ for
$j=2,3,4$ after reduction.

If one of the new means has a pole, the cubic terms in order
two force equal positive pole orders. In orders two through
four the top homogeneous forms must therefore vanish modulo
seven at the resulting nonzero ratio of means. The first
contributions are
\[
 K_j p^{j-1} S^{j-2} A^{j+1},\qquad
 (K_2,K_3,K_4)=(-1/6,1/8,-1/8),
\]
where $p/6$ is the reduced first cubic coefficient and $S$
the reduced $WW$ variance. These follow by contracting
$j-1$ cubic vertices on a tree, as in
Lemma~\ref{lem:singular-shift-edges}. For $t>0$ no second
contribution remains in order three, which is impossible.
For $t=0$ only the isolated second terms can contribute
since all pairs involving $V$ vanish on reduction.
Taking the product of orders two and four divided by the
square of order three would then give
$4/3=6/5$ in characteristic seven, also impossible.

Both means are thus integral. If $t>0$, the second cubic
now contributes only its translated constant in order two.
For orders three and four, vanishing would force a common
zero of the scalar cubic logarithms $L_3,L_4$ of
Section~\ref{sec:singular-shift}, excluded there.
If $t=0$, multiply order five by seven and reduce.
Only the second constant of index six survives. The pair
of degree-seven vertices has either a first vertex of
positive valuation or a $VV$ pair of positive valuation.
The constant is nonzero as computed above, giving the
last contradiction.
\end{proof}
\subsection{Proof of the main theorem}\label{sec:complete-proof}

\begin{proof}
For $7\nmid m$ apply Theorem~\ref{thm:all-prime}. The degree
bound in this range follows from the same list, or from
Theorem~\ref{thm:deg} and the proof of Theorem~\ref{thm:all-prime}.
Suppose $7\mid m$ and the sum is modular. By
Theorem~\ref{thm:bounded-new} we may assume $\beta\ne0$.
If the four letters are units at every place above seven,
Theorem~\ref{thm:all-units} applies. Otherwise fix a place
above seven with a nonunit letter.

By Proposition~10.1 the matrix belongs to at least one of the
five loci. Use Proposition~10.3 in the order $E_2,E_3,E_4,E_5,E_1$.
Proposition~10.4 gives pattern~(1) or pattern~(2). In the latter
case $\tau=1$. Exchange the two coordinates so that the chosen
place has pattern~(1). This stays within the table. Indeed the
two rows $E_2,E_3$ are exchanged when $\alpha=\gamma=1$, and
the two rows $E_4,E_5$ when $\Delta=\alpha=\gamma$. The final
row has $\tau-1=\gamma/(\alpha-1)\ne0$.

If the symmetrizer entry is now $m$, apply Lemma~12.10.
The reciprocal move interchanges the two positive valuations
of pattern~(1), so that pattern is retained. We obtain
\[
 m'=1/m,\qquad A'=\begin{pmatrix}1&-h\\-k&\tau\end{pmatrix},
 \qquad k=h/m>0,\qquad a=v_7(h)>0 ,
\]
the last inequality by Lemma~\ref{lem:heightzero}.
The transformations in Section~9 and Lemma~\ref{lem:six-moves}
preserve the field and the real equations with absolute values.
The new determinant $D_A$ is nonzero, the first coefficient
is rational and the coefficients of orders two through six
vanish. The degree bound \textup{(D24)} holds in every chart.

For clarity, the possible values of $k$ and the signs of
$X=x/(1-x),y$ after these moves are as follows. The row refers
to the chart after any exchange and before the reciprocal move.
\[
\begin{array}{c|ccc}
 &k&\tau&(\operatorname{sgn} X,\operatorname{sgn} y)\\\hline
E_2&-1/(m\beta)&1-(\gamma-1)/(m\beta^2)&(-,-)\\
E_3&-\beta&\alpha &(+,+)\\
E_4&\beta/\alpha&\gamma/\alpha &(+,+)\\
E_5&\beta/(\alpha-1)&(\gamma-1)/(\alpha-1)&(-,-)\\
E_1&-\beta/(\alpha-1)&\Delta/(\alpha-1)&(+,-)
\end{array}
\]
These formulas follow from Table~\ref{n56:tab:words} and
$(X^*,y^*)=(-y,-X)$. For $E_5$ one uses
$\gamma(\alpha-1)=m\beta^2$.

There are three possibilities for $v_7(k)$.
\begin{enumerate}[label=(\roman*)]
\item If $v_7(k)>0$, then $a>v_7(m)$. Apply
Theorem~\ref{thm:deep-reciprocal}.
\item If $v_7(k)=0$ and $\tau$ has a pole, apply
Theorem~\ref{thm:unit-k-pole}. For integral $\tau$ the two
positive rows are covered by Theorems~\ref{thm:e3-disc}
and~\ref{thm:e3-poles}. The two negative signs or the mixed
signs give the signed charts of Section~\ref{sec:e3-signed},
covered by Theorems~\ref{thm:e3-signed} and~\ref{thm:e3-poles}.
\item If $v_7(k)<0$, Theorem~\ref{thm:nonunit-kpole} excludes
the chosen place of pattern~(1).
\end{enumerate}
In every possible case $[K:\mathbb Q]\le3$.
Theorem~\ref{thm:bounded-new} gives the asserted list and its
converse. No restriction on the denominators of the shifts
has been used in the conclusion.
\end{proof}

\section{Nonintegral ratios of the two steps}\label{sec:fractional}
Let $d_1<d_2$ be positive integers and put $m=d_2/d_1$. For
$D=\operatorname{diag}(1,m)$ use the normalization
\[
 A=\begin{pmatrix}\alpha&\beta\\m\beta&\gamma\end{pmatrix},
 \qquad b=(d_1 B,d_2 C),\qquad c_0=d_1 c .
\]
The matrix $AD$ is symmetric positive definite and
$\alpha,\beta,\gamma,B,C,c$ are rational. We use the same
modularity convention as in Section~\ref{n59:sec:set}. The original sum is
\[
 \sum_{i,j\ge0}
 \frac{q^{d_1(\alpha i^2/2+m\beta ij+m\gamma j^2/2+Bi+mCj+c)}}
 {(q^{d_1};q^{d_1})_i(q^{d_2};q^{d_2})_j}.
\]
Its distinguished point $(x,y)\in(0,1)^2$ satisfies
\[
 1-x=x^\alpha y^\beta,\qquad 1-y=x^{m\beta}y^\gamma .
\]
Write $K=\mathbb Q(x,y)$ and call $x,1-x,y,1-y$ the four letters.

\begin{theorem}\label{thm:frac-final}
Suppose $d_1\nmid d_2$. The sum is modular if and only if
$\beta=0$ and it is a product
\[
 f_{\alpha,B,c_1}(q^{d_1})f_{\gamma,C,c_2}(q^{d_2}),\qquad
 c_0=d_1c_1+d_2c_2,
 \qquad f_{a,u,v}(q)=\sum_{n\ge0}\frac{q^{an^2/2+un+v}}{(q;q)_n},
\]
where the two triples are chosen independently from
\[
 \left(2,0,-\tfrac1{60}\right),\
 \left(2,1,\tfrac{11}{60}\right),\
 \left(1,0,-\tfrac1{48}\right),\
 \left(1,\pm\tfrac12,\tfrac1{24}\right),\
 \left(\tfrac12,0,-\tfrac1{40}\right),\
 \left(\tfrac12,\tfrac12,\tfrac1{40}\right).
\]
There are $49$ ordered data for each fixed pair of steps. Their
distinguished fields are contained in $\mathbb Q(\sqrt5)$.
\end{theorem}

\subsection{Normalization and coefficient conditions}
The change of variable $Q=q^{d_1}$ gives the normalized sum with
steps $(1,m)$. By \cite[Lemma~1.1 and Theorem~1.2]{HB24} this
preserves modularity and a modular datum satisfies
$[K:\mathbb Q]\le24$, denoted by \textup{(D24)}. This result
allows every rational $m\ge1$. We use it before any signed
changes of chart. For $q=e^{-\varepsilon}$ the normalized variable is
$Q=e^{-d_1\varepsilon}$. Thus the order-$j$ coefficient in the
original expansion is $d_1^j$ times the normalized coefficient.
Thus Section~2, applied using the integer steps in
\cite[Theorem~2.1]{Miz}, gives
\[
 \lambda_1=c+(1+m)/24,\qquad
 \lambda_2=\cdots=\lambda_6=0.
\]
The chart identities through order six in Lemma~F.9 preserve
these vanishing conditions and the rationality of the first
coefficient. A transformation of the distinguished point will
only be used to transport necessary conditions.

In particular reflection replaces $A$ by $A^{-1}$ and $(x,y)$
by $(1-x,1-y)$, with an invertible rational change of the shifts.
After normalization the initial ratio is assumed to be
nonintegral and greater than one throughout. Both reduced steps
then exceed one. The ratio and its reciprocal are both nonintegral.

\subsection{Diagonal and multiplicatively dependent cases}
Theorem~E.7 gives $[K:\mathbb Q]\le3$ on the diagonal
for rational $m>1$. The proof of Proposition~E.9 computes its
forty ideals with $m$ an indeterminate and inverts $m$ only.
In the remaining half-letter pair the exceptional branch
requires
\[
 (m^2-4)(m^2-1)(m^2+1)(4m^2-1)=0 .
\]
This leaves no exception in our range. The scalar is fixed by the
first coefficient, giving exactly the products in
Theorem~\ref{thm:frac-final}.

\begin{proposition}[Dependent points]
For this proposition allow every rational $m>1$. Suppose $\beta\ne0$ and let $x,1-x$ be
multiplicatively dependent. If the datum is modular, then $m=2$.
\end{proposition}

\begin{proof}
The Nahm equations put all four positive letters in a group of rank
one. Write them as $v^r,v^s,v^p,v^q$, respectively, in the order
$x,1-x,y,1-y$, with $0<v<1$ and $\gcd(r,s,p,q)=1$.
If any two powers in a complementary pair coincide, that coordinate
is $1/2$. Unequal exponents in the other pair would make $v$ a
unit, so both coordinates are $1/2$ and Theorem~E.10 applies.

Otherwise the reciprocal-polynomial argument of Theorem~E.13
through the comparison of the two trinomials uses no degree
restriction. It gives either the same unordered pair twice or
the crossed pairs $(1,5),(2,3)$. In the latter case $v^3+v^2=1$.
In the former the pair is coprime, so the residual reciprocal
factor divides $T^2-T+1$ as in that theorem. In degree at most
three the larger exponent is therefore at most five. Dividing
$T^j+T^i-1$ by $T^2-T+1$ when possible for $1\le i<j\le5$,
$\gcd(i,j)=1$, leaves just $(1,2)$ in degree two and
$(1,3),(2,3),(1,5)$ in degree three. The golden case is
Theorem~E.11. The two cubic fields thus give $2+8=10$ ordered
choices after reflection, as in Proposition~E.12.

In degree at least four the two coordinates are equal or
complementary. The first-coefficient obstruction of Theorem~E.13
remains nonzero because its weight factors are $m(m+1)^2$ and
$m(m-1)^2$, respectively. Hence the degree is at most six and
the sixteen choices of that theorem suffice. The coefficient
matrices in both cases are formed with $m$ indeterminate.

Write $m=a/c$ in lowest terms, $a>c>0$. A solution forces all
maximal minors of the corresponding matrix $M(T)$ over
$\mathbb Z[T]$ to vanish at $a/c$. In particular, for the three
selected minors $E_i(T)$, Gauss's lemma gives $cT-a\mid E_i(T)$
over $\mathbb Z[T]$. Take $\theta^2+\eta\theta+1=0$ with the
choice $\eta\in\{0,1,-1\}$ in Proposition~E.12 and $\eta=0$ in
Theorem~E.13. The same integer norms as in those proofs give
\[
 a^2+\eta ac+c^2\mid G,\qquad
 G=\gcd_{1\le i\le3}\left|N_{\mathbb Q(\theta)/\mathbb Q}
                  (E_i(\theta))\right|>0 .
\]
The Gaussian or Eisenstein ring $\mathbb Z[\theta]$ is Euclidean.
Primitivity excludes inert primes from $a-c\theta$, allows at most
one copy of the ramified prime and permits only one prime over
each split prime. For a split prime $\ell^e\Vert G$ take $1$ or
either conjugate of $\pi^j$, $1\le j\le e$, where $N(\pi)=\ell$.
Multiply the choices, including all units and the allowed ramified
factor, and keep $a>c>0$.

At each test prime $l$ keep $a/c$ only if $l\mid c$ or
$M(a/c)$ has less than full column rank modulo $l$. The table
counts products before the inequalities, then survivors after the
inequalities and the six primes from $29$ to $47$, then after each
additional prime.
\[
\begin{array}{c|r|r|rrr}
\text{degree}&\text{columns}&\text{products}&29\text{--}47&11&13\\\hline
3&205&10\,358\,783\,184&23&8&0\\
4\text{--}6&145&3\,430\,064&0&0&0
\end{array}
\]
The program \texttt{fractional\_dependent.py} checks the determinants
and the table. To enumerate large products it splits the factors into
two lists $L,R$. At primes coprime to all allowed norms, a product
$uv$ with $u\in L$, $v\in R$ represents an allowed projective residue
$z$ precisely when $v$ represents $\overline u z$, since
$\overline u u$ is a nonzero scalar. Grouping $R$ by these residues
therefore implements the same tests without loss.

For a direct count let $d=4-\eta^2$, $p_0=2$ for $d=4$ and
$p_0=3$ for $d=3$, and let $b_0$ be $4$ or $6$, respectively.
The number of products before the inequalities is
\[
 b_0\,2^{\mathbf{1}_{p_0\mid G}}
 \prod_{\substack{\ell^e\Vert G\\ \ell\equiv1\pmod d}}(2e+1).
\]
For example, the family \texttt{c2\_23\_51} contributes
\[
 6\cdot2\cdot13^2\cdot3^2\cdot11\cdot7\cdot3\cdot5
 \cdot3\cdot49\cdot3=9\,296\,747\,460.
\]
Of these, $15$ pass through $47$, six pass the test at $11$
and none pass at $13$. For every family the transcript
\path{checks/fractional_dependent.txt} gives $G$ in decimal,
its complete prime factorization and the factors of the count.
The program verifies the primality of the factors, their product
and the three selected determinant norms.

An independent enumeration in \path{fractional_recount.py}
uses coordinates $(T,U)=(2a+\eta c,c)$ for
$(T-U\sqrt{-d})/2=a-c\theta$. It finds split generators by
Cornacchia's algorithm and constructs the matrix coefficients
from the equations of Appendix~E in a different monomial order.
For each prime the product of two projective classes is
\[
 [T:U]\,[R:S]=[TR-dUS:TS+UR].
\]
The pair on the right cannot vanish modulo the prime, since
the partial products use disjoint sets of rational primes and
their product is primitive. The class $[T:U]$ of a product
gives the ratio $(T-\eta U)/(2U)$ if $U\ne0$, and otherwise
passes that prime automatically. The second program marks all
allowed pairs of row and column classes under this multiplication
and intersects the resulting sets of columns. For all $26$ families
it gives the same counts and the same pairs $(a,c)$ at both
intermediate stages. This excludes every family in degree at
least three.
\end{proof}

\subsection{Independent points and the two kinds of nonunit places}
Put $\delta(u)=u\wedge(1-u)$ in the exterior square of
$K^\times\otimes_{\mathbb Z}\mathbb Q$. The two equations give
\[
 m\delta(x)+\delta(y)=0.
\]
Assume henceforth in the arithmetic classification that
$\delta(x)\ne0$. Thus $\beta\ne0$, and the rational
multiplicative spans of $(x,1-x)$ and $(y,1-y)$ coincide.
We call this two-dimensional space the common plane.

\begin{proposition}
Let $x,y\in\mathbb Q\cap(0,1)$ with $\delta(x)\ne0$ satisfy
$m\delta(x)+\delta(y)=0$ for a rational number $m>1$.
Then $m\in\{2,3,6\}$.
\end{proposition}

\begin{proof}
Write $x=a/c$, $1-x=b/c$ in lowest terms, and similarly for
$y=a'/c'$.  In the prime basis the support of $\delta(x)$ is
the complete multipartite graph on the nonempty prime supports
of $a,b,c$. The absolute coefficient on an edge is the product
of the two corresponding prime exponents. Thus $x$ and $y$ have
the same parts. On each part the exponents for $y$ are those
for $x$ multiplied by a constant $\rho_i>0$, as is seen by
fixing one prime in a different part. Moreover $\rho_i\rho_j=m$
for $i\ne j$.

With three parts every $\rho_i=\sqrt m>1$. Comparing the largest
members of the two triples gives $c'=c^{\sqrt m}$, which contradicts
$a^{\sqrt m}+b^{\sqrt m}<(a+b)^{\sqrt m}$.

With two parts exactly one of $a,b$ equals $1$, and likewise
for $a',b'$. The consecutive pairs $(c-1,c)$ and $(c'-1,c')$
are powers of the same two bases $2\le g<h$, neither a perfect
power. Indeed, on each part divide the exponent vector by the
gcd of its entries to obtain the common primitive vector. For a
pair consisting of $g^i$ and $h^j$ the product $ij$ measures the
absolute size of the exterior product relative to the primitive
vectors. Thus the second product equals $m$ times the first and
the pairs are distinct.

By Mih\u{a}ilescu's theorem \cite{Mih} every such pair except $(8,9)$ has
$i=1$ or $j=1$. If $i=1$ then $h^j=g+1$, forcing $j=1$ as well.
Hence all ordinary pairs contain $h$. Two distinct ordinary pairs
require $g^u=h-1$, $g^v=h+1$ with $v>u\ge1$. Then
$g^u(g^{v-u}-1)=2$, so $g=2$ and $h=3$. The exceptional pair
$(8,9)$ also gives these bases. The only pairs are now
$(2,3),(3,4),(8,9)$ with exponent products $1,2,6$. Their ratios
greater than one are $2,3,6$.
\end{proof}

Suppose a letter is a nonunit. Lemma~21.3 uses only the valuation
equations. It shows that the common plane contains a unit of infinite
order unless, after reflection if necessary, $\alpha=\gamma=1$,
$\beta<0$, and both kinds of places $E_2,E_3$ occur. Here the two
kinds are poles of $x$ and poles of $y$, respectively.

\begin{proposition}\label{prop:frac-both}
In this exceptional case, for $[K:\mathbb Q]\le3$ there are
exactly six possible points before reflection. Each has degree three
and $\lambda_2\ne0$ for every rational vector shift.
\end{proposition}
\begin{proof}
Write $-\beta=M/N$ and $-m\beta=P/Q$ in lowest terms. Then
\[
 m=\frac{PN}{QM}>1,\qquad NQ>MP,\qquad N>M.
\]
The valuation table gives $x^{-1},y^{-1}$ integral. Since
$(x^{-1}-1)^N=(y^{-1})^M$ and
$(y^{-1}-1)^Q=(x^{-1})^P$, B\'ezout gives positive real algebraic
integers $t,u>1$ satisfying
\[
 x^{-1}=u^Q=1+t^M,\qquad y^{-1}=t^N=1+u^P .
\]
Both $t,u$ are nonunits. Each generates $K$. The equation
\[
 F(T)=(T^N-1)^Q-(1+T^M)^P=0
\]
has a unique simple root above one, since the logarithmic
derivative of $(T^N-1)^Q/(1+T^M)^P$ exceeds $(NQ-MP)/T$ there.
The triangle inequality bounds the modulus of every conjugate
of $t$ by $t$. Interchanging $(M,N,P,Q)$ with $(P,Q,M,N)$ gives
the same assertion for $u$. Both are therefore at least $2^{1/3}>5/4$
by the norm. In particular
\[
 \tfrac15<(NQ-MP)\log t
 =-Q\log(1-t^{-N})+P\log(1+t^{-M})
 \le \frac{P+Q}{t^M-1}.
\]
Put $W=1+t^M=u^Q$. This gives $W<2+5(P+Q)$.

\paragraph{A uniform exponent bound.}
At a prime of $t$ above $p$ take the integral valuation $v$
with $v(p)=e\le3$. For $V=1+t^M$ we have
\[
 N v(t)\le v(V^{2P}-1)\le v(V^j-1)+e\,v_p(2P).
\]
Indeed $V^{2P}=(1-t^N)^{2Q}$. For the second inequality take
$j=4$ if $p=2$, $j=3$ if $p=3$, and $j=1$ otherwise.
If $M\ge2$ one can take $j=2$ for $p=2$ and $1$ otherwise.
A $p$th power takes a positive depth $b$ to at least
$b+\min((p-1)b,e)$ by the binomial formula. Thus $v(V^j-1)>e/(p-1)$. Above this threshold each further
$p$th power adds exactly $e$, and powers prime to $p$ preserve
depth. If the $p$-part of $2P$ is smaller than $j$, monotonicity
suffices.

The binomial theorem gives
$|\sigma(V^j-1)|\le (1+t^M)^j-1$ for every embedding $\sigma$.
Taking the norm and using $p^{v(V^j-1)}\le|\operatorname{N}(V^j-1)|$
now gives the first of the two inequalities
\[
 2^N\le(2P)^3 W^{J(M)},\qquad
 2^P\le(2N)^3 (1+W)^{J(Q)},\qquad
 J(a)=\begin{cases}12&a=1,\\6&a\ge2.\end{cases}
\]
For the second, use a prime of $u$ and
$(1-u^Q)^{2N}=(1+u^P)^{2M}$ with $V=1-u^Q$.
If $M\ge4$ the initial depth is already above the threshold,
giving $2^{N-M}\le(2P)^3$. Likewise if $Q\ge4$ and $P>Q$,
then $2^{P-Q}\le(2N)^3$.

For $R=\max(N,P,Q)$ we have
$2^R\le(2R)^3(3+10R)^{12}$, using $2^Q\le W^3$ as well.
This fails at $192$ and the ratio of the right side to the left
decreases thereafter by logarithmic differentiation. Thus
$R\le191$. Since $2^M\le(W-1)^3$ and $W<1912$, we get
$M,Q\le32$.

\paragraph{Exact factorization.}
The program \texttt{two\_primes.py} enumerates these bounds,
tests the displayed inequalities and checks both positive roots
against $5/4$. It obtains a sharper upper bound for $W$ by
bracketing $t$ between consecutive multiples of $1/4$ using the
sign of $F$, and repeats the estimates. Among the resulting
$1\,358$ polynomials it selects the monic irreducible factor
negative at $1$. Indeed, $F(1)=-2^P<0$ and $t$ is the unique
simple root above one. Every monic factor without a root above
one is positive at one, by continuity and the sign at infinity.
Thus the selected factor is the minimal polynomial of $t$.
The seven factors of degree at most three are
\[
\begin{array}{c|c|l}
(M,N,P,Q)&m&\text{factor}\\ \hline
(1,2,4,3)&8/3&T^3-3T^2+2T-2\\
(1,2,5,3)&10/3&T^3-4T^2+T-2\\
(1,2,5,4)&5/2&T^3-4T^2+6T-5\\
(1,2,7,4)&7/2&T^3-5T^2+3T-7\\
(2,3,1,1)&3/2&T^3-T^2-2\\
(3,4,1,1)&4/3&T^3-2T^2+2T-2\\
(1,5,4,3)&20/3&T^3-T-1
\end{array}
\]
The additional check in \texttt{two\_primes\_independent.py} also
recovers the six nonunit roots without factoring $F$. It brackets
$t$ between consecutive multiples of $2^{-26}$. The nonzero constant
term $c$ of its minimal polynomial divides $2$ for odd $Q$ and $P$
for even $Q$, using $F$ or $F/T^M$ at zero. A quadratic trace must
equal $t+c/t$. For a cubic $T^3-aT^2+bT+c$ one has $|a|\le3t$ and
$b=at-t^2-c/t$. Enumerating the integers in these intervals and
checking exact divisibility gives the same six factors.
The last polynomial in the table has a unit root. For the first six both $t$ and $1+t^M$
have absolute norm greater than one. The equations for $x,y$
follow from $F(t)=0$ and positivity. The three rational coordinates
of $\lambda_2$ have no common zero, by the rank test below
modulo $1009$ applied in the basis $1,t,t^2$.
\end{proof}

\subsection{Independent quadratic points}
In degree two the common plane contains a unit of infinite
order by Lemma~21.3 and Proposition~K.4. Since the unit rank is
one, the finite divisor map on this plane has rank one.
For each finite place the valuation pair of $x,1-x$, if nonzero,
lies on one of the lines $u=0$, $v=0$, $u=v$. All such pairs lie
on the same line. Hence one of $x$, $1-x$, $x/(x-1)$ is a unit.
The same holds for $y$. Invert these anharmonic transforms if
needed to give absolute values greater than one and write them as
$U=\epsilon e^a$, $V=\epsilon' e^b$, with $e>1$ the fundamental
unit, $\epsilon,\epsilon'\in\{\pm1\}$ and $a,b>0$.
The divisors of $1-U$ and $1-V$ are nonzero and proportional.
Coincident units would give equal absolute boundaries and $m=1$.
The bounds in \cite[Proposition~29.3 and the proof of
Theorem~29.1]{HB}, used in Proposition~E.8, depend only on this
proportionality for distinct units. They give $e<13$ and exponent
bounds $48$ for sign $+$ and $24$ for sign $-$.

Here is a trace calculation of all four groups in Proposition~E.8.
Take $\nu=\pm1$ and $1\le T<13+\nu/13$ with $T^2-4\nu$ positive
and nonsquare. Keep the least $e=(T+\sqrt{T^2-4\nu})/2$ in
each of the $17$ fields. This removes repetitions due to
nonfundamental generators before counting the pairs. Put
$L_0=2$, $L_1=T$ and
$L_{j+2}=TL_{j+1}-\nu L_j$. Then
\[
 |N(1-U)|=|1-\epsilon L_a+\nu^a|=D^k>1
\]
with $D$ the unique integer base greater than one that is not a perfect power. Proportional divisors
require a common base $D$ by taking norms. Pair units in the same
field with the same $D$, writing $|N(1-V)|=D^\ell$. Of $368$
unordered pairs, exactly $17$ satisfy
\[
 D^{k\ell}\mid
 \operatorname{Tr}\bigl((1-U)^\ell(1-\overline V)^k\bigr).
\]
Indeed, this tests integrality of the trace of $(1-U)^\ell/(1-V)^k$,
whose norm is $\pm1$, so it is equivalent to the quotient being a
unit. The numerator trace is computed by the binomial theorem and
$\operatorname{Tr}(e^i\overline e^{\,j})=
\nu^{\min(i,j)}L_{|i-j|}$. The passing pairs are exactly the
pairs within rows of the following table. Put $\varphi=(1+\sqrt5)/2$.
\[
\begin{array}{c|c|l|l}
 e&D&(\epsilon a,k)&ak\\\hline
 1+\sqrt2&2&(-1,1),(1,1),(2,2),(-2,3),(4,5)&1,1,4,6,20\\
 2+\sqrt3&2&(1,1),(-2,4)&1,8\\
 \varphi&2&(-3,2),(3,2),(6,4)&6,6,24\\
 \varphi&5&(-2,1),(4,1),(-10,3)&2,4,30
\end{array}
\]
Fix a reference $U_0$ with norm exponent $k_0$ in a row.
The unit quotient gives
$k_0[1-U]-k[1-U_0]=j[e]$ for some integer $j$ in the
rational multiplicative space. Taking the exterior product with
$[U]=a[e]$ gives the last column up to a common factor,
since anharmonic transforms preserve the boundary up to sign.
Thus $m=b\ell/(ak)$. The only nonintegral ratios above one
are $6/4$, $20/6$ and $30/4$.
The integer trace calculation is reproduced by
\path{boundary_recount.py}.

The program \texttt{fractional\_quadratic.py} repeats the
enumeration in Proposition~E.8, checking both complements for
each coordinate. Each ratio gives four orientations, of which
two have the required symmetry and positivity. They are a
reflection pair in each row. Representatives are
\[
\begin{array}{c|c|cc|ccc}
m & e & x & y &\alpha&\beta&\gamma\\\hline
3/2&1+\sqrt2&2e-4&(e+1)/4&6&4&5\\
10/3&1+\sqrt2&(e+1)/4&12e-28&11&6&12\\
15/2&\varphi&3e-4&(11e+7)/25&12&4&11
\end{array}
\]
Write $\Psi_1=u+v e$ and $D_A^3=r+t e$ in the basis consisting
of $1$ and the fundamental unit $e$. Rationality of $\lambda_1$
gives $ut-vr=0$. This polynomial and the two rational coordinates
of $\Psi_2$ have reduced Gr\"obner basis $\{1\}$ over
$\mathbb Q[C,B]$ in all six cases.

\subsection{A common rank test for cubic points}
In a cubic basis $1,\theta,\theta^2$ write
\[
 \lambda_2=T_2-\tfrac12 T_1^2
           =P_0(B,C)+\theta P_1(B,C)+\theta^2P_2(B,C),
 \qquad T_j=[v^{2j}]\,\mathbb E\exp\Big(\sum_{i=1}^4 U_i v^i\Big).
\]
Here the vertices and Gaussian expectation are those of Section~2.
The program \texttt{cubic\_engine.py} computes the three rational
coordinate polynomials exactly and checks that they have degree at
most three. For each point under consideration, form the matrix of
\[
 B^iC^jP_\ell,\qquad i,j\ge0,\quad i+j\le4,\quad 0\le\ell\le2
\]
on the $36$ monomials of degree at most seven. Rank $36$ modulo a
prime avoiding all denominators implies a nonzero maximal minor
over $\mathbb Q$. The rows therefore span the constant polynomial
$1$. A rational shift with $\lambda_2=0$ would annihilate every
row, a contradiction.

\subsection{Independent cubic points with four unit letters}
\begin{proposition}
Suppose $[K:\Q]=3$, $x$ and $1-x$ are multiplicatively independent,
and $x,1-x,y,1-y$ are units in $\mathcal O_K$. For every nonintegral
rational $m>1$ the second logarithmic radial coefficient is nonzero
for all $B,C\in\Q$. In particular these data cannot give a modular Nahm sum.
\end{proposition}

\begin{proof}
The two independent units force $K$ to be totally real. Set
$E=\mathcal O_K^\times/\{\pm1\}$ and
$I(z)=[E:\langle z,1-z\rangle]$ when the index is finite.
Write $m=r/s$ in lowest terms. Taking exterior products after clearing the exponents gives
\[
 r\,x\wedge(1-x)+s\,y\wedge(1-y)=0
 \quad\text{in }\bigwedge\nolimits^2 E,\qquad
 s I(y)=r I(x).
\]
Both indices are finite and different. Complementation, inversion and
field automorphisms preserve the index. Thus $x,y$ lie in distinct
orbits. By Lu \cite[Theorem~1.1, p.~1]{Lu} a totally real non-Galois
cubic field containing $x$ would have every exceptional unit in the
orbit of $x$ under complementation and inversion. Either operation
preserves $I$, contradicting $s I(y)=r I(x)$ with $r>s$.
The identification with the fields of $g_j$ for $j\ge4$ is
$-g_j(1-X)=X(X-1)(X+j-1)-1$, as in Theorem~22.3(b).
This argument uses no parity assumption on the weight.

The cyclic reduction of Section 22 uses only the distinctness of the
orbits. By the exceptional-unit description in \cite[Lemma 3.6]{HBS}
and the Okazaki--Hoshi classification \cite{Ho}, one takes all roots of
\[
 f_j(T)=T^3-(j+3)T^2+jT+1,\qquad g(T)=T^3-4T^2+3T+1
\]
in the following lists and closes under $z\mapsto1-z,1/z$.
All conjugates are already included. The last two columns count the
resulting units and those in $(0,1)$ at a fixed embedding.
\[
\begin{array}{c l r r}
\toprule
\text{Conductor}&\text{Polynomials}&\text{Units}&\text{In }(0,1)\\
\midrule
7& f_{-1},f_5,f_{12},f_{1259},g &42&14\\
9& f_0,f_3,f_{54}&18&6\\
13& f_1,f_{66}&12&4\\
19& f_2,f_{2389}&12&4\\
\bottomrule
\end{array}
\]

For each row take $\theta$ to be the root in $(0,1)$ of its first
polynomial. The units $\theta,1-\theta$ are independent. Their
logarithms of absolute values are both negative there, whereas they
have opposite signs at the conjugate in $(-1,0)$. The program
\texttt{cubic\_engine.py} finds the roots as
$\pm\theta^i(1-\theta)^j$ with $|i|,|j|\le25$.
It verifies three distinct roots of each cubic exactly and checks
every orbit element against the same representations. This certifies
exhaustion without an a priori exponent bound. Signs at the real
embedding are determined by rational interval bisection.

Write $e(u)=(i,j)$ for the exponent vector. For each ordered pair
in the last column solve over $\Q$
\[
 e(1-x)=\alpha e(x)+\beta e(y),\qquad
 e(1-y)=\beta' e(x)+\gamma e(y).
\]
The vectors $e(x),e(y)$ must be independent by the first equation.
Keep $\beta\ne0$, $m=\beta'/\beta>1$ nonintegral,
$\alpha>0$ and $\alpha\gamma>\beta\beta'$. The resulting counts are
\[
\begin{array}{c|rrrrrr}
 m &13/7&7/2&19/3&13/2&97/13&97/2\\\hline
 \text{Conductor}&7&7&9&7&7&7\\
 \text{Matrices}&2&4&2&2&2&4
\end{array}
\]
For each of the sixteen matrices the rank test above gives rank
$36$ modulo $101$, with every denominator invertible. This proves
the proposition.
\end{proof}

\subsection{Cubic points with a nonunit letter and a unit in the common plane}

\begin{proposition}
Suppose $m>1$ is rational and nonintegral, $[K:\mathbb Q]=3$,
and $x,1-x$ are multiplicatively independent. Suppose some letter
is a nonunit and the rational multiplicative span of the four letters
contains a unit of infinite order. Then $\lambda_2\ne0$ for every
rational vector shift.

\end{proposition}
\begin{proof}
Use the five loci of Lemma~21.3 and the reduction of Lemma~23.1. The case with primes of both kinds $E_2,E_3$
has two independent valuation functionals on the plane and so is
excluded by hypothesis, as is its reflection. The remaining reduction
uses rational powers only. In particular, in $E_2$ one writes
$y=w^N$, $x/(1-x)=w^M$ by reducing the positive rational exponent
$-\beta=M/N$ and using B\'ezout's identity. The same argument in
$E_3$ uses $-m\beta$, and in $E_1$ uses $-m\beta/(\alpha-1)$.
A simultaneous complementation of $x,y$ is permitted by the
coefficient identities of Section~9.

Let $M,N$ be positive coprime integers, $0<w<1$ a cubic unit, and put
\[
 U=1\pm w^N,\qquad V=1+w^M,\qquad R=U^a/V^b=w^t.
\]
Here $a,b$ are the relatively prime positive integers in the ratio
of the two binomial exponents, and $t\in\mathbb Q$ is rescaled
accordingly. Both binomials are nonunits. With $\tau$ denoting
the exponent in the notation of Section~23, the possibilities are
\[
\begin{array}{c|c|ccc|c|c}
 & U &x&y&m&\tau&\text{positivity}\\ \hline
 \mathrm D&1-w^N&w^M/V&w^N& bN/(aM)&Nt/a&t>0\\
 \mathrm D'&1-w^N&w^N&w^M/V&aM/(bN)&Mt/b&t>0\\
 \mathrm P&1+w^N&w^N/U&1/V&aM/(bN)&Mt/b&t>aN\text{ or }t<-bM
\end{array}
\]
The rational ratio can therefore be recovered after bounding
$a,b,M,N$, without bounding the numerator or denominator of $m$
in advance.

\medskip
\noindent\emph{A uniform bound.}
Put $L=\log\operatorname{M}(w)$, where $\operatorname{M}$ denotes
Mahler measure, $n=\min(M,N)$, $k=\max(M,N)$, $Y=\max(a,b)$ and
$D=aN-bM$. For $s>0$ write
\[
 S(s)=-a\log(1-e^{-Ns})-b\log(1-e^{-Ms}),\qquad T=7/25.
\]
By Smyth's bound \cite{Sm}, $L>T$. Since $R$ is a nontrivial cubic unit,
$|t|L=\log\operatorname{M}(R)>T$ as well. There is a conjugate
inside the unit circle whose logarithmic modulus has absolute
value at least $L/2$, since the three logarithms sum to zero.
At this conjugate,
\[
 T/2<|t|L/2\le S(L/2)\le\frac{a+b}{e^{nL/2}-1},
 \qquad nL<2\log(1+8(a+b)).
\]
One sign class of the three logarithms is a singleton of absolute
value $L$. For a conjugate of modulus $e^s>1$, factoring out
the leading powers gives $|t-D|s\le S(s)$. Using both sign classes
therefore gives
\[
 |D|L\le S(L)+2S(L/2),\qquad
 D=0\ \Longrightarrow\ T<S(L).
\]
In particular $|D|<20(a+b)$ by substitution of $T$ in the first
bound, so $k\le Y(n+40)$.

Unique factorization of ideals gives $(U)=\mathfrak a^b$ and
$(V)=\mathfrak a^a$ for a proper nonzero integral ideal.
Consequently
\[
 b\le3+NL/\log 2,\qquad a\le3+ML/\log 2.
\]
We claim also that
\[
 \min(a,b)\le 3+2L/\log 2,\qquad
 Y\le 6+(3\log k+5L)/\log 2.
\]
Indeed the local argument of Lemma~E.3 uses only the primitive
ideal powers and $\gcd(M,N)=1$. At an odd prime in the support,
$w\equiv-1$ and the smaller valuation of the binomials equals
$v(1+w)$, since at least one exponent is prime to the residue
characteristic. Hence $\min(a,b)\le(\log 8+L)/\log 3$.
Adding the bound $|a-b|\le(3\log k+6L)/\log3$ of that lemma
proves both claims. At a prime above two an odd exponent gives
valuation $v(1\pm w)\le3+L/\log 2$, and the second claim is
the dyadic bound of the same lemma.

Set $h=\log(1+16Y)$. Since $L<2h$ and $n<8h$, we obtain
\[
 Y\le 6+\frac{3\log(Y(8h+40))+10h}{\log 2}.
\]
At $Y=180$ the right side is below $164$, and its derivative
is bounded by $14/(Y\log 2)<1$ thereafter. Thus
\[
 Y<180,\qquad nL<16,\qquad n\le57.
\]
If $(n,i),(k,j)$ are $(N,a),(M,b)$ ordered by their first
coordinates, then $j\le 3+nL/\log 2<27$. These bounds include
the case $D=0$.

\medskip
\noindent\emph{Finite verification.}
The program \path{fractional_nonunit.py} enumerates these
$n,i,j$ and all $k\ge n$ with
\[
 |in-jk|\le(i+j)G(n),\qquad
 G(n)=-\bigl(\log(1-e^{-nT})+2\log(1-e^{-nT/2})\bigr)/T.
\]
It tests coprimality, the displayed height inequalities, both orders,
the admissible choices of sign and ratio, and the local valuation
rules in the proof of Lemma~E.3. Starting at
$L_0=2\log(1+8(i+j))/n$, it takes thirteen bisection steps on
$[T,L_0]$ using the inequality for $|D|L$, or $T<S(L)$ if $D=0$.
An upper endpoint is lowered only upon certified strict exclusion.

For a resulting upper bound $L_1$, the program tests all irreducible
$Z^3+A Z^2+B Z+C$ with $C=\pm1$ and
$|A|,|B|\le 3e^{L_1}$, rounded outwards. The norm test is
$|\operatorname{N}(U)|^a=|\operatorname{N}(V)|^b>1$.
For each survivor it tests that $R$ is a unit, isolates the roots
$w\in(0,1)$ and uses the denominator bound of Lemma~C.1 in the
sharper form $q\le L/T<58$ for $t=p/q$ in lowest terms.
This follows by writing $w=z^d$ in the saturated rank-one group,
so $q\mid d$ and $dT<L$. Every integer in an enclosure of
$q\log(R)/\log(w)$ is tested by $R^q=w^p$ in the cubic field.
The program rechecks both Nahm equations by clearing denominators.

There are $2\,000$ parameter and sign choices,
$1\,411\,056$ cubic records and $344$ norm survivors. The remaining
positive definite points before reflection all have the minus sign.
Their counts are
\[
\begin{array}{c|rrrrrrrrrr}
 m&5/4&4/3&3/2&9/4&12/5&5/2&8/3&14/3&27/4&27/2\\ \hline
 \text{points}&1&3&3&1&1&2&1&1&1&1
\end{array}
\]
For each of the fifteen points the three rational coordinates of
$\lambda_2$ in the basis $1,w,w^2$, multiplied by the fifteen
monomials in the shifts of total degree at most four, have rank
$36$ on monomials of degree at most seven modulo $1009$.
All denominators are invertible at this prime. Thus the row span
over $\mathbb Q$ contains $1$, excluding a rational common zero.
Reflection transports the second coefficient and preserves
rationality of shifts, which finishes the proof.
\end{proof}

\paragraph{A second quadratic enumeration.}
The same calculation also gives the quadratic list directly.
For a real quadratic unit $w\in(0,1)$, the two logarithmic
moduli are $-L,L$. A real quadratic unit of infinite order has
Mahler measure at least $(1+\sqrt5)/2$ by its integral trace and
norm. Thus the estimates for $w,R$ above still hold. The degree
and ramification bounds used for the local tests weaken when
three is used in place of two, so the same $2\,000$ parameter
choices suffice. For $Z^2+A Z+C$ with $C=\pm1$ use the same
bound $|A|\le3e^{L_1}$. A root in $(0,1)$ requires $A\ge1$
for $C=-1$ or $A\le-3$ for $C=1$. The program
\texttt{quadratic\_units.py} tests $17\,884$ such records.
Only three pass the norm test. They give precisely the reflections
of the three displayed quadratic representatives, and all three
shift ideals again contain $1$.

\subsection{Local arguments for rational weights}

We spell out the changes of hypotheses for the degree argument.
The distinction is between integrality at seven, which permits
a denominator prime to seven, and an ordinary integer exponent.
The proofs in this subsection use the former. In the applications
to the distinguished point we assume modularity, set
$r=\lambda_1$, and use \textup{(D24)} and the equations through
order six. A unit-letter embedding means an embedding into
$\overline{\mathbb Q}_7$ at which all four letters are units.
It is admissible if in addition the determinant is a unit.

The following table separates the local implications from the
arguments requiring a new estimate. All section and theorem
numbers in the first column refer to the full paper.
\begingroup
\small
\setlength{\tabcolsep}{3pt}
\begin{longtable}{@{}L{.21\linewidth}L{.31\linewidth}L{.44\linewidth}@{}}
\toprule
Result & Use of the weight & Argument for a rational weight \\
\midrule
\endfirsthead
\toprule
Result & Use of the weight & Argument for a rational weight \\
\midrule
\endhead
9.2--9.4, F.9 & Pivots and coefficient transport &
Use identities over the rational function field, then clear the
denominators of the new matrix.\\
10.3--10.5, 12.10 & Exponents in the canonical chart &
Use the numerator and denominator separately. Taking a power
prime to seven preserves positive depth.\\
19.2 & Variation of the weight in a residue disc &
Allow all first digits. Use rank six at fixed weight for products
and rank seven for the eight quadratic fibres.\\
19.3 & A pole of the first coefficient &
Count the places by the support and length in Corollary~5.11.\\
19.4, 1.7 & Integer powers in the two families &
Use the derivative formula of 19.4(c) and the two exponents
of Lemma~K.7.\\
F.6, F.8, F.11, F.31 & Selected unit-letter embeddings &
Use only the equations and counts at the selected places.\\
F.17, F.30, H.10 & The residues $1,-1$ and global norms &
Keep the first nonzero digit of the matrix and weight. Recover
the required units by the valuation equations.\\
G.1, G.9, G.11, I.2 & Integral matrix in one orientation &
Normalize with the weighted coupling and use the local
determinant tests.\\
I.1, I.4, I.6, I.9 & Comparison of $v_7(m)$ with the coupling pole &
Use valuations of the scaled coefficients and the same
ramification bound.\\
G.13, J.1--J.4 & Real size of the weight and parity &
Use Lemmas~K.9--K.11 and both signs in the depth tests of
Proposition~K.12.\\
J.5--J.7 & Valuation of $k$ and a possible pole of $\tau$ &
Use the local monomial bounds. Replace the last estimate
of J.6 by Lemma~K.10.\\
\bottomrule
\end{longtable}
\endgroup

\paragraph{The charts and their valuations.}
Write $\mu$ for the weight of the current chart. In Lemma~9.2
the exponent matrices of the letters are unimodular over
$\mathbb Z$, independently of $\mu$. Together with Lemma~F.9
this proves Proposition~9.3 for rational $\mu\ne0$ whenever
the pivot is nonzero. In particular the field and the condition
that all four letters be units at a given place are unchanged.
If the matrix is integral at seven, the least common denominator
of its four entries is prime to seven. The logarithmic equations
of the real chart therefore give the signed equations with this
clearing exponent, even if a previous chart required a multiple
of seven. For Proposition~9.4 the only use of the weight is
$v_7(\mu\beta^2)=2v_7(\beta)$ when $v_7(\mu)=0$.
If the minimal negative entry valuation is $s$, one thus divides
by $\Delta$ when $v_7(\Delta)\le s$ and otherwise pivots on a
diagonal entry of valuation $s$. The shifts and scalar are tested
after this operation.

Propositions~10.1 and~10.3 use positivity of the initial chart.
The equations for the five loci come from linear equations
between valuations. The words of Proposition~10.3 use only the
nonzero pivots $\Delta$ on $E_4,E_5$ and $\alpha$,
$(\alpha-1)/\alpha$ on $E_1$. In the resulting chart set
$k=\mu h$. Proposition~10.4 uses $h,k>0$ and $\tau\ne kh$,
with no integrality condition on any of these numbers.
For Proposition~10.5 in pattern~(1), write $h=M/N$ in lowest
terms. If $h$ is a unit at seven, reduction gives
$(-X)^N=y^M$ and both exponents are prime to seven. Hence
$\nu(1+X)=\nu(1-y)$ and $k=1$. In pattern~(2) exchange the
coordinates, using $\tau=1$ and the same argument for $k$ a
unit, to obtain $h=1$. The three pivots of Lemma~12.10 are
$1$, $\tau-kh$ and $-kh/(\tau-kh)$. Its substitution
$(X,y)\mapsto(-y,-X)$ interchanges the two depths of
pattern~(1) and sends $(h,k)$ to $(1/h,1/k)$.

\paragraph{The four residues $2,3,4,5$.}
For $\bar\mu$ in this set, the coefficient identities used in
Sections~5--8 hold with the weight indeterminate after clearing
denominators, as in Section~19. The finite tests there use only
the residues. In particular the local lengths in Section~5 use
terms of order at most four of the principal-unit expansions.
Their binomial denominators are units at seven. The constant
term modulo $49$ in Proposition~5.9 uses
$(1+7a)^b\equiv1+7ab\pmod{49}$ for $b\in\mathbb Z_7$.
Thus only $\bar b$ enters that digit. The norm tests for the
repeated roots in Proposition~5.10 and for the corners in
Sections~7 and~8 reduce norms of global units to products of
residues. Lemma~10.6 transports the choice of one such unit
from each variable, so the nine tests of Theorem~10.7 depend
only on the slice. These norm tests use the full set of
embeddings.

The local counts also apply to the embeddings
with unit letters alone. Their set is stable under local Galois
action. At a simple singular centre with a pole of the scalar,
Propositions~5.8 and~5.9 and Corollary~5.11 give at most one
rational centre of length three, as in Theorem~19.3. The
length bounds the contribution of the places over that centre.
On the curves in Proposition~6.2a, one expands at the product
with the \emph{same} $\mu$. The displacement of the weight is
zero, so the leading equations in Appendix~A use $\bar\mu$
only. Their common divisor on the line of the first coefficient
bounds the support of every selected set of admissible points.

\paragraph{First digits on finite fibres.}\label{sec:firstdigit}
For the next two calculations let the weight $\mu$ be any rational
number with residue $2,3,4$ or $5$ modulo seven. Use only the
hypotheses of Theorem~19.2, allowing a subset of the embeddings.
We derive its bounds from the equations modulo $49$ and exact
comparison points. In particular the calculations are independent
of the degree bound and of any restriction on the two reduced steps.
By Lemma~3.2 the reductions of any collection of admissible
embeddings are distinct. Take a Frobenius-stable set $S$ of
these reductions. The map $F_S$ of Theorem~3.4 is defined
on the full parameter disc. All seven digits, including the
digit of the weight $\mu$, are unknowns of
Corollary~3.5(a). For each of the four slices, the following
table lists all sets of total degree at least four in finite
fibres of the census of Section~4.
\[
\begin{array}{c|c|r|l}
 \bar\beta & \text{closed point degrees}&\# S&\text{first digit}\\ \hline
 \ne0 &(4)&16&\text{inconsistent}\\
 \ne0 &(2,2)&6&\text{inconsistent}\\
 \ne0 &(2,2,2)&2&\text{inconsistent}\\
 0 &(6)&4&\text{inconsistent}\\
 0 &(2,2)&36&\text{rank six with }\mu\text{ fixed}
\end{array}
\]
In the last row the residues are precisely the ordered products
of the following triples $(a,B,\lambda_1)$, with scalar
$r=r_1+\mu r_2$ for first coefficients $r_1,r_2$,
\[
 (2,0,\tfrac1{40}),\ (2,1,\tfrac9{40}),\quad
 (\tfrac12,0,\tfrac1{60}),\ (\tfrac12,\tfrac12,\tfrac1{15}),\quad
 (-1,\tfrac12,\tfrac7{120}),\ (-1,-\tfrac12,-\tfrac{17}{120}).
\]
The first four follow from the golden-ratio rank-one identities.
For the last two, $x\mapsto1/x$ sends the scalar parameters
$(2,B,r)$ to $(-1,1/2-B,1/12-r)$ by the one-coordinate
calculation of Lemma~F.9.
Each scalar point has two distinct conjugate reductions since
$5$ is a nonsquare modulo seven. In each variable the letters
and the scalar determinant are units there, as follows at
$a=2$ from $1-x=x^2$ and $2+X\ne0$ modulo seven, and in the
other cases by the moves. The four combinations of the two
pairs solve the coefficient equations since each scalar factor
does, and give all four geometric points of the fibre.
At the given $\mu$, the product with $\beta=0$ is therefore a
zero of $F_S$. Deleting the weight column leaves rank six, so
Corollary~3.5(c) forces $\beta=0$ exactly.
Thus a finite fibre for a nonzero coupling contains at most
three admissible embeddings, and at most two when $\bar\beta=0$.
Indeed, in that case the census has no finite fibre of degree
three, and the only larger degrees have patterns $(6)$ and
$(2,2)$, neither of which has a subset of degree three.
If the exact coupling vanishes, any admissible embedding on the
last row gives the same two quadratic coordinates as the product
by Lemma~3.3. Its field therefore embeds in $\mathbb Q(\sqrt5)$,
so even in that case four distinct embeddings are impossible.

The program \path{fractional_local.py} reads the four
censuses, takes subsets of the closed points, and recomputes
the coordinates on each required fibre by \path{refine49.py}.
On a set of points of total degree $d$ it forms the $4d$
rows of Corollary~3.5(a) over $\mathbb F_7$, using a residue
field basis at each closed point. Row reduction tests
consistency and the two ranks. The same program checks the
degrees of the smaller fibres used in Lemma~K.7. These tests
use no higher digits of the parameters.

\paragraph{Eight quadratic fibres.}
In each of the same four slices set $\bar\alpha=1$,
$\bar\beta=-1/\bar\mu$ and vary $\bar\gamma,\bar B,\bar C,\bar r$.
All $7^4$ fibres in a slice are finite of degree at most two.
Two have degrees $(1,1)$ and ten have degree pattern $(2)$.
Among the twelve, just two satisfy $2\bar\gamma=1-\bar\beta$.
Each consists of a single closed quadratic point.

Here are exact lifts for the eight fibres, with
$\alpha=1$, $\beta=-h_*=-1/\mu_*$,
$\gamma=\tau_*=(1+1/\mu_*)/2$ and $B=-1/2$.
\[
\begin{array}{c|cc}
\mu_* & (C,r)& (C,r)\\\hline
 2 &(1/4,17/120)&(1/2,23/120)\\
-1/2 &(0,-1/20)&(-1/2,7/40)\\
 1/2 &(1,13/60)&(1/2,-1/120)\\
-2 &(0,1/40)&(1/4,-1/40)
\end{array}
\]
Take $t^2+t=1$ and $\epsilon=\operatorname{sgn}(\mu_*)$.
For $|\mu_*|=2$ use $(X,y)=(t^2,t^{4\epsilon})$.
For $|\mu_*|=1/2$ use $(X,y)=(-t^4,-t^{2\epsilon})$.
The program \path{K7_subcensus.py} recomputes these $4\cdot7^4$
fibres directly from the coefficient equations and
verifies in this quadratic field that
$X^4=y^{4h_*}$, $((1-y)x)^4=y^{4\tau_*}$ and the four coefficient
equations hold. It matches each reduction to its closed point
and checks that the first-digit matrix in the seven unknowns
has rank seven. The two displayed power identities imply the
principal-unit equations since four is prime to seven.
Corollary~3.5(b) therefore forces the actual weight $\mu$ to equal $\mu_*$ in that row.

This completes both calculations for Theorem~19.2. We now return
to nonintegral ratios of the original steps.

\paragraph{Nonunit couplings and integer exponents.}
When $\mu$ is a unit at seven and $v_7(h)\ne0$, Lemma~12.10
allows us to assume $s=v_7(h)>0$. In pattern~(1) write $k=P/Q$
in lowest terms, $u=\nu(1+X)$ and $w=\nu(1-y)$. Then
$ew=P\ell$ and $eu=Q\ell$ for some positive integer $\ell$,
where $e$ is the ramification index. Since $7\mid P$ and
$e\le24$, the expansion of Lemma~12.2 gives $w\ge7/24$,
$u=s+w$. Thus $k<1$ and $w=ks/(1-k)$. The monomial estimates
in Lemmas~12.3 and~12.4 use $v_7(\mu)=0$. For a pole of $\tau$
the ramification argument in Lemma~12.6 uses $7\nmid Q$ and
the exact power of seven dividing the denominator of $\tau$.
The count of Lemma~12.7 uses the same unit condition on $\mu$.
These give the nonunit counts of Section~12 also after exchange
when $\tau=1$. Only the bounds for the remaining embeddings
depend on the slice.

The integer arguments require three changes. The application of Theorem~1.7 with $n=m$ is
replaced by Lemma~K.7, which works with the two coprime
exponents of $h$. In the reciprocal charts the estimates of
Lemmas~K.9--K.11 allow the reduced denominator of $h$ to be
one as well. In degree one, Proposition~K.3 applies
Mih\u{a}ilescu's theorem to the individual integral exponents
before taking the ratio of their products. For four cubic
units, Proposition~K.5 compares the two indices directly,
dispensing with the even-$m$ argument of Section~22.

\paragraph{The residues $\pm1$ in Appendices F and H.}
Here $m$ denotes the current chart entry, $\bar m=\pm1$ and
$m^2\ne1$. Use Proposition~9.4 to make the matrix integral at seven
when necessary. For $\bar m=-1$ apply $J_1$. This changes
$(m,X,D_A,r)$ to $(-m,-1-X,-D_A,1/12-r)$ and preserves the
presence of a pole in the shifts. Lemma~F.9 is an identity with
$m$ indeterminate. In particular its conditional Gaussian calculation
uses $m\beta w_2$ as an indeterminate and the exchange multiplies
$\lambda_j$ by $m^{-j}$. Only the final pivots and the denominators
in the chart formulas need be nonzero. The multipliers on orders
two through six are units at seven in the present case. No move can give weight one, since all chart entries lie in
$\{m,-m,1/m,-1/m\}$ and $m^2\ne1$.

\emph{Finite fibres and curves (F.1--F.6, F.31).}
Theorem~D.3 already allows rational parameters integral at seven.
The digit calculation treats the weight as one of the seven free
parameters. The displacement in the
$m$ coordinate at precision $7^i$ is $7^i u_m$ with $u_m$ arbitrary
modulo seven. Theorem~3.4 applies because the logarithmic lift changes
by a multiple of $7^{i+1}$. The exchange tests therefore force
$m=m^{-1}$ at any zero they isolate, and the product comparisons
hold over $\mathbb Q[m]$ with $m$ fixed at its actual value.
Lemma~F.2 makes the tests on $7\Psi_5$ valid at this same precision.
On the curves in F.5 and F.6 the reference weight is one. The least
valuation of the displacement is finite since $m-1\ne0$, and the
calculation includes every first direction at every depth. The
product representatives separately use all seven values of
$(m-1)/7\bmod7$. Thus the two bounds of F.31 and F.6 apply to the
set of embeddings with unit letters and unit determinant alone.
It is stable under local Galois action, and the other embeddings
enter neither the digit equations nor the curve count.

\emph{Nonzero determinant cubic and the uncoupled residue (F.7--F.17).}
The divided identities of Sections~5 and~7 are symbolic in the weight.
At a simple root, F.8 uses all $7^4$ lifts of the three matrix
parameters and the weight modulo $49$. Indeed, for $U\in1+\pi
\mathcal O$ with $\pi^3=7w$ and $w$ a unit, one has
$U^{49z}\equiv1\bmod\pi^7$ for every $z\in\mathbb Z_7$ by two
successive seventh powers. This is the precision required in the
principal equations. For integral shifts the exclusion with integral
$r$ and the local length bound with polar $r$ thus apply at the
selected singular embeddings. At a shift pole, the singular calculation
of F.11 uses the reductions of the weighted forms in Theorem~7.1(ii),(iii).
It confines simple roots to the single rational soft point of length
three, independently of the exclusion of the curve set $\mathcal P$.
Lemma~F.14 separately excludes a unit determinant at a unit-letter
embedding of a real datum. Its displacement includes $m-1$ and its
only possible lifts have primitive cube roots as coordinates.

When all embeddings have unit letters, F.17 also uses F.7 and F.15
at $\bar\beta=0$, where the two coupling valuations agree since
$v_7(m)=0$. At double roots F.10 and F.16 use the nonintegral
valuation of the scalar, impossible for any rational scalar.
At triple roots a nonunit letter at any finite place would force a
diagonal entry in $\{0,1\}$ or
$(\alpha-e)(\gamma-f)=m\beta^2$ for $e,f\in\{0,1\}$, by taking
valuations in the signed equations. Reduction at seven excludes
these equalities. This justifies the global norms used there.

\emph{Identically zero determinant cubic (F.18--F.30, H.1--H.10).}
After $J$ if needed, write
\[
 (\alpha,\beta-1,\gamma,m-1)=\rho(a,b,g,l),\qquad
 s=v_7(\rho)\ge1,\qquad
 (m\beta-1)/\rho=b+l+\rho bl .
\]
The minimum defining $s$ is finite because $m\ne1$. The entries on
the right after division by $\rho$ lie in $\mathbb Z_{(7)}$, and all
$400$ projective directions are included, even those with $\bar l=0$.
In the two principal equations the exponents are $\rho$ times these
integral entries and the displayed quotient. A principal unit of
depth at least $1/24$ by \textup{(D24)} consequently has depth at
least $s-1+7/24$ after exponentiation, by iterating
$t\mapsto\min(7t,1+t)$. This gives the initial bound in F.19 and H.6.
The subsequent logarithmic expansions use these exponents as
coefficients. In F.28 and H.5 the comparison direction at weight
one again has finite displacement because $l\ne0$ in characteristic
zero. The shift scaling in H.1--H.9 uses $7^k(B,C)$, with
$k=-\min(v_7(B),v_7(C))$, and division by powers of the unit $m$.
The valuations of nonzero rational scalars remain integers.

Finally, the valuation table of F.30 follows by dividing the two
valuation equations by the common clearing exponent, at every finite
place, including those dividing that exponent. Thus $agL(-1)\ne0$
in the residue field still guarantees the four global units.
When the product vanishes F.30 uses the local counts and, in its
degree-five test, only the particular unit supplied by that table.
In H.10 the mixed count requiring norms forces the direction
$[\bar U^2:\bar U\bar V:\bar V^2:0]$ with
$\bar U=u\bar V$ and $u\ne0,-1$. Hence $agL(-1)\ne0$, as required.
This proves the applicability of F.30 for integral shifts and H.10
for polar shifts without assuming that the letters are global units.

\emph{Nonunit letters (F.32).}
For $\bar m=\pm1$, the restriction $m\ge2$ at the start of F.32 can
be replaced by $m\in\mathbb Q$, $m>1$ under \textup{(D24)}.
After the reciprocal move if needed, $v_7(h)>0$ and the numerator
of $m'h$ in lowest terms is divisible by seven, since $m'$ is a
unit. This gives $w\ge7/24$ in Lemma~12.2, and the denominator of
$h$ is prime to seven. The comparison with one there is a deduction
from $(1-m'h)w=m'h\,v_7(h)>0$. In the coefficient and ramification
estimates of Section~12 the powers of $m'$ have valuation zero,
and the pole of $\tau$ is measured by the seven-part of its reduced
denominator. The count on the remaining embeddings uses the
finite-fibre, curve and corner arguments above.

\paragraph{One reduced step divisible by seven.}
When $v_7(m)\ne0$, exchange if necessary and write $s=v_7(m)>0$,
with $m$ positive rational. In particular $m=7^s u$ with $u\in\mathbb Z_{(7)}^\times$.
Here $s$ is an integer even when $m<1$. We give the details of
the transfer of Appendices~G, I and J for nonzero coupling.
All references to integrality in this argument are at seven.

\emph{Corollary~G.11 and Theorems~G.1 and G.9.}
For the normalization put
\[
 t_0=\min\{0,v_7(\alpha),v_7(\gamma),v_7(\beta)+s/2\}.
\]
If $t_0=0$ there is nothing to change. Suppose $t_0<0$.
If $v_7(\Delta)\le t_0$, inversion adds
$-v_7(\Delta)$ to the three matrix valuations, interchanging
the first two. Otherwise a diagonal entry attains $t_0$,
since a strict minimum at the weighted coupling would give
$v_7(\Delta)=2t_0$. At that pivot the new diagonal entries are, up to signs, the
reciprocal of the pivot and $\Delta$ divided by the pivot. The
coupling is also divided by the pivot up to sign.
Thus $\alpha,\gamma,m\beta^2$ become integral. The argument
allows half-integral $t_0$.

In G.2 the powers of $m$ are vertex multipliers. The identity
with $e=m/(\gamma+Y)^3$ holds over the rational function field.
The singular rescaling in G.4 takes a cube root of $m$ in a
local extension, of valuation $s/3$. Thus the three comparisons
of $v(\gamma+Y)$ with $s/3$ in G.5 and the tables in G.3
are unchanged. For integral matrix entries the signed equations
have a clearing exponent prime to seven, as required for the
unit Jacobian in G.1. In its proof the congruence modulo
$(m^2\beta,m^3)$ and the differences in $7\beta W,7m\beta W$
are ideal inclusions in the unramified valuation ring $W$.
In particular $m\beta\log x\in49W$ there since $\log x\in7W$. In G.8 and G.9
a power $m^P$ from the edges and vertices contributes exactly
$Ps$ to the valuation. When $w=-v_7(C)>0$ the strict inequality
$3w<2s$ still gives $s\ge2$, so the first-digit test applies.
G.9 requires just one embedding with unit letters and unit
determinant. G.1 bounds the number of embeddings with unit
letters for integral shifts even if other embeddings have
nonunit letters.

\emph{Theorems~I.1, I.4, I.6 and I.9.}
Put $M=m\beta^2$. For integral coupling the rescaling in I.1--I.3 uses
$t^3=m$ and $v(t\beta)>0$. The second cleared equation
depends on the first variable only through powers of degree
divisible by seven in the reduced principal coordinates,
since the cleared exponent of $x$ is a multiple of seven.
This gives the same local lengths two and four in I.1 and I.3.
The edge exclusion I.2 is local to the chosen embedding.
In particular if $\gamma+Y$ is a unit there, $D_A$ cannot
be singular, since singularity would force $\alpha+X$ to
be a nonunit.

For a coupling pole put $d=-v_7(\beta)>0$.
When $s<3d$ the multiplier $\beta^{-n}M^{l-1}$ in I.4 has
valuation $dn+(s-2d)(l-1)$ and all subsequent comparisons
use this value. When $s>3d$ the two small parameters in I.5
and I.6 satisfy $v(t\beta)=s/3-d>0$ and
$v(m\beta^3)=s-3d>0$. At equality I.7--I.9 instead use
$v(M)=d$ and the unit $z=1/(m\beta^3)$, so
$1/\beta=Mz$ and $m\beta=M^2z$. Their residue tests allow all
unit residues of the scaled cubic coefficient. Taking local
logarithms removes the signs and allows division by any clearing
exponent in characteristic zero. The lower bound $1/24$ for
positive depths used in these logarithms follows from
\textup{(D24)} in the original field.

The global norm steps also survive. At any finite place the
signed equations give the same valuation equations after division
by the clearing exponent. In the norm exclusions of I.1 and I.6,
$v_7(M)>0$ and both diagonal residues avoid $0,1$, so
$\det(A-\operatorname{diag}(i,j))$ is nonzero for
$i,j\in\{0,1\}$ by reduction at seven. In the final table of
I.7, $\gamma,\gamma-1$ are units and the five exceptional
values of $\alpha$ are
\[
 0,\quad 1,\quad M/(\gamma-1),\quad 1+M/\gamma,\quad
 1+M/(\gamma-1).
\]
They are distinct and all differ from $M/\gamma$, since
$M\ne0$ has positive valuation. This proves the same alternatives
for a global unit among $y,1-y,Y$, including when $\Delta=0$.
Thus the norm congruences in I.7--I.9 require no restriction on
the denominator of $m$ away from seven.

\emph{Reciprocal charts in Appendix~J.}
Use Lemma~K.9 below in place of G.13. In the chart with
$m'=1/m$, $h=mk=M/N$ in lowest terms and $v_7(h)>0$, the
denominator $N$ is prime to seven. Write $\nu(7)=1$. At a place of pattern~(1)
reduction fixes the sign in $(-X)^N=y^M$. Hence for $v=1-y$
the same principal root gives $X=-(1-v)^h$ for either real sign.
The substitution $m'=k/h$ in J.1 takes each factor
$h^l(m')^a v^i$ of $q_j$ to
$h^{l-a-2j}k^a v^{i-2j}$ in $P_j$.
The exponent checks give $l\ge a+2j$ and $i\ge 2j$ termwise
with $h,k$ indeterminate,
so the integral polynomials and the shift substitution $C=vc'$
of J.4 are valid for the present ratios.

If $v_7(k)=\sigma>0$, the numerator of $k$ is divisible by
seven. Thus $w=\nu(1-y)\ge7/24$ by the ramification argument
in G.14. In J.5 each remaining factor after normalization has
valuation
\[
 v_7(h^{l-a}k^a)=l\sigma+(l-a)s\ge l\sigma
 \qquad(l\ge a),
\]
with equality on the retained terms having $l=a$.
This proves the monomial comparisons also after the inverse
substitution $R_0=hR$. For a pole of $\tau$, the principal-unit
argument in Lemma~12.6 requires only that the denominator of
$k$ be prime to seven. In the case $v_7(k)=0$ of J.6 the
same argument and the estimate on the $268$ remaining
monomials use $s\ge1$ and $-v_7(\tau)\ge1$. We retain J.6
through its count of five and replace its final height estimate
by Lemma~K.10. For $v_7(k)<0$, J.7 already has rational
$h,k$ and weight $k/h$.

For unit $k$ and integral $\tau$ we use the local tests of
J.1, J.3 and J.4 in the order given in Proposition~K.12.
We discard both the inference from even $N$ to an even
denominator of $k$ and the size estimate $m\ge7^s$.
The tests of J.3 allow both parities. Lemmas~K.10 and K.11
replace the height arguments of J.1 and J.2, including the
last estimate at depth $1/3$ in J.3. They allow $N=1$, so
the use of Theorem~1.7 in J.2 is unnecessary here.

\subsection{The degree bound when both reduced steps are prime to seven}

Assume modularity. Write $X=x/(1-x)$ and $Y=y/(1-y)$ within
each chart. In the canonical chart of Proposition~10.3, pattern~(1)
means that $x$ has a pole and $y$ is a unit. Pattern~(2) means
that $y$ has a pole and $x$ is a unit.
In the following argument the inputs are the signed equations
in the real charts, the rationality of $\lambda_1$, the vanishing
of $\lambda_2,\ldots,\lambda_6$ and the preliminary bound
$[K:\mathbb Q]\le24$ (D24). We write $\nu(7)=1$.

\begin{lemma}\label{lem:frac-k-one}
Suppose a positive chart obtained by inversion or exchange has
symmetrizer entry $m'$ and matrix
\[
 \begin{pmatrix}1&-h\\-1&\tau\end{pmatrix},
 \qquad m'h=1,\quad v_7(h)=0.
\]
If any embedding above seven has a nonunit letter, then
$[K:\mathbb Q]\le3$.
\end{lemma}
\begin{proof}
Write $h=M/N$ in lowest terms. By Propositions~10.4--10.5,
pattern~(2) would force $h=1$, which is excluded. In pattern~(1)
we have $X=x/(1-x)\equiv-1$ and $y\equiv1$.
Since $X^N=y^M$, necessarily $N$ is even and $M$ is odd.
B\'ezout gives $z\in K$ with $-X=z^M$, $y=z^N$ and
$K=\mathbb Q(z)$. In the distinguished embedding $-1<z<0$.
The second equation gives
\[
 R(z)^q=\pm z^p,\qquad
 R(Z)=\frac{1-Z^N}{1-Z^M},\qquad
 \frac pq=N\tau-M>0
\]
with $p,q$ coprime and positive. The nonunit embeddings are exactly
those reducing $z$ to $1$.

The element $z^{-1}$ is integral, and is a global unit if $\tau\ne1$,
by Proposition~10.4. Moreover $1+z^{-1}$ is always a global unit.
Indeed a prime divisor would have $z\equiv-1$ and
$\nu(1-z^M)=\nu(1-z^N)>0$ at that prime, hence would lie over two.
There $\nu(1-z^M)=\nu(1-z)<\nu(1-z^N)$ by the parities of $M,N$,
a contradiction.

\emph{The number $n$ of nonunit embeddings.}
The power series $R(1+t)^q(1+t)^{-p}\mp1$ is integral at seven.
If $7\mid q$ its linear coefficient is a unit, so $n\le1$.
If $7\nmid q$ and $h\not\equiv\pm1$, the first and second
logarithmic derivatives of $R(Z)^q Z^{-p}$ at $Z=1$, with
respect to $Z\,d/dZ$, are
\[
 q(N-M)/2-p,\qquad q(N^2-M^2)/12 .
\]
The latter is a unit. Thus the order of the reduced series is
at most two and $n\le2$ by Weierstrass preparation. In this case
$\tau\ne1$, since $\tau=1$ would give $q=1$ and require $N/M\equiv\pm1$ by reduction.

Suppose $7\nmid q$ and $h\equiv\epsilon=\pm1$. Put
\[
 A=N-\epsilon M,\qquad p_\epsilon=
 \begin{cases}p&\epsilon=1,\\p+Mq&\epsilon=-1,\end{cases}
 \qquad R_\epsilon(Z)=\frac{1-Z^N}{1-Z^{\epsilon M}}.
\]
Then $R_\epsilon(z)^q=\pm z^{p_\epsilon}$, with plus sign by
reduction at a nonunit place. Write $a=v_7(A)>0$ and
$b=v_7(p_\epsilon)$. At such a place put $w=\nu(z-1)>0$.
From
\[
 R_\epsilon(z)-1=z^{\epsilon M}
                 \frac{1-z^A}{1-z^{\epsilon M}}
\]
we obtain
$\nu(1-z^A)-\nu(1-z^{p_\epsilon})=w$.
For a principal unit of depth $u>0$, taking a seventh power
increases depth by at least $\min(6u,1)$, and taking a power
prime to seven preserves it. Thus $a>b$ and
$w\ge\min(6w,1)$, forcing $w\ge1$. Now each seventh power adds
exactly one, so $w=a-b$. On putting $Z=1+7^{a-b}V$ the series
\[
 7^{-a}\bigl(R_\epsilon(Z)^q-Z^{p_\epsilon}\bigr)
\]
is restricted integral and reduces to
$qA/(7^a\epsilon M)-(p_\epsilon/7^b)V$.
Indeed $((1+t)^j-1)/(jt)$ at $t=7^{a-b}V$ reduces to one
for each nonzero integer $j$, by the binomial formula.
Strassmann's theorem gives $n\le1$.

\emph{The remaining embeddings.}
Write $u$ for their number. If $\tau$ has a pole, $7\mid q$.
Inversion gives matrix residue $(1,0,0)$, so $u\le2$.
In fact both diagonal factors of the determinant are units there.
For integral transformed shifts a unit determinant forces the
transformed scalar to be integral. Use the finite-fibre calculation
above and Proposition~6.2a, or Lemma~F.31 and
Theorem~F.6 in the two exceptional unit residues. For a shift
pole use Theorem~8.1 or Lemma~F.14. On the curves the residual gcd in Proposition~6.2a
bounds the entire support of the selected embeddings, which have
distinct reductions by Lemma~3.2. In the four ordinary residues
the first-digit calculation above gives $u\le2$ on a finite
fibre with zero coupling modulo seven and nonzero exact coupling.

Take $\tau$ integral at seven. With variable $H=1+X$ the
determinant cubic of Section~5 is
\[
 H^2\bigl(\tau(\tau-1)H-h(2\tau-1-h)\bigr).
\]
It has at most one admissible root, rational and simple, unless
$\bar h=\epsilon=\pm1$, $\bar\tau=(1+\epsilon)/2$.
In this exceptional case the determinant cannot vanish modulo
seven at an embedding with unit letters. Indeed
$D_A=(1-z^M)(\tau+Y)-h$, $Y=z^N/(1-z^N)$, so vanishing would
give $z^A\equiv1$. Then $R_\epsilon(z)\equiv1$, so
$z^{p_\epsilon}\equiv1$. Removing the Teichm\"uller factor from
$z$ and using $a>b$ gives
$\nu(1-z^A)>\nu(1-z^{p_\epsilon})$. But the two valuations
are equal by the displayed formula for $R_\epsilon(z)-1$,
since $1-z^{\epsilon M}$ is a unit at this embedding.

For integral shifts and integral $r=\lambda_1$, Proposition~5.7
and Theorem~F.8 exclude singular simple centres.
If $h\equiv\pm1$, Lemma~F.31 and Theorem~F.6 give $u\le2$,
which suffices since $n\le1$.

Suppose now that $h\not\equiv\pm1$. The calculation of the eight
quadratic fibres applies with $\mu=m'$, $\alpha=1$ and
$m'\beta=-1$, giving $u\le2$. If $n=2$, the first logarithmic
derivative at $1$ vanishes modulo seven and $7\nmid q$.
Substituting $p/q=N\tau-M$ gives $2\tau\equiv1+h$.
Thus $u=2$ would force $m'\in\{2,-1/2,1/2,-2\}$ by the
rank-seven test. Both reduced steps exceed one, which excludes
all four values. Hence $n+u\le3$ in every integral case.

If $\lambda_1$ has a pole with shifts integral, the determinant
must be singular. A shift pole likewise excludes unit determinants
by Theorem~7.1 and Lemma~F.14. The local simple-centre arguments
of Sections~5, 7 and~19 and Theorems~F.8 and~F.11 therefore
place all $u$ embeddings at a single rational centre of length
at most three, if any exist. These arguments apply to the
embeddings with unit letters alone. In particular the singular
part of Theorem~F.11 is independent of its curve exclusion.
The residue of $z$ is rational at that centre by B\'ezout.
If $u=3$, the norm of $1+z^{-1}$ reduces to $2^n$ times a
cube in $\mathbb F_7^\times$, impossible since $n=1$ or $2$.
If $u=n=2$, necessarily $h\not\equiv\pm1$ and $\tau\ne1$.
The norm of the unit $z$ then forces the square of its residue
at the centre to be a sign. As $-1$ is a nonsquare, the residue
is $\pm1$, contradicting $y=z^N\not\equiv1$. This proves the lemma.
\end{proof}

\begin{proposition}\label{prop:frac-prime}
For a modular sum with $v_7(m)=0$ we have $[K:\mathbb Q]\le3$.
The same conclusion holds for $v_7(m)\ne0$ if all four letters
are units at every place above seven.
\end{proposition}
\begin{proof}
Theorem~E.7 gives the diagonal case. Assume $\beta\ne0$.
All changes of chart preserve the required equations by
Lemmas~9.2 and~F.9. In particular a chart integral at seven
admits a clearing exponent prime to seven.

First let $v_7(m)=0$. In the four residues $2,3,4,5$ the
local results of Sections~4--10 apply by Section~19. Their
finite-field calculations depend only on the residue, the
identities are polynomial in the weight after clearing
denominators, and the first-digit calculation above allows the
weight to vary over its entire residue disc. For a scalar pole
at simple centres,
Theorem~19.3 uses only the support and local length of Corollary~5.11.
Consequently four global units or the two global units of
Theorem~10.7 together with local units above seven suffice.
For the residues $\pm1$, when all four letters are units
above seven, use the normalization of Proposition~9.4,
Corollaries~F.17 and~F.30 and Theorem~H.10, as in the proof
of Theorem~1.10. These require $m^2\ne1$ and (D24).

If the matrix lies on a locus of Proposition~10.1, form the
canonical chart of Proposition~10.3. If $v_7(h)\ne0$, the proof
of Section~12 uses only the unit property of $m'$ and (D24)
for the nonunit counts, as detailed in Proposition~F.32.
In the four ordinary residues,
the finite fibres with zero coupling modulo seven contribute
at most two unit embeddings by the first-digit calculation
above. Proposition~6.2a gives the same bound on curves.
As in Proposition~12.9, if $\tau=1$ and any nonunit embedding
occurs, the shift or scalar pole excludes all unit embeddings.
This gives the degree bound. For $v_7(h)=0$ with
all letters units above seven, the only case requiring an
additional check in the four residues is $\tau=1$. Here the
coupling is a unit and the determinant cubic has no repeated
admissible root, by the residue test of Proposition~19.4.
Sections~5 and~7 give the bound without a norm hypothesis.

Otherwise a nonunit place exists and Proposition~10.5 gives
$m'h=1$ after exchanging the coordinates for pattern~(2).
On $E_1$ the equality forces $\alpha+\beta=m\beta+\gamma=1$,
so $x=y=1/2$. On the other four loci the chart is positive
and Lemma~\ref{lem:frac-k-one} applies.

Finally, for $v_7(m)\ne0$ exchange if needed to have $v_7(m)>0$.
When the four letters are units above seven the proof of
Theorem~1.11 through the degree bound uses the weighted
normalization and Theorems~I.1, I.4, I.6 and I.9. Their
valuation splits compare $v_7(m)$ with three times the pole
order of the normalized coupling and use no ordinary size
bound on $m$.
\end{proof}

\subsection{The orientation at a nonunit place}

\begin{lemma}\label{lem:frac-heightzero}
Lemma~G.13 holds for every positive rational $m$ with
$v_7(m)>0$.
\end{lemma}
\begin{proof}
The equality of the two depths when $v_7(h)=0$ and the reciprocal
move of Lemma~12.10 reduce the proof to excluding $m'=m$,
$a=v_7(h)>0$ at a place of pattern~(1). Write
$h=M/N$ and $k=mh=P/Q$ in lowest terms. Set
$w=\nu(1-y)$, $u=\nu(1+X)$ and let $e$ be the ramification
index there. Since $w=ku$,
\[
 ew=P\ell,\qquad eu=Q\ell,\qquad
 P\ge7^{a+1}\ge49a,\qquad \ell\in\mathbb Z_{>0}.
\]
The sign of $X^N=\pm y^M$ at the place gives $(-X)^N=y^M$.
Hence $-X=z^M$, $y=z^N$ for $z\in K$ reducing to one.
As $7\nmid N$ we have $\nu(1-z)=w\ge49/24$.
The binomial expansion now gives $u=w+a$. Thus
\[
 Q=P+ae/\ell\le P+24a<3P/2,\qquad 2/3<k<1 .
\]

For an archimedean conjugate $Z$ of $z$ the second equation
gives
\[
 |1-Z^N|=|1-Z^M|^k |Z|^{N\tau-Mk}.
\]
Put $\lambda=|\log |Z||$. For $\lambda>0$ this gives
\[
 L\lambda\le -\log(1-e^{-N\lambda})
                -k\log(1-e^{-M\lambda}),
\]
where $L=|N\tau-Mk|$ inside the unit circle and
$L=N|\tau-1|$ outside. Choose the side with
$L\ge|N-Mk|/2$. Here $N-Mk\ne0$ by its reduction at seven.
By Proposition~10.4, $z$ is a unit unless $\tau=1$,
when the chosen side is the inside and $z^{-1}$ is integral.
Accordingly take $t=z$ on the outside or $t=z^{-1}$ on the
inside. In either case $t$ is integral and the norm of $1-t$
is divisible by $7^P$. If $\lambda$ is the logarithm of the
maximum absolute value of a conjugate of $t$, then
\[
 P\log 7\le [K:\mathbb Q](\log2+\lambda),\qquad
 \lambda\ge P\log7/24-\log2>P/16>3.
\]
Apply the preceding logarithmic inequality to this conjugate
of $z$ on the chosen side. If $N\ge3$, its left side is
at least $\lambda/(2Q)>1/48$ and its right side is below
$2/(e^9-1)<1/48$. If $N\le2$, then $Mk-N>2$ since $M\ge7$,
and its right side is below $2/(e^3-1)<1$. Both cases are
impossible.
\end{proof}

\subsection{Height estimates in the reciprocal chart}
In the following two lemmas $m$ denotes the orientation with
$v_7(m)>0$, and $k=h/m$. All charts have the signed real equations
and valuation identities of Proposition~10.4. The estimates compare
the two integers $M,N$ in $h=M/N$ by using the denominator of $k$.
They apply regardless of the size of $m$ at the real place.

\begin{lemma}[Depth at least one in a reciprocal chart]
\label{lem:frac-deep-unit}
Suppose $4\le d=[K:\mathbb Q]\le24$, $m$ is positive rational,
$s=v_7(m)>0$, and in a reciprocal canonical chart
$h=mk=M/N$ in lowest terms, with $k>0$ a unit at seven.
Assume at least $d-2$ embeddings have pattern~(1) and that
all embeddings of this pattern have $w=\nu(1-y)>1/6$.
Then $w<1$ at all of them. This includes either sign of the real
letters and arbitrary rational $\tau$ with $\tau\ne mk^2$.
\end{lemma}
\begin{proof}
At one such embedding, reduction removes the sign in
$(-X)^N=y^M$. Thus by B\'ezout there is a real $z\in K$ with
$-X=z^M$, $y=z^N$, $K=\mathbb Q(z)$. At every embedding of this
pattern $z\equiv1$, so $\nu(1-z)=w$ as $7\nmid N$. Since $w>1/6$,
$\nu(1-z^M)=s+w$, whence $k=w/(s+w)$ and $w$ is the same at all
these embeddings. Write $n$ for their number. Then $r=nw$ is
an integer, since this collection is stable under local Galois
action. Suppose $w\ge1$. Write $k=p/q$ in lowest terms and put
$D=|N-kM|$. As $7\mid M$ and $k$ is a unit at seven,
\[
 D>0,\qquad qD\ge1,\qquad q\le ns+r,\qquad
 kM\ge7^s/(s+1).
\]

For every conjugate $Z$,
\[
 |1-Z^N|=|1-Z^M|^k |Z|^{N\tau-kM}.
\]
Put $a=N\tau-kM$, $b=N(\tau-1)$, so $|a-b|=D$.
When $\tau\ne1$, $z$ is a global unit by Proposition~10.4.
Choose $\xi=1/z$ if $|a|\ge|b|$ and $\xi=z$ otherwise.
When $\tau=1$, choose $\xi=1/z$, an algebraic integer by the same
proposition. Put $H=\max_\sigma|\sigma\xi|$ and $\lambda=\log H$.
Then
\[
 7^r\le|\operatorname{Norm}(1-\xi)|\le(1+H)^d,\qquad
 H\ge 7^{w/2}-1\ge(\sqrt7-1)^w,\qquad
 \lambda>0.49w,\qquad q/\lambda<49(s+1).
\]
At the conjugate attaining $H$, take logarithms in the absolute
equation, factoring out the highest powers for $|Z|>1$. This gives
\[
 D\lambda\le c\{g_H(N)+k g_H(M)\},\qquad
 g_H(j)=-\log(1-H^{-j})\le J_H(j)=\frac1{H^j-1},
 \qquad c=\begin{cases}1&\tau=1,\\2&\tau\ne1.\end{cases}
\]

Put $A=41/25$ and $B=11/5$. We have $H>A$. If $H<B$, necessarily
$n=2$, $d=4$, $r=2$, since otherwise $r/d\ge3/5$ and
$(1+B)^5<7^3$. Moreover $\tau=1$. Indeed for a unit the norm is
at most $(1+H)^3(1+H^{-3})<49$, a contradiction. To see this
bound, replace any two conjugate moduli $u,v\le H$ by $H,uv/H$.
The product of the two moduli is unchanged and
$(1+u)(1+v)\le(1+H)(1+uv/H)$. Repeat until three moduli equal $H$.

In all cases $D<2.2$. For $H<B$ use $g_H(1)\le\log(41/16)<1$
and $J_A(7)<0.04$, with $c=1$. For $H\ge B$ use
$2(J_B(1)+J_B(7))/0.78<2.2$. This already excludes $N=1$.
If $s\ge2$ then $N>7^s/(s+1)-2.2\ge7s$ and $M\ge7s$, so
\[
 1\le qD<196(s+1)J_A(7s)<1,
\]
where the upper bound is below one at $s=2$ and decreases thereafter.
Thus $s=1$ and $k\ge1/2$. For $N\ge2$ the two bounds
$(J_A(2)+J_A(7))/0.49$ and $2(J_B(2)+J_B(7))/0.78$
are both below $1.3$, so $N\ge3$. For $N\ge3$ the same bounds
with $3$ in place of $2$ are below one.

If $H<B$ then $k=1/2$ and $D\ge1/2$. For $N\ge4$ this contradicts
$(J_A(4)+J_A(7))/0.49<1/2$. Thus $N=3$ and $M=7$.
The absolute equation excludes $0<z<1$, since
$z(1-z^3)^2<1-z^7$ there. For $z<0$ or $z>1$, squaring gives
\[
 0=z(1-z^3)^2+(1-z^7)=(1-z)(2z^3+2z^2+2z+1),
\]
contrary to $d=4$.

Now $H\ge B$. If $M\ge14$ then $N\ge7$ since $D<1$, and
$1\le qD<196(J_B(7)+J_B(14))<1$. Thus $M=7$.
For $N=3$, $D\ge1/2$ contradicts $2(J_B(3)+J_B(7))/0.78<1/2$.
Since $N<8$ and $7\nmid N$, only $N=4,5,6$ remain.
As $k=r/(n+r)$,
\[
 D\ge\frac1{n+r}=\frac{1-k}{n}\ge\frac{7-N-D}{7n},
 \qquad D\ge\frac{7-N}{7n+1}.
\]
The table gives $H\ge H_0$, $\lambda>L_0$ and a strict upper bound
for the maximum over $N=4,5,6$ of
$\frac{2(7n+1)}{(7-N)L_0}\bigl(J_{H_0}(N)+J_{H_0}(7)\bigr)$.
\[
\begin{array}{c|ccc}
 n&H_0&L_0&\text{upper bound}\\\hline
 2,3&11/5&0.78&0.92\\
 4,5&13/5&0.95&0.60\\
 6,\ldots,24&13/4&1.17&0.90
\end{array}
\]
For the last two rows use $(1+H_0)^{n+2}\le7^n$ at the smallest
$n$ of the row. The last column uses the largest $n$ of each row.
All logarithmic lower bounds above follow from
$\log t>2\sum_{j=0}^3 v^{2j+1}/(2j+1)$ for $v=(t-1)/(t+1)$,
$t>1$. Thus the upper bound on $D$ contradicts the lower bound
in every case.
\end{proof}

\begin{lemma}[Intermediate depths in a reciprocal chart]\label{lem:frac-medium}
Use the notation of Appendix~J. Let $m>0$ be rational,
$s=v_7(m)>0$, $v_7(k)=0$, and $h=mk=M/N$ in lowest terms.
Suppose that $4\le d=[K:\mathbb Q]\le24$ and that a place
of pattern~(1) has $1/6<w<1$. Then $s\le5$ in both the positive
and the signed charts. If $d\le8$, the pair $(s,w)=(4,1/3)$
is impossible.
\end{lemma}
\begin{proof}
Write $k=p/q$ in lowest terms. The local binomial expansion gives
$k=w/(s+w)$. Writing $w=A/e$ in lowest terms therefore gives
\[
 0<k<1,\qquad q\le A+se\le24(s+1),\qquad M\ge 7^s.
\]
Set $T=kM$. Since $v_7(T)=s$ and $7\nmid N$, we have
\[
 |N-T|\ge 1/q.
\]
This estimate also covers the case in which $N$ is large.

Write $X=\epsilon z^M$, $y=\eta z^N$ with $\epsilon,\eta\in\{\pm1\}$
and $z>0$ in the distinguished real embedding. B\'ezout gives
$K=\mathbb Q(z)$. For every conjugate $Z$ of $z$ we have
\[
 |1-\eta Z^N|=|1+\epsilon Z^M|^k |Z|^{N\delta},
 \qquad \delta=\tau-mk^2.
\]
Put $F(t)=-\log(1-e^{-t})$ for $t>0$. For
$\lambda=|\log|Z||>0$, taking logarithms and factoring out
the leading powers when $|Z|>1$ gives
\[
 L\lambda\le F(N\lambda)+k F(M\lambda),
 \qquad L=
 \begin{cases}
 |N\delta|,& |Z|<1,\\
 |N\delta-(N-T)|,&|Z|>1.
 \end{cases}
\]
Choose the side where $L\ge |N-T|/2$. When $\tau=1$ choose the
inside, for which $L=|N-T|$.

By Proposition~10.4, $z$ is a unit if $\tau\ne1$ and $1/z$
is integral otherwise. The chosen side contains a conjugate
with $\lambda>0.012$, or $\lambda>0.039$ if $d\le8$.
Indeed a nonreciprocal unit has logarithmic Mahler measure
greater than $0.28$ by Smyth's theorem \cite{Sm}, with at most
$d-1$ conjugates on either side. For a reciprocal unit use
$\log(1.17)$ by \cite[Theorem~1]{MRW}, with at most $d/2$
on either side. The real generator of degree at least four cannot
be a root of unity. In the nonunit case the logarithmic Mahler
measure of $1/z$ is at least $\log 2$ by its norm. In particular,
with $\ell=0.012$ or $0.039$ respectively,
\begin{equation}\label{eq:frac-e3-gap}
 \frac{\ell}{2}|N-T|\le F(\ell N)+k F(\ell M).
\end{equation}

Suppose $s\ge6$. Then
\[
 T>\frac{7^s}{1+6s}>3179(s-5),
\]
by the value at $s=6$ and successive ratios greater than two.
If $N\le T/2$ the left side of \eqref{eq:frac-e3-gap} exceeds
$0.003T>9$ and the right is at most $2F(0.012)<9$.
Otherwise $\ell N,\ell M>19(s-5)$, whence
\[
 \frac{0.006}{24(s+1)}
 \le \frac{\ell}{2}|N-T|
 \le 2F(19(s-5))
 < \frac{2\cdot10^{-5}}{s-5},
\]
which fails for every $s\ge6$. Here
$F(t)\le 1/(e^t-1)<7!/t^7$.

Finally take $d\le8$, $s=4$, $w=1/3$. Then
$k=1/13$, $M\ge2401$, $T\ge2401/13$. Use $\ell=0.039$.
For $N\ge170$ the left side of \eqref{eq:frac-e3-gap}
is at least $0.039/26=0.0015$ while the right is less than
$0.0014+0.00001$. For $1\le N\le170$ the function
\[
 t\longmapsto \frac{0.039}{2}(2401/13-t)-F(0.039t)
\]
is concave and exceeds $0.28$ at both endpoints, again a
contradiction. All numerical inequalities here follow from
$F(t)\le\log(1+1/t)$ for small $t$, $F(t)\le1/(e^t-1)$
for large $t$, and $e^t>\sum_{j=0}^{15}t^j/j!$ for $t>0$.
\end{proof}

\subsection{The degree bound when one reduced step is divisible by seven}
\begin{proposition}\label{prop:frac-at-seven}
If $v_7(m)\ne0$ and the sum is modular then $[K:\mathbb Q]\le3$.
\end{proposition}
\begin{proof}
Exchange if necessary and denote the resulting positive rational
ratio by $m$, so that $s=v_7(m)>0$. The real inequality $m>1$
is no longer assumed. By Proposition~\ref{prop:frac-prime} and
Theorem~E.7 we need only treat a coupled datum with a nonunit
letter at a place above seven.

Use the canonical chart and the order of loci in Appendix~J.7.
As there, exchange if needed to put the chosen place in pattern~(1).
If the chart entry is $m$, apply the reciprocal move of Lemma~12.10.
It interchanges the two depths and preserves pattern~(1).
Lemma~\ref{lem:frac-heightzero} gives a chart
\[
 m'=1/m,\qquad A'=\begin{pmatrix}1&-h\\-k&\tau\end{pmatrix},
 \qquad k=h/m>0,\qquad v_7(h)>0 .
\]
The identities in Appendix~J.7 are rational identities. The pole
case $v_7(k)<0$ is excluded by Theorem~J.7, whose statement
allows arbitrary positive rational $h,k$. If $v_7(k)>0$, the proof
of Theorem~J.5 applies. Indeed the two depths used in the monomial
comparison there satisfy $v_7(h)>v_7(k)>0$. The nonunit estimate
uses the numerator of $k$ divisible by seven, and the count of
unit embeddings uses the signed equations in an integral chart.
These conditions persist for the present $m$.

Let $k$ be a unit at seven. Pattern~(2) would require $\tau=1$
and would give pattern~(1) after exchange with chart entry $m$
and upper coupling $k$, contrary to
Lemma~\ref{lem:frac-heightzero}. Suppose $d=[K:\mathbb Q]\ge4$.
At any embedding of pattern~(1), the sign in $(-X)^N=y^M$ is
fixed by reduction, where $h=M/N$ in lowest terms. Thus
\[
 v=1-y,\qquad X=-(1-v)^h,\qquad
 w=\nu(v)>0,\qquad w=k\nu(1+X).
\]
Here $7\nmid N$ and the indicated root is the principal one.

If $\tau$ has a pole, the proof of Theorem~J.6 through its
Strassmann estimate applies without change. The exchanged and
inverted matrix reduces to $(0,0,1)$, so there are at most two
unit embeddings by the count in Theorem~J.5. The bound of five
on the remaining embeddings uses only $v_7(h)\ge1$,
$-v_7(\tau)\ge1$, unit $k$ and \textup{(D24)}. Hence each of
these places has ramification index at most five and
$w\ge -v_7(\tau)+1/6\ge7/6$. Lemma~\ref{lem:frac-deep-unit}
gives a contradiction.

For integral $\tau$, exchange gives the integral matrix triple
$(\tau,-k,1)$. With integral shifts Theorem~G.1 bounds the
unit embeddings by two. With a shift pole, Theorem~G.9 and
Lemma~I.2 exclude them, since $1+Y$ is a unit in the exchanged
chart at a unit embedding. Thus at least $d-2$ embeddings have
pattern~(1).

For integral shifts use the shallow calculations in the proofs of
Theorems~J.1 and J.3, and for a shift pole those of Theorem~J.4.
These exclude $w\le1/6$. In the first case the additional
test at $w=1/8$ from Theorem~J.3 is used for both real signs.
To check its hypothesis $s\ge2$, put
\[
 U=\frac{1-(1-v)^h}{hv}
   =\sum_{i\ge0}\frac{(-1)^i}{i+1}\binom{h-1}{i}v^i .
\]
Since $h\in7\mathbb Z_7$, the binomial coefficient at $i=6$
is a unit. When $w=1/8$ the term of index six has valuation
$6/8-1=-1/4$. It is uniquely lowest. Indeed every term has
valuation at least $i/8-v_7(i+1)$, which is nonnegative for
$i\ne6$ since $7^a-1\ge8a$ for $a\ge2$.
Hence $\nu(1+X)=\nu(hvU)=s-1/8$. As $w=k\nu(1+X)$ we get
$k=1/(8s-1)$. The value $s=1$ gives $k=1/7$ and contradicts
$v_7(k)=0$.
The proofs use precisely the binomial series displayed above and
the polynomial substitutions of Appendix~J.1.
Lemma~\ref{lem:frac-deep-unit} now gives $w<1$ and
Lemma~\ref{lem:frac-medium} gives $s\le5$.
The proof of Theorem~J.4 for $1/6<w<1$ uses only these depth
bounds, the denominator bound $24$ and the coefficient equations.
Thus no shift pole remains.

For integral shifts one must allow even denominators of $w$ also
in the positive chart. The parity of $N$ does not determine
the parity of the denominator of $k$ for a rational symmetrizer.
When $k\equiv1\pmod7$, the denominator of $w$ is $7,14$ or $21$
and $v_7(k-1)=1$. The two weighted expansions of Theorem~J.1
exclude this range as in Theorem~J.3. Otherwise the degree-six
coefficient in $P_2$ bounds the denominator of $w$ by six.
Use the same test at $1/5$, the tests at $1/4,1/2$ in
Theorem~J.3 and the lift modulo $49$ for $w>1/3$, $w\ne1/2$
in that proof. At $w=1/3$ the two calculations leave only
$s=4$, $k=1/13$. The Strassmann bound in Theorem~J.3 gives at
most six nonunit embeddings, hence $d\le8$. The last part of
Lemma~\ref{lem:frac-medium} excludes this possibility as well.
This proves the proposition.
\end{proof}

\subsection{Conclusion}
\begin{proof}[Proof of Theorem~\ref{thm:frac-final}]
Propositions~\ref{prop:frac-prime} and~\ref{prop:frac-at-seven} cover every rational ratio in the
statement, so modularity gives $[K:\mathbb Q]\le3$.
For nonzero coupling the dependent case would require $m=2$.
In the independent case the rational argument, the two-prime
calculation, the quadratic enumeration and the two cubic unit
calculations exhaust the possibilities. Each contradicts either
the ratio hypothesis or a necessary coefficient condition.
The diagonal calculation therefore gives the stated list.
Conversely, the seven rank-one sums are modular by Zagier's classification \cite{Z}. Rescaling their arguments by $d_1,d_2$ and
multiplying gives a modular function on a common finite-index
subgroup. The scalar equations for the three diagonal entries
$1,2,1/2$ have their distinguished solutions in $\mathbb Q(\sqrt5)$.
\end{proof}

Run \mbox{\texttt{python3 -B verify.py}} in \path{anc/fractional/} to
recompute the finite tests and compare their output with the
transcripts in \path{checks/}. The programs use the
coefficient definitions of Section~2 and the selected determinant
rows of Appendix~E. As a second check, \texttt{check\_psi2.py}
uses the original coefficient engine to compute the coordinates of
$\Psi_2$ for all $16+15+6=37$ cubic representatives. In each case
their reduced lexicographic Gr\"obner basis over $\mathbb Q$ is
$\{1\}$.

\section*{Author contributions and use of AI tools}
The author proposed and directed the programme that this paper carries out: to reduce the classification of the modular Nahm sums with $d=(1,m)$ to a bound on the degree of the field $K$ of the distinguished point, with degree three as the target for $m\ge2$, and to classify the data of bounded degree by finite arguments. He posed the question whether modularity forces $[K:\Q]\le3$ for these symmetrizers. He proposed to answer it from the coefficient conditions of the radial asymptotic expansion (Section~\ref{note:59}) instead of the torsion condition in the Bloch group, obtaining first a uniform bound of any size and then lowering it. The uniform bound is that of \cite{HB24}, and the symmetric case, where the bound is four and is attained, is \cite{HB}. For the present paper he proposed to carry the method of \cite{HB} over to $d=(1,m)$, and he decided the order and the scope of the work: $m=2$ first, then $m=3,4,5$, then the statements that hold for every $m$ in a residue class modulo $7$ or for every $m$.

The proofs were carried out by AI systems under the author's direction. The principal systems were Anthropic's Claude and OpenAI's ChatGPT/Codex. They generated and developed the arguments for the conditions and the degree bound (Sections~\ref{note:59}--\ref{note:58}, \ref{sec:conv} and~\ref{sec:seven}, and Appendix~\ref{note:10}), for the classification of the data of degree at most three and of their shifts (Sections~\ref{note:39}--\ref{note:60} and \ref{sec:deg1}--\ref{sec:shifts}), for the converse (Sections~\ref{note:61} and~\ref{sec:modular}), and for Appendices~\ref{app:uniform}--\ref{app:newdisc}. The author raised the question of nonintegral ratios in connection with Mizuno's search. ChatGPT/Codex developed and checked the additional arguments and programs in Appendix~\ref{sec:fractional}. They also wrote and ran the programs, carried out the independently implemented checks recorded with the ancillary files, reviewed the dependencies between the statements, and drafted and revised the text.

The results taken from the literature are listed in Section~\ref{sec:inputs}. The computations can be repeated from the ancillary files (Section~\ref{sec:comp}); the file \path{VALIDATION.txt} records checks of the original calculations, and \path{extension/README.md} describes the additional certificates. No AI system is an author of this paper. The author takes responsibility for the mathematical claims and for the submitted materials.

{\raggedright
}
\end{document}